\documentclass[10pt,reqno]{amsart}
\usepackage{amsmath,amssymb,amsthm,amscd,mathrsfs,bm,enumitem,mathtools,comment,needspace, esint}
\usepackage{indentfirst, xcolor}
\usepackage{graphicx}
\usepackage{tikz-cd}
\usepackage{longtable,array}
\usepackage[colorlinks=true,bookmarks=true, linkcolor=black,citecolor=black,urlcolor=magenta]{hyperref}
\usepackage[scr=boondoxo]{mathalpha}
\usepackage[margin=2.5cm, top=2cm]{geometry}
\begin{document}
	
	
	\newtheorem{claim}{Claim}
	\newtheorem{theorem}{Theorem}[section]
	\newtheorem{lemma}[theorem]{Lemma}
	\newtheorem{corollary}[theorem]{Corollary}
	\newtheorem{proposition}[theorem]{Proposition}
	\newtheorem{question}{question}[section]
	\newtheorem{definition}[theorem]{Definition}
	\newtheorem{remark}[theorem]{Remark}
	\newtheoremstyle{plainnormal}
	{\topsep}{\topsep}{\normalfont}{}{\bfseries}{.}{ }{}
	\theoremstyle{plainnormal}
	\newtheorem{example}[theorem]{Example}
	\numberwithin{equation}{section}
	\numberwithin{figure}{section}
	\newcommand{\Aff}{\mathcal{X}}
	\newcommand{\AffP}{P}
	\newcommand{\varphiS}{{\varphi_{\tau}}}
	\newcommand{\psiS}{{\psi_{\sigma}}}
	\newcommand{\topoU}{\mathcal{U}}
	\newcommand{\scaling}{\varkappa}
	\newcommand{\potentiala}{\mathfrak{a}}
	\newcommand{\potentialt}{\mathfrak{b}}
	\newcommand{\GHg}{g_{GH}}
	\newcommand{\GHw}{\omega_{GH}}
	\newcommand{\curvatureF}{\mathrm{F}}
	\newcommand{\discr}{c_{0}}
	\newcommand{\fixtau}{{L_\tau}}
	\newcommand{\pieta}{{\pi_\tau}}
	\newcommand{\mathS}{{\mathfrak S}}
	\newcommand{\mathCr}{{\mathcal C_r}}
	\newcommand{\mathK}{K}
	\newcommand{\mathk}{{k}}
	\newcommand{\AffPP}{P_0}
	\newcommand{\mathfs}{{\mathfrak s}}
	\newcommand{\mathcV}{{\mathcal V}}
	\newcommand{\inftyradius}{R}
	\newcommand{\rootsv}{{\mathfrak v}}
	\newcommand{\etaplanedelta}{\delta}
	\newcommand{\coordzeta}{\gamma}
	\newcommand{\tautuberradi}{{\rho_0}}
	\newcommand{\decktau}{{D_{\tau}}}
	\newcommand{\divisortau}{{{\mathcal E}_\tau}}
	\newcommand{\divisortaua}{{{\mathcal E}_1}}
	\newcommand{\divisortaub}{{{\mathcal E}_2}}
	\newcommand{\taueigenvector}{ X }
	\newcommand{\taumetriccoe}{{\mathfrak{g}}}
	\newcommand{\taudistancefun}{{\rho}}
	\newcommand{\taugluingP}{{P}}
	\newcommand{\taugluingQ}{{Q}}
	\newcommand{\taugluingc}{{c}}
	\newcommand{\taus}{{s}}
	\newcommand{\tauE}{{E_{\tau}}}
	\newcommand{\aleapotential}{{\phi_{ALE}}}
	\newcommand{\taucoordz}{{z}}
	\newcommand{\taucoordy}{{y}}
	\newcommand{\tauscalingdelta}{{\delta_{\epsilon}}}
	\newcommand{\aleaclass}{{a}}
	\newcommand{\aleaasyradi}{{R_0}}
	\newcommand{\taugluingF}{{F}}
	\newcommand{\taucutbeta}{{\beta}}
	\newcommand{\aleaasyy}{{R_1}}
	\newcommand{\coordnormalzeta}{{\hat{\gamma}}}
	\newcommand{\taurem}{Y}
	\newcommand{\taumodfibrespace}{X}
	\newcommand{\tauKsharp}{{K_\tau}}
	\newcommand{\taumodspace}{{\mathcal M}}
	\newcommand{\tautripleroot}{l}
	\newcommand{\taugrowthradi}{{r_0}}
	\newcommand{\taugrowthradifun}{r_\taumodfibrespace}
	\newcommand{\taugrowthfun}{{\mathfrak h}}
	\newcommand{\taulambda}{\lambda}
	\newcommand{\tauconeregion}{{\mathcal C_\tau}}
	\newcommand{\tauLeta}{L}
	\newcommand{\taualgPsi}{{\Psi_\tau}}
	\newcommand{\taualgPhi}{{\Phi_\tau}}
	\newcommand{\fixsigma}{{L_\sigma}}
	\newcommand{\fixsigmacoord}{\nu}
	\newcommand{\hexregion}{{\mathcal H}}
	\newcommand{\sigmasign}{\kappa}
	\newcommand{\sigmatailradi}{{C_\Pi}}
	\newcommand{\eigengamma}{\gamma}
	\newcommand{\NEmodregion}{\mathcal C_{NE}}
	\newcommand{\SWmodregion}{\mathcal C_{SW}}
	\newcommand{\sigmamodel}{{\mathcal M}}
	\newcommand{\centreset}{{\mathfrak P}}
	\newcommand{\NEfunB}{{B}}
	\newcommand{\NEfunC}{{C}}
	\newcommand{\flattailregion}{{\mathcal F}}
	\newcommand{\sigmatailE}{{E}}
	\newcommand{\mirrorsigma}{{M_L}}
	\newcommand{\SWdiagline}{{l}}
	\newcommand{\gaugeNE}{G_{NE}}
	\newcommand{\gaugeSW}{G_{SW}}
	\newcommand{\conedist}{\rho_{L}}
	\newcommand{\featureset}{{\mathfrak X_B}}
	\newcommand{\globalweight}{{\ell_{\mathcal Y}}}
	\newcommand{\greenweight}{{\rho_{\mathcal Y}}}
	\newcommand{\greenP}{{P}}
	\newcommand{\corethreshold}{{C_{fl}}}
	\newcommand{\flattauthreshold}{{C_{fl,\tau}}}
	\newcommand{\flatsigmathreshold}{{C_{fl,\sigma}}}
	\newcommand{\flatdelta}{{\delta_{fl}}}
	\newcommand{\omegapre}{\omega_{\mathrm{pre}}}
	\newcommand{\gpre}{{g_{\mathrm{pre}}}}
	\newcommand{\fvolpre}{{f^{\mathrm{pre}}_{\mathrm{vol}}}}
	\newcommand{\OmegaY}{\Omega_{\mathcal Y}}
	\newcommand{\barOmegaY}{{\overline\Omega}_{\mathcal Y}}
	\newcommand{\modregion}{\mathscr U}
	\newcommand{\modcutoff}{\chi}
	\newcommand{\modweight}{{\ell^{\mathrm{mod}}}}
	\newcommand{\modmetric}{\mathscr g}
	\newcommand{\modradius}{\mathscr r}
	\newcommand{\modgreen}{\mathscr G}
	\newcommand{\greenerror}{{e}}
	\newcommand{\ggref}{\mathfrak g_0}
	\newcommand{\distregion}{\mathscr U}
	\newcommand{\taumodxiabiao}{\tau}
	\newcommand{\tauCYxiabiao}{\taumodxiabiao,CY}
	\newcommand{\taumodgluexiabiao}{\taumodxiabiao,glu}
	\newcommand{\tauflatxiabiao}{\mathrm{fl}}
	\newcommand{\tauflatfibrexiabiao}{\taumodfibrespace,\mathrm{glu}}
	\newcommand{\tauflatfibrecyxiabiao}{\taumodfibrespace,CY}
	\newcommand{\taugauge}{G_{\tau}}
	\newcommand{\tauflatregion}{\taumodxiabiao,\mathrm{fl}}
	\newcommand{\NEflatregion}{NE,\mathrm{fl}}
	\newcommand{\SWflatregion}{SW,\mathrm{fl}}
	\newcommand{\SWangle}{\Theta}
	\newcommand{\SWconnform}{\alpha}
	\newcommand{\SWtrans}{\Theta^{\mathrm{tr}}}
	\newcommand{\SWshift}{M}
	\newcommand{\modrho}{\rho}
	\newcommand{\argpsi}{\,{\mathrm{arg}\, \psi_\delta}}
	\newcommand{\potop}{G_{\mathrm{fl}}}
	\newcommand{\taucomparison}{I_{\taumodxiabiao}}
	\newcommand{\tauidradius}{b_{\taumodxiabiao}}
	\newcommand{\NEcomparison}{I_{NE}}
	\newcommand{\SWcomparison}{I_{SW}}
	\newcommand{\zeromodepotential}{{U}}
	\newcommand{\DiscriminantPanel}[4]{%
		\begin{scope}[shift={(#2cm,#3cm)}]
			\node[font=\small] at (0,2.48) {\(k=#1\)};
			\begin{scope}[scale=#4]
				\pgfmathtruncatemacro{\kminusone}{#1-1}%
				\pgfmathtruncatemacro{\kmodthree}{mod(#1,3)}%
				\ifnum#1<4
				\def\raylen{1.55}%
				\else
				\pgfmathsetmacro{\raylen}{1.75+0.15*(#1-3)}%
				\fi
				\foreach \r in {0,...,#1} {%
					\ifnum\r<#1
					\draw[disc ray] ({#1-2*\r-1},{#1-\r-1})
					-- ({#1-2*\r-1},{#1-\r-1+\raylen});
					\draw[disc ray] ({#1-\r-1},{#1-2*\r-1})
					-- ({#1-\r-1+\raylen},{#1-2*\r-1});
					\draw[disc ray] ({-\r},{\r-#1+1})
					-- ({-\r-\raylen},{\r-#1+1-\raylen});
					\fi
				}
				\foreach \i in {0,...,#1} {%
					\foreach \j in {0,...,#1} {%
						\pgfmathtruncatemacro{\ijsum}{\i+\j}%
						\ifnum\ijsum<#1
						\ifnum\j>0
						\draw[disc edge]
						({#1-2*\i-\j-1},{#1-\i-2*\j-1}) -- ++(0,1);
						\fi
						\ifnum\i>0
						\draw[disc edge]
						({#1-2*\i-\j-1},{#1-\i-2*\j-1}) -- ++(1,0);
						\fi
						\fi
						\ifnum\ijsum<\kminusone
						\draw[disc edge]
						({#1-2*\i-\j-1},{#1-\i-2*\j-1}) -- ++(-1,-1);
						\fi
					}%
				}%
				\foreach \i in {0,...,#1} {%
					\foreach \j in {0,...,#1} {%
						\pgfmathtruncatemacro{\ijsum}{\i+\j}%
						\ifnum\ijsum<#1
						\node[disc node]
						at ({#1-2*\i-\j-1},{#1-\i-2*\j-1}) {};
						\fi
						\ifnum\ijsum<\kminusone
						\node[disc node]
						at ({#1-2*\i-\j-2},{#1-\i-2*\j-2}) {};
						\fi
					}%
				}%
				\ifnum\kmodthree=0
				\node[disc origin] at (0,0) {};
				\fi
			\end{scope}
		\end{scope}%
	}

	\title[Honeycomb-type noncompact Calabi--Yau threefolds]{Honeycomb-type noncompact Calabi--Yau threefolds}
	\author{Tengfei Ma }
	\thanks{This study was supported by the Nanjing University PhD Student Zhujian Program.}
	\address{School of Mathematics, Nanjing University, Nanjing, 210093, P.R. China}
	\email{math\_mtf@163.com}
	\begin{abstract}
		We construct a class of complete non-compact Calabi--Yau metrics in complex dimension three, with bounded curvature, volume growth $r^{4}$, and tangent cone at infinity $\mathbb{R}^{4}/\Gamma$, where $\Gamma$ is trivial, $\mathbb{Z}_{2}$, $\mathbb{Z}_{3}$, or $S_{3}$, the symmetric group of degree three.
		The metrics live on the crepant resolutions of quotients of a singular $\mathbb{T}^{2}$-bundle by holomorphic $\Gamma$-actions, the discriminant locus of the $\mathbb{T}^{2}$-bundle forming a honeycomb web.
		These metrics can be regarded as natural generalizations of the classical ALF-type metrics in complex dimension two to complex dimension three.
	\end{abstract}
	\maketitle
	\enlargethispage{2pt}
	\section{Introduction}\label{sec:introduction}
	\subsection{Motivation and History}
	The study of Calabi--Yau metrics originates from Calabi's extremal-metric programme \cite{calabi1954space} and Yau's solution of the Calabi conjecture on compact K\"ahler manifolds \cite{yau1978ricci}.
	Since then, the existence of complete non-compact Calabi--Yau metrics has become one of the central themes in K\"ahler geometry. In complex dimension two, complete Calabi--Yau metrics were
	constructed by Hitchin \cite{Hitchin_1979,hitchin1984twistor} via the
	twistor method.
	Seminal results were obtained by Tian--Yau \cite{tian1990complete,tian1991complete}, who constructed such metrics on the complement of a smooth anti-canonical divisor in a projective manifold; see also \cite{hein2010gravitational,conlon2013asymptotically,conlon2015asymptotically} and the references therein for further related developments.
	
	In complex dimension two, there exists a construction of non-compact Calabi--Yau metrics, originating from mathematical physics, is provided by the Gibbons--Hawking ansatz \cite{gibbons1978gravitational}, which describes four-dimensional hyperk\"ahler metrics admitting an isometric $\mathbb S^1$-action that also preserves the entire hyperk\"ahler structure.
	In particular, \cite{gibbons1978gravitational} yields a class of metrics with sub-Euclidean volume growth, namely $\mathrm{Vol}(B_r)\sim r^3$, known as the multi-Taub--NUT metrics.
	In Gibbons--Hawking coordinates, these are given by the potential
	\[
	V= A+ \sum_{i=1}^k   \frac{1}{ 2\sqrt{ |\mu-\mu_i|^2+ |\eta-\eta_i|^2  }  },
	\]
	where $(\mu_i, \eta_i)$ are $k$ distinct given points on the base $\mathbb{R}^3=\mathbb{R}_\mu\oplus \mathbb{C}_\eta$, and $A>0$.
	At each $(\mu_i, \eta_i)$ the circle bundle degenerates in a Hopf-type manner, and each point corresponds to a monopole.
	The case $k=1$ gives the classical Taub--NUT metric \cite{taub1951empty,newman1963empty}.
	From the holomorphic perspective, the multi-Taub--NUT metric lives on the algebraic variety
	\begin{equation}\label{eq:twodimensionspace}
		\{ z_0z_1=F(\eta)= (\eta-\eta_1)(\eta-\eta_2)\ldots (\eta-\eta_k)\} \subset \mathbb{C}^3_{z_0, z_1, \eta}
	\end{equation}
	when the $\eta_i$ are distinct, and on its crepant resolution otherwise.
	
	Nowadays, multi-Taub--NUT metrics with $k$ monopoles are referred to as ALF-$A_{k-1}$ gravitational instantons, and are said to be of cyclic type.
	Together with them, there is another class of ALF gravitational instantons, the ALF-$D_k$ instantons, of dihedral type.
	The labels ``$A$'' and ``$D$'' refer to the classification of simply-laced Dynkin diagrams going back to Coxeter \cite{coxeter1934discrete}.
	Both classes enjoy sub-Euclidean volume growth $r^3$, where ALF stands for asymptotically locally flat.
	A notable difference between the two is that at infinity the tangent cone of the former is the smooth $\mathbb{R}^3$, whereas that of the latter is $\mathbb{R}^3/\mathbb{Z}_2$.
	There are many different constructions of ALF-$D_k$ gravitational instantons.
	In this article, however, we do not attempt to survey these constructions, but confine ourselves to a PDE approach to the construction of ALF-$D_k$ gravitational instantons for $k\ge2$, which serves as the inspiration for the construction in the present paper.
	
	Biquard--Minerbe \cite{biquard2011kummer} gave a PDE construction of ALF-$D_k$ instantons for $k\ge2$.
	When $k=2$, the construction uses a non-compact version of the Kummer construction: one first takes the quotient of $\mathbb{R}^3\times\mathbb{S}^1$ by an involution and resolves the two singularities by gluing in copies of the Eguchi--Hanson metric, and then solves a complex Monge--Amp\`ere equation by a singular perturbation method on the minimal resolution of $(\mathbb{R}^3\times\mathbb{S}^1)/\mathbb{Z}_2$.
	When $k\ge3$, as S.~Cherkis pointed out to the authors of \cite{biquard2011kummer}, ALF-$D_k$ gravitational instantons can also be constructed starting from an ALF-$A_{2k-5}$ instanton, i.e., a multi-Taub--NUT metric associated to a symmetric configuration of $2k-4$ points, and taking the quotient by an involution with two fixed points; the quotient then has only two singular points, and the same technique yields a hyperk\"ahler metric on the desingularization.
	Geometrically, an ALF-$D_k$ space is thus the crepant resolution of the quotient of an ALF-$A_{2k-5}$ space with symmetrically arranged monopoles by the $\mathbb{Z}_2$-involution. The ALF-$D_k$ metrics produced by this PDE method indeed coincide with those constructed via twistor theory and the generalized Legendre transform \cite{hitchin1984twistor,LindstromRocek1988,dancer1993nahm,dancer1993dihedral,IvanovRocek1996,CherkisKapustin1998,cherkis1999singular,cherkis2005gravitational}, as shown in \cite{chen2019gravitational}.
	
	More recently, Li \cite{li2023syz} produced a new family of complete Calabi--Yau metrics on $\mathbb{C}^{3}$.
	These metrics can be regarded as a natural generalization of the Taub--NUT metric to complex dimension three: the geodesic balls have volume growth $r^{4}$, and the tangent cone at infinity is $\mathbb{R}^{4}$.
	Li's strategy is to build an ansatz on a model singular $\mathbb{T}^{2}$-bundle near infinity and then deform it into a genuine Calabi--Yau metric by means of the Tian--Yau--Hein package.
	Compared with complex dimension two, where the natural structure is a singular $\mathbb{T}^{2}$-bundle induced by the diagonal $\mathbb{T}^{2}$-action and the discriminant locus is a single point, in complex dimension three the discriminant locus consists of three rays in the base space intersecting at the origin, hence is non-compact.
	The metric transverse to each ray is modelled on a fibration by Taub--NUT metrics of complex dimension two.
	Inspired by \cite{li2023syz}, this type of construction was further
	explored in \cite{ma2026taubnut} in the setting of general
	$\mathbb{C}^{n}$:  the geodesic balls have volume growth $r^{n+1}$, the tangent cone at infinity is $\mathbb{R}^{n+1}$, and the metric transverse to the $(n-k)$-dimensional discriminant locus is modelled on a fibration by Taub--NUT metrics of complex dimension $k$.
	
	A natural question is whether general ALF-$A_k$ and ALF-$D_k$ metrics admit natural generalizations as the complex dimension increases.
	Following the geometric features of complex dimension two, in dimension $n$ such generalizations should have the same volume growth $r^{n+1}$ as the Taub--NUT-type generalizations in \cite{li2023syz,ma2026taubnut}, and their tangent cones at infinity should be $\mathbb{R}^{n+1}/\Gamma$ for some finite discrete group $\Gamma$.
	Moreover, away from a codimension-two set, these generalizations should be locally asymptotic to the flat metric on $\mathbb{R}^{n+1}\times\mathbb{T}^{n-1}$, and along this codimension-two set they should be modelled on fibrations by ALF-$A_k$ or ALF-$D_k$ metrics.
	
	The main purpose of this paper is to give natural generalizations of the ALF-$A_k$ and ALF-$D_k$ metrics in complex dimension three, which are, in particular, complete non-compact Calabi--Yau metrics.
	These metrics have volume growth $r^{4}$, bounded curvature, and tangent cone at infinity $\mathbb{R}^{4}/\Gamma$ with $\Gamma$ trivial or $\Gamma=S_3$, where $S_3$ denotes the symmetric group of degree three, which is non-abelian.
	Note that in the $D_k$ case our generalization is restricted to $k\ge2$, since the complex structure ultimately comes from the crepant resolution, and hence no analogue of the Atiyah--Hitchin metric \cite{atiyah1988geometry} is obtained.
	\subsection{Statement of the Main Results}
	We now describe the geometric framework of this article and state the main results.
	In complex dimension two, a metric of type $D_k$ is obtained from a metric of type $A_k$ by passing to the crepant resolution of the quotient by an involution.
	The natural analogue of this construction in complex dimension three is expected to be a metric of type $D_k$ on the crepant resolution of the quotient of a metric of type $A_k$ by a holomorphic $S_3$-action, which requires the monopoles of the $A_k$ space to be distributed with $S_3$-symmetry.
	The main theorem will be established for the case where the tangent cone at infinity is $\mathbb{R}^{4}/S_3$, and the remaining cases will be obtained as corollaries of the intermediate construction.
	
	We begin by defining the following algebraic variety:
	\begin{equation}\label{eq:defofaff}
		\Aff = \bigl\{(z_0,z_1,z_2,\eta)\in\mathbb{C}^{4}\ \big|\ z_0z_1z_2 = \AffP(\eta)\bigr\},
		\qquad
		\AffP(\eta)=\eta^{k_0}\prod_{i=1}^{n}(\eta^{2}-\eta_i^{2})^{k_i},
	\end{equation}
	where $\eta_i\in\mathbb{C}^*$ have pairwise distinct squares and $k_i\in\mathbb{Z}_{\geq0}$. The symmetric distribution of the $\eta_i$ serves to produce the $S_3$-symmetry needed later; this is the analogue of \eqref{eq:twodimensionspace}, where the $\eta_{i}$ are also symmetrically distributed when $\mathbb{Z}_2$-symmetry is required.
	
	Near each $\eta_i$, the variety $\Aff$ is locally biholomorphic to the toric model $z_0z_1z_2=\eta^{k_i}$, so $\Aff$ is singular around $\eta_i$ whenever $k_i\ge2$.
	Being a hypersurface in $\mathbb{C}^4$, $\Aff$ is Gorenstein with trivial canonical bundle.
	In Section~\ref{sec:top_T2_S3} we explicitly construct a crepant resolution $\mathcal N$ of $\Aff$, and realize $\mathcal N$ as a singular $\mathbb{T}^2$-bundle over the base $\mathbb{R}^{3}_{\mu}\times\mathbb{C}_{\eta}$; the $\mathbb{T}^2$-structure comes from the $\mathbb{T}^2$-action on $\Aff$ given by
	\begin{equation*}
		(\theta_{1},\theta_{2})\cdot(z_{0},z_{1},z_{2},\eta)
		=\bigl(e^{-\sqrt{-1}(\theta_{1}+\theta_{2})}z_{0},\,
		e^{\sqrt{-1}\theta_{1}}z_{1},\,e^{\sqrt{-1}\theta_{2}}z_{2},\,\eta\bigr).
	\end{equation*}
	In \S\ref{subsec:global_T2_S3} we describe the discriminant locus $\mathfrak D$ of $\mathcal N$ in detail: it is stratified with respect to $\eta$, and in each plane $\eta=\eta_i$ the part of $\mathfrak D$ consists of finitely many line segments and $3k_{i}$ rays, hence is non-compact; the bounded segments piece together to form a hexagonal grid with $S_3$-symmetry, see Figure~\ref{fig:discriminant_locus_k1to6}. 
	This is the reason why we call the metrics constructed in this article of honeycomb type. 
	
	The key observation is that, although $\Aff$ is not toric in general, it is locally biholomorphic near each $\eta_i$ to a toric model, so a resolution of $\Aff$ can be obtained by gluing, and the $\mathbb{T}^2$-action above descends naturally to the resolution $\mathcal N$.
	The language of toric geometry allows us to describe the $\mathbb{T}^2$-bundle structure of $\mathcal N$ explicitly, and to read off its Chern class information.
	
	We can therefore define an $S_3$-action on $\mathcal N$ explicitly, with generators $\tau,\sigma$ satisfying the $S_3$-relations $\tau^3=\sigma^2=\mathrm{id}$ and $\sigma\tau\sigma=\tau^2$.
	Restricted to the base, the action is given by
	\begin{equation*}
		\tau_B(\mu_1,\mu_2,\eta)=(-\mu_2,\ \mu_1-\mu_2,\ \eta),
		\qquad
		\sigma_B(\mu_1,\mu_2,\eta)=(\mu_2,\ \mu_1,\ -\eta);
	\end{equation*}
	Proposition~\ref{prop:S3_fiber_action} then lifts it to $\mathcal N$.
	Note that this $S_3$-action depends only on the topology of $\mathcal N$.
	In Section~\ref{sec:GH_ansatz} we use the generalized Gibbons--Hawking ansatz to construct a new integrable complex structure on $\mathcal N$, with respect to which the $S_3$-action is holomorphic; we further prove that $\mathcal N$ endowed with this new complex structure is biholomorphic to $\mathcal N$ endowed with the complex structure inherited from the crepant resolution of $\Aff$.
	Consequently, we may regard the $S_3$-action above as a holomorphic action on $\mathcal N$; moreover, the $S_3$-action is Gorenstein on $\mathcal N$.

	We emphasize that the relations among the multiplicities $k_i$ in \eqref{eq:defofaff} affect both the topology of $\mathcal Y$ and the asymptotic behaviour of the metrics constructed below.
	Let
	\[
	\mathK:=k_0+2\sum_{i=1}^n k_i.
	\]
	In $\mathcal N$, the fixed point set of $\tau$ is a branched triple cover $\Sigma$ of $\mathbb{C}_{\eta}$, having one end when $3\nmid\mathK$ and three ends when $3\mid\mathK$; $\tau$ has transversal $A_2$ singularities along $\Sigma$.
	The fixed point set of $\sigma$ is $\Pi\subset\{\eta=0\}$, which is biholomorphic to a single $\mathbb{C}^{*}$ when $k_0=0$, and to a disjoint union of finitely many copies of $\mathbb{P}^{1}$ and $\mathbb{C}$ when $k_0\ge1$; $\sigma$ has transversal $A_1$ singularities along $\Pi$.
	The fixed point sets of the other two order-two elements $\tau^{j}\sigma$ are precisely the $\tau$-rotates of $\Pi$.
	Since $S_3$ has the solvable series
	\begin{equation}\label{eq:zhenghelie}
		\{e\} \trianglelefteq \langle \tau \rangle
		\trianglelefteq \langle \sigma,\tau \rangle = S_3,
		\qquad
		\langle \tau \rangle = \{e,\tau,\tau^2\},
	\end{equation}
	our strategy is to take the crepant resolution of $\mathcal N/\langle\tau\rangle$, denoted $\widehat{\mathcal N/\langle\tau\rangle}$, lift $\sigma$ to $\hat{\sigma}$ on it, and then take the crepant resolution of $\widehat{\mathcal N/\langle\tau\rangle}/\langle\hat\sigma\rangle$, obtaining the space $\mathcal Y$ on which the final metric lives.
	Since each step is a crepant resolution, $\mathcal Y$ carries a nonvanishing holomorphic volume form $\Omega_{\mathcal Y}$ induced from $\Aff$.
	The main result of this article is the following.
	
	\begin{theorem}\label{thm:main}
		There exists a family of complete Calabi--Yau metrics $\omega_{CY}$ on $\mathcal Y$ satisfying
		\begin{equation*}
			\omega_{CY}^{3}=\frac{3\sqrt{-1}}{4}\,\OmegaY\wedge \barOmegaY.
		\end{equation*}
		These metrics have bounded curvature, volume growth $r^{4}$. Their tangent cone at infinity is $\mathbb{R}^{4}/S_{3}$.
	\end{theorem}
	
	We briefly describe the asymptotic behaviour of these metrics.
	Let $\widehat{\Sigma}$ and $\widehat{\Pi}$ be the lifts of the fixed point sets of $\tau$ and $\sigma$ to $\mathcal Y$, respectively.
	Up to a triple cover of $\widehat{\Sigma}$, along $\widehat{\Sigma}$ the metric $\omega_{CY}$ is modelled on an ALG fibration over flat $\mathbb{C}$, where the ALG metric lives on the crepant resolution of $(\mathbb{R}^{2}\times\mathbb{T}^{2})/\mathbb{Z}_{3}$.
	Along the end in the northeast direction of $\widehat{\Pi}$, $\omega_{CY}$ is modelled on an ALF-$D_{2}$ fibration over flat $\mathbb{R}\times\mathbb{S}^{1}$.
	When $k_0$ is even, along the end in the southwest direction of $\widehat{\Pi}$, $\omega_{CY}$ is modelled on an ALF-$D_{2+\mathK/2}$ fibration over flat $\mathbb{R}\times\mathbb{S}^{1}$.
	When $k_0$ is odd, the end in the southwest direction of $\widehat{\Pi}$ is cut off by the part of the discriminant locus $\mathfrak D$ lying in $\{\eta=0\}$, and $\omega_{CY}$ is then modelled on an ALF-$A_{\mathK-1}$ fibration over flat $\mathbb{R}\times\mathbb{S}^{1}$.
	
	Theorem~\ref{thm:main} can be regarded as a natural generalization of the classical ALF-$D_k$ metrics ($k\ge2$) to complex dimension three.
	The construction of $\omega_{CY}$ consists essentially of three crepant resolutions from $\Aff$ to $\mathcal Y$: the first one yields $\mathcal N$, and the latter two are induced by the solvable series \eqref{eq:zhenghelie}.
	In fact, at each step we obtain a smooth K\"ahler metric; if one stops at some intermediate resolution, or resolves $\langle\sigma\rangle$ directly on $\mathcal N$ to obtain $\widehat{\mathcal N/\langle\sigma\rangle}$, the method of this article also yields complete non-compact Calabi--Yau metrics on these spaces.
	Note that when the resolution of $\langle\sigma\rangle$ is not involved, the $\eta_{i}$ in \eqref{eq:defofaff} are no longer required to be symmetrically distributed, which is analogous to the complex dimension two ALF-$A_k$ case \eqref{eq:twodimensionspace}.
	We summarize this in the following corollary.
	
	\begin{corollary}\label{coro:main}
		Each of $\mathcal N$, $\widehat{\mathcal N/\langle\tau\rangle}$, and $\widehat{\mathcal N/\langle\sigma\rangle}$ admits a complete Calabi--Yau metric with bounded curvature, volume growth $r^{4}$, and tangent cone at infinity $\mathbb{R}^{4}$, $\mathbb{R}^{4}/\mathbb{Z}_{3}$, and $\mathbb{R}^{4}/\mathbb{Z}_{2}$, respectively.
	\end{corollary}
	
	As for the asymptotic behaviour of these metrics, the Calabi--Yau metric on $\mathcal N$ is modelled along the discriminant locus on ALF-$A_{\mathK-1}$ metrics over flat $\mathbb{R}\times\mathbb{S}^{1}$; this class of metrics can be regarded as the natural generalization of the complex dimension two ALF-$A_k$ metrics to complex dimension three.
	The metric on $\widehat{\mathcal N/\langle\tau\rangle}$ additionally carries an ALG fibration along the $\widehat{\Sigma}$ arising from the resolution of the $\tau$-action, as in Theorem~\ref{thm:main}.
	The metric on $\widehat{\mathcal N/\langle\sigma\rangle}$ keeps the modelled fibration structures along $\widehat{\Pi}$ as in Theorem~\ref{thm:main}, and additionally carries ALF-$A_{\mathK-1}$ fibration structures induced by the extra discriminant locus arising from the omitted $\tau$-step.
	In the generic region of these spaces, these metrics are locally asymptotic to the flat metric on $\mathbb{R}^{4}\times\mathbb{T}^{2}$.
	
	Moreover, since all the non-compact Calabi--Yau threefolds above arise from the algebraic variety $\Aff$, they all admit natural projective compactifications.
	The step-by-step crepant resolution method of this article is, in essence, the same as that of Roan \cite{Roan1996Minimal}.
	In fact, \cite{Roan1996Minimal} gives a complete solution of crepant resolutions of three-dimensional Gorenstein quotient singularities; it follows from that work that after resolving the abelian part of the quotient group, which in our situation corresponds to the resolution of $\Aff$, what remains is in general an action of $\mathbb{Z}_2$, $\mathbb{Z}_3$, or $S_3$.
	This also explains why the $S_3$-symmetry in this article is canonical.
	
	In particular, if $n=0$ and $k_0=1$ in \eqref{eq:defofaff}, then $\Aff$ becomes $\{z_0z_1z_2=\eta\}\cong\mathbb{C}^3$, and the Calabi--Yau metric on $\mathcal N$ constructed in this article corresponds to the Taub--NUT-type metric in complex dimension three of \cite{li2023syz}.
	In this case the generators $\tau$ and $\sigma$ can be written explicitly:
	\[
	\tau_{\mathbb{C}^{3}}\colon(z_0,z_1,z_2)\longmapsto(z_2,z_0,z_1),
	\qquad
	\sigma_{\mathbb{C}^{3}}\colon(z_0,z_1,z_2)\longmapsto(-z_0,-z_2,-z_1).
	\]
	The metric on $\mathcal Y$ in Theorem~\ref{thm:main} then corresponds to a metric on the crepant resolution of $\mathbb{C}^3/S_3$.
	Note that even in this case the metric constructed in this article is completely different from those constructed by Joyce \cite{Joyce2000Compact}; this can already be seen from the volume growth, since the metric we construct does not have maximal volume growth.

	In addition, we point out an interesting phenomenon.
	In the construction of ALF-$D_k$ in complex dimension two one has to quotient by $\mathbb{Z}_2$, so in general one cannot place Taub--NUT monopoles at the origin; Theorem~\ref{thm:main}, by contrast, shows that in complex dimension three, when $S_3$-symmetry is imposed, one can in fact place a Taub--NUT-type metric at $\eta=0$.
	As can be seen from Proposition~\ref{prop:vertex_S3_normal_form}, the reason is essentially that the complex dimension two action $(z_1,z_2)\mapsto(-z_2,-z_1)$ is a pseudo-reflection and hence not Gorenstein, whereas the complex dimension three action $(z_0,z_1,z_2)\mapsto(-z_0,-z_2,-z_1)$ is Gorenstein, which permits a transversal $A_1$ singularity along the fixed point set.
	
	\subsection{Outline of this Paper}
	
	We first summarize the main difficulties of the construction.
	In the complex dimension two construction of \cite{biquard2011kummer}, the fixed point set of the involution consists of isolated points, and the desingularization is achieved by a Kummer-type gluing at these points.
	In the present article the fixed loci of $\tau$ and $\sigma$ have the special topology described above: they are complex curves rather than points, so the gluing that produces a smooth metric on the resolution is a surgery along entire curves, and it has to be compatible with the singular $\mathbb{T}^{2}$-structure of $\mathcal N$.
	Moreover, these curves are unbounded, and after the gluing the volume-form error does not decay along their ends; each resolution step therefore has to be followed by a fibrewise Monge--Amp\`ere correction along the ends before the next step can start, and it is at this stage that the ALG and ALF model fibrations described after Theorem~\ref{thm:main} enter the construction.
	Finally, at the last Monge--Amp\`ere stage the volume error of the background metric decays too slowly for Hein's existence package \cite{hein2010gravitational}: that package requires the error to decay faster than quadratically, while ours decays at most quadratically, and only linearly along the tails of the fixed loci and the discriminant locus.
	Li in \cite{li2023syz} also encountered a similar problem of insufficient volume-form decay; our new difficulty here is that the crepant resolution destroys the $\mathbb{T}^{2}$-symmetry, so the estimates can no longer be pushed down directly to the base.
	
	\setlength{\parskip}{0pt plus 1pt}
	This paper is organized as follows.
	
	In Section~\ref{sec:Preliminaries} we collects the preliminary material.
	Subsection~\ref{subsec:gh-ansatz} recalls the generalized Gibbons--Hawking ansatz following~\cite{zharkov2004limiting}, and derives the linear correction system which produces closed $(1,0)$-forms out of the GH coefficients.
	Subsection~\ref{subsec:three-center-EH} studies the symmetric three-centre ALE-$A_{2}$ model, which serves as the transverse local model in the resolution of the $\tau$-quotient.
	Subsection~\ref{subsec:hein-analysis} recalls the analytic framework of Hein~\cite{hein2010gravitational} for complete non-compact K\"ahler manifolds, in the form in which it is applied in this article.
	
	In Section~\ref{sec:top_T2_S3}, we constructs the topological skeleton of the article.
	Subsection~\ref{subsec:discriminant_locus_Gammak} describes the local toric model $\Aff_k$, its grid crepant resolution, and the discriminant locus $\mathfrak D_{k}$ together with its degeneration data; the balancing condition of Proposition~\ref{lem:balance_condition} is the combinatorial form in which the first Chern class of the $\mathbb{T}^{2}$-bundle is computed.
	Subsection~\ref{subsec:global_T2_S3} assembles the local models into the global singular $\mathbb{T}^{2}$-bundle $\mathcal N$ and defines the $S_{3}$-action on it.
	
	In Section~\ref{sec:GH_ansatz}, we produces an $S_{3}$-invariant smooth K\"ahler structure on $\mathcal N$. Subsection~\ref{subsec:linearized_GH_general_k} constructs the GH coefficients by linear superposition of the ray potentials along the discriminant locus and averages the connection to an $S_{3}$-covariant one, producing the GH structure of Proposition~\ref{prop:N_GH_structure}; the Calabi--Yau condition holds only at the linearized level, and the resulting volume-form error is the one to be corrected in the subsequent sections. Subsection~\ref{subsec:GH_holomorphic_vertex_equivariant_smoothing} extends the GH complex structure and the holomorphic volume form across the discriminant locus, and identifies the resulting complex manifold with the grid crepant resolution of $\Aff$ in Theorem~\ref{thm:GH_global_isomorphism}. Subsection~\ref{subsec:equivariant_smoothing} smooths the K\"ahler metric at the nodes of $\mathfrak D$ by an equivariant local surgery, yielding the smooth $S_{3}$-invariant K\"ahler metric of Proposition~\ref{prop:final_GH_structure}.
	
	In Section~\ref{sec:tau-resolution-general}, we carries out the resolution of the $\tau$-quotient and the first metric surgery.
	Subsection~\ref{subsec:Sigma-geometry-general} describes the geometry of the fixed locus $\Sigma$ and constructs a uniform tubular neighbourhood with holomorphic eigen-coordinates, in terms of which the crepant resolution of the quotient tube is identified with a product model in Proposition~\ref{prop:hol-resol-id}.
	Subsection~\ref{subsec:ALE-gluing-general} glues the symmetric three-centre ALE-$A_{2}$ metric along $\Sigma$ and produces a smooth $\hat\sigma$-invariant K\"ahler metric on the resolution $\widehat{\mathcal N/\langle\tau\rangle}$.
	Subsection~\ref{subsec:asymptotic-MA-general} corrects the volume-form error along the tail of $\Sigma$.
	We first construct a model geometry on the tail of $\mathcal N$ itself using a constant-coefficient Gibbons--Hawking structure; the twisting of this structure by the $S_3$-action is then removed by a gauge transformation on the triple cover of the tail annulus, producing the split model.
	On the resolved model fibre we solve the fibrewise Monge--Amp\`ere equation by Hein's method.
	The splitting makes the solution constant along the base, and transporting it back to the model side gives the genuine Calabi--Yau correction of the glued model metric.
	We finally transplant it to the cone region of the resolution and verify the positivity of the resulting metric.
	
	In Section~\ref{sec:sigma-resolution-general}, we performs the analogous construction for the lifted involution $\hat\sigma$, completing the resolution of the $S_{3}$-quotient of $\mathcal N$.
	Subsection~\ref{subsec:Fix-sigma-geometry-general} describes the fixed curve $\widehat\Pi$ component by component, constructs the eigen-coordinate systems adapted to the two ends and to the fibre over the origin, and glues the Eguchi--Hanson metric along $\widehat\Pi$; the resolution of the $\hat\sigma$-quotient is summarized in Proposition~\ref{prop:sigma-resolution-summary}.
	Subsections~\ref{subsec:northeast-volume-error} and~\ref{subsec:southwest-volume-error} correct the volume-form error along the northeast and southwest tails of $\widehat\Pi$, and the fibrewise Monge--Amp\`ere corrections on the corresponding conical regions assemble into the background K\"ahler metric on $\mathcal Y$.
	
	In Section~\ref{sec:MA-correction}, we carries out the global Monge--Amp\`ere correction, from which Theorem~\ref{thm:main} and Corollary~\ref{coro:main} follow.
	Subsection~\ref{subsec:weighted-spaces-Y} divides $\mathcal Y$ into regions modelled on the various Calabi--Yau geometries, introduces the global weight functions and the weighted H\"older spaces, and records the critical weighted size of the volume error.
	Subsection~\ref{subsec:Hein-inputs-Y} states Hein's package in the non-parabolic case and verifies its geometric inputs; Proposition~\ref{prop:weighted-sobolev-Y} provides the weighted Sobolev inequality.
	Subsection~\ref{subsec:parametrix-Y} constructs a parametrix for the Laplacian by approximating the Green kernel region by region, solves the Poisson equation in the weighted spaces, and runs a two-step Poisson iteration which pre-improves the decay of the volume error until the Monge--Amp\`ere branch of Hein's package applies.
	The most important estimates of this section are the Hessian estimates in Lemma~\ref{lem:far-fourier-Y}, obtained via Fourier expansion.

	
	\subsection*{Acknowledgments}
	The author thanks his advisor, Professor Gang Tian, for his guidance and for suggesting the investigation of metric problems in K\"ahler geometry that motivated the present work.
	
	\subsection*{Declaration of AI use}
	The main idea and the outline of the proof are due to the author. 
	A large language model (LLM) was used to polish the language of the manuscript and to translate parts of the manuscript from Chinese into English. The author also used an LLM to improve the typesetting of the formulas; in addition, Figures~\ref{fig:triangulation_k4} and \ref{fig:discriminant_locus_k1to6} were produced by an LLM following the author's instructions.
	The author takes full responsibility for the contents of this paper.
	
	\section{Preliminaries}\label{sec:Preliminaries}
	
	\subsection{The generalized Gibbons--Hawking ansatz}\label{subsec:gh-ansatz}
	
	The generalized Gibbons--Hawking ansatz was introduced in \cite{gibbons1978gravitational} to construct circle-invariant gravitational instantons. Pedersen--Poon reformulated the four-dimensional Gibbons--Hawking monopole equation as a moment map condition for a tri-Hamiltonian circle action \cite{pedersen1991hamiltonian}. In a companion work, they extended the ansatz to arbitrary dimension $4n$, constructing toric hyper-K\"ahler metrics with torus fibres governed by generalized Abelian monopole equations \cite{pedersen1988hyper}. Zharkov subsequently placed this construction in the framework of local Calabi--Yau geometry, interpreting it as a semi-flat SYZ model and studying its large complex structure limit \cite{zharkov2004limiting}.
	
	We follow the notation of \cite{zharkov2004limiting}, whose Theorem~2.1 gives a more general version of the generalized Gibbons--Hawking ansatz; we recall only the special case needed here. Let $M$ be a K\"ahler manifold of complex dimension $N+1$, equipped with a nowhere vanishing holomorphic volume form and a holomorphic, isometric, free $T^N$-action. The \emph{generalized Gibbons--Hawking ansatz} expresses the K\"ahler and Calabi--Yau conditions in terms of the $N$ moment map coordinates and the holomorphic coordinate on the K\"ahler quotient.
	
	Let $\mathfrak{t}^N$ be the Lie algebra of $T^N$, and let $\mathfrak{t}^N_{\mathbb{Z}}\subset\mathfrak{t}^N$ be its integral lattice. A basis of $\mathfrak{t}^N_{\mathbb{Z}}$ determines linear coordinates $\mu_i$ on $(\mathfrak{t}^N)^*\simeq\mathbb{R}^N$. Let $\eta$ be the standard complex coordinate on $\mathbb{C}$, and consider a principal $T^N$-bundle $\pi\colon M\to\mathcal{B}^0$ over an open subset $\mathcal{B}^0\subset(\mathfrak{t}^N)^*\times\mathbb{C}$, with first Chern class $c_1\in H^2(\mathcal{B}^0,\mathfrak{t}^N_{\mathbb{Z}})$. The bundle $M$ will later be partially compactified to a singular $T^N$-bundle. Throughout this subsection, we use the Einstein summation convention.

	\begin{theorem}\label{thm:gh-ansatz}
		Let $(V_{ij})$ be a smooth, symmetric, positive-definite matrix-valued function, and let $W$ be a smooth positive function on $\mathcal{B}^0$. Suppose that they are locally given by a real-valued potential $\Phi$:
		\begin{equation}\label{eq:gh-potential}
			V_{ij}=\frac{\partial^{2}\Phi}{\partial\mu_{i}\partial\mu_{j}},
			\qquad
			W=-4\frac{\partial^{2}\Phi}{\partial\eta\partial\bar\eta},
			\qquad 1\leq i,j\leq N.
		\end{equation}
		Then the $\mathfrak{t}^N$-valued real $2$-form $\curvatureF=(\curvatureF_1,\dots,\curvatureF_N)$ with components
		\begin{equation}\label{eq:gh-curvature}
			\curvatureF_j=\sqrt{-1}\left(
			\frac12\frac{\partial W}{\partial\mu_j}\,\mathrm{d}\eta\wedge\mathrm{d}\bar\eta
			+\frac{\partial V_{ij}}{\partial\eta}\,\mathrm{d}\mu_i\wedge\mathrm{d}\eta
			-\frac{\partial V_{ij}}{\partial\bar\eta}\,\mathrm{d}\mu_i\wedge\mathrm{d}\bar\eta
			\right)
		\end{equation}
		is closed. If, moreover, $(2\pi)^{-1}\curvatureF$ represents $c_1\in H^2(\mathcal{B}^0,\mathfrak{t}^N_{\mathbb{Z}})$, then there is a connection $\vartheta$ on $M\to\mathcal{B}^0$ with $\mathrm{d}\vartheta_j=\curvatureF_j$ such that $M$ carries the K\"ahler metric and K\"ahler form
		\begin{equation}\label{eq:gh-metric}
			g=(V^{-1})_{ij}\,\zeta_i\otimes\bar\zeta_j
			+W\,\mathrm{d}\eta\otimes\mathrm{d}\bar\eta,
			\qquad
			\omega=\mathrm{d}\mu_j\wedge\vartheta_j
			+\frac{\sqrt{-1}}2W\,\mathrm{d}\eta\wedge\mathrm{d}\bar\eta,
		\end{equation}
		where $\zeta_j=V_{ij}\,\mathrm{d}\mu_i+\sqrt{-1}\,\vartheta_j$ and $\mathrm{d}\eta$ form a basis of $(1,0)$-forms and define an integrable complex structure. Furthermore,
		\begin{equation}\label{eq:gh-volume}
			\Omega=\bigwedge_{j=1}^{N}(-\sqrt{-1}\,\zeta_j)\wedge\mathrm{d}\eta
		\end{equation}
		is a nowhere vanishing holomorphic volume form, and the Calabi--Yau condition
		\[
		\omega^{N+1}=\frac{(N+1)!}{2^{N+1}}(\sqrt{-1})^{(N+1)^2}\,
		\Omega\wedge\overline{\Omega}
		\]
		is equivalent to
		\begin{equation}\label{eq:gh-cy}
			\det(V_{ij})=W.
		\end{equation}
	\end{theorem}
	
	\begin{proof}
		Differentiating \eqref{eq:gh-curvature} gives
		\begin{equation}\label{eq:gh-dF}
			\mathrm{d}\curvatureF_j=\frac{\sqrt{-1}}2\left(
			\frac{\partial^2W}{\partial\mu_i\partial\mu_j}
			+4\frac{\partial^2V_{ij}}{\partial\eta\partial\bar\eta}
			\right)\mathrm{d}\mu_i\wedge\mathrm{d}\eta\wedge\mathrm{d}\bar\eta .
		\end{equation}
		The terms involving $\mathrm{d}\mu_i\wedge\mathrm{d}\mu_k$ cancel by the first equation in \eqref{eq:gh-integrability}; hence $\curvatureF$ is closed precisely when the integrability conditions hold. The Chern class hypothesis then yields a connection $\vartheta$ with $\mathrm{d}\vartheta_j=\curvatureF_j$. Choosing local angular coordinates $\theta_j$ on the torus fibres, we may write the connection forms, modulo exact forms on $\mathcal{B}^0$, as
		\begin{equation}\label{eq:gh-connection}
			\vartheta_j=\mathrm{d}\theta_j+\sqrt{-1}
			\left(A_j\,\mathrm{d}\eta-\bar A_j\,\mathrm{d}\bar\eta\right),
			\qquad
			A_j:=\frac{\partial^2\Phi}{\partial\mu_j\partial\eta}.
		\end{equation}
		A direct calculation gives $\mathrm{d}\vartheta_j=\curvatureF_j$. Gauge-equivalent choices of the connection determine the same structure on $M$ up to holomorphic isometry.
		
		The complex structure is integrable because the differential ideal generated by the $(1,0)$-forms is closed. Indeed, \eqref{eq:gh-curvature}, \eqref{eq:gh-connection}, and the symmetry of $\partial V_{ij}/\partial\mu_k$ in all indices give
		\begin{equation}\label{eq:gh-holomorphic}
			\mathrm{d}\zeta_j=\left(
			\frac12\frac{\partial W}{\partial\mu_j}\,\mathrm{d}\bar\eta
			-2\frac{\partial V_{ij}}{\partial\eta}\,\mathrm{d}\mu_i
			\right)\wedge\mathrm{d}\eta .
		\end{equation}
		Similarly, \eqref{eq:gh-curvature} and \eqref{eq:gh-integrability} imply $\mathrm{d}\omega=0$. Finally, the asserted Calabi--Yau equivalence follows from
		\[
		\omega^{N+1}=\frac{W}{\det(V_{ij})}\,
		\frac{(N+1)!}{2^{N+1}}(\sqrt{-1})^{(N+1)^2}\,
		\Omega\wedge\overline{\Omega}.
		\qedhere
		\]
	\end{proof}
	
	The local existence of the potential is described by the following lemma.
	\begin{lemma}\label{lem:gh-potential}
		The system \eqref{eq:gh-potential} admits a local real-valued solution $\Phi$ if and only if $(V_{ij},W)$ satisfies the \emph{integrability conditions}
		\begin{equation}\label{eq:gh-integrability}
			\frac{\partial V_{ij}}{\partial\mu_k}
			=\frac{\partial V_{ik}}{\partial\mu_j},
			\qquad
			\frac{\partial^2W}{\partial\mu_i\partial\mu_j}
			+4\frac{\partial^2V_{ij}}{\partial\eta\partial\bar\eta}=0.
		\end{equation}
		In this case, $\Phi$ is unique up to
		\begin{equation}\label{eq:gh-potential-freedom}
			\Phi\longmapsto\Phi+\operatorname{Re}\bigl(a_j(\eta)\mu_j+b(\eta)\bigr),
		\end{equation}
		where $a_j$ and $b$ are local holomorphic functions of $\eta$.
	\end{lemma}
	
	\begin{proof}
		Necessity follows from equality of mixed partial derivatives. Conversely, the first condition in \eqref{eq:gh-integrability} locally gives a smooth function $P$ satisfying $P_{\mu_i\mu_j}=V_{ij}$. The second condition then yields
		\[
		\left(P_{\eta\bar\eta}+\frac W4\right)_{\mu_i\mu_j}=0,
		\]
		so $P_{\eta\bar\eta}+W/4$ is affine in $\mu$. Solving local Poisson equations in $\eta$ for its coefficients, we may subtract from $P$ a function affine in $\mu$ to make this expression vanish. The resulting function $\Phi$ solves \eqref{eq:gh-potential}.
		
		The difference $Q$ of two solutions satisfies $Q_{\mu_i\mu_j}=0$ and $Q_{\eta\bar\eta}=0$. Thus $Q$ is affine in $\mu$, with coefficients harmonic in $\eta$. Locally, these coefficients are real parts of holomorphic functions, which gives \eqref{eq:gh-potential-freedom}.
	\end{proof}
	
	For later use, we make the K\"ahler potential underlying Theorem~\ref{thm:gh-ansatz} explicit.
	\begin{lemma}[The Legendre dual potential]\label{lem:gh-legendre}
		Let $\Phi$ be a local potential as in \eqref{eq:gh-potential}, and work in the gauge \eqref{eq:gh-connection}. With the convention $dd^c=2\sqrt{-1}\,\partial\bar\partial$ of this paper, where $d^c=\sqrt{-1}\,(\bar\partial-\partial)$, define
		\begin{equation}\label{eq:GH-legendre1}
			\phi:=\mu_j\frac{\partial\Phi}{\partial\mu_j}-\Phi .
		\end{equation}
		Then $\phi$ is a $T^N$-invariant local K\"ahler potential on $M$:
		\begin{equation}\label{eq:gh-kahler-potential}
			dd^c\phi=\omega .
		\end{equation}
		Under the ambiguity \eqref{eq:gh-potential-freedom}, one has $\phi\mapsto\phi-\operatorname{Re}b(\eta)$, a harmonic function of $\eta$ alone; in particular, the K\"ahler form is unchanged.
	\end{lemma}
	
	\begin{proof}
		Subscripts will denote partial derivatives of $\Phi$. Differentiating \eqref{eq:GH-legendre1} gives
		\begin{equation}\label{eq:gh-dphi}
			\mathrm{d}\phi
			=\mu_jV_{jk}\,\mathrm{d}\mu_k
			+B\,\mathrm{d}\eta+\bar B\,\mathrm{d}\bar\eta,
			\qquad
			B:=\mu_jA_j-\Phi_\eta .
		\end{equation}
		Since $d^c=-J\circ d$, and since
		\[
		J\mathrm{d}\mu_i=-(V^{-1})_{ij}\vartheta_j,
		\]
		while $\mathrm{d}\eta$ and $\mathrm{d}\bar\eta$ have types $(1,0)$ and $(0,1)$, respectively, we obtain
		\begin{equation}\label{eq:gh-dcphi}
			d^c\phi=\mu_j\vartheta_j
			+\sqrt{-1}\left(\bar B\,\mathrm{d}\bar\eta-B\,\mathrm{d}\eta\right).
		\end{equation}
		Consequently,
		\[
		dd^c\phi=\mathrm{d}\mu_j\wedge\vartheta_j+\mu_j\curvatureF_j
		+\sqrt{-1}\left(\mathrm{d}\bar B\wedge\mathrm{d}\bar\eta
		-\mathrm{d}B\wedge\mathrm{d}\eta\right).
		\]
		Direct differentiation, using $A_j=\Phi_{\mu_j\eta}$, $W=-4\Phi_{\eta\bar\eta}$, and \eqref{eq:gh-curvature}, gives
		\[
		\mu_j\curvatureF_j+\sqrt{-1}\left(\mathrm{d}\bar B\wedge\mathrm{d}\bar\eta
		-\mathrm{d}B\wedge\mathrm{d}\eta\right)
		=\frac{\sqrt{-1}}2W\,\mathrm{d}\eta\wedge\mathrm{d}\bar\eta ;
		\]
		the terms involving $\mathrm{d}\mu_j$ cancel by the symmetry of $(V_{ij})$. Comparing with \eqref{eq:gh-metric} proves \eqref{eq:gh-kahler-potential}.
		
		Finally, the transformation \eqref{eq:gh-potential-freedom} adds $\operatorname{Re}a_j(\eta)$ to $\Phi_{\mu_j}$ and $\operatorname{Re}(a_j(\eta)\mu_j+b(\eta))$ to $\Phi$. Since the $\mu_j$ are real, $\phi$ changes by $-\operatorname{Re}b(\eta)$.
	\end{proof}
	
	The remaining $(1,0)$-forms $\zeta_j$ are not closed in general. In the applications in the next subsection, it is convenient to construct closed $(1,0)$-forms directly from the GH coefficients. This is governed by the following linear system; its verification is straightforward and is left to the reader.
	
	\begin{lemma}[The correction system]\label{lem:beta_system}
		Let $(V_{ij}, W)$ be GH coefficients satisfying the integrability
		conditions \eqref{eq:gh-integrability} on an open subset of the base.
		Consider the linear system
		\begin{equation}\label{eq:beta_system}
			\left\{
			\begin{aligned}
				\frac{\partial \beta_j}{\partial \mu_i}
				&= 2\,\frac{\partial V_{ij}}{\partial \eta}, &
				\frac{\partial \beta_j}{\partial \bar{\eta}}
				&= -\frac{1}{2}\,\frac{\partial W}{\partial \mu_j},
				&& 1 \leq i, j \leq N, \\[4pt]
				\frac{\partial \beta_0}{\partial \mu_i}
				&= -2\sum_{k=1}^{N} \frac{\partial V_{ik}}{\partial \eta}, &
				\frac{\partial \beta_0}{\partial \bar{\eta}}
				&= \frac{1}{2}\sum_{k=1}^{N} \frac{\partial W}{\partial \mu_k},
			\end{aligned}
			\right.
		\end{equation}
		for unknown functions $\beta_1, \dots, \beta_N, \beta_0$. A direct computation shows that the Frobenius integrability conditions
		of \eqref{eq:beta_system} are precisely \eqref{eq:gh-integrability}.
		Hence local solutions exist, and any two solutions differ by a
		holomorphic function of $\eta$ alone. Moreover, for every such solution,
		the corrected $(1,0)$-forms
		\[
		\widetilde{\zeta}_j
		= \zeta_j + \beta_j\,\mathrm{d}\eta
		\qquad (1 \leq j \leq N),
		\qquad
		\widetilde{\zeta}_0
		= -\sum_{j=1}^{N} \zeta_j + \beta_0\,\mathrm{d}\eta
		\]
		are closed, and hence are holomorphic differentials.
	\end{lemma}
	
	Note that \eqref{eq:beta_system} is linear in the data $(V_{ij},W)$: if $(V_{ij},W)=\sum_s(V_{ij}^{(s)},W^{(s)})$ and $\beta^{(s)}$ solves \eqref{eq:beta_system} for $(V_{ij}^{(s)},W^{(s)})$, then $\beta=\sum_s\beta^{(s)}$ solves it for $(V_{ij},W)$.
	
	In what follows, we abbreviate ``Gibbons--Hawking'' as GH and call $V_{ij}$ and $W$ the \emph{GH coefficients}. The generalized GH ansatz thus asserts that GH coefficients satisfying positivity, the integrability conditions \eqref{eq:gh-integrability}, and the Chern class condition $[(2\pi)^{-1}\curvatureF]=c_1$ determine a GH structure consisting of an integrable complex structure, a holomorphic volume form, and a K\"ahler metric. This structure is Calabi--Yau precisely when \eqref{eq:gh-cy} holds.
	
	\subsection{The symmetric three-centre ALE model}\label{subsec:three-center-EH}
	
	We record the local model used in the gluing of Subsection \ref{subsec:ALE-gluing-general}: the symmetric three-centre ALE model. The ALE-$A_2$ metrics were first constructed in \cite{gibbons1978gravitational}; among them we study the one carrying an extra $\mathbb{Z}_2$-action, and recall its basic properties.
	
	Fix $\aleaclass>0$. On the base
	$\mathbb{R}^3=\mathbb{R}_\mu\times\mathbb{C}_\eta$, take three collinear,
	centrally symmetric centres
	\[
	p_1=(-\aleaclass,0),\qquad p_2=(0,0),\qquad p_3=(\aleaclass,0)
	\]
	on the $\mu$-axis, with Euclidean distances
	\[
	r_1=\sqrt{(\mu+\aleaclass)^2+|\eta|^2},\qquad
	r_2=\sqrt{\mu^2+|\eta|^2},\qquad
	r_3=\sqrt{(\mu-\aleaclass)^2+|\eta|^2}.
	\]
	The total space $X_{A_2}$ is a principal $S^1$-bundle of period $2\pi$
	over $\mathbb{R}^3\setminus\{p_1,p_2,p_3\}$. At each $p_i$ the $S^1$-bundle
	is of Hopf type: the fibre circles contract to a point at the centre, and
	adjoining the three centres completes $X_{A_2}$ into a smooth manifold.
	The reflection
	\[
	(\mu, \eta) \longmapsto (-\mu, \eta)
	\]
	of the base exchanges $p_1$ and $p_3$, and fixes $p_2$. A coordinate cover argument, using the Hopf charts with clutching function $\eta/|\eta|$, gives a conjugate-equivariant involution of $X_{A_2}$ lifting it, which we denote
	\[
	\sigma_{\mathrm{ALE}} \colon (\mu, \eta, \theta) \longmapsto (-\mu, \eta, -\theta),
	\]
	where $\theta$ is the fibre angular coordinate. It is crucial that, unlike this reflection, the involution $(\mu, \eta) \longmapsto (-\mu, -\eta)$ does \emph{not} lift to $X_{A_2}$.

	We now take the GH harmonic function of the configuration to be
	\begin{equation}\label{eq:GH-V-three}
		V = \frac{1}{2r_1} + \frac{1}{2r_2} + \frac{1}{2r_3},
	\end{equation}
	satisfying $\Delta_{\mathbb{R}^{3}}V = 0$ and $\sigma_{\mathrm{ALE}}^{*}V = V$, and the metric is
	\begin{equation}\label{eq:g}
		g_{\mathrm{ALE}} = V\bigl(\mathrm{d}\mu^{2} + |\mathrm{d}\eta|^{2}\bigr) + V^{-1}\vartheta_{\mathrm{ALE}}^{2},
	\end{equation}
	where $\vartheta_{\mathrm{ALE}}$ is a connection $1$-form with curvature
	\begin{equation}\label{eq:F}
		\mathrm{d}\vartheta_{\mathrm{ALE}}=*\,\mathrm{d}V
		=\sqrt{-1}\left(\frac{1}{2}\frac{\partial V}{\partial\mu}\,\mathrm{d}\eta\wedge \mathrm{d}\bar{\eta}
		+\frac{\partial V}{\partial\eta}\,\mathrm{d}\mu\wedge \mathrm{d}\eta
		-\frac{\partial V}{\partial\bar{\eta}}\,\mathrm{d}\mu\wedge \mathrm{d}\bar{\eta}\right).
	\end{equation}
	Since $\sigma_{\mathrm{ALE}}$ reverses the base orientation, by \eqref{eq:F} $\sigma_{\mathrm{ALE}}^{*}(*\mathrm{d}V) = -*\mathrm{d}V$, so $-\sigma_{\mathrm{ALE}}^{*}\vartheta_{\mathrm{ALE}}$ is again a connection with curvature $*\,\mathrm{d}V$; replacing $\vartheta_{\mathrm{ALE}}$ by the average $\frac{1}{2}\bigl(\vartheta_{\mathrm{ALE}} - \sigma_{\mathrm{ALE}}^{*}\vartheta_{\mathrm{ALE}}\bigr)$, we may and do assume
	\begin{equation}\label{eq:sigma-theta}
		\sigma_{\mathrm{ALE}}^{*}\vartheta_{\mathrm{ALE}} = -\vartheta_{\mathrm{ALE}}.
	\end{equation}
	With $\zeta := V\,\mathrm{d}\mu + \sqrt{-1}\,\vartheta_{\mathrm{ALE}}$ and $\mathrm{d}\eta$ spanning the $(1,0)$-forms of the Gibbons--Hawking complex structure, one then has $\sigma_{\mathrm{ALE}}^{*}\zeta = -\zeta$ and $\sigma_{\mathrm{ALE}}^{*}\mathrm{d}\eta = \mathrm{d}\eta$, the involution $\sigma_{\mathrm{ALE}}$ is a holomorphic isometry, with $\sigma_{\mathrm{ALE}}^{*}\omega_{\mathrm{ALE}} = \omega_{\mathrm{ALE}}$ and $\sigma_{\mathrm{ALE}}^{*}\Omega_{\mathrm{ALE}} = -\Omega_{\mathrm{ALE}}$, and it exchanges the two exceptional curves constructed below. This is the case $N = 1$ of Theorem \ref{thm:gh-ansatz}, with $V = W$: the Calabi--Yau condition \eqref{eq:gh-cy} is automatic in one moment variable, so the metric is K\"ahler and Ricci-flat, hence hyperk\"ahler. As a complex manifold $X_{A_2}$ is the crepant resolution of $\mathbb{C}^{2}/\mathbb{Z}_3$, as shown in the charts below. We write $\divisortaua \cup \divisortaub$ for the exceptional divisor, the union of two transverse $\mathbb{P}^{1}$'s.
	
	A K\"ahler potential for the model is furnished by the Legendre duality of Lemma \ref{lem:gh-legendre}. The Gibbons--Hawking potential
	\begin{equation}\label{eq:GH-potential-three}
		\Phi(\mu, \eta)
		:= \frac{1}{2}\sum_{i=1}^{3}
		\Bigl[(\mu - a_i)\log\bigl(\mu - a_i + r_i\bigr) - r_i\Bigr],
		\qquad (a_1, a_2, a_3) = (-\aleaclass, 0, \aleaclass),
	\end{equation}
	satisfies $\Phi_{\mu\mu}=V$ and $\Phi_{\mu\mu}+4\Phi_{\eta\bar\eta}=0$ on $\{\eta\ne0\}$. The part of the ambiguity linear in $\mu$ cancels in the Legendre transform, and the remaining ambiguity is pluriharmonic. With $x$ and $\aleapotential$ defined by
	\begin{equation}\label{eq:GH-legendre-three}
		x := \Phi_\mu
		= \frac{1}{2}\sum_{i=1}^{3}\log\bigl(\mu - a_i + r_i\bigr),
		\qquad
		\aleapotential := \mu x - \Phi,
	\end{equation}
	Lemma~\ref{lem:gh-legendre} gives $\omega_{\mathrm{ALE}}=dd^c\aleapotential$ there. The logarithmic contribution of the middle centre cancels, giving
	\begin{equation}\label{eq:EH-potential-simplified}
		\aleapotential = \frac{\aleaclass}{2}\log\frac{\mu - \aleaclass + r_3}{\mu + \aleaclass + r_1} + \frac{1}{2}\bigl(r_1 + r_2 + r_3\bigr).
	\end{equation}
	
	To study the holomorphic structure, we now define the function
	\begin{equation}\label{eq:varphi}
		\varsigma(\mu, \eta) := \frac{\mu + \aleaclass}{r_1} + \frac{\mu}{r_2} + \frac{\mu - \aleaclass}{r_3},
	\end{equation}
	which is smooth on $\mathbb{R}^{3} \setminus \{p_1, p_2, p_3\}$, odd in $\mu$, and takes the following values on the $\mu$-axis:
	\[
	\varsigma = 3\;(\mu > \aleaclass), \qquad \phantom{-}1\;(0 < \mu < \aleaclass), \qquad -1\;(-\aleaclass < \mu < 0), \qquad -3\;(\mu < -\aleaclass).
	\]
	By \eqref{eq:gh-holomorphic} with $N = 1$, a corrected form $\zeta + \beta\,\mathrm{d}\eta$ is closed precisely when $\partial_\mu\beta = 2\,\partial_\eta V$ and $\partial_{\bar\eta}\beta = -\frac{1}{2}\,\partial_\mu V$. A direct computation using $\partial_\mu\varsigma = |\eta|^{2}\sum_i r_i^{-3}$ shows that
	\begin{equation}\label{eq:beta}
		\beta_2 := \frac{3 - \varsigma}{2\eta},
		\qquad
		\beta_1 := \frac{3}{\eta} - \beta_2 = \frac{3 + \varsigma}{2\eta}
	\end{equation}
	solve this system for $\zeta$ and for $-\zeta$ respectively; note that $\beta_1$ extends smoothly across the ray $\{\eta = 0,\ \mu < -\aleaclass\}$ and $\beta_2$ across $\{\eta = 0,\ \mu > \aleaclass\}$. Hence the $(1,0)$-forms
	\begin{equation}\label{eq:dlogw}
		\mathrm{d}\log w_1 := -\zeta + \beta_1\,\mathrm{d}\eta,
		\qquad
		\mathrm{d}\log w_2 := \zeta + \beta_2\,\mathrm{d}\eta
	\end{equation}
	are closed. On $\{\eta\ne0\}$ the circle bundle is trivial, and the fibre periods are $-2\pi\sqrt{-1}$ and $2\pi\sqrt{-1}$. A second generator may be chosen over a small circle in the $\eta$-plane at fixed $\mu>\aleaclass$, using a section over the disc. The second form extends across that disc and has period zero, while the sum of the two forms is $3\,d\eta/\eta$. Thus all periods are integral multiples of $2\pi\sqrt{-1}$. Exponentiation gives $w_1,w_2$. Taking real parts gives $d\log|w_2|=dx$ and $d\log|w_1|=3\,d\log|\eta|-dx$, so the constants may be chosen to give
	\begin{equation}\label{eq:w1w2}
		w_1 w_2 = \eta^{3},
	\end{equation}
	and, taking modulus,
	\begin{equation}\label{eq:w-moduli}
		|w_1| = |\eta|^{3} e^{-x},
		\qquad
		|w_2| = e^{x}.
	\end{equation}
	Since $\mathrm{d}\log w_1$ extends smoothly across the ray $\{\eta = 0,\ \mu < -\aleaclass\}$ and $\mathrm{d}\log w_2$ across the ray $\{\eta = 0,\ \mu > \aleaclass\}$, with $w_1$, $w_2$ nonvanishing there by \eqref{eq:w-moduli}, the map $(w_1, w_2, \eta)$ identifies the complement of the two segments $[p_1, p_2]$ and $[p_2, p_3]$ with the hypersurface $\{w_1 w_2 = \eta^{3}\} \setminus \{0\} \subset \mathbb{C}^{3}$, the $A_2$ hypersurface embedding of $(\mathbb{C}^{2}/\mathbb{Z}_3) \setminus \{0\}$: the invariant polynomials of the $\mathbb{Z}_3$ action on the covering $\mathbb{C}^2$ are
	\begin{equation}\label{eq:invariant-monomials}
		w_1 = \frac{2\sqrt{2}}{3\sqrt{3}}\,z_1^{3},
		\qquad
		w_2 = \frac{2\sqrt{2}}{3\sqrt{3}}\,z_2^{3},
		\qquad
		\eta = \frac{2}{3}\,z_1 z_2,
	\end{equation}
	the constants being fixed by the normalization \eqref{eq:covering-coords-three} below.
	
	The three resolution charts of $\{w_1w_2=\eta^3\}$ are constructed as follows. Set
	\[
	u_1:=\frac{w_1}{\eta},\qquad u_2:=\frac{w_2}{\eta},\qquad
	v_1:=\frac{\eta}{w_1}=\frac1{u_1},\qquad v_2:=\frac{\eta}{w_2}=\frac1{u_2},
	\]
	so that $u_1u_2=\eta$, $w_1=u_1^{2}u_2$ and $w_2=u_1u_2^{2}$. From \eqref{eq:dlogw},
	\begin{equation}\label{eq:dlogu}
		\mathrm{d}\log u_1=-\zeta+\frac{1+\varsigma}{2\eta}\,\mathrm{d}\eta,\qquad
		\mathrm{d}\log u_2=\zeta+\frac{1-\varsigma}{2\eta}\,\mathrm{d}\eta;
	\end{equation}
	Since $\varsigma = -1$ on the open segment $(-\aleaclass, 0)$ and $\varsigma = 1$ on $(0, \aleaclass)$, the form $\mathrm{d}\log u_1$ extends smoothly across the segment $(-\aleaclass, 0)$, where $u_1$ is nonvanishing, and has a simple pole of residue $1$ along the segment $(0, \aleaclass)$, while $\mathrm{d}\log u_2$ extends across $(0, \aleaclass)$ and has a simple pole of residue $1$ along $(-\aleaclass, 0)$. Together with the extension properties of $\mathrm{d}\log w_1$, $\mathrm{d}\log w_2$ noted above, this gives the three charts:
	\begin{itemize}
		\item the middle chart $U_2$, with coordinates $(u_1, u_2)$, covers a neighbourhood of the exceptional divisor minus two points: $\divisortaua = \{u_2 = 0\}$ lies over $[p_1, p_2]$ and $\divisortaub = \{u_1 = 0\}$ over $[p_2, p_3]$, meeting transversely at the point $\divisortaua \cap \divisortaub$ over $p_2$, where both $u_1$ and $u_2$ vanish;
		\item the left chart $U_1$, with coordinates $(w_1, v_1)$, glued to $U_2$ by $(w_1, v_1) = (u_1^{2}u_2, u_1^{-1})$, covers the pole of $\divisortaua$ over $p_1$: in this chart $\divisortaua = \{w_1 = 0\}$, while $\{v_1 = 0\}$ is the strict transform of the ray $\{\eta = 0,\ \mu < -\aleaclass\}$;
		\item the right chart $U_3$, with coordinates $(w_2, v_2)$, glued to $U_2$ by $(w_2, v_2) = (u_1u_2^{2}, u_2^{-1})$, covers the pole of $\divisortaub$ over $p_3$: in this chart $\divisortaub = \{w_2 = 0\}$, while $\{v_2 = 0\}$ is the strict transform of the ray $\{\eta = 0,\ \mu > \aleaclass\}$.
	\end{itemize}
	At a centre the adjacent pair of chart functions extends by removability. Indeed, their squared moduli are the two Hopf factors $r_i\pm(\mu-a_i)$ times smooth positive units, as follows directly from \eqref{eq:w-moduli}. In particular both functions tend to zero. Off the centre their exterior differential product is, up to sign, $\zeta\wedge d\eta$, by the logarithmic identities and the fact that their product is $\eta$. This nonvanishing form extends over the centre in the smooth GH completion, so the functions are local coordinates there. The transitions exhibit the crepant resolution.
	
	Since $\sigma_{\mathrm{ALE}}^*d\log w_2=d\log w_1$ and $|w_2|\circ\sigma_{\mathrm{ALE}}=|w_1|$, the two functions differ after pullback by a constant phase. Multiplying $w_1,w_2$ by opposite unit phases preserves \eqref{eq:w1w2} and \eqref{eq:w-moduli} and gives
	\begin{equation}\label{eq:sigma-w}
		\sigma_{\mathrm{ALE}}^{*}w_1 = w_2, \qquad \sigma_{\mathrm{ALE}}^{*}w_2 = w_1, \qquad \sigma_{\mathrm{ALE}}^{*}\eta = \eta,
	\end{equation}
	so $\sigma_{\mathrm{ALE}}$ exchanges the charts $U_1$ and $U_3$, as well as the two exceptional curves; in particular, it exchanges $|w_1|$ and $|w_2|$. The potential $\aleapotential$ is invariant under the additional $S^1$-action $\eta \mapsto e^{\sqrt{-1}\theta}\eta$, so $\aleapotential$ is in fact a function of $|w_1|$ and $|w_2|$. Moreover, by \eqref{eq:EH-potential-simplified}, one readily sees that $\aleapotential$ is $\sigma_{\mathrm{ALE}}$-invariant:
	\begin{equation}\label{eq:phi-sigma}
		\aleapotential \circ \sigma_{\mathrm{ALE}} = \aleapotential.
	\end{equation}
	Next, we describe the asymptotic behavior of $\aleapotential$ near the exceptional divisor:
	
	\begin{proposition}\label{prop:EH-chart-expansions}
		Off the exceptional divisor the potential has the following boundary expressions in the three charts.
		\begin{equation}\label{eq:EH-guillemin}
			\begin{aligned}
				\aleapotential &= \tfrac{\aleaclass}{2}\log|u_1|^2+
				\tfrac{\aleaclass}{2}\log|u_2|^2+F_2 &&\text{in } U_2,\\
				\aleapotential &= \tfrac{\aleaclass}{2}\log|w_1|^2+F_1 &&\text{in } U_1,\\
				\aleapotential &= \tfrac{\aleaclass}{2}\log|w_2|^2+F_3 &&\text{in } U_3,
			\end{aligned}
		\end{equation}
		with $F_i$ smooth across the divisor; explicitly, each $F_i$ is a smooth function of the squared chart moduli, given in the moment variables by
		\begin{equation}\label{eq:F2}
			F_2 = \frac{1}{2}\sum_{i=1}^{3} r_i - \frac{\aleaclass}{2}\log\bigl[(r_1 + \mu + \aleaclass)(r_3 + \aleaclass - \mu)\bigr],
		\end{equation}
		and
		\begin{equation}\label{eq:F1}
			F_1 = \frac{1}{2}\sum_{i=1}^{3} r_i - \frac{\aleaclass}{2}\log\bigl[(r_2 - \mu)(r_3 + \aleaclass - \mu)^{2}\bigr],
			\qquad
			F_3(\mu, \eta) = F_1(-\mu, \eta).
		\end{equation}
	\end{proposition}
	
	\begin{proof}
		From $r_i^{2} = (\mu - a_i)^{2} + |\eta|^{2}$ one has $\mu - a_i + r_i = |\eta|^{2}/(r_i - \mu + a_i)$, and applying this to the numerator and denominator of \eqref{eq:EH-potential-simplified} gives the global identity
		\begin{equation}\label{eq:EH-global-identity}
			\aleapotential = \frac{\aleaclass}{2}\log|\eta|^{2} + \frac{1}{2}\sum_{i=1}^{3} r_i - \frac{\aleaclass}{2}\log\bigl[(r_1 + \mu + \aleaclass)(r_3 + \aleaclass - \mu)\bigr]
			\qquad (\eta \neq 0),
		\end{equation}
		where $r_1 + \mu + \aleaclass$ vanishes only on the ray $\{\eta = 0,\ \mu \le -\aleaclass\}$ and $r_3 + \aleaclass - \mu$ only on $\{\eta = 0,\ \mu \ge \aleaclass\}$.
		Set
		\begin{equation}\label{eq:lambda-pm}
			\lambda_{\pm} := r_2 \pm \mu, \qquad \text{so that} \qquad \lambda_+\lambda_- = |\eta|^{2},
		\end{equation}
		and note that the inverse relations
		\begin{equation}\label{eq:lambda-inverse}
			\mu = \frac{\lambda_+ - \lambda_-}{2}, \qquad r_2 = \frac{\lambda_+ + \lambda_-}{2},
		\end{equation}
		are again polynomial. In the middle chart the moduli \eqref{eq:w-moduli} read
		\begin{equation}\label{eq:u-moduli}
			|u_2|^{2} = \lambda_+\,\frac{\mu + \aleaclass + r_1}{r_3 + \aleaclass - \mu} =: \lambda_+ f_2,
			\qquad
			|u_1|^{2} = \lambda_-\,\frac{r_3 + \aleaclass - \mu}{r_1 + \mu + \aleaclass} =: \lambda_- f_1;
		\end{equation}
		the factors are smooth positive functions of $\lambda_\pm$. To check invertibility write $(b_-,b_+)=(\lambda_- f,\lambda_+/f)$ for the squared moduli in this order. With $s=|\eta|^2$ fixed, the Jacobian is
		\[
		1+\lambda_-\partial_-\log f-\lambda_+\partial_+\log f
		=1-r_2\partial_\mu\log f
		=1+r_2(r_1^{-1}+r_3^{-1})>0,
		\]
		where $f=f_1$ and the moment derivative holds $s$ fixed. The identity extends to the axes and the centre by continuity. Hence $\mu,s,r_i$ are smooth in the squared moduli. Substitution in \eqref{eq:EH-global-identity} gives \eqref{eq:F2}.
		
		The left chart is identical in structure. Set $\lambda'_{\pm} := r_1 \pm (\mu + \aleaclass)$, so that $\lambda'_+\lambda'_- = |\eta|^{2}$ and the inverse relations $\mu = (\lambda'_+ - \lambda'_-)/2 - \aleaclass$, $r_1 = (\lambda'_+ + \lambda'_-)/2$ are again polynomial. The identities $\mu + r_2 = |\eta|^{2}/(r_2 - \mu)$ and $\mu - \aleaclass + r_3 = |\eta|^{2}/(r_3 + \aleaclass - \mu)$ turn the moduli \eqref{eq:w-moduli} into
		\begin{align}\label{eq:w1t1-moduli}
			|w_1|^{2} = \lambda'_-\,(r_2 - \mu)(r_3 + \aleaclass - \mu) =: \lambda'_- h,
			\qquad
			|v_1|^{2} = \lambda'_+ h^{-1};
		\end{align}
		Here $h$ is smooth and positive on $U_1$. The same Jacobian is now $1-r_1\partial_\mu\log h=1+r_1(r_2^{-1}+r_3^{-1})>0$. Since $|\eta|^2=|w_1|^2|v_1|^2$ and $r_1+\mu+\aleaclass=|v_1|^2h$, the $\log|v_1|^2$ terms cancel, giving \eqref{eq:F1}. Reflection gives the formula in $U_3$.
	\end{proof}
	
	We now turn to the asymptotic behavior of the potential $\aleapotential$ at infinity. With the covering coordinates $z=(z_1,z_2)$ of \eqref{eq:invariant-monomials}, normalized, compatibly with \eqref{eq:w-moduli}, by
	\begin{equation}\label{eq:covering-coords-three}
		|z_2|^{2}=\tfrac32\,e^{2x/3},\qquad
		|z_1|^{2}=\tfrac32\,|\eta|^{2}e^{-2x/3},
	\end{equation}
	one has $|z|^{2}=\frac32\bigl(e^{2x/3}+|\eta|^{2}e^{-2x/3}\bigr)$.
	Expansions of the type in following Proposition are discussed by Joyce \cite{Joyce2000Compact} for general ALE-$A_k$ metrics, for the present model the expansion can be computed explicitly.
	\begin{proposition}\label{prop:EH-asymptotic}
		There exists $\aleaasyradi>0$ such that on $\{|z|>\aleaasyradi\}$ the potential admits the expansion
		\begin{equation}\label{eq:EH-joyce-general}
			\aleapotential(z)=\frac{|z|^2}{2}-\frac{3\aleaclass^{2}}{2}\,|z|^{-2}+O\bigl(|z|^{-6}\bigr),
		\end{equation}
		together with the decay estimates
		\begin{equation}\label{eq:EH-sharp-rates}
			\nabla^k\Bigl(\aleapotential-\frac{|z|^2}{2}\Bigr)=O\bigl(|z|^{-2-k}\bigr).
		\end{equation}
		Moreover, on $\{|z|>\aleaasyradi\}$ the potential $\aleapotential$ is a smooth function of $(|z_1|^{2}, |z_2|^{2})$, and 
		$$
		\aleapotential(|z_1|^{2}, |z_2|^{2}) = \aleapotential(|z_2|^{2}, |z_1|^{2}).
		$$
	Here the $O\bigl(|z|^{-6}\bigr)$ decay is a consequence of the symmetric distribution of the centers $p_i$, which cancels all odd-order terms.
	\end{proposition}
	
	\subsection{Analysis on noncompact ends: the framework of Hein}\label{subsec:hein-analysis}
	
	We recall the analytic results of \cite{hein2010gravitational} in the notation used here. Write $r(x)=\operatorname{dist}(x_0,x)$ on a complete noncompact manifold and $A(x_0,s,t)=\{s<r<t\}$. In Sobolev exponents $n>2$ denotes the real dimension. In the K\"ahler statements $m$ denotes the complex dimension. All Monge--Amp\`ere solutions below are taken on the positive branch. 
	
	The running geometric hypothesis is the following volume growth condition:
	
	\begin{definition}\label{def:hein-SOB}
		$(M,g)$ is called $\mathrm{SOB}(\beta)$ if there exist $x_0 \in M$ and $C \geq 1$ such that $A(x_0,s,t)$ is connected for all $t > s \geq C$, $|B(x_0,s)| \leq C s^{\beta}$ for all $s \geq C$, and
		\[
		|B(x,r(x)/2)|\ge C^{-1}r(x)^\beta
		\quad \text{and} \quad
		\mathrm{Ric}(x) \geq -C r(x)^{-2}
		\]
		for all $x$ with $r(x) \geq C$.
	\end{definition}
	
	Under $\mathrm{SOB}(\beta)$, nonparabolicity is equivalent to $\beta>2$ by \cite{LiTam1995Green}. In this case the minimal positive Green function with a fixed pole is comparable to $r^{2-\beta}$ at infinity. The first analytic input is the following family of global weighted Sobolev inequalities, whose form reflects the parabolic/non-parabolic dichotomy:
	
	\begin{proposition}\label{prop:hein-weighted-sobolev}
		Suppose that $(M,g)$ satisfies $\mathrm{SOB}(\beta)$ for some $\beta \in \mathbb{R}^{+}$.
		\begin{itemize}
			\item[\rm(i)] For every $\varepsilon > 0$ there exists a positive step function $\psi_{\varepsilon} \sim (1+r)^{-\max\{\beta,2\}-\varepsilon}$ on $M$ such that, for every $\alpha \in [1,\frac{n}{n-2}]$ and every $u \in C_0^{\infty}(M)$,
			\[
			\left( \int_M |u - u_{\varepsilon}|^{2\alpha} (1+r)^{\alpha(\min\{\beta-2,0\}-\varepsilon)-\beta} \,\mathrm{dvol} \right)^{\frac{1}{\alpha}}
			\leq C(\varepsilon) \int_M |\nabla u|^2 \,\mathrm{dvol},
			\]
			where $u_{\varepsilon}$ denotes the average of $u$ with respect to the finite measure $\psi_{\varepsilon}\,\mathrm{dvol}$.
			\item[\rm(ii)] If $\beta > 2$, then for every $\alpha \in [1,\frac{n}{n-2}]$ and every $u \in C_0^{\infty}(M)$,
			\[
			\left( \int_M |u|^{2\alpha} (1+r)^{\alpha(\beta-2)-\beta} \,\mathrm{dvol} \right)^{\frac{1}{\alpha}}
			\leq C \int_M |\nabla u|^2 \,\mathrm{dvol}.
			\]
		\end{itemize}
	\end{proposition}
	
	We also record a Poisson solvability statement. In the parabolic case we impose the zero integral condition. In the nonparabolic case we select the solution given by the Green potential.

	\begin{proposition}\label{prop:hein-poisson}
		Assume $\mathrm{SOB}(\beta)$ and a uniform local Schauder theory in uniformly controlled $C^{1,\alpha}$ charts, with H\"older spaces measured in these charts.
		\begin{enumerate}[label=\rm(\roman*)]
			\item[\rm(i)] Let $f \in C^{0,\alpha}(M)$ satisfy $|f| \leq C r^{-\mu}$ on $\{r > 1\}$ for some $\mu > 2$; if $\beta \leq 2$, assume in addition that $\int_M f \,\mathrm{dvol} = 0$. Then there exists $u \in C^{2,\alpha}(M)$ with $\Delta u = f$. Moreover, if $\beta \leq 2$, then $\int_M |\nabla u|^2 \,\mathrm{dvol} < \infty$.
			\item[\rm(ii)] Suppose in addition that there exists a smooth function $\rho \sim 1+r$ with $|\nabla\rho| + \rho|\Delta\rho| \leq C$. If $2 < \mu < \beta$, then the solution $u$ constructed in the proof of part~(i) satisfies $|u| \leq C(\varepsilon)\rho^{2-\mu+\varepsilon}$ for every $\varepsilon > 0$.
		\end{enumerate}
	\end{proposition}

	We now turn to the complex Monge--Amp\`ere equation. 
	\begin{definition}\label{def:hein-quasi-atlas}
		Let $(M,\omega_0)$ be a complete K\"ahler manifold. A $C^{k,\alpha}$ quasi-atlas for $(M,\omega_0)$ is a collection $\{\Phi_x : x \in A\}$, $A \subset M$, of holomorphic local diffeomorphisms $\Phi_x : B \to M$ with $\Phi_x(0) = x$, where $B = B(0,1) \subset \mathbb{C}^m$, each $\Phi_x$ extending smoothly to the closure $\overline{B}$, such that there exists $C \geq 1$ with
		\[
		\mathrm{inj}(\Phi_x^* g_0) \geq \frac{1}{C}, \quad
		\frac{1}{C} g_{\mathbb{C}^m} \leq \Phi_x^* g_0 \leq C g_{\mathbb{C}^m}, \quad
		\|\Phi_x^* g_0\|_{C^{k,\alpha}(B, g_{\mathbb{C}^m})} \leq C
		\]
		for all $x \in A$, and such that for every $y \in M$ there exists $x \in A$ with $y \in \Phi_x(B)$ and $\mathrm{dist}_{g_0}(y, \partial\Phi_x(B)) \geq \frac{1}{C}$. Given a $C^{k,\alpha}$ quasi-atlas, the global H\"older spaces of scalar functions are defined by
		\begin{equation}\label{eq:hein-global-holder}
			\|u\|_{C^{l,\gamma}(M)} := \sup\{\|u \circ \Phi_x\|_{C^{l,\gamma}(B)} : x \in A\},
		\end{equation}
		and the global Schauder estimate $\|u\|_{C^{l+2,\gamma}(M)} \leq C(\|Lu\|_{C^{l,\gamma}(M)} + \|u\|_\infty)$ holds for every second order elliptic operator $L$ with coefficients in $C^{l,\gamma}(M)$, where $l \leq k-1$ and $0 < \gamma \leq \alpha$.
	\end{definition}
	
	A convenient criterion for the existence of a quasi-atlas is due to Tian--Yau \cite{tian1990complete}:
	
	\begin{lemma}\label{lem:hein-quasi-atlas-existence}
		If $|\mathrm{Rm}| \leq C$, then there exists a quasi-atlas which is $C^{1,\alpha}$ for every $\alpha$. If, moreover, $\sum_{i=1}^k |\nabla^i \mathrm{Scal}| \leq C$, then this quasi-atlas is even $C^{k+1,\alpha}$.
	\end{lemma}
	
	We can now state the existence theorem for the complex Monge--Amp\`ere equation:
	
	\begin{proposition}\label{prop:hein-MA-existence}
		Let $(M,\omega_0)$ be a complete noncompact K\"ahler manifold with a $C^{3,\alpha}$ quasi-atlas which satisfies $\mathrm{SOB}(\beta)$ for some $\beta > 0$. Let $f \in C^{2,\alpha}(M)$ satisfy $|f| \leq C r^{-\mu}$ on $\{r > 1\}$ for some $\mu > 2$; if $\beta \leq 2$, assume in addition that $\int_M (e^f - 1)\,\omega_0^m = 0$. Then there exist $\bar{\alpha} \in (0,\alpha]$ and $u \in C^{4,\bar{\alpha}}(M)$ such that $(\omega_0 + i\partial\bar{\partial}u)^m = e^f \omega_0^m$. If $\beta \leq 2$, then moreover $\int_M |\nabla u|^2\,\omega_0^m < \infty$. Independently of the value of $\beta$, if in addition $f \in C_{\mathrm{loc}}^{k,\bar{\alpha}}(M)$ for some $k \geq 3$, then all such solutions $u$ belong to $C_{\mathrm{loc}}^{k+2,\bar{\alpha}}(M)$.
	\end{proposition}
	
	For later reference, we record the structure of the proof of Proposition~\ref{prop:hein-MA-existence}. The basic identity
	\begin{equation}\label{eq:hein-MA-difference}
		\omega^m - \omega_0^m = \frac{1}{2} dd^c u \wedge T, \qquad
		\omega := \omega_0 + i\partial\bar{\partial}u, \quad
		T := \omega_0^{m-1} + \omega_0^{m-2} \wedge \omega + \dots + \omega^{m-1},
	\end{equation}
	expresses the divergence structure of the equation. On a closed manifold, \eqref{eq:hein-MA-difference} forces $\int_M (e^f - 1)\,\omega_0^m = 0$; on an open manifold this is no longer implied, which accounts for the integrability hypothesis imposed in the parabolic case. One first solves the perturbed equation
	\[
	(\omega_0 + i\partial\bar{\partial}u_\varepsilon)^m = e^{f + \varepsilon u_\varepsilon}\,\omega_0^m
	\]
	For fixed $\epsilon>0$ the maximum principle gives $\|u_\epsilon\|_\infty\le\epsilon^{-1}\|f\|_\infty$. For $0<\epsilon\le1$, given a bound $\|u_\epsilon\|_\infty\le C_0$, the second order and interior H\"older estimates give
	\begin{equation}\label{eq:hein-proof-dependence}
		\|u_\epsilon\|_{C^{2,\tilde\alpha}(M)}
		\le C(M,\omega_0,C_0,\|f\|_{C^{2,\alpha}(M)}).
	\end{equation}
	The uniform bound for $C_0$ uses the weighted estimates on the source and, for $\beta\le2$, the integral compatibility condition. We use the resulting existence and regularity statements for each fixed background.
	
	We now turn to the decay of the solution beyond uniform boundedness. The relevant results rest on the following two geometric conditions:
	
	\begin{definition}\label{def:hein-CYL}
		A complete manifold $M$ with one end is called $\mathrm{CYL}(\beta,\gamma)$, for $\beta>0$ and $\gamma\in[0,1)$, if there exist $x_0\in M$ and $C\ge1$ such that $C^{-1}s^\beta\le |B(x_0,s)|\le Cs^\beta$ for $s\ge C$, and such that $\mathrm{Ric}(x)\ge-Cr(x)^{-2\gamma}$ and
		\[
		A\bigl(x_0, r(x) - \tfrac{1}{C}r(x)^\gamma, r(x) + \tfrac{1}{C}r(x)^\gamma\bigr) \subset B(x, Cr(x)^\gamma)
		\]
		for all $x \in M$ with $r(x) \geq C$.
	\end{definition}
	
	\begin{definition}\label{def:hein-HMG}
		We say that $(M^n, g)$ is $\mathrm{HMG}(\lambda, k, \alpha)$, for $\lambda \in [0,1]$, $k \in \mathbb{N}_0$, and $\alpha \in (0,1)$, if there exist $x_0 \in M$ and $C \geq 1$ such that for every $x \in M$ with $r(x) \geq C$ there exists a local diffeomorphism $\Phi_x$ from the unit ball $B \subset \mathbb{R}^n$ into $M$ such that $\Phi_x(0) = x$, $\Phi_x(B) \supset B(x, \frac{1}{C}r(x)^\lambda)$, and $h := r(x)^{-2\lambda}\Phi_x^* g$ satisfies
		\[
		\mathrm{inj}(h) \geq \frac{1}{C}, \quad
		\frac{1}{C}g_{\mathrm{euc}} \leq h \leq Cg_{\mathrm{euc}}, \quad
		\|h - g_{\mathrm{euc}}\|_{C^{k,\alpha}(B, g_{\mathrm{euc}})} \leq C.
		\]
		Given a smooth weight function $\varphi : [0,\infty) \to [1,\infty)$, the associated weighted H\"older norm is defined by
		\begin{equation}\label{eq:hein-weighted-holder}
			\|u\|_{\varphi,l,\gamma} := \|u\|_{C^{l,\gamma}(B(x_0, 2C), g)} + \sup\{\varphi(r(x))\|u \circ \Phi_x\|_{C^{l,\gamma}(B, g_{\mathrm{euc}})} : r(x) \geq C\}.
		\end{equation}
	\end{definition}
	
	Note that the charts of an $\mathrm{HMG}(\lambda,k,\alpha)$ structure cover balls of radius $\sim r^\lambda$ and are rescaled by $r^{-2\lambda}$; in particular, each derivative in the weighted norm \eqref{eq:hein-weighted-holder} costs a factor $r^{-\lambda}$. A curvature criterion for the existence of such a structure is \cite[Lemma 4.9]{hein2010gravitational}: a complete K\"ahler manifold with $|\mathrm{Rm}| + \sum_{i=1}^k r^{i\lambda}|\nabla^i \mathrm{Scal}| \leq Cr^{-2\lambda}$ is $\mathrm{HMG}(\lambda, k+1, \alpha)$ for every $\alpha \in (0,1)$.
	
	\begin{proposition}\label{prop:hein-decay-MA}
		Let $(M^m, \omega_0)$ be a complete K\"ahler manifold, and let $u, f \in C^\infty(M)$ be such that $\sup_M |\nabla^i u| + \sup_M |\nabla^i f| < \infty$ for every $i \in \mathbb{N}_0$ and $(\omega_0 + i\partial\bar{\partial}u)^m = e^f \omega_0^m$.
		\begin{itemize}
			\item[\rm(ia)] Assume $\mathrm{CYL}(\beta,\gamma)$ with $\beta \in (0,2]$ and $\gamma \in [0,1)$, and assume that $\exp(\kappa r(x)^{1-\gamma})|B(x,1)| \to \infty$ as $r(x) \to \infty$ for every fixed $\kappa > 0$. If $\int_M |\nabla u|^2\,\omega_0^m < \infty$ and $|f| \leq Cr^{1-\beta-\gamma}\exp(-\varepsilon r^{1-\gamma})$ for some $\varepsilon > 0$, then
			\[
			\sup_{B(x,1)} |u - u_{B(x,1)}| \leq C\exp(-\delta r(x)^{1-\gamma})
			\]
			for some $\delta > 0$ and every $x \in M$.
			\item[\rm(ib)] Assume $\mathrm{SOB}(\beta)$ with $\beta \in (0,2]$, and assume that $r(x)^\kappa |B(x,1)| \to \infty$ as $r(x) \to \infty$ for every fixed $\kappa > 0$. If $\int_M |\nabla u|^2\,\omega_0^m < \infty$ and $|f| \leq Cr^{-\beta-\varepsilon}$ for some $\varepsilon > 0$, then
			\[
			\sup_{B(x,1)} |u - u_{B(x,1)}| \leq Cr(x)^{-\delta}
			\]
			for some $\delta > 0$ and every $x \in M$.
			\item[\rm(ii)] Assume $\mathrm{HMG}(\lambda, k+1, \alpha)$ and that $M$ has at most linear diameter growth in the sense that for all $s \geq C$ and all $x_1, x_2 \in M$ with $r(x_1) = r(x_2) = s$, there exists a path $\gamma$ from $x_1$ to $x_2$ with $\mathrm{length}(\gamma) \leq Cs$ and $s - \frac{1}{C}s^\lambda \leq r \circ \gamma \leq Cs$. Let $\varphi$ be a weight as in \eqref{eq:hein-weighted-holder} such that $\varphi(t)(1+t)^{-\delta}$ is non-decreasing for some $\delta > 0$ and such that $\varphi(t - \frac{1}{2}t^\lambda) \geq \frac{1}{C}\varphi(t)$. If $\sup_{x \in M} \varphi(r(x))r(x)^{1-\lambda}\sup_{B(x,1)}|u - u_{B(x,1)}| < \infty$ and $\|f\|_{\psi,k,\alpha} < \infty$ with $\psi(t) := (1+t)^{1+\lambda}\varphi(t)$, then $\|u - \bar{u}\|_{\varphi,k+2,\alpha} < \infty$ for some constant $\bar{u} \in \mathbb{R}$.
		\end{itemize}
	\end{proposition}
	
	The finite-energy argument for the oscillation estimates in parts {\rm(ia)} and {\rm(ib)} concerns the parabolic range. Part {\rm(ii)} has independent hypotheses. For $\beta>2$, weighted iteration for the solutions obtained by perturbation uses a smooth radius $\rho\sim1+r$ with $|d\rho|+\rho|dd^c\rho|\le C$.

	\section{Topological \texorpdfstring{$S_3$}{S3}-Equivariant \texorpdfstring{$\mathbb{T}^2$}{T2}-Bundles}
	\label{sec:top_T2_S3}
	
	In this section we introduce the singular $\mathbb{T}^{2}$-bundle $\mathcal{N}$ and construct an $S_3$-action on it; we will see that the discriminant locus of $\mathcal{N}$ has a honeycomb structure. The space $\mathcal{N}$ is essentially a crepant resolution of the affine variety $\Aff$, and therefore carries a natural complex structure. In \S\ref{sec:GH_ansatz}, however, we will construct a complex structure using the Gibbons--Hawking ansatz. The two complex structures are not a priori identical; although we will prove in \S\ref{subsec:GH_holomorphic_vertex_equivariant_smoothing} that they are indeed biholomorphic, \S\ref{sec:GH_ansatz} depends in essence only on the topological input of the present section.
	
	We begin by studying the affine hypersurface
	\begin{equation}\label{eq:affine_variety_X}
		\Aff = \bigl\{(z_0,z_1,z_2,\eta)\in\mathbb{C}^{4}\ \big|\ z_0z_1z_2 = \AffP(\eta)\bigr\},
		\qquad
		\AffP(\eta)=\eta^{k_0}\prod_{i=1}^{n}(\eta^{2}-\eta_i^{2})^{k_i},
	\end{equation}
	where the $\eta_i\in\mathbb C^*$ have pairwise distinct squares and $k_i\in\mathbb Z_{\ge0}$. Set $\eta_0=0$. Each distinct point $\pm\eta_i$ with $k_i>0$ is a root of multiplicity $k_i$. We write
	\begin{equation}\label{eq:root_set}
		\mathfrak S=\bigl\{\pm\eta_i\ \big|\ 0\le i\le n,\ k_i\ge1\bigr\}
	\end{equation}
	for the set of roots of $\AffP$; in particular $0\in\mathfrak S$ precisely when $k_0\ge1$. Note that $\Aff$ is not a toric variety in general, since the right-hand side of its defining equation is not a monomial. Nevertheless, $\Aff$ carries a natural $\mathbb{T}^2$-action
	\begin{equation}\label{eq:T2_action}
		(\theta_1,\theta_2)\cdot(z_0,z_1,z_2,\eta) = \bigl(e^{-\sqrt{-1}(\theta_1+\theta_2)}z_0,\, e^{\sqrt{-1}\theta_1}z_1,\, e^{\sqrt{-1}\theta_2}z_2,\, \eta\bigr).
	\end{equation}
	The weights sum to zero, so the action preserves the equation. The function $\eta$ is constant on the torus orbits. Two real moment coordinates will complete the description of the orbit space.
	
	We first determine the singular locus of $\Aff$. A direct computation gives
	\begin{equation}\label{eq:Sing_X}
		\mathrm{Sing}(\Aff)=\{z_1z_2=z_0z_2=z_0z_1=\AffP'(\eta)=0\}\cap\Aff.
	\end{equation}
	If $k_i=1$, then near $\eta=\pm\eta_i$ we have $\AffP(\eta)=(\eta\mp\eta_i)\,\upsilon_i(\eta)$ with $\upsilon_i$ a local holomorphic unit, so $\AffP'(\pm\eta_i)\neq0$ and, by \eqref{eq:Sing_X}, $\Aff$ is smooth along the fibers over $\pm\eta_i$. Over a root $\eta_*=\pm\eta_i$ of multiplicity $k_i\geq2$, the singular locus of $\Aff$ consists of the three complex lines
	\begin{equation*}
		\{z_p=z_q=0,\ \eta=\eta_*\}\cong\mathbb{C}_{z_j},\qquad \{p,q,j\}=\{0,1,2\},
	\end{equation*}
	concurrent at the point $(0,0,0,\eta_*)$.
	
	Being a hypersurface in $\mathbb{C}^4$, $\Aff$ is Gorenstein with trivial canonical bundle; on its regular part a holomorphic volume form is given explicitly by the Poincar\'e residue form
	\begin{equation}\label{eq:OmegaX}
		\Omega_{\Aff}
		=-\frac{dz_{0}\wedge dz_{1}\wedge dz_{2}}{\AffP'(\eta)}
		=-\frac{dz_{1}\wedge dz_{2}\wedge d\eta}{z_{1}z_{2}}
		=\frac{dz_{0}\wedge dz_{2}\wedge d\eta}{z_{0}z_{2}}
		=-\frac{dz_{0}\wedge dz_{1}\wedge d\eta}{z_{0}z_{1}}.
	\end{equation}
	
	Let $\eta_*=\pm\eta_i$ be a root of $\AffP$ of multiplicity $k=k_i\geq1$ and write $\AffP(\eta)=(\eta-\eta_*)^{k}\upsilon(\eta)$ with $\upsilon$ a local holomorphic unit. The local change of coordinates
	\begin{equation}\label{eq:local_chart}
		\tilde\eta=\eta-\eta_*,\qquad \tilde z_0=z_0/\upsilon(\eta),
	\end{equation}
	identifies, biholomorphically, a neighborhood of the fiber of $\Aff$ over $\eta_*$ with a neighborhood of the central fiber of the toric model
	\begin{equation}\label{eq:local_model_Xk}
		\Aff_k:=\bigl\{(z_0,z_1,z_2,\eta)\in\mathbb{C}^4\ \big|\ z_0z_1z_2=\eta^k\bigr\},\qquad k\geq1.
	\end{equation}
	The variety $\Aff_k$ carries an effective action of the torus $(\mathbb{C}^*)^3$ with a dense orbit,
	\begin{equation}\label{eq:toricactionXk}
		(t_1,t_2,t_3)\cdot(z_0,z_1,z_2,\eta)
		=\bigl(t_1^{-1}t_2^{-1}t_3^{k}z_0,\,t_1z_1,\,t_2z_2,\,t_3\eta\bigr),
	\end{equation}
	so $\Aff_k$ is a toric variety; for the basic notions from toric geometry used below we refer to \cite{fulton1993book,CLS2011toric}. Concretely, $\Aff_k$ is the affine toric variety associated with the cone
	\begin{equation*}
		\mathcal{C}_{k}=\mathrm{cone}\bigl((0,0,1),\,(0,k,1),\,(k,0,1)\bigr)\subset\mathbb{R}^3
	\end{equation*}
	with dual cone
	\begin{equation*}
		\mathcal{C}_{k}^\vee=\mathrm{cone}\bigl((-1,-1,k),\,(1,0,0),\,(0,1,0)\bigr)\subset (\mathbb{R}^3)^*,
	\end{equation*}
	that is, $\Aff_k=\operatorname{Spec}\bigl(\mathbb{C}[\mathcal{C}_{k}^\vee\cap\mathbb{Z}^3]\bigr)$. The Gorenstein property is read off directly from $\mathcal{C}_{k}$: its minimal generators all lie in the height-one plane $\{n_3=1\}\subset\mathbb{R}^3$. Note also that the restriction of the $\mathbb{T}^2$-action \eqref{eq:T2_action} to $\Aff_k$ is the subtorus $\{|t_1|=|t_2|=1,\ t_3=1\}$ of the toric action \eqref{eq:toricactionXk}, and that the local identification \eqref{eq:local_chart} is $\mathbb{T}^2$-equivariant. For $k=1$ the model $\Aff_1$ is already smooth.
	
	We now show that $\Aff$ admits a crepant resolution, assuming only that each local model $\Aff_k$ with $k\geq2$ admits one. Recall that a resolution of singularities $\pi\colon\mathcal N\to\Aff$ is a proper birational morphism with $\mathcal N$ smooth which is an isomorphism over the regular locus $\Aff_{\mathrm{reg}}$, and that it is \emph{crepant} if $K_{\mathcal N}=\pi^*K_{\Aff}$. Since the roots of $\AffP$ are isolated, we may choose pairwise disjoint disk neighborhoods of them in the $\eta$-plane; via the biholomorphism \eqref{eq:local_chart}, a crepant resolution $\pi_k\colon\widehat\Aff_k\to\Aff_k$ of the corresponding local model restricts, over each such disk, to a resolution of $\Aff$ which agrees with $\Aff_{\mathrm{reg}}$ over the punctured disk. These local resolutions therefore glue to a smooth complex threefold $\mathcal N$ together with a proper birational morphism $\pi\colon\mathcal N\to\Aff$ which is an isomorphism over $\Aff_{\mathrm{reg}}$, and $\pi$ is crepant.
	
	If moreover each $\pi_k$ is a \emph{toric} resolution, as will be the case below, then the $(\mathbb{C}^*)^3$-action \eqref{eq:toricactionXk} extends to $\widehat\Aff_k$, since toric morphisms are equivariant by construction. As the local identification \eqref{eq:local_chart} is equivariant for the subtorus $\mathbb{T}^2=\{|t_1|=|t_2|=1,\ t_3=1\}$, the resulting local $\mathbb{T}^2$-actions agree with \eqref{eq:T2_action} on the overlaps and patch to a global $\mathbb{T}^2$-action on $\mathcal N$.
	
	A smooth toric resolution of $\Aff_k$ is obtained by subdividing $\mathcal{C}_{k}$ into unimodular cones \cite{KKMS1973Toroidal}. The support function of the canonical divisor of $\Aff_k$ is the height function $(n_1,n_2,n_3)\mapsto n_3$, so the toric discrepancy formula \cite[Lemma~11.4.10]{CLS2011toric} shows that such a resolution is crepant precisely when every newly added ray is generated by a lattice point of the height-one slice
	\begin{equation}\label{eq:Tk_triangle}
		\triangle_k:=\mathcal{C}_{k}\cap\{n_3=1\}=\mathrm{conv}\bigl\{(0,0),(k,0),(0,k)\bigr\},
	\end{equation}
	where we identify $\{n_3=1\}$ with $\mathbb{R}^2$ via $(i,j,1)\mapsto(i,j)$. Its lattice points are
	\begin{equation}\label{eq:Jk_lattice}
		\Lambda_k:=\{(i,j)\in\mathbb{Z}_{\geq0}^2\mid i+j\leq k\}.
	\end{equation}
	Lifting $(i,j)\in\Lambda_k$ to $v_{i,j}=(i,j,1)$, the determinant of a three-dimensional cone equals twice the oriented area of its base triangle:
	\begin{equation}\label{eq:det_area}
		\det\bigl((i_1,j_1,1),(i_2,j_2,1),(i_3,j_3,1)\bigr)
		=(i_2-i_1)(j_3-j_1)-(i_3-i_1)(j_2-j_1).
	\end{equation}
	Consequently, crepant toric resolutions of $\Aff_k$ are in one-to-one correspondence with unimodular triangulations of $\triangle_k$. Such triangulations exist, and they automatically use all points of $\Lambda_k$, for a unimodular triangle contains no lattice points other than its vertices. In particular, $\Aff_k$ admits a crepant resolution.
	
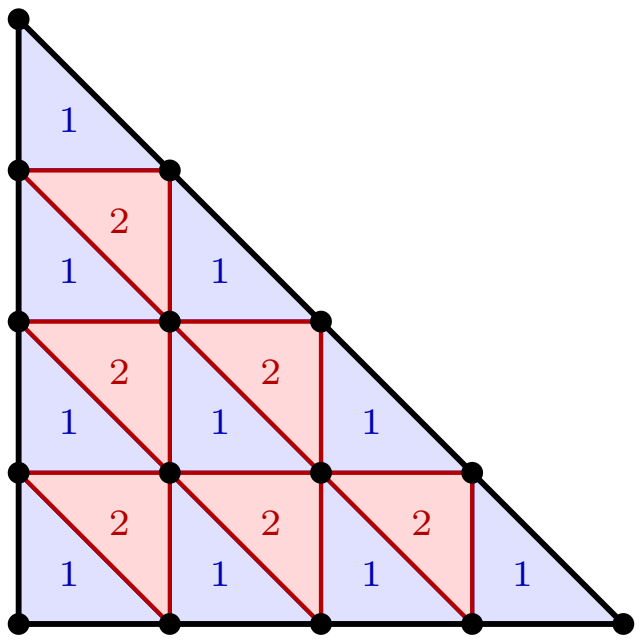
\begin{figure}[htbp]
		\centering
		\begin{tikzpicture}[
			line cap=round,
			line join=round,
			tri one/.style={fill=blue!12,draw=blue!70!black,line width=0.8pt},
			tri two/.style={fill=red!15,draw=red!70!black,line width=0.8pt},
			tri one label/.style={font=\scriptsize,text=blue!70!black},
			tri two label/.style={font=\scriptsize,text=red!70!black},
			lattice point/.style={circle,fill=black,inner sep=1.45pt}
			]
			\foreach \i in {0,...,4} {%
				\foreach \j in {0,...,4} {%
					\pgfmathtruncatemacro{\ijsum}{\i+\j}%
					\ifnum\ijsum<4
					\fill[tri one] (\i,\j) -- ({\i+1},\j) -- (\i,{\j+1}) -- cycle;
					\fi
				}%
			}%
			\foreach \i in {0,...,4} {%
				\foreach \j in {0,...,4} {%
					\pgfmathtruncatemacro{\ijsum}{\i+\j}%
					\ifnum\ijsum<3
					\fill[tri two] ({\i+1},\j) -- (\i,{\j+1}) -- ({\i+1},{\j+1}) -- cycle;
					\fi
				}%
			}%
			\foreach \i in {0,...,4} {%
				\foreach \j in {0,...,4} {%
					\pgfmathtruncatemacro{\ijsum}{\i+\j}%
					\ifnum\ijsum<4
					\node[tri one label] at ({\i+1/3},{\j+1/3}) {\(1\)};
					\fi
					\ifnum\ijsum<3
					\node[tri two label] at ({\i+2/3},{\j+2/3}) {\(2\)};
					\fi
				}%
			}%
			\draw[line width=1.1pt] (0,0) -- (4,0) -- (0,4) -- cycle;
			\foreach \i in {0,...,4} {%
				\foreach \j in {0,...,4} {%
					\pgfmathtruncatemacro{\ijsum}{\i+\j}%
					\ifnum\ijsum<5
					\node[lattice point] at (\i,\j) {};
					\fi
				}%
			}%
		\end{tikzpicture}
		\caption{The grid triangulation of $\triangle_4$, with triangles labeled by type.}
		\label{fig:triangulation_k4}
	\end{figure}

	For the explicit computations of this paper we now fix one such resolution. Define two index sets
	\begin{equation*}
		\mathcal I_1(k):=\{(i,j)\in\Lambda_k\mid i+j\leq k-1\},\qquad
		\mathcal I_2(k):=\{(i,j)\in\Lambda_k\mid i+j\leq k-2\},
	\end{equation*}
	and for $(i,j)\in\mathcal I_1(k)$ and $(i,j)\in\mathcal I_2(k)$, respectively, set
	\begin{equation}\label{eq:grid_triangulation}
		\begin{aligned}
			\Delta^{(1)}_{i,j}&=\mathrm{conv}\{(i,j),(i+1,j),(i,j+1)\},\\
			\Delta^{(2)}_{i,j}&=\mathrm{conv}\{(i+1,j),(i,j+1),(i+1,j+1)\}.
		\end{aligned}
	\end{equation}
	These $k^2$ triangles have area $1/2$ and fill $\triangle_k$ without overlaps; by \eqref{eq:det_area} the lifted three-dimensional cones are unimodular, so they define a smooth crepant resolution
	\begin{equation}\label{eq:local_crepant_resolution}
		\pi_k\colon \widehat\Aff_k\longrightarrow\Aff_k,
	\end{equation}
	the \emph{grid crepant resolution}; henceforth $\pi\colon\mathcal N\to\Aff$ is understood to be assembled from these local grid resolutions. The symmetry of the grid triangulation under the permutations of $\{i,j,k-i-j\}$ is what will allow the $S_3$-action of \S\ref{subsec:global_T2_S3} to survive the resolution. Figure~\ref{fig:triangulation_k4} shows the grid triangulation for $k=4$.
	
	The exceptional divisors of $\pi_k$ are in one-to-one correspondence with the non-corner points of $\Lambda_k$: the $3(k-1)$ non-corner boundary lattice points correspond to noncompact exceptional divisors, and the $(k-1)(k-2)/2$ interior lattice points to compact exceptional divisors.
	
	Note that crepant resolutions are not unique: any two are related by flops \cite{Kawamata2008Flops,Kollar1989Flops}. Different unimodular triangulations can yield different crepant toric resolutions. The arguments below use the grid triangulation, in particular its three edge directions and its permutation symmetry. 
	
	\begin{remark}\label{remark:S3-resolutions}
		When $k \geq 3$, there also exist triangulations of different types which nevertheless carry a similar $S_3$-symmetry. One can verify that the methods developed in the sequel of this paper apply equally well to such triangulations: they differ from the grid-type triangulation only in a compact region, and their noncompact parts are topologically identical.
	\end{remark}
	
	\subsection{The discriminant locus \texorpdfstring{$\mathfrak{D}_k$}{D k} and the degeneration data}\label{subsec:discriminant_locus_Gammak}
	
	We now describe the grid crepant resolution $\widehat\Aff_k$ in the
	reduction coordinates of the Delzant construction
	\cite{Delzant1988Hamiltoniens}, and describe in these coordinates the discriminant locus $\mathfrak{D}_k$ of the induced $\mathbb{T}^2$-action together with the degeneration data along it; these are the input for the $\mathbb{T}^2$-bundle constructed in \S\ref{subsec:global_T2_S3}.
	
	We assign
	\begin{equation}\label{eq:Kahler_parameters}
		c_{i,j}=ki+kj-i^2-j^2-ij, \qquad (i,j)\in\Lambda_k
	\end{equation}
	and define accordingly the moment polyhedron
	\begin{equation}\label{eq:moment_polytope}
		\mathcal{P}_{k}=\bigl\{u\in (\mathbb{R}^{3})^*\ \big|\ \langle u,v_{i,j}\rangle\geq c_{i,j}\ \text{for all }(i,j)\in\Lambda_k\bigr\}
	\end{equation}
	with facet functions $\ell_{i,j}(u)=\langle u,v_{i,j}\rangle-c_{i,j}$. The special form of $c_{i,j}$ endows the resulting discriminant locus with good symmetry, and this is precisely what allows the $S_3$-action to be defined in \S\ref{subsec:global_T2_S3}.
	
	The polyhedron $\mathcal{P}_{k}$ is an \emph{unbounded Delzant polyhedron}: it satisfies, at every vertex, the same conditions as the compact Delzant polytopes in \cite{Delzant1988Hamiltoniens}, but it is not bounded. Its vertices can be written out explicitly: the three-dimensional cones over the two types of triangles in \eqref{eq:grid_triangulation} contribute respectively
	\begin{equation*}
		\begin{aligned}
			u^{(1)}_{i,j}&=\bigl(k-2i-j-1,\ k-i-2j-1,\ i^2+j^2+ij+i+j\bigr),\\
			u^{(2)}_{i,j}&=\bigl(k-2i-j-2,\ k-i-2j-2,\ i^2+j^2+ij+2i+2j+1\bigr),
		\end{aligned}
	\end{equation*}
	where $i,j$ range over $\mathcal I_1(k)$ and $\mathcal I_2(k)$, respectively. These points satisfy all the remaining facet inequalities strictly: a direct substitution gives
	\begin{align*}
		&\ell_{p,q}\bigl(u^{(1)}_{i,j}\bigr)=a^2+ab+b^2-a-b,\quad(a=p-i,\ b=q-j),\\
		&\ell_{p,q}\bigl(u^{(2)}_{i,j}\bigr)=a^2+ab+b^2+a+b,\quad(a=p-i-1,\ b=q-j-1),
	\end{align*}
	and it is easy to see that at every other lattice point the above values are at least $1$. Hence exactly three facets meet at each vertex and these exhaust all vertices of $\mathcal{P}_{k}$.
	
	From each vertex emanate three edges, and their primitive direction vectors are equally explicit: at $u^{(1)}_{i,j}$ the three edge germs point in the directions
	\[
	(-1,-1,i+j+1),\qquad(1,0,-i),\qquad(0,1,-j),
	\]
	which one readily verifies to form a basis of $\mathbb{Z}^3$; similarly, at $u^{(2)}_{i,j}$ the same computation yields the edge directions
	\[
	(1,1,-i-j-1),\qquad(-1,0,i+1),\qquad (0,-1,j+1),
	\]
	which likewise form a basis of $\mathbb{Z}^3$.
	
	The construction of Delzant \cite{Delzant1988Hamiltoniens}, see also Guillemin \cite[Appendix~1]{Guillemin1994book}, realizes $\widehat\Aff_k$ explicitly as a quotient associated with the polyhedron \eqref{eq:moment_polytope}. We next describe this construction in detail. Put $d=\#\Lambda_k=(k+1)(k+2)/2$, let $e_{i,j}$ be the standard basis of $\mathbb{R}^d$ indexed by $\Lambda_k$, and define
	\begin{equation}\label{eq:d_and_beta}
		\beta\colon\mathbb{R}^d\longrightarrow\mathbb{R}^3,\quad e_{i,j}\longmapsto v_{i,j}.
	\end{equation}
	Writing $\mathfrak{n}=\ker\beta$ and $\iota$ for its inclusion into $\mathbb{R}^d$, we have the exact sequence
	\begin{equation}\label{eq:exact_sequence}
		0\longrightarrow\mathfrak{n}\xrightarrow{\ \iota\ }\mathbb{R}^d\xrightarrow{\ \beta\ }\mathbb{R}^3\longrightarrow0,
	\end{equation}
	which is also exact on the level of lattices, and the dual exact sequence
	\begin{equation}\label{eq:dual_exact_sequence}
		0\longrightarrow(\mathbb{R}^3)^*\xrightarrow{\ \beta^*\ }(\mathbb{R}^d)^*\xrightarrow{\ \iota^*\ }\mathfrak{n}^*\longrightarrow0.
	\end{equation}
	Exponentiating \eqref{eq:exact_sequence} gives the homomorphism of algebraic tori
	\begin{equation}\label{eq:chi_map}
		\chi_\beta\colon(\mathbb{C}^*)^d\longrightarrow(\mathbb{C}^*)^3,\qquad
		\chi_\beta(\lambda)=\Bigl(\prod_{i,j}\lambda_{i,j}^{\,i},\ \prod_{i,j}\lambda_{i,j}^{\,j},\ \prod_{i,j}\lambda_{i,j}\Bigr),
	\end{equation}
	and we set $N_\mathbb{C}=\ker\chi_\beta$ and denote by $N=N_\mathbb{C}\cap(S^1)^d$ its maximal compact subgroup.
	
	For an open face $F$ of $\mathcal{P}_{k}$ let $I_F=\{(i,j)\in\Lambda_k:\ell_{i,j}=0\text{ on }F\}$ be the set of facets containing $F$, and denote by
	\begin{equation}\label{eq:orbit_stratum}
		\mathbb{C}^d_F=\bigl\{z\in\mathbb{C}^d:\ z_{i,j}=0\iff(i,j)\in I_F\bigr\}
	\end{equation}
	the $(\mathbb{C}^*)^d$-orbit of the points whose vanishing coordinates are indexed by the facets through $F$. Following \cite[Appendix~1]{Guillemin1994book}, define
	\begin{equation}\label{eq:stable_set}
		\mathbb{C}^d_{\mathcal{P}_{k}}=\bigcup_{F}\ \mathbb{C}^d_F,
	\end{equation}
	the union over the open faces of $\mathcal{P}_{k}$. It is easy to see this is an open subset of $\mathbb{C}^d$. Since the three-dimensional cones are unimodular, $N_\mathbb{C}$ acts freely on $\mathbb{C}^d_{\mathcal{P}_{k}}$, and the geometric quotient is the toric variety of the fan; this is the quotient presentation of toric varieties, see \cite[Chapter~5]{CLS2011toric}:
	\begin{equation}\label{eq:reduction_description}
		\widehat\Aff_k\ =\ \mathbb{C}^d_{\mathcal{P}_{k}}/N_\mathbb{C} .
	\end{equation}
	Following \cite{Delzant1988Hamiltoniens} we next define
	\begin{equation}\label{eq:Z_reduction}
		Z=\Bigl\{z\in\mathbb{C}^d:\sum_{(i,j)\in\Lambda_k}\ \bigl(|z_{i,j}|^2+2c_{i,j}\bigr)\iota^*e_{i,j}=0\Bigr\},
	\end{equation}
	that is, $\sum_{(i,j)\in\Lambda_k}\bigl(|z_{i,j}|^2+2c_{i,j}\bigr)\nu_{i,j}=0$ for every $\nu=(\nu_{i,j})\in\mathfrak n$.
	
	For the fan at hand, $\mathfrak n$ is generated by the relations across the interior edges of the triangulation: the two triangles adjacent to an interior edge form a unit parallelogram, and the equality of the midpoints of its two diagonals is a relation among the four ray generators; across the diagonal edge shared by $\Delta^{(1)}_{i,j}$ and $\Delta^{(2)}_{i,j}$ this is
	\begin{equation}\label{eq:flip_relation}
		v_{i,j}+v_{i+1,j+1}=v_{i+1,j}+v_{i,j+1},
	\end{equation}
	with similar relations across the horizontal and vertical interior edges. Thus \eqref{eq:Z_reduction} is equivalent to one quadratic equation per interior edge: \eqref{eq:flip_relation} gives
	\[
	|z_{i,j}|^2+|z_{i+1,j+1}|^2-|z_{i+1,j}|^2-|z_{i,j+1}|^2=2,
	\]
	the right hand side being $-2(c_{i,j}+c_{i+1,j+1}-c_{i+1,j}-c_{i,j+1})=2$. To see that the relations span $\mathfrak n$, observe that a height vector annihilating them is affine on each pair of adjacent triangles. Connectedness of the dual graph forces one affine function on the whole grid, so the annihilator is $\operatorname{im}\beta^*$.
	
	By \eqref{eq:dual_exact_sequence}, the equations \eqref{eq:Z_reduction} say that the vector $\bigl(|z_{i,j}|^2+2c_{i,j}\bigr)_{i,j}\in(\mathbb{R}^d)^*$ lies in $\ker\iota^*=\operatorname{im}\beta^*$; hence for every $z\in Z$ there is a unique $u\in (\mathbb{R}^3)^*$ with
	\begin{equation}\label{eq:Z_fiber_coordinate}
		|z_{i,j}|^2=2\,\ell_{i,j}(u)\qquad\forall\,(i,j)\in\Lambda_k.
	\end{equation}
	In particular $u\in\mathcal{P}_{k}$, and if $F$ is the open face containing $u$ then $z\in\mathbb{C}^d_F$, so $Z\subset\mathbb{C}^d_{\mathcal{P}_{k}}$. Every $N_\mathbb{C}$-orbit in $\mathbb{C}^d_{\mathcal{P}_{k}}$ meets $Z$ in a single $N$-orbit, so we have 
	\begin{equation}
		\mathbb{C}^d_{\mathcal{P}_{k}}/N_\mathbb{C}\ =\ Z/N.
	\end{equation}
	
	We write a point of $\widehat\Aff_k$ as $[z]=[z_{i,j}]_{(i,j)\in\Lambda_k}$ and refer to the $[z_{i,j}]$ as its \emph{reduction coordinates}. Strictly speaking, the $z_{i,j}$ are coordinates on the ambient $\mathbb{C}^d$, defined only up to the action of $N_\mathbb{C}$; thus an expression in the $z_{i,j}$ will be used on $\widehat\Aff_k$ only when it is independent of the choice of representative. This is the case for $|z_{i,j}|^2$, which is $N$-invariant, and for the product $\prod_{i,j}z_{i,j}$ appearing below, which is $N_\mathbb{C}$-invariant.
	
	The quotient torus $(\mathbb{C}^*)^d/N_\mathbb{C}$ is identified with the big torus $(\mathbb{C}^*)^3$ through $\chi_\beta$: an element $t$ in \eqref{eq:toricactionXk} acts on $\widehat\Aff_k$ by
	\begin{equation}\label{eq:residual_action}
		t\cdot[z_{i,j}]=[\lambda_{i,j}\,z_{i,j}]
		\qquad\text{for any lift }\lambda\in(\mathbb{C}^*)^d\text{ with }\chi_\beta(\lambda)=t,
	\end{equation}
	which is well defined since any two lifts differ by an element of $N_\mathbb{C}$.
	
	The map $z\mapsto u$ of \eqref{eq:Z_fiber_coordinate} is constant on the orbits of the compact group $N$ and descends to a map
	\begin{equation}\label{eq:moment_map}
		\varphi\colon\widehat\Aff_k\longrightarrow\mathcal{P}_{k},\qquad [z]\longmapsto u.
	\end{equation}
	It is completely explicit: \eqref{eq:Z_fiber_coordinate} with $(i,j)=(0,0),(1,0),(0,1)$ gives
	\begin{equation*}
		\varphi([z])=\Bigl(\tfrac12\bigl(|z_{1,0}|^2-|z_{0,0}|^2\bigr)+(k-1),\ \tfrac12\bigl(|z_{0,1}|^2-|z_{0,0}|^2\bigr)+(k-1),\ \tfrac12|z_{0,0}|^2\Bigr),
	\end{equation*}
	so $\varphi$ is continuous; it is proper, since \eqref{eq:Z_fiber_coordinate} bounds each $|z_{i,j}|$ in terms of $u$; and it is surjective onto $\mathcal{P}_{k}$, since for $u\in\mathcal{P}_{k}$ the point with $z_{i,j}=\sqrt{2\ell_{i,j}(u)}$ lies in $Z$ over $u$. The fiber of $\varphi$ over $u$ is a single $\mathbb{T}^3$-orbit: if $\varphi([z])=\varphi([z'])$ then $|z_{i,j}|=|z'_{i,j}|$ for all $(i,j)$, hence $z'=\lambda z$ for some $\lambda\in(S^1)^d$ and $[z']=[\lambda]\cdot[z]$ with $[\lambda]\in(S^1)^d/N=\mathbb{T}^3$; this orbit is free exactly when $u$ lies in the interior of $\mathcal{P}_{k}$, i.e.\ when all $z_{i,j}\neq0$. 
	
	The $\mathbb{T}^2$-action \eqref{eq:T2_action} is induced by the subtorus
	\begin{equation}\label{eq:T2_as_kernel}
		\mathbb{T}^2=\bigl\{(t_1,t_2,t_3) \big|\ |t_i|=1,\ t_3=1\bigr\}.
	\end{equation}
	In the reduction coordinates, $\mathbb{T}^2$ consists of the classes $[\lambda]$ with $|\lambda_{i,j}|=1$ and $\prod_{i,j}\lambda_{i,j}=1$, acting diagonally as in \eqref{eq:residual_action}. Write $m_\eta=(0,0,1)\in M$ for the character of the big torus corresponding to the function $\eta$; it satisfies $\langle m_\eta,v_{i,j}\rangle=1$ for every $(i,j)\in\Lambda_k$. We denote by $\Phi$ the composition of $\varphi$ with the projection $(\mathbb{R}^3)^*\to (\mathbb{R}^3)^*/\mathbb{R}m_\eta\cong\mathbb{R}^2_{\mu_1,\mu_2}$, which in the coordinates $u=(\mu_1,\mu_2,\mu_3)$ of $(\mathbb{R}^3)^*$ simply forgets $\mu_3$:
	\begin{equation}\label{eq:u_to_mu_coordinates}
		\Phi=(\Phi_1,\Phi_2)=(\mu_1,\mu_2).
	\end{equation}
	
	In the reduction coordinates the function $\eta$ is the monomial $\eta=\prod_{(i,j)\in\Lambda_k}z_{i,j}$: the product is $N_\mathbb{C}$-invariant, since $\langle m_\eta,v_{i,j}\rangle=1$ for every $(i,j)\in\Lambda_k$, and $\mathbb{T}^2$-invariant. It serves as a coordinate on the reduced spaces of the $\mathbb{T}^2$-action: for every $p\in\mathbb{R}^2$, $\eta$ identifies the orbit space $\Phi^{-1}(p)/\mathbb{T}^2$ with $\mathbb{C}$. Indeed, $|\eta|^2=\prod_{i,j}2\ell_{i,j}(u)$ depends only on $u=\varphi([z])$, and its logarithmic derivative in the $m_\eta$-direction is computed directly:
	\[
	\partial_{m_\eta}\log|\eta|^2
	=\sum_{i,j}\frac{\langle m_\eta,v_{i,j}\rangle}{\ell_{i,j}(u)}
	=\sum_{i,j}\frac1{\ell_{i,j}(u)}>0.
	\]
	For fixed $p$ the admissible values form the ray $\mu_3\ge\max_{i,j}(c_{i,j}-ip_1-jp_2)$, along which $|\eta|$ increases strictly from zero to infinity. Where $\eta\ne0$, the kernel of the phase character is exactly $\mathbb T^2$. At $\eta=0$ the stabilizer of the $\mathbb T^3$-orbit contains a facet circle mapping onto the phase circle with degree one, so $\mathbb T^2$ acts transitively there as well. Bounded $p,\eta$ imply bounded $\mu_3$ by the product formula. Thus the induced map
	\begin{equation}\label{eq:quotient_homeo}
		\bar\Phi\colon \widehat\Aff_k/\mathbb T^2\ \xrightarrow{\ \sim\ }\ \mathbb{R}^2\times\mathbb{C},
		\qquad x\longmapsto\bigl(\Phi(x),\eta(x)\bigr),
	\end{equation}
	is a proper continuous surjection. Fiber degeneration occurs only over $\{\eta=0\}$, along the projection of the $1$-skeleton of $\mathcal{P}_{k}$ to the $(\mu_1,\mu_2)$-plane: the fiber over a point of $\mathbb{R}^2\times\{0\}$ is a free $\mathbb{T}^2$-orbit, a circle, or a point, according as the point of $\partial\mathcal{P}_{k}$ above it lies in the interior of a facet, an edge, or a vertex.
	
	We define the discriminant locus $\mathfrak{D}_k$ as the embedded planar graph in $\mathbb{R}^2_{\mu_1,\mu_2}$ dual to the grid triangulation: each three-dimensional cone contributes a node, namely the $(\mu_1,\mu_2)$-part of the corresponding vertex of $\mathcal{P}_k$; each interior edge of the triangulation contributes a bounded edge joining the nodes of the two adjacent cones, and each boundary edge contributes a noncompact ray. Throughout this subsection we regard $\mathfrak{D}_k$ as naturally embedded in the plane $\{\eta=0\}$ of the orbit space $\mathbb{R}^2\times\mathbb{C}$ of \eqref{eq:quotient_homeo}. Thus $\mathfrak{D}_k$ is determined entirely by the data \eqref{eq:Kahler_parameters}. Its geometry is summarized in the following proposition, all of whose assertions are read off directly from the explicit formulas; we omit the straightforward verification.
	
	\begin{proposition}\label{prop:Gamma_geometry}
		The geometry of $\mathfrak{D}_k$, $k\ge1$, is as follows.
		\begin{enumerate}
			\item[\textup{(i)}] \emph{Nodes.} The cones over the triangles $\Delta^{(1)}_{i,j}$ and $\Delta^{(2)}_{i,j}$ contribute the nodes
			\begin{equation}\label{eq:discriminant_vertices}
				\begin{aligned}
					&p^{(1)}_{i,j}=\bigl(k-2i-j-1,\ k-i-2j-1\bigr),\\
					&p^{(2)}_{i,j}=\bigl(k-2i-j-2,\ k-i-2j-2\bigr),
				\end{aligned}
			\end{equation}
			for $(i,j)\in\mathcal I_1(k)$ and $(i,j)\in\mathcal I_2(k)$, respectively; all nodes lie in $\mathbb{Z}^2$, and there are $k^2$ of them. When the geometry near a node is studied, we refer to the nodes of the first and second type as \emph{positive vertices} and \emph{negative vertices}, respectively.
			\item[\textup{(ii)}] \emph{Bounded edges.} These are dual to the interior edges of the triangulation and fall into three families according to direction:
			\begin{equation}\label{eq:bounded_edges_explicit}
				\renewcommand{\arraystretch}{1.35}
				\begin{array}{@{\ }l@{\qquad}l@{\qquad}c@{\ }}
					\text{edge} & \text{range of }(i,j) & \text{direction class}\\
					\hline
					e^{\mathrm{v}}_{i,j}=p^{(1)}_{i,j}p^{(2)}_{i,j-1} & j\ge1,\ i+j\le k-1 & (0,1)\\
					e^{\mathrm{h}}_{i,j}=p^{(1)}_{i,j}p^{(2)}_{i-1,j} & i\ge1,\ i+j\le k-1 & (1,0)\\
					e^{\mathrm{d}}_{i,j}=p^{(1)}_{i,j}p^{(2)}_{i,j}   & i+j\le k-2         & (-1,-1)
				\end{array}
			\end{equation}
			Each family has $k(k-1)/2$ members, and every bounded edge has lattice length $1$, hence $3k(k-1)/2$ bounded edges in total.
			
			\item[\textup{(iii)}] \emph{Noncompact rays.} These are dual to the boundary edges of the triangulation and fall into three families according to direction:
			\begin{equation}\label{eq:noncompact_rays_explicit}
				\renewcommand{\arraystretch}{1.35}
				\begin{array}{@{\ }l@{\quad}c@{\ }}
					\text{ray} & \text{direction class}\\
					\hline
					\rho^{\mathrm{v}}_r=p^{(1)}_{r,0}+\mathbb{R}_{\ge0}(0,1)          & (0,1)\\
					\rho^{\mathrm{h}}_r=p^{(1)}_{0,r}+\mathbb{R}_{\ge0}(1,0)          & (1,0)\\
					\rho^{\mathrm{d}}_r=p^{(1)}_{r,k-1-r}+\mathbb{R}_{\ge0}(-1,-1)    & (-1,-1)
				\end{array}
			\end{equation}
			where $r=0,1,\dots,k-1.$ There are $k$ rays in each family, hence $3k$ rays in total.
			\item[\textup{(iv)}] \emph{Corners and incidence.} The corner nodes are
			\begin{equation}\label{eq:corner_vertices}
				Q_0=\bigl(k-1,\,k-1\bigr),\quad
				Q_1=\bigl(1-k,\,0\bigr),\quad
				Q_2=\bigl(0,\,1-k\bigr),
			\end{equation}
			i.e.\ $Q_0=p^{(1)}_{0,0}$, $Q_1=p^{(1)}_{k-1,0}$, and $Q_2=p^{(1)}_{0,k-1}$. For $k\ge2$, each corner node is incident to one bounded edge and two rays, each of the $3(k-2)$ remaining boundary nodes to two bounded edges and one ray, and each of the other $k^2-3k+3$ nodes to three bounded edges; for $k=1$ the three corners coincide at the origin, which is the unique node.
			\item[\textup{(v)}] \emph{Complement.} The complement of $\mathfrak{D}_k$ has $(k+1)(k+2)/2$ connected components, of which $3k$ are unbounded and $(k-1)(k-2)/2$ bounded; the bounded ones correspond bijectively to the interior lattice points of $\triangle_k$, hence to the compact exceptional divisors.
		\end{enumerate}
	\end{proposition}
	
\begin{figure}[htbp]
		\centering
		\resizebox{0.7\textwidth}{!}{%
			\begin{tikzpicture}[
				line cap=round,
				line join=round,
				disc node/.style={circle,fill=black,inner sep=0.85pt},
				disc origin/.style={circle,fill=red!75!black,inner sep=1.05pt},
				disc edge/.style={draw=blue!75!black,line width=1.05pt},
				disc ray/.style={draw=red!75!black,dashed,line width=0.85pt}
				]
				\DiscriminantPanel{1}{0}{0}{0.88}
				\DiscriminantPanel{2}{4.6}{0}{0.63}
				\DiscriminantPanel{3}{9.2}{0}{0.49}
				\DiscriminantPanel{4}{0}{-5.15}{0.43}
				\DiscriminantPanel{5}{4.6}{-5.15}{0.36}
				\DiscriminantPanel{6}{9.2}{-5.15}{0.31}
			\end{tikzpicture}%
		}
		\caption{The discriminant loci $\mathfrak{D}_k\subset\mathbb{R}^2_{\mu_1,\mu_2}$ for $k=1,\dots,6$.}
		\label{fig:discriminant_locus_k1to6}
	\end{figure}
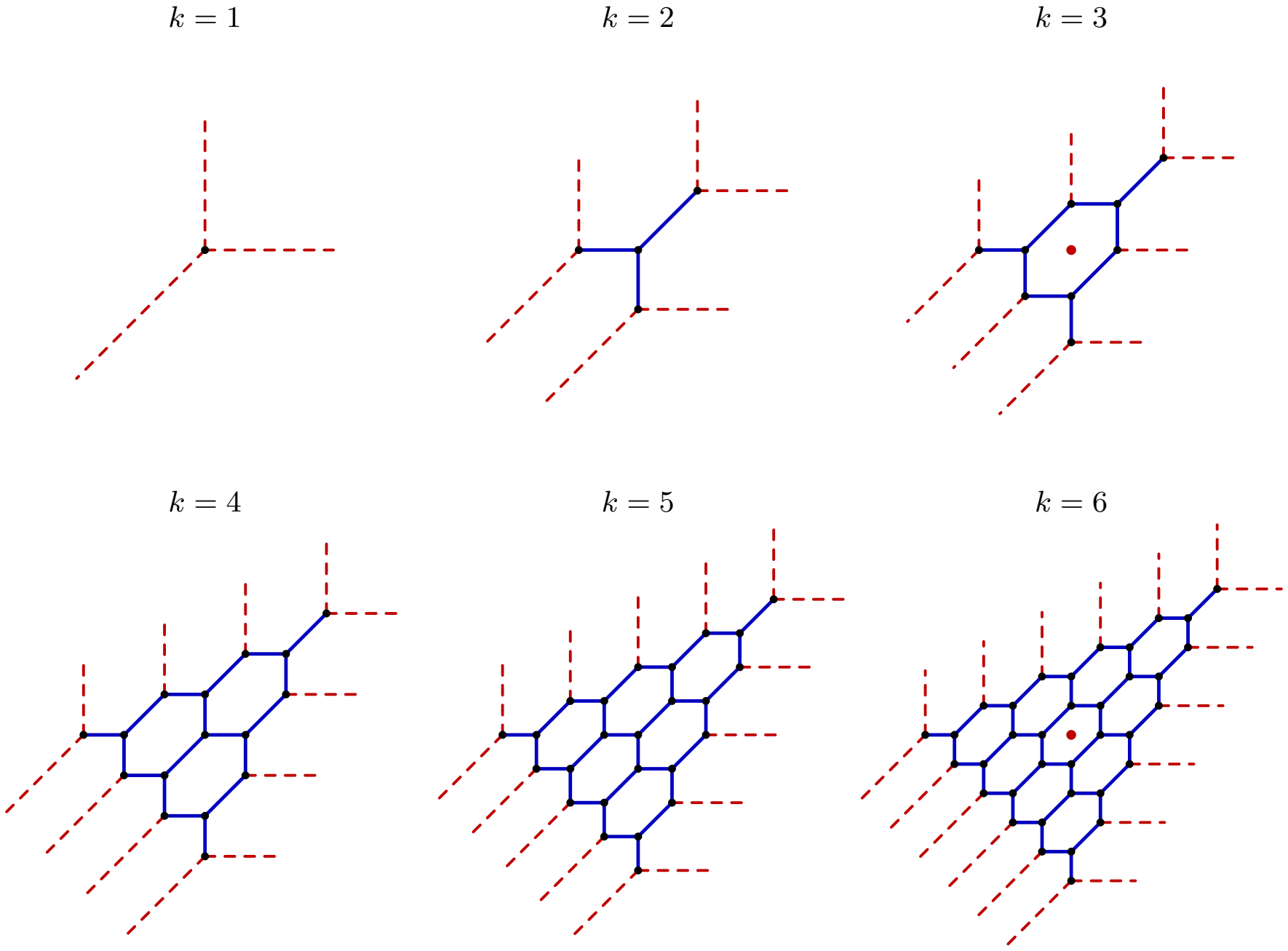

	By \textup{(v)}, the complement of $\mathfrak{D}_k$ in the plane is the disjoint union of finitely many open regions, bounded or unbounded, which we denote by $H_\alpha$. Figure~\ref{fig:discriminant_locus_k1to6} depicts $\mathfrak{D}_k$ in the slice $\{\eta = 0\}$ for $k = 1, \dots, 6$. We can see that $\mathfrak{D}_k$ exhibits a honeycomb structure composed of hexagons. At the corner $Q_0$, the three incident germs are the rays $\rho^{\mathrm{v}}_{0}$ and $\rho^{\mathrm{h}}_{0}$ and the diagonal arm $e^{\mathrm{d}}_{0,0}$; they bound three regions, of which $H_{\alpha_0}$ denotes the one between the two rays. The reflection $(\mu_1,\mu_2)\mapsto(\mu_2,\mu_1)$ fixes $Q_0$, exchanges the two rays, and preserves the diagonal arm, so $H_{\alpha_0}$ is its unique stable region at $Q_0$; it serves as the reference region in the gluing and in Proposition~\ref{prop:S3_fiber_action} of \S\ref{subsec:global_T2_S3}.
	
	\begin{remark}[The mod $3$ phenomenon at the origin]\label{rem:origin_mod3_strong}
		The origin is a node of $\mathfrak{D}_k$ if and only if $k\not\equiv0\pmod3$: for $k=3q+1$ it is $p^{(1)}_{q,q}$, and for $k=3q+2$ it is $p^{(2)}_{q,q}$. For $k=3q$ the six nodes
		\[
		\begingroup
		\renewcommand{\arraystretch}{1.3}
		\setlength{\arraycolsep}{14pt}
		\begin{array}{ccc}
			p^{(1)}_{q,q-1}=(0,1) &
			p^{(2)}_{q-1,q-1}=(1,1) &
			p^{(1)}_{q-1,q}=(1,0)
			\\[2pt]
			p^{(2)}_{q-1,q}=(0,-1) &
			p^{(1)}_{q,q}=(-1,-1) &
			p^{(2)}_{q,q-1}=(-1,0)
		\end{array}
		\endgroup
		\]
		are the six nodes, in clockwise order, of the bounded hexagon centred at the origin with sides on $\mu_1=\pm1$, $\mu_2=\pm1$ and $\mu_2-\mu_1=\pm1$. In particular the origin lies in its interior.
	\end{remark}
	
	We now describe the degeneration of the $\mathbb{T}^2$-fibers along $\mathfrak{D}_k$; the local computations are made in the reduction coordinates. Each node of $\mathfrak{D}_k$ is dual to a triangle of \eqref{eq:grid_triangulation}; write $v_1,v_2,v_3$ for the generators of the corresponding three-dimensional cone and $m_1,m_2,m_3\in M$ for the dual basis, $\langle m_r,v_s\rangle=\delta_{rs}$; these $m_r$ are precisely the primitive direction vectors of the three edges of $\mathcal{P}_k$ at the corresponding vertex exhibited above. The associated toric chart, isomorphic to $\mathbb{C}^3_{x_1,x_2,x_3}$, is given by
	\begin{equation}\label{eq:chart_coords_reduction}
		x_r=\prod_{\alpha\in\Lambda_k}z_\alpha^{\langle m_r,v_\alpha\rangle}.
	\end{equation}
	Indeed, $\langle m_r,v_{i,j}\rangle$ is a linear function of $(i,j,1)$, so the factor $\prod_\alpha\lambda_\alpha^{\langle m_r,v_\alpha\rangle}$ depends on $\lambda$ only through $\chi_\beta(\lambda)$; it is therefore $1$ for $\lambda\in N_\mathbb{C}=\ker\chi_\beta$, so \eqref{eq:chart_coords_reduction} descends to the quotient, and writing $t^m=t_1^{a}t_2^{b}t_3^{c}$ for $m=(a,b,c)\in M$ and $t=(t_1,t_2,t_3)\in(\mathbb{C}^*)^3$, the action \eqref{eq:residual_action} is diagonal in the chart:
	\begin{equation}\label{eq:chart_action}
		t\cdot x_r=t^{m_r}\,x_r.
	\end{equation}
	The crepant condition gives $m_1+m_2+m_3=m_\eta$ (both sides pair to $1$ with each $v_s$, and $v_1,v_2,v_3$ form a basis of $N$ by unimodularity), hence
	\begin{equation}\label{eq:eta_standard_form}
		\eta=x_1x_2x_3.
	\end{equation}
	For $t\in\mathbb{T}^2$ one has $t_3=1$, so \eqref{eq:chart_action} involves only the class $w_r$ of $m_r$ in $M/\mathbb{Z}m_\eta\cong\mathbb{Z}^2$: the $\mathbb{T}^2$-action is diagonal, $t\cdot x_r=t^{w_r}x_r$, with $w_1+w_2+w_3=0$. Explicitly, up to reordering, the weights at the nodes $p^{(1)}_{i,j}$ are $((-1,-1),(1,0),(0,1))$, and those at the nodes $p^{(2)}_{i,j}$ are  $((1,1),(-1,0),(0,-1))$.
	
	Over the meridian $2$-sphere of an edge $e$, meaning the boundary of a small $3$-ball transverse to $e$ in the base, the local $\mathbb{T}^2$-bundle is a principal $\mathbb{T}^2$-bundle, and we define
	\[
	\mathfrak d_e\ \in\ H^2(S^2;\mathbb{Z}^2)\cong\mathbb{Z}^2
	\]
	to be its first Chern class. Its value depends on two orientation conventions, which we fix once and for all: the basis $(\mathbf e_1,\mathbf e_2)$ of $\mathfrak t^2$ dual to the parametrization \eqref{eq:T2_as_kernel}, and the orientation $d\mu_1\wedge d\mu_2\wedge d\,\mathrm{Re}\,\eta\wedge d\,\mathrm{Im}\,\eta$ of the base $\mathbb{R}^2\times\mathbb{C}$; the transverse $3$-ball of an edge of direction class $(a,b)$ is oriented by contracting the base orientation with $a\partial_{\mu_1}+b\partial_{\mu_2}$, and the meridian sphere carries the boundary orientation.
	
	To compute $\mathfrak d_e$, suppose $e$ is dual to the face $\mathrm{cone}(v_i,v_j)$ of the cone considered above, with $l$ the remaining index, and work in the chart \eqref{eq:chart_coords_reduction}. Along the curve $\{x_i=x_j=0\}$ the isotropy subgroup of the $\mathbb{T}^2$-action is the circle
	\begin{equation}\label{eq:stabilizer}
		S^1=\bigl\{t\in\mathbb{T}^2\ \big|\ t^{w_l}=1\bigr\};
	\end{equation}
	since $w_i+w_j+w_l=0$ and $w_i,w_j$ form a basis of $\mathbb{Z}^2$, it acts on the normal coordinates with opposite unit weights, $(x_i,x_j)\mapsto(e^{-\sqrt{-1}\theta}x_i,e^{\sqrt{-1}\theta}x_j)$ for a suitable generator. The picture transverse to $e$ is the quotient of the normal slice $\mathbb{C}^2$ by this circle action, which is parametrized by the moment map of the action together with its generating invariant monomial:
	\[
	(\mu,\eta)=\Bigl(\tfrac12\bigl(|x_j|^2-|x_i|^2\bigr),\ x_ix_j\Bigr).
	\]
	Here $\mu$ is the base coordinate transverse to the edge in the $(\mu_1,\mu_2)$-plane, increasing in the direction of increasing modulus along the orbits of the complexified $\mathbb{C}^*$-action; and since $x_l\neq0$ along the stratum, the invariant $x_ix_j=\eta/x_l$ agrees with the base coordinate $\eta$ up to a nonvanishing factor. With the base oriented by $d\mu\wedge d\,\mathrm{Re}\,\eta\wedge d\,\mathrm{Im}\,\eta$, the Chern class of this circle bundle on the meridian sphere is $-1$, in accordance with the conventions of \S\ref{subsec:gh-ansatz}. With the sign conventions above, this computation gives
	\begin{equation}\label{eq:de_convention}
		\mathfrak d_e=(b,-a)
	\end{equation}
	for an edge of direction class $(a,b)$; explicitly, for the three direction classes of \eqref{eq:bounded_edges_explicit} and \eqref{eq:noncompact_rays_explicit},
	\begin{equation}\label{eq:de_families}
		\mathfrak d_{e^{\mathrm{v}}}=\mathbf e_1,\qquad
		\mathfrak d_{e^{\mathrm{h}}}=-\mathbf e_2,\qquad
		\mathfrak d_{e^{\mathrm{d}}}=\mathbf e_2-\mathbf e_1.
	\end{equation}
	We therefore obtain the following balancing condition:
	
	\begin{proposition}[Balancing condition]\label{lem:balance_condition}
		At every node $v$ of $\mathfrak{D}_k$,
		\begin{equation}\label{eq:balanced_one_cycle}
			\sum_{e\ni v}\mathfrak d_e=0,
		\end{equation}
		the sum being over the three edges incident to $v$, each $\mathfrak d_e$ computed with the conventions above.
	\end{proposition}
	
	The exceptional divisors change not only the local monodromy around each edge,
	but also the global combinatorial structure of the discriminant locus $\mathfrak{D}_k$,
	and with it the global Chern class. Locally, near each edge, the Chern class is
	of Hopf type; the content of Proposition~\ref{lem:balance_condition} is that the
	balance condition assembles these local Hopf invariants into a single global
	class. Indeed, by \eqref{eq:balanced_one_cycle}, the formal sum
	$\sum_e \mathfrak d_e[e]$ is a $\mathbb Z^2$-valued $1$-cycle on the one-point
	compactification $\widehat{\mathfrak{D}}_k$. At the compactification point the noncompact
	rays contribute trivially to the boundary: each of the three ray directions occurs
	on $k$ rays, and the three charges in \eqref{eq:de_families} sum to zero. Writing
	$B_k=(\mathbb R^2\times\mathbb C)\setminus\mathfrak{D}_k$, Alexander
	duality (see \cite{Hatcher}) gives
	\begin{equation}\label{eq:Alexander_local}
		H^2(B_k;\mathbb Z)
		\cong H_1(\widehat{\mathfrak{D}}_k;\mathbb Z)
		\cong \mathbb Z^{k(k+3)/2},
	\end{equation}
	so this cycle defines a class in $H^2(B_k;\mathbb{Z}^2)$.
	Principal $\mathbb{T}^2$-bundles over $B_k$ are classified by
	their first Chern class, and the class defined by $\sum_e\mathfrak d_e[e]$
	evaluates to $\mathfrak d_e$ on the meridian $2$-sphere of each edge $e$; it is
	therefore precisely the first Chern class of the $\mathbb{T}^2$-bundle,
	which is thus determined completely by the collection $\{\mathfrak d_e\}$.

	\subsection{The global singular \texorpdfstring{$\mathbb{T}^2$}{T2}-bundle and the \texorpdfstring{$S_3$}{S3} action}
	\label{subsec:global_T2_S3}
	
	In this subsection we use the degeneration data of \S\ref{subsec:discriminant_locus_Gammak} to realize $\mathcal N$ as an explicit singular $\mathbb{T}^2$-bundle, and we equip its regular part with an explicit $S_3$-action. This constructs the \emph{topological skeleton} of the paper: the Gibbons--Hawking ansatz of the next chapter depends only on the topology of $\mathcal{N}$, and in \S\ref{subsec:GH_holomorphic_vertex_equivariant_smoothing} the complex structure produced by the GH ansatz is proved to be biholomorphic to that of the crepant resolution.
	
	Recall from \eqref{eq:root_set} that $\mathfrak S$ denotes the set of roots of $\AffP$. For each $\eta_*=\pm\eta_i\in\mathfrak S$ we place the graph of Proposition~\ref{prop:Gamma_geometry}, taken with $k=k_i$, in the plane over $\eta_*$, and denote it by
	\[
	\mathfrak D_{\eta_*}:=\mathfrak D_{k_i}\times\{\eta_*\}
	\subset \mathbb{R}^2_{\mu_1,\mu_2}\times\mathbb{C}_\eta .
	\]
	The total discriminant locus and the regular base are
	\begin{equation}\label{eq:global_discriminant}
		\mathfrak D=\bigcup_{\eta_*\in\mathfrak S}\mathfrak D_{\eta_*},
		\qquad
		B=\bigl(\mathbb{R}^2_{\mu_1,\mu_2}\times\mathbb{C}_\eta\bigr)\setminus\mathfrak D .
	\end{equation}
	Fix $\discr>0$ such that the disks
	\begin{equation}\label{eq:disks_D_eta}
		\mathbb{D}_{\eta_*}=\bigl\{\eta\in\mathbb{C}\ \big|\ |\eta-\eta_*|<\discr\bigr\},
		\qquad \eta_*\in\mathfrak S,
	\end{equation}
	are pairwise disjoint, and on each punctured disk $\mathbb{D}_{\eta_*}\setminus\{\eta_*\}$ denote by
	\[
	u_{\eta_*}:=\frac{\eta-\eta_*}{|\eta-\eta_*|}
	\qquad
	\bigl(\text{so that }u_{\eta_*}^{-1}=\bar u_{\eta_*}\bigr)
	\]
	the unit phase of the local coordinate $\eta-\eta_*$.

	Over $\mathbb{C}\setminus\mathfrak S$, the variety $\Aff$ is smooth and $\pi$ is an isomorphism. The fiber over $\eta$ is $\{z_0z_1z_2=\AffP(\eta)\}\cong(\mathbb{C}^*)^2$, and the action \eqref{eq:T2_action} on it is free because all three coordinates are nonzero. The map $x\mapsto\bigl(\mu_1(x),\mu_2(x),\eta(x)\bigr)$, where $\mu_r=\tfrac12\bigl(|z_r|^2-|z_0|^2\bigr)$ for $r=1,2$, is constant on the $\mathbb{T}^2$-orbits and separates them: for fixed $(\mu_1,\mu_2,\eta)$, the squared modulus $|z_0|^2$ is the unique solution of $t(t+2\mu_1)(t+2\mu_2)=|\AffP(\eta)|^2$ in the range $t>\max(0,-2\mu_1,-2\mu_2)$, where the left-hand side is strictly increasing, while the remaining phases form a single free $\mathbb{T}^2$-orbit. Continuity of the inverse follows from the strict monotonicity of the cubic and its continuous dependence on the parameters. Thus the orbit space over $\mathbb{C}\setminus\mathfrak S$ is identified with $\mathbb{R}^2\times(\mathbb{C}\setminus\mathfrak S)$. Over a disk $\mathbb{D}_{\eta_*}$, the $\mathbb{T}^2$-equivariant biholomorphism \eqref{eq:local_chart} identifies $\mathcal{N}|_{\mathbb{D}_{\eta_*}}$ with an open subset of the local grid resolution $\widehat\Aff_{k_i}$, and \eqref{eq:quotient_homeo} identifies the orbit space with $\mathbb{R}^2\times\mathbb{D}_{\eta_*}$, compatibly over $\mathbb{C}$ with the coordinate $\eta-\eta_*$. On each overlap the two identifications differ by a self-homeomorphism of $\mathbb{R}^2\times(\mathbb{D}_{\eta_*}\setminus\{\eta_*\})$ of the form $(v,\eta)\mapsto(g_\eta(v),\eta)$; hence the above charts form a fiber bundle atlas for the orbit space over $\mathbb{C}$ with fiber $\mathbb{R}^2$. Since $\mathbb{C}$ is contractible, this bundle is trivial, and we fix an identification $\mathcal{N}/\mathbb{T}^2\cong\mathbb{R}^2\times\mathbb{C}$ over $\mathbb{C}$.

	By abuse of notation, we write
	\[
	\pi\colon\mathcal N\longrightarrow\mathcal N/\mathbb{T}^2\cong\mathbb{R}^2\times\mathbb{C}
	\]
	for the orbit projection and $\mathcal N_{\mathrm{reg}}:=\pi^{-1}(B)$ for the regular part of $\mathcal N$. Over each plane $\mathbb{R}^2\times\{\eta_*\}$ the fiber dichotomy of \eqref{eq:quotient_homeo} applies; the action is therefore free exactly over $B$, and since a free action of a compact Lie group on a smooth manifold admits equivariant slices,
	\begin{equation}\label{def:T2bundle}
		\pi\colon\mathcal N_{\mathrm{reg}}\longrightarrow B
	\end{equation}
	is a principal $\mathbb{T}^2$-bundle with discriminant locus $\mathfrak D$.
	
	Its first Chern class is the direct sum of the local classes. Indeed, the one-point compactification of $\mathfrak D$ in $S^4\supset\mathbb{R}^2\times\mathbb{C}$ is the wedge of the compactified graphs $\widehat{\mathfrak D}_{k_i}$ at the compactification point, so Alexander duality, together with \eqref{eq:Alexander_local}, gives
	\begin{equation}\label{eq:H2_rank_global}
		H^2(B;\mathbb{Z})
		\cong
		\bigoplus_{\eta_*\in\mathfrak S}H_1\bigl(\widehat{\mathfrak D}_{k_i};\mathbb{Z}\bigr),
		\qquad
		\operatorname{rank}_{\mathbb{Z}}H^2(B;\mathbb{Z})
		=
		\sum_{\eta_*\in\mathfrak S}\frac{k_i(k_i+3)}2 .
	\end{equation}
	A class in $H^2(B;\mathbb{Z}^2)$ is thus a $\mathbb{Z}^2$-valued $1$-cycle on each compactified graph, detected by its values on the meridian $2$-spheres of the edges. Each such sphere lies in the local piece over some $\mathbb{D}_{\eta_*}$, where the bundle is the regular part of the local grid resolution $\widehat\Aff_{k_i}$; its first Chern class on that piece is therefore the class computed in \S\ref{subsec:discriminant_locus_Gammak}, which evaluates to $\mathfrak d_e$ on the meridian sphere of each edge $e$. Since this holds for every edge, we have
	\begin{equation}\label{eq:global_c1_sum}
		c_1\bigl(\mathcal N_{\mathrm{reg}}\bigr)=\bigoplus_{\eta_*\in\mathfrak S}c_{1,\eta_*}
		\in H^2(B;\mathbb{Z}^2),
	\end{equation}
	where $c_{1,\eta_*}$ is dual, under Alexander duality, to the balanced $1$-cycle $\sum_{e}\mathfrak d_e[e]$ on $\widehat{\mathfrak D}_{k_i}$. Principal $\mathbb{T}^2$-bundles over $B$ are classified by their first Chern class, so the collection $\{\mathfrak d_e\}$ determines the bundle up to isomorphism; the explicit cocycle constructed below is therefore not an ansatz, but a presentation of $\mathcal N_{\mathrm{reg}}$ itself.
	
	We now give this presentation explicitly. First cover $(\mathbb{R}^2\times\mathbb{D}_{\eta_*})\setminus\mathfrak D_{\eta_*}$ by the open sets
	\[
	\topoU_\alpha^{(\eta_*)}=\bigl(\mathbb{R}^2\times(\mathbb{D}_{\eta_*}\setminus\{\eta_*\})\bigr)\cup\bigl(H_\alpha\times\{\eta_*\}\bigr),
	\qquad
	\text{$H_\alpha$ a region of $\mathbb{R}^2\setminus\mathfrak D_{k_i}$,}
	\]
	so that two distinct charts meet exactly in $\mathbb{R}^2\times(\mathbb{D}_{\eta_*}\setminus\{\eta_*\})$. Orient every edge of the graph by its direction vector, one of $(1,0)$, $(0,1)$, $(-1,-1)$. If $e$ separates the regions $H_\alpha,H_\beta$, with $H_\alpha$ on the counterclockwise side and $H_\beta$ on the clockwise side of the directed edge, define on the overlap of the corresponding open sets the transition function
	\begin{equation}\label{eq:local_transition_global}
		h^{(\eta_*)}_{\alpha\beta}(\eta)
		=
		\bigl(u_{\eta_*}^{\mathfrak{d}_e^1},\ u_{\eta_*}^{\mathfrak{d}_e^2}\bigr)
		=:
		u_{\eta_*}^{\mathfrak d_e},
	\end{equation}
	with the sign forced by the normalization of \S\ref{subsec:discriminant_locus_Gammak}. With this convention, the transition functions are oriented by
	$
	\lambda_\beta=h_{\alpha\beta}\cdot\lambda_\alpha.
	$
	For nonadjacent regions the transition function is the product of the factors \eqref{eq:local_transition_global} along any connecting path, and the cocycle condition $h_{\alpha\beta}h_{\beta\gamma}=h_{\alpha\gamma}$ follows from the balancing condition \eqref{eq:balanced_one_cycle}.
	
	Set $\topoU_C=\mathbb{R}^2\times(\mathbb{C}\setminus\mathfrak S)$; together with the charts of all copies it covers $B$. Each chart $\topoU_\alpha^{(\eta_*)}$ is simply connected, each overlap within a single copy is homotopy equivalent to a circle, and $\topoU_C$ to a wedge of circles, one for each root of $\AffP$; in particular $H^2(\,\cdot\,;\mathbb{Z}^2)$ vanishes on every chart and every overlap, so the transition functions constitute the complete gluing datum.
	
	The gluing with $\topoU_C$ is pinned down by identifying its trivialization with that of the charts over the reference region $H_{\alpha_0}$, namely the corner region at $Q_0$ defined after Proposition~\ref{prop:Gamma_geometry}. Thus the transition function between $\topoU_C$ and $\topoU_\alpha^{(\eta_*)}$ is taken to be $h^{(\eta_*)}_{\alpha_0\alpha}$, the one extending across the slice over $H_{\alpha_0}$. The cocycle condition on triple overlaps involving $\topoU_C$ then reduces to the corresponding condition within each copy; replacing the reference region changes the gluing only by a change of trivialization over $\topoU_C$. Hence the assembled bundle is independent of this choice.
	
	By \eqref{eq:local_transition_global} the cocycle evaluates to $\mathfrak d_e$ on the meridian $2$-sphere of each edge $e$, hence represents the class \eqref{eq:global_c1_sum}; since principal $\mathbb{T}^2$-bundles over $B$ are classified by their first Chern class, the principal
	bundle assembled above is isomorphic to $\mathcal N_{\mathrm{reg}}$ in \eqref{def:T2bundle}.
	
	\begin{remark}\label{rmk:metric_vs_topology}
		The parameters \eqref{eq:Kahler_parameters} determine only the planar embedding of the graph $\mathfrak D_k$; any variation of them that preserves the topology of $\mathcal N$ is therefore topologically immaterial. Their influence on the metric structure constructed from $\mathcal N$ is discussed in the end of \S \ref{subsec:linearized_GH_general_k}.
	\end{remark}
	
	We now equip $\mathcal N_{\mathrm{reg}}$ with an $S_3$-action. On the base $\mathbb{R}^2\times\mathbb{C}$, set
	\begin{equation}\label{eq:base_S3_global}
		\tau_B(\mu_1,\mu_2,\eta)=(-\mu_2,\ \mu_1-\mu_2,\ \eta),
		\qquad
		\sigma_B(\mu_1,\mu_2,\eta)=(\mu_2,\ \mu_1,\ -\eta);
	\end{equation}
	these satisfy $\tau_B^3=\sigma_B^2=\mathrm{id}$ and $\sigma_B\tau_B\sigma_B=\tau_B^2$, and therefore generate an $S_3$-action on $\mathbb{R}^2\times\mathbb{C}$. By the combinatorial data in Proposition~\ref{prop:Gamma_geometry}, the discriminant locus $\mathfrak{D}$ is invariant under this action; $\tau_B$ preserves each copy, while $\sigma_B$ exchanges the copies at $\eta_*$ and $-\eta_*$. Since the fiber lattice is dual to the lattice of the moment plane, equivariance forces the fiber linearizations to be the contragredients of the planar linear parts; these are the integral matrices
	\begin{equation}\label{eq:lattice_maps_AC}
		\mathcal{A}_\tau=\begin{pmatrix}-1&-1\\[2pt]1&0\end{pmatrix},
		\qquad
		\mathcal{A}_\sigma=\begin{pmatrix}0&1\\[2pt]1&0\end{pmatrix},
	\end{equation}
	the planar parts of \eqref{eq:base_S3_global} being $\mathcal{A}_\tau^{-T}$ and $\mathcal{A}_\sigma^{-T}=\mathcal{A}_\sigma$. One checks that $\mathcal{A}_\tau^3=\mathcal{A}_\sigma^2=\mathrm{id}$ and $\mathcal{A}_\sigma\mathcal{A}_\tau\mathcal{A}_\sigma=\mathcal{A}_\tau^2$, and that
	\begin{equation}\label{eq:Atau_cubic}
		\mathcal{A}_\tau^2+\mathcal{A}_\tau+I=0,
		\qquad\text{so } I+\mathcal{A}_\tau=-\mathcal{A}_\tau^2 \text{ is invertible over } \mathbb{Z}.
	\end{equation}
	
	The degeneration vectors transform as
	\begin{equation}\label{eq:d_transform}
		\mathfrak d_{\tau(e)}=\mathcal{A}_\tau\,\mathfrak d_e,
		\qquad
		\mathfrak d_{\sigma(e)}=-\mathcal{A}_\sigma\,\mathfrak d_e .
	\end{equation}
	The sign in the second identity is genuine, not a convention: $\sigma_B$ is a reflection of the moment plane, and the quarter-turn $(a,b)\mapsto(b,-a)$ identifying edge directions with degeneration directions conjugates a reflection to its negative, as is checked directly on the three direction classes.
	
	We now lift the $S_3$-action to the entire $\mathbb{T}^2$-principal bundle $\mathcal N_{\mathrm{reg}}$.
	
	\begin{proposition}\label{prop:S3_fiber_action}
		The base action \eqref{eq:base_S3_global} lifts to a fiber-preserving $S_3$-action on $\mathcal N_{\mathrm{reg}}$: there are lifts $\tau,\sigma$ of the generators, satisfying the $S_3$-relations $\tau^3=\sigma^2=\mathrm{id}$ and $\sigma\tau\sigma=\tau^2$, whose fiber parts on the charts $\topoU_\alpha^{(\eta_*)}$ are given by
		\begin{equation}\label{eq:tau_fibre_global}
			\tau(\lambda_1,\lambda_2)_\alpha
			=
			\bigl(\lambda_1^{-1}\lambda_2^{-1},\ \lambda_1\bigr)_{\tau(\alpha)},
		\end{equation}
		and, with chart-dependent signs $v_\alpha=(v_\alpha^1,v_\alpha^2)\in(\mathbb{Z}/2)^2$, by
		\begin{equation}\label{eq:sigma_fibre_parity}
			\sigma(\lambda_1,\lambda_2)_\alpha
			=
			\bigl((-1)^{v_\alpha^1}\lambda_2,\ (-1)^{v_\alpha^2}\lambda_1\bigr)_{\sigma(\alpha)}.
		\end{equation}
		On the copy at a root of multiplicity $k_i$ the signs are determined by the rule
		\begin{equation}\label{eq:sigma_edge_rule_statement}
			v_\beta-v_\alpha\equiv\mathfrak d_{\sigma(e)}\pmod 2
			\qquad\text{across every edge } e \text{ separating } H_\alpha,H_\beta
		\end{equation}
		together with the value $v_{\alpha_0}\equiv(k_i,k_i)\pmod2$ on the reference region $H_{\alpha_0}$ of the copy. If $k_0=0$, so that $0\notin\mathfrak S$, then in the $\topoU_C$-coordinates over a neighborhood of $\eta=0$ the action is given by the sign-free formulas $\tau(\lambda_1,\lambda_2)=(\lambda_1^{-1}\lambda_2^{-1},\lambda_1)$ and $\sigma(\lambda_1,\lambda_2)=(\lambda_2,\lambda_1)$.
	\end{proposition}
	
	\begin{proof}
		Here and below, an integral matrix $M=(m_{ij})\in\mathrm{GL}(2,\mathbb{Z})$ acts on the fiber torus not linearly but through exponents,
		\begin{equation}\label{eq:matrix_action_exponents}
			M\cdot(\lambda_1,\lambda_2):=\bigl(\lambda_1^{m_{11}}\lambda_2^{m_{12}},\ \lambda_1^{m_{21}}\lambda_2^{m_{22}}\bigr),
		\end{equation}
		so that, for instance, $u^{M\mathfrak d}=M\cdot u^{\mathfrak d}$ for $u\in\mathbb{C}^*$ and $\mathfrak d\in\mathbb{Z}^2$, and \eqref{eq:tau_fibre_global} is the map $\lambda\mapsto\mathcal{A}_\tau\cdot\lambda$. Write $\alpha\mapsto\tau(\alpha)$ and $\alpha\mapsto\sigma(\alpha)$ for the induced permutations of the regions: $\tau$ permutes the regions within each copy, while $\sigma$ sends those of the copy at $\eta_*$ to those at $-\eta_*$; the subscripts $(\,)_{\tau(\alpha)}$ and $(\,)_{\sigma(\alpha)}$ always refer to the corresponding target charts. 
		
		Both formulas are given chart by chart, and such a map is well defined only if it commutes with the transition functions, and it suffices to check it across a single edge: the transition function between nonadjacent charts is the product of the factors \eqref{eq:local_transition_global} along a connecting path, and a map commuting with each factor commutes with their product.
		
		For $\tau$ the commutation is immediate: $\tau_B$ fixes $\eta$, hence every phase factor $u_{\eta_*}$, so across an edge $e$ separating $H_\alpha$ from $H_\beta$
		\[
		\tau\bigl(h^{(\eta_*)}_{\alpha\beta}\cdot\lambda\bigr)
		=u_{\eta_*}^{\mathcal{A}_\tau\mathfrak d_e}\cdot\mathcal{A}_\tau\lambda
		=u_{\eta_*}^{\mathfrak d_{\tau(e)}}\cdot\mathcal{A}_\tau\lambda
		=h^{(\eta_*)}_{\tau(\alpha)\tau(\beta)}\cdot\tau(\lambda),
		\]
		by the exponent action \eqref{eq:matrix_action_exponents} and the transformation law \eqref{eq:d_transform}; this is exactly the required commutation, and $\tau^3=\mathrm{id}$ follows from $\mathcal{A}_\tau^3=\mathrm{id}$.
		
		For $\sigma$ the chartwise formula is not automatically well defined: $\sigma_B$ sends $\eta$ to $-\eta$, while the transition functions \eqref{eq:local_transition_global} depend on $\eta$ through the phase factors $u_{\eta_*}$, and the signs $v_\alpha$ are included precisely to restore the commutation. From
		\begin{equation}\label{eq:sigma_phase_pushforward}
			(\sigma_B)_*\,u_{\eta_*}=-u_{-\eta_*},
		\end{equation}
		and from the fact that $\sigma_B$ exchanges the counterclockwise and clockwise sides of every directed edge, so that the transition function of the target copy enters through the reverse crossing, one obtains, writing $h^{(+)}$ and $h^{(-)}$ for the cocycles of the copies at $\eta_*$ and $-\eta_*$ and using \eqref{eq:d_transform} and \eqref{eq:matrix_action_exponents},
		\begin{equation}\label{eq:sigma_pushforward_cocycle}
			(\sigma_B)_*\,h^{(+)}_{\alpha\beta}
			=\bigl(-u_{-\eta_*}\bigr)^{\mathfrak d_e}
			=(-1)^{\mathfrak d_e}\cdot\mathcal{A}_\sigma\,h^{(-)}_{\sigma(\alpha)\sigma(\beta)} .
		\end{equation}
		The commutation of \eqref{eq:sigma_fibre_parity} with the transition functions across $e$ thus reads
		\[
		h^{(-)}_{\sigma(\alpha)\sigma(\beta)}\cdot(-1)^{v_\alpha}\,\mathcal{A}_\sigma\cdot\lambda
		=
		(-1)^{v_\beta}\,\mathcal{A}_\sigma\bigl((\sigma_B)_*\,h^{(+)}_{\alpha\beta}\cdot\lambda\bigr),
		\]
		both sides being fiber coordinates over the image chart $\topoU_{\sigma(\beta)}$, the pushforward evaluating the original transition function at the image point. By \eqref{eq:sigma_pushforward_cocycle} the powers of $u_{-\eta_*}$ cancel exactly, leaving precisely the sign rule \eqref{eq:sigma_edge_rule_statement}. Hence $\sigma$ is well defined if and only if the signs satisfy \eqref{eq:sigma_edge_rule_statement} on every edge. The only obstruction is the sum of the parities $\mathfrak d_{\sigma(e)}\bmod2$ along a closed loop of regions; the small loops around the nodes generate the first homology of the region adjacency graph, and around each node the three degeneration vectors sum to zero by \eqref{eq:balanced_one_cycle}. The signs are therefore unique up to one overall constant per copy, fixed once the value on one region is prescribed.
		
		Next we choose these constants so that the $S_3$-relations hold: on the copy of multiplicity $k_i$ we prescribe
		\[
		v_{\alpha_0}\equiv(k_i,k_i)\pmod{2}
		\]
		on the reference region, and determine the remaining signs of that copy by \eqref{eq:sigma_edge_rule_statement}; this applies to every copy alike (when $k_0=0$, no copy is fixed and only exchanged pairs occur).
		
		Squaring \eqref{eq:sigma_fibre_parity}, the relation $\sigma^2=\mathrm{id}$ reads $v_{\alpha}\equiv\mathcal{A}_\sigma v_{\sigma(\alpha)}$. Both $v_\alpha$ and $\mathcal{A}_\sigma v_{\sigma(\alpha)}$ solve \eqref{eq:sigma_edge_rule_statement}: across an edge $e$ separating $H_\alpha$ from $H_\beta$,
		\[
		\mathcal{A}_\sigma v_{\sigma(\beta)}-\mathcal{A}_\sigma v_{\sigma(\alpha)}
		\equiv\mathcal{A}_\sigma\mathfrak d_{\sigma(\sigma(e))}
		=\mathcal{A}_\sigma\mathfrak d_e
		\equiv\mathfrak d_{\sigma(e)}\pmod 2,
		\]
		by \eqref{eq:d_transform} applied twice. They agree on the reference region: $\sigma$ sends the reference region of a copy to that of the paired copy, which has the same multiplicity and hence the same prescribed value $(k_i,k_i)$, and to itself on a fixed copy, since $\sigma_B$ fixes the corner node $Q_0$; moreover $\mathcal{A}_\sigma(k_i,k_i)=(k_i,k_i)$. By the uniqueness just noted the two solutions coincide, so $\sigma^2=\mathrm{id}$.
		
		For the braid relation let $\Delta_i$ denote the exponent of the transition function $h^{(\eta_*)}_{\alpha_0,\tau(\alpha_0)}$: a path between these regions crosses the $k_i$ noncompact rays of a single direction class in a uniform sense, each crossing contributing $-\mathbf e_1$, so
		\begin{equation}\label{eq:corner_exponent}
			\Delta_i=(-k_i,0).
		\end{equation}
		Composing \eqref{eq:tau_fibre_global} and \eqref{eq:sigma_fibre_parity}, the braid relation $\sigma\tau\sigma=\tau^2$ amounts to
		\begin{equation}\label{eq:braid_sign_rule}
			v_{\tau\sigma(\alpha)}\equiv R\,v_\alpha\pmod 2,
			\qquad
			R=\begin{pmatrix}1&0\\1&1\end{pmatrix}\equiv \mathcal{A}_\sigma\mathcal{A}_\tau \pmod 2 .
		\end{equation}
		The defect $D(\alpha):=v_{\tau\sigma(\alpha)}-R\,v_\alpha$ is constant on each copy, since across an edge it changes by $\mathfrak d_{\sigma\tau\sigma(e)}-R\,\mathfrak d_{\sigma(e)}\equiv0$ by \eqref{eq:sigma_edge_rule_statement} and \eqref{eq:d_transform}; and as $\tau\sigma(\alpha_0)$ is the $\tau$-image of the reference region of the paired copy (the same copy, if the copy is fixed), the sign rule integrates along the path above to
		\[
		v_{\tau\sigma(\alpha_0)}\equiv(k_i,k_i)+\mathcal{A}_\sigma\Delta_i\equiv(k_i,k_i)+(0,k_i)\equiv R\,v_{\alpha_0}\pmod 2,
		\]
		so $D\equiv0$ and the braid relation holds.
		
		It remains to define the action over the part of the base covered only by the chart $\topoU_C$. Transport the chart formulas to the $\topoU_C$-coordinates by the gluing $h^{(\eta_*)}_{\alpha_0\alpha}$: writing $\delta_\alpha$ for its exponent, so that the sign rule integrates to $v_\alpha\equiv(k_i,k_i)+\mathcal{A}_\sigma\delta_\alpha\pmod2$, the identity \eqref{eq:sigma_pushforward_cocycle} telescopes along a connecting path to
		\[
		(\sigma_B)_*\,h^{(\eta_*)}_{\alpha_0\alpha}
		=(-1)^{\delta_\alpha}\cdot\mathcal{A}_\sigma\,h^{(-)}_{\sigma(\alpha_0)\sigma(\alpha)},
		\]
		and the transport of \eqref{eq:sigma_fibre_parity} becomes, independently of $\alpha$,
		\begin{equation}\label{eq:sigma_UC_local}
			\lambda\longmapsto
			\bigl((-1)^{k_i}\lambda_2,\ (-1)^{k_i}\lambda_1\bigr),
		\end{equation}
		the factors $\mathcal{A}_\sigma h^{(\eta_*)}_{\alpha_0\alpha}$ cancelling and the signs $(-1)^{v_\alpha}$ and $(-1)^{\mathcal{A}_\sigma\delta_\alpha}$ compensating each other; the pinning at the reference region enters essentially here, since $\sigma(\alpha_0)$ is again the reference region of the target copy. Similarly the exponent of $h^{(\eta_*)}_{\alpha_0,\tau(\alpha)}$ is $\Delta_i+\mathcal{A}_\tau\delta_\alpha$ by \eqref{eq:d_transform}, so the transport of \eqref{eq:tau_fibre_global} is
		\begin{equation}\label{eq:tau_UC_local}
			\lambda\longmapsto u_{\eta_*}^{-\Delta_i}\cdot\mathcal{A}_\tau\lambda .
		\end{equation}
		By construction the transported maps agree with the chart formulas on every overlap.
		
		Finally, extend over the part of $\topoU_C$ covered by no chart $\topoU_\alpha^{(\eta_*)}$. In the $\topoU_C$-coordinates the lifts take the form
		\[
		\lambda\longmapsto\psi(\eta)\cdot\mathcal{A}_\sigma\lambda,
		\qquad
		\lambda\longmapsto\varphi(\eta)\cdot\mathcal{A}_\tau\lambda,
		\]
		with smooth $\mathbb T^2$-valued functions $\psi=(\psi_1,\psi_2)$ and $\varphi=(\varphi_1,\varphi_2)$ on $\mathbb C\setminus\mathfrak S$, prescribed near a root of multiplicity $k_i$ according to \eqref{eq:sigma_UC_local} and \eqref{eq:tau_UC_local} by
		\[
		\psi=\bigl((-1)^{k_i},(-1)^{k_i}\bigr),
		\qquad
		\varphi=u_{\eta_*}^{-\Delta_i}.
		\]
		A direct composition shows that the relations amount to scalar conditions on these functions: $\tau^3=\mathrm{id}$ holds for arbitrary $\varphi$ by \eqref{eq:Atau_cubic}; $\sigma^2=\mathrm{id}$ amounts to
		\begin{equation}\label{eq:sigma2_psi}
			\psi_1(\eta)\,\psi_2(-\eta)=1
		\end{equation}
		(the second component gives the same identity at $-\eta$); and $\sigma\tau\sigma=\tau^2$ amounts to
		\begin{equation}\label{eq:braid_psi_varphi}
			\psi_1(\eta)\,\psi_1(-\eta)\,\varphi_2(\eta)\,\varphi_2(-\eta)=1,
			\qquad
			\psi_1(\eta)\,\psi_2(\eta)\,\varphi_1(\eta)\,\varphi_2(\eta)=\psi_2(-\eta)\,\varphi_1(-\eta).
		\end{equation}		
		
		By \eqref{eq:corner_exponent} the prescribed $\varphi$ equals $\bigl(u_{\eta_*}^{k_i},1\bigr)$ near every root, so take $\varphi_2\equiv1$, and take $\psi_1=\psi_2=\psi$ with $\psi=(-1)^{k_0}e^{\sqrt{-1}F}$, where $F$ is a smooth odd real-valued function on $\mathbb C\setminus\mathfrak S$ equal to $(k_i-k_0)\pi$ or  $-(k_i-k_0)\pi$ near $\eta_i$ for $i\ge1$ with $k_i>0$, and vanishing near original and outside a large disc. Such a function is obtained by taking a linear combination of the differences between cutoffs at the representatives $\eta_i$ and their reflections. Then $\psi=(-1)^{k_i}$ near each root of multiplicity $k_i$, $\psi=(-1)^{k_0}$ for $|\eta|$ large, and $\psi(\eta)\,\psi(-\eta)=1$ identically, so \eqref{eq:sigma2_psi} and the first identity of \eqref{eq:braid_psi_varphi} hold, and the second reduces to
		\begin{equation}\label{eq:varphi1_equation}
			\varphi_1(\eta)\,\psi(\eta)^3=\varphi_1(-\eta).
		\end{equation}
		Choose a smooth $S^1$-valued function $G$ on $\mathbb C\setminus\mathfrak S$ equal to $u_{\eta_*}^{k_i}$ near each root of multiplicity $k_i$, equal to $(\eta/|\eta|)^{\mathK}$ for $|\eta|$ sufficiently large, and with $G\equiv1$ near $0$ when $k_0=0$; this is possible, the puncture loops freely generating $H^1(\mathbb C\setminus\mathfrak S;\mathbb Z)$, so that the local prescriptions are independent and the winding number at infinity is $\sum_ik_i=\mathK$ on both sides. Writing $\varphi_1=G\,H$ with $H(-\eta)=H(\eta)^{-1}$, \eqref{eq:varphi1_equation} becomes
		\begin{equation}\label{eq:HGrelatrion}
			H(\eta)^2=\psi(\eta)^{-3}\,\frac{G(-\eta)}{G(\eta)}.
		\end{equation}
		The right side is identically $1$ near every root of $\AffP$: there $\psi=(-1)^{k_i}$ and, by \eqref{eq:sigma_phase_pushforward}, $G(-\eta)=\bigl(-u_{\eta_*}(\eta)\bigr)^{k_i}=(-1)^{k_i}G(\eta)$; it is also $1$ near $0$ when $k_0=0$; and for $|\eta|$ large it equals $(-1)^{-3k_0}(-1)^{\mathK}=1$, since $\mathK=k_0+2\sum_{i\ge1}k_i\equiv k_0\pmod2$.

		The right-hand side therefore extends to a smooth $S^1$-valued function on $\mathbb C$, and admits a smooth real-valued logarithm $\Theta$, unique up to an additive constant in $2\pi\mathbb Z$; we normalize $\Theta$ to vanish near original. The substitution $\eta\mapsto-\eta$ sends the right-hand side to its inverse, so $e^{\sqrt{-1}(\Theta(-\eta)+\Theta(\eta))}=1$; since $\mathbb C$ is connected, $\Theta(-\eta)+\Theta(\eta)$ is a constant in $2\pi\mathbb Z$, and the normalization forces this constant to be $0$. Thus $\Theta$ is odd, and $H:=e^{\sqrt{-1}\Theta/2}$ satisfies $H(-\eta)=H(\eta)^{-1}$. Finally, for $|\eta|$ large the right-hand side equals $1$, so $\Theta$ is constant on the exterior of a disc; as this region is connected and invariant under $\eta\mapsto-\eta$, oddness forces the constant to be $0$. Hence $H\equiv1$ and $\varphi_1=G=(\eta/|\eta|)^{\mathK}$ for $|\eta|$ large.
		
		It remains to arrange $H\equiv1$ near the roots, so that $\varphi_1=G\,H$ takes the prescribed value $u_{\eta_*}^{k_i}$ there. Near a root the right-hand side is $1$, so $\Theta$ is constant there, say $\Theta\equiv2\pi m_*$ with $m_*\in\mathbb Z$; by oddness, $\Theta\equiv-2\pi m_*$ near $-\eta_*$, and hence $H\equiv(-1)^{m_*}$ near both members of the pair. If the sign is $-1$ near a pair $\pm\eta_*$, choose a smooth bump function $\chi$ equal to $1$ on a small disk around $\eta_*$ and supported in a slightly larger disk, and replace $G$ by $G\,e^{2\pi\sqrt{-1}\chi}$. The prescribed values are unchanged, and the new logarithm $\widetilde\Theta=\Theta+2\pi\bigl(\chi(-\eta)-\chi(\eta)\bigr)$ is still odd and vanishes near original; the sign of $H$ is reversed near both points of the pair and nowhere else. The relation \eqref{eq:HGrelatrion} remains valid. After finitely many such replacements, $H\equiv1$ near every root of $\AffP$.
	\end{proof}
	
	\begin{definition}\label{def:S3_action_UC}
		The restriction to the chart $\topoU_C=\mathbb{R}^2\times(\mathbb{C}\setminus\mathfrak S)$ of the $S_3$-action of Proposition~\ref{prop:S3_fiber_action} covers the base action \eqref{eq:base_S3_global} and is given fiberwise by
		\begin{equation}\label{eq:S3_action_UC}
			\tau\colon(\lambda_1,\lambda_2)\longmapsto\bigl(\varphiS(\eta)\,\lambda_1^{-1}\lambda_2^{-1},\ \lambda_1\bigr),
			\qquad
			\sigma\colon(\lambda_1,\lambda_2)\longmapsto\bigl(\psiS(\eta)\,\lambda_2,\ \psiS(\eta)\,\lambda_1\bigr),
		\end{equation}
		where $\varphiS$ and $\psiS$ are smooth $S^1$-valued functions on $\mathbb{C}\setminus\mathfrak S$ with the following properties:
		\begin{enumerate}
			\item[\textup{(i)}] they satisfy
			\[
			\psiS(\eta)\,\psiS(-\eta)=1,
			\qquad
			\psiS(\eta)^2\,\varphiS(\eta)=\psiS(-\eta)\,\varphiS(-\eta),
			\]
			which are equivalent to the relations $\sigma^2=\mathrm{id}$ and $\sigma\tau\sigma=\tau^2$, while $\tau^3=\mathrm{id}$ holds automatically;
			\item[\textup{(ii)}] near each root $\eta_*=\pm\eta_i$ of multiplicity $k_i$ they take the special form
			\[
			\varphiS=u_{\eta_*}^{k_i},
			\qquad
			\psiS=(-1)^{k_i},
			\]
			matching \eqref{eq:sigma_UC_local} and \eqref{eq:tau_UC_local};
			\item[\textup{(iii)}] for $|\eta|$ sufficiently large they are normalized by the exact formulas
			\[
			\varphiS(\eta)=\Bigl(\frac{\eta}{|\eta|}\Bigr)^{\mathK},
			\qquad
			\psiS(\eta)=(-1)^{\mathK},
			\]
			in particular $d\arg\varphiS=\mathK\,d\arg\eta=O\bigl(|\eta|^{-1}\bigr)$ there, with one further power of $|\eta|^{-1}$ gained by each derivative, and $d\arg\psiS=0$;
		\end{enumerate}
	\end{definition}
	\begin{remark}\label{rmk:S3_extension}
		When $k_0=1$ and all the remaining $k_i$ vanish, so that $\AffP(\eta)=\eta$, the hypersurface $\Aff$ is already smooth, $\mathcal N=\mathbb C^3$ with coordinates $(z_0,z_1,z_2)$, and $\eta=z_0z_1z_2$. In these coordinates the $S_3$-action of Proposition~\ref{prop:S3_fiber_action} becomes
		\[
		\tau\colon(z_0,z_1,z_2)\longmapsto(z_2,z_0,z_1),
		\qquad
		\sigma\colon(z_0,z_1,z_2)\longmapsto(-z_0,-z_2,-z_1).
		\]
		We will show in \S\ref{subsec:GH_holomorphic_vertex_equivariant_smoothing} that the $S_3$-action defined in Proposition~\ref{prop:S3_fiber_action} extends naturally to the whole $\mathcal N$.
	\end{remark}
	
	\section{Construction of \texorpdfstring{$S_3$}{S3}-invariant smooth K\"ahler structures}
	\label{sec:GH_ansatz}

	In this section, for the principal $\mathbb{T}^2$-bundle $\mathcal N_{\mathrm{reg}}\to B$ constructed in \S\ref{subsec:global_T2_S3}, we use the generalized Gibbons--Hawking ansatz reviewed in \S\ref{subsec:gh-ansatz} to construct an $S_3$-invariant GH structure, consisting of an integrable complex structure $J$, a nowhere vanishing holomorphic volume form $\Omega$, and a $\mathbb{T}^2$-invariant K\"ahler metric. The construction proceeds in three steps. In the first step (\S\ref{subsec:linearized_GH_general_k}), we construct a K\"ahler structure on $\mathcal N_{\mathrm{reg}}$ by linear superposition and prove that this structure is $S_3$-invariant. In the second step (\S\ref{subsec:GH_holomorphic_vertex_equivariant_smoothing}), we show that the GH complex structure and the holomorphic volume form extend smoothly across the discriminant locus, and that the $S_3$-action extends to the whole of $\mathcal{N}$ as a holomorphic group action; moreover, we prove that the $\mathbb{T}^2$-bundle $\mathcal{N}$, endowed with the GH complex structure, is holomorphically isomorphic to the crepant resolution constructed in Section \ref{sec:top_T2_S3}. In the third step (\S\ref{subsec:equivariant_smoothing}), we study the regularity of the GH K\"ahler metric along the discriminant locus and smooth the metric at the nodes. Since the smoothing preserves the $S_3$-invariance, we thereby obtain a smooth $S_3$-invariant K\"ahler metric on $\mathcal{N}$.
	
	\subsection{The linearized ansatz on \texorpdfstring{$\mathcal N_{\mathrm{reg}}$}{N}}
	\label{subsec:linearized_GH_general_k}
	
	By Theorem \ref{thm:gh-ansatz}, producing a GH structure on $\mathcal N_{\mathrm{reg}}$ amounts to producing GH coefficients on the regular base $B$. We construct them in two stages, both governed by the linear superposition principle: first on the base
	\[
	B_k=\bigl(\mathbb{R}^2_{\mu_1,\mu_2}\times\mathbb{C}_\eta\bigr)\setminus \mathfrak D_k
	\]
	of a single local toric model $\widetilde \Aff_k\to \Aff_k=\{z_0z_1z_2=\eta^k\}$, where the discriminant locus $\mathfrak D_k$ is the explicit graph of Proposition \ref{prop:Gamma_geometry}, and then on $B$ by superposing the translated copies.
	
	The Calabi--Yau condition \eqref{eq:gh-cy} in Theorem \ref{thm:gh-ansatz} is fully nonlinear, which makes it difficult to construct GH coefficients satisfying the required conditions. As observed in \cite{li2023syz}, however, one may linearize \eqref{eq:gh-cy} near a constant solution and consider a linear perturbation of it. If the perturbation is positive definite and integrable, and its associated curvature lies in $H^{2}(B,\mathfrak{t}^{2}_{\mathbb{Z}})$, then Theorem \ref{thm:gh-ansatz} in fact yields a K\"ahler structure. The construction starts from the constant solution $V_{ij}=a_{ij}$, $W=\det(a_{ij})$ of \eqref{eq:gh-cy}. The $S_3$-symmetry requires the form $a_{ij}\,d\mu_i\otimes d\mu_j$ to be invariant under the planar $S_3$-action \eqref{eq:base_S3_global}, which forces $(a_{ij})$ to be of the form
	\begin{equation}\label{eq:constant_A_general_k}
		A=(a_{ij})=\scaling
		\begin{pmatrix}
			2&-1\\
			-1&2
		\end{pmatrix},
	\end{equation}
	where $\scaling>0$ is arbitrary; in particular, $\det A=3\scaling^2$. We write $(a^{ij})$ for the inverse matrix. Different values of $\scaling$ produce scaled copies of the same GH metric, and keeping $\scaling$ explicit makes the scaling behavior of the subsequent formulas visible.
	
	The information of the constant solution is encoded in the flat base metric
	\begin{equation}\label{def:metricgA}
		g_A=a_{ij}\,d\mu_i\otimes d\mu_j+3\scaling^2\,|d\eta|^2,
	\end{equation}
	with associated volume measure
	\begin{equation}\label{def:VolumeformA}
		d\mathrm{Vol}_A=3\sqrt3\,\scaling^3\,d\mu_1\wedge d\mu_2\wedge d \mathrm{Re}\eta\wedge d \mathrm{Im}\eta,
	\end{equation}
	and define the distance function
	\begin{equation}\label{def:distancerA}
		r_A=\sqrt{a_{ij}\mu_i\mu_j+3\scaling^2|\eta|^2}.
	\end{equation}
	In terms of a local potential $\Phi$ as in \eqref{eq:gh-potential}, the Calabi--Yau condition \eqref{eq:gh-cy} reads
	\[
	\det\Bigl(\frac{\partial^2\Phi}{\partial\mu_i\partial\mu_j}\Bigr)
	=-4\,\frac{\partial^2\Phi}{\partial\eta\partial\bar\eta},
	\]
	whose linearization at the constant solution is the Laplace equation
	\begin{equation}\label{eq:Delta_A_general_k}
		\Delta_A\phi
		=a^{ij}\frac{\partial^{2}\phi}{\partial\mu_{i}\partial\mu_{j}}
		+\frac{4}{3\scaling^2}\frac{\partial^{2}\phi}{\partial\eta\partial\bar\eta}=0,
	\end{equation}
	$\Delta_A$ being the Laplacian of $g_A$. This suggests that, at least away from $\mathfrak{D}$, the first order corrections
	\begin{equation}\label{eq:linearized_corrections}
		v_{ij}=\frac{\partial^2\phi}{\partial\mu_i\partial\mu_j},
		\qquad
		w=-4\,\frac{\partial^2\phi}{\partial\eta\partial\bar\eta}
	\end{equation}
	to the constant solution ought to be $\Delta_A$-harmonic functions subject to the linearized Calabi--Yau relation
	\begin{equation}\label{eq:linearized_CY_general_k}
		w=\operatorname{tr}\bigl(\operatorname{adj}(A)v\bigr):
	\end{equation}
	writing $V=A+v$ and $W=3\scaling^2+w$, the exact condition \eqref{eq:gh-cy} then holds up to the second order term $\det v$ in the expansion $\det(A+v)=3\scaling^2+\operatorname{tr}(\operatorname{adj}(A)v)+\det v$. We view $v_{ij}$ and $w$ as the unknowns, global functions on the base.
	
	The construction is governed by three requirements on the final coefficients $V_{ij},W$:
	\begin{enumerate}
		\item[\rm(i)] \emph{Positivity}: $(V_{ij})$ is positive definite and $W>0$, the standing hypothesis of Theorem \ref{thm:gh-ansatz};
		\item[\rm(ii)] \emph{Integrability}: the condition \eqref{eq:gh-integrability} holds on the complement of the discriminant locus, equivalently, a local potential $\phi$ as in \eqref{eq:linearized_corrections} exists;
		\item[\rm(iii)] \emph{Chern class}: the curvature $\curvatureF$ defined by \eqref{eq:gh-curvature} represents the first Chern class of the bundle, that is, $[(2\pi)^{-1}\curvatureF]=c_1$, namely the class of \eqref{eq:global_c1_sum}.
	\end{enumerate}
	Note that conditions {\rm(ii)} and {\rm(iii)} are linear in the corrections; consequently, we can construct them by superposition.
	
	We first construct the directional sums for a single copy. Fix a root $\eta_*\in\mathfrak S$ of $\AffP$, of multiplicity $k_i$, and its copy $\mathfrak D_{\eta_*}$, embedded in the plane $\{\eta=\eta_*\}$. By the substitution $\eta\mapsto\eta-\eta_*$ of \eqref{eq:local_chart} we may assume $\eta_*=0$, so that the copy is $\mathfrak D_{k_i}$, embedded in $\{\eta=0\}$; the discussion below is written in this normalised form, and the resulting sums, regarded as functions of $(\mu_1,\mu_2,\eta-\eta_*)$, are denoted with the superscript ${}^{(\eta_*)}$.
	
	Consider first the case $k_i=1$, where $\mathfrak D_1$ is a single Y-shaped
	vertex: three noncompact rays emanating from the origin in the directions
	$\nu_{\mathrm v}=(0,1)$, $\nu_{\mathrm h}=(1,0)$, and
	$\nu_{\mathrm d}=(-1,-1)$. The basic potentials are the Green potentials
	of the three standard rays
	$\mathfrak D_{\mathrm v}=\{\mu_1=0,\mu_2>0,\eta=0\}$,
	$\mathfrak D_{\mathrm h}=\{\mu_2=0,\mu_1>0,\eta=0\}$, and
	$\mathfrak D_{\mathrm d}=\{\mu_1=\mu_2<0,\eta=0\}$; for our choice of $A$,
	the explicit formulas of \cite{li2023syz} read
	\begin{equation}\label{eq:standard_ray_potentials}
		\begin{aligned}
			\potentiala_{\mathrm v}(\mu_1,\mu_2,\eta)&=
			\frac{1}{2\sqrt{\mu_1^2+2\scaling|\eta|^2}}
			(\frac12+\frac1\pi\arctan\frac{2\mu_2-\mu_1}
			{\sqrt{3\mu_1^2+6\scaling|\eta|^2}}),\\[-1pt]
			\potentiala_{\mathrm h}(\mu_1,\mu_2,\eta)&=
			\frac{1}{2\sqrt{\mu_2^2+2\scaling|\eta|^2}}
			(\frac12+\frac1\pi\arctan\frac{2\mu_1-\mu_2}
			{\sqrt{3\mu_2^2+6\scaling|\eta|^2}}),\\[-2pt]
			\potentiala_{\mathrm d}(\mu_1,\mu_2,\eta)&=
			\frac{1}{2\sqrt{(\mu_1-\mu_2)^2+2\scaling|\eta|^2}}
			(\frac12+\frac1\pi\arctan\frac{-(\mu_1+\mu_2)}
			{\sqrt{3(\mu_1-\mu_2)^2+6\scaling|\eta|^2}}).
		\end{aligned}
	\end{equation}
	Each potential is obtained by integrating the point Green function of
	$\Delta_A$ along its ray; here $[\mathfrak D]$ denotes the line integration
	current along an outward oriented ray $\mathfrak D$, so that
	\begin{equation}\label{eq:basic_distributional}
		(\Delta_A\potentiala_\bullet)\,d\mathrm{Vol}_A
		=-2\pi\sqrt3\,\scaling\,[\mathfrak D_\bullet],
		\qquad \bullet\in\{\mathrm v,\mathrm h,\mathrm d\}.
	\end{equation}
	
	The three potentials satisfy the first-order identity
	\begin{equation}\label{eq:basic_linear_integrability}
		\frac{\partial\potentiala_{\mathrm v}}{\partial\mu_2}
		=\frac{\partial\potentiala_{\mathrm h}}{\partial\mu_1}
		=\Bigl(-\frac{\partial}{\partial\mu_1}
		-\frac{\partial}{\partial\mu_2}\Bigr)\potentiala_{\mathrm d}=\frac{\sqrt{3}\,\scaling}{2\pi r_A^2},
	\end{equation}
	which is the analytic form of the balancing condition
	\eqref{eq:balanced_one_cycle} at the vertex.
	
	The perturbation is assembled from the rank-one matrices of the degeneration vectors, the products $\mathfrak d_e\mathfrak d_e^T$ reduce to the three explicit matrices
	\begin{equation}\label{eq:rank_one_matrices}
		E_{\mathrm v}=\begin{pmatrix}1&0\\0&0\end{pmatrix},\qquad
		E_{\mathrm h}=\begin{pmatrix}0&0\\0&1\end{pmatrix},\qquad
		E_{\mathrm d}=\begin{pmatrix}1&-1\\-1&1\end{pmatrix},
	\end{equation}
	and for $k_i=1$ the perturbation is simply
	\begin{equation}\label{eq:linearcombofgh}
		v=\potentiala_{\mathrm v}E_{\mathrm v}+\potentiala_{\mathrm h}E_{\mathrm h}+\potentiala_{\mathrm d}E_{\mathrm d},
		\qquad
		w=2\scaling(\potentiala_{\mathrm v}+\potentiala_{\mathrm h}+\potentiala_{\mathrm d}).
	\end{equation}
	Since $\potentiala_\bullet>0$, such a perturbation obviously satisfies positivity; integrability follows from \eqref{eq:basic_linear_integrability}. Finally, the Chern class condition also follows from \eqref{eq:basic_distributional}.
	
	For general $k_i$, the topological input has the same local form; only the combinatorics is refined: every edge of $\mathfrak D_{k_i}$ still carries one of the three degeneration vectors of \eqref{eq:de_families}, the resolution subdividing the three arms of the Y-graph into the bounded edges and noncompact rays of Proposition \ref{prop:Gamma_geometry}, and the balancing condition \eqref{eq:balanced_one_cycle} holds at every node. At a positive vertex $p^{(1)}_{i,j}$, the three incident germs point in the directions $\nu_{\mathrm v},\nu_{\mathrm h},\nu_{\mathrm d}$; every bounded edge of $\mathfrak D_{k_i}$ is directed from a positive vertex in this way toward a negative vertex $p^{(2)}_{i,j}$, and every noncompact ray starts from a boundary positive vertex and goes to infinity along one of these three directions.
	
	More precisely, by \eqref{eq:bounded_edges_explicit} every bounded edge $e=[P,Q]$ of $\mathfrak D_{k_i}$ runs from its positive endpoint $P$ to its negative endpoint $Q$: in the direction classes $\mathrm v,\mathrm h,\mathrm d$ it is respectively of the form $[p^{(1)}_{i,j},p^{(2)}_{i,j-1}]$, $[p^{(1)}_{i,j},p^{(2)}_{i-1,j}]$ and $[p^{(1)}_{i,j},p^{(2)}_{i,j}]$, and reading the endpoints off \eqref{eq:discriminant_vertices} gives $Q=P+\nu_\bullet$ in each case. Likewise each noncompact ray has the form $\rho=P+\mathbb{R}_{\ge0}\nu_\bullet$ with $P$ the positive vertex listed in \eqref{eq:noncompact_rays_explicit}. Each bounded edge receives the \emph{truncated edge potential}, the difference of two standard ray potentials anchored at its endpoints,
	\begin{equation}\label{eq:truncated_edge_potential}
		\potentialt_e:=\potentiala_\bullet(\,\cdot\,-P)-\potentiala_\bullet(\,\cdot\,-Q),
	\end{equation}
	while each noncompact ray $\rho=P+\mathbb{R}_{\ge0}\nu_\bullet$ receives $\potentialt_\rho:=\potentiala_\bullet(\,\cdot\,-P)$.
	
	From the explicit formulas \eqref{eq:standard_ray_potentials}, each $\potentiala_\bullet$ is positive, increases along its own ray, in particular $\potentialt_e>0$ for every edge. The line sources of \eqref{eq:basic_distributional} being translation invariant, the two ray sources of \eqref{eq:truncated_edge_potential} cancel beyond $Q$; writing $\potentialt_e$ and $[e]$ uniformly for bounded edges and noncompact rays, one therefore has
	\begin{equation}\label{eq:edge_source}
		(\Delta_A\potentialt_e)\,d\mathrm{Vol}_A=-2\pi\sqrt3\,\scaling\,[e],
	\end{equation}
	where the current $[e]$ is oriented in the direction $\nu_\bullet\in\{\nu_{\mathrm v},\nu_{\mathrm h},\nu_{\mathrm d}\}$. Summing over the direction classes, set
	\begin{equation}\label{eq:alpha_direction_sums_general_k}
		\potentiala_\bullet^{(\eta_*)}
		:=\sum_{\mathclap{e\mathord{\parallel}\nu_{\!\bullet}}}\potentialt_e,
		\qquad\text{so that}\qquad
		(\Delta_A\potentiala_\bullet^{(\eta_*)})\,d\mathrm{Vol}_A
		=-2\pi\sqrt3\,\scaling
		\sum_{\mathclap{e\mathord{\parallel}\nu_{\!\bullet}}}[e],
	\end{equation}
	both sums running over the bounded edges and noncompact rays of the copy $\mathfrak D_{\eta_*}$ of direction class $\nu_\bullet$; the second identity follows from \eqref{eq:edge_source}.
	
	We now superpose the copies: with $\eta-\eta_*$ substituted back for $\eta$, the directional sums $\potentiala_\bullet^{(\eta_*)}$ become functions on $B$ anchored at the plane $\{\eta=\eta_*\}$, and we set
	\[
	\potentiala_\bullet^{\mathrm{tot}}:=\sum_{\eta_*\in\mathfrak S}\potentiala_\bullet^{(\eta_*)},
	\qquad \bullet\in\{\mathrm v,\mathrm h,\mathrm d\}.
	\]
	The global GH coefficients are then defined by
	\begin{equation}\label{eq:GH_coefficients_general_k}
		V:=A+\potentiala_{\mathrm v}^{\mathrm{tot}}E_{\mathrm v}
		+\potentiala_{\mathrm h}^{\mathrm{tot}}E_{\mathrm h}
		+\potentiala_{\mathrm d}^{\mathrm{tot}}E_{\mathrm d},
		\quad
		W:=3\scaling^2+2\scaling\bigl(\potentiala_{\mathrm v}^{\mathrm{tot}}
		+\potentiala_{\mathrm h}^{\mathrm{tot}}
		+\potentiala_{\mathrm d}^{\mathrm{tot}}\bigr).
	\end{equation}
	They are defined on $B$ and satisfy the corresponding GH conditions:
	\begin{lemma}\label{lem:global_GH_coefficients}
		The pair $(V,W)$ of \eqref{eq:GH_coefficients_general_k} consists of smooth functions on $B$, with $V$ strictly positive definite and $W>0$, and satisfies the integrability condition \eqref{eq:gh-integrability} on $B$. Moreover, the curvature $\curvatureF$ defined by \eqref{eq:gh-curvature} represents the global first Chern class of \eqref{eq:global_c1_sum},
		\[
		\Bigl[\frac{1}{2\pi}\curvatureF\Bigr]=c_1=\bigoplus_{\eta_*\in\mathfrak S}c_{1,\eta_*}
		\in H^2(B;\mathbb{Z}^2),
		\]
		and the pair is $S_3$-covariant: with $\mathcal A_\tau,\mathcal A_\sigma$ the fiber linearizations of \eqref{eq:lattice_maps_AC},
		\begin{equation}\label{eq:S3_on_VW_general_k}
			\tau^*V=\mathcal A_\tau V\mathcal A_\tau^{T},\qquad
			\sigma^*V=\mathcal A_\sigma V\mathcal A_\sigma^{T},\qquad
			\tau^*W=\sigma^*W=W.
		\end{equation}
	\end{lemma}
	
	\begin{proof}
		Every ingredient is linear in the coefficients, so it suffices to verify the assertions on a single copy, anchored at a root $\eta_*$; the finite superposition over $\eta_*\in\mathfrak S$ then preserves them, since the sources of distinct copies are supported on the distinct planes $\{\eta=\eta_*\}$.
		
		Positivity is immediate, since each $\potentialt_e$ is nonnegative. The integrability condition follows from \eqref{eq:basic_linear_integrability} and the harmonicity of the ray potentials. For the Chern class, a direct computation gives
		\[
		\frac{\partial^2 w}{\partial\mu_i\partial\mu_j}
		+4\frac{\partial^2 v_{ij}}{\partial\eta\partial\bar\eta}
		=3\scaling^2\sum_{\bullet\in\{\mathrm v,\mathrm h,\mathrm d\}}
		(E_\bullet)_{ij}\,\Delta_A\potentiala_\bullet^{(\eta_*)};
		\]
		substituting the measure identity from \eqref{eq:alpha_direction_sums_general_k} and reassembling the components of each edge through $E_\bullet=\mathfrak d_e\mathfrak d_e^T$, one obtains the distributional Chern class equation
		\begin{equation}\label{eq:linearized_distributional}
			\frac{\sqrt{-1}}{4\pi}\Bigl(\frac{\partial^2 w}{\partial\mu_i\partial\mu_j}
			+4\frac{\partial^2 v_{ij}}{\partial\eta\partial\bar\eta}\Bigr)
			\,\mathrm{d}\mu_i\wedge\mathrm{d}\eta\wedge\mathrm{d}\bar\eta\otimes\mathbf{e}_j
			=\sum_{e\subset\mathfrak D_{\eta_*}}[e]\otimes\mathfrak{d}_e,
		\end{equation}
		the sum running over the bounded edges and the noncompact rays of the copy $\mathfrak D_{\eta_*}$. Integrating over a small sphere $S^2_e$ linking an edge gives $\frac{1}{2\pi}\int_{S^2_e}\curvatureF=\mathfrak{d}_e$; under Alexander duality \eqref{eq:Alexander_local} these identify $[\frac{1}{2\pi}\curvatureF]$ with the class dual to the balanced $1$-cycle $\sum_e\mathfrak d_e[e]$, and summing over the copies gives the Chern class condition.
		
		For the symmetry, a direct computation on the copy at $\eta_*$ gives
		\begin{equation}
			\begin{aligned}\label{eq:S3_on_alpha_general_k}
				&\tau^*\potentiala_{\mathrm v}^{(\eta_*)}=\potentiala_{\mathrm h}^{(\eta_*)},\quad
				\tau^*\potentiala_{\mathrm h}^{(\eta_*)}=\potentiala_{\mathrm d}^{(\eta_*)},\quad
				\tau^*\potentiala_{\mathrm d}^{(\eta_*)}=\potentiala_{\mathrm v}^{(\eta_*)},
				\\
				&\sigma^*\potentiala_{\mathrm v}^{(\eta_*)}=\potentiala_{\mathrm h}^{(-\eta_*)},\quad
				\sigma^*\potentiala_{\mathrm h}^{(\eta_*)}=\potentiala_{\mathrm v}^{(-\eta_*)},\quad
				\sigma^*\potentiala_{\mathrm d}^{(\eta_*)}=\potentiala_{\mathrm d}^{(-\eta_*)}.
			\end{aligned}
		\end{equation}
		Conjugation by the fiber linearizations $\mathcal A_\tau,\mathcal A_\sigma$ of \eqref{eq:lattice_maps_AC} permutes the rank-one matrices in the matching order:
		\[
		\begin{alignedat}{3}
			\mathcal A_\tau E_{\mathrm v}\mathcal A_\tau^T&=E_{\mathrm d},\qquad &
			\mathcal A_\tau E_{\mathrm h}\mathcal A_\tau^T&=E_{\mathrm v},\qquad &
			\mathcal A_\tau E_{\mathrm d}\mathcal A_\tau^T&=E_{\mathrm h},\\
			\mathcal A_\sigma E_{\mathrm v}\mathcal A_\sigma^T&=E_{\mathrm h},\qquad &
			\mathcal A_\sigma E_{\mathrm h}\mathcal A_\sigma^T&=E_{\mathrm v},\qquad &
			\mathcal A_\sigma E_{\mathrm d}\mathcal A_\sigma^T&=E_{\mathrm d}.
		\end{alignedat}
		\]
		Together with the invariance of $A$, this gives the covariance \eqref{eq:S3_on_VW_general_k} on each copy. Since $\tau$ preserves every copy, while $\sigma$ exchanges the copies at $\pm\eta_*$, and since the potentials depend on $\eta$ only through $|\eta-\eta_*|$, the covariance persists after summation over $\mathfrak S$; the invariance of $W$ is immediate from \eqref{eq:S3_on_alpha_general_k}.
	\end{proof}
	By the Chern class condition of Lemma \ref{lem:global_GH_coefficients} and the criterion of Weil \cite{Weil1958book}, the principal $\mathbb T^2$-bundle $\mathcal N_{\mathrm{reg}}\to B$ carries a connection $\vartheta^\circ$ with $\mathrm d\vartheta^\circ_i=\curvatureF_i$, unique up to flat twists; we now promote it to an $S_3$-covariant one. The bundle is $S_3$-equivariant by \S\ref{subsec:global_T2_S3}, the bundle map of $h\in S_3$ covering the base action and restricting to the fibres as the linear map $\mathcal A_h$. For $h\in S_3$ the twisted pullback $\mathcal A_h^{-1}h^*\vartheta^\circ$ is again a connection: the twist by $\mathcal A_h^{-1}$ restores the normalization on fundamental vector fields, which the plain pullback $h^*\vartheta^\circ$ lacks, and the right equivariance is inherited from $\vartheta^\circ$ since $\mathbb T^2$ is abelian. Its curvature is $\mathcal A_h^{-1}h^*\curvatureF=\curvatureF$ by the covariance of Lemma \ref{lem:global_GH_coefficients}. Since $\mathcal A_{h'h}=\mathcal A_{h'}\mathcal A_h$, the twisted pullbacks form a right action of $S_3$ on the affine space of connections with curvature $\curvatureF$. The average
	\begin{equation}\label{eq:connection_average}
		\vartheta:=\frac{1}{|S_3|}\sum_{h\in S_3}\mathcal A_h^{-1}h^*\vartheta^\circ
	\end{equation}
	is an affine combination of such connections, hence again a connection with curvature $\curvatureF$, and it satisfies the covariance law $h^*\vartheta=\mathcal A_h\vartheta$ for all $h\in S_3$. We fix this connection $\vartheta=(\vartheta_1,\vartheta_2)$ once and for all.
	
	Here $\curvatureF$ and the connections are viewed as $\mathbb{R}^2$-valued through their components in the fixed basis $(\mathbf e_1,\mathbf e_2)$ of $\mathfrak t^2$. Intrinsically, the basis is pulled back along with the coefficients: writing the curvature as the $\mathfrak t^2$-valued form $\curvatureF=\curvatureF_i\otimes\mathbf e_i$, the two factors in $h^*\curvatureF_i=(\mathcal A_h)_{ij}\curvatureF_j$ and $h^*\mathbf e_i=(\mathcal A_h^{-T})_{ij}\mathbf e_j$ cancel each other, so the $\mathfrak t^2$-valued curvature is fixed by the $S_3$-action. Accordingly, the twisted pullback $\mathcal A_h^{-1}h^*\vartheta^\circ$ is nothing but the intrinsic pullback of the $\mathfrak t^2$-valued connection form, and the covariance law $h^*\vartheta=\mathcal A_h\vartheta$ says precisely that $\vartheta=\vartheta_i\otimes\mathbf e_i$, is fixed by the combined action on the base, the fibre, and the value space.
	
	\begin{proposition}\label{prop:N_GH_structure}
		Theorem \ref{thm:gh-ansatz} applies to the data $(V,W,\vartheta)$ over $B$ and produces a GH structure
		$$
		(\mathcal N_{\mathrm{reg}},\Omega,J,\GHg,\GHw),
		$$
		a complex structure $J$, a holomorphic volume form $\Omega$, and a $\mathbb T^2$-invariant K\"ahler metric $\GHg$ with K\"ahler form $\GHw$, the Calabi--Yau condition \eqref{eq:gh-cy} holding at the linearized level \eqref{eq:linearized_CY_general_k}. The $S_3$-action of Proposition \ref{prop:S3_fiber_action} is holomorphic for $J$, and $\Omega$, $\GHg$, $\GHw$ are $S_3$-invariant.
	\end{proposition}
	
	\begin{proof}
		Lemma \ref{lem:global_GH_coefficients} provides the hypotheses of Theorem \ref{thm:gh-ansatz}, and $\mathrm d\vartheta_i=\curvatureF_i$ holds by the construction above; the Calabi--Yau condition holds at the linearized level since $W=3\scaling^2+\operatorname{tr}(\operatorname{adj}(A)v)$ for $V=A+v$, cf.\ \eqref{eq:linearized_CY_general_k}. It remains to prove the invariance assertions. By \eqref{eq:gh-metric} and \eqref{eq:gh-volume} the structure is built from the $(1,0)$-forms $\zeta_j=V_{ij}\,d\mu_i+\sqrt{-1}\,\vartheta_j$ and $d\eta$: these forms define $J$, while
		\[
		\GHw=d\mu_j\wedge\vartheta_j+\frac{\sqrt{-1}}2\,W\,d\eta\wedge d\bar\eta,
		\qquad
		\Omega=-\,\zeta_1\wedge\zeta_2\wedge d\eta.
		\]
		For $h\in S_3$, the planar linear part of the base action is $\mathcal A_h^{-T}$, so the covariance of Lemma \ref{lem:global_GH_coefficients} together with $h^*\vartheta=\mathcal A_h\vartheta$ gives
		\[
		h^*\zeta_j=(\mathcal A_h)_{jk}\,\zeta_k,
		\qquad
		h^*d\eta=\pm\,d\eta,
		\]
		the sign being $+$ on $\langle\tau\rangle$ and $-$ on the remaining three elements by \eqref{eq:base_S3_global}. Thus $h^*$ preserves the span of the $(1,0)$-forms, so $h$ is holomorphic for $J$. The contragredient pair $(\mathcal A_h^{-T},\mathcal A_h)$ preserves the pairing $d\mu_j\wedge\vartheta_j$, and $h^*(W\,d\eta\wedge d\bar\eta)=W\,d\eta\wedge d\bar\eta$, so $\GHw$ is invariant; the invariance of $\GHg$ follows from that of $\GHw$ and $J$. Finally, $h^*(\zeta_1\wedge\zeta_2)=\det\mathcal A_h\,\zeta_1\wedge\zeta_2$: for $h\in\langle\tau\rangle$ both $\det\mathcal A_h$ and the sign of $d\eta$ equal $1$, while for the remaining elements the sign $\det\mathcal A_h=-1$ is cancelled by $d\eta\mapsto-d\eta$; hence $\Omega$ is invariant.
	\end{proof}
	
	The family of ansatzes carries a scaling symmetry, with $\varkappa$ as the scaling parameter. The region near $(\mu_1, \mu_2, \eta)$ in the $(a_{ij})$-ansatz corresponds to the region near the point $(\varkappa^{-1} \mu_1, \varkappa^{-1} \mu_2, \varkappa^{-3/2} \eta)$ in the $\varkappa = 1$ ansatz. This in fact amounts to a rescaling of the K\"ahler parameters $\{c_{i,j}\}$. More generally, the construction of this section is invariant under deformations of the discriminant graph. More precisely, the K\"ahler parameters $\{c_{i,j}\}$ in \eqref{eq:Kahler_parameters} may be replaced by any $\{c'_{i,j}\}$ inducing the same regular triangulation. In this case, the graph $\mathfrak D_k$ is merely stretched: its combinatorics, the incidences of its nodes, the direction classes of its edges, and the directions of its rays remain unchanged. Consequently, the degeneration data, the balancing condition, and $c_1$ are preserved, so the construction of the GH structure goes through verbatim. Only the lengths of the bounded edges change, and with them the K\"ahler class. By Remark~\ref{rmk:metric_vs_topology}, the topology of $\mathcal N$ is unaffected by such a deformation.
	
	It remains to extend $(J,\Omega)$ across the discriminant locus and to mollify the metric at the nodes; this is the content of the next two subsections.
	
	\subsection{Extending the Gibbons--Hawking complex structure to \texorpdfstring{$\mathcal N$}{N}}
	\label{subsec:GH_holomorphic_vertex_equivariant_smoothing}
	
	We now show that the GH complex structure $J$ and the holomorphic volume form $\Omega$ of \S\ref{subsec:linearized_GH_general_k} extend across the discriminant locus $\mathfrak D$, and we identify the resulting complex manifold with the grid crepant resolution of Section \ref{sec:top_T2_S3}. The main tool of this subsection is the linear correction system \eqref{eq:beta_system}, which corrects the $(1,0)$-forms $\zeta_j=V_{ij}\mathrm d\mu_i+\sqrt{-1}\vartheta_j$ of Theorem \ref{thm:gh-ansatz} to closed $(1,0)$-forms
	\[
	\tilde\zeta_j=\zeta_j+\beta_j\,\mathrm d\eta\quad (j=1,2),\qquad
	\tilde\zeta_0=-\zeta_1-\zeta_2+\beta_0\,\mathrm d\eta,
	\]
	which are then holomorphic differentials for $J$; it is precisely the closed $(1,0)$-forms that integrate to local holomorphic coordinates, and these coordinates are essential for the subsequent construction.
	
	We first fix the local notation at a vertex. The discussion below is written out for a positive vertex, the negative case being treated afterwards by a reflection device. Fix a root $\eta_*\in\mathfrak S$ of $\AffP$, of multiplicity $k_i$, and a positive vertex $p=(p_1,p_2)$ of its copy $\mathfrak D_{\eta_*}$, embedded in the plane $\{\eta=\eta_*\}$. By the substitution $\eta\mapsto\eta-\eta_*$ of \eqref{eq:local_chart} we may, and shall, assume $\eta_*=0$; thus the copy is $\mathfrak D_{k_i}$, embedded in $\{\eta=0\}$, and the charts $\topoU_\alpha^{(\eta_*)}$ and the disc $\mathbb D_{\eta_*}$ of the topological atlas are centred at the origin. Label the three regions of $\mathbb R^2\setminus\mathfrak D_{k_i}$ adjacent to $p$ by $S_0,S_1,S_2$ in counterclockwise order, with $S_0$ the chamber occupying the quadrant $\{\mu_1>p_1,\ \mu_2>p_2\}$ near $p$, and let $l_j$ be the leg of the vertex opposite to $S_j$, namely the leg shared by the closures of the other two chambers; thus $l_0,l_1,l_2$ are the diagonal, horizontal and vertical legs respectively, and $S_j$ is bounded by $l_i,l_k$ for $\{i,j,k\}=\{0,1,2\}$. The Y-shaped neighbourhood of $p$ is
	\begin{equation}\label{eq:Y_neighbourhood}
		\mathcal W_p
		:=
		\pi^{-1}\bigl(\topoU_{0}^{(\eta_*)}\bigr)\cup\pi^{-1}\bigl(\topoU_{1}^{(\eta_*)}\bigr)\cup\pi^{-1}\bigl(\topoU_{2}^{(\eta_*)}\bigr)
		\ \cup\
		\pi^{-1}\bigl((l_0\cup l_1\cup l_2)\times\{0\}\bigr)
		\ \cup\
		\pi^{-1}\bigl(\{p\}\bigr),
	\end{equation}
	where $\topoU_j^{(\eta_*)}$ is the chart attached to $S_j$ and the $l_j$ are open legs, excluding any other endpoint. Over $\eta=0$ we include exactly the three open chambers, the three open legs and $p$. Over the punctured disc we include the whole preimage. This defines an open set.
	
	Near $p$ the GH coefficients split as $v_{ij}=v_{ij}^{\mathrm{sing}}+v_{ij}^{\mathrm{sm}}$ and $w=w^{\mathrm{sing}}+w^{\mathrm{sm}}$, the singular part collects the contributions from the legs $l_i$, whereas all other edges and rays contribute only smooth $\Delta_A$-harmonic terms on the range of $\mathcal W_p$. At a positive vertex the singular parts are
	\begin{equation}\label{eq:vertex_singular_terms}
		\begin{gathered}
			v_{11}^{\mathrm{sing}}=\potentiala_{\mathrm v}(\cdot-p)+\potentiala_{\mathrm d}(\cdot-p),\qquad
			v_{22}^{\mathrm{sing}}=\potentiala_{\mathrm h}(\cdot-p)+\potentiala_{\mathrm d}(\cdot-p),\\
			v_{12}^{\mathrm{sing}}=-\,\potentiala_{\mathrm d}(\cdot-p),\qquad
			w^{\mathrm{sing}}=2\scaling\bigl(\potentiala_{\mathrm v}(\cdot-p)+\potentiala_{\mathrm h}(\cdot-p)+\potentiala_{\mathrm d}(\cdot-p)\bigr),
		\end{gathered}
	\end{equation}
	where $\potentiala_{\mathrm v},\potentiala_{\mathrm h},\potentiala_{\mathrm d}$ are the standard ray potentials \eqref{eq:standard_ray_potentials}. Thus, after the translation $(\mu_1,\mu_2)\mapsto(\mu_1-p_1,\mu_2-p_2)$, the singular part of the GH coefficients near a positive vertex coincides exactly with that of the standard trivalent vertex in \eqref{eq:standard_ray_potentials}.
	
	The corrections near $p$ are built in two pieces, $\beta_j=\beta_j^{\mathrm{sing}}+\beta_j^{\mathrm{sm}}$, matching the decomposition \eqref{eq:vertex_singular_terms}: this is where the linearity of \eqref{eq:beta_system} is used, the system being solved for the singular and the smooth parts separately. For the singular part, the system is solved by the improper integrals of \cite{li2023syz}, applied to the ray potentials anchored at $p$ alone. On the region where $\eta\neq0$, or $\mu_1<p_1$, or $\mu_2<p_2$, set
	\begin{equation}\label{eq:beta_improper_integrals}
		\beta_0^{\mathrm{sing}}=2\lim_{(\mu_1',\,\mu_2')\to(-\infty,\,-\infty)}\int_{(\mu_1',\mu_2')}^{(\mu_1,\mu_2)}
		-\,\partial_\eta\potentiala_{\mathrm v}\,\mathrm ds_1-\partial_\eta\potentiala_{\mathrm h}\,\mathrm ds_2,
	\end{equation}
	where the potentials are evaluated at $(s-p,\eta)$, with $s=(s_1,s_2)$ and $\eta$ held fixed. The same prescription gives
	\begin{equation}\label{eq:beta_improper_integrals_1}
		\beta_1^{\mathrm{sing}}=2\lim_{(\mu_1',\,\mu_1'-\mu_2')\to(+\infty,\,+\infty)}\int_{(\mu_1',\mu_2')}^{(\mu_1,\mu_2)}
		\partial_\eta\potentiala_{\mathrm v}\,\mathrm ds_1+\partial_\eta\potentiala_{\mathrm d}\,\mathrm d(s_1-s_2)
	\end{equation}
	on the region where $\eta\neq0$, or $\mu_1>p_1$, or $\mu_1-\mu_2>p_1-p_2$, and
	\begin{equation}\label{eq:beta_improper_integrals_2}
		\beta_2^{\mathrm{sing}}=2\lim_{(\mu_2',\,\mu_2'-\mu_1')\to(+\infty,\,+\infty)}\int_{(\mu_1',\mu_2')}^{(\mu_1,\mu_2)}
		\partial_\eta\potentiala_{\mathrm h}\,\mathrm ds_2+\partial_\eta\potentiala_{\mathrm d}\,\mathrm d(s_2-s_1)
	\end{equation}
	on the region where $\eta\neq0$, or $\mu_2>p_2$, or $\mu_2-\mu_1>p_2-p_1$. The integral is independent of the path by the integrability condition \eqref{eq:basic_linear_integrability}, and the limit exists by the decay of the ray-potential derivatives along the integration directions. The wedge excluded from the domain of $\beta_j^{\mathrm{sing}}$ is precisely the closure of the chamber $S_j$; hence the domains of $\beta_0^{\mathrm{sing}},\beta_1^{\mathrm{sing}},\beta_2^{\mathrm{sing}}$ form an open cover of a punctured neighbourhood of $p$ in the base. For the smooth parts $\beta_j^{\mathrm{sm}}$ one integrates from a fixed base point near $p$ and adds a function of $\eta$, chosen by solving a $\bar\partial$-problem on the small disc $\mathbb D_{\eta_*}$, to fulfil the $\bar\eta$-equations of \eqref{eq:beta_system}.
	
	The improper integrals \eqref{eq:beta_improper_integrals}--\eqref{eq:beta_improper_integrals_2} amount to a normalisation of the corrections, which produces the following special form of the corrected forms near the vertex. Summing the defining equations of \eqref{eq:beta_system} over $j=0,1,2$, the $\mu$-derivatives of $\beta_0$ cancel those of $\beta_1,\beta_2$ componentwise, while the $\bar\eta$-derivatives cancel against the $\mu$-derivatives of $w$; hence the sum $\beta_0+\beta_1+\beta_2$ has vanishing $\mu_1$-, $\mu_2$- and $\bar\eta$-derivatives and is therefore a holomorphic function of $\eta$ on a punctured neighbourhood of $p$. Its singular part is the sum of the improper integrals \eqref{eq:beta_improper_integrals}--\eqref{eq:beta_improper_integrals_2}, which equals $\eta^{-1}$ exactly by the functional equation of \cite{li2023syz}. Its smooth part carries no singularity at all, so it contributes a holomorphic function $f(\eta)$ on the whole disc. Thus $\beta_0+\beta_1+\beta_2=\eta^{-1}+f(\eta)$, and shifting $\beta_0$ by $-f(\eta)$, which preserves \eqref{eq:beta_system}, achieves
	\begin{equation}\label{eq:lambda_periods}
		\tilde\zeta_0+\tilde\zeta_1+\tilde\zeta_2=\frac{\mathrm d\eta}{\eta}
		\qquad\text{near } p,
	\end{equation}
	since $\tilde\zeta_0+\tilde\zeta_1+\tilde\zeta_2=(\beta_0+\beta_1+\beta_2)\,\mathrm d\eta$ by the definition of the corrected forms.
	
	The periods of the corrected forms are integral: on the base side, each $\tilde\zeta_j$ is defined on the complement of a closed wedge in the plane $\{\eta=0\}$, which is simply connected; hence the only possible periods are those along the torus fibre circles, and these lie in $2\pi\sqrt{-1}\mathbb Z$ by the normalisation of the connection. Fixing a base point $q_0$ and integrating along paths in such a domain,
	\begin{equation}\label{eq:zi_from_lambda}
		\mathfrak{z}^{+}_{j}(q):=\exp\Bigl(\int_{q_0}^{q}\tilde{\zeta}_j\Bigr),\qquad j=0,1,2,
	\end{equation}
	are well-defined holomorphic functions: the real part of the integral gives $\log|\mathfrak{z}^{+}_{j}|$ through the coefficients $V_{ij}$, while the imaginary part gives the $\mathbb T^2$-phases through the connection. From $\tilde\zeta_j(\partial_{\theta_k})=\sqrt{-1}\,\delta_{jk}$ for $j,k\in\{1,2\}$, with the weight of $\mathfrak{z}^{+}_{0}$ forced by \eqref{eq:lambda_periods} and the $\mathbb T^2$-invariance of $\eta$, one finds
	\begin{equation}\label{eq:T2_weights}
		(\theta_1,\theta_2)\cdot\bigl(\mathfrak{z}^{+}_{0},\mathfrak{z}^{+}_{1},\mathfrak{z}^{+}_{2}\bigr)
		=\bigl(e^{-\sqrt{-1}(\theta_1+\theta_2)}\mathfrak{z}^{+}_{0},\ e^{\sqrt{-1}\theta_1}\mathfrak{z}^{+}_{1},\ e^{\sqrt{-1}\theta_2}\mathfrak{z}^{+}_{2}\bigr),
	\end{equation}
	namely the weights of \eqref{eq:T2_action}. After normalising the multiplicative constants, \eqref{eq:lambda_periods} yields the chart equation
	\begin{equation*}
		\mathfrak z^+_0\,\mathfrak z^+_1\,\mathfrak z^+_2=\eta
	\end{equation*}
	near $p$.  On the part of $S_j$ in the small box the other two coordinates extend as units, and the product relation gives the vanishing of $\mathfrak z_j^+$. On the leg $l_j$ only $\mathfrak z_j^+$ is nonzero, and all three vanish at $p$, by the local estimates for the standard vertex in \cite{li2023syz} and the smooth correction. These are the weights and vanishing strata of the corresponding type-$(1)$ node in \eqref{eq:grid_triangulation}.
	
	At a negative vertex put $\mu'=p-\mu$ and reverse both torus generators, so $\vartheta'=-\vartheta$. In these variables $V'(\mu',\eta)=V(p-\mu',\eta)$ and $W'(\mu',\eta)=W(p-\mu',\eta)$ have the standard positive singular part plus smooth terms. The GH coframe in the first two directions changes sign. Apply the positive construction in these variables, labelling the chambers in the reflected coordinates. Denote the resulting corrected differentials by $-\tilde\zeta_j$, so that $-\sum_j\tilde\zeta_j=d\eta/\eta$. The functions
	\begin{equation}\label{eq:yi_from_lambda}
		\mathfrak{z}^{-}_{j}(q):=\exp\Bigl(\int_{q_0}^{q}(-\tilde\zeta_j)\Bigr),\qquad j=0,1,2,
	\end{equation}
	extend continuously to the vertex with value $0$ and satisfy the chart equation $\mathfrak{z}^{-}_{0}\mathfrak{z}^{-}_{1}\mathfrak{z}^{-}_{2}=\eta$. The vanishing pattern is the reflected analogue of that at the positive vertex. The only structural difference is the $\mathbb T^2$-action: since $-\tilde\zeta_j(\partial_{\theta_k})=-\sqrt{-1}\,\delta_{jk}$, the coordinates carry the negated weights:
	\begin{equation}\label{eq:T2_action_negative_vertex}
		(\theta_1,\theta_2)\cdot\bigl(\mathfrak{z}^{-}_{0},\mathfrak{z}^{-}_{1},\mathfrak{z}^{-}_{2}\bigr)
		=\bigl(e^{\sqrt{-1}(\theta_1+\theta_2)}\mathfrak{z}^{-}_{0},\ e^{-\sqrt{-1}\theta_1}\mathfrak{z}^{-}_{1},\ e^{-\sqrt{-1}\theta_2}\mathfrak{z}^{-}_{2}\bigr),
	\end{equation}
	to be compared with \eqref{eq:T2_weights}; accordingly, the weights \eqref{eq:T2_action_negative_vertex} are exactly those of the cone chart at a type-$(2)$ node in \eqref{eq:grid_triangulation}.
	
	Write $\mathfrak z^\pm_j$ for the vertex coordinates at a vertex of either sign. Off the discriminant locus the $\mathbb T^2$-action is non-degenerate, and the vertex coordinates give a local biholomorphism there because
	\begin{equation}\label{eq:vertex_jacobian}
		\mathrm d\mathfrak z^\pm_0\wedge\mathrm d\mathfrak z^\pm_1\wedge\mathrm d\mathfrak z^\pm_2=-\,\Omega
	\end{equation}
	holds on the whole complement of the discriminant locus in $\mathcal W_p$. To see this, contract both sides with the pair of fibre fields $(\partial_{\theta_1},\partial_{\theta_2})$. Combining \eqref{eq:lambda_periods} at a positive vertex, or its negative-vertex counterpart at a negative one, with the chart relation $\mathfrak z^\pm_0\mathfrak z^\pm_1\mathfrak z^\pm_2=\eta$, we obtain
	\[
	\iota_{\partial_{\theta_2}}\iota_{\partial_{\theta_1}}
	\bigl(\mathrm d\mathfrak z^\pm_0\wedge\mathrm d\mathfrak z^\pm_1\wedge\mathrm d\mathfrak z^\pm_2\bigr)
	=-\,\mathrm d\eta,
	\]
	while the Gibbons--Hawking normal form \eqref{eq:gh-volume} yields
	\begin{equation}\label{eq:contractibleGHvolumeform}
		\iota_{\partial_{\theta_2}}\iota_{\partial_{\theta_1}}(-\,\Omega)
		=-\,\mathrm d\eta.
	\end{equation}
	
	Since $\Omega$ is nonvanishing on the regular part, the two sides of \eqref{eq:vertex_jacobian} agree up to a holomorphic function; the equality of the two contractions above forces this function to be identically $1$. Consequently, the map $(\mathfrak z^\pm_0,\mathfrak z^\pm_1,\mathfrak z^\pm_2)$ is a local biholomorphism at every point off the discriminant locus. The following lemma globalizes this local statement and extends $J$ and $\Omega$ across the discriminant locus.
	
	\begin{lemma}\label{lem:vertex_chart_isomorphism}
		At every vertex $p$ of the copy $\mathfrak D_{\eta_*}$, positive or negative, the vertex coordinates $\mathfrak z^\pm_j$ extend to a biholomorphism
		\begin{equation}\label{eq:vertex_chart_map}
			(\mathfrak z^\pm_0,\mathfrak z^\pm_1,\mathfrak z^\pm_2)\colon
			\mathcal W_p\xrightarrow{\ \sim\ }
			\bigl\{z\in\mathbb C^3:\ |z_0z_1z_2|<\discr\bigr\},
		\end{equation}
		covering the projection $(z_0,z_1,z_2)\mapsto z_0z_1z_2$ onto the disc $\mathbb D_{\eta_*}$ of \eqref{eq:disks_D_eta}. In particular this extends $J$ and $\Omega$ holomorphically to the whole of $\mathcal N$.
	\end{lemma}
	
	\begin{proof}
		By the reflection device it suffices to treat a positive vertex $p$; we write $\mathfrak z_j:=\mathfrak z^+_j$ and denote the map \eqref{eq:vertex_chart_map} by $\mathfrak Z_p$. The core of the argument is that the holomorphic isomorphism is furnished by the complexified $\mathbb T^2$-action. The flows of its generators identify the strata of $\mathcal W_p$ with those of the model $\{z\in\mathbb C^3:|z_0z_1z_2|<\discr\}$, and the degeneration of the coefficients along the graph is precisely what prevents the flows from reaching the boundary of any chamber in finite flow time, in particular the boundary of a bounded chamber.
		
		Consider the vector fields
		\begin{equation}\label{eq:complexified_generators}
			X_j=\frac12\left((V^{-1})_{ij}\,\widehat{\partial}_{\mu_i}-\sqrt{-1}\,\partial_{\theta_j}\right),
			\qquad j=1,2,
		\end{equation}
		where $\widehat{\partial}_{\mu_i}$ denotes the horizontal lift of $\partial_{\mu_i}$ for the connection $\vartheta$. Since $\vartheta_k(\partial_{\theta_j})=\delta_{jk}$, $\vartheta_k(\widehat{\partial}_{\mu_i})=0$ and $\mathrm d\eta(\widehat{\partial}_{\mu_i})=0$, the duality
		\begin{equation}\label{eq:xi_duality}
			\tilde\zeta_k(X_j)=\delta_{jk}\quad (k=1,2),
			\qquad
			\tilde\zeta_0(X_j)=-1,
			\qquad
			\mathrm d\eta(X_j)=0
		\end{equation}
		holds. The $X_j$ are of type $(1,0)$, dual to the $(1,0)$-coframe $(\zeta_1,\zeta_2,\mathrm d\eta)$. They are holomorphic, their pairings with the closed holomorphic coframe $(\tilde\zeta_1,\tilde\zeta_2,\mathrm d\eta)$ being constant, and they commute: the closedness of the $\tilde\zeta_k$ and of $\mathrm d\eta$ gives $\alpha([X_1,X_2])=0$ for every member $\alpha$ of that coframe, and a $(1,0)$-field annihilated by a $(1,0)$-coframe vanishes. Hence the real flows of $\mathbb C$-linear combinations of the $X_j$ generate the complexified $\mathbb T^2$-action wherever they are complete. Integrating the constant relations \eqref{eq:xi_duality} along the flows gives
		\begin{equation}\label{eq:zi_equivariance}
			\mathfrak z_j\bigl(e^{s_1X_1+s_2X_2}\cdot q\bigr)
			=
			e^{\lambda_j(s)}\,\mathfrak z_j(q)
		\end{equation}
		wherever the flow exists, with $\lambda_1(s)=s_1$, $\lambda_2(s)=s_2$ and $\lambda_0(s)=-s_1-s_2$. Equivalently,
		\begin{equation}\label{eq:xi_pushforward}
			(\mathfrak Z_p)_*X_1=z_1\partial_{z_1}-z_0\partial_{z_0},
			\qquad
			(\mathfrak Z_p)_*X_2=z_2\partial_{z_2}-z_0\partial_{z_0},
		\end{equation}
		wherever $\mathfrak Z_p$ is a local chart, so $\mathfrak Z_p$ is equivariant for the complexified $(\mathbb C^*)^2$-actions.
		
		By \eqref{eq:GH_coefficients_general_k} the difference $V-A$ is a sum of positive multiples of the rank-one matrices \eqref{eq:rank_one_matrices}, so $V\geq A>0$ on $B$ and $V^{-1}\leq A^{-1}$: the $\mu$-velocity of the real flow of any fixed complex combination of the $X_j$ is bounded by a constant depending only on $A$. Since $\eta$ is constant along the flows, every slice
		\[
		\pi^{-1}\bigl(\mathbb R^2\times\{\eta\}\bigr),
		\qquad 0<|\eta|<\discr,
		\]
		is preserved by them, and on each slice the flows are complete: in finite flow time $\mu$ travels a bounded distance, so the flow can neither escape to infinity nor leave the regular part. Each slice is connected and is foliated by open orbits of the complexified action, the $X_j$ restricting to a framing of the holomorphic tangent bundle of the slice, hence is a single orbit. The orbit map $(\mathbb C^*)^2\to\pi^{-1}(\mathbb R^2\times\{\eta\})$ is an equivariant covering and a local biholomorphism, and it is an isomorphism because the compact $\mathbb T^2$-orbit already carries the whole of the fundamental group of the slice, the bundle over $\mathbb R^2$ being trivial. By \eqref{eq:zi_equivariance} the restriction of $\mathfrak Z_p$ to a slice is an equivariant map of principal $(\mathbb C^*)^2$-spaces inducing the identity on the group, and the hypersurface $\{z_0z_1z_2=\eta\}$ is a single free orbit of the diagonal action of weights \eqref{eq:T2_weights}, so the restriction is a biholomorphism $\pi^{-1}(\mathbb R^2\times\{\eta\})\xrightarrow{\sim}\{z_0z_1z_2=\eta\}$. Assembling the slices,
		\begin{equation}\label{eq:tube_isomorphism}
			\mathfrak Z_p\colon
			\pi^{-1}\bigl(\mathbb R^2\times(\mathbb D_{\eta_*}\setminus\{\eta_*\})\bigr)
			\xrightarrow{\ \sim\ }
			\bigl\{z\in\mathbb C^3:\ 0<|z_0z_1z_2|<\discr\bigr\}
		\end{equation}
		is a biholomorphism, fibrewise over the punctured disc by construction and locally by \eqref{eq:vertex_jacobian}.
		
		Over the central plane $\{\eta=0\}$ the bound $V^{-1}\leq A^{-1}$ alone no longer controls the flows, because the coefficients blow up along the graph. It is precisely this degeneration that keeps the strata of the central fibre apart from one another. Near an edge $e$ of the copy $\mathfrak D_{\eta_*}$, of degeneration vector $\mathfrak d_e$, the coefficient matrix has the form
		\begin{equation}\label{eq:V_edge_form}
			V=\widetilde A+\potentiala_e\,\mathfrak d_e\mathfrak d_e^{T},
			\qquad
			\widetilde A\geq A,
		\end{equation}
		where $\potentiala_e$ is the anchored potential of \eqref{eq:standard_ray_potentials}, or the truncated potential \eqref{eq:truncated_edge_potential} for a bounded edge, and $\widetilde A$ is smooth across $e$, cf.\ \eqref{eq:vertex_singular_terms}. Within the plane $\{\eta=0\}$, writing $r$ for the transverse distance to $e$, the explicit formulas \eqref{eq:standard_ray_potentials} give
		\begin{equation}\label{eq:edge_blowup}
			\potentiala_e=\frac{1}{2r}\,\bigl(1+o(1)\bigr)
			\qquad\text{as } r\to0
		\end{equation}
		at every interior point of $e$. Thus the $\mathfrak d_e$-eigenvalue of $V$ blows up like $(2r)^{-1}$, the direction $\mathfrak d_e$ being normal to the edge, while all directions remain bounded below by $A$. Inverting \eqref{eq:V_edge_form},
		\begin{equation}\label{eq:Vinv_edge}
			V^{-1}
			=
			\widetilde A^{-1}
			-
			\frac{\potentiala_e\,\widetilde A^{-1}\mathfrak d_e\,\mathfrak d_e^{T}\widetilde A^{-1}}
			{1+\potentiala_e\,\mathfrak d_e^{T}\widetilde A^{-1}\mathfrak d_e}
			\ \xrightarrow[\ r\to0\ ]{}\ 
			\widetilde A^{-1}
			-
			\frac{\widetilde A^{-1}\mathfrak d_e\,\mathfrak d_e^{T}\widetilde A^{-1}}
			{\mathfrak d_e^{T}\widetilde A^{-1}\mathfrak d_e},
		\end{equation}
		a limit of rank one with kernel $\mathbb R\mathfrak d_e$: the component of the $\mu$-velocity of the flows of \eqref{eq:complexified_generators} in the collapsing direction is killed, while the component tangent to the edge has a finite limit. Quantitatively, for every fixed $v\in\mathbb R^2$ the normal component of the velocity is
		\begin{equation}\label{eq:normal_velocity}
			\mathfrak d_e^{T}V^{-1}v
			=
			\frac{\mathfrak d_e^{T}\widetilde A^{-1}v}
			{1+\potentiala_e\,\mathfrak d_e^{T}\widetilde A^{-1}\mathfrak d_e}
			=
			O(r),
		\end{equation}
		so the transverse distance decays no faster than exponentially along the flow: $|dr/dt|\leq Cr$, hence $r(t)\geq r_0e^{-Ct}$, and the edge is reached only in infinite flow time. The computation is local near the edge and hence applies to every edge of the copy. In particular, a flow started over an open chamber never reaches any part of the discriminant locus in finite time, whether the chamber is bounded or not; the strata over the boundary edges of $S_j$ are separate strata rather than limit sets of the flow. Along a noncompact leg, the end at infinity lies at infinite distance for a flow of bounded velocity. Near the vertex $p$ all three anchored potentials blow up like positive multiples of $1/r_p$, where $r_p$ is the distance to $p$ in the plane $\{\eta=0\}$, so \eqref{eq:vertex_singular_terms} and the identity $E_{\mathrm v}+E_{\mathrm h}+E_{\mathrm d}=\scaling^{-1}A$ read off \eqref{eq:rank_one_matrices} and \eqref{eq:constant_A_general_k} give
		\[
		V\ \geq\ \frac{c}{r_p}\,\bigl(E_{\mathrm v}+E_{\mathrm h}+E_{\mathrm d}\bigr)+O(1)
		\ =\ \frac{c}{\scaling\, r_p}\,A+O(1),
		\]
		and $V^{-1}=O(r_p)$ in all directions, so the vertex, too, is reached only in infinite flow time. The same estimate holds at the far endpoint of a bounded leg, a vertex of the opposite type.
		
		The equivariance \eqref{eq:zi_equivariance} then identifies the restriction of $\mathfrak Z_p$ to each stratum with the corresponding stratum of the model $\{z\in\mathbb C^3:|z_0z_1z_2|<\discr\}$, and the strata are pairwise disjoint on both sides, so $\mathfrak Z_p$ is a continuous bijection from $\mathcal W_p$ onto this set, hence a homeomorphism; this extends the complex structure $J$ across the discriminant locus by the Hartogs extension theorem, so $\mathfrak Z_p$ is a biholomorphism onto $\mathfrak Z_p(\mathcal W_p)=\{z\in\mathbb C^3:|z_0z_1z_2|<\discr\}$. It covers the projection $(z_0,z_1,z_2)\mapsto z_0z_1z_2$ by the chart equation, and $\Omega=-\,\mathrm d\mathfrak z_0\wedge\mathrm d\mathfrak z_1\wedge\mathrm d\mathfrak z_2$ extends $\Omega$ across the discriminant locus of $\mathcal W_p$ as a nowhere vanishing holomorphic volume form. At a negative vertex the reflection device applies throughout, the sign in \eqref{eq:vertex_jacobian} being the same by the contraction computation above. Applying this construction at every vertex of every copy extends $J$ and $\Omega$ holomorphically across the whole discriminant locus, hence to the whole of $\mathcal N$.
	\end{proof}
	
	The extension of the $S_3$-action from $\mathcal N_{\mathrm{reg}}$ to $\mathcal N$ is now a formality. Each $h\in S_3$ acts on $\mathcal N_{\mathrm{reg}}$ by a $J$-holomorphic map, covering the globally defined base transformation $h_B$ of \eqref{eq:base_S3_global}. The complementary set $\mathcal N\setminus\mathcal N_{\mathrm{reg}}$ is complex-analytic of complex codimension two. Let $h\in S_3$, and let $q$ approach a point of this set over $b\in\mathfrak D$; then $h(q)$ remains in the preimage of a compact neighbourhood of $h_B(b)$, which is compact since the projection $\mathcal N\to B$ has compact fibres. Thus the components of $h$ in any local chart meeting this compact set are bounded holomorphic functions outside a codimension-two analytic subset, and they extend across it by the Hartogs extension theorem. The extension is continuous and holomorphic off the singular set, hence holomorphic everywhere, and the group identities, valid on the dense open set $\mathcal N_{\mathrm{reg}}$, persist by continuity. This shows that $S_3$ acts on all of $\mathcal N$ by biholomorphisms.
	
	We now identify the complex manifold $(\mathcal N, J, \Omega)$, built from the
	topological skeleton of \S\ref{subsec:global_T2_S3} via the GH ansatz, with
	the grid crepant resolution of Section~\ref{sec:top_T2_S3}.
	The argument is global, in the spirit of \cite{lebrun1991complete} and of
	Lemma~2.2 of \cite{zharkov2004limiting}. Transporting the complex structure
	of the grid crepant resolution constructed in \S\ref{subsec:global_T2_S3} to
	$\mathcal N$ through the homeomorphism underlying that construction defines a
	second complex structure $J_{\mathrm{toric}}$ on the same topological space
	$\mathcal N$: the projection $\pi\colon\mathcal N\to B$ and the base function
	$\eta$ are common to the two structures, and only the complex structure
	differs.
	
	Both complex structures make the regular part a singular $(\mathbb C^{*})^{2}$-fibration over $\mathbb C_{\eta}$, the complexification of the global $\mathbb T^{2}$-action: on the GH side, $(\mathcal N_{\mathrm{reg}},J)\to\mathbb C_\eta$ is generated by the fields \eqref{eq:complexified_generators}, while on the toric side the action \eqref{eq:T2_action} complexifies to
	\begin{equation}\label{eq:complex_T2_action}
		(t_{1}, t_{2}) \cdot (z_{0}, z_{1}, z_{2})
		=
		\bigl( t_{1}^{-1} t_{2}^{-1} z_{0},\; t_{1} z_{1},\; t_{2} z_{2} \bigr),
	\end{equation}
	generating the fibration $(\mathcal N_{\mathrm{reg}},J_{\mathrm{toric}})\to\mathbb C_\eta$. The two fibrations share the same function $\eta$; only their $(\mathbb C^{*})^{2}$-orbit structures differ.
	
	The residue form $\Omega_{\Aff}$ of \eqref{eq:OmegaX} is defined on the regular
	part of the affine variety $\Aff$. Pulling it back to the regular part of
	the grid crepant resolution and extending it to the whole resolution, we
	obtain a holomorphic volume form $\widetilde{\Omega}_{\Aff}$ on
	$(\mathcal N,J_{\mathrm{toric}})$. The extension exists because the grid resolution is crepant.
	
	\begin{theorem}\label{thm:GH_global_isomorphism}
		There exists a biholomorphism
		\[
		\Psi \colon (\mathcal N,J) \longrightarrow (\mathcal N,J_{\mathrm{toric}})
		\]
		which is $\mathbb T^2$-equivariant, preserves $\eta$, and satisfies
		\begin{equation}\label{eq:Psi_pullback_Omega}
			\Psi^{*} \widetilde{\Omega}_{\Aff} = \Omega.
		\end{equation}
	\end{theorem}
	
	\begin{proof}
		Over $\mathbb C\setminus\mathS$ both fibrations are holomorphic principal $(\mathbb C^*)^2$-bundles. Indeed the complete action is free and transitive on each fibre, and local holomorphic sections exist by submersivity. Since the base is Stein with vanishing second integral cohomology, the exponential sequence trivialises both bundles. Choose an equivariant biholomorphism
		\[
		\Psi_C\colon\bigl(\pi^{-1}(\topoU_C),J\bigr)\xrightarrow{\ \sim\ }\bigl(\pi^{-1}(\topoU_C),J_{\mathrm{toric}}\bigr)
		\]
		compatible with $\eta$ and identifying the complexified actions.
		
		It remains to extend $\Psi_C$ across the singular fibres. Fix a root $\eta_*\in\mathfrak S$, of multiplicity $k_i$, and recall the disc $\mathbb D_{\eta_*}$ of \eqref{eq:disks_D_eta}. For each region $H_\alpha$ of the complement of the copy $\mathfrak D_{\eta_*}$ choose a positive vertex $p(\alpha)$ in its closure, which is always possible by Proposition \ref{prop:Gamma_geometry}. If $H_\alpha$ is the $j$-th chamber in the counterclockwise labelling at $p(\alpha)$, take the framing read off the vertex coordinates,
		\begin{equation}\label{eq:exp_fibre_coords}
			z^{(\alpha)}
			:=
			\bigl(\mathfrak z^+_1\,(\eta-\eta_*)^{-\delta_{j1}},\ \mathfrak z^+_2\,(\eta-\eta_*)^{-\delta_{j2}}\bigr),
		\end{equation}
		that is $(\mathfrak z^+_1,\mathfrak z^+_2)$, $(\mathfrak z^+_1/(\eta-\eta_*),\mathfrak z^+_2)$ or $(\mathfrak z^+_1,\mathfrak z^+_2/(\eta-\eta_*))$ for $j=0,1,2$; here and below the substituted coordinate $\eta-\eta_*$ is written out explicitly, the local construction of the vertex coordinates having assumed $\eta_*=0$. Since $\mathfrak z^+_1/(\eta-\eta_*)=(\mathfrak z^+_0\mathfrak z^+_2)^{-1}$ and $\mathfrak z^+_2/(\eta-\eta_*)=(\mathfrak z^+_0\mathfrak z^+_1)^{-1}$ by the chart equation, the framing is holomorphic and nonvanishing on the whole of $\pi^{-1}(\topoU_\alpha^{(\eta_*)})$, chamber stratum included. Its components are semi-invariant of weights $(1,0)$ and $(0,1)$ by \eqref{eq:T2_weights}, and the duality \eqref{eq:xi_duality} gives $X_k\log z^{(\alpha)}_i=\delta_{ik}$. Changing the choice of positive vertex modifies the framing by a factor in $\mathcal O^*(\mathbb D_{\eta_*})^2$: the componentwise ratio of two such framings is $\mathbb T^2$-invariant, the weights being the same, and is invariant under the flows of \eqref{eq:complexified_generators}, along which $\eta$ is constant. The complexified orbits over the tube are the slices $\{\eta=\mathrm{const}\}$ by the proof of Lemma \ref{lem:vertex_chart_isomorphism}, so the ratio is a holomorphic function of $\eta$ alone on $\mathbb D_{\eta_*}\setminus\{\eta_*\}$, and it extends across $\eta_*$ by the Riemann extension theorem because both framings extend, holomorphic and nonvanishing, across the chamber stratum of $H_\alpha$. Since the slices over the punctured disc and the chamber stratum are single complexified orbits, the framing exhibits $\pi^{-1}(\topoU_\alpha^{(\eta_*)})$ as a trivial principal $(\mathbb C^*)^2$-bundle over $\mathbb D_{\eta_*}$,
		\begin{equation}\label{eq:Ualpha_trivialization}
			\pi^{-1}\bigl(\topoU_\alpha^{(\eta_*)}\bigr)\cong(\mathbb C^*)^2\times\mathbb D_{\eta_*} .
		\end{equation}
		
		On the overlap of the charts of two regions $H_\alpha,H_\beta$, separated by an edge or ray $e$ of the copy and ordered so that $\alpha$ lies on the counterclockwise side of the directed edge as in \eqref{eq:local_transition_global}, the componentwise ratio
		\begin{equation}\label{eq:transition_ratio}
			f_{\alpha\beta}(\eta)
			:=
			\frac{z^{(\beta)}}{z^{(\alpha)}}
			\ \in\ (\mathbb C^*)^2
		\end{equation}
		descends to a holomorphic map $\mathbb D_{\eta_*}\setminus\{\eta_*\}\to(\mathbb C^*)^2$ by the invariance just noted. If both framings are built at the positive endpoint of $e$, the ratio is read off directly from the vertex coordinates: in the counterclockwise labelling of the chambers at that vertex, the crossings of the vertical, horizontal and diagonal legs give
		\[
		\frac{z^{(0)}}{z^{(1)}}=(\eta-\eta_*,1),
		\qquad
		\frac{z^{(2)}}{z^{(0)}}=(1,(\eta-\eta_*)^{-1}),
		\qquad
		\frac{z^{(1)}}{z^{(2)}}=((\eta-\eta_*)^{-1},\eta-\eta_*),
		\]
		in each case exactly $(\eta-\eta_*)^{\mathfrak d_e}$ for the degeneration vector $\mathfrak d_e$ of \eqref{eq:de_convention} and \eqref{eq:de_families}. A different choice of positive vertices modifies each framing by a unit, so in general
		\begin{equation}\label{eq:transition_winding_residue}
			f_{\alpha\beta}(\eta)
			=
			(\eta-\eta_*)^{\mathfrak d_e}\,u_{\alpha\beta}(\eta),
			\qquad
			u_{\alpha\beta}\in\mathcal O^*(\mathbb D_{\eta_*})^2.
		\end{equation}
		For nonadjacent regions the transition is the product of the factors along any connecting path, and interchanging $\alpha$ and $\beta$ inverts both sides of \eqref{eq:transition_winding_residue}.
		
		Keep the reference framing and propagate it across each oriented crossing by dividing the next framing by its unit factor in \eqref{eq:transition_winding_residue}. Around a closed path the product of the original ratios telescopes to one, and the product of the pure powers is one by balancing. Their quotient, the product of the units, is therefore one as well. This gives path independence and
		\begin{equation}\label{eq:matched_transitions}
			z^{(\beta)}=(\eta-\eta_*)^{\mathfrak d_e}\,z^{(\alpha)}
		\end{equation}
		holds for adjacent charts in the prescribed order. Its phase is exactly \eqref{eq:local_transition_global}. The remaining common unit may be left arbitrary.

		On the toric side the ranges over $\mathbb D_{\eta_*}$ are described by explicit coordinates. Via the local chart \eqref{eq:local_chart}, the part of the resolution over $\mathbb D_{\eta_*}$ is identified with an open subset of the local grid resolution $\widetilde \Aff_{k_i}$. A node of the copy carries the cone chart of \S\ref{subsec:discriminant_locus_Gammak}, a copy of $\mathbb C^3$ with coordinates $x_1,x_2,x_3$ in which $\eta-\eta_*=x_1x_2x_3$ by \eqref{eq:eta_standard_form} and the $\mathbb T^2$-action is diagonal with the weights listed after \eqref{eq:chart_action}, matching \eqref{eq:T2_weights} at a positive vertex and \eqref{eq:T2_action_negative_vertex} at a negative one. The part of $(\mathcal N,J_{\mathrm{toric}})$ over the chart $\topoU_\alpha^{(\eta_*)}$, formed through the quotient description \eqref{eq:quotient_homeo}, is covered by the cone charts at the nodes of $\overline{H_\alpha}$ together with the open $(\mathbb C^*)^2$-stratum over the chamber. The cone coordinates furnish framings of these range domains whose transition functions are exactly the factors $(\eta-\eta_*)^{\mathfrak d_e}$ appearing in \eqref{eq:local_transition_global}, with no residual unit left over; consequently, they reproduce precisely the cocycle \eqref{eq:matched_transitions} of the normalised GH framings.
		
		The fibre-preserving maps matching the normalised framings with the toric framings agree on every overlap by \eqref{eq:matched_transitions}, and hence assemble into a $(\mathbb C^*)^2$-equivariant biholomorphism over $\mathbb D_{\eta_*}\setminus\{\eta_*\}$, compatible with $\eta$. They extend across the whole central fibre as in the proof of Lemma \ref{lem:vertex_chart_isomorphism}. The result is an equivariant biholomorphism, compatible with $\eta$,
		\[
		\Psi_{\eta_*}\colon
		\bigl(\pi^{-1}(\mathbb R^2\times\mathbb D_{\eta_*}),J\bigr)
		\xrightarrow{\ \sim\ }
		\bigl(\pi^{-1}(\mathbb R^2\times\mathbb D_{\eta_*}),J_{\mathrm{toric}}\bigr).
		\]
		
		We finally glue the local identifications $\Psi_{\eta_*}$ to the identification $\Psi_C$ over the regular part. On each punctured disc $\mathbb D_{\eta_*}\setminus\{\eta_*\}$ the composite $\Psi_{\eta_*}\circ\Psi_C^{-1}$ is an automorphism of the toric-side bundle which is equivariant and preserves $\eta$, hence multiplication by a holomorphic map $\gamma_{\eta_*}\colon\mathbb D_{\eta_*}\setminus\{\eta_*\}\to(\mathbb C^*)^2$. For
		\[
		\mathbb C=(\mathbb C\setminus\mathfrak S)\cup\bigcup_{\eta_*\in\mathfrak S}\mathbb D_{\eta_*}
		\]
		there are no triple overlaps, so the collection $\{\gamma_{\eta_*}\}$ is automatically a multiplicative Cousin datum. Since $\mathbb C$ is Stein and $H^2(\mathbb C;\mathbb Z)=0$, the exponential sequence gives $H^1(\mathbb C,\mathcal O^*)=0$, and the Cousin problem has a solution: there exist $\gamma^C\in\mathcal O^*(\mathbb C\setminus\mathfrak S)^2$ and $\gamma^{\eta_*}\in\mathcal O^*(\mathbb D_{\eta_*})^2$ such that
		\[
		\gamma_{\eta_*}=\gamma^C\cdot(\gamma^{\eta_*})^{-1}
		\qquad\text{on }\mathbb D_{\eta_*}\setminus\{\eta_*\}.
		\]
		Equivalently this is the Mittag--Leffler decomposition for the finitely many points of $\mathfrak S$. The factor $\gamma^C$ may have essential singularities at the points of $\mathfrak S$, which is harmless because the chart $\topoU_C$ does not meet the roots of $\AffP$. Replacing $\Psi_C$ by its composition with fibrewise multiplication by $\gamma^C\circ\eta$, and $\Psi_{\eta_*}$ by its composition with fibrewise multiplication by $\gamma^{\eta_*}\circ\eta$, both central and $\eta$-preserving, the local maps agree on every overlap and assemble into the global biholomorphism $\Psi$. The compatibility with $\eta$ and the $\mathbb T^2$-equivariance hold at each stage because every modification is multiplication by a function of $\eta$ alone, hence central in the $(\mathbb C^*)^2$-framings, and the complexified actions correspond under $\Psi$ because the framings are built from the infinitesimal generators on the two sides.
		
		It remains to compare the holomorphic volume forms. On the regular part, contraction with the fibre fields gives $\iota_{\partial_{\theta_2}}\iota_{\partial_{\theta_1}}\Omega=\mathrm d\eta$ by \eqref{eq:contractibleGHvolumeform}, while for the residue form \eqref{eq:OmegaX} the same contraction is
		\[
		\iota_{\partial_{\theta_2}}\iota_{\partial_{\theta_1}}
		\Omega_{\Aff}
		=\iota_{\partial_{\theta_2}}\iota_{\partial_{\theta_1}}
		\left(-\frac{\mathrm dz_1\wedge\mathrm dz_2\wedge\mathrm d\eta}{z_1z_2}\right)
		=\mathrm d\eta,
		\]
		with the signs determined by \eqref{eq:T2_action}. Since $\Psi$ is $\mathbb T^2$-equivariant and preserves $\eta$, both $\Omega$ and $\Psi^*\widetilde\Omega_{\Aff}$ are holomorphic volume forms on $(\mathcal N_{\mathrm{reg}},J)$ whose contraction with $(\partial_{\theta_1},\partial_{\theta_2})$ equals $\mathrm d\eta$; writing $\Psi^*\widetilde\Omega_{\Aff}=f\,\Omega$, the ratio satisfies $(f-1)\,\mathrm d\eta=0$, so $f\equiv1$ on $\mathcal N_{\mathrm{reg}}$. Both forms extend holomorphically to $\mathcal N$, and the equality $\Psi^*\widetilde\Omega_{\Aff}=\Omega$ persists. This completes the proof.
	\end{proof}
	
	\subsection{Equivariant smoothing of the K\"ahler metric}
	\label{subsec:equivariant_smoothing}

	This subsection extends the K\"ahler metric $\GHg$ of the $S_3$-invariant GH
	structure of Proposition~\ref{prop:N_GH_structure} across the discriminant
	locus, while preserving both the $\mathbb T^2$- and the $S_3$-symmetry. The first step is to bring the $S_3$-action into a normal form at the nodes it fixes. As in \S\ref{subsec:GH_holomorphic_vertex_equivariant_smoothing}, the substitution $\eta\mapsto\eta-\eta_*$ of \eqref{eq:local_chart} reduces the local discussion at a copy to the case $\eta_*=0$, and the coordinate $\eta$ is used throughout.
	
	\begin{definition}[The special vertices]\label{def:special_vertices}
		A node of the discriminant locus fixed by $\tau$ is called a $\tau$-vertex, and one fixed by $\sigma$ is called a $\sigma$-vertex; similarly for $\tau\sigma$ and $\tau^2\sigma$. Each kind occurs in positive and negative type. When $3\nmid k_0$, the origin node of the $\eta=0$ copy, fixed by the whole of $S_3$, is called the origin vertex.
	\end{definition}
	The vertex coordinates constructed above are not unique, and it is precisely this freedom that the normalisations below exploit. The freedom in a solution of the correction system \eqref{eq:beta_system} is, for each $j$, an additive holomorphic function of $\eta$; adding such a function to $\beta_j$ multiplies $\mathfrak{z}^{\pm}_{j}$ by a nonvanishing holomorphic function of $\eta$. The normalisation \eqref{eq:lambda_periods} constrains the three additive functions to sum to zero, so the three factors have product $1$ and the chart equation is preserved. In addition, the integration producing the $\mathfrak{z}^{\pm}_{j}$ introduces multiplicative monodromy constants, which may likewise be chosen while preserving $\mathfrak{z}^{\pm}_{0}\mathfrak{z}^{\pm}_{1}\mathfrak{z}^{\pm}_{2}=\eta$.
	
	\begin{proposition}[Normal forms at the special vertices]\label{prop:vertex_S3_normal_form}
		At the vertices of Definition \ref{def:special_vertices}, the corrections and the exponential vertex coordinates may be chosen, within the freedom allowed, so that the $S_3$-action takes the following forms. The statement is uniform across vertex types: the formulae are written in the coordinates $\mathfrak{z}^{\pm}_{j}$, to be read as $\mathfrak{z}^{+}_{j}$ at a positive vertex and as $\mathfrak{z}^{-}_{j}$ at a negative one.
		\begin{enumerate}
			\item[\rm (i)] At a $\tau$-vertex, $\tau^*\tilde\zeta_j=\tilde\zeta_{\tau(j)}$ with $\tau\colon(0,1,2)\mapsto(2,0,1)$, and
			\[
			\tau(\mathfrak{z}^{\pm}_0,\mathfrak{z}^{\pm}_1,\mathfrak{z}^{\pm}_2)=(\mathfrak{z}^{\pm}_2,\mathfrak{z}^{\pm}_0,\mathfrak{z}^{\pm}_1).
			\]
			\item[\rm (ii)] At a $\sigma$-vertex, $\sigma^*\tilde\zeta_j=\tilde\zeta_{\sigma(j)}$ with $\sigma\colon(0,1,2)\mapsto(0,2,1)$, and
			\[
			\sigma(\mathfrak{z}^{\pm}_0,\mathfrak{z}^{\pm}_1,\mathfrak{z}^{\pm}_2)=\bigl(-\mathfrak{z}^{\pm}_0,\ (-1)^{s}\mathfrak{z}^{\pm}_2,\ (-1)^{s}\mathfrak{z}^{\pm}_1\bigr),
			\]
			where the sign $(-1)^s$ is the exponential of the fibre translation part of Proposition \ref{prop:S3_fiber_action} on the $\sigma$-stable region at the vertex.
			\item[\rm (iii)] At the origin vertex both normalizations hold simultaneously:
			\begin{equation}\label{eq:vertex_S3_action}
				\tau(\mathfrak{z}^{\pm}_0,\mathfrak{z}^{\pm}_1,\mathfrak{z}^{\pm}_2)=(\mathfrak{z}^{\pm}_2,\mathfrak{z}^{\pm}_0,\mathfrak{z}^{\pm}_1),\qquad
				\sigma(\mathfrak{z}^{\pm}_0,\mathfrak{z}^{\pm}_1,\mathfrak{z}^{\pm}_2)=(-\mathfrak{z}^{\pm}_0,-\mathfrak{z}^{\pm}_2,-\mathfrak{z}^{\pm}_1).
			\end{equation}
			Note that at the origin vertex, the exponential factor of the fibre translation part on the $\sigma$-stable region is always $(-1,-1)$.
			\item[\rm (iv)] Conjugation gives the same normal form at $\tau\sigma$- and $\tau^2\sigma$-vertices after transporting the framing and relabelling the three weights by the corresponding power of $\tau$.
		\end{enumerate}
	\end{proposition}
	\begin{proof}
		Let the stabilizer act on the vertex coordinates. For each $h$ in it, the pullback of a coordinate has the corresponding permuted weight. Its ratio to that permuted coordinate is a holomorphic unit depending on $\eta$ alone. Indeed, on a punctured fibre this follows from transitivity of the complexified action, and the ratio extends as a unit by evaluating along a local section through a chamber where both coordinates are nonzero. The permutation is determined by the weights, for either sign of the vertex.
		
		Average the triple of logarithmic differentials over the stabilizer, undoing the permutation of the indices in each summand. Each change is a holomorphic multiple of $d\eta$ on the whole disc, and their sum is zero since $d\log\eta$ is invariant. Integrating the changes with primitives vanishing at zero gives unit factors with product one. The new differentials have exactly the required transformation laws, so the remaining multipliers are constants.
		
		For $\tau$ their product is one, and constant rescalings of product one make the action cyclic. For $\sigma$ alone the fixed coordinate has multiplier $-1$ by the product equation, and the exchanged coordinates have reciprocal multipliers by $\sigma^2=1$. A constant rescaling of product one makes both exchanged multipliers equal to the chosen common sign on the stable region. This is a choice of framing. At the origin, after the cyclic normalisation, the braid relation forces the three reflection multipliers to coincide, hence all three are $-1$. The other reflections follow by conjugation and relabelling the weights.
	\end{proof}
	Proposition \ref{prop:vertex_S3_normal_form} describes the action near the special nodes; the global geometry of the fixed loci of $\tau$ and $\sigma$ is studied in \S\ref{subsec:Sigma-geometry-general} and \S\ref{subsec:Fix-sigma-geometry-general}, respectively.
	
	We now turn to the GH metric $\GHg$ itself. Its possible singularities are supported on the discriminant locus, which consists of the open edges and the nodes. Along the open edges no modification is needed: $\GHg$ is in fact already smooth there, being modelled on the Riemannian product of the Taub--NUT metric with a flat metric.
	
	Consider an edge $e$ of direction class $(-1,-1)$, lying on a line $\{\mu_1-\mu_2=c\}$ in a plane $\{\eta=\eta_*\}$, and assume $\eta_*=0$ as before. Near an interior point of $e$ only the potential of $e$ itself is singular, all other contributions being smooth across $e$, and a direct substitution gives, modulo such smooth terms,
	\begin{equation}\label{eq:edge_Taub_splitting}
		\begin{aligned}
			\GHg\sim{}&
			\frac{1}{2}\,U\Bigl(\bigl(\mathrm d\mu_1-\mathrm d\mu_2\bigr)^{2}
			+2\scaling\,|\mathrm d\eta|^{2}\Bigr)
			+\frac{1}{2U}\,\bigl(\vartheta_1-\vartheta_2\bigr)^{2}
			\\
			&+\frac{\scaling}{2}\,\bigl(\mathrm d\mu_1+\mathrm d\mu_2\bigr)^{2}
			+\frac{1}{2\scaling}\,\bigl(\vartheta_1+\vartheta_2\bigr)^{2},
		\end{aligned}
	\end{equation}
	where
	\[
	U=(\bigl(\mu_1-\mu_2-c\bigr)^{2}+2\scaling\,|\eta|^{2})^{-\frac 1 2}+3\scaling .
	\]
	The first two terms are the Gibbons--Hawking form of the complex two-dimensional Taub--NUT metric transverse to $e$, the circle collapsing along $e$ being the one generated by $\mathbf e_2-\mathbf e_1$, while the last two terms are flat along $e$. More precisely, on the universal cover of a tubular neighbourhood of $e$, obtained by unwrapping the surviving fibre circle, the model is the product of the Taub--NUT metric on $\mathbb C^2$ with a flat $\mathbb R^2$, whose smoothness across the origin is classical. Since the singular part of the GH data along $e$ coincides exactly with that of the model, and the remaining terms are smooth across $e$, the GH metric $\GHg$ extends smoothly across the open edge. The edges of the other two direction classes are reduced to this case by the $\tau$-symmetry.
	
	At the nodes the situation is different: there is no reason to expect the GH metric $\GHg$ to be smooth there, and no explicit local model is available. We therefore remove the singularity by an equivariant regularization of the K\"ahler potential in the vertex charts $\mathfrak z^{\pm}_{j}$, preserving both the $\mathbb T^2$- and the $S_3$-symmetry and modifying the metric only in arbitrarily small neighbourhoods of the nodes.
	
	The regularization rests on the following codimension-two extension theorem of Grauert--Remmert \cite{GrauertRemmert1956}:
	
	\begin{lemma}[Grauert--Remmert]\label{lem:codim2_psh_extension}
		Let $D\subset\mathbb C^d$ be a domain and let $A\subset D$ be an analytic subset of complex codimension at least $2$. Then every plurisubharmonic function on $D\setminus A$ extends uniquely to a plurisubharmonic function on $D$.
	\end{lemma}
	
	The local smoothing step is isolated in the following lemma.
	
	\begin{lemma}[Equivariant local smoothing]\label{lem:equivariant_local_smoothing}
		Let $d\ge2$, let $B\subset\mathbb C^d$ be an open ball centred at the origin, and let
		$G\subset\mathrm U(d)$ be a subgroup, acting on $\mathbb C^d$ linearly by
		$z\mapsto gz$. If $\phi$ is a
		$G$-invariant smooth strictly plurisubharmonic function on $B\setminus\{0\}$, then
		for every sufficiently small $\epsilon>0$ there exists a $G$-invariant smooth
		strictly plurisubharmonic function $\phi_{\mathrm{sm}}$ on $B$ such that $\phi_{\mathrm{sm}}=\phi$ on
		$B\setminus B(0,2\epsilon)$.
	\end{lemma}
	
	\begin{proof}
		Write $\omega_0:=\sqrt{-1}\,\partial\bar\partial|z|^2$. Since the puncture $\{0\}$
		has complex codimension $d\ge2$ in $\mathbb C^d$,
		Lemma~\ref{lem:codim2_psh_extension} provides a unique plurisubharmonic extension
		$\widehat\phi$ of $\phi$ to $B$. Each $g\in G$ is a
		biholomorphism of $B$ fixing the origin, so $\widehat\phi\circ g$ is another such
		extension, and uniqueness forces $\widehat\phi\circ g=\widehat\phi$; that is,
		$\widehat\phi$ is $G$-invariant.
		
		Plurisubharmonic functions not identically $-\infty$ are locally integrable by
		\cite{HormanderSCV}, so for a standard radial mollifier $\rho_\delta$ the
		convolution
		\[
		\phi_\delta:=\widehat\phi*\rho_\delta+\delta\,|z|^2
		\]
		is well defined and smooth on any fixed ball relatively compact in $B$ once
		$\delta>0$ is small enough. We have
		\[
		\sqrt{-1}\,\partial\bar\partial\phi_\delta
		=\big(\sqrt{-1}\,\partial\bar\partial\widehat\phi\big)*\rho_\delta+\delta\,\omega_0
		\ge\delta\,\omega_0>0.
		\]
		It is also $G$-invariant, since the mollifier depends only on $|z|$.
		
		Fix $\epsilon>0$ with $B(0,2\epsilon)\Subset B$ and set
		\[
		A_{\epsilon}:=\{z\in\mathbb C^d:\ 3\epsilon/2\le|z|\le7\epsilon/4\}.
		\]
		For $\delta<\epsilon/4$ and $z\in A_{\epsilon}$ one has
		$B(z,\delta)\subset\{\epsilon<|z'|<2\epsilon\}$, where $\widehat\phi=\phi$ is smooth;
		hence $\phi_\delta\to\phi$ in $C^\ell(A_{\epsilon})$ for every $\ell$ as $\delta\to0$. Choose
		a radial cutoff $\chi_{\epsilon}\in C^\infty(\mathbb C^d,[0,1])$ with $\chi_{\epsilon}=1$ on
		$\{|z|\le3\epsilon/2\}$ and $\chi_{\epsilon}=0$ on $\{|z|\ge7\epsilon/4\}$.
		
		Now define
		\[
		\phi_{\mathrm{sm}}:=\phi+\chi_{\epsilon}\,(\phi_\delta-\phi)\ \ \text{on }B\setminus\{0\},
		\qquad \phi_{\mathrm{sm}}(0):=\phi_\delta(0).
		\]
		Since $\phi_{\mathrm{sm}}=\phi_\delta$ on $B(0,3\epsilon/2)$ and $\phi_{\mathrm{sm}}=\phi$ off $B(0,7\epsilon/4)$,
		the function $\phi_{\mathrm{sm}}$ is smooth on $B$, coincides with $\phi$ on
		$B\setminus B(0,2\epsilon)$, and is $G$-invariant, all ingredients being radial or
		$G$-invariant. It is strictly plurisubharmonic on $B(0,3\epsilon/2)$, where
		$\phi_{\mathrm{sm}}=\phi_\delta$, and on $B\setminus B(0,7\epsilon/4)$, where $\phi_{\mathrm{sm}}=\phi$. On $A_{\epsilon}$,
		with $u:=\phi_\delta-\phi$, the Leibniz rule gives
		\[
		\sqrt{-1}\,\partial\bar\partial \phi_{\mathrm{sm}}
		=\chi_{\epsilon}\,\sqrt{-1}\,\partial\bar\partial\phi_\delta
		+(1-\chi_{\epsilon})\,\sqrt{-1}\,\partial\bar\partial\phi
		+2\operatorname{Re}\big(\sqrt{-1}\,\partial\chi_{\epsilon}\wedge\bar\partial u\big)
		+u\,\sqrt{-1}\,\partial\bar\partial\chi_{\epsilon} .
		\]
		Since $\phi$ is strictly plurisubharmonic on the compact annulus $A_{\epsilon}$, there is
		$c_0>0$ with $\sqrt{-1}\,\partial\bar\partial\phi\ge c_0\,\omega_0$ on $A_{\epsilon}$; the
		$C^2$-convergence $\phi_\delta\to\phi$ then yields
		$\sqrt{-1}\,\partial\bar\partial\phi_\delta\ge(c_0/2)\,\omega_0$ on $A_{\epsilon}$ for all small
		$\delta$, and as $0\le\chi_{\epsilon}\le1$ the convex combination satisfies the same lower
		bound. The remaining terms are bounded by $C\,\|u\|_{C^1(A_{\epsilon})}$ with $C$
		independent of $\delta$; shrinking $\delta$ so that
		$C\,\|\phi_\delta-\phi\|_{C^1(A_{\epsilon})}\le c_0/4$ gives
		\[
		\sqrt{-1}\,\partial\bar\partial \phi_{\mathrm{sm}}
		\ge\frac{c_0}{2}\,\omega_0-\frac{c_0}{4}\,\omega_0
		=\frac{c_0}{4}\,\omega_0>0
		\qquad\text{on }A_{\epsilon}.
		\]
		Thus $\phi_{\mathrm{sm}}$ is strictly plurisubharmonic on all of $B$, and the proof is complete.
	\end{proof}

	We now mollify $\GHw$ at the nodes of $\mathfrak D$, working orbit by orbit. The set of nodes of $\mathfrak D$ is finite and decomposes into $S_3$-orbits. The stabilizer of a node is either trivial, the order-three subgroup $\langle\tau\rangle$, one of the order-two subgroups generated by the reflections $\sigma,\tau\sigma,\tau^{2}\sigma$, or the whole of $S_3$; in particular, every orbit with nontrivial stabilizer is the orbit of a special vertex in the sense of Definition~\ref{def:special_vertices}, on which the $S_3$-action has the normal form of Proposition~\ref{prop:vertex_S3_normal_form}.
	
	\begin{lemma}\label{lem:orbit_equivariant_smoothing_full}
		There is a smooth K\"ahler form $\omega_{\mathrm{sm}}$ on $\mathcal N$, invariant under both $\mathbb T^2$ and $S_3$, equal to $\GHw$ outside an $S_3$-invariant family of small pairwise disjoint surgery balls around the nodes of $\mathfrak D$.
	\end{lemma}
	
	\begin{proof}
		Fix an orbit with representative $v_s$, and at $v_s$ choose the vertex coordinates of \S\ref{subsec:GH_holomorphic_vertex_equivariant_smoothing}, the $\mathfrak{z}^{+}_{j}$ at a positive vertex and the $\mathfrak{z}^{-}_{j}$ at a negative one, put in the normal form of Proposition \ref{prop:vertex_S3_normal_form}. The stabilizer of $v_s$ then acts on the chart by signed permutations of the coordinates, hence unitarily, and preserves the Euclidean balls centred at $v_s$; when the stabilizer is trivial, any choice of vertex coordinates will do. It is clear from \eqref{eq:base_S3_global} that the $S_3$-action preserves the type of a vertex, so the nodes of one orbit are all positive or all negative. Transporting the chart within the orbit by the global holomorphic action, the ball of a given radius at $v_s$ corresponds to the ball of the same radius at every other node of the orbit; taking the radius small enough, the balls around the nodes of $\mathfrak D$ are pairwise disjoint and their union is $S_3$-invariant.
		
		By the construction of Proposition \ref{prop:S3_fiber_action}, the elements of $S_3$ act on the $\mathbb T^2$-fibres through the integral automorphisms $\mathcal A_h$ of \eqref{eq:lattice_maps_AC}, so $hth^{-1}=\mathcal A_h(t)\in\mathbb T^2$ for all $h\in S_3$ and $t\in\mathbb T^2$; that is, $S_3$ normalizes $\mathbb T^2$ on $\mathcal N$. Hence the subgroup generated by $\mathbb T^2$ and the stabilizer of $v_s$ is a compact group $K$, which acts on the chart ball by unitary transformations and preserves $\GHw$ by Proposition \ref{prop:N_GH_structure}.
		
		On the punctured chart ball, a punctured ball in $\mathbb C^3$, both $H^2_{\mathrm{dR}}$ and $H^{0,1}_{\bar\partial}$ vanish, so the
		$\partial\bar\partial$-lemma applies to the real closed $(1,1)$-form
		$\GHw$: there is a smooth real function $\phi$ on the punctured ball with
		\[
		\GHw=\sqrt{-1}\,\partial\bar\partial\phi,
		\]
		necessarily strictly plurisubharmonic since $\GHw$ is positive. Averaging over $K$ and denoting the result again by $\phi$, we may assume $\phi$ $K$-invariant, still with $\sqrt{-1}\,\partial\bar\partial\phi=\GHw$. Lemma \ref{lem:equivariant_local_smoothing}, applied with $G=K$, now yields, for every sufficiently small $\varepsilon>0$, a $K$-invariant smooth strictly plurisubharmonic function $\phi_{\mathrm{sm}}$ on the chart ball, equal to $\phi$ outside $B(v_s,2\varepsilon)$.
		
		Transport these functions to the remaining nodes of the orbit: at $v=h(v_s)$ set $\phi_v:=(h^{-1})^*\phi$ and $\phi_{\mathrm{sm},v}:=(h^{-1})^*\phi_{\mathrm{sm}}$, which is independent of the choice of $h$ since two choices differ by an element of the stabilizer of $v_s$, under which $\phi$ and $\phi_{\mathrm{sm}}$ are invariant. The transported functions satisfy $h^*\phi_{h(v)}=\phi_v$ and $h^*\phi_{\mathrm{sm},h(v)}=\phi_{\mathrm{sm},v}$ for all $h\in S_3$, and $\sqrt{-1}\,\partial\bar\partial\phi_v=\GHw$ on the punctured ball at $v$. They are also $\mathbb T^2$-invariant: for $t\in\mathbb T^2$,
		\[
		t^*\phi_v=(h^{-1})^*(h^{-1}th)^*\phi=(h^{-1})^*\phi=\phi_v,
		\]
		since $h^{-1}th=\mathcal A_{h^{-1}}(t)\in\mathbb T^2$ and $\phi$ is $\mathbb T^2$-invariant, and the same computation applies to $\phi_{\mathrm{sm},v}$. The difference $\phi_{\mathrm{sm},v}-\phi_v$ vanishes outside $B(v,2\varepsilon)$, hence extends by zero to a smooth function on the complement of the nodes, supported in the surgery ball at $v$. Define, pointwise on the complement of the nodes,
		\begin{equation}\label{eq:equivariant_smoothed_metric_full}
			\omega_{\mathrm{sm}}
			=\GHw+\sqrt{-1}\,\partial\bar\partial\sum_{v}\bigl(\phi_{\mathrm{sm},v}-\phi_v\bigr),
		\end{equation}
		the sum running over the nodes of $\mathfrak D$. The sum is finite, so $\omega_{\mathrm{sm}}$ is a smooth $(1,1)$-form off the nodes, equal to $\GHw$ outside the surgery balls. On the surgery ball at $v$ the summands supported at the other nodes vanish, and the two remaining terms recombine as $\GHw+\sqrt{-1}\,\partial\bar\partial(\phi_{\mathrm{sm},v}-\phi_v)=\sqrt{-1}\,\partial\bar\partial\phi_{\mathrm{sm},v}$; since $\phi_{\mathrm{sm},v}$ is smooth and strictly plurisubharmonic on the whole ball including $v$, the form $\omega_{\mathrm{sm}}$ extends smoothly and positively across every node. Finally, the transport identities give $h^*(\phi_{\mathrm{sm},h(v)}-\phi_{h(v)})=\phi_{\mathrm{sm},v}-\phi_v$ for all $h\in S_3$, so the sum in \eqref{eq:equivariant_smoothed_metric_full} is $S_3$-invariant, and each summand is $\mathbb T^2$-invariant by the computation above; hence $\omega_{\mathrm{sm}}$ is invariant under both groups.
	\end{proof}
	
	Write $g_{\mathrm{sm}} \coloneqq \omega_{\mathrm{sm}}(\,\cdot\,,J\,\cdot\,)$ for the K\"ahler metric associated with $\omega_{\mathrm{sm}}$. We now summarize the outcome of this section.
	
	\begin{proposition}\label{prop:final_GH_structure}
		The quintuple $(\mathcal N,J,\Omega,g_{\mathrm{sm}},\omega_{\mathrm{sm}})$ is a smooth K\"ahler threefold endowed with a holomorphic $S_3$-action extending the action of Proposition \ref{prop:S3_fiber_action}, under which the holomorphic volume form $\Omega$ and the K\"ahler metric $g_{\mathrm{sm}}$ are invariant. Moreover:
		\begin{enumerate}
			\item[\rm (a)] as a complex manifold, $(\mathcal N,J)$ is holomorphically isomorphic to the grid crepant resolution of the affine hypersurface $\Aff$ of Section \ref{sec:top_T2_S3};
			\item[\rm (b)] $\Omega$ is nowhere vanishing; in particular, $\mathcal N$ has trivial canonical bundle;
			\item[\rm (c)] the K\"ahler form $\omega_{\mathrm{sm}}$ and its associated metric $g_{\mathrm{sm}}$ are $\mathbb T^2$-invariant, and there exists a sufficiently small $\delta_0>0$ such that
			\[
			\omega_{\mathrm{sm}}=\GHw,
			\qquad
			g_{\mathrm{sm}}=\GHg
			\qquad
			\text{on }\ 
			\mathcal N\setminus\pi^{-1}\Bigl(\bigcup_{v}B_{A}(v;\delta_0)\Bigr),
			\]
			where $B_{A}(v;\delta_0)\subset B$ denotes the $g_A$-ball of radius $\delta_0$ about $v$, and the union runs over the nodes $v$ of $\mathfrak D$; in particular, the two pairs coincide on $\pi^{-1}(\{r_A>C\})$ for all sufficiently large $C$.
		\end{enumerate}
	\end{proposition}
	
	\begin{proof}
		The complex structure $J$ and the holomorphic volume form $\Omega$ extend across the discriminant locus by Lemma \ref{lem:vertex_chart_isomorphism}, and the $S_3$-action extends to $\mathcal N$ by biholomorphisms by the Hartogs argument following that lemma; the invariance of $\Omega$ persists from $\mathcal N_{\mathrm{reg}}$ by continuity. Assertion {\rm(a)} is Theorem \ref{thm:GH_global_isomorphism}. For {\rm(b)}, the identity $\Omega=-\,\mathrm d\mathfrak z^\pm_0\wedge\mathrm d\mathfrak z^\pm_1\wedge\mathrm d\mathfrak z^\pm_2$ of \eqref{eq:vertex_jacobian} shows that $\Omega$ is nowhere vanishing in every vertex chart, hence on all of $\mathcal N$. For {\rm(c)}, the $\mathbb T^2$-invariance is Lemma \ref{lem:orbit_equivariant_smoothing_full}. The nodes of $\mathfrak D$ being finite in number, there exists $\delta_0>0$ such that the surgery ball at each node $v$ may be chosen inside $\pi^{-1}(B_{A}(v;\delta_0))$, and the displayed equality then holds by the same lemma. The final assertion follows since the complement of $\bigcup_v B_{A}(v;\delta_0)$ contains $\{r_A>C\}$ for all sufficiently large $C$, the balls $B_{A}(v;\delta_0)$ being bounded.
	\end{proof}
	
	Outside the surgery balls the K\"ahler form is $\GHw$, and the failure of the Calabi--Yau condition \eqref{eq:gh-cy} is measured by the volume form error $W/\det V-1$: writing $V=A+v$ as in \S\ref{subsec:linearized_GH_general_k}, the linearized relation \eqref{eq:linearized_CY_general_k} gives
	\[
	\frac{W}{\det V}-1=-\,\frac{\det v}{\det V},
	\qquad
	\det v
	=\potentiala_{\mathrm h}^{\mathrm{tot}}\potentiala_{\mathrm v}^{\mathrm{tot}}
	+\potentiala_{\mathrm h}^{\mathrm{tot}}\potentiala_{\mathrm d}^{\mathrm{tot}}
	+\potentiala_{\mathrm v}^{\mathrm{tot}}\potentiala_{\mathrm d}^{\mathrm{tot}}
	\ge0 .
	\]
	The potentials $\potentiala_\bullet^{\mathrm{tot}}$ are singular along the discriminant locus; hence, as $r_A\to\infty$, the volume-form error is $O(r_A^{-2})$ only on the region bounded away from $\mathfrak D$, while if the $g_A$-distance to $\mathfrak D$ is bounded above, the volume-form error is only $O(r_A^{-1})$.
	
	\section{Crepant resolution of the \texorpdfstring{$\tau$}{tau}-quotient and metric surgery}\label{sec:tau-resolution-general}
	
	In this section we resolve the singularity of the automorphism $\tau$ and correct the metric on the resolution. With respect to the complex structure $J$ of Proposition \ref{prop:final_GH_structure}, the automorphism $\tau$ has a transverse $A_2$ singularity along its fixed locus, so that a natural crepant resolution of the quotient $\mathcal N/\langle\tau\rangle$ exists. Set
	\[
	\Sigma:=\operatorname{Fix}(\tau)\subset\mathcal N .
	\]
	In \S\ref{subsec:Sigma-geometry-general} we introduce holomorphic coordinate systems covering $\Sigma$; in particular, over the tail part of $\Sigma$ we use coordinates of logarithmic type, the reason being that the metric $g_{\mathrm{sm}}$, which on the tail part is nothing but $\GHg$, has uniform two-sided bounds in these coordinates. In \S\ref{subsec:ALE-gluing-general} we glue, along $\Sigma$, the symmetric three-centre ALE-$A_2$ metric of \S\ref{subsec:three-center-EH} with fixed scaling parameter, so that the $\sigma$-symmetry is inherited. The glued metric, however, leaves a volume-form error that fails to decay along the end of $\Sigma$. We resolve this in \S\ref{subsec:asymptotic-MA-general} in two steps: first set a gauge transformation on the triple cover $\eta=\rootsv^{3}$ removes the twisting of the tail model by the $S_3$-action and splits the model geometry into constant fibre and base parts; then the fibrewise complex Monge--Amp\`ere equation is solved on the resolved model fibre by Hein's method, the obstruction to the integrability condition being an explicit volume flux carried by the ALE blocks, which is compensated by shifting the background metric by the exact multiple of the logarithmic Green function of the fibre end. The resulting Calabi--Yau correction of the model is finally transplanted to the conical region of the resolution, and the positivity of the corrected metric together with the decay of its volume error is verified there.
	
	By \eqref{eq:base_S3_global}, the base map $\tau_B$ fixes only the axis
	\begin{equation}\label{eq:fixtau}
		\fixtau:=\{(\mu_1,\mu_2,\eta)\in\mathbb R^2\times\mathbb C:\ \mu_1=\mu_2=0\} ,
	\end{equation}
	and the orbit projection maps $\Sigma$ onto it: $\pi(\Sigma)=\fixtau$. Restricting the orbit projection $\pi$ to $\Sigma$ yields
	\begin{equation}\label{eq:pietadefinition}
		\pieta\colon\Sigma\longrightarrow\mathbb C_\eta .
	\end{equation}
	By Remark \ref{rem:origin_mod3_strong}, the only node of a copy $\mathfrak D_{\eta_*}$ that can lie on the axis is its origin vertex, present precisely when $3\nmid k_{\eta_*}$; these are the $\tau$-vertices of Definition \ref{def:special_vertices}. The roots of $\AffP$ are partitioned according to the residue of the multiplicity modulo $3$ as
	\[
	\mathS_\pm:=\{\eta_*\in\mathS\mid k_{\eta_*}\equiv\pm1\pmod3\},
	\qquad
	\mathS_0:=\{\eta_*\in\mathS\mid k_{\eta_*}\equiv0\pmod3\},
	\]
	with $\mathS_+$ and $\mathS_-$ corresponding to the positive and the negative $\tau$-vertices, respectively, and $\mathS=\mathS_\pm\cup\mathS_0$. For $\eta_*\in\mathS_0$ the origin is the barycentre of the central hexagon, and the whole copy stays at positive distance from the axis. We measure the distance to the axis by the norm
	\begin{equation}\label{eq:mu-A-norm}
		|\mu|_A^{2}:=a_{ij}\mu_i\mu_j
	\end{equation}
	of the constant matrix $A$ of \eqref{eq:constant_A_general_k}, so that the distance function of Definition~\ref{def:distancerA} reads $r_A^{2}=|\mu|_A^{2}+3\scaling^{2}|\eta|^{2}$; since $\mathcal A_hA\mathcal A_h^{T}=A$ for $h\in S_3$, the norm $|\mu|_A$ is invariant under the planar $S_3$-action \eqref{eq:base_S3_global}. The cylinders
	\[
	\mathCr:=\{(\mu,\eta)\in\mathbb R^2\times\mathbb C:
	|\mu|_A<\sqrt{2\scaling}\,r\}
	\]
	are $S_3$-invariant. Choose $r$ so small that for $\eta_*\in\mathS_0$ the moment disc lies entirely in the central chamber, and for $\eta_*\in\mathS_\pm$ it meets only the central node and its three incident germs. We use $\mathCr\cap B$ for the regular part of the cylinder.
	
	Throughout this section we write $\varpi:=e^{2\pi\sqrt{-1}/3}$ for the fixed cube root of unity and denote the total monopole charge by
	\[
	\mathK:=\sum_{\eta_*\in\mathS}k_{\eta_*}=k_0+2\sum_{i=1}^n k_i .
	\]
	For $\eta_*\in\mathS_\pm$ set $\epsilon(\eta_*):=\pm1$, and encode the branch data of $\Sigma$ in the rational function
	\[
	\AffPP(\eta):=\prod_{\eta_*\in\mathS_\pm}(\eta-\eta_*)^{\epsilon(\eta_*)},
	\qquad
	\mathk:=-\operatorname{ord}_{\infty}\AffPP
	=\sum_{\eta_*\in\mathS_\pm}\epsilon(\eta_*).
	\]
	The exponent $\mathk$ is the degree of the numerator minus that of the denominator. We have $\mathk\equiv\mathK\pmod3$, and the reflected nonzero roots occur in pairs with the same sign. Thus $\mathk$ is odd exactly when $0\in\mathS_\pm$.
	
	\subsection{The geometry of \texorpdfstring{$\Sigma$}{Sigma} and its uniform tubular neighbourhood}
	\label{subsec:Sigma-geometry-general}
	
	The vertex coordinates $\mathfrak z^\pm_j$ of \S\ref{subsec:GH_holomorphic_vertex_equivariant_smoothing} are defined only near the vertices; for the analysis of the present section it is more convenient to use canonical global functions on the whole cylinder $\mathCr$, constructed by the same correction method. Superimposing the per-copy solutions of the correction system \eqref{eq:beta_system} as in \S\ref{subsec:GH_holomorphic_vertex_equivariant_smoothing} produces corrected closed $(1,0)$-forms $\tilde\zeta_j$ on the regular part of the preimage of $\mathCr$ in $\mathcal N$, and the exponentials
	\[
	z_j:=\exp\int\tilde\zeta_j,\qquad j=0,1,2,
	\]
	are single-valued: as in the construction \eqref{eq:zi_from_lambda} of the vertex coordinates, the relevant periods are integral, the fibre circle periods by the normalisation of the connection. The functions $z_0,z_1,z_2$ are meromorphic on the preimage of $\mathCr$, holomorphic away from the fibres over $\mathS_-$, and $\mathbb T^2$-covariant with the weights \eqref{eq:T2_weights}. Summing the defining equations of \eqref{eq:beta_system} over $j=0,1,2$ shows that $\tilde\zeta_0+\tilde\zeta_1+\tilde\zeta_2=S(\eta)\,d\eta$ with $S$ holomorphic on the cylinder, and the local normalisations \eqref{eq:lambda_periods} and \eqref{eq:yi_from_lambda} give $S$ a simple pole of residue $\epsilon(\eta_*)$ at each $\eta_*\in\mathS_\pm$ and no other poles; absorbing the entire discrepancy into $\beta_0$, exactly as in the normalisation leading to \eqref{eq:lambda_periods}, one achieves
	\begin{equation}\label{eq:cylinder-product}
		\tilde\zeta_0+\tilde\zeta_1+\tilde\zeta_2=d\log \AffPP,
		\qquad
		z_0z_1z_2=\AffPP(\eta),
	\end{equation}
	and then, from $dz_j=z_j\tilde\zeta_j$ and \eqref{eq:gh-volume}, by the same computation as for \eqref{eq:vertex_jacobian},
	\begin{equation}\label{eq:dz-wedge}
		dz_0\wedge dz_1\wedge dz_2=-\AffPP'(\eta)\,\Omega .
	\end{equation}
	Moreover, by the same normalisation argument as in Proposition \ref{prop:vertex_S3_normal_form}, the corrections and the integration constants can be chosen so that the $S_3$-action takes the normal form
	\begin{equation}\label{eq:S3-cylinder-laws}
		\tau^*(z_0,z_1,z_2)=(z_2,z_0,z_1),
		\qquad
		\sigma^*(z_0,z_1,z_2)=(-1)^{\mathk}(z_0,z_2,z_1),
	\end{equation}
	compatibly with $\sigma^*\eta=-\eta$. Finally, the two triples are compatible near the vertices: at a positive $\tau$-vertex each ratio $z_j/\mathfrak z^+_j$, and at a negative one each ratio $z_j^{-1}/\mathfrak z^-_j$, is a nonvanishing holomorphic function of $\eta$ alone, independent of $j$, both triples being exponentials of primitives of the same corrected forms and obeying the same cyclic $\tau$-law. In particular, in a negative vertex chart the polar divisor of $z_j$ is the coordinate hyperplane $\{\mathfrak z^-_j=0\}$. The exact $\tau$-law of \eqref{eq:S3-cylinder-laws} forces the three restrictions $z_j|_\Sigma$ to agree: for $p\in\Sigma$ one has $z_0(p)=z_0(\tau p)=(\tau^*z_0)(p)=z_2(p)$, and likewise $z_1(p)=z_0(p)$.
	
	\begin{definition}[The sheet function]\label{def:s-coordinate}
		The \emph{sheet function} of $\Sigma$ is the common restriction
		\[
		\mathfs:=z_0|_\Sigma=z_1|_\Sigma=z_2|_\Sigma,
		\]
		a global meromorphic function on $\Sigma$ satisfying the Kummer relation
		\begin{equation}\label{eq:s-kummer}
			\mathfs^3=\AffPP\circ\pieta .
		\end{equation}
	\end{definition}
	
	The pair $(\pieta,\mathfs)$ identifies $\Sigma$ with the smooth affine trigonal curve defined by \eqref{eq:s-kummer}, the cyclic cubic of the $\eta$-line; where $\AffPP$ has poles this is read in the chart $\mathfs^{-1}$, the negative $\tau$-vertices being the points at infinity in the $\mathfs$-coordinate. By the comparison with the vertex coordinates above, $\mathfs$ has a simple zero over each $\eta_*\in\mathS_+$, a simple pole over each $\eta_*\in\mathS_-$, and no other zeros or poles; moreover \eqref{eq:S3-cylinder-laws} restricts to $\sigma^*\mathfs=(-1)^{\mathk}\mathfs$.
	
	Differentiating \eqref{eq:s-kummer} yields
	\begin{equation}\label{eq:s-kummer-diff}
		3\mathfs^{2}\,d\mathfs=(\AffPP'\circ\pieta)\,d\eta ,
	\end{equation}
	with the pole case read in the coordinate $\mathfs^{-1}$. Off the branch set $\eta$ is a coordinate on $\Sigma$, and $d\mathfs$ vanishes precisely above the zeros of $\AffPP'$. At a positive branch point \eqref{eq:dz-wedge} is nondegenerate, and at a negative one the reciprocal triple satisfies $d(z_0^{-1})\wedge d(z_1^{-1})\wedge d(z_2^{-1})=-(1/\AffPP)'\Omega$ with nonzero coefficient. In these coordinates $\Sigma$ is the diagonal, with parameter $\mathfs$ or $\mathfs^{-1}$, respectively.

	We next describe the topology of $\Sigma$: its sheets are permuted by the diagonal $3$-torsion subgroup of the structure torus.
	
	\begin{definition}[The diagonal deck group]\label{def:G-Delta}
		The diagonal deck group is the $\mathcal A_\tau$-fixed subgroup of the structure torus,
		\[
		\decktau:=\{h\in\mathbb T^2\mid \mathcal A_\tau(h)=h\}
		=\{(\varpi^m,\varpi^m)\in\mathbb T^2\mid m\in\mathbb Z/3\mathbb Z\}
		\cong\mathbb Z/3\mathbb Z .
		\]
	\end{definition}
	
	Over a regular point $(0,0,\eta)$ of the axis, the fibre of $\Sigma$ is a principal $\decktau$-homogeneous space of three points, and the group acts diagonally: for $h=(\varpi^m,\varpi^m)$ the weights \eqref{eq:T2_weights} give
	\begin{equation}\label{eq:G-Delta-on-triple}
		R_h^*z_j=\varpi^m\,z_j,
		\qquad j=0,1,2,
	\end{equation}
	since $\varpi^{-2m}=\varpi^m$. The reciprocal triple transforms by $\varpi^{-m}$. The projection $\pieta$ is proper since $\pi$ is proper and $\Sigma$ is closed over the axis. The group $\decktau$ acts transitively on each unbranched fibre. At a branch value the local coordinate is $\mathfs$ or $\mathfs^{-1}$ and the ramification index is three. For a disconnected trivial cover $\decktau$ denotes the distinguished cyclic subgroup of deck transformations.
	
	Choose $\inftyradius$ so large that the disc of this radius contains all branch values and, when $\AffPP$ is nonconstant, all zeros of its derivative. Set
	\[
	\Sigma_\infty:=\{p\in\Sigma\mid |\pieta(p)|>\inftyradius\}.
	\]
	Then $\pieta$ restricts to an unbranched triple covering with the distinguished action of $\decktau$. The sheet function is holomorphic and nowhere zero there, with nonvanishing differential unless $\AffPP\equiv1$. Since
	\[
	\AffPP(\eta)=\eta^{\mathk}\bigl(1+O\bigl(|\eta|^{-1}\bigr)\bigr)
	\]
	near infinity, the branches of the sheet function on the local sheets are labelled by $m\in\mathbb Z/3\mathbb Z$ and expand as
	\begin{equation}\label{eq:s-tail-expansion}
		\mathfs^{(m)}(\eta)
		=
		\varpi^m\,\eta^{\mathk/3}
		\bigl(1+O\bigl(|\eta|^{-1}\bigr)\bigr),
		\qquad m\in\mathbb Z/3\mathbb Z .
	\end{equation}
	Analytic continuation once around the puncture increases $\arg \AffPP$ by $2\pi \mathk$, hence sends $\mathfs$ to $\varpi^{\mathk}\mathfs$.
	
	Thus, when $3\nmid \mathk$, the monodromy around infinity is the $3$-cycle $m\mapsto m+\mathk\pmod3$, the tail $\Sigma_\infty$ is connected, and $\decktau$ exhibits it as a connected $3:1$ covering of $\{|\eta|>\inftyradius\}$, permuting the three points of each fibre transitively. A connected triple covering of an annulus being an annulus, there is then a global coordinate $\rootsv$ on $\Sigma_\infty$, unique up to multiplication by a cube root of unity, in which the projection reads $\eta=\rootsv^3$; the Kummer relation \eqref{eq:s-kummer} now reads $\mathfs^3=\rootsv^{3\mathk}\bigl(1+O(|\rootsv|^{-3})\bigr)$, so, adjusting $\rootsv$ by a cube root of unity,
	\begin{equation}\label{eq:s-tail-uniform}
		\mathfs=\rootsv^{\mathk}\bigl(1+O\bigl(|\rootsv|^{-3}\bigr)\bigr).
	\end{equation}
	Consider the four open sectors
	\begin{equation}\label{eq:tail-sectors}
		\Sigma_{\infty,j}:=\bigl\{p\in\Sigma_\infty:\ \bigl|\arg\bigl(\rootsv(p)\,e^{-j\pi\sqrt{-1}/2}\bigr)\bigr|<\tfrac{\pi}{3}\bigr\},
		\qquad j\in\mathbb Z/4\mathbb Z .
	\end{equation}
	Each of them has argument span $2\pi/3$, hence contains no two points differing by a factor $\varpi^{\pm1}$; therefore $\eta=\rootsv^3$ is injective on $\Sigma_{\infty,j}$, with nonvanishing derivative, and maps it biholomorphically onto the slit plane
	\begin{equation}\label{eq:tail-sectors-codomain}
		\mathcV_j := \{\, \eta\in\mathbb{C}_\eta \;:\;
		|\eta| > \inftyradius,\ 
		\arg\eta \not\equiv \frac{3j\pi}{2}+\pi \pmod{2\pi} \,\}.
	\end{equation}
	
	The four sectors cover $\Sigma_\infty$, the centres of the arcs being $\pi/2$ apart while each arc has length $2\pi/3$. The point of the sector choice is that within each $\Sigma_{\infty,j}$ the relation $\mathfs^3=\AffPP(\eta)$ has only one solution: over a base point of the slit plane the sector contains exactly one of the three points of $\Sigma$. In particular the base coordinate $\eta$ is injective on each sector, which is what makes the tubular charts of Proposition \ref{prop:hol-frame-ALE-general} into products and defines their retractions. Finally, the sector cover is $\sigma$-symmetric: writing $\sigma^*\rootsv=\alpha\,\rootsv$ with $\alpha^3=-1$, the law $\sigma^*\mathfs=(-1)^{\mathk}\mathfs$ together with \eqref{eq:s-tail-uniform} forces $\alpha^{\mathk}=(-1)^{\mathk}$, and $-1$ is the only cube root of $-1$ with this property when $3\nmid \mathk$; hence $\sigma$ acts on the $\rootsv$-circle by the antipodal map and exchanges the opposite sectors $\Sigma_{\infty,j}$ and $\Sigma_{\infty,j+2}$.
	
	If $3\mid\mathk$, the monodromy around infinity is trivial, and $\Sigma_\infty$ splits into three components $\Sigma_\infty^{(m)}$, permuted transitively by the deck group $\decktau$. Moreover, $\pieta$ maps each component biholomorphically onto $\{|\eta|>\inftyradius\}$, so the base coordinate serves as a global chart coordinate on each component; when $\mathk\neq0$, the branch $\mathfs^{(m)}$ in turn exhibits its component as a $(|\mathk|/3):1$ covering of an end of $\mathbb C^*$ by \eqref{eq:s-tail-expansion}.
	
	In this case, the structure in fact becomes more transparent in the fibre coordinates: we may assume that $\{|\eta|>\inftyradius\}$ is contained in $\topoU_C$, so that the $\mathbb T^2$-fibres carry the global coordinates $(\lambda_1,\lambda_2)$, in which, by Definition~\ref{def:S3_action_UC}, the $\tau$-fixed points of the fibre over $\eta$ are described by $\lambda_1=\lambda_2=\lambda$ with $\lambda^3=\varphiS(\eta)$.
	By {\rm(ii)} of Definition~\ref{def:S3_action_UC}, the winding number of $\varphiS$ at infinity is $\mathK$, which is divisible by $3$ since $\mathK\equiv\mathk\pmod3$. The cube root $\varphiS^{1/3}$ is therefore single-valued on $\{|\eta|>\inftyradius\}$, and the three branches are precisely the points 
	\begin{equation}\label{eq:componentwhen3d0}
		\bigl(0,\,0,\,\eta,\,\varpi^m\varphiS(\eta)^{1/3},\,\varpi^m\varphiS(\eta)^{1/3}\bigr),\qquad m\in\mathbb Z/3\mathbb Z.
	\end{equation}
	Moreover, $\sigma$ acts on the fibres over $\topoU_C$ by $(\lambda_1,\lambda_2)\mapsto\bigl(\psiS(\eta)\lambda_2,\psiS(\eta)\lambda_1\bigr)$, and Definition~\ref{def:S3_action_UC}{\rm(i)} gives $\varphiS(\eta)\psiS(\eta)^3=\varphiS(-\eta)$, so $\sigma$ carries the branch labelled $m$ over $\eta$ to a branch over $-\eta$; the two labels differ by a constant $c\in\mathbb Z/3\mathbb Z$, since
	\[
	\psiS(\eta)\,\varphiS(\eta)^{1/3}=\varpi^{c}\,\varphiS(-\eta)^{1/3}
	\]
	by the same identity, the ratio of the two sides being a continuous cube root of unity on the annulus, hence constant. Applying $\sigma$ twice shifts the label by $2c$; but $\sigma$ is an involution, expressed in the fibre coordinates by the first identity of Definition~\ref{def:S3_action_UC}{\rm(i)}, so $2c\equiv0\pmod3$, forcing $c=0$. Thus $\sigma$ carries the branch labelled $m$ over $\eta$ to the branch with the same label over $-\eta$, and hence preserves each of the three components of $\Sigma_\infty$.
	
	If $\mathS_\pm\neq\varnothing$, the Riemann--Hurwitz formula for the compactified covering $\bar{\Sigma}\to\mathbb{P}^1$, branched with index $3$ at the branch values and also at $\infty$ when $3\nmid \mathk$, gives $\chi(\bar{\Sigma})=4-2\#(\mathS_\pm)$ or $6-2\#(\mathS_\pm)$ in the two cases respectively; removing the one or three points over $\infty$, respectively, then yields
	\begin{equation}\label{eq:chi-Sigma}
		\chi(\Sigma)=3-2\,\#(\mathS_\pm).
	\end{equation}
	When $\mathS_\pm=\varnothing$ the covering is trivial, $\Sigma$ consisting of three disjoint copies of $\mathbb{C}_\eta$ (cf. \eqref{eq:componentwhen3d0}), and \eqref{eq:chi-Sigma} remains valid.
	
	Next we study the eigenfunctions of $\tau$, which play an important role in the analysis that follows. In particular, $\tau$ has a transverse $A_2$ singularity along $\Sigma$.
	
	\begin{lemma}[The local eigenfunctions]\label{lem:w-global}
		In terms of the triple $(z_0,z_1,z_2)$ constructed at the beginning of this subsection, set
		\[
		w_0:=z_0+z_1+z_2,
		\qquad
		w_1:=z_0+\varpi\,z_1+\varpi^2z_2,
		\qquad
		w_2:=z_0+\varpi^2z_1+\varpi\,z_2,
		\]
		and let $w_0^-,w_1^-,w_2^-$ denote the same combinations formed from the reciprocal triple. Then:
		\begin{enumerate}
			\item[\rm (i)] when restricted to their respective domains of definition, $w_0|_\Sigma=3\mathfs$ and $w_1|_\Sigma\equiv w_2|_\Sigma\equiv0$; likewise, $w_0^-|_\Sigma=3\mathfs^{-1}$ and $w_1^-|_\Sigma\equiv w_2^-|_\Sigma\equiv0$;
			\item[\rm (ii)] the $w_i$ obey the transformation laws
			\begin{equation}\label{eq:S3-w-cylinder-laws}
				\begin{aligned}
					\tau^{*}\bigl(w_0,w_1,w_2\bigr)
					&=\bigl(w_0,\varpi w_1,\varpi^{2}w_2\bigr),\\
					\sigma^{*}\bigl(w_0,w_1,w_2\bigr)
					&=(-1)^{\mathk}\bigl(w_0,w_2,w_1\bigr).
				\end{aligned}
			\end{equation}
			The same laws hold for the reciprocal combinations.
			\item[\rm (iii)] we have the volume identities
			\begin{equation}\label{eq:dr-wedge}
				\begin{aligned}
					dw_0 \wedge dw_1 \wedge dw_2
					&= 3(\varpi - \varpi^{2}) \, \AffPP'(\eta) \, \Omega, \\
					dw_0^{-} \wedge dw_1^{-} \wedge dw_2^{-}
					&= 3(\varpi - \varpi^{2}) \, \bigl(1/\AffPP\bigr)'(\eta) \, \Omega.
				\end{aligned}
			\end{equation}
		\end{enumerate}
	\end{lemma}
	
	The proof of Lemma~\ref{lem:w-global} is a direct computation. For each $\eta_*\in\mathS_\pm$ choose a disc
	\[
	\mathbb B_{2\etaplanedelta}(\eta_*)=\{\eta\in\mathbb C:|\eta-\eta_*|<2\etaplanedelta\}.
	\]
	Take the closed discs disjoint and sufficiently small that $\AffPP$ at a positive vertex, or $1/\AffPP$ at a negative vertex, is univalent on a slightly larger disc. By \eqref{eq:dr-wedge} and injectivity on the trace, the corresponding triple is a chart on a neighbourhood of the trace over this closed disc. Write $\mathbb B_{\etaplanedelta}(\eta_*)$ for the smaller disc and set
	\begin{equation}\label{eq:Sigma-delta}
		\Sigma_\etaplanedelta := \Sigma \cap \pieta^{-1}\Bigl(\mathbb{C} \setminus \bigcup_{\eta_* \in \mathS_\pm} \mathbb{B}_{\etaplanedelta}(\eta_*)\Bigr),
	\end{equation}
	the part of $\Sigma$ lying over the complement of the $\etaplanedelta$-discs; it contains the tail $\Sigma_\infty$. When $\mathS_\pm \neq \varnothing$, the surface $\Sigma_\etaplanedelta$ is connected; in the degenerate case $\mathS_\pm = \varnothing$, there are no discs to remove, $\Sigma_\etaplanedelta = \Sigma$ consists of three disjoint copies of $\mathbb{C}$, and the constructions below are then applied component by component.
	
	Before constructing logarithmic primitives, we put the connection into a radial form on the tail. Enlarging $\inftyradius$ if necessary, we assume that $\{|\eta|>\inftyradius/2\}$ is contained in the chart $\topoU_C$ and contains no root of $\AffP$, so that over $\{|\eta|>\inftyradius\}$ the $\mathbb T^2$-fibres carry the global coordinates $(\lambda_1,\lambda_2)$ of Definition~\ref{def:S3_action_UC}.
	
	\begin{lemma}[The radial connection on the tail]\label{lem:tail-radial-connection}
		After enlarging $\inftyradius$, the $S_3$-covariant connection $\vartheta$ of \eqref{eq:connection_average} may be modified by an exact $S_3$-covariant $1$-form so that over $\{|\eta|>\inftyradius\}$, in the trivialisation given by the chart $\topoU_C$, it takes the form
		\begin{equation}\label{eq:radial-tail-gauge}
			\vartheta_i=d\theta_i+\alpha_i-\frac13\,d\arg\varphiS,
			\qquad
			\alpha_i=\sqrt{-1}\,\bigl(A_i\,d\eta-\bar A_i\,d\bar\eta\bigr),
			\qquad
			A_i(0,\eta)=0.
		\end{equation}
		Moreover, one may take
		\begin{equation}\label{eq:radial-A-def}
			A_i(\mu,\eta):=\int_{0}^{1}\mu_k\,\frac{\partial V_{ik}}{\partial\eta}(t\mu,\eta)\,dt,
		\end{equation}
		and we have the following estimates:
		\begin{equation}\label{eq:radial-alpha-estimate}
			A_i=O\bigl(|\mu|_A|\eta|^{-2}\bigr),
			\qquad
			\alpha_i=O\bigl(|\mu|_A|\eta|^{-2}\bigr),
			\qquad
			d\arg\varphiS=O\bigl(|\eta|^{-1}\bigr),
		\end{equation}
		with one further power of $|\eta|^{-1}$ gained by each additional $\eta$-derivative. The modification preserves the curvature and the $S_3$-covariance, and it is equal to the original connection of \eqref{eq:connection_average} in $\{|\eta|<\inftyradius/2\}$.
	\end{lemma}
	
	\begin{proof}
		
		The first equation of \eqref{eq:gh-integrability} gives $\partial_{\mu_j}A_i=\partial_\eta V_{ij}$ by radial integration. Since $\partial_{\mu_i}W(0,\eta)=0$ by $\tau$-invariance, the second equation gives $4\partial_{\bar\eta}A_i=-\partial_{\mu_i}W$. Thus the curvature is $\curvatureF_i$. Under $h$ the vector of $A_i$ transforms by $\mathcal A_h$ times the sign of $h^*d\eta$, so $\alpha$ is covariant. The angular translation terms cancel in $d\theta-\tfrac13(1,1)^T d\arg\varphiS$ by Definition~\ref{def:S3_action_UC}{\rm(i)}.
		
		Let $\vartheta=(\vartheta_1,\vartheta_2)$ be the connection of \eqref{eq:connection_average}. Over the tail the difference
		\[
		\vartheta'_i:=\vartheta_i-\bigl(d\theta_i+\alpha_i-\tfrac13\,d\arg\varphiS\bigr),
		\qquad i=1,2,
		\]
		defines a closed $\mathfrak t^2$-valued base $1$-form $\vartheta'=(\vartheta'_1,\vartheta'_2)$, and it is $S_3$-covariant. The base $\{|\eta|>\inftyradius\}\times\mathbb R^2$ retracts onto the circle $\{|\eta|=\mathrm{const}\}$, whose only cohomology generator is $\operatorname{Im}(d\eta/\eta)=d\arg\eta$. Thus
		\[
		[\vartheta']=v\otimes \Bigl[\operatorname{Im}\frac{d\eta}{\eta}\Bigr]
		\in H^1\bigl(\{|\eta|>\inftyradius\}\times\mathbb R^2;\mathfrak t^2\bigr)
		\]
		for some constant vector $v\in\mathfrak t^2$. Since $\tau_B$ fixes $\eta$, it fixes this generator, while on the coefficients it acts by $\mathcal A_\tau$; the $\tau$-covariance of $\vartheta'$ therefore forces $(I-\mathcal A_\tau)v=0$. Since $\mathcal A_\tau$ has order three, $1$ is not its eigenvalue, so $v=0$. Hence $\vartheta'$ is exact on the tail. Writing $\vartheta'=df$, the $S_3$-covariance of $\vartheta'$ gives $h^*f=\mathcal A_h\,f+\mathrm{const}$ for each $h\in S_3$, the discrepancy being constant on the connected tail. Averaging $f$ over $S_3$ with the weights $\mathcal A_h^{-1}$, exactly as in \eqref{eq:connection_average}, eliminates these additive constants without changing $df$; thus we may assume $h^*f=\mathcal A_h\,f$ for all $h\in S_3$.
		
		Choose $\chi$ depending only on $|\eta|$, with $\chi=1$ for $|\eta|>\inftyradius$ and $\chi=0$ for $|\eta|<\inftyradius/2$. Then $d(\chi f)$ is exact and $S_3$-covariant, because $|\eta|$ is invariant under both $\tau_B$ and $\sigma_B$ while $f$ is now strictly covariant. Replacing $\vartheta$ by $\vartheta-d(\chi f)$ preserves curvature and covariance, changes nothing outside $\{|\eta|<\inftyradius/2\}$, and on $\{|\eta|>\inftyradius\}$ gives precisely \eqref{eq:radial-tail-gauge}. Finally, differentiation of the line integral for each edge gives $|\partial_\eta^{j+1}(V-A)|\le C_j|\eta|^{-2-j}$, uniformly in $\mu$, by bounding the integral by that on the whole supporting line. Integration in \eqref{eq:radial-A-def} proves the bounds for $A_i$ and $\alpha_i$. The remaining bound follows from Definition~\ref{def:S3_action_UC}{\rm(iii)}.		
	\end{proof}
	
	\begin{remark}\label{rmk:radial-gauge-generality}
		We emphasize that Lemma~\ref{lem:tail-radial-connection} is used only for technical convenience. Although the special form \eqref{eq:radial-tail-gauge} may appear to restrict the $S_{3}$-covariant connection constructed in \S\ref{sec:GH_ansatz}, this is merely a choice of gauge: by Theorem~\ref{thm:gh-ansatz}, gauge-equivalent choices of the connection determine the same structure up to holomorphic isometry. Consequently, all subsequent applications of Lemma~\ref{lem:tail-radial-connection} should be understood up to holomorphic isometry.
	\end{remark}
	
	From now on, we always assume that the connection $\vartheta$ of \eqref{eq:connection_average} has the special form discussed in Lemma~\ref{lem:tail-radial-connection}. Near a point of $\Sigma_\etaplanedelta$ it is more convenient to use holomorphic logarithmic coordinates, namely the primitives of the corrected eigenforms:
	
	\begin{lemma}[The log eigenfunctions]\label{lem:eigen-function-tail}
		Let $\tilde\zeta_j$ be the corrected forms constructed at the beginning of the present subsection, and define
		\[
		\xi_1:=\tilde\zeta_0+\varpi\,\tilde\zeta_1+\varpi^2\tilde\zeta_2,
		\qquad
		\xi_2:=\tilde\zeta_0+\varpi^2\tilde\zeta_1+\varpi\,\tilde\zeta_2 .
		\]
		The singularities of the corrections $\beta_j$ occur only over the planes $\{\eta=\eta_*\}$, $\eta_*\in\mathS_\pm$; hence $\xi_1,\xi_2$ are smooth closed $(1,0)$-forms on the part of $\pi^{-1}(\mathCr)$ lying over the complement of the discs $\mathbb{B}_{\etaplanedelta}(\eta_*)$, $\eta_*\in\mathS_\pm$. Then:
		\begin{enumerate}
			\item[\rm (i)] the forms $\xi_1,\xi_2$ are conormal to $\Sigma$ along $\Sigma_\etaplanedelta$, satisfy the eigenlaws
			\[
			\tau^*\xi_1=\varpi\,\xi_1,
			\qquad
			\tau^*\xi_2=\varpi^2\,\xi_2,
			\qquad
			\sigma^*\xi_1=\xi_2,
			\qquad
			\sigma^*\xi_2=\xi_1,
			\]
			and obey the wedge identity
			\begin{equation}\label{eq:xi-wedge}
				\xi_1\wedge\xi_2\wedge d\eta=3(\varpi-\varpi^2)\,\Omega ;
			\end{equation}
			\item[\rm (ii)] there exists a thin tube around $\Sigma_\etaplanedelta$ in $\mathcal N$, invariant under $\tau$ and $\sigma$, and holomorphic functions $\coordzeta_1,\coordzeta_2$ on it with $d\coordzeta_i=\xi_i$, vanishing along $\Sigma_\etaplanedelta$; the pair $(\coordzeta_1,\coordzeta_2)$ is uniquely determined by the vanishing on $\Sigma_\etaplanedelta$, and it inherits the eigenlaws
			\begin{equation}\label{eq:S3-log-cylinder-laws}
				\tau^*\coordzeta_1=\varpi\,\coordzeta_1,
				\qquad
				\tau^*\coordzeta_2=\varpi^2\,\coordzeta_2,
				\qquad
				\sigma^*\coordzeta_1=\coordzeta_2 ;
			\end{equation}
			\item[\rm (iii)] there is $\varepsilon > 0$ such that, on the tail part of the tube, the map $(\eta, \coordzeta_1, \coordzeta_2)$ is a biholomorphism onto a product over each chart of the tail cover: over the tube of each sector $\Sigma_{\infty,j}$ (when $3 \nmid \mathk$) it maps onto $\mathcV_j \times \{|\coordzeta| < \varepsilon\}$, and over the tube of each component $\Sigma_\infty^{(m)}$ (when $3 \mid \mathk$) onto $\{|\eta| > \inftyradius\} \times \{|\coordzeta| < \varepsilon\}$, where $|\coordzeta|^2 := |\coordzeta_1|^2 + |\coordzeta_2|^2$.
		\end{enumerate}
	\end{lemma}
	
	\begin{proof}
		For {\rm(i)}, the transformation laws follow from the logarithmic differentials, and the wedge identity follows by taking the determinant in the GH coframe. Restriction to $T\Sigma$ gives zero since $\tau$ acts trivially there and the two eigenvalues are nontrivial.
		
		For {\rm(ii)} we work over a slightly enlarged open neighbourhood of the unbranched base of $\Sigma_\etaplanedelta$. On the bounded part use the submersion $\eta$ and the exponential map within its fibres for an invariant auxiliary metric. This construction applies also above $\mathS_0$, since the cylinder there lies in a free chamber. On the tail use the flat fibre metric
		\[
		d\mu^T A\,d\mu+d\theta^T A^{-1}d\theta .
		\]
		It is invariant under the affine action on the fibres, and the three fixed points have a fixed positive separation. Join the two choices by an invariant partition of unity in the base. By compactness on the bounded part and the constant separation on the tail, sufficiently small fibre balls about the trace are disjoint in each slice and contained in the regular cylinder. Shrink their common radius $\epsilon_{\mathrm{tube}}$ as necessary. Fibrewise radial contraction gives an equivariant deformation retraction onto the trace. In tail coordinates it is
		\[
		(\mu,\theta,\eta)\longmapsto
		(t\mu,\theta_0+t(\theta-\theta_0),\eta),\qquad 0\le t\le1,
		\]
		where $\theta_0$ denotes the centre of the chosen sheet and the angular difference is taken in a small lift.
		
		Now every loop in the tube is homologous, via the retraction, to a loop in the trace, along which $\xi_i$ vanishes by conormality. Fixing a base point $p_0$ of the trace, the radial integral
		\begin{equation}\label{eq:zeta-radial}
			\coordzeta_i(p)=\int_{p_0}^{p}\xi_i
		\end{equation}
		is therefore path-independent and independent of the choice of $p_0$; it defines a holomorphic function on the tube satisfying $d\coordzeta_i=\xi_i$ and vanishing along the trace. In the degenerate case $\mathS_\pm=\varnothing$ the trace has three components, and the integral is then performed with a base point in each component, with the same conclusions. For the eigenlaws, the tube being invariant under $\tau$ and $\sigma$ by construction, $\tau^*\coordzeta_i$ and $\varpi^i\coordzeta_i$ are two primitives of the same form $\tau^*\xi_i=\varpi^i\xi_i$ on the tube, both vanishing on the trace since $\tau$ fixes $\Sigma$ pointwise, so they coincide; similarly, $\sigma^*\coordzeta_2$ is a primitive of $\sigma^*\xi_2=\xi_1$ vanishing on the trace, hence equals $\coordzeta_1$. This proves \eqref{eq:S3-log-cylinder-laws}.
		
		For (iii), we restrict to the tail and use the connection of Lemma~\ref{lem:tail-radial-connection}. Each standard ray potential in \eqref{eq:standard_ray_potentials} is smooth away from its own ray and has the scaling of the inverse distance to that ray; the perturbation is a finite sum of such translated potentials. On the axis $\{\mu_1=\mu_2=0\}$, one has $r_A=\sqrt3\,\scaling\,|\eta|$, and on the fixed cylinder $\mathCr$ the distance to every edge and ray of the discriminant locus grows proportionally to $|\eta|$. Restricting to $\mathCr$ therefore gives
		\begin{equation}\label{eq:axis-coefficient-decay}
			V_{ij}-a_{ij}=O\bigl(|\eta|^{-1}\bigr),
			\qquad
			W-3\scaling^2=O\bigl(|\eta|^{-1}\bigr).
		\end{equation}
		Since the corrections $\beta_j$ are functions on the base, the law $\tau^*\tilde\zeta_j=\tilde\zeta_{\tau(j)}$ from \eqref{eq:S3-cylinder-laws} gives $\beta_j\circ\tau=\beta_{\tau(j)}$; thus the three corrections coincide on the axis. By the sum law \eqref{eq:cylinder-product}, $3\beta_j=\AffPP'/\AffPP$ on the axis, so in particular $\beta_j=O(|\eta|^{-1})$ there. Away from the axis, the $\mu$-derivatives of $\beta_j$ satisfy \eqref{eq:beta_system} and are $O(|\eta|^{-2})$ on the bounded $\mu$-segments from the axis within $\mathCr$. Integrating in the $\mu$-directions from the axis therefore propagates this bound, and $\beta_j=O(|\eta|^{-1})$ throughout $\mathCr$. In the gauge \eqref{eq:radial-tail-gauge}, the $d\eta$- and $d\bar\eta$-components of the connection are given by \eqref{eq:radial-alpha-estimate} together with the common term $-\frac13\,d\arg\varphiS$; altogether, along the tail,
		\begin{equation}\label{eq:e1-asymptotic-model}
			\begin{aligned}
				\xi_1&=3\scaling\varpi\,d\mu_1+3\scaling\varpi^2\,d\mu_2
				+\sqrt{-1}\,\bigl[(\varpi-1)\,d\theta_1+(\varpi^2-1)\,d\theta_2\bigr]+\mathfrak e_1,\\
				\xi_2&=3\scaling\varpi^2\,d\mu_1+3\scaling\varpi\,d\mu_2
				+\sqrt{-1}\,\bigl[(\varpi^2-1)\,d\theta_1+(\varpi-1)\,d\theta_2\bigr]+\mathfrak e_2,
			\end{aligned}
		\end{equation}
		with $\mathfrak e_i=O(|\eta|^{-1})$, both $\mathbb{T}^{2}$-invariant.
		
		Now fix one chart, a sector $\Sigma_{\infty,j}$ or a component $\Sigma_\infty^{(m)}$, and consider the map $(\eta,\coordzeta_1,\coordzeta_2)$ on its tube. It is a local biholomorphism everywhere on the tube by \eqref{eq:xi-wedge}. For injectivity and the product form, expand the primitives on the fibre slices. After shrinking the tube from part {\rm(ii)} once more if necessary, its slice over a point $(0,0,\eta)$ of the axis is the disc $\{|x|<\epsilon_{\mathrm{tube}}\}$ in the coordinates $x=(\mu,\theta-\theta_0)$ centred at the fixed point of the trace. Integrating \eqref{eq:e1-asymptotic-model} along
		\[
		t\longmapsto\bigl(t\mu,\theta _0+t(\theta-\theta _0),\eta\bigr)
		\]
		from the trace point over $(0,0,\eta)$ gives the restriction of the primitive in \eqref{eq:zeta-radial} to the slice. Consequently,
		\[
		\coordzeta_i=L_i(x)+E_i,\qquad i=1,2,
		\]
		where $L=(L_1,L_2)$ is the constant real-linear map read off from the model forms, and since $\mathfrak e_i=O(|\eta|^{-1})$, we have
		\begin{equation*}
			|E_i|\le C|\eta|^{-1}|x|,\qquad |d_xE_i|\le C|\eta|^{-1}
		\end{equation*}
		throughout the slice. It is easy to see that the linear map $L$ is invertible; thus, for some constant $c\in(0,1]$,
		\[
		c|x|\le |L(x)|\le c^{-1}|x|.
		\]
		Enlarging $\inftyradius$ if necessary, we may assume throughout the tail that $C|\eta|^{-1}<\frac{c}{2}$. It follows that on every slice,
		\[
		\frac{c}{2}|x|\le |\coordzeta|\le 2c^{-1}|x|.
		\]
		Moreover, the mean value theorem applied along the segment joining two points of the slice gives
		\begin{align*}
			|\coordzeta(p)-\coordzeta(q)|
			\ge \bigl(c-C|\eta|^{-1}\bigr)|x(p)-x(q)|>\frac{c}{2}|x(p)-x(q)|.
		\end{align*}
		Hence the slice map is injective on the whole slice.
		
		It remains to show that the image of a slice contains a definite ball. Set $\varepsilon=c\epsilon_{\mathrm{tube}}/2$	and write $f_\eta(x)=L(x)+E(x)$ for the map on the slice over $\eta$. For $|\coordzeta'|<\varepsilon$ and $|x|=\epsilon_{\mathrm{tube}}$, one has $|L(x)-\coordzeta'|>\varepsilon$ and $|E(x)|<\varepsilon$. Thus $L-\coordzeta'+tE$ has no zero on the boundary of the slice disc for $0\le t\le1$. Since $|L^{-1}\coordzeta'|<\epsilon_{\mathrm{tube}}$ whenever $|\coordzeta'|<\varepsilon$, the affine map $L-\coordzeta'$ has degree $\pm 1$ on the slice disc. By homotopy invariance of the Brouwer degree, $f_\eta-\coordzeta'$ also has nonzero degree, and therefore $\{|\coordzeta|<\varepsilon\}\subset f_\eta\bigl(\{|x|<\epsilon_{\mathrm{tube}}\}\bigr)$. Together with the upper bound above, this gives
		\[
		\{|\coordzeta|<\varepsilon\}
		\subset
		\coordzeta\bigl(\{|x|<\epsilon _0\}\bigr)
		\subset
		\{|\coordzeta|<2c^{-1}\epsilon _0\}.
		\]
		Restrict each slice to the inverse image of $|\coordzeta|<\varepsilon$. Injectivity on the slices and on the trace over each indicated base chart now gives the claimed biholomorphism onto the product.
		
		Now if two points $p$ and $q$ of the tube have the same image under the map $(\eta,\coordzeta_1,\coordzeta_2)$, then $\eta(p)=\eta(q)$, so the two points lie in the same fibre slice of the same chart tube, and the slice injectivity gives $p=q$; hence the map is injective on the whole chart tube. Surjectivity follows from the discussion above.
	\end{proof}
	
	\begin{remark}\label{rem:tail-log-branches}
		In general, a primitive of $\tilde\zeta_i$ is given by $\log z_i$, which is not single-valued upon restriction to $\Sigma$. We now give an explicit illustration of the subtlety of Lemma~\ref{lem:eigen-function-tail}(ii) in the case $\mathcal N=\mathbb C^3$. One has $\Sigma=\{z_0=z_1=z_2\}$ with $\eta=z_0z_1z_2$, and $\tilde\zeta_j=d\log z_j$ over the tail. Writing
		\[
		a=\frac{z_0+z_1+z_2}{3},
		\qquad
		x_j=\frac{z_j-a}{a},
		\]
		one has $z_j=a\,(1+x_j)$ with $x_0+x_1+x_2=0$, and the trace is the locus $x_0=x_1=x_2=0$. The tube of (ii) is modelled by
		\begin{equation}\label{eq:defofUepsilon}
			\bigl\{|a|>\tfrac12,\ \max_j|x_j|<\varepsilon\bigr\},
			\qquad 0<\varepsilon<1,
		\end{equation}
		a neighbourhood of the tail of $\Sigma$: the bound $|x_j|<\varepsilon$ truncates the fibre directions short of a full circle and keeps each $1+x_j$ in the right half-plane, so the principal branch $\mathrm{Log}$ applies, and
		\[
		\coordzeta_1=\mathrm{Log}(1+x_0)+\varpi\,\mathrm{Log}(1+x_1)+\varpi^2\mathrm{Log}(1+x_2)
		\]
		is a single-valued holomorphic function on \eqref{eq:defofUepsilon}: indeed
		\[
		d\coordzeta_1=\sum_{j=0}^{2}\varpi^j\,\frac{dx_j}{1+x_j}
		=\sum_{j=0}^{2}\varpi^j\,\Bigl(\frac{dz_j}{z_j}-\frac{da}{a}\Bigr)
		=\frac{dz_0}{z_0}+\varpi\,\frac{dz_1}{z_1}+\varpi^2\frac{dz_2}{z_2}
		=\xi_1,
		\]
		the $da/a$ terms cancelling since $1+\varpi+\varpi^2=0$, while $\coordzeta_1|_\Sigma=0$, the trace being $x=0$; the same formula with $\varpi$ and $\varpi^2$ exchanged gives $\coordzeta_2$.
	\end{remark}
	
	Combining Lemma~\ref{lem:w-global} and Lemma~\ref{lem:eigen-function-tail}, we now obtain a uniform coordinate covering of a tubular neighbourhood of $\Sigma$:
	
	\begin{proposition}\label{prop:hol-frame-ALE-general}
		There are a $\tautuberradi>0$, an $S_3$-invariant tubular neighbourhood $\mathcal T_{\tautuberradi}$ of $\Sigma$ inside $\pi^{-1}(\mathCr)$, and a finite $\sigma$-symmetric cover of $\mathcal T_{\tautuberradi}$ by holomorphic coordinate charts of $\mathcal N$, of the following three kinds:
		\begin{enumerate}
			\item[\rm (i)] \emph{$w$-charts}: with coordinates $(w_0, w_1, w_2)$ at a positive vertex and $(w_0^-, w_1^-, w_2^-)$ at a negative one; they cover the part of $\Sigma$ over the discs $\mathbb{B}_{2\etaplanedelta}(\eta_*)$;
			\item[\rm (ii)] \emph{bounded $\eta$-charts}: with coordinates $(\eta, \coordzeta_1, \coordzeta_2)$, finitely many in number; they cover the bounded part of $\Sigma_\etaplanedelta$;
			\item[\rm (iii)] \emph{tail $\eta$-charts}: with coordinates $(\eta, \coordzeta_1, \coordzeta_2)$ on the tube of one of the four sectors $\Sigma_{\infty,j}$ when $3 \nmid \mathk$, and on the tube of one of the three components $\Sigma_\infty^{(m)}$ when $3 \mid \mathk$; they cover the tail $\Sigma_\infty$.
		\end{enumerate}
		
		In what follows a chart is written simply $U$, and its coordinates are written $(r_U,\coordzeta_U)$, with $r_U$ the first coordinate and $\coordzeta_U=(\coordzeta_{U,1},\coordzeta_{U,2})$ the normal pair. The cover has the following properties:
		\begin{enumerate}
			\item[\rm (a)] \emph{The retraction.} In every chart, the first coordinate $r_U$ restricts to a chart coordinate on the trace $\Sigma\cap U$; composing it with the inverse of this restriction defines a holomorphic retraction
			\[
			\mathfrak r_U\colon U\longrightarrow\Sigma\cap U.
			\]
			The retraction keeps $r_U$ and sets the normal pair to zero. In an $\eta$-chart it selects the unique trace point in that chart over $\eta(x)$.
			\item[\rm (b)] \emph{Product form.} In every chart the normal pair cuts out $\Sigma$, and the chart map is a biholomorphism onto the product of its coordinate domain on $\Sigma$ with the normal disc
			\begin{equation}\label{eq:normal-radius-rho0}
				\bigl\{\coordzeta_U:\ |\coordzeta_U|<\tautuberradi\bigr\},
				\qquad
				|\coordzeta_U|^2:=|\coordzeta_{U,1}|^2+|\coordzeta_{U,2}|^2,
			\end{equation}
			and $\mathcal T_{\tautuberradi}$ is the union of these finitely many product images.
			\item[\rm (c)] \emph{Symmetry.} $\tau$ preserves each chart, the first coordinate $r_U$ is $\tau$-invariant, and the normal pair is a $\tau$-eigenpair of weights $(\varpi,\varpi^2)$. The cover is also $\sigma$-symmetric, with
			\[
			\mathfrak r_{\sigma(U)}\circ\sigma=\sigma|_\Sigma\circ\mathfrak r_U .
			\]
			Moreover, $\sigma$ exchanges the two normal coordinates, with the common sign $(-1)^{\mathk}$ for the pairs $(w_1,w_2)$ and $(w_1^-,w_2^-)$, and with no sign for the log pairs $(\coordzeta_1,\coordzeta_2)$.
		\end{enumerate}
	\end{proposition}
	
	\begin{proof}
		Each listed map is a local biholomorphism on a neighbourhood of its trace on $\Sigma$: at a $\tau$-vertex this is the nondegeneracy of \eqref{eq:dr-wedge}, $\AffPP'$ not vanishing at the positive branch values and $(\AffPP^{-1})'$ at the negative ones; and on $\Sigma_\etaplanedelta$ it is the nondegeneracy of \eqref{eq:xi-wedge} of Lemma \ref{lem:eigen-function-tail}{\rm(i)}. Each map is injective on its trace, the first coordinate $r_U$ being a chart coordinate there. The part of $\Sigma$ over $\{|\eta|\le \inftyradius\}$ is compact by the properness of $\pieta|_\Sigma$, so finitely many charts of the first two kinds cover it, and the inverse function theorem, applied to these finitely many charts over a compact neighbourhood of the covered part of $\Sigma$, yields a common normal radius for them. On the tail, Lemma \ref{lem:eigen-function-tail}{\rm(iii)} furnishes the full product form over the whole end, with a radius independent of $|\eta|$. Taking $\tautuberradi$ to be the minimum of these radii, every chart is a biholomorphism onto the product of {\rm(b)}, and the union of the finitely many product images is the tubular neighbourhood $\mathcal T_{\tautuberradi}$.
		
		The cover is arranged to be $\sigma$-symmetric. The nonzero branch values come in opposite pairs with equal $\epsilon(\eta_*)$, so the vertex discs come in $\sigma$-pairs, together with the $\sigma$-invariant disc at the origin vertex when $0\in\mathS_\pm$; the bounded $\eta$-charts are symmetrised by adjoining their $\sigma$-images. For the tail charts the two cases of the tail analysis are separate: when $3\mid \mathk$ the involution $\sigma$ preserves each component $\Sigma_\infty^{(m)}$, hence each component chart; when $3\nmid \mathk$ it acts on the $\rootsv$-circle by the antipodal map and exchanges the opposite sectors $\Sigma_{\infty,j}$ and $\Sigma_{\infty,j+2}$, so the four sector charts fall into two $\sigma$-pairs. In both cases the collection of tail charts is $\sigma$-symmetric. The normal pairs being eigenpairs, the induced $S_3$-action preserves the normal radius in each chart, so shrinking $\tautuberradi$ makes the union $S_3$-invariant and all chart images over $\mathCr$.
	\end{proof}

	The coordinate triples also display the quotient of the tube by $\tau$, and its crepant resolution. In every chart, $\tau$ acts by $\mathrm{diag}(\varpi,\varpi^2)$ on the normal coordinates and fixes the first coordinate $r_U$; the quotient map
	\[
	(\coordzeta_{U,1},\coordzeta_{U,2})\longmapsto
	\bigl(\coordzeta_{U,1}^{3},\,\coordzeta_{U,2}^{3},\,\coordzeta_{U,1}\coordzeta_{U,2}\bigr)
	\]
	identifies the quotient of the normal disc with a neighbourhood of the origin in the $A_2$ surface
	\[
	Y:=\{\mathfrak a\mathfrak b=\mathfrak c^{3}\}
	\subset\mathbb C^{3}_{\mathfrak a,\mathfrak b,\mathfrak c}.
	\]
	Write $\pi_{A_2}\colon X_{A_2}\to Y$ for the crepant resolution, its exceptional divisor $\divisortau:=\divisortaua\cup\divisortaub$ the union of two transverse projective lines, ordered once and for all, and $\mathcal T_U$ for the part of the tube over a chart $U$.
	
	\begin{proposition}[The resolved tube as a product]\label{prop:hol-resol-id}
		In this proposition $U$ in a product denotes the trace of the chart on $\Sigma$. Blowing up the reduced singular locus gives a canonical crepant resolution $\pi_U$ of $\mathcal T_U/\langle\tau\rangle$ with the following properties.
		\begin{enumerate}
			\item[\rm (i)] there are biholomorphisms $\Lambda_U$ and $\widetilde{\Lambda}_U$ onto neighbourhoods of the zero section of $U\times Y$ and of the exceptional divisor of $U\times X_{A_2}$, respectively, making the following diagram commute:
			\begin{equation}\label{eq:resolved-tube-diagram}
				\begin{array}{ccc}
					\widehat{\mathcal T}_U & \xrightarrow{\ \widetilde{\Lambda}_U\ } & U\times X_{A_2} \\[4pt]
					\big\downarrow{\scriptstyle\pi_U} & & \big\downarrow{\scriptstyle\mathrm{id}_U\times\pi_{A_2}} \\[4pt]
					\mathcal T_U/\langle\tau\rangle & \xrightarrow{\ \Lambda_U\ } & U\times Y
				\end{array}
			\end{equation}
			
			\item[\rm (ii)] for any two overlapping charts, the induced automorphism of the product preserves each exceptional curve, so the classes $[\divisortaua]$, $[\divisortaub]$ are independent of the chart;
			
			\item[\rm (iii)] the involution $\sigma$ descends to the quotient tube and lifts to an isomorphism $\hat\sigma\colon\widehat{\mathcal T}_U\xrightarrow{\sim}\widehat{\mathcal T}_{\sigma(U)}$ exchanging the two exceptional curves.
		\end{enumerate}
		These local resolutions glue to a crepant resolution of the whole quotient,
		\[
		\pi_{\tau}\colon\widehat{\mathcal N}\longrightarrow\mathcal N/\langle\tau\rangle,
		\]
		which is an isomorphism over the complement of the image of $\Sigma$ and restricts to $\pi_U$ over each chart. Its exceptional divisor lies over the image of $\Sigma$, with curve classes $[\divisortaua]$, $[\divisortaub]$; moreover, $\sigma$ lifts to an involution of $\widehat{\mathcal N}$ exchanging them.
	\end{proposition}
	
	\begin{proof}
		The invariant ring of the diagonal action on the normal coordinates is generated by $$
		\coordzeta_{U,1}^{3},\coordzeta_{U,2}^{3},\coordzeta_{U,1}\coordzeta_{U,2}
		$$
		with the single relation $\mathfrak a\mathfrak b=\mathfrak c^3$, in the order displayed. Blow up the ideal $I=(\mathfrak a,\mathfrak b,\mathfrak c)$ of the reduced singular locus. The $\mathfrak c$-chart has coordinates $x=\mathfrak a/\mathfrak c$, $y=\mathfrak b/\mathfrak c$ with $\mathfrak c=xy$, and the other charts have coordinates $(\mathfrak a,\mathfrak c/\mathfrak a)$ and $(\mathfrak b,\mathfrak c/\mathfrak b)$. These are the smooth charts of the minimal crepant surface resolution times the trace. Since the ideal is intrinsic, the lifts of the transitions exist and satisfy the cocycle identity, even if the two retractions differ.
		
		For {\rm(ii)}, write the two normal coordinates as $u,v$. A transition preserving their weights has the form
		\[
		u'=m_1u+b_1v^2+O(|(u,v)|^3),\qquad
		v'=m_2v+b_2u^2+O(|(u,v)|^3).
		\]
		Modulo $I^2$ the three invariants transform as
		\[
		(\mathfrak a',\mathfrak b',\mathfrak c')=
		(m_1^3\mathfrak a,m_2^3\mathfrak b,
		m_1m_2\mathfrak c+m_1b_2\mathfrak a+m_2b_1\mathfrak b).
		\]
		This preserves the two projective lines of the normal cone $\mathfrak a\mathfrak b=0$ individually. Higher terms in the covering coordinates can act nontrivially on each line. The component labels are nevertheless preserved.
		
		For {\rm(iii)}, $\sigma$ normalises $\langle\tau\rangle$ and preserves the reduced singular ideal, hence lifts functorially to the blow-up. It sends $(\mathfrak a,\mathfrak b,\mathfrak c)$ to $\bigl((-1)^{\mathk}\mathfrak b,(-1)^{\mathk}\mathfrak a,\mathfrak c\bigr)$ on a $w$-chart and to $(\mathfrak b,\mathfrak a,\mathfrak c)$ on an $\eta$-chart. Thus it exchanges the two components. These lifts glue, and their square is the identity by restriction to the dense regular locus.
	\end{proof}
	
	\begin{remark}\label{rem:resolution-smooth-base}
		Not every $\tau$-invariant smooth object on the tube survives the resolution: the squared radius $|\coordzeta_1|^2 + |\coordzeta_2|^2$ is $\tau$-invariant and smooth, but its pullback to the middle chart is given by $|\mathfrak{x}|^{4/3} |\mathfrak{y}|^{2/3} + |\mathfrak{x}|^{2/3} |\mathfrak{y}|^{4/3}$, which is not $C^1$ along the exceptional divisor $\divisortau$. Nevertheless, two classes of objects do extend:
		\begin{enumerate}
			\item[\rm (a)] geometric objects on the base: since our resolution is of product type, geometric quantities depending only on $r_U$ extend to the resolution.
			\item[\rm (b)] $\tau$-invariant pluriharmonic functions: locally, such a function is the real part of a $\tau$-invariant holomorphic function $f$, and the holomorphic $\tau$-invariant generators are $\coordzeta_1^{3}$, $\coordzeta_2^{3}$, $\coordzeta_1\coordzeta_2$; hence $f$ descends to a holomorphic function on the resolution, and its real part is smooth across $\divisortau$.
		\end{enumerate}
	\end{remark}
	
	\subsection{Gluing the \texorpdfstring{$A_2$}{A2} ALE models along \texorpdfstring{$\Sigma$}{Sigma}: the smooth metric on the resolution}\label{subsec:ALE-gluing-general}
	
	Henceforth we adopt the notation of Proposition~\ref{prop:hol-frame-ALE-general} and first describe the normal geometry of the charts, which are of two kinds: the $w$-charts, lying over the vertex discs $\mathbb B_{2\etaplanedelta}(\eta_*)$, and the $\eta$-charts, bounded or tail, all sharing the global normal functions $(\coordzeta_1,\coordzeta_2)$ of Lemma \ref{lem:eigen-function-tail} and the fibre-rule retraction over $\eta$. 
	
	The metric $g_{\mathrm{sm}}$ induces a Hermitian metric on the normal bundle $N_{\Sigma} = T\Sigma^{\perp}$, again denoted $g_{\mathrm{sm}}$. On a chart $U$, the conormal coframe $(d\coordzeta_{U,1}|_{\Sigma}, d\coordzeta_{U,2}|_{\Sigma})$ trivialises the conormal bundle; we denote by $(\taueigenvector_{U,1}, \taueigenvector_{U,2})$ the dual frame of $N_{\Sigma}|_{U}$. Since $\tau_{*} \taueigenvector_{U,j} = \varpi^{j} \taueigenvector_{U,j}$, the Gram matrix of the induced metric in this frame is diagonal. Its diagonal entries
	\begin{equation}\label{eq:normal-coefficients}
		\taumetriccoe_{U,j} := g_{\mathrm{sm}}\bigl(\taueigenvector_{U,j}, \bar\taueigenvector_{U,j}\bigr), \qquad j = 1,2,
	\end{equation}
	are smooth positive functions on $\Sigma \cap U$. Composing with the retraction $\mathfrak{r}_{U} \colon U \to \Sigma \cap U$ of Proposition \ref{prop:hol-frame-ALE-general}\,{\rm(a)}, we obtain smooth functions $\taumetriccoe_{U,j} \circ \mathfrak{r}_{U}$ on $U$, which may be viewed as functions of the single coordinate $r_{U}$. Being an isometry of $g_{\mathrm{sm}}$, $\sigma$ transports the coefficients accordingly, $\taumetriccoe_{\sigma(U),i} = \sigma^{*} \taumetriccoe_{U,j}$ with $\{i,j\} = \{1,2\}$. The coefficients agree at corresponding points of charts related by $\decktau$, since diagonal translation preserves $g_{\mathrm{sm}}$ and multiplies the normal coordinates by constants of modulus one.
	
	On a chart $U$, a point $x$ of the tube determines the normal vector $\sum_j\coordzeta_{U,j}(x)\,\taueigenvector_{U,j}$ over the base point $\mathfrak r_U(x)$; the \emph{normal quadratic} of the chart is its squared norm in the induced metric,
	\begin{equation}\label{eq:normal-quadratic}
		\taudistancefun_U:=g_{\mathrm{sm}}\Bigl(\sum_j\coordzeta_{U,j}\,\taueigenvector_{U,j},\ \sum_j\bar\coordzeta_{U,j}\,\bar \taueigenvector_{U,j}\Bigr)
		=\sum_{j=1}^{2}\taumetriccoe_{U,j}(r_U)\,|\coordzeta_{U,j}|^{2},
	\end{equation}
	the coefficients \eqref{eq:normal-coefficients} being functions of the first coordinate $r_U$ alone. It is smooth, positive away from $\Sigma$, and vanishes on $\Sigma$. By Proposition~\ref{prop:hol-frame-ALE-general}\,(c), it is $\tau$-invariant and satisfies $\taudistancefun_{\sigma(U)} = \sigma^{*} \taudistancefun_U$.
	
	Among the three types of charts defined in Proposition~\ref{prop:hol-frame-ALE-general}, the construction of the two kinds of $\eta$-charts amounts to partitioning the tube into regions on which the covering map $(\eta, \coordzeta_1, \coordzeta_2)$ is bijective. We therefore introduce the following notion:
	\begin{definition}\label{def:eta-compatibility}
		A chartwise family $\{a_U\}$ of functions or tensors on the chart tubes $\mathcal T_{\tautuberradi}$ is called \emph{$\eta$-compatible} if its members agree on the overlap of any two $\eta$-charts $U$ and $U'$ of bounded or tail type:
		\[
		a_U = a_{U'} \qquad \text{on } U \cap U'.
		\]
		The members of an $\eta$-compatible family are then restrictions of a single object on the tube over $\Sigma_{\etaplanedelta}$.
	\end{definition}
	
	It follows directly from the definition that the coefficients $\taumetriccoe_{U,j}$ and the normal quadratics $\taudistancefun_U$ are $\eta$-compatible. Differences between members of an $\eta$-compatible family can thus occur only on overlaps involving a $w$-chart. After shrinking the tube these project into a fixed relatively compact neighbourhood of the vertex discs, where the geometry is uniformly bounded. We therefore first examine the coordinate transition between the two types of charts.
	
	\begin{proposition}\label{prop:normal-quadratic-overlap}
		On the overlap of a $w$-chart with an $\eta$-chart, which lies over one of the compact annuli $\{\etaplanedelta < |\eta - \eta_*| < 2\etaplanedelta\} \cap \mathCr$ about a vertex projection $\eta_* \in \mathS_\pm$, the two coordinate systems compare as follows:
		\begin{enumerate}
			\item[\rm (i)] \emph{The normal coordinates.} For $j = 1,2$ one has
			\begin{equation}\label{eq:normal-transition}
				w_j = \frac{w_0}{3}\,\coordzeta_j + O\bigl(|\coordzeta|^{2}\bigr),
				\qquad
				w_j^{-} = -\frac{w_0^{-}}{3}\,\coordzeta_j + O\bigl(|\coordzeta|^{2}\bigr),
			\end{equation}
			at positive and negative vertices respectively, the factors $w_0/3$ and $w_0^{-}/3$ restrict to $\mathfs$ and $\mathfs^{-1}$ on the trace, and their moduli are uniformly bounded above and below on the overlap. In particular, the two normal norms are uniformly equivalent on the overlap, so the symbol $O(|\coordzeta|^{k})$ is independent of the normal pair; we use it throughout to denote the order of decay in the directions transverse to $\Sigma$.
			\item[\rm (ii)] \emph{The retraction coordinates.} For a point of the overlap, let $p$ be the point of $\Sigma$ given by the $w$-retraction, and let $q$ be the point of $\Sigma$ given by the $\eta$-retraction, then
			\begin{equation}\label{eq:retraction-agreement}
				\mathfs(q) = \mathfs(p) - \frac{w_1 w_2}{9\,\mathfs(p)} + O\bigl(|\coordzeta|^{3}\bigr),
				\quad
				\mathfs(q)^{-1} = \mathfs(p)^{-1} - \frac{\mathfs(p)\,w_1^{-} w_2^{-}}{9} + O\bigl(|\coordzeta|^{3}\bigr),
			\end{equation}
			at positive and negative vertices respectively; in either case the vertex retraction and the fibre-rule retraction over $\eta$ differ by $O(|\coordzeta|^{2})$ along $\Sigma$.
		\end{enumerate}
	\end{proposition}
	
	\begin{proof}
		By definition $w_j = \sum_{k=0}^{2} \varpi^{jk} z_k$, and $dz_k = z_k\,\tilde\zeta_k$ by the construction of the triple; since $\xi_j = \sum_{k=0}^{2} \varpi^{jk}\tilde\zeta_k$, the conormal identity
		\[
		dw_j\big|_{\Sigma} = \mathfs\,\xi_j
		\]
		holds, both sides being sections over $\Sigma_\etaplanedelta$. Now set
		\(
		f_j := w_j - \frac{w_0}{3}\,\coordzeta_j,
		\)
		a holomorphic function on the overlap. Both $w_j$ and $\coordzeta_j$ vanish along the trace, so $f_j$ vanishes along the trace; the conormal identity then gives
		\[
		df_j\big|_\Sigma = dw_j\big|_\Sigma - \frac{w_0}{3}\,d\coordzeta_j\big|_\Sigma - \frac{\coordzeta_j}{3}\,dw_0\big|_\Sigma
		= \mathfs\,\xi_j - \mathfs\,\xi_j = 0,
		\]
		the last term vanishing since $\coordzeta_j|_\Sigma = 0$. In the $\eta$-chart coordinates the forms $d\coordzeta_1, d\coordzeta_2$ trivialise the conormal bundle along the trace, so this says $f_j(\eta, 0) = 0$ and $\partial f_j/\partial\coordzeta_k(\eta, 0) = 0$ for $k = 1,2$. The trace lies over the compact annulus, so $|f_j| \le C$, the Cauchy estimates then give
		\[
		|f_j| \le C\,|\coordzeta|^{2}
		\]
		with $C$ independent of the point of the overlap. This proves \eqref{eq:normal-transition} at a positive vertex; the negative vertex case follows by the same argument.
		
		For {\rm (ii)}, expanding the definitions of Lemma~\ref{lem:w-global} gives the circulant identity
		\[
		27\,\AffPP(\eta) = w_0^{3} + w_1^{3} + w_2^{3} - 3\,w_0 w_1 w_2
		\]
		on the chart. The $w$-retraction produces the point $p$, so that $\mathfs(p) = w_0/3$ at a positive vertex and $\mathfs(p)^{-1} = w_0^{-}/3$ at a negative one; the retraction of the $\eta$-chart is the fibre rule, so it produces the point $q$ over the same value of $\eta$. The circulant identity above, together with the Kummer relation \eqref{eq:s-kummer}, then gives
		\[
		\mathfs(q)^{3} = \AffPP(\eta) = \mathfs(p)^{3} - \frac{\mathfs(p)\,w_1 w_2}{3} + \frac{w_1^{3} + w_2^{3}}{27}.
		\]
		By compactness of the overlap region, $\mathfs(p)$ is uniformly bounded above and below on the overlap. By the uniqueness of the retraction in the $\eta$ coordinate, $p$ and $q$ lie on the same sheet, both being close to the given point; extracting the cube root on this sheet gives
		\[
		\mathfs(q) = \mathfs(p)\,\Bigl(1 - \frac{w_1 w_2}{3\,\mathfs(p)^{2}} + O\bigl(|\coordzeta|^{3}\bigr)\Bigr)^{1/3}
		= \mathfs(p) - \frac{w_1 w_2}{9\,\mathfs(p)} + O\bigl(|\coordzeta|^{3}\bigr),
		\]
		which is \eqref{eq:retraction-agreement}; the negative vertex case follows by the similar argument.
	\end{proof}
	
	With the transitions of Proposition~\ref{prop:normal-quadratic-overlap} in hand, we compare the coefficients \eqref{eq:normal-coefficients} and the normal quadratics \eqref{eq:normal-quadratic} across charts. For overlapping charts $U$ and $U'$, since $N_{\Sigma} = L_{\varpi} \oplus L_{\varpi^{2}}$ we have
	\[
	d\coordzeta_{U,j}\big|_{\Sigma} = m_{UU',j}\,d\coordzeta_{U',j}\big|_{\Sigma},
	\]
	where $m_{UU',j}=1$ for two $\eta$-charts. For $U$ an $\eta$-chart and $U'$ a $w$-chart the relation \eqref{eq:normal-transition} gives $m_{UU',j}=\mathfs^{-1}$ at a positive vertex and $m_{UU',j}=-\mathfs$ at a negative one. Dualising yields $\taueigenvector_{U,j}=m_{UU',j}^{-1}\taueigenvector_{U',j}$ and hence
	\[
	\taumetriccoe_{U,j} = |m_{UU',j}|^{-2}\,\taumetriccoe_{U',j}
	\qquad \text{on } \Sigma \cap U \cap U'.
	\]
	The two retractions differ by $O(|\coordzeta|^{2})$ along $\Sigma$ by \eqref{eq:retraction-agreement}, and applying this to the smooth function $\taumetriccoe_{U',j}$ extends the trace identity to
	\begin{equation}\label{eq:coefficient-transition}
		\taumetriccoe_{U,j} \circ \mathfrak{r}_{U} = \bigl(|m_{UU',j}|^{-2}\,\taumetriccoe_{U',j}\bigr) \circ \mathfrak{r}_{U'} + O\bigl(|\coordzeta|^{2}\bigr)
		\qquad \text{on } U \cap U'.
	\end{equation}
	
	Similarly, $\taudistancefun_U = \taudistancefun_{U'}$ on the overlap of two $\eta$-charts, when $U'$ is a $w$-chart, \eqref{eq:normal-transition} gives
	\[
	|\coordzeta_{U,j}|^{2} = |m_{UU',j} \circ \mathfrak{r}_{U'}|^{2}\,|\coordzeta_{U',j}|^{2} + O\bigl(|\coordzeta|^{3}\bigr).
	\]
	Substituting this together with \eqref{eq:coefficient-transition} into \eqref{eq:normal-quadratic} gives
	$$
	\taudistancefun_U= \sum_{j=1}^{2} \Bigl(|m_{UU',j}|^{-2}\,\taumetriccoe_{U',j} + O\bigl(|\coordzeta|^{2}\bigr)\Bigr)\Bigl(|m_{UU',j}|^{2}\,|\coordzeta_{U',j}|^{2} + O\bigl(|\coordzeta|^{3}\bigr)\Bigr)
	= \taudistancefun_{U'} + O\bigl(|\coordzeta|^{3}\bigr),
	$$
	where the coefficients on the right are evaluated at $\mathfrak r_{U'}$. Hence, for any two overlapping charts,
	\begin{equation}\label{eq:normal-quadratic-overlap}
		\taudistancefun_U - \taudistancefun_{U'} = O\bigl(|\coordzeta|^{3}\bigr)
		\qquad \text{on } U \cap U',
	\end{equation}
	and the difference vanishes identically unless one of the charts is a $w$-chart.
	
	The following lemma gives the $\Sigma$-tangential part of the potential of $\omega_{\mathrm{sm}}$:
	\begin{lemma}[potential on $\Sigma$]\label{lem:base-potential-general}
		There exists a smooth real-valued function $\phi^{\parallel}$ on $\Sigma$ with $dd^c \phi^{\parallel} = \omega_{\mathrm{sm}}|_{\Sigma}$, invariant under both $\sigma$ and the diagonal deck group $\decktau$. By Definition~\ref{def:eta-compatibility}, the retraction function $\phi^{\parallel} \circ \mathfrak{r}_{U}$ is $\eta$-compatible.
	\end{lemma}
	
	\begin{proof}
		Each component of $\Sigma$ is a noncompact Riemann surface, it follows that $\Sigma$ is Stein and $H^2(\Sigma,\mathbb R)=0$. Thus $\omega_{\mathrm{sm}}|_{\Sigma} = d\alpha$ for a smooth real $1$-form $\alpha$; decomposing into types, $\bar{\partial}\alpha^{0,1} = 0$, and $H^{0,1}_{\bar{\partial}}(\Sigma) = 0$ gives $\alpha^{0,1} = \bar{\partial} f$ for a smooth function $f$, whence $\omega_{\mathrm{sm}}|_{\Sigma} = \partial\bar{\partial}(f - \bar{f}) = dd^c(\operatorname{Im} f)$. Both symmetries preserve the restricted form: $\sigma$ is an isometry of $g_{\mathrm{sm}}$ preserving $\Sigma$, and $\decktau$ acts on $\Sigma$ as a subgroup of the $\mathbb{T}^{2}$-action, which acts by isometries of $g_{\mathrm{sm}}$. Moreover $\sigma$ commutes with $\decktau$ on $\Sigma$, as can be seen directly from their actions on $\mathfs$ and $\eta$. Hence averaging $\operatorname{Im} f$ over these groups yields a potential for the same restricted form, invariant under both $\sigma$ and $\decktau$.
	\end{proof}
	
	By shrinking the cylinder and the surgery balls, the surgery balls at nodes off the axis are disjoint from the cylinder. Those at the $\tau$-vertices project into the discs of radius $\etaplanedelta/2$. Hence on the $\eta$-chart tubes, including those near roots of $\mathS_0$, we have $g_{\mathrm{sm}}=\GHg$. All assertions on the bounded closed part of the unbranched base are understood on a slightly larger open neighbourhood.

	For the tail analysis we isolate the two quantities that govern the normal quadratic jet. On the axis $\fixtau$, the order-three symmetry forces the moment Hessian to lie in the invariant line of $\mathrm{Sym}^{2}(\mathbb R^{2})$, hence
	\begin{equation}\label{eq:axis-taus}
		V(0,\eta)=\taus(\eta)\,A,
		\qquad
		\taus(\eta)=1+O\bigl(|\eta|^{-1}\bigr),
		\qquad
		\partial_\eta^{j}\taus(\eta)=O\bigl(|\eta|^{-1-j}\bigr)\quad(j\ge1),
	\end{equation}
	where $A$ is the limiting matrix of \eqref{eq:constant_A_general_k}; the asymptotics are those of \eqref{eq:axis-coefficient-decay}, with one power gained per further derivative by the homogeneity of the ray potentials. With the constant matrix
	\begin{equation}\label{eq:tauE-matrix}
		\tauE=
		\begin{pmatrix}
			\varpi-1 & \varpi^{2}-1\\
			\varpi^{2}-1 & \varpi-1
		\end{pmatrix},
		\qquad
		\tauE A
		=
		3\scaling
		\begin{pmatrix}
			\varpi & \varpi^{2}\\
			\varpi^{2} & \varpi
		\end{pmatrix},
	\end{equation}
	the fibre restriction along the axis is $\xi=\tauE(\taus(\eta)A\,d\mu+\sqrt{-1}\,d\theta)$ for $d\eta=0$. For the full expression on the trace replace $d\theta$ by $d\theta-\tfrac13(1,1)^T d\arg\varphiS$. Indeed both sides agree on each fibre, and both vanish on the tangent to the trace, where $d\theta_j=\tfrac13d\arg\varphiS$. Consequently the first normal jets satisfy
	\begin{equation}\label{eq:moment-normal-jet}
		\operatorname{Re}\bigl(\tauE^{-1}\coordzeta\bigr)=\taus(\eta)\,A\,\mu,
		\qquad\text{equivalently}\qquad
		\mu=\frac1{\taus(\eta)}\,A^{-1}\operatorname{Re}\bigl(\tauE^{-1}\coordzeta\bigr),
	\end{equation}
	and the coefficients of this linear map gain one factor $|\eta|^{-1}$ per further base derivative. The following proposition produces the chartwise potentials of $\omega_{\mathrm{sm}}$ and records their properties.
	
	\begin{proposition}[The chartwise potential of $\omega_{\mathrm{sm}}$]\label{prop:normal-form-general}
		For every chart $U$ of the covering of Proposition~\ref{prop:hol-frame-ALE-general}, there is a smooth function $\varphi_U$ on its chart tube with the following properties.
		\begin{enumerate}
			\item[\rm (i)] \emph{Potentials and symmetries.} The function $\varphi_U$ is a K\"ahler potential of the smoothed metric,
			\begin{equation}\label{eq:chartwise-potential}
				dd^c\varphi_U = \omega_{\mathrm{sm}};
			\end{equation}
			it is $\tau$-invariant, and the assignment $U\mapsto\varphi_U$ is equivariant for the action of $\sigma$ by pullback, $\varphi_{\sigma(U)}=\sigma^*\varphi_U$. The family is $\eta$-compatible in the sense of Definition~\ref{def:eta-compatibility}.
			\item[\rm (ii)] \emph{The quadratic expansion.} Each $\varphi_U$ restricts along $\Sigma$ to the base potential $\phi^{\parallel}$ of Lemma~\ref{lem:base-potential-general},
			\begin{equation}\label{eq:phi-U-anchor}
				\varphi_U(p) = \phi^{\parallel}(p),
				\qquad p \in \Sigma \cap U,
			\end{equation}
			and on $U$ one has the exact decomposition
			\begin{equation}\label{eq:psi-perp-quadratic}
				\varphi_U = \phi^{\parallel} \circ \mathfrak{r}_{U} + \tfrac{1}{2}\,\taudistancefun_U + \taugluingP_U + \taugluingQ_U,
			\end{equation}
			where
			\[
			\taugluingP_U := \operatorname{Re}\bigl(\taugluingc_U \circ \mathfrak{r}_{U} \cdot \coordzeta_{U,1}\coordzeta_{U,2}\bigr)
			\]
			with $\taugluingc_U$ a smooth function on $\Sigma \cap U$, and $\taugluingQ_U$ is a smooth remainder vanishing to third order along $\Sigma$. Both $\taugluingP_U$ and $\taugluingQ_U$ are $\tau$-invariant and satisfy $\taugluingP_{\sigma(U)} = \sigma^{*}\taugluingP_U$ and $\taugluingQ_{\sigma(U)} = \sigma^{*}\taugluingQ_U$; the families $\{\taugluingc_U\}$, $\{\taugluingP_U\}$, and $\{\taugluingQ_U\}$ are moreover $\eta$-compatible.
			\item[\rm (iii)] \emph{The tail behaviour.} On the tail charts the $\decktau$-invariance of the potential makes every coefficient a function of $\eta$ alone. The normal coefficients converge to a common constant with derivative decay,
			\begin{equation}\label{eq:g-tail-limit}
				\taumetriccoe_{U,j}=\frac{1}{18\,\scaling}\,\bigl(1+O\bigl(|\eta|^{-1}\bigr)\bigr),
				\qquad
				\partial_\eta^{k}\taumetriccoe_{U,j}=O\bigl(|\eta|^{-1-k}\bigr)\ \ (k\ge1),
			\end{equation}
			so the normal quadratic is asymptotic to the flat one,
			\begin{equation}\label{eq:taudistancefun-tail-limit}
				\taudistancefun_U=\frac{|\coordzeta_{U,1}|^{2}+|\coordzeta_{U,2}|^{2}}{18\,\scaling}\,\bigl(1+O\bigl(|\eta|^{-1}\bigr)\bigr).
			\end{equation}
			The coefficient decays with all its $\eta$-derivatives,
			\begin{equation}\label{eq:c-c0-correct}
				\partial_\eta^{j} \taugluingc_{U} = O\bigl(|\eta|^{-1-j}\bigr)
				\qquad (j \ge 0),
			\end{equation}
			and the remainder satisfies
			\begin{equation}\label{eq:Q-tail-decay}
				\partial_\eta^j\partial_{\coordzeta}^l\taugluingQ_U
				=O\bigl(|\eta|^{-2-j}|\coordzeta|^{\max(3-l,0)}\bigr)
				\qquad(j,l\ge0),
			\end{equation}
			where derivatives in either variable include all real derivatives of the indicated order and the constants are uniform in the base point.
		\end{enumerate}
	\end{proposition}
	
	\begin{proof}
		We first construct the potentials of all $\eta$-charts at once. Work on the part
		\[
		\Bigl\{(\mu_1, \mu_2, \eta) \in \mathCr:\ |\eta-\eta_*|>\etaplanedelta\ \text{for every }\eta_*\in\mathS_\pm\Bigr\}
		\]
		of the moment base, whose moment slices are the discs $\{\mu_1^{2} - \mu_1\mu_2 + \mu_2^{2} < r^{2}\}$, hence star-shaped. Over this region the tube meets no surgery ball, so $\omega_{\mathrm{sm}}$ coincides with the GH form $\GHw$ there, with smooth coefficients $(V_{ij}, W)$ satisfying the integrability condition \eqref{eq:gh-integrability}. The first equation of \eqref{eq:gh-integrability} is the compatibility condition for quadrature in the moment variables: on each star-shaped slice the explicit integral
		\[
		R(\mu, \eta) := \int_{0}^{1} (1-t)\,V_{kl}(t\mu, \eta)\,\mu_k\mu_l\,dt
		\]
		satisfies $R_{\mu_i\mu_j} = V_{ij}$ with $R(0, \eta) = \partial_{\mu_j}R(0, \eta) = 0$, and a general solution of the first equation has the form $\widetilde{\Phi} = f(\eta) + \ell_j(\eta)\,\mu_j + R(\mu, \eta)$. Note that $R$ is $S_3$-invariant: the $S_3$-action on the moment plane is linear, and a change of variables in the integral together with the covariance \eqref{eq:S3_on_VW_general_k} gives $R \circ h_B = R$ for every $h\in S_3$. The second equation of \eqref{eq:gh-integrability} says that $W + 4\widetilde{\Phi}_{\eta\bar{\eta}}$ is affine in $\mu$; evaluating at $\mu = 0$ and at the first $\mu$-jets, the remaining equations read
		\[
		\Delta f = -W(0, \eta),
		\qquad
		\Delta \ell_j = -\partial_{\mu_j}\bigl(W + 4R_{\eta\bar{\eta}}\bigr)\bigl(0, \eta\bigr),
		\]
		where $\Delta=4\partial_\eta\partial_{\bar\eta}$. The $\decktau$-invariant potential $\phi^\parallel$ descends to the unbranched base and satisfies $\Delta\phi^\parallel=W(0,\eta)$ there. Moreover $\partial_{\mu_j}W(0,\eta)=0$ by $\tau$-invariance and the first moment jet of $R$ is zero. Thus we may take $f=-\phi^\parallel$ and $\ell_j=0$.
		
		The Legendre combination of Lemma~\ref{lem:gh-legendre} then reads
		\begin{equation}\label{eq:GH-legendre}
			\phi_{GH} := \mu_j\,\frac{\partial\widetilde{\Phi}}{\partial\mu_j} - \widetilde{\Phi} = \phi^{\parallel}(\eta) + \mu_j\partial_{\mu_j}R - R.
		\end{equation}
		The linear terms cancel. The radial integral is invariant under the base action, so $\phi_{GH}$ is $S_3$-invariant and $\mathbb T^2$-invariant, and Lemma~\ref{lem:gh-legendre} gives $dd^c\phi_{GH}=\omega_{\mathrm{sm}}$ on these tubes. We choose
		\[
		\varphi_U=\phi_{GH}-\operatorname{Re}
		\frac{\coordzeta_1\coordzeta_2}{18\scaling}.
		\]
		The subtracted function is pluriharmonic, $\tau$-invariant, $\sigma$-invariant on the union of the charts and $\decktau$-invariant. The resulting potentials agree on overlaps of $\eta$-charts.
		
		Each vertex product chart is contractible and Stein, so the real closed $(1,1)$-form has a smooth potential there by de Rham and Dolbeault exactness. Average it over $\tau$ to obtain $\tilde\psi$. On the trace set
		\[
		f_U=(\tilde\psi-\phi^\parallel)|_{\Sigma\cap U}.
		\]
		It is pluriharmonic on the disc, hence $f_U=\operatorname{Re}q_U$ for a holomorphic function $q_U$ of the disc coordinate $w_0$, respectively $w_0^{-}$, alone. Extending $q_U$ to the tube as a function of the first coordinate alone gives a holomorphic, hence pluriharmonic and $\tau$-invariant, function whose real part agrees with $\tilde{\psi}-\phi^{\parallel}$ on the trace. Therefore
		\[
		\varphi_U:=\tilde{\psi}-\operatorname{Re}q_U
		\]
		remains a $\tau$-invariant potential and restricts to $\phi^{\parallel}$ on $\Sigma\cap U$. For equivariance under $\sigma$, define on a paired vertex chart $\varphi_{\sigma(U)} := \sigma^{*}\varphi_U$; it is a potential of the same form, it remains $\tau$-invariant since $\sigma\tau\sigma^{-1} = \tau^{2}$, and its restriction to $\Sigma$ is $\phi^{\parallel}$ since $\sigma$ preserves both $\Sigma$ and $\phi^{\parallel}$. On the $\sigma$-fixed vertex chart replace the constructed potential by the average $\tfrac{1}{2}\bigl(\varphi_U + \sigma^{*}\varphi_U\bigr)$.
		
		For the decomposition \eqref{eq:psi-perp-quadratic}, fix a chart $U$ and expand the $\tau$-invariant function $\varphi_U$ in the normal variables about the trace, with coefficients that are smooth functions on $\Sigma \cap U$; in the display below, as in the proposition, functions on $\Sigma \cap U$ are extended to the tube by composition with the retraction $\mathfrak{r}_{U}$. Since $\tau$ fixes $r_U$ and acts on $(\coordzeta_{U,1}, \coordzeta_{U,2})$ with weights $(\varpi, \varpi^{2})$, there is no $\tau$-invariant monomial of normal degree one, and the $\tau$-invariant monomials of degree two are $|\coordzeta_{U,1}|^{2}$, $|\coordzeta_{U,2}|^{2}$, and $\coordzeta_{U,1}\coordzeta_{U,2}$, $\bar\coordzeta_{U,1}\bar\coordzeta_{U,2}$, so
		\[
		\varphi_U = \phi^{\parallel} + a_{U,1}\,|\coordzeta_{U,1}|^{2} + a_{U,2}\,|\coordzeta_{U,2}|^{2} + \operatorname{Re}\bigl(\taugluingc_U\,\coordzeta_{U,1}\coordzeta_{U,2}\bigr) + \taugluingQ_U,
		\]
		where $a_{U,j}$ and $\taugluingc_U$ are smooth functions on $\Sigma \cap U$ and $\taugluingQ_U$ is a smooth remainder vanishing to third order along the trace; in particular $|\taugluingQ_U| = O(|\coordzeta|^{3})$ locally uniformly on $\Sigma \cap U$. We now compare the normal components of the identity $dd^c\varphi_U = \omega_{\mathrm{sm}}$ along $\Sigma$. The term $\phi^{\parallel}$ is constant in the normal directions, so its $dd^c$ is pulled back from $\Sigma$ and has no normal component, and the term $\operatorname{Re}(\taugluingc_U\,\coordzeta_{U,1}\coordzeta_{U,2})$ is annihilated by $dd^c$ along $\Sigma$. The normal component of $dd^c\varphi_U$ along $\Sigma$ therefore comes from the quadratic norm terms alone; comparing with the induced Hermitian form on $N_\Sigma$, whose Gram matrix in the frame $(\taueigenvector_{U,j})$ is diagonal with entries $\taumetriccoe_{U,j}$ by \eqref{eq:normal-coefficients}, gives $a_{U,j} = \tfrac{1}{2}\,\taumetriccoe_{U,j}$. The quadratic part of $\varphi_U$ is thus $\tfrac{1}{2}\,\taudistancefun_U + \taugluingP_U$, which is \eqref{eq:psi-perp-quadratic}.
		
		It remains to check the symmetries of $\taugluingP_U$ and $\taugluingQ_U$. The $\tau$-invariance of $\taugluingP_U$ is immediate. For $\sigma$, pull the expansion of $\varphi_U$ back by $\sigma$ and compare it with the expansion of $\varphi_{\sigma(U)}$: one has $\sigma^{*}\varphi_U = \varphi_{\sigma(U)}$ by item (i), $\sigma^{*}\phi^{\parallel} = \phi^{\parallel}$, $\sigma^{*}\taudistancefun_U = \taudistancefun_{\sigma(U)}$, and $\mathfrak{r}_{U} \circ \sigma = \sigma \circ \mathfrak{r}_{\sigma(U)}$, while $\sigma$ exchanges the two normal coordinates with a common sign, so $\sigma^{*}(\coordzeta_{U,1}\coordzeta_{U,2}) = \coordzeta_{\sigma(U),1}\coordzeta_{\sigma(U),2}$; comparing the quadratic jets gives $\taugluingc_{\sigma(U)} = \sigma^{*}\taugluingc_U$, hence $\taugluingP_{\sigma(U)} = \sigma^{*}\taugluingP_U$. Finally, on an overlap of two $\eta$-charts the remainder $\varphi_U - \phi^{\parallel} \circ \mathfrak{r}_{U} - \tfrac{1}{2}\,\taudistancefun_U$ is $\eta$-compatible, all three constituents being so; its mixed quadratic jet along $\Sigma$,
		\[
		\taugluingc_U=2\,\frac{\partial^2}{\partial\coordzeta_{U,1}\partial\coordzeta_{U,2}}
		\bigl(\varphi_U-\phi^\parallel\circ\mathfrak r_U-\tfrac12\taudistancefun_U\bigr)\Big|_\Sigma ,
		\]
		is therefore $\eta$-compatible as well. Since the retractions and the normal pairs agree on such overlaps, the family $\{\taugluingP_U\}$ is $\eta$-compatible. The same symmetries for $\taugluingQ_U = \varphi_U - \phi^{\parallel} \circ \mathfrak{r}_{U} - \tfrac{1}{2}\,\taudistancefun_U - \taugluingP_U$ now follow, all four constituents having them.
		
		For {\rm(iii)} we first expand the unnormalised function $\phi_{GH}$. On each tail slice the real part of the logarithmic coframe gives the exact identity
		\[
		v:=\operatorname{Re}(\tauE^{-1}\coordzeta)=
		\int_0^1 V(t\mu,\eta)\mu\,dt
		=\taus(\eta)A\mu+O(|\eta|^{-2}|\mu|^2).
		\]
		Here $\tauE$ is the matrix in \eqref{eq:tauE-matrix}. For all $j,l\ge0$ the line integrals give $\partial_\eta^j\partial_\mu^l(V-A)=O(|\eta|^{-1-j-l})$ on the bounded tube. The derivative of the displayed integral in $\mu$ is $V$, with uniformly bounded inverse. Thus the quadratic jet of $\phi_{GH}-\phi^\parallel$ is
		\[
		\tfrac12\mu^TV(0,\eta)\mu
		=\frac{v^TA^{-1}v}{2\taus(\eta)}\quad
		\text{modulo terms of normal order at least three}.
		\]
		Decompose
		\[
		v^{T}A^{-1}v
		=\tfrac12\operatorname{Re}\bigl(\coordzeta^{T}\tauE^{-T}A^{-1}\tauE^{-1}\coordzeta\bigr)
		+\tfrac12\,\coordzeta^{T}\tauE^{-T}A^{-1}\bar{\tauE}^{-1}\bar{\coordzeta}.
		\]
		A direct computation from \eqref{eq:tauE-matrix} gives
		\[
		\tauE^{-T}A^{-1}\tauE^{-1}
		=\frac{1}{9\scaling}
		\begin{pmatrix}
			0&1\\
			1&0
		\end{pmatrix},
		\qquad
		\tauE^{-T}A^{-1}\bar{\tauE}^{-1}
		=\frac{1}{9\scaling}\,I_2 .
		\]
		The quadratic Taylor polynomial of the unnormalised $\phi_{GH}$ is therefore
		\[
		\phi^{\parallel}(\eta)
		+\frac{|\coordzeta_1|^{2}+|\coordzeta_2|^{2}}{36\,\scaling\,\taus(\eta)}
		+\operatorname{Re}\!\left(\frac{\coordzeta_1\coordzeta_2}{18\,\scaling\,\taus(\eta)}\right).
		\]
		The $(1,1)$-part matches $\tfrac{1}{2}\,\taudistancefun_U$ along $\Sigma$, so
		\[
		\taumetriccoe_{U,j}=\frac{1}{18\,\scaling\,\taus(\eta)}
		=\frac{1}{18\,\scaling}\bigl(1+O\bigl(|\eta|^{-1}\bigr)\bigr),
		\]
		with the derivative bounds in \eqref{eq:g-tail-limit}. After the pluriharmonic subtraction the remaining coefficient is
		\[
		\taugluingc_U(\eta)=\frac{1}{18\,\scaling}\Bigl(\frac1{\taus(\eta)}-1\Bigr)=O\bigl(|\eta|^{-1}\bigr),
		\]
		the derivative gains again being those of $\taus$.
		
		For the remainder, $v=\partial_\mu R$ and $\phi_{GH}-\phi^\parallel=\mu^Tv-R$ give
		\[
		\partial_v(\phi_{GH}-\phi^\parallel)=\mu,\qquad
		\partial_v^2(\phi_{GH}-\phi^\parallel)=V(\mu(v,\eta),\eta)^{-1}.
		\]
		All positive $v$-derivatives of the last matrix are $O(|\eta|^{-2})$, since each contains a moment derivative of $V$. Each additional base derivative at fixed $v$ gains one power of $|\eta|^{-1}$. Indeed, implicit differentiation of the integral defining $v$ gives $\partial_\eta^j\mu=O(|\eta|^{-1-j}|\mu|)$ for $j\ge1$ by induction, and $\partial_v\mu=V^{-1}$ gives the mixed bounds. Since $v$ is real linear in $\coordzeta$ and the subtracted term is quadratic, Taylor's formula with integral remainder gives \eqref{eq:Q-tail-decay} for $l\le2$, and the differentiated Hessian gives it for $l\ge3$.
	\end{proof}
	
	In what follows we construct the scaled ALE-$A_2$ metric along $\Sigma$ and glue it, chart by chart, to the potentials $\varphi_U$ constructed above. Throughout, $\epsilon > 0$ is a parameter to be chosen, and we set $\tauscalingdelta := \epsilon^{3/2}$.
	
	\begin{definition}[The metric-matched ALE potential]\label{def:regionwise-ALE-potential}
		On a chart $U$ of the tube cover, define the \emph{unit normal coordinates} of the chart by
		\begin{equation}\label{eq:unit-normal-coords}
			\coordnormalzeta_{U,j} := \bigl(\sqrt{\taumetriccoe_{U,j}} \circ \mathfrak{r}_{U}\bigr) \cdot \coordzeta_{U,j},
			\qquad j = 1,2,
		\end{equation}
		and the \emph{metric-matched ALE potential} on the tube over $U$ by
		\begin{equation}\label{eq:phi-EH-hol-adapt}
			\Phi^{\mathrm{mat}}_{\epsilon,U}
			\;:=\;
			\epsilon^{2}\,\aleapotential(\taucoordz_U),
			\qquad
			\taucoordz_U := \frac{\coordnormalzeta_U}{\epsilon}.
		\end{equation}
		where $\aleapotential$ is the symmetric three-centre ALE-$A_2$ potential defined in \S\ref{subsec:three-center-EH} with centre parameter $\aleaclass>0$. The rescaled unit coordinates $\taucoordz_U = (\taucoordz_{U,1}, \taucoordz_{U,2})$ are called the \emph{model coordinates} of the chart. For convenience in the subsequent discussion, we set $\taucoordy_U = \coordzeta_U / \epsilon$.
	\end{definition}
	
	It is immediate that the family $\Phi^{\mathrm{mat}}_{\epsilon,U}$ is $\eta$-compatible in the sense of Definition~\ref{def:eta-compatibility}. The coordinates $\coordnormalzeta_U$ are the unit normal coordinates for the Hermitian metric induced by $g_{\mathrm{sm}}$, and we have
	\[
	|\coordnormalzeta_U|^{2}
	= \bigl(\taumetriccoe_{U,1} \circ \mathfrak{r}_{U}\bigr)\,|\coordzeta_{U,1}|^{2} + \bigl(\taumetriccoe_{U,2} \circ \mathfrak{r}_{U}\bigr)\,|\coordzeta_{U,2}|^{2}
	= \taudistancefun_U
	\]
	pointwise. Since $\tau$ acts on the unit coordinates by the phases $(\varpi, \varpi^{2})$ and $\sigma$ exchanges the two unit coordinates of paired charts up to sign, the symmetries of $\aleapotential$ discussed in \S\ref{subsec:three-center-EH} give
	\begin{equation}\label{eq:match-symmetry}
		\tau^{*}\Phi^{\mathrm{mat}}_{\epsilon,U} = \Phi^{\mathrm{mat}}_{\epsilon,U},
		\qquad
		\sigma^{*}\Phi^{\mathrm{mat}}_{\epsilon,U} = \Phi^{\mathrm{mat}}_{\epsilon,\sigma(U)}.
	\end{equation}
	
	The exchange symmetry holds on the entire punctured block. Indeed, in the notation of \S\ref{subsec:three-center-EH}, reflection of the moment variable exchanges $|w_1|$ and $|w_2|$ in \eqref{eq:w-moduli} and preserves \eqref{eq:EH-potential-simplified} by $(r_i+\mu-a_i)(r_i-\mu+a_i)=|\eta|^2$. The equality extends to the regular parts of the axes by continuity.
	
	For each fixed base point $p\in\Sigma\cap U$, the map $\coordzeta_U\mapsto\taucoordz_U$ is a constant invertible diagonal complex linear map. It commutes with $\tau$ and induces a biholomorphism from the resolved fibre slice onto an open subset of the model resolution. On this slice the matched potential is $\epsilon^2$ times the pullback of $\aleapotential$. We write
	\begin{equation}\label{eq:fibre-metric}
		\omega^{\mathrm{fib}}_{\epsilon,U}
		:=dd^c_{\mathrm{fib}}\Phi^{\mathrm{mat}}_{\epsilon,U},
	\end{equation}
	for the fibre block of $dd^c\Phi^{\mathrm{mat}}_{\epsilon,U}$, with the base coefficients frozen at $p$. Unless otherwise stated, fibre derivatives and their norms below are taken with respect to $\omega^{\mathrm{fib}}_{\epsilon,U}$. The mixed and base blocks enter the positivity argument for the glued form.
	
	On a mixed overlap we always express both terms of a difference in the product coordinates of the $\eta$-chart $U$. Thus $d_{\mathrm{base}}$ differentiates in the two real directions of $\eta$ at fixed scaled resolution coordinates of $\taucoordy_U$, or at fixed $\coordzeta_U$ off the divisor in the covering chart, and $d_{\mathrm{fib}}$ differentiates at fixed $\eta$.
	
	\begin{proposition}\label{prop:ALE-adapt-estimates}
		Let $\aleaasyradi>0$ be the constant of Proposition \ref{prop:EH-asymptotic}. Then the potential $\Phi^{\mathrm{mat}}_{\epsilon,U}$ defined in Definition~\ref{def:regionwise-ALE-potential} has the following properties:
		\begin{enumerate}
			\item[\rm(i)] \emph{Resolution-smoothness.} The form $dd^c\Phi^{\mathrm{mat}}_{\epsilon,U}$ extends to a smooth closed real $(1,1)$-form on the resolved tube. Its restriction to each resolved fibre slice is positive definite.
			\item[\rm(ii)] \emph{The asymptotic region.} Wherever $|\taucoordz_U|> \aleaasyradi$ one has the expansion
			\begin{equation}\label{eq:adapt-new-exp}
				\Phi^{\mathrm{mat}}_{\epsilon,U}
				=\frac12\,\taudistancefun_U
				-\frac{3\,\aleaclass^{2}}{2}\,\frac{\epsilon^{4}}{\taudistancefun_U}
				+O\bigl(\epsilon^{8}\,|\coordzeta|^{-6}\bigr),
			\end{equation}
			and the difference from the leading quadratic satisfies, for every $j\ge0$,
			\begin{equation}\label{eq:model-tail-est}
				\bigl|\nabla_{\omega^{\mathrm{fib}}_{\epsilon,U}}^{\,j}\bigl(\Phi^{\mathrm{mat}}_{\epsilon,U}-\tfrac12\,\taudistancefun_U\bigr)\bigr|_{\omega^{\mathrm{fib}}_{\epsilon,U}}
				=O\bigl(\epsilon^{4}\,|\coordzeta|^{-2-j}\bigr),
			\end{equation}
			with implicit constants independent of the base point.
			\item[\rm(iii)] \emph{The overlap difference.} On an overlap of an $\eta$-chart $U$ and a $w$-chart $U'$, the difference
			\[
			D:=\Phi^{\mathrm{mat}}_{\epsilon,U}-\Phi^{\mathrm{mat}}_{\epsilon,U'}
			\]
			extends smoothly across $\divisortau$. On the model-scale part $|\taucoordz_U|\le\aleaasyradi+1$ we have
			\begin{equation}\label{eq:match-overlap-model}
				|D|=O(\epsilon^2),\qquad
				|d_{\mathrm{base}}D|=O(\epsilon^2),\qquad
				|d_{\mathrm{fib}}D|_{\omega^{\mathrm{fib}}_{\epsilon,U}}=O(\epsilon),
			\end{equation}
			and on the part $|\taucoordz_U|>\aleaasyradi$ we have
			\begin{equation}\label{eq:match-overlap-est}
				|D|=O(|\coordzeta_U|^3),\qquad
				|d_{\mathrm{base}}D|=O(|\coordzeta_U|^3),\qquad
				|d_{\mathrm{fib}}D|_{\omega^{\mathrm{fib}}_{\epsilon,U}}=O(|\coordzeta_U|^2).
			\end{equation}
		\end{enumerate}
		The constants in the estimates are uniform in the base point and in sufficiently small $\epsilon$.
	\end{proposition}
	
	\begin{proof}
		For {\rm(i)}, resolution-smoothness is a statement near $\divisortau$, and we verify it in each of the three resolution charts of \S\ref{subsec:three-center-EH}, which together cover a neighbourhood of $\divisortau$. For each base point $p\in\Sigma\cap U$ the diagonal matrix with entries $\sqrt{\taumetriccoe_{U,j}}(p)$ acts on the covering coordinates by $z_j\mapsto\sqrt{\taumetriccoe_{U,j}}(p)\,z_j$. The coordinates of a resolution chart are monomials in the covering coordinates, so the induced action on the $k$-th chart coordinate is multiplication by a positive monomial,
		\[
		\mathfrak x_k\longmapsto \mathfrak n_k(\taumetriccoe_U)\,\mathfrak x_k,
		\qquad
		\mathfrak n_k(\taumetriccoe_U):=\prod_{j=1}^{2}\taumetriccoe_{U,j}^{\alpha_{kj}/2},
		\]
		where $z^{\alpha_k}$ is the monomial defining $\mathfrak x_k$; this is a smooth family of resolution automorphisms in the base point, preserving $\divisortau$. Composing the chartwise boundary form of Proposition \ref{prop:EH-chart-expansions} with this rescaling gives,
		\begin{equation}\label{eq:match-guillemin-charts}
			\begin{aligned}
				\Phi^{\mathrm{mat}}_{\epsilon,U}
				=\epsilon^{2}\Bigl(c_1\log|\mathfrak x_1(\taucoordy_U)|^{2}+c_2\log|\mathfrak x_2(\taucoordy_U)|^{2}\Bigr)
				+\epsilon^{2}\Bigl(c_1\log \mathfrak n_1(\taumetriccoe_U)^{2}+c_2\log \mathfrak n_2(\taumetriccoe_U)^{2}\Bigr)
				+\epsilon^{2}\,f\circ \taucoordz_U,
			\end{aligned}
		\end{equation}
		Here the $\mathfrak x_k(\taucoordy_U)$ are the holomorphic coordinates of the scaled resolution, and $f$ is the smooth remainder in the chosen chart. With the exceptional coordinate first in each side chart, the pair $(c_1,c_2)$ is $(\aleaclass/2,\aleaclass/2)$ in the middle chart and $(\aleaclass/2,0)$ in either side chart. A term with zero coefficient is omitted. The first bracket is pluriharmonic off $\divisortau$. The second is basic and the last term is smooth across $\divisortau$ by the smooth dependence of the diagonal action on the base point. Thus the $dd^c$ of the last two terms gives the required smooth extension. The extensions agree on overlaps and are closed by continuity.
		
		For fixed $p$, denote the lifted diagonal map from \eqref{eq:phi-EH-hol-adapt} by $L_p$. On the complement of the exceptional curves we have
		\[
		\omega^{\mathrm{fib}}_{\epsilon,U}\big|_p
		=\epsilon^2 L_p^*\omega_{\mathrm{ALE}}.
		\]
		Both sides are smooth on the resolved slice, so the identity persists across the curves. Since $L_p$ is a biholomorphism onto its image, the right hand side is positive there as well. This proves {\rm(i)}.
		
		For {\rm(ii)}, substitute $z=\taucoordz_U$ into the expansion of Proposition \ref{prop:EH-asymptotic}: since $|\coordnormalzeta_U|^{2}=\taudistancefun_U$ pointwise, one has $|\taucoordz_U|^{2}=\taudistancefun_U/\epsilon^{2}$, and
		\begin{align*}
			\Phi^{\mathrm{mat}}_{\epsilon,U}
			=\epsilon^{2}\,\aleapotential(\taucoordz_U)
			&=\frac{\epsilon^{2}|\taucoordz_U|^{2}}{2}
			-\frac{3\aleaclass^{2}}{2}\,\epsilon^{2}|\taucoordz_U|^{-2}
			+O\bigl(\epsilon^{2}|\taucoordz_U|^{-6}\bigr)\\
			&=\tfrac12\,\taudistancefun_U
			-\frac{3\aleaclass^{2}}{2}\,\frac{\epsilon^{4}}{\taudistancefun_U}
			+O\bigl(\epsilon^{8}|\coordzeta|^{-6}\bigr),
		\end{align*}
		the last step using the uniform two-sided bounds on the coefficients $\taumetriccoe_{U,j}$. For \eqref{eq:model-tail-est}, the pointwise identity $\tfrac12\,\taudistancefun_U=\frac{\epsilon^{2}}{2}|\taucoordz_U|^{2}$ gives
		\[
		\Phi^{\mathrm{mat}}_{\epsilon,U}-\tfrac12\,\taudistancefun_U=\epsilon^{2}\,\psi(\taucoordz_U),
		\qquad
		\psi:=\aleapotential-\tfrac12\,|z|^{2},
		\]
		and $\psi$ obeys the decay rates \eqref{eq:EH-sharp-rates}. To keep track of the normalisation put $H_{j\bar l}=\partial_{z_j}\partial_{\bar z_l}\aleapotential$. Then
		\[
		H=\tfrac12\mathrm{Id}+O(|z|^{-4}),\qquad
		dd^c\aleapotential=2\sqrt{-1}\sum_{j,l}H_{j\bar l}\,dz_j\wedge d\bar z_l,
		\qquad
		g_{\mathrm{ALE}}(\partial_{z_j},\partial_{\bar z_l})=2H_{j\bar l},
		\]
		where the last pairing uses the complex bilinear extension of the real metric. The coefficients in the real expression $\operatorname{Re}\sum_{j,l}4H_{j\bar l}\,dz_j\otimes d\bar z_l$ are therefore $4H_{j\bar l}$. In the fibre coordinates $\coordzeta_U$ the Hessian of $\Phi^{\mathrm{mat}}_{\epsilon,U}$ is the conjugation of $H(\taucoordz_U)$ by the diagonal matrix with entries $\sqrt{\taumetriccoe_{U,j}}$. The two factors of $\epsilon^{-1}$ from differentiation cancel $\epsilon^2$. This gives uniform equivalence with the flat normal metric in the asymptotic region.
		
		The difference of the model connection and the flat connection in $z$-coordinates has coefficients $\Gamma^p_{jk}=\sum_q(H^{-1})^{\bar q p}\partial_{z_j}H_{k\bar q}$ and their conjugates. Their ordinary derivatives of order $l\ge0$ are $O(|z|^{-5-l})$ by \eqref{eq:EH-sharp-rates} and differentiation of the inverse matrix. Under the fixed-base linear change of variables a connection difference has one contravariant and two covariant indices, giving a net factor $\epsilon^{-1}$. Each further fibre derivative costs another factor $\epsilon^{-1}$. Thus the Christoffel symbols in the $\coordzeta_U$-coordinates satisfy
		\[
		|\partial_{\coordzeta_U}^{\,l}\Gamma|
		\le C_l\epsilon^{-1-l}|\taucoordz_U|^{-5-l}
		\le C_l\epsilon^4|\coordzeta_U|^{-5-l}.
		\]
		Here and below derivatives of a given order include conjugate derivatives. Ordinary derivatives of order $j$ of $\epsilon^2\psi(\taucoordz_U)$ are $O(\epsilon^{2-j}|\taucoordz_U|^{-2-j})$. Since $|\partial_{\coordzeta_U}^{\,l}\Gamma|\le C_l|\coordzeta_U|^{-1-l}$, conversion to covariant derivatives preserves the bound $O(\epsilon^4|\coordzeta_U|^{-2-j})$ by the product rule. This proves \eqref{eq:model-tail-est}.
		
		For {\rm(iii)}, we first verify smoothness across $\divisortau$ in the three resolution charts of \S\ref{subsec:three-center-EH}. At a point of the divisor choose a resolution chart in $U$ and one in $U'$ containing the corresponding point. They need not be of the same type. In the middle chart $u_1u_2$ is a constant multiple of $z_1z_2$, and in either side chart $w_i$ is a constant multiple of $z_i^3$, by \eqref{eq:invariant-monomials}. Write $\mathfrak N_U$ for $z_1z_2$ or $z_i^3$ accordingly, and similarly for $U'$. Absorbing the constant normalisations into the respective smooth remainders, \eqref{eq:match-guillemin-charts} gives
		\[
		D=\epsilon^2 c\log|\mathfrak T|^2+\epsilon^2\bigl(f_U\circ\taucoordz_U-f_{U'}\circ\taucoordz_{U'}\bigr),
		\]
		where
		$$
		\mathfrak T=\frac{\mathfrak N_U\circ\taucoordz_U}{\mathfrak N_{U'}\circ\taucoordz_{U'}},
		\quad c=\aleaclass/2 .
		$$
		Indeed, in the middle chart the two logarithms have the same coefficient $c$ and combine into the logarithm of the squared modulus of the product. In a side chart only one logarithm occurs. The second bracket of \eqref{eq:match-guillemin-charts} is included in $\log|\mathfrak T|^2$ through the factors
		\[
		\mathfrak N_U(\taucoordz_U)=
		\begin{cases}
			\sqrt{\taumetriccoe_{U,1}\taumetriccoe_{U,2}}\,\taucoordy_{U,1}\taucoordy_{U,2}
			&\text{in the middle chart},\\
			\taumetriccoe_{U,i}^{3/2}\,\taucoordy_{U,i}^3
			&\text{in the side chart $(w_i,v_i)$}.
		\end{cases}
		\]
		These positive coefficients are evaluated at $\mathfrak r_U$, and those for $U'$ at $\mathfrak r_{U'}$. Thus each monomial is a smooth positive unit times an invariant holomorphic function on the scaled resolution.
		
		To see that the quotient is a unit, consider the ideal generated by
		$\taucoordy_{U,1}^3,\taucoordy_{U,2}^3,\taucoordy_{U,1}\taucoordy_{U,2}$ on the quotient. It is the ideal of the reduced singular locus. Its pullback is generated by $u_1u_2$ in the middle chart, since the other two generators are proportional to $u_1^2u_2$ and $u_1u_2^2$. In the left chart the generators are proportional to $w_1,w_1^2v_1^3,w_1v_1$, and the right chart is identical with the indices interchanged. Hence the two holomorphic factors in the quotient generate the same invertible ideal, including at the intersection of the two curves. Their ratio and its reciprocal extend holomorphically. Multiplication by the positive units above gives a smooth nowhere vanishing $\mathfrak T$. This proves the smoothness of $D$.
		
		We next check uniformity on the model scale. Let $b(\eta)$ denote the first coordinate of the $w$-chart on the chosen sheet of the trace and let $m=\mathfs$ at a positive vertex and $m=-\mathfs^{-1}$ at a negative vertex, evaluated on this sheet. Thus $m=m_{UU',j}^{-1}$ for $j=1,2$. Before metric matching, \eqref{eq:normal-transition} and \eqref{eq:retraction-agreement} give
		\[
		r_{U'}=b(\eta)+\epsilon^2 B(\eta,\taucoordy_U,\epsilon),\qquad
		\taucoordy_{U'}=m(\eta)\taucoordy_U+\epsilon C(\eta,\taucoordy_U,\epsilon).
		\]
		Indeed, substitution of $\coordzeta_U=\epsilon\taucoordy_U$ in the holomorphic Taylor expansions gives these identities with smooth dependence on $\epsilon$ down to zero on bounded sets. The inverse transition has the same form with inverse trace map and inverse normal multiplier. On the compact overlap annuli $b'$ and $m$ are bounded away from zero.
		
		For clarity, the bounds persist in the resolution coordinates as follows. Write $p=(y_1^3,y_2^3,y_1y_2)^T$ for the invariant generators on the source and $p'$ for the target generators. In this notation $y_j=\taucoordy_{U,j}$. The scaled transition gives $p'=M p$ with a holomorphic matrix in the quotient variables, smooth in $\epsilon$, with $M|_{\epsilon=0}=\operatorname{diag}(m^3,m^3,m^2)$. In fact the terms of $p'-M|_{\epsilon=0}p$ have an $\epsilon$ factor, and each remaining invariant Taylor monomial of positive normal degree is divisible by one of the three generators with invariant quotient. On a source resolution chart write $p=sP$, where $s$ is the chosen generator and the corresponding component of $P$ is one. In a target chart with generator $s'=p'_i$ the transition is given by
		\[
		s'=s(MP)_i,\qquad \frac{p'_j}{p'_i}=\frac{(MP)_j}{(MP)_i}.
		\]
		
		At $\epsilon=0$ choose $i$ with $(MP)_i\ne0$. Shrinking the chart pair gives $|(MP)_i|\ge c_0>0$ there for small $\epsilon$. Applying the same argument to the inverse transition bounds its derivatives as well. A finite number of such pairs suffices by compactness of the closed trace annuli and properness of the resolution over bounded closed normal balls. This bounds every fixed order of derivatives of both lifted maps and of the generator ratios. Away from the divisor the assertion follows directly from the scaled transition.
		
		In particular, in any of these source charts with scaled fibre coordinates $x$, we have $D=\epsilon^2 d(\eta,x,\epsilon)$ with
		\[
		|d|+|\partial_{\eta}d|+|\partial_x d|\le C .
		\]
		The base derivative holds $x$ fixed. Off the curves, $x$ depends only on $\coordzeta_U/\epsilon$, so this is the same horizontal lift as differentiation at fixed $\coordzeta_U$. In the target term it differentiates the first coordinate by $b'(\eta)+O(\epsilon^2)$ and the lifted fibre coordinates by a bounded matrix, as well as the matching coefficients. This proves both $O(\epsilon^2)$ bounds. In these coordinates the fibre metric is $\epsilon^2$ times a smooth uniformly positive metric by {\rm(i)} and compactness of the range of the diagonal factors. Thus the squared fibre norm of the differential is at most $C\epsilon^{-2}\epsilon^4$, proving \eqref{eq:match-overlap-model}.
		
		For the outer estimate, \eqref{eq:coefficient-transition} gives $\taumetriccoe_{U',j}\circ\mathfrak r_{U'}=|m|^{-2}\taumetriccoe_{U,j}\circ\mathfrak r_U+O(|\coordzeta_U|^2)$. Combining this with \eqref{eq:normal-transition} gives
		\begin{equation}\label{eq:unit-coord-transition}
			\coordnormalzeta_{U',j}=\frac{m}{|m|}\coordnormalzeta_{U,j}+O(|\coordzeta_U|^2),
			\qquad j=1,2 .
		\end{equation}
		The error is smooth with zero first normal jet along the trace. Its base derivative at fixed $\coordzeta_U$ is $O(|\coordzeta_U|^2)$ and its normal derivative is $O(|\coordzeta_U|)$. Here we have used $r_{U'}=b(\eta)+O(|\coordzeta_U|^2)$, so differentiation of the coefficients from $U'$ includes the change of retraction.
		
		On $\{|\taucoordz_U|>\aleaasyradi\}$ regard the torus-invariant function $\psi$ of {\rm(ii)} as a function of the squared moduli $\mathfrak q_j=|z_j|^2$, smooth up to both axes. We use the estimates
		\[
		\psi=O\bigl(|z|^{-2}\bigr),\qquad
		\partial_{\mathfrak q_j}\psi=O\bigl(|z|^{-4}\bigr),\qquad
		\partial_{\mathfrak q_j}\partial_{\mathfrak q_l}\psi=O\bigl(|z|^{-6}\bigr).
		\]
		To verify the last two estimates uniformly up to the axes, rescale $z=Rz'$ and consider $R^2\psi(Rz')$ on a fixed annulus about $|z'|=1$. Its ordinary derivatives through order four are uniformly bounded by \eqref{eq:EH-sharp-rates}. For a small radial variable $x=|z'_j|$ its restriction $h(x)$ is even, so
		\[
		\partial_{x^2}h(x)=\tfrac12\int_0^1 h''(sx)\,ds .
		\]
		Applying the same formula to $h''$ and using ordinary differentiation in the other radial variable, which is bounded away from zero, bounds two squared-modulus derivatives on the rescaled annulus. Where neither variable is small the assertion is immediate. Scaling back gives the stated powers of $|z|$.
		
		Write $q=(|\taucoordz_{U,j}|^2)_j$, $q'=(|\taucoordz_{U',j}|^2)_j$. Taking squared moduli in \eqref{eq:unit-coord-transition} eliminates the phase. For $\partial$ a real base or fibre derivative in $U$, put $l=0$ or $1$, respectively. We obtain
		\[
		|q-q'|\le C|\coordzeta_U|^3/\epsilon^2,\qquad
		|\partial(q-q')|\le C|\coordzeta_U|^{3-l}/\epsilon^2,\qquad
		|\partial q|+|\partial q'|\le C|\coordzeta_U|^{2-l}/\epsilon^2.
		\]
		On the segment from $q$ to $q'$ the sum of the squared moduli is comparable to $|\coordzeta_U|^2/\epsilon^2$. We enlarge $\aleaasyradi$ once and shrink the tube so that the expansion holds throughout this segment. Hence
		\[
		\begin{aligned}
			\Phi^{\mathrm{mat}}_{\epsilon,U}-\Phi^{\mathrm{mat}}_{\epsilon,U'}
			&=\tfrac12\bigl(\taudistancefun_U-\taudistancefun_{U'}\bigr)
			+\epsilon^2\bigl(\psi(q)-\psi(q')\bigr)\\
			&=O\bigl(|\coordzeta_U|^{3}\bigr)
			+O\bigl(\epsilon^{4}|\coordzeta_U|^{-1}\bigr)
			=O\bigl(|\coordzeta_U|^{3}\bigr),
		\end{aligned}
		\]
		by the mean value theorem and $\epsilon\le C|\coordzeta_U|$. For the derivatives, in the squared moduli we have
		\[
		\partial\bigl(\psi(q)-\psi(q')\bigr)
		=\sum_j\bigl(\psi_{,\mathfrak q_j}(q)-\psi_{,\mathfrak q_j}(q')\bigr)\partial q_j
		+\sum_j\psi_{,\mathfrak q_j}(q')\,\partial(q_j-q'_j),
		\]
		so
		\[
		\begin{aligned}
			\epsilon^2\bigl|\partial\bigl(\psi(q)-\psi(q')\bigr)\bigr|
			\le C\epsilon^2\left[
			\left(\frac{\epsilon}{|\coordzeta_U|}\right)^6\frac{|\coordzeta_U|^3}{\epsilon^2}\frac{|\coordzeta_U|^{2-l}}{\epsilon^2}
			+\left(\frac{\epsilon}{|\coordzeta_U|}\right)^4\frac{|\coordzeta_U|^{3-l}}{\epsilon^2}\right]
			\le C\epsilon^4|\coordzeta_U|^{-1-l}.
		\end{aligned}
		\]
		The derivative of the quadratic difference is $O(|\coordzeta_U|^{3-l})$ by the same squared-moduli bounds. Since 
		$$
		\epsilon^4|\coordzeta_U|^{-1-l}\le C|\coordzeta_U|^{3-l}
		$$ 
		and the fibre metric is uniformly equivalent to the flat normal metric there, this proves \eqref{eq:match-overlap-est}.
	\end{proof}
	
	We now proceed to the metric gluing. On each chart set
	\begin{equation}\label{eq:K-U}
		\taugluingF_U:=\Phi^{\mathrm{mat}}_{\epsilon,U}-\varphi_U+\phi^{\parallel}(r_U)+\taugluingP_U
		=\Phi^{\mathrm{mat}}_{\epsilon,U}-\tfrac12\,\taudistancefun_U-\taugluingQ_U,
	\end{equation}
	so that the family $\{\taugluingF_U\}$ is $\tau$-invariant and $\eta$-compatible. On an overlap containing the $w$-charts the difference decomposes as
	\begin{equation*}
		\taugluingF_U-\taugluingF_{U'}
		=\bigl(\Phi^{\mathrm{mat}}_{\epsilon,U}-\Phi^{\mathrm{mat}}_{\epsilon,U'}\bigr)
		-\bigl(\varphi_U-\varphi_{U'}\bigr)
		+\bigl(\phi^{\parallel}(r_U)-\phi^{\parallel}(r_{U'})\bigr)
		+\bigl(\taugluingP_U-\taugluingP_{U'}\bigr),
	\end{equation*}
	and each of the four summands extends smoothly across $\divisortau$. For the first summand this follows from Proposition~\ref{prop:ALE-adapt-estimates}\,{\rm(iii)}. The second is invariant and pluriharmonic, and locally it is the real part of an invariant holomorphic function vanishing along the trace, by averaging a local holomorphic primitive over $\langle\tau\rangle$ and subtracting its constant imaginary value on the trace. For the third summand the two retractions are holomorphic and agree on the trace. The last is the difference of two real parts of invariant holomorphic monomials multiplied by smooth coefficients pulled back by the respective retractions.
	
	For the quantitative estimates take $U$ to be the $\eta$-chart and use the derivatives of Proposition~\ref{prop:ALE-adapt-estimates}\,{\rm(iii)}. Write $D_F=\taugluingF_U-\taugluingF_{U'}$. On the model-scale part $|\taucoordz_U|\le\aleaasyradi+1$, each of the last three summands is $\epsilon^2$ times a uniformly smooth function in the scaled resolution charts. Indeed, an invariant holomorphic function vanishing along the trace belongs to the ideal generated by $\coordzeta_1^3,\coordzeta_2^3,\coordzeta_1\coordzeta_2$. Each generator acquires at least a factor $\epsilon^2$ under scaling. This applies also to the difference of the retractions written in a common local coordinate on $\Sigma$, after which we use the integral form of Taylor's formula for $\phi^\parallel$. The uniform bounds for the lifted changes of charts apply to the coefficients as well. Thus \eqref{eq:match-overlap-model} gives
	\begin{equation}\label{eq:K-difference-est}
		|D_F|=O(\epsilon^2),\qquad
		|d_{\mathrm{base}}D_F|=O(\epsilon^2),\qquad
		|d_{\mathrm{fib}}D_F|_{\omega^{\mathrm{fib}}_{\epsilon,U}}=O(\epsilon).
	\end{equation}
	On the part where $|\taucoordz_U|>\aleaasyradi$, by the second equality of \eqref{eq:K-U},
	\[
	\taugluingF_U-\taugluingF_{U'}=\bigl(\Phi^{\mathrm{mat}}_{\epsilon,U}-\Phi^{\mathrm{mat}}_{\epsilon,U'}\bigr)-\tfrac12\bigl(\taudistancefun_U-\taudistancefun_{U'}\bigr)-\bigl(\taugluingQ_U-\taugluingQ_{U'}\bigr),
	\]
	where the last two differences are smooth on the covering tube and vanish to third order in $\coordzeta_U$ by \eqref{eq:normal-quadratic-overlap} and \eqref{eq:psi-perp-quadratic}. A derivative in $\eta$ at fixed $\coordzeta_U$ preserves this order, and a fibre derivative lowers it by one. The overlaps in question lie over compact annuli. Hence \eqref{eq:match-overlap-est} gives
	\begin{equation}\label{eq:K-difference-est-outer}
		|D_F|=O(|\coordzeta_U|^3),\qquad
		|d_{\mathrm{base}}D_F|=O(|\coordzeta_U|^3),\qquad
		|d_{\mathrm{fib}}D_F|_{\omega^{\mathrm{fib}}_{\epsilon,U}}=O(|\coordzeta_U|^2).
	\end{equation}
	
	We now construct the cut-off functions. With $\tauscalingdelta=\epsilon^{3/2}$, choose $\chi\in C^\infty([0,\infty),[0,1])$ equal to one on $[0,1]$, strictly decreasing on $(1,2)$ and zero on $[2,\infty)$. Set on each chart
	\begin{equation}\label{eq:chi-theta-def}
		\chi_{\epsilon,U}:=\chi\bigl(\taudistancefun_U/\tauscalingdelta\bigr).
	\end{equation}
	Then $\chi_{\epsilon,U}\equiv1$ on the neighbourhood $\{\taudistancefun_U\le\tauscalingdelta\}$ of the exceptional locus. The transition happens on the band $\{\tauscalingdelta\le \taudistancefun_U\le2\tauscalingdelta\}$, where the model coordinates satisfy $|\taucoordz_U|\asymp\epsilon^{-1/4}\to\infty$ as $\epsilon\to0$. For the derivatives, each $\taudistancefun_U$ is a fixed smooth function on the covering tube vanishing to second order along $\Sigma$, with coefficients uniformly bounded above and below by Proposition \ref{prop:normal-form-general}, so $|d\taudistancefun_U|=O(|\coordzeta|)$ and $|dd^c\taudistancefun_U|=O(1)$. The cutoff itself is constant near the exceptional divisor and extends smoothly there. Hence
	\begin{equation}\label{eq:chi-theta-ddc}
		d\chi_{\epsilon,U}=\chi'\,\frac{d\taudistancefun_U}{\tauscalingdelta},
		\qquad
		dd^c\chi_{\epsilon,U}=\chi''\,\frac{d\taudistancefun_U\wedge d^c\taudistancefun_U}{\tauscalingdelta^{2}}+\chi'\,\frac{dd^c\taudistancefun_U}{\tauscalingdelta},
	\end{equation}
	so that on the band
	\begin{equation}\label{eq:chi-theta-est}
		|d\chi_{\epsilon,U}|=O\bigl(\epsilon^{-3/4}\bigr),\qquad
		|dd^c\chi_{\epsilon,U}|=O\bigl(\epsilon^{-3/2}\bigr).
	\end{equation}
	The cutoffs are $\eta$-compatible. On a mixed overlap the difference is zero off the union of the transition bands and the region between them. Where it can be nonzero the two squared radii are comparable to $\tauscalingdelta$ by \eqref{eq:normal-quadratic-overlap}. The mean value theorem gives
	\begin{equation}\label{eq:chi-diff-est}
		\chi_{\epsilon,U}-\chi_{\epsilon,U'}
		=O\bigl(\tauscalingdelta^{-1}|\coordzeta|^{3}\bigr)
		=O\bigl(\epsilon^{3/4}\bigr).
	\end{equation}
	
	Choose a smooth $\sigma$-symmetric partition on the $\eta$-plane with $\taucutbeta_{\eta_*}=1$ for $|\eta-\eta_*|\le5\etaplanedelta/4$, supported in $|\eta-\eta_*|<7\etaplanedelta/4$, and $\taucutbeta_0=1-\sum\taucutbeta_{\eta_*}$. We reserve the literal subscript $0$ for the complementary weight. The variable subscript $\eta_*$ always refers to a vertex disc, even when its centre is the origin. The closed supports have a margin inside the respective base domains. Take the product charts slightly larger than the sets on which their cutoffs are used. Over the bounded annuli this is possible by compactness and \eqref{eq:retraction-agreement}, since the normal support has radius $O(\epsilon^{3/4})$. On the tail it follows from the uniform product radius. Thus each weighted correction can be extended by zero across the outer boundary of its chart domain. Write $\chi_{\epsilon,\eta}$ and $\taugluingF_\eta$ for the common functions on the $\eta$-charts. On two such charts,
	\[
	\chi_{\epsilon,U}\,\taugluingF_U
	=\chi_{\epsilon,U'}\,\taugluingF_{U'}
	=\chi_{\epsilon,\eta}\,\taugluingF_\eta.
	\]
	For each $\eta_*\in\mathS_\pm$, we write $\chi_{\epsilon,\eta_*}$ and $\taugluingF_{\eta_*}$ for the corresponding functions on the $w$-chart over $\eta_*$.
	
	On the tube we pull $\taucutbeta_0$ and each $\taucutbeta_{\eta_*}$ back by the ambient function $\eta$. On a mixed overlap these functions are basic in the $\eta$-chart $U$, and we compute the partition error in this chart. In particular the weight on $U'$ is $\taucutbeta_{\eta_*}(\eta)$, with no replacement of $\eta$ by $\eta\circ\mathfrak r_{U'}$. The two weights sum to one and their derivatives of positive order have uniform bounds and are supported over compact annuli.
	
	\begin{definition}[The glued metric]\label{def:glued-metric-general}
		Define the following form on the regular quotient and take its smooth extension across the exceptional divisor. For potentials with logarithmic poles, $dd^c$ is first evaluated off the divisor throughout this construction.
		\begin{equation}\label{eq:omega-decomp-general}
			\omega_{\mathrm{glu}}
			\;:=\;
			\omega_{\mathrm{sm}}
			+dd^c\!\left(
			\taucutbeta_0\,\chi_{\epsilon,\eta}\,\taugluingF_\eta
			+\sum_{\eta_*\in\mathS_\pm}
			\taucutbeta_{\eta_*}\,\chi_{\epsilon,\eta_*}\,\taugluingF_{\eta_*}
			\right).
		\end{equation}
		The well-definedness of this form on the crepant resolution of the tube, its smoothness across the exceptional divisor, and its positivity on the core region are established in Lemma~\ref{lem:glued-core-identity}.
	\end{definition}
	
	We adopt the following convention. On the overlap of the common $\eta$-chart region with the $w$-chart over $\eta_*\in\mathS_\pm$, let $U$ be any $\eta$-chart and $U'$ the $w$-chart, and set $\taucutbeta:=\taucutbeta_0=1-\taucutbeta_{\eta_*}$. Thus $\chi_{\epsilon,U}\taugluingF_U=\chi_{\epsilon,\eta}\taugluingF_\eta$ and $\chi_{\epsilon,U'}\taugluingF_{U'}=\chi_{\epsilon,\eta_*}\taugluingF_{\eta_*}$ on this overlap.
	
	At a point of the tube we impose $\taudistancefun_U\le\tauscalingdelta$ in the $\eta$-chart if $\eta\in\operatorname{supp}\taucutbeta_0$ and the analogous inequality in the $w$-chart over $\eta_*$ if $\eta\in\operatorname{supp}\taucutbeta_{\eta_*}$. Where the two supports meet, both inequalities are required. If the point lies over only one of the supports, the formula on the core reduces to $\omega_{\mathrm{glu}}=\Lambda_U$ in the corresponding chart. We use $\phi^\parallel(r_U)$ for $\phi^\parallel\circ\mathfrak r_U$.
	
	\begin{lemma}\label{lem:glued-core-identity}
		On the core region $\{\taudistancefun_U\le\tauscalingdelta\}$, understood as above, the following hold.
		\begin{enumerate}
			\item[\rm(i)] \emph{Identity.} The form \eqref{eq:omega-decomp-general} satisfies
			\begin{equation}\label{eq:omega-core-general}
				\omega_{\mathrm{glu}}
				=\taucutbeta\,\Lambda_U+(1-\taucutbeta)\,\Lambda_{U'}+\Upsilon,
			\end{equation}
			where
			\begin{equation}\label{eq:Omega-U-def}
				\Lambda_U:=dd^c\bigl(\Phi^{\mathrm{mat}}_{\epsilon,U}+\phi^{\parallel}(r_U)+\taugluingP_U\bigr),
				\quad
				\Lambda_{U'}:=dd^c\bigl(\Phi^{\mathrm{mat}}_{\epsilon,U'}+\phi^{\parallel}(r_{U'})+\taugluingP_{U'}\bigr),
			\end{equation}
			and the defect involves only the difference $\taugluingF_U-\taugluingF_{U'}$:
			\begin{equation}\label{eq:Upsilon-differences}
				\Upsilon=d\taucutbeta\wedge d^c\bigl(\taugluingF_U-\taugluingF_{U'}\bigr)
				+d\bigl(\taugluingF_U-\taugluingF_{U'}\bigr)\wedge d^c\taucutbeta
				+\bigl(\taugluingF_U-\taugluingF_{U'}\bigr)\,dd^c\taucutbeta,
			\end{equation}
			which is smooth across $\divisortau$.
			\item[\rm(ii)] \emph{Resolution-smoothness.} The form $\omega_{\mathrm{glu}}$ is smooth across the exceptional divisor on the core region.
			\item[\rm(iii)] \emph{Positivity.} There exists $\epsilon_0>0$ such that for every $0<\epsilon\le\epsilon_0$, the form $\omega_{\mathrm{glu}}$ is positive definite on the core region.
		\end{enumerate}
	\end{lemma}
	
	\begin{proof}
		Assertion {\rm(i)} follows from a straightforward computation. 	
		For {\rm(ii)}, each summand of $\Lambda_U$ is resolution-smooth. The form $dd^c(\phi^\parallel(r_U))$ is pulled back from the trace, and $dd^c\Phi^{\mathrm{mat}}_{\epsilon,U}$ is smooth across $\divisortau$ by Proposition~\ref{prop:ALE-adapt-estimates}\,{\rm(i)}. The monomial $\coordzeta_{U,1}\coordzeta_{U,2}$ descends to a holomorphic function on the resolution and the coefficient in $\taugluingP_U$ is pulled back by $\mathfrak r_U$, so $\taugluingP_U$ is smooth as well. The same holds for $\Lambda_{U'}$. The difference $\taugluingF_U-\taugluingF_{U'}$ is smooth across $\divisortau$ by the argument preceding \eqref{eq:K-difference-est}. This proves the asserted smoothness of the defect and extends the identity across the exceptional divisor.
		
		For {\rm(iii)} we first prove the positivity of a single $\Lambda_U$. We treat the convex combination and the defect on the overlap at the end. Write $b=r_U$ and use the complex Hessian of the potential in \eqref{eq:Omega-U-def}, so the coefficients of the form are $2\sqrt{-1}$ times the entries of this Hessian. The retracted base potential $\phi^\parallel$ has zero fibre and mixed blocks, and its base block $W_U=\partial_b\partial_{\bar b}\phi^\parallel$ is uniformly positive. Indeed on the $\eta$-charts
		\[
		dd^c\phi^\parallel=\tfrac{\sqrt{-1}}2 W(0,\eta)\,d\eta\wedge d\bar\eta,
		\qquad W_U=\tfrac14 W(0,\eta),
		\]
		where $W(0,\eta)=3\scaling^2(1+O(|\eta|^{-1}))$ on the tails by \eqref{eq:axis-coefficient-decay}. On the bounded charts, positivity on the trace and compactness give the same lower bound with a possibly smaller constant, after shrinking the charts.

		The quadratic $\taugluingP_U=\epsilon^2\operatorname{Re}(\taugluingc_U t_U)$, with $t_U=\taucoordy_{U,1}\taucoordy_{U,2}$, is pluriharmonic in the fibre directions, so its fibre block vanishes. Its mixed and base blocks are respectively
		\[
		\frac{\epsilon^2}{2}\,(\partial_{\mathrm{fib}}t_U)\,\partial_{\bar b}\taugluingc_U,
		\qquad
		\epsilon^2\operatorname{Re}\bigl(t_U\partial_b\partial_{\bar b}\taugluingc_U\bigr).
		\]
		Here $\partial_{\mathrm{fib}}$ denotes the holomorphic fibre differential in the scaled coordinates, using scaled resolution charts along the exceptional curves.
		
		For the matched potential put $a_j=\sqrt{\taumetriccoe_{U,j}}$ in this computation. In the covering coordinates off the exceptional divisor we have
		\[
		\Phi^{\mathrm{mat}}_{\epsilon,U}=\epsilon^2\aleapotential(\taucoordz_U),
		\qquad
		\partial_{\bar b}\taucoordz_{U,k}=\taucoordy_{U,k}\partial_{\bar b}a_k,
		\qquad
		\partial_{\bar b}\bar\taucoordz_{U,k}=\bar\taucoordy_{U,k}\partial_{\bar b}a_k .
		\]
		The fibre block is $\epsilon^2G_U$ with
		\[
		(G_U)_{i\bar j}=a_i H_{i\bar j}(\taucoordz_U)a_j,
		\qquad H_{i\bar j}=\partial_{z_i}\partial_{\bar z_j}\aleapotential .
		\]
		Along $\divisortau$ we read this block in the three scaled resolution charts. There it is the Hessian of the scaled model potential after removal of the pluriharmonic logarithms, positive definite by Proposition~\ref{prop:ALE-adapt-estimates}\,{\rm(i)}.
		
		For the mixed and base blocks, a direct chain rule in the covering coordinates would involve first derivatives of $\aleapotential$ singular at the origin. We use \eqref{eq:match-guillemin-charts} near $\divisortau$. After discarding the first bracket there, put
		\[
		B_U=\sum_{k=1}^2 c_k\log\mathfrak n_k(\taumetriccoe_U)^2+f\circ\taucoordz_U .
		\]
		The logarithms in this expression are basic and contribute only to the base block. In the scaled resolution coordinates the full mixed and base blocks, including the terms of $\taugluingP_U$, are $\epsilon^2N_U$ and $W_U+\epsilon^2L_U$, where
		\[
		\begin{aligned}
			N_U=\partial_{\mathrm{fib}}\partial_{\bar b}B_U+
			\tfrac12(\partial_{\mathrm{fib}}t_U)\partial_{\bar b}\taugluingc_U,\qquad
			L_U=\partial_b\partial_{\bar b}B_U+
			\operatorname{Re}\bigl(t_U\partial_b\partial_{\bar b}\taugluingc_U\bigr).
		\end{aligned}
		\]
		Thus $N_U$ is a smooth fibre covector along a base direction. The contraction $N_U^*G_U^{-1}N_U$ is its squared dual norm with respect to $G_U$. Although both blocks involve differentiation in the base direction, this contraction is purely fibrewise. The Schur complement of the fibre block is the scalar
		\begin{equation}\label{eq:core-schur-scalar}
			S_U=W_U+\epsilon^{2}\bigl(L_U-N_U^{*}G_U^{-1}N_U\bigr),
		\end{equation}
		and $\Lambda_U$ is positive definite precisely where $\epsilon^2G_U$ is positive definite and $S_U>0$. Indeed the Hessian of the full potential has the block form
		\begin{equation}\label{eq:core-block-matrix}
			\begin{pmatrix}
				\epsilon^{2}G_U & \epsilon^{2}N_U\\[2pt]
				\epsilon^{2}N_U^{*} & W_U+\epsilon^{2}L_U
			\end{pmatrix},
		\end{equation}
		where the two contributions to $N_U$ must be added before taking the squared norm. In particular their cross term is included in \eqref{eq:core-schur-scalar}.
		
		We now discuss positivity in two cases. On the model-scale part $\{|\taucoordz_U|\le\aleaasyradi+1\}$, $|\taucoordy_U|$ is bounded independently of the base point. The corresponding closed part of the resolved model fibre is compact. Away from the divisor we may use $B_U=\aleapotential(\taucoordz_U)$ in the covering coordinates, since the discarded logarithms are pluriharmonic there. In a finite collection of these charts and the scaled resolution charts the functions $B_U,t_U$ and their required derivatives have uniform bounds. Indeed the diagonal factors range in a compact subset of the positive diagonal group, and their first two base derivatives and those of $\taugluingc_U$ are bounded by compactness on the bounded charts and by \eqref{eq:g-tail-limit} and \eqref{eq:c-c0-correct} on the tails. The same compactness and the fixed-base pullback formula in Proposition~\ref{prop:ALE-adapt-estimates} give uniform bounds on $G_U$ and $G_U^{-1}$. Thus $N_U,L_U$ and $N_U^*G_U^{-1}N_U$ are bounded and, with $W_U\ge c>0$,
		\[
		S_U=W_U+O(\epsilon^{2})\ge\frac c2>0
		\]
		for small $\epsilon$, uniformly down to $\divisortau$. This proves positivity on the model-scale part.
		
		On the remaining part of the core, where $|\taucoordz_U|>\aleaasyradi$, we compute in the covering coordinates $\taucoordy_U$, writing $\Phi^{\mathrm{mat}}_{\epsilon,U}=\tfrac12\taudistancefun_U+\epsilon^2\psi(\taucoordz_U)$. The fibre block is $\epsilon^2G_U$ with
		\[
		G_U=\tfrac12\operatorname{diag}(\taumetriccoe_{U,1},\taumetriccoe_{U,2})
		+O(|\taucoordy_U|^{-4}),
		\]
		uniformly positive with uniformly bounded inverse. Differentiating first in $\taucoordy_{U,j}$ and then in $\bar b$ gives the full mixed block $\epsilon^2N_U$ with
		\[
		\begin{aligned}
			(N_U)_j={}&\tfrac12\bar\taucoordy_{U,j}\partial_{\bar b}\taumetriccoe_{U,j}
			+\tfrac12(\partial_{\taucoordy_{U,j}}t_U)\partial_{\bar b}\taugluingc_U
			+(\partial_{\bar b}a_j)\psi_{,j}\\
			&+a_j\sum_k\bigl(\psi_{,jk}\taucoordy_{U,k}
			+\psi_{,j\bar k}\bar\taucoordy_{U,k}\bigr)\partial_{\bar b}a_k ,
		\end{aligned}
		\]
		where $\psi$ and its derivatives are evaluated at $\taucoordz_U$. Both types of second derivatives occur because the $a_k$ are real functions of the base. The $\psi$-terms are bounded by
		$C(|D\psi|+|\taucoordy_U||D^2\psi|)=O(|\taucoordy_U|^{-3})$
		by \eqref{eq:EH-sharp-rates}. Thus $N_U=O(|\taucoordy_U|)$. Similarly,
		\[
		L_U=\tfrac12\sum_j|\taucoordy_{U,j}|^2\partial_b\partial_{\bar b}\taumetriccoe_{U,j}
		+\operatorname{Re}\bigl(t_U\partial_b\partial_{\bar b}\taugluingc_U\bigr)
		+O(|\taucoordy_U|^{-2}),
		\]
		since differentiating $\psi(\taucoordz_U)$ twice in the base gives at most
		$C(|\taucoordy_U|^2|D^2\psi|+|\taucoordy_U||D\psi|)$.
		The total Schur contraction is therefore
		\[
		N_U^*G_U^{-1}N_U=O(|\taucoordy_U|^2),
		\]
		uniformly in the base point. As $\epsilon^2|\taucoordy_U|^2\le C\tauscalingdelta=C\epsilon^{3/2}$ on the core, the Schur complement satisfies
		\[
		S_U=W_U+\epsilon^2O(|\taucoordy_U|^2)=W_U+O(\epsilon^{3/2}).
		\]
		Hence $S_U>0$ for $\epsilon$ small and $\Lambda_U$ is positive definite throughout the core.
		
		It remains to treat the convex combination and the defect on the overlap over the compact vertex annulus. We compute in the frame of the $\eta$-chart $U$, and include the base coordinate in the change of frame. On bounded scaled sets, with $x,x'$ denoting scaled resolution coordinates, the transition satisfies
		\[
		r_{U'}=b(\eta)+O(\epsilon^2),\qquad
		\partial_x r_{U'}=O(\epsilon^2),\qquad
		\partial_\eta x'=O(1)
		\]
		by the lifted transition in the proof of \eqref{eq:match-overlap-model}. Here $b(\eta)$ denotes the trace transition. The same bounds hold for the inverse. In particular in coframes $(\epsilon\,dx,d\eta)$ and $(\epsilon\,dx',dr_{U'})$ the transition and its inverse have bounded diagonal blocks and off-diagonal blocks of size $O(\epsilon)$. In the outer region use $(d\coordzeta_U,d\eta)$ and $(d\coordzeta_{U'},dr_{U'})$. The off-diagonal blocks are now $O(|\coordzeta_U|)$ by \eqref{eq:normal-transition} and \eqref{eq:retraction-agreement}. By \eqref{eq:unit-coord-transition}, after shrinking the tube, $|\taucoordz_U|>\aleaasyradi+1$ implies $|\taucoordz_{U'}|>\aleaasyradi$. If $|\taucoordz_U|\le\aleaasyradi+1$, both scaled pairs stay in fixed bounded sets, so the preceding compactness argument applies to both charts.

		In these respective frames each single Hessian has uniformly positive diagonal blocks and mixed block $O(\epsilon)$ or $O(|\coordzeta_U|)$ by the two cases above. The transition bounds give the same estimates for the second Hessian expressed in the first frame. Indeed its full lower bound persists by the bound for the inverse transition, and each additional mixed term contains an off-diagonal transition factor. Thus the convex combination has fibre block uniformly bounded below, base block bounded below by a positive constant and mixed block $O(\epsilon)$ or $O(|\coordzeta_U|)$, respectively.
		
		The defect has zero fibre block since $\taucutbeta$ is a function of $\eta$. Write $D_F=\taugluingF_U-\taugluingF_{U'}$. By \eqref{eq:Upsilon-differences}, the mixed block of $\Upsilon/(2\sqrt{-1})$ is $\partial_{\mathrm{fib}}D_F\,\partial_{\bar\eta}\taucutbeta$, and its base entry is
		\[
		\partial_\eta\taucutbeta\,\partial_{\bar\eta}D_F+
		\partial_\eta D_F\,\partial_{\bar\eta}\taucutbeta+
		D_F\partial_\eta\partial_{\bar\eta}\taucutbeta .
		\]
		In particular, in the scaled resolution coordinates the squared dual norm of the mixed contribution relative to the fibre block $\epsilon^2G_U$ satisfies
		\begin{equation}\label{eq:defect-schur}
			|\partial_{\bar\eta}\taucutbeta|^2\,
			\epsilon^{-2}|\partial_x D_F|_{G_U^{-1}}^2
			\le C |d_{\mathrm{fib}}D_F|_{\omega^{\mathrm{fib}}_{\epsilon,U}}^2 .
		\end{equation}
		The fibre block of the convex combination gives a uniformly comparable norm. Off the divisor the same estimate in covering coordinates uses $\partial_{\taucoordy_U}=\epsilon\,\partial_{\coordzeta_U}$, which cancels the factor $\epsilon^{-2}$ after squaring. The base entry is bounded by $C(|D_F|+|d_{\mathrm{base}}D_F|)$.
		
		On the model-scale part, \eqref{eq:K-difference-est} gives a mixed error $O(\epsilon)$ in the normalised frame and a base error $O(\epsilon^2)$. The full Schur contraction is therefore $O(\epsilon^2)$. In the outer region \eqref{eq:K-difference-est-outer} gives a mixed error $O(|\coordzeta_U|^2)$ and a base error $O(|\coordzeta_U|^3)$. The square of the mixed error is $O(|\coordzeta_U|^4)$ and its cross term with the $O(|\coordzeta_U|)$ mixed block is $O(|\coordzeta_U|^3)$. Hence the full contraction is $O(|\coordzeta_U|^2)=O(\epsilon^{3/2})$. Both Schur complements remain positive for $\epsilon$ small. This proves {\rm(iii)}.
	\end{proof}
	We now summarise the properties of the glued metric $\omega_{\mathrm{glu}}$:
	\begin{proposition}\label{prop:glued-positivity-general}
		
		The form $\omega_{\mathrm{glu}}$ defined in \eqref{eq:omega-decomp-general} is $S_3$-invariant, and there exists $\epsilon_0>0$, depending only on the fixed data and the model, such that for every $0<\epsilon\le\epsilon_0$ the form $\omega_{\mathrm{glu}}$ is everywhere positive definite on the resolution of $\mathcal T_{\tautuberradi}/\langle\tau\rangle$, with $\mathcal T_{\tautuberradi}$ as in Proposition~\ref{prop:hol-frame-ALE-general}. Moreover, $\omega_{\mathrm{glu}}$ defines a smooth K\"ahler metric on the crepant resolution of $\mathcal{N}/\langle\tau\rangle$, and it is invariant under the lifted action of $\sigma$.
	\end{proposition}
	
	\begin{proof}
		The $S_3$-invariance follows on the covering tube from the invariance of $\omega_{\mathrm{sm}}$, the choice of the cutoffs and the partition, \eqref{eq:match-symmetry} and the transformation laws of Proposition~\ref{prop:normal-form-general}\,{\rm(i)} and {\rm(ii)}. The sum in \eqref{eq:omega-decomp-general} is permuted by $\sigma$ and each summand is $\tau$-invariant. On the regular quotient this gives a well-defined smooth closed real $(1,1)$-form. Lemma~\ref{lem:glued-core-identity} gives its smooth extension across the exceptional divisor, and closedness and invariance under the lifted action of $\sigma$ follow by continuity. The action on the resolution factors through $S_3/\langle\tau\rangle$. For the positivity we argue region by region. On the core, positivity follows from Lemma~\ref{lem:glued-core-identity}. On the exterior we have $\taudistancefun_U\ge2\tauscalingdelta$ in each chart whose partition function has the base point in its support. Thus $\omega_{\mathrm{glu}}=\omega_{\mathrm{sm}}$ there and is positive definite.
		
		It remains to consider the transition region. If the base point lies in only one support, then $\tauscalingdelta<\taudistancefun_U<2\tauscalingdelta$ in the corresponding chart. Where the two supports meet, we have
		\[
		\max\{\taudistancefun_U,\taudistancefun_{U'}\}>\tauscalingdelta,
		\qquad
		\min\{\taudistancefun_U,\taudistancefun_{U'}\}<2\tauscalingdelta .
		\]
		The two cutoffs need not agree. By \eqref{eq:normal-quadratic-overlap} the two squared radii differ by $O(|\coordzeta_U|^3)$ and are uniformly comparable after shrinking the tube. Thus in either case $|\coordzeta_U|^2\asymp\tauscalingdelta=\epsilon^{3/2}$ and $|\taucoordz_U|\asymp\epsilon^{-1/4}$ in each of the charts under consideration. We work in its covering coordinates with $b=r_U$. On the mixed overlaps the ordinary coordinate changes have bounded derivatives through order two. By the second equality of \eqref{eq:K-U},
		\[
		\taugluingF_U=\bigl(\Phi^{\mathrm{mat}}_{\epsilon,U}-\tfrac12\,\taudistancefun_U\bigr)-\taugluingQ_U .
		\]
		Write $D_U:=\Phi^{\mathrm{mat}}_{\epsilon,U}-\tfrac12\,\taudistancefun_U=\epsilon^{2}\psi(\taucoordz_U)$. The estimate \eqref{eq:model-tail-est} with $|\coordzeta|^{2}\sim\tauscalingdelta$ controls its fibre derivatives,
		\[
		\bigl|\nabla_{\omega^{\mathrm{fib}}_{\epsilon,U}}^{k}D_U\bigr|_{\omega^{\mathrm{fib}}_{\epsilon,U}}
		=O\bigl(\epsilon^{4}\,\tauscalingdelta^{-1-k/2}\bigr)
		=O\bigl(\epsilon^{(10-3k)/4}\bigr)
		\qquad(k\ge0).
		\]
		For the mixed and base derivatives we use $\taucoordz_{U,j}=\sqrt{\taumetriccoe_{U,j}}\,\coordzeta_{U,j}/\epsilon$. The coefficients and their first two derivatives are uniformly bounded, by compactness on the bounded charts and by \eqref{eq:g-tail-limit} on the tails. A first or second base derivative of either argument $\taucoordz_U,\bar\taucoordz_U$ is $O(|\taucoordz_U|)$, while one normal derivative of either argument or of its base derivative is $O(\epsilon^{-1})$. Thus \eqref{eq:EH-sharp-rates} gives
		$$
		|\partial_bD_U|+|\partial_b^2D_U|
		\le C\epsilon^2\bigl(|\taucoordz_U||D\psi|+|\taucoordz_U|^2|D^2\psi|\bigr)
		=O(\epsilon^{5/2}),
		$$
		and
		\[
		\begin{aligned}
			|\partial_b\partial_{\coordzeta_U}D_U|
			\le C\epsilon\bigl(|D\psi|+|\taucoordz_U||D^2\psi|\bigr)
			=O(\epsilon^{7/4}),\qquad
			|\partial_{\coordzeta_U}^2 D_U|\le C|D^2\psi|=O(\epsilon).
		\end{aligned}
		\]
		Here the derivatives include both real directions of each complex variable. In a common frame we use the bounds by total order, namely $O(\epsilon^{7/4})$ for first derivatives and $O(\epsilon)$ for second derivatives, since the changes of charts have uniformly bounded first and second derivatives.
		
		The remainder $\taugluingQ_U$ vanishes to third order along $\Sigma$. Taylor's formula on the bounded charts and \eqref{eq:Q-tail-decay} on the tails give
		\[
		|\partial_b^j\partial_{\coordzeta_U}^l\taugluingQ_U|
		\le C|\coordzeta_U|^{3-l}\qquad (j+l\le2).
		\]
		The uniformity of the differentiated Taylor estimate on the tails can also be seen directly. With $v=\operatorname{Re}(\tauE^{-1}\coordzeta_U)$, fibre integration gives $v=\int_0^1V(s\mu,\eta)\mu\,ds$. Its moment derivative is $V$, and the Hessian in $v$ of $\phi_{GH}-\phi^\parallel$ is $V^{-1}$ by \eqref{eq:GH-legendre}. Every positive $v$-derivative of this inverse contains a moment derivative of $V$, which is $O(|\eta|^{-2})$ on the bounded tube by the ray formulas. Implicit differentiation of $v$ at fixed $\coordzeta_U$ gives bounded derivatives of $\mu$ of all positive orders there, and each additional base derivative of the remainder gains a power of $|\eta|^{-1}$. Subtracting the quadratic jet leaves the stated Taylor bounds. Hence
		\[
		|\taugluingF_U|=O\bigl(\epsilon^{9/4}\bigr),\qquad
		|\nabla \taugluingF_U|=O\bigl(\epsilon^{3/2}\bigr),\qquad
		\bigl|dd^c\taugluingF_U\bigr|=O\bigl(\epsilon^{3/4}\bigr)
		\]
		on the transition region. Expanding \eqref{eq:omega-decomp-general} by the Leibniz rule gives
		\[
		\omega_{\mathrm{glu}}
		=\omega_{\mathrm{sm}}
		+\taucutbeta_0\,\chi_{\epsilon,\eta}\,dd^c\taugluingF_\eta
		+\sum_{\eta_*\in\mathS_\pm}
		\taucutbeta_{\eta_*}\,\chi_{\epsilon,\eta_*}\,dd^c\taugluingF_{\eta_*}
		+N,
		\]
		where $N$ collects the terms carrying a derivative of a cutoff or a partition weight. For each summand abbreviate its factors by $\beta,\chi,F$. The terms in $N$ coming from this summand are
		\[
		\begin{aligned}
			&\beta F\,dd^c\chi+\beta(d\chi\wedge d^cF+dF\wedge d^c\chi)
			+\chi F\,dd^c\beta\\ &\qquad+\chi(d\beta\wedge d^cF+dF\wedge d^c\beta)
			+F(d\beta\wedge d^c\chi+d\chi\wedge d^c\beta).
		\end{aligned}
		\]
		The cutoff derivatives are $O(\epsilon^{-3/4})$ and $O(\epsilon^{-3/2})$ by \eqref{eq:chi-theta-est}. The two groups on the first line are therefore $O(\epsilon^{9/4}\epsilon^{-3/2})$ and $O(\epsilon^{3/2}\epsilon^{-3/4})$, both $O(\epsilon^{3/4})$. The derivatives of the partition weights are uniformly bounded, so the groups on the second line are $O(\epsilon^{9/4})$ and $O(\epsilon^{3/2})$, and the last line is $O(\epsilon^{9/4}\epsilon^{-3/4})=O(\epsilon^{3/2})$. Equivalently, on the overlap the terms with a weight derivative combine through $\chi_{\epsilon,\eta}\taugluingF_\eta-\chi_{\epsilon,\eta_*}\taugluingF_{\eta_*}$ and its differential, of orders $O(\epsilon^{9/4})$ and $O(\epsilon^{3/2})$ by the same bounds. Together with the terms in which both derivatives fall on $\taugluingF_U$ this gives
		\[
		\omega_{\mathrm{glu}}=\omega_{\mathrm{sm}}+O\bigl(\epsilon^{3/4}\bigr)
		\]
		on the transition region.
		
		The error is measured in the covering coordinates $(\coordzeta_U,b)$, so we need uniform two-sided bounds on $\omega_{\mathrm{sm}}$ in the same frame, also on the tails. These follow from the decomposition $\varphi_U=\phi^\parallel(r_U)+\tfrac12\taudistancefun_U+\taugluingP_U+\taugluingQ_U$ of \eqref{eq:psi-perp-quadratic}. In the Hessian convention of Lemma~\ref{lem:glued-core-identity}, the retracted term has zero fibre and mixed blocks and base entry $W_U\ge c>0$. The quadratic part has fibre block $\tfrac12\operatorname{diag}(\taumetriccoe_{U,1},\taumetriccoe_{U,2})$, since $\taugluingP_U$ is pluriharmonic in the fibre directions. The mixed and base blocks of the quadratic part are $O(|\coordzeta_U|)$ and $O(|\coordzeta_U|^2)$ respectively by \eqref{eq:g-tail-limit} and \eqref{eq:c-c0-correct} on the tails and compactness elsewhere. The Hessian of the remainder is $O(|\coordzeta_U|)$. Hence $\omega_{\mathrm{sm}}$ is uniformly equivalent to the standard form throughout the transition region. The $O(\epsilon^{3/4})$ perturbation is absorbed for $\epsilon$ small. The correction vanishes on a neighbourhood of the outer boundary of the tube, so extension by $\omega_{\mathrm{sm}}$ gives the asserted smooth K\"ahler metric on the entire resolution.
	\end{proof}
	
	\subsection{Model geometry on the tail and fibrewise correction}\label{subsec:asymptotic-MA-general}
	
	In this final stage we correct the glued metric of Definition~\ref{def:glued-metric-general} along the end of $\Sigma$. For fixed $\epsilon$, the normal coefficients of the gluing tend to constants along the end. The difference of the two fibre volume forms in the limiting model is supported in the transition bands and has nonzero integral by Lemma~\ref{lem:model-flux}.
	We first construct a model geometry on the tail of $\mathcal N$ itself: a constant coefficient Gibbons--Hawking structure, whose twisting by the $S_3$-action is removed afterwards by a gauge transformation on the triple cover $\eta=\rootsv^{3}$, producing the split model of Proposition~\ref{prop:split-flat-model}. On the resolved model fibre we then solve the fibrewise Monge--Amp\`ere equation by the method of Hein \cite{hein2010gravitational}, whose results used below are collected in Subsection~\ref{subsec:hein-analysis}: the end of the fibre has quadratic volume growth, so the existence theorem requires an integrability condition, which the glued fibre metric fails by an explicit volume flux carried by the ALE blocks, and we restore it by shifting the background metric by the exact multiple of the logarithmic Green function of the end. The splitting makes the solution constant along the base, and transporting it back to the model side gives the genuine Calabi--Yau correction of the model glued metric proved in Proposition~\ref{prop:mod-final-metric}; we finally transplant it to the cone region of the resolution and verify in Proposition~\ref{prop:positivity-final-general} the positivity of the resulting metric together with the decay of its volume error.
	
	We first set up the model space. Let $\tauKsharp\ge1$ be a threshold to be chosen sufficiently large later, and let
	\[
	\taumodfibrespace:=\mathbb R^{2}_{\mu}\times\mathbb T^{2}_{\theta},
	\qquad
	\mathbb T^{2}_{\theta}=(\mathbb R/2\pi\mathbb Z)^{2},
	\]
	be the common smooth fibre. After enlarging $\tauKsharp$ if necessary, the annulus $\{|\eta|\ge\tauKsharp\}$ is contained in the chart $\topoU_C$ and contains no root of $\AffP$, so by the trivialisation of Proposition~\ref{prop:S3_fiber_action}, in the form recorded in Definition~\ref{def:S3_action_UC}, the restriction of $\mathcal N$ to it is the product
	\begin{equation}\label{eq:model-bundle-trivial}
		\taumodspace:=\mathcal N\big|_{\{|\eta|\ge\tauKsharp\}}
		\;\cong\;
		\taumodfibrespace\times\{|\eta|\ge\tauKsharp\}.
	\end{equation}
	All structures on this closed end are obtained by restriction from a slightly larger open end. Thus $\taumodspace$ carries the ambient complex structure $J$ and the ambient $S_3$-action, whose lifts $\tau,\sigma$ read in these coordinates
	\begin{equation}\label{eq:model-S3-tail}
		\begin{aligned}
			\tau(\eta,\mu,\lambda)
			&=
			\bigl(\eta,\mathcal A_\tau^{-T}\mu,\,
			\varphiS(\eta)\lambda_1^{-1}\lambda_2^{-1},\lambda_1\bigr),\\
			\sigma(\eta,\mu,\lambda)
			&=
			\bigl(-\eta,\mathcal A_\sigma^{-T}\mu,\,
			\psiS(\eta)\lambda_2,\psiS(\eta)\lambda_1\bigr),
		\end{aligned}
	\end{equation}
	where $\lambda_j=e^{\sqrt{-1}\theta_j}$ and $\varphiS,\psiS$ are the functions of Definition~\ref{def:S3_action_UC}; the scalar identities satisfied by $\varphiS$ and $\psiS$ give $\tau^{3}=\mathrm{id}$, $\sigma^{2}=\mathrm{id}$, and $\sigma\tau\sigma=\tau^{2}$. The fixed locus of $\tau$ is
	\begin{equation}\label{eq:model-fixed-locus}
		\Sigma
		=
		\bigl\{(\eta,0,\lambda):\ |\eta|\ge\tauKsharp,\ 
		\lambda_1=\lambda_2=\lambda,\ \lambda^{3}=\varphiS(\eta)\bigr\},
	\end{equation}
	the tail $\Sigma_\infty$ of Subsection~\ref{subsec:Sigma-geometry-general}.
	
	We now endow $\taumodspace$ with the model Gibbons--Hawking data. Take the constant coefficients
	\[
	V_{ij}=a_{ij},
	\qquad
	W=3\scaling^{2},
	\]
	with $A$ the invariant matrix of \eqref{eq:constant_A_general_k}, so that $\det A=3\scaling^{2}=W$ and the Calabi--Yau condition \eqref{eq:gh-cy} holds exactly. The curvature \eqref{eq:gh-curvature} of the constant data vanishes identically, $\curvatureF_j=0$; the Chern class obstruction of Theorem~\ref{thm:gh-ansatz} is then void on the annulus, whose $H^{2}$ vanishes, and the flat product connection
	\[
	\vartheta_{\tauflatxiabiao}=(\vartheta_{\tauflatxiabiao,1},\vartheta_{\tauflatxiabiao,2}),
	\qquad
	\vartheta_{\tauflatxiabiao,j}=d\theta_j,
	\]
	has the required curvature. It need not be $S_3$-covariant, since the laws \eqref{eq:model-S3-tail} give
	\[
	\tau^{*}\vartheta_{\tauflatxiabiao}
	=
	\mathcal A_\tau\,\vartheta_{\tauflatxiabiao}
	+\begin{pmatrix}d\arg\varphiS\\ 0\end{pmatrix},
	\qquad
	\sigma^{*}\vartheta_{\tauflatxiabiao}
	=
	\mathcal A_\sigma\,\vartheta_{\tauflatxiabiao}
	+\begin{pmatrix}d\arg\psiS\\ d\arg\psiS\end{pmatrix}.
	\]
	We promote it to an $S_3$-covariant connection by the averaging of \eqref{eq:connection_average}:
	\begin{equation}\label{eq:model-connection-average}
		\vartheta_{\taumodxiabiao}
		:=
		\frac{1}{|S_3|}\sum_{h\in S_3}\mathcal A_h^{-1}h^{*}\,\vartheta_{\tauflatxiabiao}.
	\end{equation}
	Thus $\vartheta_{\taumodxiabiao}$ is again a connection with the same curvature $\curvatureF=0$, and it satisfies
	\begin{equation}\label{eq:model-connection-covariance}
		h^{*}\vartheta_{\taumodxiabiao}
		=\mathcal{A}_{h}\,\vartheta_{\taumodxiabiao}
		\qquad (h\in S_{3}).
	\end{equation}
	In fact, by Definition~\ref{def:S3_action_UC}, the average \eqref{eq:model-connection-average} can be written explicitly as
	\begin{equation}\label{eq:model-connection-explicit}
		\vartheta_{\taumodxiabiao,j}
		=d\theta_{j}-\frac{1}{3}\,d\arg\varphiS,
		\qquad j=1,2.
	\end{equation}
	To see this, the right hand side is covariant by \eqref{eq:model-S3-tail} and $\varphiS(-\eta)=\psiS(\eta)^3\varphiS(\eta)$. Its difference from $\vartheta_{\tauflatxiabiao}$ has zero average in \eqref{eq:model-connection-average}, since $\tau$ fixes $\eta$ and $\mathrm{Id}+\mathcal A_\tau+\mathcal A_\tau^2=0$.
	
	By Theorem~\ref{thm:gh-ansatz}, the constant data together with the connection \eqref{eq:model-connection-explicit} produce,  a Gibbons--Hawking structure on $\taumodspace$: the closed forms
	\begin{equation}\label{eq:model-zeta}
		\zeta_{\taumodxiabiao,j}=a_{jk}\,d\mu_k+\sqrt{-1}\,\vartheta_{\taumodxiabiao,j},
		\qquad j=1,2,
	\end{equation}
	together with $d\eta$ define an integrable complex structure $J_{\taumodxiabiao}$, the holomorphic volume form is
	\begin{equation}\label{eq:model-GH-structure}
		\Omega_{\taumodxiabiao}=-\,\zeta_{\taumodxiabiao,1}\wedge\zeta_{\taumodxiabiao,2}\wedge d\eta,
	\end{equation}
	and the K\"ahler form and the metric are
	\begin{equation}\label{eq:model-GH-metric}
		\omega_{\taumodxiabiao}=
		d\mu_j\wedge\vartheta_{\taumodxiabiao,j}
		+\frac{\sqrt{-1}}2\,3\scaling^{2}\,d\eta\wedge d\bar\eta,
		\qquad
		g_{\taumodxiabiao}=
		(A^{-1})_{ij}\,\zeta_{\taumodxiabiao,i}\otimes\bar\zeta_{\taumodxiabiao,j}
		+3\scaling^{2}\,d\eta\otimes d\bar\eta .
	\end{equation}
	Since $\det A=3\scaling^{2}=W$ exactly, Theorem~\ref{thm:gh-ansatz} gives the exact Calabi--Yau identity
	\begin{equation}\label{eq:model-exact-CY}
		\omega_{\taumodxiabiao}^{3}
		=
		\frac34\,\sqrt{-1}\;\Omega_{\taumodxiabiao}\wedge\overline{\Omega}_{\taumodxiabiao},
	\end{equation}
	not merely its linearisation \eqref{eq:linearized_CY_general_k}.
	
	For the symmetry, the invariance $\mathcal A_hA\mathcal A_h^{T}=A$ of the constant matrix, the covariance \eqref{eq:model-connection-covariance}, and the fact that the planar part of the base action is $\mathcal A_h^{-T}$ give, exactly as in the proof of Proposition~\ref{prop:N_GH_structure},
	\[
	h^{*}\zeta_{\taumodxiabiao,j}=(\mathcal A_h)_{jb}\,\zeta_{\taumodxiabiao,b},
	\qquad
	h^{*}d\eta=\pm\,d\eta ,
	\]
	the sign being $+$ for $h\in\langle\tau\rangle$ and $-$ otherwise. Hence $S_3$ acts on $\taumodspace$ by $J_{\taumodxiabiao}$-biholomorphisms, and $\Omega_{\taumodxiabiao}$, $g_{\taumodxiabiao}$, $\omega_{\taumodxiabiao}$ are $S_3$-invariant: for $\Omega_{\taumodxiabiao}$ the sign $\det\mathcal A_\sigma=-1$ cancels against $\sigma^{*}d\eta=-d\eta$, and for $\omega_{\taumodxiabiao}$ the pairing of $\mathcal A_h^{-T}$ on $d\mu$ with $\mathcal A_h$ on $\vartheta_{\taumodxiabiao}$ is the identity.
	
	Thus $\taumodspace$ carries two $S_3$-invariant integrable complex structures: the ambient $J$, for which $\tau$ has the transverse $A_2$ quotient singularity along $\Sigma$ of Proposition~\ref{prop:hol-resol-id}, and the model $J_{\taumodxiabiao}$, for which the same transverse $A_2$ structure is furnished by the exact eigen-coordinates constructed below. The underlying smooth action and its fixed locus \eqref{eq:model-fixed-locus} are the same for both.
	
	In the chosen trivialisation the connection differs from the flat one by the common closed form $-\tfrac13d\arg\varphiS$. Its period is $-2\pi\mathK/3$ on a positive base loop. When $3\mid\mathK$, a single-valued cube root gives a circle-valued gauge removing this term, even when its period as a real form is nonzero.
	
	Whether or not $3$ divides $\mathk$, we work on the triple cover
	\begin{equation}\label{eq:triple-cover}
		\pi_{\rootsv}\colon
		\widetilde{\taumodspace}
		:=
		\taumodfibrespace\times\bigl\{|\rootsv|\ge\tauKsharp^{1/3}\bigr\}
		\longrightarrow
		\taumodspace,
		\qquad
		(\mu,\theta,\rootsv)\longmapsto\bigl(\mu,\theta,\rootsv^{3}\bigr),
	\end{equation}
	where $\eta=\rootsv^3$. By Definition~\ref{def:S3_action_UC}{\rm(iii)} the pullback phase has winding number $3\mathK$ and therefore a single-valued cube root $\tautripleroot$ of winding number $\mathK$. On this annulus one may take $\tautripleroot=(\rootsv/|\rootsv|)^\mathK$, which gives
	\begin{equation}\label{eq:ell-monodromy}
		\tautripleroot(\varpi\,\rootsv)=\varpi^{\mathK}\tautripleroot(\rootsv).
	\end{equation}
	In the same way, the ratio $\tautripleroot(-\rootsv)/\bigl(\psiS(\rootsv^3)\tautripleroot(\rootsv)\bigr)$ is a constant cube root of unity, its cube being $1$ by the identity $\varphiS(-\eta)=\varphiS(\eta)\psiS(\eta)^{3}$ of Definition~\ref{def:S3_action_UC}. Applying the involution $\rootsv\mapsto-\rootsv$ twice and using $\psiS(-\eta)\psiS(\eta)=1$ shows that its square is also one. Hence
	\begin{equation}\label{eq:ell-involution}
		\tautripleroot(-\rootsv)=\psiS(\rootsv^3)\,\tautripleroot(\rootsv).
	\end{equation}
	The two cases differ only in the monodromy: since $\mathK\equiv\mathk\pmod3$, when $3\mid\mathk$ the root $\tautripleroot$ is invariant under the deck transformation $\rootsv\mapsto\varpi\rootsv$ and descends to a single-valued cube root $\varphiS(\eta)^{1/3}$ on $\{|\eta|>\tauKsharp\}$, the fixed locus \eqref{eq:model-fixed-locus} consists of three components, the model counterpart of the three tail components in \eqref{eq:componentwhen3d0}, and the whole construction below descends to $\taumodspace$; when $3\nmid\mathk$ the cover is essential and \eqref{eq:model-fixed-locus} is a connected $3:1$ covering of the annulus.
	
	To give the local sections of \eqref{eq:model-fixed-locus} explicitly, recall from Definition~\ref{def:G-Delta} the diagonal group
	\[
	\decktau=\{h\in\mathbb T^{2}:\ \mathcal A_\tau h=h\}=\bigl\{\mathrm{id},\,(\varpi,\varpi),\,(\varpi^{2},\varpi^{2})\bigr\},
	\]
	which acts on the fibre by diagonal translation, leaving the base point unchanged, both on $\taumodspace$ and on its cover $\widetilde{\taumodspace}$, and permutes the three fixed points of each fibre transitively; it is not the deck group of the cover, which acts on the base $\rootsv$ alone. Once the cube root $\tautripleroot$ is fixed, the three fixed points over $\rootsv$ are single-valued functions of $\rootsv$ alone, independent of any chart,
	\begin{equation}\label{eq:model-fixed-branches-local}
		\lambda_{\taumodxiabiao,m}(\rootsv)
		:=
		\varpi^{m}\tautripleroot(\rootsv),
		\qquad
		\theta_{\taumodxiabiao,m}(\rootsv):=\arg\lambda_{\taumodxiabiao,m}(\rootsv),
		\qquad
		m\in\mathbb Z/3\mathbb Z,
	\end{equation}
	and the preimage of the trace \eqref{eq:model-fixed-locus} in $\widetilde{\taumodspace}$ is the disjoint union of the three sections
	\begin{equation}\label{eq:mod-lifted-sections}
		S_{\taumodxiabiao,m}
		:=
		\bigl\{(\mu,\theta,\rootsv):\ \mu=0,\ \theta_1=\theta_2=\theta_{\taumodxiabiao,m}(\rootsv)\bigr\},
		\qquad
		m\in\mathbb Z/3\mathbb Z.
	\end{equation}
	The chart index enters only when a base point $\eta$ is lifted to the cover: over the slit chart $\mathcV_j$ of \eqref{eq:tail-sectors-codomain} the cover is trivialised by the branch $\rootsv_j$, the three local sections of the trace over $\mathcV_j$ are $\eta\mapsto\bigl(0,\lambda_{\taumodxiabiao,m}(\rootsv_j(\eta)),\lambda_{\taumodxiabiao,m}(\rootsv_j(\eta))\bigr)$. For the $\sigma$-paired charts $\mathcV_j$ and $\mathcV_{j+2}$ one has $\rootsv_{j+2}(-\eta)=-\rootsv_j(\eta)$, so \eqref{eq:ell-involution} gives
	\begin{equation}\label{eq:lambda-centre-sigma}
		\lambda_{\taumodxiabiao,m}\bigl(\rootsv_{j+2}(-\eta)\bigr)
		=
		\psiS(\eta)\,\lambda_{\taumodxiabiao,m}\bigl(\rootsv_j(\eta)\bigr):
	\end{equation}
	the involution $\sigma$ sends the centre labelled $m$ over $\eta$ to the centre with the same label over $-\eta$. A positive $\eta$-loop lifts to the deck transformation $\rootsv\mapsto\varpi\rootsv$ of the cover, which moves the base alone, and by \eqref{eq:ell-monodromy} the labels are permuted by
	\begin{equation}\label{eq:centre-sheet}
		\lambda_{\taumodxiabiao,m}(\varpi\rootsv)=\lambda_{\taumodxiabiao,m+\mathK}(\rootsv),
		\qquad
		m\longmapsto m+\mathK\equiv m+\mathk\pmod3;
	\end{equation}
	thus continuation acts on the three centres by the $\mathK$-th power of the diagonal generator of $\decktau$. It generates $\decktau$ when $3\nmid\mathk$ and is trivial otherwise. The deck transformation itself keeps the fibre point fixed, so on the lifted sections it acts by the inverse permutation $m\mapsto m-\mathK$.

	\begin{definition}[The gauge transformation]\label{def:gauge-transformation}
		With the cube root $\tautripleroot$ fixed above, define the fibrewise translation
		\begin{equation}\label{eq:gauge-transformation}
			\taugauge\colon\widetilde{\taumodspace}\longrightarrow\widetilde{\taumodspace},
			\qquad
			\bigl(\mu,\theta_1,\theta_2,\rootsv\bigr)
			\longmapsto
			\bigl(\mu,\ \theta_1-\arg\tautripleroot(\rootsv),\ \theta_2-\arg\tautripleroot(\rootsv),\ \rootsv\bigr).
		\end{equation}
	\end{definition}
	
	The angle of $\tautripleroot$ is defined modulo $2\pi$ on the cover. A full loop in the $\rootsv$-annulus changes a real lift by $2\pi\mathK$. A single positive loop in the $\eta$-annulus joins $\rootsv$ to $\varpi\rootsv$ and changes that lift by $2\pi\mathK/3$ modulo $2\pi$. Since $3d\arg\tautripleroot=d\arg\varphiS$ on the cover,
	\[
	\taugauge^{*}\vartheta_{\tauflatxiabiao}=\vartheta_{\taumodxiabiao},
	\qquad
	\taugauge^{*}\rootsv=\rootsv .
	\]
	Set
	\begin{equation}\label{eq:flat-coframe}
		\zeta_{\tauflatxiabiao,j}:=a_{jk}\,d\mu_k+\sqrt{-1}\,d\theta_j
		\qquad(j=1,2),
	\end{equation}
	the flat counterpart of \eqref{eq:model-zeta}, so that $\taugauge^{*}\zeta_{\tauflatxiabiao,j}=\zeta_{\taumodxiabiao,j}$; note that the $\zeta_{\tauflatxiabiao,j}$ are $1$-forms on the fibre $\taumodfibrespace$ alone, while $d\rootsv$ is a form on the base annulus alone.
	
	\begin{definition}\label{def:flat-structures}
		Let $J_{\tauflatxiabiao}$ be the complex structure on $\widetilde{\taumodspace}$ with $(1,0)$-coframe $\zeta_{\tauflatxiabiao,1},\zeta_{\tauflatxiabiao,2},d\rootsv$: it is the product of the constant fibre complex structure $J_{\taumodfibrespace}$ of $\taumodfibrespace$, defined by the coframe \eqref{eq:flat-coframe}, with the standard complex structure of the $\rootsv$-annulus. Define
		\[
		\Omega_{\tauflatxiabiao}:=(\taugauge^{-1})^{*}\Omega_{\taumodxiabiao},
		\qquad
		\omega_{\tauflatxiabiao}:=(\taugauge^{-1})^{*}\omega_{\taumodxiabiao},
		\qquad
		g_{\tauflatxiabiao}:=(\taugauge^{-1})^{*}g_{\taumodxiabiao} .
		\]
	\end{definition}
	
	Since $\taugauge$ pulls the coframe $(\zeta_{\tauflatxiabiao,1},\zeta_{\tauflatxiabiao,2},d\rootsv)$ back to $(\zeta_{\taumodxiabiao,1},\zeta_{\taumodxiabiao,2},d\rootsv)$, it is a biholomorphism $(\widetilde{\taumodspace},J_{\taumodxiabiao})\to(\widetilde{\taumodspace},J_{\tauflatxiabiao})$, and the flat structures are read off \eqref{eq:model-GH-structure} and \eqref{eq:model-GH-metric} directly:
	\begin{equation}\label{eq:flat-splitting}
		\omega_{\tauflatxiabiao}=\omega_{\taumodfibrespace}+\omega_{\mathrm{ba}},
		\qquad
		\Omega_{\tauflatxiabiao}=\Omega_{\taumodfibrespace}\wedge d\eta,
		\qquad
		g_{\tauflatxiabiao}=g_{\taumodfibrespace}+g_{\mathrm{ba}},
	\end{equation}
	where
	\[
	\omega_{\taumodfibrespace}=d\mu_j\wedge d\theta_j,
	\qquad
	\Omega_{\taumodfibrespace}=-\,\zeta_{\tauflatxiabiao,1}\wedge\zeta_{\tauflatxiabiao,2},
	\qquad
	g_{\taumodfibrespace}=(A^{-1})_{ij}\,\zeta_{\tauflatxiabiao,i}\otimes\bar\zeta_{\tauflatxiabiao,j}
	\]
	are forms and a metric on the fibre $\taumodfibrespace$ alone, and
	\[
	\omega_{\mathrm{ba}}=\frac{\sqrt{-1}}2\,3\scaling^{2}\,d\eta\wedge d\bar\eta,
	\qquad
	g_{\mathrm{ba}}=3\scaling^{2}\,d\eta\otimes d\bar\eta,
	\qquad
	d\eta=3\rootsv^{2}d\rootsv,
	\]
	are their counterparts on the base. The exact Calabi--Yau identity \eqref{eq:model-exact-CY} is preserved by the transport. The model and flat coframes have identical restrictions to each fibre. The change of angular coordinates removes the base component from the first two forms.
	
	The gauge transformation removes the twists in \eqref{eq:model-S3-tail}. The conjugated action on the flat side is the untwisted linear action
	\begin{equation}\label{eq:untwisted-S3}
		\begin{aligned}
			\taugauge\circ\tau\circ\taugauge^{-1}&\colon
			(\mu,\theta,\rootsv)\longmapsto
			\bigl(\mathcal A_\tau^{-T}\mu,\ \mathcal A_\tau\,\theta,\ \rootsv\bigr),\\
			\taugauge\circ\sigma\circ\taugauge^{-1}&\colon
			(\mu,\theta,\rootsv)\longmapsto
			\bigl(\mathcal A_\sigma^{-T}\mu,\ \mathcal A_\sigma\,\theta,\ -\rootsv\bigr):
		\end{aligned}
	\end{equation}
	for $\tau$ this uses $3\arg\tautripleroot=\arg\varphiS$ modulo $2\pi$, and for $\sigma$ it uses \eqref{eq:ell-involution} together with $\mathcal A_\sigma(1,1)=(1,1)$. The flat structure \eqref{eq:flat-splitting} is invariant under this untwisted action, the invariance of the fibre part following from $\mathcal A_hA\mathcal A_h^{T}=A$ as before. The fixed points are now constant: the branch \eqref{eq:model-fixed-branches-local} has angular part $\theta_{\taumodxiabiao,m}(\rootsv)=\arg\tautripleroot+\frac{2\pi m}{3}$, and $\taugauge$ subtracts $\arg\tautripleroot$, so the fixed locus of the untwisted $\tau$ is the union of three constant sections
	\begin{equation}\label{eq:flat-fixed-sections}
		S_{\tauflatxiabiao,m}:=\bigl\{\mu=0,\ \theta=\theta_{\tauflatxiabiao,m}\bigr\},
		\qquad
		\theta_{\tauflatxiabiao,m}:=\tfrac{2\pi m}{3}(1,1),
		\qquad
		m\in\mathbb Z/3\mathbb Z,
	\end{equation}
	of the $\rootsv$-annulus. The monodromy of the cover is thereby converted into a permutation of these constant sections. To see this, apply $\taugauge^{-1}$, the deck transformation, and $\taugauge$ in turn:
	\[
	(\mu,\theta,\rootsv)
	\longmapsto
	\bigl(\mu,\,\theta+\arg\tautripleroot(\rootsv)\,(1,1),\,\rootsv\bigr)
	\longmapsto
	\bigl(\mu,\,\theta+\arg\tautripleroot(\rootsv)\,(1,1),\,\varpi\rootsv\bigr)
	\longmapsto
	\bigl(\mu,\,\theta-\tfrac{2\pi\mathK}{3}(1,1),\,\varpi\rootsv\bigr),
	\]
	the last step using $\arg\tautripleroot(\varpi\rootsv)=\arg\tautripleroot(\rootsv)+\frac{2\pi\mathK}{3}$ from \eqref{eq:ell-monodromy}. Hence
	\[
	\taugauge\circ\bigl(\rootsv\mapsto\varpi\rootsv\bigr)\circ\taugauge^{-1}
	\colon
	(\mu,\theta,\rootsv)
	\longmapsto
	\bigl(\mu,\,\theta-\tfrac{2\pi\mathK}{3}(1,1),\,\varpi\rootsv\bigr),
	\]
	the base rotation composed with the diagonal translation $R_{(\varpi^{-\mathK},\varpi^{-\mathK})}$, an isometry of the flat structure. On the constant sections this reads
	\[
	S_{\tauflatxiabiao,m}\longmapsto S_{\tauflatxiabiao,m-\mathK},
	\]
	the inverse of the branch permutation $m\mapsto m+\mathK$ displayed above: each section $S_{\tauflatxiabiao,m}$ is constant along the base, so the fixed locus no longer winds, but the deck group still permutes the three sections through $\decktau$, and this permutation is precisely what remains of the monodromy on the flat side. The quotient of the union $\bigcup_mS_{\tauflatxiabiao,m}$ by the deck group is the fixed locus $\Sigma$ on $\taumodspace$, connected when $3\nmid\mathk$; when $3\mid\mathk$ the translation is trivial, each $S_{\tauflatxiabiao,m}$ is deck-invariant, the deck group acts by the base rotation alone, and $\taugauge$ together with all the flat structures descends to $\taumodspace$. In this way the symmetry of the model is retained on $\widetilde{\taumodspace}$ through the deck group, at the price that the $S_3$-action visible on the flat side is the untwisted conjugate \eqref{eq:untwisted-S3} rather than the original action \eqref{eq:model-S3-tail}.
	
	We next construct the model counterpart of the log eigenfunctions of Lemma~\ref{lem:eigen-function-tail}. Since the forms \eqref{eq:model-zeta} are already closed, no $d\eta$-correction is needed: the eigen-combinations of Lemma~\ref{lem:eigen-function-tail}, rescaled by constants for convenience,
	\begin{equation}\label{eq:xi-mod}
		\xi_{\taumodxiabiao,1}
		:=
		(\varpi-1)\,\zeta_{\taumodxiabiao,1}+(\varpi^{2}-1)\,\zeta_{\taumodxiabiao,2},
		\qquad
		\xi_{\taumodxiabiao,2}
		:=
		(\varpi^{2}-1)\,\zeta_{\taumodxiabiao,1}+(\varpi-1)\,\zeta_{\taumodxiabiao,2},
	\end{equation}
	are closed $(1,0)$-forms for $J_{\taumodxiabiao}$, conormal to $\Sigma$, with the eigenlaws
	\begin{equation}\label{eq:xi-mod-laws}
		\tau^{*}\xi_{\taumodxiabiao,1}=\varpi\,\xi_{\taumodxiabiao,1},
		\qquad
		\tau^{*}\xi_{\taumodxiabiao,2}=\varpi^{2}\,\xi_{\taumodxiabiao,2},
		\qquad
		\sigma^{*}\xi_{\taumodxiabiao,1}=\xi_{\taumodxiabiao,2},
		\qquad
		\sigma^{*}\xi_{\taumodxiabiao,2}=\xi_{\taumodxiabiao,1},
	\end{equation}
	and the wedge identity
	\begin{equation}\label{eq:xi-mod-wedge}
		\xi_{\taumodxiabiao,1}\wedge\xi_{\taumodxiabiao,2}\wedge d\eta
		=
		3(\varpi-\varpi^{2})\,\Omega_{\taumodxiabiao},
	\end{equation}
	by the same computation as \eqref{eq:xi-wedge}. Substituting \eqref{eq:model-zeta} and \eqref{eq:model-connection-explicit} gives the exact expansions
	\begin{equation}\label{eq:e1-exact-model}
		\begin{aligned}
			\xi_{\taumodxiabiao,1}&=3\scaling\varpi\,d\mu_1+3\scaling\varpi^2\,d\mu_2
			+\sqrt{-1}\,\bigl[(\varpi-1)\,d\theta_1+(\varpi^2-1)\,d\theta_2\bigr]+\sqrt{-1}\,d\arg\varphiS,\\
			\xi_{\taumodxiabiao,2}&=3\scaling\varpi^2\,d\mu_1+3\scaling\varpi\,d\mu_2
			+\sqrt{-1}\,\bigl[(\varpi^2-1)\,d\theta_1+(\varpi-1)\,d\theta_2\bigr]+\sqrt{-1}\,d\arg\varphiS,
		\end{aligned}
	\end{equation}
	the exact counterpart of the asymptotic \eqref{eq:e1-asymptotic-model}: on the constant model the error is the single $\mathbb T^{2}$-invariant closed form $\sqrt{-1}\,d\arg\varphiS=O(|\eta|^{-1})$, and it is precisely the term removed by the gauge transformation.
	
	The forms vanish on the tangent bundle of the trace since there $d\theta_1=d\theta_2=\tfrac13d\arg\varphiS$. Take disjoint invariant fibre balls of sufficiently small radius in the metric used in Lemma~\ref{lem:eigen-function-tail}. The radial contraction shows that both periods vanish on every loop of the tube. Integration from the trace gives holomorphic functions for $J_{\taumodxiabiao}$ with
	\[
	d\coordzeta_{\taumodxiabiao,k}=\xi_{\taumodxiabiao,k},
	\qquad
	\coordzeta_{\taumodxiabiao,k}\big|_{\Sigma}=0,
	\]
	unique with this normalisation and inheriting the eigenlaws \eqref{eq:S3-log-cylinder-laws} by the argument of Lemma~\ref{lem:eigen-function-tail}\,{\rm(ii)}.
	
	Their explicit expressions are functions on the cover. On the fibre over $\rootsv$ the section $S_{\taumodxiabiao,m}$ of \eqref{eq:mod-lifted-sections} meets the fixed locus of $\tau$ in the single point $\lambda_1=\lambda_2=\lambda_{\taumodxiabiao,m}(\rootsv)$; integrating the exact expansion \eqref{eq:e1-exact-model} along the fibre slice from this fixed point, the $d\arg\varphiS$ term integrating to zero along the slice, gives the affine functions
	\begin{equation}\label{eq:gamma-mod-slice}
		\begin{aligned}
			\widetilde\coordzeta_{\taumodxiabiao,1}&=3\scaling\varpi\,\mu_1+3\scaling\varpi^2\,\mu_2
			+\sqrt{-1}\,\bigl[(\varpi-1)\,\bigl(\theta_1-\theta_{\taumodxiabiao,m}(\rootsv)\bigr)+(\varpi^2-1)\,\bigl(\theta_2-\theta_{\taumodxiabiao,m}(\rootsv)\bigr)\bigr],\\
			\widetilde\coordzeta_{\taumodxiabiao,2}&=3\scaling\varpi^2\,\mu_1+3\scaling\varpi\,\mu_2
			+\sqrt{-1}\,\bigl[(\varpi^2-1)\,\bigl(\theta_1-\theta_{\taumodxiabiao,m}(\rootsv)\bigr)+(\varpi-1)\,\bigl(\theta_2-\theta_{\taumodxiabiao,m}(\rootsv)\bigr)\bigr],
		\end{aligned}
	\end{equation}
	of the fibre variables on the tube of $S_{\taumodxiabiao,m}$. Each centred angle denotes the unique small real lift of the difference modulo $2\pi$. Thus no choice of a global real argument of the centre is required.
	
	These functions are the natural lifts of $\coordzeta_{\taumodxiabiao,k}$: the point is that they take equal values at the lifts of the same point of $\taumodspace$. Indeed, the deck transformations of the cover move the base $\rootsv$ alone and leave the fibre unchanged, so over the chart $\mathcV_j$ the three lifts of the fixed point $\bigl(\eta,0,\lambda_{\taumodxiabiao,0}(\rootsv_j(\eta)),\lambda_{\taumodxiabiao,0}(\rootsv_j(\eta))\bigr)\in\Sigma$ are
	\begin{equation}\label{eq:fixed-point-lifts}
		\Bigl(0,\ \varpi^{-m\mathK}\tautripleroot\bigl(\varpi^{m}\rootsv_j(\eta)\bigr),\ \varpi^{m}\rootsv_j(\eta)\Bigr),
		\qquad
		m=0,1,2,
	\end{equation}
	and the fibre coordinate is the same for all three lifts, since $\varpi^{-m\mathK}\tautripleroot\bigl(\varpi^{m}\rootsv_j(\eta)\bigr)=\tautripleroot\bigl(\rootsv_j(\eta)\bigr)$ by \eqref{eq:ell-monodromy}; in other words the $m$-th lift lies on the section $S_{\taumodxiabiao,-m\mathK}$, whose centre over $\varpi^{m}\rootsv_j(\eta)$ is precisely this value. The functions \eqref{eq:gamma-mod-slice}, defined fibrewise by integration from the lifted trace, therefore take equal values over the same point of $\taumodspace$ and descend to the tube of the trace, and the descended functions satisfy the defining properties of $\coordzeta_{\taumodxiabiao,k}$, with which they coincide by uniqueness. When $3\mid\mathk$ the root $\tautripleroot$ descends and the whole discussion takes place on $\taumodspace$ directly.
	
	The affine slice map is invertible in the centred real variables. Restrict to the preimage of a fixed small ball in the eigen-coordinates to obtain a product on each sector or component. These restrictions have the retractions and symmetries of Proposition~\ref{prop:hol-frame-ALE-general}. Near each fixed point the quotient germ is $\mathbb C^2/\tfrac13(1,2)$. Resolving the three germs in each fibre gives a smooth family
	\[
	\widehat{\taumodspace}\longrightarrow\{|\eta|\ge\tauKsharp\},
	\]
	with the chart identifying the exceptional germ with the standard $X_{A_2}$-germ of Proposition~\ref{prop:hol-resol-id}, with constants independent of $\eta$.
	
	We now write $\omega_{\taumodxiabiao}$ in the potential form of Proposition~\ref{prop:normal-form-general}, it admit the global potential
	\[
	\Phi=\frac12\,a_{ij}\mu_i\mu_j-\frac{3\scaling^{2}}4\,|\eta|^{2}
	\]
	of \eqref{eq:gh-potential}, whose Legendre dual \eqref{eq:GH-legendre1} splits as
	\begin{equation}\label{eq:model-Legendre-potential}
		\phi_{\taumodxiabiao}=\phi^{\mathrm{fib}}_{\taumodxiabiao}+\phi^{\parallel}_{\taumodxiabiao},
		\qquad
		\phi^{\mathrm{fib}}_{\taumodxiabiao}:=\frac12\,a_{kl}\mu_k\mu_l,
		\qquad
		\phi^{\parallel}_{\taumodxiabiao}:=\frac{3\scaling^{2}}4\,|\eta|^{2},
	\end{equation}
	and $dd^c\phi_{\taumodxiabiao}=\omega_{\taumodxiabiao}$ by Lemma~\ref{lem:gh-legendre} applied to the model data. The fibre part $\phi^{\mathrm{fib}}_{\taumodxiabiao}$ is independent of $\theta$, hence $\mathbb T^{2}$-invariant; it is also $S_3$-invariant, its coefficient $A$ being preserved by the linear parts of \eqref{eq:model-S3-tail}, while $\phi^{\parallel}_{\taumodxiabiao}$ is a function of the base alone, with $dd^c\phi^{\parallel}_{\taumodxiabiao}=\frac{\sqrt{-1}}2\,3\scaling^{2}d\eta\wedge d\bar\eta$ the base term of \eqref{eq:model-GH-metric}; it is the model counterpart of the base potential of Lemma~\ref{lem:base-potential-general}. The matrix computation of the proof of Proposition~\ref{prop:normal-form-general}, applied to the constant coefficients, expresses the fibre part in the eigen-coordinates \eqref{eq:gamma-mod-slice}:
	\begin{equation}\label{eq:phi-flat-model}
		\phi^{\mathrm{fib}}_{\taumodxiabiao}
		=
		\frac{1}{36\scaling}\,\bigl(|\coordzeta_{\taumodxiabiao,1}|^{2}+|\coordzeta_{\taumodxiabiao,2}|^{2}\bigr)
		+\frac{1}{18\scaling}\,\operatorname{Re}\bigl(\coordzeta_{\taumodxiabiao,1}\coordzeta_{\taumodxiabiao,2}\bigr).
	\end{equation}
	
	Hence on each tail chart the model potential has the exact decomposition
	\begin{equation}\label{eq:psi-mod-quadratic}
		\varphi_{\taumodxiabiao,U}
		=
		\phi^{\parallel}_{\taumodxiabiao}\circ\mathfrak r_U
		+\tfrac12\,\taudistancefun_{\taumodxiabiao,U}
		+\taugluingP_{\taumodxiabiao,U},
	\end{equation}
	with the constant quadratic terms
	\begin{equation}\label{eq:mod-quadratic-terms}
		\taudistancefun_{\taumodxiabiao,U}
		=
		\frac{1}{18\scaling}\,\bigl(|\coordzeta_{\taumodxiabiao,U,1}|^{2}+|\coordzeta_{\taumodxiabiao,U,2}|^{2}\bigr),
		\qquad
		\taugluingP_{\taumodxiabiao,U}
		=
		\frac{1}{18\scaling}\,\operatorname{Re}\bigl(\coordzeta_{\taumodxiabiao,U,1}\coordzeta_{\taumodxiabiao,U,2}\bigr),
	\end{equation}
	where the constant $1/(18\scaling)$ agrees with \eqref{eq:g-tail-limit}. Here we have kept the constant pluriharmonic term in both $\varphi_{\taumodxiabiao,U}$ and $\taugluingP_{\taumodxiabiao,U}$. Subtracting it from both would give the normalisation of Proposition~\ref{prop:normal-form-general} and would leave the correction unchanged. The remainder vanishes.
	
	The gluing of Subsection~\ref{subsec:ALE-gluing-general} now carries over to the model with all coefficients constant. With the unit normal coordinates and the model coordinates
	\begin{equation}\label{eq:unit-normal-coords-mod}
		\coordnormalzeta_{\taumodxiabiao,U,j}
		:=
		\frac{1}{\sqrt{18\scaling}}\,\coordzeta_{\taumodxiabiao,U,j},
		\qquad
		\taucoordz_{\taumodxiabiao,U}
		:=
		\frac{\coordnormalzeta_{\taumodxiabiao,U}}{\epsilon},
	\end{equation}
	define the metric-matched ALE potential $\Phi^{\mathrm{mat,\taumodxiabiao}}_{\epsilon,U}:=\epsilon^{2}\aleapotential(\taucoordz_{\taumodxiabiao,U})$ as in Definition~\ref{def:regionwise-ALE-potential} and set, in the notation of \eqref{eq:K-U},
	\begin{equation}\label{eq:K-mod}
		\taugluingF_{\taumodxiabiao,U}
		:=
		\Phi^{\mathrm{mat,\taumodxiabiao}}_{\epsilon,U}
		-\varphi_{\taumodxiabiao,U}
		+\phi^{\parallel}_{\taumodxiabiao}\circ\mathfrak r_U
		+\taugluingP_{\taumodxiabiao,U}
		=
		\Phi^{\mathrm{mat,\taumodxiabiao}}_{\epsilon,U}
		-\tfrac12\,\taudistancefun_{\taumodxiabiao,U},
	\end{equation}
	the remainder $\taugluingQ_{\taumodxiabiao,U}$ being absent on the model. With the cutoff $\chi_{\taumodxiabiao,\epsilon,U}:=\chi(\taudistancefun_{\taumodxiabiao,U}/\tauscalingdelta)$ of \eqref{eq:chi-theta-def}, define on the resolved model tube
	\begin{equation}\label{eq:omega-mod-glued}
		\omega_{\taumodgluexiabiao}
		:=
		\omega_{\taumodxiabiao}
		+
		dd^{c}\bigl(\chi_{\taumodxiabiao,\epsilon}\,\taugluingF_{\taumodxiabiao}\bigr).
	\end{equation}
	No partition of unity is needed here: on the tail $\{|\eta|\ge\tauKsharp\}$ the partition of \eqref{eq:omega-decomp-general} reduces to $\taucutbeta_0\equiv1$ and $\taucutbeta_{\eta_*}\equiv0$, and by the $\eta$-compatibility of the model data the chartwise functions $\chi_{\taumodxiabiao,\epsilon,U}\taugluingF_{\taumodxiabiao,U}$ agree on every chart overlap, defining the single global function $\chi_{\taumodxiabiao,\epsilon}\taugluingF_{\taumodxiabiao}$ on the tail tube, so the overlap comparison of Proposition~\ref{prop:ALE-adapt-estimates} is not needed. The resolution-smoothness, the core identity, and the positivity of \eqref{eq:omega-mod-glued} for all $0<\epsilon\le\epsilon_0$ then follow by the arguments of Lemma~\ref{lem:glued-core-identity} and Proposition~\ref{prop:glued-positivity-general}, applied with the constant normal coefficients and with $\taugluingQ_{\taumodxiabiao,U}=0$. The form $\omega_{\taumodgluexiabiao}$ is $S_3$-invariant and defines a smooth K\"ahler metric on the crepant resolution of the model tube quotient.
	
	Finally we transport the whole construction to the flat side. Apply the gauge transformation of Definition~\ref{def:gauge-transformation} on the cover $\widetilde{\taumodspace}$, where the explicit expressions \eqref{eq:gamma-mod-slice} of the eigen-coordinates live. The transformed eigen-coordinates
	\begin{equation}\label{eq:gamma-flat}
		\coordzeta_{\tauflatxiabiao,k}:=\widetilde\coordzeta_{\taumodxiabiao,k}\circ\taugauge^{-1}
		\qquad(k=1,2)
	\end{equation}
	satisfy $d\coordzeta_{\tauflatxiabiao,k}=\xi_{\tauflatxiabiao,k}$ with
	\begin{equation}\label{eq:xi-flat}
		\begin{aligned}
			\xi_{\tauflatxiabiao,1}&=3\scaling\varpi\,d\mu_1+3\scaling\varpi^2\,d\mu_2
			+\sqrt{-1}\,\bigl[(\varpi-1)\,d\theta_1+(\varpi^2-1)\,d\theta_2\bigr],\\
			\xi_{\tauflatxiabiao,2}&=3\scaling\varpi^2\,d\mu_1+3\scaling\varpi\,d\mu_2
			+\sqrt{-1}\,\bigl[(\varpi^2-1)\,d\theta_1+(\varpi-1)\,d\theta_2\bigr],
		\end{aligned}
	\end{equation}
	which involve only fibre differentials. The centred angles are taken in small lifts about each fixed point, so $\coordzeta_{\tauflatxiabiao,k}$ are holomorphic coordinates on the corresponding fibre neighbourhoods. Their differentials have nonzero periods on the full torus. The gauge identifies the resolved family with $\widehat{\taumodfibrespace}\times\{|\rootsv|\ge\tauKsharp^{1/3}\}$.
	
	The potential \eqref{eq:model-Legendre-potential} is independent of the angles, so $\taugauge$ leaves its expression unchanged. The correction in \eqref{eq:omega-mod-glued} depends on the centred angles. By \eqref{eq:gamma-flat}, transport replaces the model eigen-coordinates by the flat ones. Thus on the flat side we obtain
	\begin{equation}\label{eq:flat-potentials}
		\phi=\phi^{\parallel}_{\taumodxiabiao}+\phi^{\mathrm{fib}}_{\taumodxiabiao},
		\qquad
		\chi_{\tauflatxiabiao,\epsilon}\,\taugluingF_{\tauflatxiabiao}
		=
		\chi\bigl(\taudistancefun_{\tauflatxiabiao}/\tauscalingdelta\bigr)\,\Bigl(\epsilon^{2}\aleapotential(z_{\tauflatxiabiao})-\tfrac12\,\taudistancefun_{\tauflatxiabiao}\Bigr),
	\end{equation}
	with
	\[
	\taudistancefun_{\tauflatxiabiao}=\frac{1}{18\scaling}\sum_k|\coordzeta_{\tauflatxiabiao,k}|^{2},
	\qquad
	\taugluingP_{\tauflatxiabiao}=\frac{1}{18\scaling}\,\operatorname{Re}\bigl(\coordzeta_{\tauflatxiabiao,1}\coordzeta_{\tauflatxiabiao,2}\bigr),
	\qquad
	z_{\tauflatxiabiao}=\frac{\coordzeta_{\tauflatxiabiao}}{\epsilon\sqrt{18\scaling}},
	\]
	a sum of a base function and fibre functions of $\coordzeta_{\tauflatxiabiao}$. We summarise the outcome:
	
	\begin{proposition}[The split model on the cover]\label{prop:split-flat-model}
		After enlarging $\tauKsharp$ if necessary, the gauge transformation $\taugauge$ of Definition~\ref{def:gauge-transformation} identifies the model geometry of this subsection with the following product flat geometry on the triple cover $\widetilde{\taumodspace}$ of \eqref{eq:triple-cover}; when $3\mid\mathk$, all of it descends to $\taumodspace$ itself.
		\begin{enumerate}
			\item[\rm(i)] \emph{The $S_3$-action and its fixed points.} On the flat side the $S_3$-action is the untwisted linear action \eqref{eq:untwisted-S3}. The fixed locus of $\tau$ is the union of the three constant sections $S_{\tauflatxiabiao,m}$ of \eqref{eq:flat-fixed-sections}; the deck transformation $\rootsv\mapsto\varpi\rootsv$ permutes them by $m\mapsto m-\mathK$ through $\decktau$, trivially exactly when $3\mid\mathk$, and the fixed locus $\Sigma$ on $\taumodspace$ is the quotient of this union by the deck group. This action preserves the structures of {\rm(ii)}--{\rm(v)} below.
			\item[\rm(ii)] \emph{Complex structure.} $\taugauge\colon(\widetilde{\taumodspace},J_{\taumodxiabiao})\to(\widetilde{\taumodspace},J_{\tauflatxiabiao})$ is a biholomorphism, and $J_{\tauflatxiabiao}$ is the product of the constant fibre complex structure $J_{\taumodfibrespace}$ with the standard structure of the $\rootsv$-annulus, with $(1,0)$-coframe \eqref{eq:flat-coframe} split into fibre forms and a base form.
			\item[\rm(iii)] \emph{Eigen-coordinates and resolution.} The coordinates \eqref{eq:gamma-flat} are local holomorphic functions near each of the three fixed points, independent of $\rootsv$, with differentials \eqref{eq:xi-flat}. The quotient germs are of type $A_2$ and the resolved flat family is $\widehat{\taumodfibrespace}\times\{|\rootsv|\ge\tauKsharp^{1/3}\}$.
			\item[\rm(iv)] \emph{Gibbons--Hawking data.} The transported data split as \eqref{eq:flat-splitting}, with fibre parts independent of $\rootsv$ and base parts pulled back from the annulus, and the exact Calabi--Yau identity \eqref{eq:model-exact-CY} continues to hold.
			\item[\rm(v)] \emph{Potentials.} The transported potential splits as $\phi=\phi^{\parallel}_{\taumodxiabiao}+\phi^{\mathrm{fib}}_{\taumodxiabiao}$, a base function plus a fibre function, the latter given by \eqref{eq:phi-flat-model} with $\coordzeta_{\tauflatxiabiao}$ in place of $\coordzeta_{\taumodxiabiao}$; the correction $\chi_{\tauflatxiabiao,\epsilon}\taugluingF_{\tauflatxiabiao}$ of \eqref{eq:flat-potentials} is a fibre function, independent of $\rootsv$, so the transported glued metric $\omega_{\tauflatxiabiao,\mathrm{glu}}:=(\taugauge^{-1})^{*}\omega_{\taumodgluexiabiao}$ splits exactly as
			\[
			\omega_{\tauflatxiabiao,\mathrm{glu}}=\omega_{\tauflatfibrexiabiao}+\omega_{\mathrm{ba}},
			\qquad
			\omega_{\tauflatfibrexiabiao}:=\omega_{\taumodfibrespace}+dd^c_{\taumodfibrespace}\bigl(\chi_{\tauflatxiabiao,\epsilon}\taugluingF_{\tauflatxiabiao}\bigr),
			\]
			with $\omega_{\tauflatfibrexiabiao}$ a closed $(1,1)$-form on the resolved fibre $\widehat{\taumodfibrespace}$ alone: its restriction to every fibre $\{\rootsv=c\}$ is the same ALE-glued metric, independent of $c$.
		\end{enumerate}
	\end{proposition}
	
	On the fibre $\taumodfibrespace$ of \eqref{eq:model-bundle-trivial} we abbreviate
	\[
	\taugrowthradifun:=|\mu|_A,
	\]
	with $|\mu|_A$ as in \eqref{eq:mu-A-norm}, so that $r_A^{2}=\taugrowthradifun^{2}+3\scaling^{2}|\eta|^{2}$. We write $\widehat{\taumodfibrespace}$ for the crepant resolution of the quotient of $\taumodfibrespace$ by the untwisted $\tau$ of \eqref{eq:untwisted-S3}. The flat form $\omega_{\taumodfibrespace}=d\mu_j\wedge d\theta_j$ descends to the regular quotient, identified with the complement of the exceptional chains. The invariant holomorphic volume form $\Omega_{\taumodfibrespace}=-\,\zeta_{\tauflatxiabiao,1}\wedge\zeta_{\tauflatxiabiao,2}$ extends across the chains without zeros by crepancy. The glued fibre metric of Proposition~\ref{prop:split-flat-model}\,{\rm(v)},
	\[
	\omega_{\tauflatfibrexiabiao}=\omega_{\taumodfibrespace}+dd^c_{\taumodfibrespace}\bigl(\chi_{\tauflatxiabiao,\epsilon}\taugluingF_{\tauflatxiabiao}\bigr),
	\]
	is a smooth K\"ahler form on $\widehat{\taumodfibrespace}$ equal to $\omega_{\taumodfibrespace}$ outside a compact set. The fibrewise volume normalization induced by the exact Calabi--Yau identity \eqref{eq:model-exact-CY} is read off the splitting \eqref{eq:flat-splitting}: since $\omega_{\tauflatxiabiao}^{3}=3\,\omega_{\taumodfibrespace}^{2}\wedge\omega_{\mathrm{ba}}$ and $\Omega_{\tauflatxiabiao}\wedge\overline{\Omega}_{\tauflatxiabiao}=\Omega_{\taumodfibrespace}\wedge\overline{\Omega}_{\taumodfibrespace}\wedge d\eta\wedge d\bar\eta$ with $\omega_{\mathrm{ba}}=\frac{\sqrt{-1}}2\,3\scaling^{2}\,d\eta\wedge d\bar\eta$, the identity $\omega_{\tauflatxiabiao}^{3}=\frac{3\sqrt{-1}}4\,\Omega_{\tauflatxiabiao}\wedge\overline{\Omega}_{\tauflatxiabiao}$ is equivalent to the pointwise fibre identity
	\begin{equation}\label{eq:fibre-volume-normalization}
		\frac1{6\scaling^{2}}\,\Omega_{\taumodfibrespace}\wedge\overline{\Omega}_{\taumodfibrespace}
		=
		\omega_{\taumodfibrespace}^{2},
	\end{equation}
	which holds on the complement of the exceptional chains and whose left-hand side is a smooth volume form on all of $\widehat{\taumodfibrespace}$. The fibrewise Monge--Amp\`ere equation to be solved is therefore
	\begin{equation}\label{eq:fiber-MA-local}
		\bigl(\omega_{\tauflatfibrexiabiao}+dd^c_{\taumodfibrespace}\varphi\bigr)^{2}
		=
		\frac1{6\scaling^{2}}\,\Omega_{\taumodfibrespace}\wedge\overline{\Omega}_{\taumodfibrespace} .
	\end{equation}
	
	We first isolate the logarithmic Green function of the end that governs the flux correction. Fix $\taugrowthradi\geq 2$, independent of $\epsilon$, so large that the support of the gluing potential $\chi_{\tauflatxiabiao,\epsilon}\taugluingF_{\tauflatxiabiao}$, a compact subset of $\widehat{\taumodfibrespace}$, is contained in $\{\taugrowthradifun<\taugrowthradi/2\}$. Interpolating between a constant on $\{\taugrowthradifun\leq\taugrowthradi\}$ and $\log\taugrowthradifun$ on $\{\taugrowthradifun\geq2\taugrowthradi\}$ via a fixed cutoff profile in the variable $\log\taugrowthradifun$, translated by $\log\taugrowthradi$, produces a smooth real-valued function $\taugrowthfun$ on $\widehat{\taumodfibrespace}$, constant on a neighbourhood of the exceptional chains, invariant under the diagonal action of $\decktau$ and under the lifted action of $\sigma$, the function $\taugrowthradifun$ being invariant under both. By construction
	\[
	\taugrowthfun=\log\taugrowthradifun=\tfrac{1}{2}\log\bigl(a_{ij}\mu_i\mu_j\bigr)
	\qquad\text{on } \{\taugrowthradifun\geq2\taugrowthradi\}.
	\]
	The key point is that on this exterior region the function is harmonic for the flat metric $\omega_{\taumodfibrespace}$, so its $dd^c_{\taumodfibrespace}$ is trace-free, but it is not pluriharmonic, so the correction does change the volume form at second order; both effects are computed exactly as follows. From the flat coframe $\zeta_{\tauflatxiabiao,j}=a_{jk}\,d\mu_k+\sqrt{-1}\,d\theta_j$ one has $d^c_{\taumodfibrespace}\mu_j=(A^{-1})_{jk}\,d\theta_k$, hence
	\begin{equation}\label{eq:dc-log}
		d^c_{\taumodfibrespace}\taugrowthfun=\frac{\mu_k\,d\theta_k}{\taugrowthradifun^{2}}
		\qquad\text{on } \{\taugrowthradifun\geq2\taugrowthradi\}.
	\end{equation}
	
	Differentiating \eqref{eq:dc-log} and squaring, the angular dependence cancelling exactly, gives
	\begin{equation}\label{eq:ddc-log-properties}
		dd^c_{\taumodfibrespace}\taugrowthfun\wedge\omega_{\taumodfibrespace}=0,
		\qquad
		\bigl(dd^c_{\taumodfibrespace}\taugrowthfun\bigr)^{2}
		=
		-\,\frac{\omega_{\taumodfibrespace}^{2}}{\taugrowthradifun^{4}},
	\end{equation}
	on $\{\taugrowthradifun\ge2\taugrowthradi\}$, with $\bigl|\nabla^{j}dd^c_{\taumodfibrespace}\taugrowthfun\bigr|=O\bigl(\taugrowthradifun^{-2-j}\bigr)$ $(j\geq0)$. Wedging \eqref{eq:dc-log} with $\omega_{\taumodfibrespace}$ gives
	\[
	d^c_{\taumodfibrespace}\taugrowthfun\wedge\omega_{\taumodfibrespace}
	=
	\frac{\mu_2\,d\mu_1-\mu_1\,d\mu_2}{\taugrowthradifun^{2}}\wedge d\theta_1\wedge d\theta_2.
	\]
	The orientation of $\omega_{\taumodfibrespace}^2$ is opposite to that of $d\mu_1\wedge d\mu_2\wedge d\theta_1\wedge d\theta_2$. With the standard angular orientation, the boundary orientation thus traverses the ellipse clockwise. The numerator integrates to $2\pi R^2/\sqrt{\det A}$, cancelling the denominator $R^2$. The torus contributes $(2\pi)^2$ and the free quotient contributes $1/3$. Hence
	\begin{equation}\label{eq:Q-flux}
		\mathfrak{Q}
		:=
		\lim_{\inftyradius\to\infty}\int_{\{\taugrowthradifun=\inftyradius\}}d^c_{\taumodfibrespace}\taugrowthfun\wedge\omega_{\taumodfibrespace}
		=
		\frac{8\,\pi^{3}}{3\sqrt3\,\scaling}
		>0,
	\end{equation}
	a constant independent of the base point.
	
	The differential of $\taugrowthfun$ vanishes on a neighbourhood of the gluing support. We apply Stokes to the smooth glued form, which is flat on the support of this differential. This avoids extending the separate singular summands of the glued form. Letting the outer radius tend to infinity gives
	\begin{equation}\label{eq:I-vanishing}
		\int_{\widehat{\taumodfibrespace}}dd^c_{\taumodfibrespace}\taugrowthfun\wedge\omega_{\tauflatfibrexiabiao}
		=
		\int_{\widehat{\taumodfibrespace}}dd^c_{\taumodfibrespace}\taugrowthfun\wedge\omega_{\taumodfibrespace}
		=\mathfrak{Q},
		\qquad
		\int_{\widehat{\taumodfibrespace}}\bigl(dd^c_{\taumodfibrespace}\taugrowthfun\bigr)^{2}=0,
	\end{equation}
	the second integral being the boundary flux of the $O(\inftyradius^{-3})$ form $d^c_{\taumodfibrespace}\taugrowthfun\wedge dd^c_{\taumodfibrespace}\taugrowthfun$ through cross-sections of volume $O(\inftyradius)$, therefore vanishing in the limit.
	
	\begin{lemma}\label{lem:model-flux}
		The volume flux of the glued fibre metric is the constant
		\begin{equation}\label{eq:model-flux}
			\mathfrak F
			:=
			\int_{\widehat{\taumodfibrespace}}\Bigl(\frac1{6\scaling^{2}}\,\Omega_{\taumodfibrespace}\wedge\overline{\Omega}_{\taumodfibrespace}-\omega_{\tauflatfibrexiabiao}^{2}\Bigr)
			=
			24\,\pi^{2}\aleaclass^{2}\epsilon^4 .
		\end{equation}
	\end{lemma}
	
	\begin{proof}
		Write
		\[
		v_{\mathrm{ALE}}:=\aleapotential-\tfrac12|z|^{2},
		\qquad
		\omega_{\mathrm{eu}}:=dd^c\tfrac12|z|^{2}
		\]
		on the punctured block. The form $\omega_{\mathrm{eu}}=\sqrt{-1}\sum_j dz_j\wedge d\bar z_j$ is twice the usual Euclidean K\"ahler form in these coordinates. For the GH model, $\Omega_{\mathrm{ALE}}=-\sqrt{-1}\,d\log w_2\wedge d\eta=2\sqrt{-1}\,dz_1\wedge dz_2$ by \eqref{eq:invariant-monomials}. Hence $\omega_{\mathrm{ALE}}^2=\frac12\Omega_{\mathrm{ALE}}\wedge\overline{\Omega}_{\mathrm{ALE}}=\omega_{\mathrm{eu}}^2$ off the chain.
		
		The pointwise identity \eqref{eq:fibre-volume-normalization} gives
		\[
		\frac1{6\scaling^{2}}\,\Omega_{\taumodfibrespace}\wedge\overline{\Omega}_{\taumodfibrespace}-\omega_{\tauflatfibrexiabiao}^{2}
		=
		-d\Bigl(d^{c}_{\taumodfibrespace}\bigl(\chi_{\tauflatxiabiao,\epsilon}\taugluingF_{\tauflatxiabiao}\bigr)\wedge\bigl(\omega_{\taumodfibrespace}+\omega_{\tauflatfibrexiabiao}\bigr)\Bigr)
		\]
		off the chains. The integrand of \eqref{eq:model-flux} vanishes identically on the block region $\{\chi_{\tauflatxiabiao,\epsilon}=1\}$. Indeed, on the complement of the chain the potential identity $\phi^{\mathrm{fib}}_{\taumodxiabiao}=\tfrac12\taudistancefun_{\tauflatxiabiao}+\taugluingP_{\tauflatxiabiao}$ of \eqref{eq:flat-potentials} with $\taugluingP_{\tauflatxiabiao}$ pluriharmonic in the corresponding coordinate neighbourhood gives $\omega_{\taumodfibrespace}=dd^c_{\taumodfibrespace}\tfrac12\taudistancefun_{\tauflatxiabiao}$, hence there
		\[
		\omega_{\tauflatfibrexiabiao}
		=
		\omega_{\taumodfibrespace}+dd^c_{\taumodfibrespace}\bigl(\epsilon^{2}\aleapotential(z_{\tauflatxiabiao})-\tfrac12\taudistancefun_{\tauflatxiabiao}\bigr)
		=
		\epsilon^{2}\omega_{\mathrm{ALE}},
		\]
		while $\Omega_{\taumodfibrespace}=-\,\frac{\sqrt{-1}}{3\sqrt3}\,d\coordzeta_{\tauflatxiabiao,1}\wedge d\coordzeta_{\tauflatxiabiao,2}=-2\sqrt3\,\sqrt{-1}\,\scaling\epsilon^{2}\,dz_{\tauflatxiabiao,1}\wedge dz_{\tauflatxiabiao,2}$ by \eqref{eq:xi-flat}, so that
		\[
		\frac1{6\scaling^{2}}\,\Omega_{\taumodfibrespace}\wedge\overline{\Omega}_{\taumodfibrespace}
		=
		\epsilon^{4}\omega_{\mathrm{eu}}^{2}
		=
		\epsilon^{4}\omega_{\mathrm{ALE}}^{2}
		=
		\omega_{\tauflatfibrexiabiao}^{2}
		\qquad\text{on }\{\chi_{\tauflatxiabiao,\epsilon}=1\}.
		\] 
		Here the equality of the two smooth volume forms extends across the chain by continuity.
		Hence $\mathfrak F$ is an integral over the complement $B$ of the three open cores $\{\taudistancefun_{\tauflatxiabiao}<\tauscalingdelta\}$, on which the correction is smooth up to the boundary and compactly supported. Stokes over $B$ gives
		\[
		\mathfrak F
		=
		\int_{\{\taudistancefun_{\tauflatxiabiao}=\tauscalingdelta\}}d^{c}_{\taumodfibrespace}\bigl(\chi_{\tauflatxiabiao,\epsilon}\taugluingF_{\tauflatxiabiao}\bigr)\wedge\bigl(\omega_{\taumodfibrespace}+\omega_{\tauflatfibrexiabiao}\bigr),
		\]
		with the link oriented as the boundary of the inner end; the $3$-form is closed on the inner end, where the integrand of \eqref{eq:model-flux} vanishes pointwise, so the level may be moved to $\{\taudistancefun_{\tauflatxiabiao}=t\}$ for any $t\in(0,\tauscalingdelta]$ without changing the integral.
		
		On the inner end, the splitting of Proposition~\ref{prop:split-flat-model}, pulled back by the block coordinate $z_{\tauflatxiabiao}=\coordzeta_{\tauflatxiabiao}/(\epsilon\sqrt{18\scaling})$, reads
		\[
		\chi_{\tauflatxiabiao,\epsilon}\taugluingF_{\tauflatxiabiao}=\epsilon^{2}v_{\mathrm{ALE}}(z_{\tauflatxiabiao}),
		\qquad
		\omega_{\taumodfibrespace}=\epsilon^{2}\,\omega_{\mathrm{eu}},
		\qquad
		\omega_{\tauflatfibrexiabiao}=\epsilon^{2}\,\omega_{\mathrm{ALE}}.
		\]
		Since $\taudistancefun_{\tauflatxiabiao}=\epsilon^{2}|z_{\tauflatxiabiao}|^{2}$ exactly, the level $\{\taudistancefun_{\tauflatxiabiao}=t\}$ corresponds on the block to the quotient link $L_\rho:=\{|z|^{2}=\rho\}/\mathbb Z_3$ with $\rho=t/\epsilon^{2}$, and the integrand pulls back to $\epsilon^{4}\alpha$ for
		\[
		\alpha:=d^{c}v_{\mathrm{ALE}}\wedge\bigl(\omega_{\mathrm{ALE}}+\omega_{\mathrm{eu}}\bigr).
		\]
		The $3$-form $\alpha$ is closed off the chain, its differential being $\omega_{\mathrm{ALE}}^{2}-\omega_{\mathrm{eu}}^{2}=0$, so $\int_{L_\rho}\alpha$ is independent of $\rho>0$; the contribution of the $m$-th chain therefore equals $\epsilon^{4}\mathfrak F_{\mathrm{ALE}}$ with
		\begin{equation}\label{eq:block-flux-value}
			\mathfrak F_{\mathrm{ALE}}:=\int_{L_\rho}\alpha=\lim_{\rho\to0}\int_{L_\rho}\alpha,
		\end{equation}
		the links oriented as the boundary of the side containing the chain.
		
		Evaluate this constant on the link $|z|=R$ as $R\to\infty$. By Proposition~\ref{prop:EH-asymptotic},
		\[
		v_{\mathrm{ALE}}=c_{\mathrm{ALE}}|z|^{-2}+O(R^{-6}),
		\qquad c_{\mathrm{ALE}}=-3\aleaclass^2/2
		\]
		with differentiated estimates. Since $d^c|z|^{-2}=-2R^{-4}\sum_j(x_j\,dy_j-y_j\,dx_j)$ and $\omega_{\mathrm{eu}}=2\sum_jdx_j\wedge dy_j$, evaluation at $(R,0)$ and unitary invariance give
		\[
		d^c|z|^{-2}\wedge\omega_{\mathrm{eu}}\big|_{S^3(R)}
		=-4R^{-3}dV_{S^3(R)} .
		\]
		The differentiated remainder and $d^cv_{\mathrm{ALE}}\wedge dd^cv_{\mathrm{ALE}}$ contribute $O(R^{-4})$ after integration. Using the factor two from $\omega_{\mathrm{ALE}}+\omega_{\mathrm{eu}}$ and the quotient degree three gives
		\[
		\mathfrak F_{\mathrm{ALE}}=-\frac{16\pi^2}{3}c_{\mathrm{ALE}}
		=8\pi^2\aleaclass^2 .
		\]
		Summing the three equal contributions gives
		\begin{equation}\label{eq:model-flux-value}
			\mathfrak F=\epsilon^{4}\sum_{m=1}^{3}\mathfrak F_{\mathrm{ALE}}=24\,\pi^{2}\aleaclass^{2}\,\epsilon^{4}.
		\end{equation}
		This completes the proof.
	\end{proof}
	
	By Lemma~\ref{lem:model-flux}, the integrability condition of Hein's existence theorem, Proposition~\ref{prop:hein-MA-existence}, fails for the glued fibre data. We now correct the background metric by means of the logarithmic Green function $\taugrowthfun$ of the end: the background form is shifted by a suitable constant multiple of $dd^{c}_{\taumodfibrespace}\taugrowthfun$. The logarithmic Green function is harmonic but not pluriharmonic on the end; the harmonicity is precisely what makes the shift below preserve the volume form to first order.
	
	\begin{definition}[The corrected fibre metric]\label{def:corrected-model-metric}
		Define the constant
		\begin{equation}\label{eq:lambda-def}
			\taulambda:=\frac{\mathfrak F}{2\,\mathfrak Q}
			=
			\frac{9\sqrt3\,\scaling\,\aleaclass^{2}}{2\pi}\,\epsilon^{4}
		\end{equation}
		with $\mathfrak F$ and $\mathfrak Q$ of \eqref{eq:model-flux} and \eqref{eq:Q-flux}, and set
		\begin{equation}\label{eq:corrected-model-metric}
			\omega'
			:=
			\omega_{\tauflatfibrexiabiao}+\taulambda\,dd^{c}_{\taumodfibrespace}\taugrowthfun,
			\qquad
			f'
			:=
			\log\frac{6\scaling^{2}\,\omega'^{\,2}}{\Omega_{\taumodfibrespace}\wedge\overline{\Omega}_{\taumodfibrespace}} .
		\end{equation}
	\end{definition}
	
	The glued form is flat for $\taugrowthradifun\ge\taugrowthradi/2$, while $\taugrowthfun$ is constant for $\taugrowthradifun\le\taugrowthradi$. On the interpolation annulus choose $\taugrowthfun=\log\taugrowthradi+H(\log(\taugrowthradifun/\taugrowthradi))$ with $H$ smooth, zero for nonpositive arguments and equal to the identity from $\log2$ onwards. Its logarithmic derivatives of positive order are uniform. The identity
	\[
	dd^{c}_{\taumodfibrespace}\taugrowthfun
	=
	\frac{d^{2}\taugrowthfun}{d(\log\taugrowthradifun)^{2}}\,d\log\taugrowthradifun\wedge d^{c}_{\taumodfibrespace}\log\taugrowthradifun
	+
	\frac{d\taugrowthfun}{d\log\taugrowthradifun}\,dd^{c}_{\taumodfibrespace}\log\taugrowthradifun
	\]
	together with
	$$
	|d\log\taugrowthradifun|+|d^{c}_{\taumodfibrespace}\log\taugrowthradifun|=O(\taugrowthradifun^{-1}),\qquad \bigl|\nabla^{j}dd^{c}_{\taumodfibrespace}\log\taugrowthradifun\bigr|=O\bigl(\taugrowthradifun^{-2-j}\bigr)
	$$
	from \eqref{eq:dc-log} and \eqref{eq:ddc-log-properties} gives
	\[
	\bigl|\nabla^{j}dd^{c}_{\taumodfibrespace}\taugrowthfun\bigr|
	=
	O\bigl(\taugrowthradi^{-2-j}\bigr)
	\qquad\text{on } \{\taugrowthradi\le\taugrowthradifun\le2\taugrowthradi\},\ j\ge0,
	\]
	the derivatives of the cutoff profile inheriting the decay in $\taugrowthradi$. Hence $\bigl|\taulambda\,dd^{c}_{\taumodfibrespace}\taugrowthfun\bigr|\le C\epsilon^{4}\taugrowthradi^{-2}$ on the annulus, and $\omega'\ge\frac12\,\omega_{\taumodfibrespace}$ there once $\taugrowthradi$ is large. On $\{\taugrowthradifun\ge2\taugrowthradi\}$ one has $\omega'=\omega_{\taumodfibrespace}+\taulambda\,dd^{c}_{\taumodfibrespace}\log\taugrowthradifun$ with $\bigl|\taulambda\,dd^{c}_{\taumodfibrespace}\log\taugrowthradifun\bigr|\le C\epsilon^{4}\taugrowthradifun^{-2}\le C\epsilon^{4}\taugrowthradi^{-2}$ by the derivative decay of \eqref{eq:ddc-log-properties}, so $\omega'\ge\frac12\,\omega_{\taumodfibrespace}$ there as well once $\taugrowthradi$ is large. On $\{\taugrowthradifun\le\taugrowthradi\}$ we have $\omega'=\omega_{\tauflatfibrexiabiao}$. On its complement the latter form is flat and the preceding bounds give
	\[
	\tfrac12\,\omega_{\tauflatfibrexiabiao}\le\omega'\le
	\tfrac32\,\omega_{\tauflatfibrexiabiao}.
	\]
	We fix such a $\taugrowthradi$ independently of $\epsilon$. The following analysis applies to each fixed sufficiently small $\epsilon>0$.
	
	The end of $\bigl(\widehat{\taumodfibrespace},\omega'\bigr)$ is a perturbation of the flat product end modulo $\langle\tau\rangle$. In lifted flat coordinates the perturbation and its derivatives of order $j$ are $O(\taugrowthradifun^{-2-j})$ by \eqref{eq:ddc-log-properties}. We verify the geometric hypotheses used below with $\epsilon$ and $\taugrowthradi$ fixed.
	
	The metric is complete by its uniform equivalence to the flat metric outside a compact set. Write $r$ for distance in this metric from a fixed point in the compact part. Then $r=\taugrowthradifun+O(1)$. For the upper bound integrate along a radial line from a fixed cross-section, and for the lower bound integrate $(1-C\taugrowthradifun^{-2})|d\taugrowthradifun|$ on the part of a path outside this cross-section. Thus balls about the pole have quadratic volume growth. A ball of radius $r(x)/2$ about a distant point $x$ contains the projection of a planar disc of radius $c\,r(x)$ times the whole torus, for a fixed small $c>0$, since the torus has bounded diameter. This gives the required quadratic lower bound. Unit balls have a positive uniform volume lower bound, and on the end $|\mathrm{Ric}|=O(r^{-4})$.
	
	We also check connectedness of the distant distance annuli. If a unit speed minimising geodesic ends at $\taugrowthradifun=R$, its last segment from $\taugrowthradifun=R/2$ has length $R/2+O(1)$ by the distance comparison. Lift this segment to the flat product with the torus unwrapped. Its acceleration in flat coordinates is $O(R^{-3})$, so the terminal velocity differs from the average velocity by $O(R^{-2})$. The component of the displacement along the terminal outward radial unit vector is at least $R/2$. Consequently every terminal minimising velocity has inner product at least $1/2$ with this radial vector for sufficiently large $R$, also in the perturbed metric. By first variation the derivative of $r$ along each outgoing radial line is bounded below by $1/2$ wherever it exists. Local Lipschitz continuity then gives strict increase, including across the cut locus. Every sufficiently distant level meets each radial line once, with the intersection varying continuously in the line and the level. The annuli are therefore products of a connected cross-section with an interval. This proves $\mathrm{SOB}(2)$.
	
	
	Fixed holomorphic charts on the compact part and lifted flat charts on the end give a quasi-atlas of every finite order. The corrected source $f'$ is smooth on $\widehat{\taumodfibrespace}$ and is supported in the union of the three transition bands $\{\tauscalingdelta\le\taudistancefun_{\tauflatxiabiao}\le2\tauscalingdelta\}$ and $\{\taugrowthradifun\ge\taugrowthradi\}$ by the core calculation in Lemma~\ref{lem:model-flux}. On the support of the gluing correction it is the volume error of the ALE gluing, bounded with all derivatives for each fixed $\epsilon$; on the interpolation annulus $\{\taugrowthradi\le\taugrowthradifun\le2\taugrowthradi\}$ it is $O(\epsilon^{4})$ with all fixed derivatives, the shift being a fixed compactly supported perturbation of that size; and on $\{\taugrowthradifun\ge2\taugrowthradi\}$ the identity \eqref{eq:fibre-volume-normalization} holds, while by \eqref{eq:ddc-log-properties}
	\[
	\omega'^{\,2}
	=
	\omega_{\taumodfibrespace}^{2}
	+2\taulambda\,dd^{c}_{\taumodfibrespace}\log\taugrowthradifun\wedge\omega_{\taumodfibrespace}
	+\taulambda^{2}\bigl(dd^{c}_{\taumodfibrespace}\log\taugrowthradifun\bigr)^{2}
	=
	\bigl(1-\taulambda^{2}\taugrowthradifun^{-4}\bigr)\,\omega_{\taumodfibrespace}^{2},
	\]
	so that
	\begin{equation}\label{eq:f-prime-end}
		f'=\log\bigl(1-\taulambda^{2}\,\taugrowthradifun^{-4}\bigr),
		\qquad
		\bigl|\nabla^{k}f'\bigr|\le C_k\,\epsilon^{8}\,\taugrowthradifun^{-4-k}\ \ (k\ge0).
	\end{equation}
	In particular $|f'|\le C\,(1+\taugrowthradifun)^{-4}$ on all of $\widehat{\taumodfibrespace}$.
	
	Finally, the corrected data satisfy the integrability condition exactly: by the definition of $f'$, the expansion of the square, and \eqref{eq:I-vanishing} together with \eqref{eq:lambda-def},
	\begin{equation}\label{eq:F-prime-vanishing}
		\int_{\widehat{\taumodfibrespace}}\bigl(e^{-f'}-1\bigr)\,\omega'^{\,2}
		=
		\mathfrak F-2\taulambda\,\mathfrak Q
		=
		0 .
	\end{equation}
	
	The solvability of the fibrewise Monge--Amp\`ere equation \eqref{eq:fiber-MA-local} could also be obtained by the implicit function theorem method of \cite{biquard2011kummer}; since Hein's solvability statements are needed downstream in any case, we solve the complex Monge--Amp\`ere equation throughout by the Hein package recalled in Subsection~\ref{subsec:hein-analysis}, for uniformity of exposition.
	
	\begin{proposition}\label{prop:fiber-MA-local}
		With $\epsilon$ and $\taugrowthradi$ fixed as above, the fibrewise Monge--Amp\`ere equation \eqref{eq:fiber-MA-local} on $\widehat{\taumodfibrespace}$ admits a smooth solution $\varphi_{MA}$ of the form
		\begin{equation}\label{eq:psi-ansatz}
			\varphi_{MA}=\taulambda\,\taugrowthfun+w,
		\end{equation}
		where $w$ is bounded with $\int_{\widehat{\taumodfibrespace}}|\nabla w|^{2}\,\omega'^{\,2}<\infty$, and the corrected form $\omega_{\tauflatfibrecyxiabiao}:=\omega_{\tauflatfibrexiabiao}+dd^c_{\taumodfibrespace}\varphi_{MA}$ is positive definite. Moreover:
		\begin{enumerate}
			\item[\rm(i)] \emph{Uniform equivalence.} There is a constant $C>1$ with
			\begin{equation}\label{eq:uniform-fibre-metrics}
				C^{-1}\omega_{\tauflatfibrexiabiao}\le\omega_{\tauflatfibrecyxiabiao}\le C\,\omega_{\tauflatfibrexiabiao} ;
			\end{equation}
			\item[\rm(ii)] \emph{Decay.} There are $\bar w\in\mathbb R$ and $\delta>0$ such that on the end
			\begin{equation}\label{eq:w-tail}
				|w-\bar w|\le C\,\taugrowthradifun^{-\delta},
				\qquad
				\bigl|\nabla^{j}w\bigr|\le C_j\,\taugrowthradifun^{-\delta-j}\ \ (j\ge1);
			\end{equation}
			
			\item[\rm(iii)] \emph{Uniqueness and symmetry.} Any two positive solutions of \eqref{eq:fiber-MA-local} of the form \eqref{eq:psi-ansatz} with bounded $w$ of finite Dirichlet energy differ by a constant in their $w$-parts. In particular $w$ is invariant under the lifted action of $\sigma$ and the diagonal action of $\decktau$.
		\end{enumerate}
		The estimates in \eqref{eq:w-tail} may be measured with respect to $\omega_{\tauflatfibrexiabiao}$ or $\omega'$, and constants may depend on $\epsilon, \taugrowthradi$. 
	\end{proposition}
	
	\begin{proof}
		Apply Proposition~\ref{prop:hein-MA-existence} to $\bigl(\widehat{\taumodfibrespace},\omega',-f'\bigr)$. The $\mathrm{SOB}(2)$ and quasi-atlas properties were verified above, $-f'$ is smooth with bounded $C^{2,\alpha}$ norm and $|f'|\le C(1+\taugrowthradifun)^{-4}$ by \eqref{eq:f-prime-end} and compactness, and \eqref{eq:F-prime-vanishing} is precisely the integrability condition required in the parabolic case $\beta=2$. This gives a bounded solution $u\in C^{4,\bar\alpha}(\widehat{\taumodfibrespace})$ of finite Dirichlet energy, smooth by the local regularity statement of the same proposition. In the convention of this paper set $w=u/2$. Then
		\[
		(\omega'+dd^c_{\taumodfibrespace}w)^2
		=(\omega'+\sqrt{-1}\,\partial\bar\partial u)^2
		=e^{-f'}\omega'^{\,2}
		=\frac{1}{6\scaling^2}\Omega_{\taumodfibrespace}\wedge\overline{\Omega}_{\taumodfibrespace}.
		\]
		To check positivity, let $\nu>0$. Since $w$ is bounded and $\taugrowthfun$ tends to infinity, $w+\nu\taugrowthfun$ attains a minimum. At such a point
		\[
		\omega'+dd^c_{\taumodfibrespace}w
		\ge \omega'-\nu\,dd^c_{\taumodfibrespace}\taugrowthfun>0
		\]
		for $\nu$ sufficiently small, since $dd^c_{\taumodfibrespace}\taugrowthfun$ is bounded relative to $\omega'$. The determinant never vanishes, so the signature is constant on the connected fibre. Thus $\varphi_{MA}=\taulambda\,\taugrowthfun+w$ solves \eqref{eq:fiber-MA-local} on the positive branch, and $w$ is bounded and has finite Dirichlet energy.
		
		For {\rm(i)}, the global $C^{4,\bar\alpha}$ bound for $u$ bounds the trace of $\omega_{\tauflatfibrecyxiabiao}$ relative to $\omega'$. The Monge--Amp\`ere equation gives $\det_{\omega'}\omega_{\tauflatfibrecyxiabiao}=e^{-f'}$, bounded away from zero. Positive eigenvalues with a uniform upper bound whose product is bounded below also have a uniform positive lower bound. The uniform equivalence \eqref{eq:uniform-fibre-metrics} now follows from the two-sided comparison of $\omega'$ and $\omega_{\tauflatfibrexiabiao}$ proved after \eqref{eq:corrected-model-metric}.
		
		For {\rm(ii)}, we work on the finite cover of the end, where the flat metric is the product of the $\mu$-plane with a flat two-torus. On $\{\taugrowthradifun\ge2\taugrowthradi\}$ we have $\omega_{\tauflatfibrexiabiao}=\omega_{\taumodfibrespace}$ and $\varphi_{MA}=\taulambda\log\taugrowthradifun+w$, so that by \eqref{eq:fibre-volume-normalization} and \eqref{eq:fiber-MA-local},
		\[
		\bigl(\omega_{\taumodfibrespace}
		+dd^c_{\taumodfibrespace}\varphi_{MA}\bigr)^2
		=\omega_{\taumodfibrespace}^2 .
		\]
		We first claim that
		\[
		|\nabla^j\varphi_{MA}|+|\nabla^jw|
		\le C_j\taugrowthradifun^{-j}
		\qquad(j\ge1),
		\]
		where the derivatives are taken with respect to the flat metric.
		
		Indeed, at a point with $\taugrowthradifun=R$ large, unwrap the torus and dilate all four flat coordinates by $R$. Denote the resulting chart on a ball $B(0,c)$ by $\Phi_R$, with $c>0$ fixed sufficiently small that $\taugrowthradifun\asymp R$ throughout the chart. Put
		\[
		\omega_0=R^{-2}\Phi_R^*\omega_{\taumodfibrespace},
		\qquad
		v_R=R^{-2}\bigl(\varphi_{MA}\circ\Phi_R-\taulambda\log R\bigr).
		\]
		Then $\omega_0$ is independent of $R$ and $\|v_R\|_\infty\le CR^{-2}$ by the boundedness of $w$. Moreover,
		\[
		(\omega_0+dd^cv_R)^2=\omega_0^2,
		\qquad
		C^{-1}\omega_0\le\omega_0+dd^cv_R\le C\omega_0
		\]
		by {\rm(i)}. The interior Evans--Krylov estimate followed by differentiation of the equation and the interior Schauder estimates gives uniform bounds of every order for $v_R$ on smaller balls. Writing the equation in the form
		\[
		dd^cv_R\wedge(2\omega_0+dd^cv_R)=0,
		\]
		we now have a homogeneous linear uniformly elliptic equation for $v_R$ whose coefficients have uniform bounds of every order. A further application of the interior Schauder estimates gives
		\[
		\|v_R\|_{C^{j,\alpha}(B(0,c/2))}
		\le C_{j,\alpha}\|v_R\|_{L^\infty(B(0,c))}
		\le C_{j,\alpha}R^{-2}.
		\]
		Restoring the scale gives the claim, since the derivatives of order $j\ge1$ of $\log\taugrowthradifun$ are $O(\taugrowthradifun^{-j})$.
		
		Expanding the square in the fibrewise equation and using \eqref{eq:ddc-log-properties}, we obtain
		\[
		\Delta_{\taumodfibrespace}w
		=\Delta_{\taumodfibrespace}\varphi_{MA}
		=-\frac{\bigl(dd^c_{\taumodfibrespace}\varphi_{MA}\bigr)^2}
		{\omega_{\taumodfibrespace}^2}
		=:h,
		\qquad
		|\nabla^jh|\le C_j\taugrowthradifun^{-4-j}
		\quad(j\ge0).
		\]
		Let $m(\mu)$ be the average of $w$ over the flat torus at $\mu$. Since the torus has bounded diameter, the gradient estimate just proved gives
		\[
		|w-m|\le C\taugrowthradifun^{-1}.
		\]
		On the other hand, averaging the equation over the torus gives
		\[
		\Delta_A m=O(\taugrowthradifun^{-4}),
		\]
		where $\Delta_A$ is the flat Laplacian on the $\mu$-plane with metric $a_{ij}\,d\mu_i\,d\mu_j$.
		
		Choose orthonormal coordinates on this plane and put $\widehat m(y)=m\bigl(y/|y|^2\bigr)$ on a punctured disc about the origin. Then $\widehat m$ is bounded and
		\[
		\Delta\widehat m(y)
		=|y|^{-4}(\Delta_A m)\bigl(y/|y|^2\bigr)
		=O(1).
		\]
		Solving the Poisson equation on the whole disc with this bounded right hand side gives a $W^{2,p}$ solution for any fixed $p>2$. Its difference from $\widehat m$ is bounded and harmonic on the punctured disc, hence extends harmonically across the origin. Thus $\widehat m$ extends as a $C^{1,\beta}$ function for some $\beta>0$. With $\bar w=\widehat m(0)$ we conclude that
		\[
		|m-\bar w|\le C\taugrowthradifun^{-1},
		\qquad
		|w-\bar w|\le C\taugrowthradifun^{-1}.
		\]
		
		Finally, applying the interior Schauder estimates to
		$\Delta_{\taumodfibrespace}(w-\bar w)=h$
		in the same lifted charts of radius $cR$, using the derivative bounds for $h$ above, gives
		\[
		|\nabla^jw|\le C_j\taugrowthradifun^{-1-j}
		\qquad(j\ge1).
		\]
		These estimates descend to the quotient and give \eqref{eq:w-tail} with $\delta=1$ for $\omega_{\tauflatfibrexiabiao}$. The same estimates hold for $\omega'$, since on the end the difference of the two connections and its derivatives of order $j$ are $O(\taugrowthradifun^{-3-j})$.

		For {\rm(iii)}, let $w_1,w_2$ be the bounded remainders of two positive solutions. Write $v=w_1-w_2$, $\omega_i=\omega'+dd^c_{\taumodfibrespace}w_i$ and $T=\omega_1+\omega_2$. With $d^c$ taken on the fibre, the divergence identity becomes
		\[
		dd^c v\wedge T=\omega_1^2-\omega_2^2=0 .
		\]
		Testing by $\xi^2 v$ for a compactly supported real cutoff $\xi$ and integrating by parts gives
		\[
		\int \xi^2\,dv\wedge d^cv\wedge T
		=-2\int \xi v\,d\xi\wedge d^cv\wedge T
		\le 4\|v\|_\infty^2\int d\xi\wedge d^c\xi\wedge T ,
		\]
		where the last bound follows by Cauchy--Schwarz for the positive form $T$.
		
		To estimate the right hand side without assuming a uniform upper bound on the two competing metrics, let $A_R=\{R<\taugrowthradifun<2R\}$ for $R$ large and take a nonnegative cutoff $\zeta$ equal to one there, supported in $\{R/2<\taugrowthradifun<4R\}$ with $|dd^c\zeta|_{\omega'}\le CR^{-2}$. Integrating by parts and using quadratic volume growth gives
		\[
		\int_{A_R}\omega'\wedge T
		\le 2\int\zeta\,\omega'^{\,2}
		+\int(w_1+w_2)dd^c\zeta\wedge\omega'
		\le CR^2 .
		\]
		Choose $\xi=1$ for $\taugrowthradifun\le R$ and $\xi=0$ for $\taugrowthradifun\ge2^N R$ by a smooth cutoff in $\log_2(\taugrowthradifun/R)/N$. On $A_{2^jR}$ we have $d\xi\wedge d^c\xi\le C N^{-2}(2^jR)^{-2}\omega'$. Summing over $0\le j<N$ gives an upper bound $C/N$ for the cutoff energy. Letting $N$ tend to infinity for each fixed $R$ proves $dv=0$ by positivity of $T$.
		
		Finally, the data are invariant under the lifted reflection and under $\decktau$. The sign in $\sigma^*\Omega_{\taumodfibrespace}=-\Omega_{\taumodfibrespace}$ cancels in the target volume, the three identical insertion blocks are permuted by the diagonal translations, and $\taugrowthfun$ depends only on the invariant radius. Each such transformation therefore changes $w$ by an additive constant. Its finite order forces that constant to be zero.
	\end{proof}
	
	We now assemble the flat-side Calabi--Yau metric and transport it to the model side. Extend $\varphi_{MA}$ to the resolved flat family $\widehat{\taumodfibrespace}\times\{|\rootsv|\ge\tauKsharp^{1/3}\}$ of Proposition~\ref{prop:split-flat-model}\,{\rm(iii)} as a function constant along the base, which is possible by the product structure of $J_{\tauflatxiabiao}$, and set
	\[
	\omega_{\tauflatfibrecyxiabiao}:=\omega_{\tauflatfibrexiabiao}+dd^c_{\taumodfibrespace}\varphi_{MA},
	\qquad
	\omega_{\tauflatxiabiao,CY}:=\omega_{\tauflatfibrecyxiabiao}+\omega_{\mathrm{ba}}
	=\omega_{\tauflatxiabiao,\mathrm{glu}}+dd^c\varphi_{MA},
	\]
	the second equality using that $\varphi_{MA}$ is a fibre function and $J_{\tauflatxiabiao}$ is the product structure, so that $dd^c\varphi_{MA}=dd^c_{\taumodfibrespace}\varphi_{MA}$. The uniform equivalence of Proposition~\ref{prop:fiber-MA-local}\,{\rm(i)} gives
	\begin{equation}\label{eq:flat-CY-equivalence}
		\min\bigl(C^{-1},1\bigr)\,\omega_{\tauflatxiabiao,\mathrm{glu}}
		\le
		\omega_{\tauflatxiabiao,CY}
		\le
		(C+1)\,\omega_{\tauflatxiabiao,\mathrm{glu}},
	\end{equation}
	and the fibrewise identity \eqref{eq:fiber-MA-local} together with the splitting \eqref{eq:flat-splitting} yields the Calabi--Yau identity
	\begin{equation}\label{eq:flat-CY-identity}
		\omega_{\tauflatxiabiao,CY}^{3}
		=
		3\,\omega_{\tauflatfibrecyxiabiao}^{2}\wedge\omega_{\mathrm{ba}}
		=
		3\,\frac1{6\scaling^{2}}\,\Omega_{\taumodfibrespace}\wedge\overline{\Omega}_{\taumodfibrespace}\wedge\frac{\sqrt{-1}}2\,3\scaling^{2}\,d\eta\wedge d\bar\eta
		=
		\frac{3\sqrt{-1}}4\,\Omega_{\tauflatxiabiao}\wedge\overline{\Omega}_{\tauflatxiabiao},
	\end{equation}
	with the same coefficient as the model identity \eqref{eq:model-exact-CY}.
	
	\begin{proposition}[The transported Calabi--Yau metric]\label{prop:mod-final-metric}
		The form
		\begin{equation}\label{eq:omega-mod-final}
			\omega_{\tauCYxiabiao}
			:=
			\taugauge^{*}\omega_{\tauflatxiabiao,CY}
			=
			\omega_{\taumodgluexiabiao}+dd^c\bigl(\taugauge^{*}\varphi_{MA}\bigr)
		\end{equation}
		is a smooth K\"ahler form on the whole resolved model end, uniformly equivalent to $\omega_{\taumodgluexiabiao}$, and satisfies the Calabi--Yau identity
		\begin{equation}\label{eq:mod-final-CY}
			\omega_{\tauCYxiabiao}^{3}
			=
			\frac{3\sqrt{-1}}4\,\Omega_{\taumodxiabiao}\wedge\overline{\Omega}_{\taumodxiabiao} .
		\end{equation}
		The form is invariant under the model action. Both $\taugauge^*\varphi_{MA}$ and $\omega_{\tauCYxiabiao}$ are deck-invariant and descend to the whole resolved model end.
	\end{proposition}
	
	\begin{proof}
		The identity $\taugauge^*\coordzeta_{\tauflatxiabiao,j}=\coordzeta_{\taumodxiabiao,j}$ identifies the local quotient ideals, so the gauge lifts biholomorphically through the blow-ups. The pullback of the split metric is therefore smooth. Holomorphicity gives \eqref{eq:omega-mod-final} on the cover. Pulling back \eqref{eq:flat-CY-equivalence} and \eqref{eq:flat-CY-identity} proves the comparison and the volume identity.
		
		In the eigen-coordinates the gauge identifies the blow-up ideals, so the product construction applies globally on the covered end. The fibre potential is invariant under the reflection and $\decktau$ by Proposition~\ref{prop:fiber-MA-local}. The conjugated deck transformation rotates the base and translates the fibre by the diagonal element with exponent $-\mathK$. It preserves the product metric and potential. Pulling back gives the asserted symmetries and descent. The metric is locally a product, with the indicated monodromy in the product coordinates.
	\end{proof}
	
	We now identify the two ends in order to transplant the model correction to the conical region of the resolution. We use the trivialisation \eqref{eq:model-bundle-trivial} and change the identification only near $\fixtau$. By \eqref{eq:mu-A-norm} the $g_A$-distance to $\fixtau$ is $|\mu|_A$. Fix $\tauidradius>0$ so small that $2\tauidradius<\min\{\sqrt{2\scaling}\,r,\taugrowthradi/2\}$, where $r$ is the radius parameter of $\mathCr$. We shall take $\epsilon$ sufficiently small for this fixed $\tauidradius$. Put $\chi_{\tauidradius}=\chi(|\mu|_A/\tauidradius)$, with $\chi$ as in \eqref{eq:chi-theta-def}. This function is smooth since it is constant near the axis. In the radial gauge of Lemma~\ref{lem:tail-radial-connection} set
	\[
	\widehat\mu=A^{-1}\int_0^1 V(s\mu,\eta)\mu\,ds,\qquad
	\mu^\sharp=\mu+\chi_{\tauidradius}(\widehat\mu-\mu).
	\]
	
	\begin{definition}[The identification of the two ends]\label{def:tau-comparison}
		In the trivialisation \eqref{eq:model-bundle-trivial} set
		\[
		\taucomparison\colon(\taumodspace,J)\longrightarrow(\taumodspace,J_{\taumodxiabiao}),
		\qquad
		(\eta,\mu,\theta)\longmapsto(\eta,\mu^\sharp,\theta).
		\]
	\end{definition}
	
	Thus $\taucomparison$ uses $\widehat\mu$ on $|\mu|_A\le \tauidradius$ and is the identity in the original bundle coordinates for $|\mu|_A\ge2\tauidradius$. The transformation laws \eqref{eq:S3_on_VW_general_k}, $\mathcal A_h A\mathcal A_h^T=A$ and the invariance of $|\mu|_A$ show that $\mu^\sharp$ transforms by $\mathcal A_h^{-T}$. Since the angular translations in \eqref{eq:model-S3-tail} depend only on $\eta$, the map is $S_3$-equivariant.
	
	For fixed $\eta$ the first equation of \eqref{eq:gh-integrability} gives
	\[
	\partial_{\mu_j}(A\widehat\mu)_i
	=\int_0^1\frac{d}{ds}\bigl(sV_{ij}(s\mu,\eta)\bigr)\,ds=V_{ij}(\mu,\eta).
	\]
	On $|\mu|_A\le2\tauidradius$ the ray decomposition \eqref{eq:GH_coefficients_general_k} gives $V-A=O(|\eta|^{-1})$, with one further power of $|\eta|^{-1}$ per derivative. Hence
	\[
	|\widehat\mu-\mu|_A\le C|\mu|_A|\eta|^{-1},\qquad
	\partial_\mu\mu^\sharp-\mathrm{Id}
	=\chi_{\tauidradius} A^{-1}(V-A)+(\widehat\mu-\mu)\otimes d_\mu\chi_{\tauidradius} .
	\]
	The second term is $O(|\eta|^{-1})$ since $|d_\mu\chi_{\tauidradius}|\le C/\tauidradius$ and $|\mu|_A\le2\tauidradius$ on its support. More generally, for all $j,l\ge0$, with real derivatives in the $\eta$-plane,
	\[
	|\partial_\eta^j\partial_\mu^l(\mu^\sharp-\mu)|
	\le C_{j,l,\tauidradius}|\eta|^{-1-j}
	\]
	on the whole moment plane, by the product rule. We take $\tauKsharp$ so large that the operator norm induced by $A$ of $\partial_\mu\mu^\sharp-\mathrm{Id}$ is less than $1/2$. Integration on a segment gives
	\[
	|\mu^\sharp(\mu,\eta)-\mu^\sharp(\nu,\eta)|_A\ge\tfrac12|\mu-\nu|_A .
	\]
	The map on each moment plane is therefore injective and a local diffeomorphism. It is proper since it equals the identity outside the disc of radius $2\tauidradius$, so its image is both open and closed. Its inverse depends smoothly on $\eta$ and satisfies the same estimates for the difference from the identity, by differentiating the inverse equation and using the uniform inverse Jacobian bound.
	
	On $|\mu|_A<\tauidradius$ we have $\mu^\sharp=\widehat\mu$. By \eqref{eq:radial-A-def}, $\partial_\eta(A\widehat\mu)_i=A_i$. Therefore \eqref{eq:radial-tail-gauge} and \eqref{eq:model-connection-explicit} give
	\[
	\begin{aligned}
		\taucomparison^*\zeta_{\taumodxiabiao,i}
		&=V_{ij}\,d\mu_j+A_i\,d\eta+\bar A_i\,d\bar\eta
		+\sqrt{-1}\bigl(d\theta_i-\tfrac13d\arg\varphiS\bigr)\\
		&=\zeta_i+2A_i\,d\eta .
	\end{aligned}
	\]
	The coframe change is triangular with determinant one, so on this inner cylinder $\taucomparison$ is biholomorphic onto its image and $\taucomparison^*\Omega_{\taumodxiabiao}=\Omega$. It fixes the trace pointwise. On each fixed $\eta$-slice the $d\eta$-terms disappear. By \eqref{eq:xi-mod} and Lemma~\ref{lem:eigen-function-tail}, the differentials of the two pairs of eigenfunctions then agree after pullback. Both pairs vanish at the same centre. Thus on a common neighbourhood of each fixed section we have
	\[
	\taucomparison^*\coordzeta_{\taumodxiabiao,j}=\coordzeta_j,\qquad j=1,2 .
	\]
	Thus the quotient map identifies the generators of the two singular ideals in the product charts of Proposition~\ref{prop:hol-resol-id}. It lifts there by the identity in the corresponding resolution coordinates, and these lifts agree with the induced map on the regular quotient. We denote the resulting diffeomorphism
	\[
	\taucomparison\colon\widehat{\mathcal N}\big|_{\{|\eta|>\tauKsharp\}}
	\longrightarrow\widehat{\taumodspace}\big|_{\{|\eta|>\tauKsharp\}}
	\]
	by the same symbol. We work on a slightly larger open end before restricting to the indicated threshold. The two ALE insertions are contained in the common neighbourhoods just used for $\epsilon$ sufficiently small relative to the fixed $\tauidradius$. Indeed their normal radii are $O(\epsilon^{3/4})$, the normal coordinate maps have uniform inverse bounds, and the inverse moment change fixes zero and is uniformly Lipschitz. Henceforth we fix such an $\epsilon$ and the corresponding fibre solution before increasing $\tauKsharp$.
	
	Unless the pullback is displayed explicitly, we suppress $\taucomparison^*$ on model tensors and functions. Thus $J_{\taumodxiabiao}$ denotes the transported model complex structure, which agrees with $J$ on $|\mu|_A<\tauidradius$. We use $dd^c$ for the actual complex structure and $dd^c_{J_{\taumodxiabiao}}$ for the transported one. The cone cutoff and $r_A$ use $\mu$, while the transported fibre radius satisfies
	\[
	\taugrowthradifun=|\mu^\sharp|_A\asymp|\mu|_A,\qquad
	\taugrowthradifun=|\mu|_A\quad\text{for }|\mu|_A\ge2\tauidradius .
	\]
	We use the transported metric $g_{\tauCYxiabiao}$ to measure the estimates below.
	
	\begin{definition}[The cone-weighted H\"older norms]\label{def:tau-weight-convention}
		On the end $\{|\eta|\ge\tauKsharp\}$ of the resolution, endowed with the metric $g_{\tauCYxiabiao}$ associated with \eqref{eq:omega-mod-final}, set
		\[
		\ell_\tau:=1+|\mu|_A
		\]
		with $|\mu|_A$ of \eqref{eq:mu-A-norm}, using the smooth modification specified below. For a tensor field $T$ and $\alpha\in(0,1)$ define the normalized H\"older seminorm
		\[
		[T]_{\alpha,\tau}
		:=
		\sup_p\ \ell_\tau(p)^{\alpha}
		\sup_{0<d(p,p')<c\ell_\tau(p)}
		\frac{|T(p)-T(p')|}{d(p,p')^{\alpha}},
		\]
		where $c>0$ is a small fixed constant. We take the pairs in a common lifted product chart, with both projections in the region under consideration. At large fibre radius we unwrap the torus in this chart. Set
		\[
		\|T\|_{C^{k,\alpha}_{\tau}}
		:=
		\sum_{j=0}^{k}\bigl\|\ell_\tau^{j}\,\nabla^{j}T\bigr\|_{L^{\infty}}
		+
		\bigl[\ell_\tau^{k}\,\nabla^{k}T\bigr]_{\alpha,\tau},
		\]
		all norms, covariant derivatives, geodesics and distances taken with respect to $g_{\tauCYxiabiao}$. For a positive weight function $f_{wt}$ we abbreviate
		\[
		\|T\|_{C^{k,\alpha}_{\tau}}\le C\,f_{wt}
		\qquad\text{to mean}\qquad
		\bigl\|f_{wt}^{-1}\,T\bigr\|_{C^{k,\alpha}_{\tau}}\le C .
		\]
	\end{definition}
	
	In the weights we smooth $|\mu|_A$ to zero near the axis, leaving it unchanged outside a slightly larger fixed cylinder. We do the same with the squared moment term in $r_A$ when it occurs as a weight. This gives smooth weights on the resolution. We use the original radii in defining regions. The cone on which we compare the two gluings is
	\begin{equation}\label{eq:cone-region}
		\tauconeregion:=\bigl\{|\eta|>\tauKsharp,\ |\mu|_A<2\theta_\tau|\eta|\bigr\},
	\end{equation}
	with $\theta_\tau>0$ small. In particular
	$\sqrt3\,\scaling|\eta|\le r_A\le(4\theta_\tau^2+3\scaling^2)^{1/2}|\eta|$ there. We take the estimates on a slightly wider cone as well, so that derivatives up to the wall are understood in ordinary open charts.
	
	On bounded subsets of the resolved fibre we use fixed coordinate balls and the flat base coordinate $\eta$ of \eqref{eq:flat-splitting}. For large $\taugrowthradifun$ we lift the quotient and unwrap the torus on balls of radius $2c\ell_\tau$. In the flat coordinates the fibre metric differs from the flat one by a tensor whose derivatives of order $j$ are $O(\taugrowthradifun^{-2-j})$ by \eqref{eq:ddc-log-properties} and \eqref{eq:w-tail}. Thus after scaling lengths by $\ell_\tau(p)^{-1}$ the metric and its inverse have uniform bounds with all derivatives on fixed balls. Taking $c$ small gives convex normal neighbourhoods on the lifts. On the cone $\ell_\tau\le Cr_A\le C'|\eta|$, so we may work on a slightly wider cone in the extended end. The weights vary by bounded factors there on each such ball. Integration along short geodesics now gives the weighted H\"older bounds from one further scaled derivative. For pairs separated by a fixed fraction of $\ell_\tau(p)$ the supremum bound suffices.
	
	\begin{proposition}[Deformation estimates on the cone]\label{prop:cone-model-comparison}
		For $\theta_\tau>0$ sufficiently small and for all $k\ge0$ and $\alpha\in(0,1)$, the estimates
		\begin{equation}\label{eq:cone-deformation-estimates}
			\begin{aligned}
				\bigl\|g_{\mathrm{glu}}-g_{\taumodgluexiabiao}\bigr\|_{C^{k,\alpha}_{\tau}}&\le C\,r_A^{-1}, &\qquad
				\bigl\|\omega_{\mathrm{glu}}-\omega_{\taumodgluexiabiao}\bigr\|_{C^{k,\alpha}_{\tau}}&\le C\,r_A^{-1},\\
				\bigl\|J-J_{\taumodxiabiao}\bigr\|_{C^{k,\alpha}_{\tau}}&\le C\,r_A^{-1}, &\qquad
				\bigl\|\Omega-\Omega_{\taumodxiabiao}\bigr\|_{C^{k,\alpha}_{\tau}}&\le C\,r_A^{-1}.
			\end{aligned}
		\end{equation}
		hold on $\tauconeregion$ in the convention of Definition~\ref{def:tau-weight-convention}, using $\taucomparison$ of Definition~\ref{def:tau-comparison} for the comparison. The two differences on the second line vanish on the inner cylinder $|\mu|_A<\tauidradius$. The Levi-Civita connections of $g_{\mathrm{glu}}$ and $g_{\taumodgluexiabiao}$ differ by $O(r_A^{-1}\ell_\tau^{-1})$ in the same norms. The constants may depend on $\tauidradius$, $\epsilon$ and $\taugrowthradi$.
	\end{proposition}
	
	\begin{proof}
		Choose $\theta_\tau$ small. On $\tauconeregion$ one has $r_A\ge\sqrt3\,\scaling|\eta|>\sqrt3\,\scaling\,\tauKsharp$, so after enlarging $\tauKsharp$ the cone is contained in the region of Proposition~\ref{prop:final_GH_structure}\,{\rm(c)} where $\omega_{\mathrm{sm}}=\GHw$. The $g_A$-distance to the discriminant locus is comparable to $r_A$, since the sources lie at bounded $|\eta_*|$ and $|\mu|_A\le2\theta_\tau|\eta|$. The same comparison holds along the whole segment $(t\mu,\eta)$, $0\le t\le1$.
		
		We take the insertion tube to be a fixed neighbourhood of the fixed locus containing both insertions and contained in the common coordinate neighbourhoods with $|\mu|_A<\tauidradius$.
		Off this tube, $\omega_{\mathrm{glu}}=\omega_{\mathrm{sm}}$ and $\omega_{\taumodgluexiabiao}=\omega_{\taumodxiabiao}$ by \eqref{eq:omega-decomp-general} and \eqref{eq:omega-mod-glued}. We compare the two Gibbons--Hawking structures coefficient by coefficient. By Lemma~\ref{lem:tail-radial-connection} and \eqref{eq:model-connection-explicit},
		\[
		\vartheta_j=d\theta_j+\alpha_j-\tfrac13\,d\arg\varphiS,\qquad
		\taucomparison^*\vartheta_{\taumodxiabiao,j}
		=d\theta_j-\tfrac13\,d\arg\varphiS .
		\]
		We have written the pullback explicitly here to emphasise that the change in the moment variables does not alter the model connection. By \eqref{eq:radial-alpha-estimate}, $\alpha_j=O(|\mu|_A|\eta|^{-2})=O(r_A^{-1})$. By the ray decomposition \eqref{eq:GH_coefficients_general_k} and differentiation of \eqref{eq:radial-A-def}, for each order $l\ge0$ of ordinary base differentiation,
		\[
		|\partial^l(V-A)|+|\partial^l(W-3\scaling^2)|
		+|\partial^l A_i|+|\partial^l\alpha_i|\le C_l r_A^{-1-l}.
		\]
		Indeed, a derivative of a ray potential gains a power of $|\eta|^{-1}$ by homogeneity away from its translated ray. In the radial integral a moment derivative can also fall on the linear prefactor, in which case the same bound follows without that prefactor.
		
		Outside $|\mu|_A<2\tauidradius$ the identification is the identity. In the fixed cylinder $|\mu|_A\le2\tauidradius$ the preceding estimates for the change $\mu\mapsto\mu^\sharp$ and its inverse show that both differ from the identity by $O(r_A^{-1})$ with any fixed number of ordinary derivatives. In particular, for the coefficients of $d(\mu^\sharp-\mu)$ we have
		\[
		|\partial^l d(\mu^\sharp-\mu)|\le C_{l,\tauidradius}\,r_A^{-1}\ell_\tau^{-l}.
		\]
		Here $\ell_\tau$ is bounded on the support of the difference. Derivatives of $\chi_{\tauidradius}$ need not gain powers of $r_A^{-1}$. The smoothed weights and their reciprocals have bounded logarithmic derivatives of every positive order in the normalised charts. Indeed on the unbounded part $\taugrowthradifun=|\mu|_A$ and $\ell_\tau\le Cr_A$. On the bounded part the weights are independent of the moment variables near the axis and the inverse coordinate change has bounded derivatives away from it.
		
		The difference of the forms is therefore
		\[
		\begin{aligned}
			\omega_{\mathrm{sm}}-\taucomparison^*\omega_{\taumodxiabiao}
			=d\mu_j\wedge\alpha_j
			+d(\mu_j-\mu^\sharp_j)\wedge\taucomparison^*\vartheta_{\taumodxiabiao,j}
			+\frac{\sqrt{-1}}2\bigl(W-3\scaling^2\bigr)\,d\eta\wedge d\bar\eta .
		\end{aligned}
		\]
		In the flat gauge the model connection consists of the translated angular differentials. The first and last terms have coefficients of order $O(r_A^{-1-l})$ after $l$ ordinary derivatives in the original bundle coordinates, and the middle term has the bound just established. For the complex structures we compare the coframes directly,
		\[
		\zeta_i-\taucomparison^*\zeta_{\taumodxiabiao,i}
		=(V_{ij}-a_{ij})\,d\mu_j+\sqrt{-1}\,\alpha_i
		+a_{ij}\,d(\mu_j-\mu^\sharp_j),\qquad
		\taucomparison^*d\eta=d\eta .
		\]
		Changing to the transported coordinates preserves the bound $C_l r_A^{-1}\ell_\tau^{-l}$, since the change is the identity off a fixed cylinder and has bounded inverse derivatives inside it. Thus the coefficients of the difference in the flat coframe have derivatives of order $l$ bounded by $C_l r_A^{-1}\ell_\tau^{-l}$. The real and imaginary parts of the model coframe have uniformly bounded inverse matrix in flat coordinates. Inverting the coframe matrices to recover $J$ and taking their exterior products to recover $\Omega$ therefore give the second line of \eqref{eq:cone-deformation-estimates}. Contracting the forms with their respective complex structures gives the metric estimate. This covers the complement of the insertion neighbourhoods, including the annulus $\tauidradius\le|\mu|_A\le2\tauidradius$.
		
		On the insertion tube we compare the two gluings of the same ALE block. Here $|\mu|_A<\tauidradius$, so both complex structures and both holomorphic volume forms agree, and we may use a common $dd^c$. On the tail the partition of unity of \eqref{eq:omega-decomp-general} reduces to $\taucutbeta_0\equiv1$. In the common coordinates $(\eta,\coordzeta)$, off the exceptional divisor, \eqref{eq:omega-decomp-general} and \eqref{eq:omega-mod-glued} give
		\[
		\begin{aligned}
			\omega_{\mathrm{glu}}-\omega_{\taumodgluexiabiao}
			=\omega_{\mathrm{sm}}-\omega_{\taumodxiabiao}
			+dd^c\bigl(\chi_{\epsilon,\eta}\,\taugluingF_\eta
			-\chi_{\taumodxiabiao,\epsilon}\,\taugluingF_{\taumodxiabiao}\bigr).
		\end{aligned}
		\]
		To estimate this expression through the divisor we first combine the terms of each potential. By \eqref{eq:psi-perp-quadratic} and \eqref{eq:K-U} a potential for the actual glued form off the divisor is
		\[
		\phi^\parallel+\taugluingP_U+
		(1-\chi_{\epsilon,U})\bigl(\tfrac12\taudistancefun_U+\taugluingQ_U\bigr)
		+\chi_{\epsilon,U}\Phi^{\mathrm{mat}}_{\epsilon,U}.
		\]
		The analogous expression on the model follows from \eqref{eq:psi-mod-quadratic} and \eqref{eq:K-mod}, with $\taugluingQ_{\taumodxiabiao,U}=0$. The difference of the tangential forms is
		\[
		\tfrac{\sqrt{-1}}2\bigl(W(0,\eta)-3\scaling^2\bigr)\,d\eta\wedge d\bar\eta .
		\]
		The constant holomorphic quadratic in \eqref{eq:mod-quadratic-terms} has pluriharmonic real part and may be subtracted from the model potential. The actual coefficient $\taugluingc_U$ in this normalisation is $O(|\eta|^{-1})$ by \eqref{eq:c-c0-correct}. We use \eqref{eq:g-tail-limit} in the form
		\[
		\partial_\eta^j\bigl(\taumetriccoe_{U,k}-1/(18\scaling)\bigr)
		=O(|\eta|^{-1-j}),\qquad j\ge0,
		\]
		including conjugate derivatives.
		
		On a common smaller core both cutoffs equal one. In \eqref{eq:match-guillemin-charts} the logarithms of the squared moduli of the holomorphic factors are then identical, since the unweighted scaled coordinates $\taucoordy_U=\coordzeta/\epsilon$ agree. The basic logarithms and the smooth remainders depend smoothly on the diagonal factors in each scaled resolution chart. Differentiating in the factors along the segment to their constant model values shows that their differences, with all fixed orders of fibre derivatives and $j$ base derivatives, are $O(|\eta|^{-1-j})$. This is uniform on the bounded scaled sets meeting the chain, with $\epsilon$ fixed. The same estimate holds for the difference of the quadratic terms after the pluriharmonic subtraction, since $\taucoordy_{U,1}\taucoordy_{U,2}$ is holomorphic on the resolution. This proves the comparison across the divisor.
		
		On the rest of the tube the normal radius is bounded away from zero for fixed $\epsilon$. The same argument applies to the smooth potentials there. In particular the two cutoffs need not agree. Their difference is the product of $(\taudistancefun_U-\taudistancefun_{\taumodxiabiao,U})/\tauscalingdelta$ and the integral of $\chi'$ along the segment between their two arguments. It and its differentiated expressions have the same decay for fixed $\epsilon$. The remainder has the stronger bounds of \eqref{eq:Q-tail-decay}, with normal derivatives as in the proof of Proposition~\ref{prop:glued-positivity-general}. Thus the difference of the glued forms is $O(|\eta|^{-1})$ with all derivatives on this part as well. Contracting with the common complex structure gives the same estimate for the metrics. Since $\ell_\tau$ is bounded throughout the insertion tube and $|\eta|\asymp r_A$, this gives the first line of \eqref{eq:cone-deformation-estimates}. Taking one more derivative in the uniform charts gives the H\"older estimates, also at the interfaces.
		
		Finally, the difference of the two Levi-Civita connections is a contraction of $g_{\mathrm{glu}}^{-1}$ with the covariant derivative of $g_{\mathrm{glu}}-g_{\taumodgluexiabiao}$ taken with the connection of $g_{\taumodgluexiabiao}$. In the normalised charts the model glued metric and its inverse have uniform bounds with all derivatives, by the product expression on bounded fibre sets and flatness outside the insertion tube. The metric comparison gives the same bounds for the actual inverse for large $\tauKsharp$. In the same charts the connections of $g_{\taumodgluexiabiao}$ and $g_{\tauCYxiabiao}$ differ by $O(\ell_\tau^{-1})$ with the corresponding scaled derivative bounds. Thus taking the derivative with the former connection in place of the latter still gives $O(r_A^{-1}\ell_\tau^{-1})$, as asserted.
	\end{proof}
	
	The transplant is effected through two cutoff functions. Using the same profile $\chi$ as in \eqref{eq:chi-theta-def}, set
	\[
	\chi_{|\eta|}:=1-\chi\bigl(|\eta|/\tauKsharp\bigr),
	\qquad
	\chi_\tau:=\chi\Bigl(\frac{|\mu|_A}{\theta_\tau|\eta|}\Bigr),
	\]
	so that $\chi_{|\eta|}$ vanishes on $\{|\eta|\le\tauKsharp\}$ and equals $1$ on $\{|\eta|\ge2\tauKsharp\}$, while $\chi_\tau$ equals $1$ on $\{|\mu|_A\le\theta_\tau|\eta|\}$ and vanishes on $\{|\mu|_A\ge2\theta_\tau|\eta|\}$. Their derivatives obey
	\begin{equation}\label{eq:cutoff-estimates}
		\bigl|\nabla^{j}\chi_\tau\bigr|+\bigl|\nabla^{j}\chi_{|\eta|}\bigr|
		\le
		C_j\,r_A^{-j}
		\qquad(j\ge1),
	\end{equation}
	on the part of the cone and its wall where the composite cutoff or its derivatives are supported. Indeed $\chi_\tau$ varies only on the wall $\theta_\tau|\eta|\le|\mu|_A\le2\theta_\tau|\eta|$, where $\taugrowthradifun\asymp|\mu|_A\asymp|\eta|\asymp r_A$. For $\theta_\tau\tauKsharp>2\tauidradius$ the entire wall is outside the cylinder of interpolation, so $\taucomparison$ is the identity there. The derivative bounds follow by differentiating the quotient in the flat product coordinates and using the decay of the model metric correction. The other cutoff varies only on the band $\tauKsharp\le|\eta|\le2\tauKsharp$, where it is a function of the flat base variable alone and $r_A\asymp\tauKsharp$ in the cone. The function $\chi_\tau$ is constant near the exceptional divisor.
	
	The solution $\varphi_{MA}$ carries the logarithmically growing term $\taulambda\,\taugrowthfun$. To control the differentiated cutoff terms we subtract a base function before the transplant. With $\tauLeta(\eta)=\tfrac12\log(1+|\eta|^2)$, set on the flat family
	\begin{equation}\label{eq:recentered-solution}
		\check\varphi_{MA}:=\varphi_{MA}-\taulambda\,\tauLeta
		=\taulambda\,\bigl(\taugrowthfun-\tauLeta\bigr)+w .
	\end{equation}
	The subtracted term is constant on each fibre, so $dd^c_{\taumodfibrespace}\check\varphi_{MA}=dd^c_{\taumodfibrespace}\varphi_{MA}$ and the fibrewise identity \eqref{eq:fiber-MA-local} is unchanged, while on the flat family $dd^c\check\varphi_{MA}=dd^c\varphi_{MA}-\taulambda\,dd^c\tauLeta$ with
	\begin{equation}\label{eq:ddc-lambda-L}
		\bigl|\nabla^{j}\bigl(\taulambda\,dd^c\tauLeta\bigr)\bigr|
		\le
		C_j\,\epsilon^{4}\,|\eta|^{-2-j}
		\qquad(j\ge0,\ |\eta|\ge1),
	\end{equation}
	since $\taulambda=O(\epsilon^4)$ and $|\nabla^jdd^c\tauLeta|=O(|\eta|^{-2-j})$. On the cone wall the transported $\taugrowthradifun=|\mu|_A$ is comparable to $|\eta|$. For sufficiently large $\tauKsharp$ the recentered logarithm is therefore bounded there,
	\begin{equation}\label{eq:log-recentering}
		\taugrowthfun-\tauLeta
		=\tfrac12\log\frac{\taugrowthradifun^{2}}{1+|\eta|^{2}}=O(1),
		\qquad
		\bigl|\nabla^{j}(\taugrowthfun-\tauLeta)\bigr|=O\bigl(r_A^{-j}\bigr)\ \ (j\ge1),
	\end{equation}
	while on the intersection of the band with the cone one has $|\taugrowthfun-\tauLeta|\le C(1+\log\tauKsharp)$. Globally $|\nabla^j\taugrowthfun|=O((1+\taugrowthradifun)^{-j})$ for $j\ge1$, since $\taugrowthfun$ is constant near the exceptional chains.
	
	\begin{definition}[The final reference metric]\label{def:final-metric-general}
		On the resolved end $\{|\eta|\ge\tauKsharp\}$, set
		\[
		\taualgPsi:=\taucomparison^*\bigl(\taugauge^*\check\varphi_{MA}\bigr),
		\]
		where the deck-invariant function $\taugauge^*\check\varphi_{MA}$ is first descended to the resolved model end. Put
		\begin{equation}\label{eq:Psi-lift-general}
			\taualgPhi
			:=
			\chi_\tau\,\chi_{|\eta|}\,\taualgPsi,
		\end{equation}
		so that $\operatorname{supp}\taualgPhi\subset\{|\eta|\geq\tauKsharp,\ |\mu|_A\le2\theta_\tau|\eta|\}$, and extend $\taualgPhi$ by zero to the rest of $\widehat{\mathcal{N}}$. The final reference metric is then
		\begin{equation}\label{eq:omega-final}
			\omega_{\mathrm{fin}}
			:=
			\omega_{\mathrm{glu}}+dd^{c}\taualgPhi .
		\end{equation}
	\end{definition}
	
	The function $\taugauge^*\check\varphi_{MA}$ is deck-invariant by Proposition~\ref{prop:mod-final-metric}. Both cutoffs and $\tauLeta$ are $\sigma$-invariant. The conjugation law \eqref{eq:untwisted-S3}, Proposition~\ref{prop:fiber-MA-local}\,{\rm(iii)} and the equivariance of $\taucomparison$ give the $\sigma$-invariance of $\taualgPsi$ and hence of $\omega_{\mathrm{fin}}$. The extension by zero is smooth since the base cutoff vanishes to infinite order at $|\eta|=\tauKsharp$.
	
	\begin{proposition}\label{prop:positivity-final-general}
		After choosing $\tauKsharp$ sufficiently large, the form $\omega_{\mathrm{fin}}$ of Definition~\ref{def:final-metric-general} is everywhere positive definite on $\widehat{\mathcal N}$. Moreover, on the region $\{|\eta|\geq2\tauKsharp,\ |\mu|_A<2\theta_\tau|\eta|\}$ one has, for every $k\ge0$ and $\alpha\in(0,1)$ and in the convention of Definition~\ref{def:tau-weight-convention}, the deviation estimates
		\begin{equation}\label{eq:final-deviation-estimates}
			\begin{aligned}
				\bigl\|\omega_{\mathrm{fin}}-\omega_{\tauCYxiabiao}\bigr\|_{C^{k,\alpha}_{\tau}}&\le C\,r_A^{-1}, &\qquad
				\bigl\|g_{\mathrm{fin}}-g_{\tauCYxiabiao}\bigr\|_{C^{k,\alpha}_{\tau}}&\le C\,r_A^{-1},
			\end{aligned}
		\end{equation}
		where $\omega_{\tauCYxiabiao}$ is the transported model Calabi--Yau metric of Proposition~\ref{prop:mod-final-metric} and $g_{\mathrm{fin}}$, $g_{\tauCYxiabiao}$ are the Riemannian metrics associated with the pairs $(\omega_{\mathrm{fin}},J)$ and $(\omega_{\tauCYxiabiao},J_{\taumodxiabiao})$, and the volume error
		\[
		f_{\mathrm{Vol}}^{\tau}
		:=
		\log\frac{\omega_{\mathrm{fin}}^{3}}{\frac{3\sqrt{-1}}{4}\,\Omega\wedge\overline{\Omega}}
		\]
		satisfies
		\begin{equation}\label{eq:fvol-master}
			\|f_{\mathrm{Vol}}^{\tau}\|_{C^{k,\alpha}_{\tau}}
			\le
			C\,\ell_\tau^{-1}r_A^{-1} .
		\end{equation}
	\end{proposition}
	
	\begin{proof}
		We estimate $dd^c\taualgPhi$ region by region, expanding
		\begin{equation}\label{eq:ddc-Psi-expansion}
			\begin{aligned}
				dd^c\taualgPhi
				=\chi_\tau\chi_{|\eta|}\,dd^c\taualgPsi
				+d(\chi_\tau\chi_{|\eta|})\wedge d^c\taualgPsi
				+d\taualgPsi\wedge d^c(\chi_\tau\chi_{|\eta|})
				+\taualgPsi\,dd^c(\chi_\tau\chi_{|\eta|}).
			\end{aligned}
		\end{equation}
		We use $g_{\tauCYxiabiao}$ pulled back by $\taucomparison$ in all the estimates. The parameters $b,\epsilon,\taugrowthradi$ are fixed, and the constants below are independent of sufficiently large $\tauKsharp$. The variable $\eta$ is holomorphic for both complex structures. Hence $dd^c\tauLeta=dd^c_{J_{\taumodxiabiao}}\tauLeta$, and on a local lift
		\[
		\begin{aligned}
			dd^c_{J_{\taumodxiabiao}}\taualgPsi
			=\taucomparison^*\taugauge^*(dd^c\check\varphi_{MA}),\quad
			\omega_{\tauCYxiabiao}
			=\omega_{\taumodgluexiabiao}
			+dd^c_{J_{\taumodxiabiao}}\taualgPsi+\taulambda\,dd^c\tauLeta .
		\end{aligned}
		\]
		By Proposition~\ref{prop:fiber-MA-local}, \eqref{eq:ddc-log-properties} and \eqref{eq:ddc-lambda-L}, on $\{|\eta|\ge\tauKsharp\}$ and for $\taugrowthradifun\ge2\taugrowthradi$ we have
		\begin{equation}\label{eq:Psi-tilde-estimates}
			\begin{aligned}
				\bigl|\nabla^{j}dd^c_{J_{\taumodxiabiao}}\taualgPsi\bigr|
				&\le
				C_j\bigl(\epsilon^{4}\taugrowthradifun^{-2-j}+\taugrowthradifun^{-2-\delta-j}\bigr)+C_j\epsilon^{4}|\eta|^{-2-j},\\
				\bigl|\nabla^{j}d\taualgPsi\bigr|
				&\le
				C_j\bigl(\epsilon^{4}\taugrowthradifun^{-1-j}+\taugrowthradifun^{-1-\delta-j}\bigr)+C_j\epsilon^{4}|\eta|^{-1-j}
			\end{aligned}
		\end{equation}
		for every $j\ge0$. The first two contributions come from $\taulambda\,\taugrowthfun$ and $w$ by \eqref{eq:w-tail}, the last from the base function $\taulambda\,\tauLeta$. These estimates hold with the product Calabi--Yau connection, since the fibre metric differs from the flat one by $O(\taugrowthradifun^{-2})$ with one further power gained per derivative. On the compact part of the fibre $\{\taugrowthradifun\le2\taugrowthradi\}$ we have $|\nabla^j dd^c_{J_{\taumodxiabiao}}\taualgPsi|+|\nabla^j d\taualgPsi|\le C_j$. Moreover $|\taualgPsi|\le C$ on the entire cone wall by \eqref{eq:log-recentering} and boundedness of $w$, and $|\taualgPsi|\le C(1+\epsilon^4\log\tauKsharp)$ on the intersection of the band with the cone.
		
		We now compare the two operators on the cone. Since $d^cf=-df\circ J$, put
		\[
		P:=(dd^c-dd^c_{J_{\taumodxiabiao}})\taualgPsi
		=-d\bigl(d\taualgPsi\circ(J-J_{\taumodxiabiao})\bigr).
		\]
		This term vanishes on $|\mu|_A<\tauidradius$. On the cone $1+\taugrowthradifun\asymp\ell_\tau\le Cr_A$ and $r_A\asymp|\eta|$, so \eqref{eq:Psi-tilde-estimates} and the compact fibre bounds give $|\nabla^j d\taualgPsi|\le C_j\ell_\tau^{-1-j}$. By Proposition~\ref{prop:cone-model-comparison} and the product rule,
		\[
		|\nabla^j P|
		\le C_j\sum_{p+q=j+1}\ell_\tau^{-1-p}\,r_A^{-1}\ell_\tau^{-q}
		\le C_j r_A^{-1}\ell_\tau^{-2-j}.
		\]
		One further derivative gives the same estimate in the weighted H\"older norms, so
		\[
		\|P\|_{C^{k,\alpha}_\tau}\le C r_A^{-1}\ell_\tau^{-2}.
		\]
		In particular $dd^c\taualgPsi=dd^c_{J_{\taumodxiabiao}}\taualgPsi+P$. On the wall $|\nabla^j P|\le C_jr_A^{-3-j}$. Decreasing the decay exponent $\delta$ in \eqref{eq:w-tail} to at most one if necessary, we may therefore use \eqref{eq:Psi-tilde-estimates} for the actual $dd^c\taualgPsi$ on the wall as well.
		
		Where the composite cutoff vanishes we have $\omega_{\mathrm{fin}}=\omega_{\mathrm{glu}}$, positive by Proposition~\ref{prop:glued-positivity-general}. On the deep cone $\{|\eta|\ge\tauKsharp,\ \chi_\tau=1\}$, where $d\chi_\tau=0$ and $\chi_\tau\chi_{|\eta|}=\chi_{|\eta|}$, write
		\[
		\begin{aligned}
			\omega_{\mathrm{fin}}
			=\chi_{|\eta|}\bigl(\omega_{\mathrm{glu}}+dd^c\taualgPsi\bigr)
			+(1-\chi_{|\eta|})\omega_{\mathrm{glu}}
			+d\chi_{|\eta|}\wedge d^c\taualgPsi
			+d\taualgPsi\wedge d^c\chi_{|\eta|}+\taualgPsi\,dd^c\chi_{|\eta|}.
		\end{aligned}
		\]
		The first bracket rearranges as
		\begin{equation}\label{eq:deep-cone-rearrangement}
			\omega_{\mathrm{glu}}+dd^c\taualgPsi
			=\omega_{\tauCYxiabiao}
			+\bigl(\omega_{\mathrm{glu}}-\omega_{\taumodgluexiabiao}\bigr)
			-\taulambda\,dd^c\tauLeta+P .
		\end{equation}
		For positivity we evaluate on $(v,Jv)$ with $|v|_{g_{\taumodgluexiabiao}}=1$. By Proposition~\ref{prop:mod-final-metric} there is $c_0>0$ independent of $\tauKsharp$ such that
		\[
		\omega_{\tauCYxiabiao}(v,Jv)
		=\omega_{\tauCYxiabiao}(v,J_{\taumodxiabiao}v)
		+\omega_{\tauCYxiabiao}\bigl(v,(J-J_{\taumodxiabiao})v\bigr)
		\ge c_0-Cr_A^{-1}.
		\]
		Here we used Proposition~\ref{prop:cone-model-comparison} and the uniform equivalence of the two model metrics. Thus $Jv$ is bounded and \eqref{eq:ddc-lambda-L} and the bound on $P$ give
		\[
		(\omega_{\mathrm{glu}}+dd^c\taualgPsi)(v,Jv)
		\ge c_0-C\tauKsharp^{-1}-C\epsilon^4\tauKsharp^{-2}.
		\]
		Also $\omega_{\mathrm{glu}}(v,Jv)=g_{\mathrm{glu}}(v,v)\ge1-C\tauKsharp^{-1}$. The terms on the second line of the expansion of $\omega_{\mathrm{fin}}$ are supported on the band and bounded by
		\[
		C\tauKsharp^{-1}\sup_{\tauconeregion}|d\taualgPsi|
		+C\bigl(1+\epsilon^4\log\tauKsharp\bigr)\tauKsharp^{-2}
		\le C(\epsilon)\tauKsharp^{-1}
		\]
		by \eqref{eq:cutoff-estimates}, \eqref{eq:Psi-tilde-estimates} and the compact fibre bounds. For $\tauKsharp$ large the first bracket evaluated on $(v,Jv)$ is at least $c_0/2$. The two terms in the convex combination thus have a common positive lower bound, which absorbs the remaining errors.
		
		On the wall $\theta_\tau|\eta|\le|\mu|_A\le2\theta_\tau|\eta|$, the quantities $\taugrowthradifun,|\eta|,r_A$ and $\ell_\tau$ are all comparable. In particular $\taugrowthradifun\ge2\taugrowthradi$ for $\tauKsharp$ large. By \eqref{eq:cutoff-estimates}, the differential of the composite cutoff is $O(r_A^{-1})$ and its $dd^c$ is $O(r_A^{-2})$. Indeed, for either cutoff $f$ the additional term $-d(df\circ(J-J_{\taumodxiabiao}))$ is $O(r_A^{-3})$ on the wall with a further power gained per derivative, and it vanishes identically for the base cutoff. This includes the terms $d\chi_\tau\wedge d^c\chi_{|\eta|}$ and $d\chi_{|\eta|}\wedge d^c\chi_\tau$ where the band meets the wall. By \eqref{eq:log-recentering} and \eqref{eq:Psi-tilde-estimates}, the four terms in \eqref{eq:ddc-Psi-expansion} give
		\[
		\begin{aligned}
			|dd^c\taualgPhi|
			&\le C(\epsilon^4r_A^{-2}+r_A^{-2-\delta})
			+2C r_A^{-1}(\epsilon^4r_A^{-1}+r_A^{-1-\delta})
			+C|\taualgPsi|r_A^{-2}\\
			&\le C(\epsilon)r_A^{-2}\le C(\epsilon)\tauKsharp^{-2}.
		\end{aligned}
		\]
		The recentered potential is bounded also on the part of the wall in the band. Since $g_{\mathrm{glu}}$ has a uniform positive lower bound relative to $g_{\taumodgluexiabiao}$ on the cone, $\omega_{\mathrm{fin}}$ remains positive there for $\tauKsharp$ large. This covers all regions and proves positivity.
		
		We next prove \eqref{eq:final-deviation-estimates}. On the region in question $\chi_{|\eta|}=1$, and the definitions of $\omega_{\mathrm{fin}}$ and $\omega_{\tauCYxiabiao}$ together with \eqref{eq:recentered-solution} give
		\begin{equation}\label{eq:deviation-formula}
			\begin{aligned}
				\omega_{\mathrm{fin}}-\omega_{\tauCYxiabiao}
				&=
				\bigl(\omega_{\mathrm{glu}}-\omega_{\taumodgluexiabiao}\bigr)
				-\taulambda\,dd^c\tauLeta+P
				-\bigl(1-\chi_\tau\bigr)\,dd^c\taualgPsi\\
				&\quad
				+d\chi_\tau\wedge d^c\taualgPsi
				+d\taualgPsi\wedge d^c\chi_\tau
				+\taualgPsi\,dd^c\chi_\tau .
			\end{aligned}
		\end{equation}
		The first two terms are bounded by $Cr_A^{-1}$ in $C^{k,\alpha}_\tau$ by Proposition~\ref{prop:cone-model-comparison} and \eqref{eq:ddc-lambda-L}, the weight $r_A\ell_\tau^j$ absorbing the contribution $\epsilon^4|\eta|^{-2-j}$ of the second. The term $P$ has the stronger bound $O(r_A^{-1}\ell_\tau^{-2})$ in the same norms. The remaining terms are supported on the wall within the region in question, where $\taugrowthradifun\asymp|\eta|\asymp r_A\asymp\ell_\tau$. By \eqref{eq:Psi-tilde-estimates} we have $|\nabla^j dd^c\taualgPsi|\le C_jr_A^{-2-j}$ there. The cross terms and the last term obey the same bound by \eqref{eq:cutoff-estimates} and the wall bound for $|\taualgPsi|$. Multiplication by $r_A\ell_\tau^j$ leaves a bounded quantity, and one further derivative in the normalised charts gives the H\"older bound. This proves the form estimate in \eqref{eq:final-deviation-estimates}. The metric estimate follows from
		\[
		\begin{aligned}
			g_{\mathrm{fin}}-g_{\tauCYxiabiao}
			=(\omega_{\mathrm{fin}}-\omega_{\tauCYxiabiao})(\,\cdot\,,J\,\cdot\,)
			+\omega_{\tauCYxiabiao}(\,\cdot\,,(J-J_{\taumodxiabiao})\,\cdot\,)
		\end{aligned}
		\]
		and the complex structure estimate of Proposition~\ref{prop:cone-model-comparison}.
		
		For the volume error \eqref{eq:fvol-master} we again argue region by region. On the deep cone the weight $\ell_\tau$ can be unbounded, so the deviation estimate alone does not give the required gain of $\ell_\tau^{-1}$. We record the Gibbons--Hawking volume identity of Theorem~\ref{thm:gh-ansatz},
		\[
		\GHw^3=(W/\det V)\,\tfrac{3\sqrt{-1}}4\,\Omega\wedge\overline{\Omega}.
		\]
		With $V=A+v$ the linearised Calabi--Yau relation \eqref{eq:linearized_CY_general_k} gives $W/\det V-1=-\det v/\det V$. On the cone away from the insertion tube the ray estimates in the proof of Proposition~\ref{prop:cone-model-comparison} give $v=O(r_A^{-1})$ with differentiated bounds, hence
		\begin{equation}\label{eq:GH-log-quadratic-cone}
			\bigl\|\log\bigl(W/\det V\bigr)\bigr\|_{C^{k,\alpha}_{\tau}}\le Cr_A^{-2},
		\end{equation}
		which is $O(\ell_\tau^{-1}r_A^{-1})$ since $\ell_\tau\le Cr_A$ on the support.
		
		On the deep cone $\{\chi_\tau=\chi_{|\eta|}=1\}$ we split according to the fibre radius. On $\{\taugrowthradifun\le2\taugrowthradi\}$ the weight $\ell_\tau$ is bounded. Decomposing by \eqref{eq:mod-final-CY} gives
		\begin{equation}\label{eq:fvol-decomposition}
			f_{\mathrm{Vol}}^{\tau}
			=
			\log\frac{\omega_{\mathrm{fin}}^{3}}{\omega_{\tauCYxiabiao}^{3}}
			+
			\log\frac{\Omega_{\taumodxiabiao}\wedge\overline{\Omega}_{\taumodxiabiao}}{\Omega\wedge\overline{\Omega}}
		\end{equation}
		where the second term vanishes on $|\mu|_A<\tauidradius$ and is $O(r_A^{-1})$ in $C^{k,\alpha}_\tau$ throughout the bounded fibre region by \eqref{eq:cone-deformation-estimates} and the model volume identity. The first term is $O(r_A^{-1})$ in the same norms by \eqref{eq:final-deviation-estimates}, since the ratio of the top powers is uniformly close to one with all the indicated derivatives. As $\ell_\tau$ is bounded here, this gives the required estimate.
		
		On $\{\taugrowthradifun\ge2\taugrowthradi\}$ both insertions vanish, since the cylinder $|\mu|_A<2\tauidradius$ maps onto itself, $2\tauidradius<\taugrowthradi/2$ and $\taucomparison$ is the identity outside it. Thus $\omega_{\mathrm{glu}}=\GHw$, $\omega_{\taumodgluexiabiao}=\omega_{\taumodxiabiao}$ and $\omega_{\mathrm{fin}}=\GHw+dd^c\taualgPsi$. Writing
		\[
		f_{\mathrm{Vol}}^{\tau}
		=
		\log\frac{W}{\det V}
		+
		\log\frac{\bigl(\GHw+dd^{c}\taualgPsi\bigr)^{3}}{\GHw^{3}},
		\]
		only the second term requires attention. In the comparison convention we have $\GHw=\omega_{\taumodxiabiao}+\mathcal E$, with $\mathcal E=O(r_A^{-1})$, and $dd^c\taualgPsi=O(\ell_\tau^{-2})$ by \eqref{eq:Psi-tilde-estimates} and the bound for $P$, both in $C^{k,\alpha}_\tau$. We claim that
		\[
		\log\frac{(\GHw+dd^c\taualgPsi)^3}{\GHw^3}
		=\taucomparison^*\taugauge^*
		\log\frac{(\omega_{\tauflatxiabiao}+dd^c\check\varphi_{MA})^3}
		{\omega_{\tauflatxiabiao}^3}
		+O(r_A^{-1}\ell_\tau^{-2})
		\quad\text{in }C^{k,\alpha}_\tau .
		\]
		Indeed, put $B=\omega_{\taumodxiabiao}$ and $H=dd^c_{J_{\taumodxiabiao}}\taualgPsi$ in this calculation. The two logarithms compare the pairs $(B+\mathcal E,H+P)$ and $(B,H)$. We use real two-forms, since the complex structures need not agree. The segment $B+tH$ joins the flat background to $\omega_{\tauCYxiabiao}-\taulambda\,dd^c\tauLeta$, so it is uniformly positive for $J_{\taumodxiabiao}$ by \eqref{eq:ddc-lambda-L} and Proposition~\ref{prop:mod-final-metric}. Thus for $0\le s,t,u\le1$ the top power of $B+s\mathcal E+tH+uP$ is bounded below by a fixed positive multiple of $B^3$ for $\tauKsharp$ large. Indeed the perturbation $s\mathcal E+uP$ is uniformly $O(r_A^{-1})$. To remove $P$ from the numerator, integrate
		\[
		\frac{d}{du}\log\frac{(B+\mathcal E+H+uP)^3}{B^3}
		=3\,\frac{(B+\mathcal E+H+uP)^2\wedge P}{(B+\mathcal E+H+uP)^3}
		\]
		from zero to one. The resulting error is $O(r_A^{-1}\ell_\tau^{-2})$ in $C^{k,\alpha}_\tau$ by the estimate for $P$ and the uniform lower bound for the denominator relative to $B^3$.
		
		For the remaining difference put $M=B+s\mathcal E+tH$. By the fundamental theorem of calculus the difference is the integral over the unit square of
		\[
		\partial_s\partial_t\log\frac{M^3}{B^3}
		=6\,\frac{M\wedge\mathcal E\wedge H}{M^3}
		-9\,\frac{M^2\wedge\mathcal E}{M^3}\,
		\frac{M^2\wedge H}{M^3}.
		\]
		Each quotient denotes a ratio of top forms. The denominators relative to $B^3$ are bounded away from zero and their reciprocals have bounded derivatives in the normalised charts. Each differentiated summand contains a factor of $\mathcal E$ and one of $H$, possibly differentiated. Their respective bounds $O(r_A^{-1})$ and $O(\ell_\tau^{-2})$ prove the claimed estimate, including the H\"older seminorm.
		
		On the flat side \eqref{eq:flat-CY-identity} and the flat background volume identity give $\omega_{\tauflatxiabiao,CY}^3=\omega_{\tauflatxiabiao}^3$ off the insertion region. Since $\omega_{\tauflatxiabiao,\mathrm{glu}}=\omega_{\tauflatxiabiao}$ there, we obtain
		\[
		\log\frac{\bigl(\omega_{\tauflatxiabiao}+dd^{c}\check\varphi_{MA}\bigr)^{3}}{\omega_{\tauflatxiabiao}^{3}}
		=
		\log\frac{\bigl(\omega_{\tauflatxiabiao,CY}-\taulambda\,dd^{c}\tauLeta\bigr)^{3}}{\omega_{\tauflatxiabiao,CY}^{3}}
		=
		O\bigl(\epsilon^{4}|\eta|^{-2}\bigr),
		\]
		with one power of $|\eta|^{-1}$ gained per base derivative. Indeed the two forms in the middle ratio have identical fibre parts by \eqref{eq:flat-splitting} and the construction of $\varphi_{MA}$. Their top power ratio is exactly $(\omega_{\mathrm{ba}}-\taulambda\,dd^c\tauLeta)/\omega_{\mathrm{ba}}$, a function of the base alone. Since $|\eta|\asymp r_A$ here, the transported term is $O(\epsilon^4r_A^{-2})$ in $C^{k,\alpha}_\tau$. Collecting the three contributions gives
		\[
		\bigl\|f_{\mathrm{Vol}}^{\tau}\bigr\|_{C^{k,\alpha}_{\tau}}
		\le
		C\bigl(r_A^{-2}+\epsilon^{4}r_A^{-2}+r_A^{-1}\ell_\tau^{-2}\bigr)
		\le
		C\,\ell_\tau^{-1}r_A^{-1}
		\qquad\text{on }\{\chi_\tau=\chi_{|\eta|}=1\},
		\]
		where we used $1\le\ell_\tau\le Cr_A$.
		
		On the wall within the region $|\eta|\ge2\tauKsharp$ we have $\chi_{|\eta|}=1$ and, for $\tauKsharp$ large, $\omega_{\mathrm{glu}}=\GHw$. Hence $\omega_{\mathrm{fin}}=\GHw+dd^c(\chi_\tau\taualgPsi)$ and
		\[
		f_{\mathrm{Vol}}^{\tau}
		=
		\log\frac{W}{\det V}
		+
		\log\frac{\omega_{\mathrm{fin}}^{3}}{\GHw^{3}}.
		\]
		All of $|\eta|$, $r_A$ and $\ell_\tau$ are mutually comparable on the wall, and the terms in the expansion \eqref{eq:ddc-Psi-expansion} obey
		\[
		\bigl|\nabla^{j}\bigl(\chi_\tau\,dd^{c}\taualgPsi\bigr)\bigr|
		+
		\bigl|\nabla^{j}\bigl(d\chi_\tau\wedge d^{c}\taualgPsi+d\taualgPsi\wedge d^{c}\chi_\tau\bigr)\bigr|
		\le
		C_j\bigl(\epsilon^{4}r_A^{-2-j}+r_A^{-2-\delta-j}\bigr)
		\]
		and
		\[
		\bigl|\nabla^{j}\bigl(\taualgPsi\,dd^{c}\chi_\tau\bigr)\bigr|
		\le
		C_j\,r_A^{-2-j},
		\]
		by \eqref{eq:cutoff-estimates}, \eqref{eq:Psi-tilde-estimates} and the bound $|\taualgPsi|\le C$. Multiplication by $\ell_\tau^j\asymp r_A^j$ leaves $O(r_A^{-2})$, and the same holds for the H\"older seminorm. Since the background is uniformly positive with bounded derivatives in these charts, $\log(\omega_{\mathrm{fin}}^3/\GHw^3)=O(r_A^{-2})$ in $C^{k,\alpha}_\tau$ on the wall. Together with \eqref{eq:GH-log-quadratic-cone} this gives
		\[
		\bigl\|f_{\mathrm{Vol}}^{\tau}\bigr\|_{C^{k,\alpha}_{\tau}}
		\le
		Cr_A^{-2}
		=
		O\bigl(\ell_\tau^{-1}r_A^{-1}\bigr)
		\qquad\text{on }\{0<\chi_\tau<1\}.
		\]
		The deep cone and the wall exhaust the stated region. The derivative estimates hold up to their common boundary by the smooth cutoff formulas. For the seminorm of the weighted tensor one can either use one further derivative locally or work in the slightly enlarged charts across the boundary, where the two pointwise bounds have the same weight. This proves \eqref{eq:fvol-master}.
	\end{proof}
	
	\section{Crepant resolution of the \texorpdfstring{$\sigma$}{sigma}-quotient and metric surgery}\label{sec:sigma-resolution-general}
	The involution $\sigma$ normalises $\langle\tau\rangle$, hence descends to an involution of $\mathcal N/\langle\tau\rangle$, which lifts to an involution $\hat\sigma$ of the crepant resolution $\widehat{\mathcal N}$ exchanging the two exceptional curve classes $[\divisortaua],[\divisortaub]$ of Proposition \ref{prop:hol-resol-id}. The metric $\omega_{\mathrm{fin}}$ of Definition \ref{def:final-metric-general} is $\hat\sigma$-invariant. The goal of this section is to construct a crepant resolution of the quotient $\widehat{\mathcal N}/\langle\hat\sigma\rangle$, to transplant the K\"ahler metric $\omega_{\mathrm{fin}}$ to the resolution by a gluing construction, and to correct the volume-form error of the glued metric by solving the Monge--Amp\`ere equation fibrewise, in parallel with \S\ref{sec:tau-resolution-general}. Since the quotient $\widehat{\mathcal N}/\langle\hat\sigma\rangle$ maps birationally onto $\mathcal N/S_3$, the present step completes the resolution of the $S_3$-quotient of $\mathcal N$.
	
	Let $\Pi:=\operatorname{Fix}(\sigma)\subset\mathcal N$ be the fixed locus of the involution on the covering space, lying over the fixed line
	\begin{equation}\label{eq:fixed-line-sigma}
		\fixsigma:=\{(\mu_1,\mu_2,\eta)\in\mathbb R^2\times\mathbb C:\ \mu_1=\mu_2,\ \eta=0\}
	\end{equation}
	of the base involution $\sigma_B$, and let
	\[
	\widehat\Pi:=\operatorname{Fix}(\hat\sigma)\subset\widehat{\mathcal N}
	\]
	be the fixed locus of the lifted involution. It will be shown in \S\ref{subsec:Fix-sigma-geometry-general} that $\widehat\Pi$ is the proper transform of $\Pi$, a smooth curve whose components are computed explicitly there. The quotient $\widehat{\mathcal N}/\langle\hat\sigma\rangle$ is smooth off the image of $\widehat\Pi$ and has transverse $A_1$ singularities along it, and the crepant resolution is performed by the fibrewise minimal resolution of the $A_1$ surface along the curve, as summarized in Proposition \ref{prop:sigma-resolution-summary}. The metric surgery then proceeds as in \S\ref{sec:tau-resolution-general}. We glue in the Eguchi--Hanson metric in a tube around $\widehat\Pi$ and then solve the fibrewise Monge--Amp\`ere equation on the conical regions over the two ends of $\fixsigma$. The eigen-coordinate systems adapted to these steps are constructed in \S\ref{subsec:Fix-sigma-geometry-general}.
	
	The preceding metric surgery leaves the complex structure $J$ and the holomorphic volume form $\Omega$ on the covering space $\mathcal N$ as in Proposition~\ref{prop:N_GH_structure}. The form $\Omega$ is $\tau$-invariant, hence descends to the regular part of $\mathcal N/\langle\tau\rangle$, and since $\pi_\tau$ is crepant, it extends to a nowhere vanishing holomorphic volume form $\widehat\Omega$ on $\widehat{\mathcal N}$. The holomorphic charts constructed in \S\ref{sec:GH_ansatz} therefore remain available. The metric associated with $\omega_{\mathrm{fin}}$ differs from $g_{\mathrm{sm}}$ only inside the resolved tube around $\Sigma$ and through the fibrewise Monge--Amp\`ere correction $\taualgPhi$ of \S\ref{subsec:asymptotic-MA-general}, supported in
	\[
	\{|\eta|\ge\tauKsharp,\ |\mu|_A\le2\theta_\tau|\eta|\}.
	\]
	In particular $\omega_{\mathrm{fin}}=\omega_{\mathrm{glu}}$ on $\{|\eta|<\tauKsharp\}$. Along the tails of the fixed line $\fixsigma$, away from the fibre over the origin and outside the vertex surgery balls, we have $\omega_{\mathrm{fin}}=\GHw$. Taking the opening sufficiently small and the inner radius sufficiently large, we may work with this same Gibbons--Hawking structure on conical neighbourhoods of both ends. Near the fibre over the origin, where $\widehat\Pi$ crosses the exceptional chains of $\pi_\tau$, the earlier ALE-$A_2$ gluing of \S\ref{subsec:ALE-gluing-general} enters and we use the smooth metric $\omega_{\mathrm{fin}}$ on the first resolution.
	
	\subsection{The geometry of \texorpdfstring{$\Pi$}{Pi} and gluing the Eguchi--Hanson metric along \texorpdfstring{$\widehat\Pi$}{Pi-hat}}\label{subsec:Fix-sigma-geometry-general}
	
	The resolution $\pi_\tau$ is nontrivial only over the image of $\Sigma$, which projects to the axis $\fixtau$. Since the fixed line $\fixsigma$ of \eqref{eq:fixed-line-sigma} meets $\fixtau$ only at the origin, the resolution is an isomorphism in a neighbourhood of the image of every point of $\Pi$ away from the fibre over the origin, and $\hat\sigma$ coincides there with the descended involution. Indeed a fixed orbit there contains a point $P$ with $\sigma P=\tau^jP$, so that $P$ is fixed by the reflection $\tau^{-j}\sigma$. The three translates of $\Pi$ are disjoint away from this fibre. The analysis can therefore be carried out on the covering space $\mathcal N$ by transporting the coordinate charts by $\tau$ and making the resulting tensors invariant under this action. Over the origin we shall distinguish the two cases $3\nmid k_0$ and $3\mid k_0$, according to whether we are at a vertex or over a regular point of the base.
	
	Moreover, the three reflections of $S_3$ are conjugate under $\langle\tau\rangle$. The braid relation $\sigma\tau\sigma=\tau^2$ gives
	\[
	\tau\sigma\tau^{-1}=\tau^2\sigma,\qquad \tau^2\sigma\tau^{-2}=\tau\sigma,
	\]
	so that
	\[
	\operatorname{Fix}(\tau^2\sigma)=\tau\,\Pi,\qquad \operatorname{Fix}(\tau\sigma)=\tau^2\Pi,
	\]
	lying over the other two reflection axes $\tau_B(\fixsigma)=\{\mu_2=0,\ \eta=0\}$ and $\tau_B^2(\fixsigma)=\{\mu_1=0,\ \eta=0\}$ of the planar $S_3$-action \eqref{eq:base_S3_global}. It therefore suffices to treat $\sigma$. The analogous statements for $\tau\sigma$ and $\tau^2\sigma$ follow by transport under $\tau$.
	
	We now describe the topology of $\Pi$ together with the holomorphic coordinate models of its components. The discussion follows the fibrewise description of the $S_3$-action of Proposition \ref{prop:S3_fiber_action} and the vertex charts of \S\ref{subsec:GH_holomorphic_vertex_equivariant_smoothing}. Since $\sigma_B$ exchanges the copies at $\pm\eta_*$ in pairs, $\Pi$ is contained in the part of $\mathcal N$ over the plane $\{\eta=0\}$ of the copy $\mathfrak D_0$ when $k_0\ge1$, and over the regular plane $\{\eta=0\}$ when $k_0=0$. Suppose first $k_0\ge1$. Over a point of $\fixsigma$ lying in a region $H_\alpha$ of the copy, the fibre of $\pi$ is a free $\mathbb T^2$-orbit, on which \eqref{eq:sigma_fibre_parity} reads $\sigma(\lambda_1,\lambda_2)=\bigl((-1)^{v_\alpha^1}\lambda_2,\ (-1)^{v_\alpha^2}\lambda_1\bigr)$. A fixed point exists if and only if $v_\alpha^1\equiv v_\alpha^2\pmod 2$, and then the fixed set in the fibre is the circle $\{\lambda_1=(-1)^{v_\alpha^1}\lambda_2\}$. Every region met by $\fixsigma$ is $\sigma_B$-invariant, the line being fixed pointwise, and the relation $\sigma^2=\mathrm{id}$, which reads $v_\alpha\equiv\mathcal A_\sigma v_{\sigma(\alpha)}\pmod 2$ by the proof of Proposition \ref{prop:S3_fiber_action}, then forces $v_\alpha^1\equiv v_\alpha^2$. Thus a fixed circle exists over every region point of $\fixsigma$.
	
	On an open diagonal edge or ray contained in $\fixsigma$ the surviving circle is acted on freely. Indeed, in the chart of Lemma~\ref{lem:vertex_chart_isomorphism} at the adjacent positive vertex this stratum is given by $\mathfrak z_1^+=\mathfrak z_2^+=0$, $\mathfrak z_0^+\ne0$, and $\sigma$ changes the sign of $\mathfrak z_0^+$ by Proposition~\ref{prop:vertex_S3_normal_form}\,{\rm(ii)}. Over a node of the copy lying on $\fixsigma$ the fibre is a single point, automatically fixed. These are precisely the $\sigma$-vertices of Definition~\ref{def:special_vertices} in the copy at $0$.
	
	The itinerary of $\fixsigma$ through $\mathfrak D_0$ is read off the explicit formulas of Proposition \ref{prop:Gamma_geometry}. We parametrise the line by its diagonal coordinate
	\[
	\fixsigmacoord\longmapsto(\fixsigmacoord,\fixsigmacoord,0)\in\fixsigma,
	\]
	so that $\fixsigmacoord$ is the common value $\mu_1=\mu_2$ of the two moment coordinates, that is, a coordinate on the mirror diagonal of the moment plane. A node $p^{(1)}_{i,j}$ or $p^{(2)}_{i,j}$ lies on $\fixsigma$ if and only if $i=j$, so the nodes on $\fixsigma$ are exactly the points
	\begin{equation*}
		p^{(1)}_{i,i}=\bigl(k_0-3i-1,\ k_0-3i-1\bigr)\ \ (2i\le k_0-1),
		\quad
		p^{(2)}_{i,i}=\bigl(k_0-3i-2,\ k_0-3i-2\bigr)\ \ (2i\le k_0-2).
	\end{equation*}
	A bounded edge lies on $\fixsigma$ if and only if it is one of the diagonal edges $e^{\mathrm d}_{i,i}$. A noncompact ray lies on $\fixsigma$ if and only if $k_0$ is odd and it is the ray $\rho^{\mathrm d}_{(k_0-1)/2}$. A bounded region met by $\fixsigma$, being $\sigma_B$-invariant, is dual to an interior lattice point of $\triangle_{k_0}$ on its diagonal symmetry axis, hence is one of the hexagons
	\[
	\hexregion_i,\qquad 2i\le k_0-3,
	\]
	where $\hexregion_i$ denotes the bounded open region of the plane $\{\eta=0\}$ dual to the interior lattice point $(i+1,i+1)$. Its northeast and southwest corners on $\fixsigma$ are the negative node $p^{(2)}_{i,i}$ and the positive node $p^{(1)}_{i+1,i+1}$, and $\fixsigma$ crosses $\hexregion_i$ along the diagonal joining these two nodes. We omit the straightforward verification of these combinatorial statements, all read off the explicit formulas of Proposition \ref{prop:Gamma_geometry}. Thus, travelling along $\fixsigma$ from the northeast, one meets the corner region $\alpha_0$, the corner node $Q_0=p^{(1)}_{0,0}$, and then, alternating, the diagonal edges $e^{\mathrm d}_{i,i}$ and the diagonals of the hexagons $\hexregion_i$. The last node is $p^{(1)}_{(k_0-1)/2,(k_0-1)/2}$ for $k_0$ odd, beyond which $\fixsigma$ coincides with the discriminant ray, and is $p^{(2)}_{(k_0-2)/2,(k_0-2)/2}$ for $k_0$ even, beyond which $\fixsigma$ lies in the unbounded region dual to the boundary lattice point $(k_0/2,k_0/2)$.
	
	For later use we record the values of the sign on the regions met by $\fixsigma$. Starting from $v_{\alpha_0}\equiv(k_0,k_0)\pmod 2$ on the corner region (Proposition \ref{prop:S3_fiber_action}), the sign rule \eqref{eq:sigma_edge_rule_statement} gives, inductively along $\fixsigma$,
	\begin{equation}\label{eq:sigma-sign-along-L}
		v_{\hexregion_i}\equiv(\sigmasign_i,\sigmasign_i)\pmod 2,
		\qquad
		\sigmasign_i\equiv k_0+i+1\pmod 2,
	\end{equation}
	and $v\equiv(k_0/2,k_0/2)\pmod2$ on the last unbounded region if $k_0$ is even. Indeed, to go from one stable region to the next, detour round the intervening diagonal edge on one side. The two crossings are of the horizontal and vertical classes and add $(1,1)$ modulo two. For $k_0=3q>0$ the central hexagon thus has sign $k_0+q=4q\equiv0\pmod 2$, so that the action on its fibres is sign-free. The common value $\sigmasign_i$ is also the sign of the normal form of Proposition \ref{prop:vertex_S3_normal_form}\,{\rm(ii)} at either endpoint $\sigma$-vertex of $\hexregion_i$, the stable region at those vertices being $\hexregion_i$ itself. It is in this form that the sign enters the eigen-line model \eqref{eq:sigma-fixed-line-vertex} below.
	
	Assembling the fibres computed above, $\Pi$ is the disjoint union of the following components. First, over the closed diagonal of each hexagon $\hexregion_i$ there is a bounded component $\Pi_i$. Over the open diagonal the fixed circles form an open annulus, and approaching either endpoint the circles collapse to the vertex point, so $\Pi_i$ is homeomorphic to a $2$-sphere. At each endpoint, the vertex coordinates of Lemma \ref{lem:vertex_chart_isomorphism}, put in the normal form of Proposition \ref{prop:vertex_S3_normal_form}\,{\rm(ii)}, present the component as the eigen-line
	\begin{equation}\label{eq:sigma-fixed-line-vertex}
		\Pi\cap\mathcal W_p=\{\mathfrak z^\pm_0=0,\ \mathfrak z^\pm_1=(-1)^{\sigmasign_i}\mathfrak z^\pm_2\},
	\end{equation}
	an affine line through the vertex point. The line lies entirely in the chart since the product $\mathfrak z^\pm_0\mathfrak z^\pm_1\mathfrak z^\pm_2=\eta$ vanishes on it. The vertex neighbourhood $\mathcal W_p$ contains the strata over the whole adjacent region, so the eigen-line covers the component minus the opposite endpoint. On the overlap of the two endpoint charts, an open annulus in the component, the two tangential coordinates of \eqref{eq:sigma-fixed-line-vertex} are reciprocal up to a nonzero constant. Indeed their weights under the diagonal circle are opposite, so their product restricts to a nonzero invariant holomorphic function on this annulus and is therefore constant. In particular the coordinate in the first chart tends to infinity at the point omitted from it. The signs at the two endpoints coincide, both being $\sigmasign_i$ by \eqref{eq:sigma-sign-along-L}. The component is therefore $\mathbb C\cup_{\mathbb C^*}\mathbb C$, that is, $\Pi_i\cong\mathbb P^1$.
	
	The northeast component $\Pi_{NE}$ over the ray $\{\fixsigmacoord\ge k_0-1\}$ is capped at the corner vertex $Q_0$. The vertex neighbourhood at $Q_0$ contains the whole unbounded region $\alpha_0$, so the whole component is the eigen-line \eqref{eq:sigma-fixed-line-vertex} in that single chart, the sign being the common value $k_0$ of $v_{\alpha_0}$, and $\Pi_{NE}\cong\mathbb C$. When $k_0$ is even, the southwest component $\Pi_{SW}$ over the ray $\{\fixsigmacoord\le1-k_0/2\}$, capped at the negative vertex $p^{(2)}_{(k_0-2)/2,(k_0-2)/2}$, is likewise the eigen-line in the negative vertex chart there, and $\Pi_{SW}\cong\mathbb C$. When $k_0$ is odd, the southwest end of $\fixsigma$ coincides with the discriminant ray and contributes no component.
	
	The fixed locus is a smooth complex curve. Being the fixed locus of a holomorphic involution it is a smooth submanifold, and since $\sigma^*\Omega=\Omega$, at a fixed point the eigenvalues of the action on $T^{1,0}\mathcal N$ are $\pm1$ with product $1$, the only nontrivial possibility being $(-1,-1,+1)$, so it is purely one-dimensional.
	
	For $k_0=0$ the plane at zero is regular and the sign is even. There is one component $\Pi_0$ over the entire line, with circle fibres $\lambda_1=\lambda_2$. The real part of the primitive of $(\zeta_1+\zeta_2)/2$ restricted to this curve has derivative $\tfrac12\sum_{i,j}V_{ij}\ge\scaling$ in $\fixsigmacoord$. The restricted form is closed by \eqref{eq:gh-holomorphic} and has period $2\pi\sqrt{-1}$ on each circle. Exponentiation therefore identifies $\Pi_0$ with $\mathbb C^*$.
	
	Finally we record where $\Pi$ meets $\Sigma$. The common fixed points of $\sigma$ and $\tau$ lie over $\fixsigma\cap\fixtau=\{(0,0,0)\}$. For $3\nmid k_0$ the origin is a node of $\mathfrak D_0$ and the fibre over it is the vertex point, while for $3\mid k_0$ the origin fibre is a smooth $T^2$, whose $\tau$-fixed points are the three diagonal $3$-torsion points by \eqref{eq:tau_fibre_global}, lying on the fixed circle of $\sigma$ since the sign is even on the central hexagon by \eqref{eq:sigma-sign-along-L} and on the regular plane when $k_0=0$. The component of $\Pi$ passing over the origin is called the central component. For $k_0=3q\ge3$ it is the bounded component $\Pi_{q-1}$, the diagonal of the central hexagon $\hexregion_{q-1}$ passing through the origin (Remark \ref{rem:origin_mod3_strong}). For $k_0=0$ it is $\Pi_0$. For $3\nmid k_0$ it is the unique component through the origin vertex, namely $\Pi_{q-1}$ when $k_0=3q+1\ge4$, the origin vertex being its southwest endpoint, $\Pi_q$ when $k_0=3q+2\ge5$, its northeast endpoint, $\Pi_{NE}$ when $k_0=1$, and $\Pi_{SW}$ when $k_0=2$.
	
	Next we construct the eigen-coordinate systems of $\sigma$ at the $\sigma$-vertices, in parallel with Lemma \ref{lem:w-global}.
	
	\begin{lemma}[The $\sigma$-eigen-coordinates at the $\sigma$-vertices]\label{lem:sigma-eigen-vertex}
		Let $p$ be a $\sigma$-vertex of the copy $\mathfrak D_0$, and let $\mathfrak z^\pm_j$ be the normal-form vertex coordinates at $p$ of Proposition \ref{prop:vertex_S3_normal_form}\,{\rm(ii)}, whose sign we write $(-1)^{\sigmasign_p}$, $\sigmasign_p$ being the common value of $v_\alpha$ on the stable region at $p$. At the endpoint vertices of a hexagon $\hexregion_i$ this is $\sigmasign_i$ of \eqref{eq:sigma-sign-along-L}. Set
		\[
		u_p:=\mathfrak z^\pm_1+(-1)^{\sigmasign_p}\mathfrak z^\pm_2,\qquad v_p:=\mathfrak z^\pm_1-(-1)^{\sigmasign_p}\mathfrak z^\pm_2 .
		\]
		Then the following hold.
		\begin{enumerate}
			\item[\rm (i)] The restrictions to $\Pi$ are $u_p|_\Pi=2\mathfrak z^\pm_1|_\Pi$ and $v_p|_\Pi\equiv\mathfrak z^\pm_0|_\Pi\equiv0$.
			\item[\rm (ii)] The triple obeys the transformation laws
			\begin{equation}\label{eq:sigma-eigen-vertex-laws}
				\sigma^*(u_p,v_p,\mathfrak z^\pm_0)=(u_p,-v_p,-\mathfrak z^\pm_0),\qquad \sigma^*\eta=-\eta,
			\end{equation}
			and the chart equation becomes $\eta=\tfrac14(-1)^{\sigmasign_p}\,\mathfrak z^\pm_0\,(u_p^2-v_p^2)$.
			\item[\rm (iii)] The volume identity
			\begin{equation}\label{eq:sigma-eigen-vertex-wedge}
				du_p\wedge dv_p\wedge d\mathfrak z^\pm_0=2(-1)^{\sigmasign_p}\,\Omega
			\end{equation}
			holds on $\mathcal W_p$.
		\end{enumerate}
		In particular, $(u_p,v_p,\mathfrak z^\pm_0)$ is a holomorphic coordinate system on $\mathcal W_p$, and $\Pi\cap\mathcal W_p=\{v_p=\mathfrak z^\pm_0=0\}$ is the $u_p$-axis. The $\tau$-images of this construction give the analogous eigen-coordinate systems at the $\tau\sigma$- and $\tau^2\sigma$-vertices, cf.\ Proposition \ref{prop:vertex_S3_normal_form}\,{\rm(iv)}.
	\end{lemma}
	
	\begin{proof}
		The transformation laws and the product equation follow by substitution in Proposition~\ref{prop:vertex_S3_normal_form}\,{\rm(ii)}. The determinant in the last two vertex variables is $-2(-1)^{\sigmasign_p}$. Thus \eqref{eq:vertex_jacobian} gives \eqref{eq:sigma-eigen-vertex-wedge}.
	\end{proof}
	
	We now turn to the neighbourhood of the fibre over the origin, where $\Pi$ meets $\Sigma$ and the resolution $\pi_\tau$ is not an isomorphism. Suppose first that $3\nmid k_0$, so that the origin is a node of the copy $\mathfrak D_0$, the origin vertex of Definition \ref{def:special_vertices}. This is the positive vertex $p^{(1)}_{q,q}$ when $k_0=3q+1$, and the negative vertex $p^{(2)}_{q,q}$ when $k_0=3q+2$ (Remark \ref{rem:origin_mod3_strong}). Since $\tau$ has its transverse $A_2$ singularity along $\Sigma$, the quotient has an $A_2$ singularity at the image of the origin vertex, resolved by the exceptional chain $\divisortaua\cup\divisortaub$ of Proposition \ref{prop:hol-resol-id}, and the image of $\Pi$ passes through the singular point. We now describe the lift of $\sigma$ in the middle chart at the node.
	
	At the origin vertex, put the vertex coordinates $\mathfrak z^\pm_j$ in the simultaneous normal form of Proposition \ref{prop:vertex_S3_normal_form}\,{\rm(iii)}, the sign being $+$ or $-$ according to the type of the vertex, and define the $\varpi$-combinations
	\begin{equation}\label{eq:origin-vertex-w}
		\mathfrak w^\pm_j:=\mathfrak z^\pm_0+\varpi^j\mathfrak z^\pm_1+\varpi^{2j}\mathfrak z^\pm_2,
		\qquad j=0,1,2,
	\end{equation}
	in parallel with Lemma \ref{lem:w-global}. The normal form gives
	\begin{equation}\label{eq:origin-vertex-w-laws}
		\tau^*(\mathfrak w^\pm_0,\mathfrak w^\pm_1,\mathfrak w^\pm_2)=(\mathfrak w^\pm_0,\varpi\mathfrak w^\pm_1,\varpi^2\mathfrak w^\pm_2),
		\qquad
		\sigma^*(\mathfrak w^\pm_0,\mathfrak w^\pm_1,\mathfrak w^\pm_2)=-(\mathfrak w^\pm_0,\mathfrak w^\pm_2,\mathfrak w^\pm_1),
	\end{equation}
	in particular $\Pi\cap\mathcal W_p=\{\mathfrak w^\pm_0=0,\ \mathfrak w^\pm_1+\mathfrak w^\pm_2=0\}$. The triple $(\mathfrak w^\pm_0,\mathfrak w^\pm_1,\mathfrak w^\pm_2)$ is a $\tau$-eigen-frame for the same holomorphic structure as the $w$-charts of Proposition~\ref{prop:hol-frame-ALE-general}. We can compute the middle chart of the resolution in this frame. Indeed the change of eigen-coordinates identifies the two quotient germs and their reduced singular loci. It therefore lifts to the blow-ups along these loci, giving the same crepant resolution. This argument also applies if the change of frame involves higher order terms in the normal coordinates.
	
	\begin{lemma}[The origin middle chart for $3\nmid k_0$]\label{lem:origin-middle-chart}
		Suppose $3\nmid k_0$. In the middle chart of the $\tau$-resolution of the origin-vertex chart, with coordinates
		\[
		\mathfrak x=\frac{(\mathfrak w^\pm_1)^2}{\mathfrak w^\pm_2},\qquad \mathfrak y=\frac{(\mathfrak w^\pm_2)^2}{\mathfrak w^\pm_1},
		\]
		so that the exceptional chain over the origin vertex is charted by $\divisortaua=\{\mathfrak y=0\}$ and $\divisortaub=\{\mathfrak x=0\}$ meeting at the node, the lifted involution reads
		\[
		\hat\sigma^*(\mathfrak x,\mathfrak y,\mathfrak w^\pm_0)=(-\mathfrak y,-\mathfrak x,-\mathfrak w^\pm_0).
		\]
		Set
		\[
		u_0:=\mathfrak x-\mathfrak y,\qquad v_0:=\mathfrak x+\mathfrak y.
		\]
		Then $(\mathfrak w^\pm_0,u_0,v_0)$ is a holomorphic coordinate system on a neighbourhood of the node in $\widehat{\mathcal N}$,
		\begin{equation}\label{eq:origin-middle-sigma}
			\hat\sigma^*(\mathfrak w^\pm_0,u_0,v_0)=(-\mathfrak w^\pm_0,\ u_0,\ -v_0),
			\qquad
			\widehat\Pi=\{v_0=0,\ \mathfrak w^\pm_0=0\},
		\end{equation}
		so $\widehat\Pi$ crosses the exceptional chain at the node as a smooth curve with tangential eigen-coordinate $u_0$, on which $u_0=-2\mathfrak w^\pm_1$. Moreover $\hat\sigma$ exchanges the two exceptional curves and fixes no point of the chain other than the node. The volume identity
		\begin{equation}\label{eq:origin-middle-wedge}
			d\mathfrak w^\pm_0\wedge du_0\wedge dv_0=18(\varpi-\varpi^2)\,\widehat\Omega
		\end{equation}
		holds on the middle chart.
	\end{lemma}
	
	\begin{proof}
		The law of $\hat\sigma$ follows from \eqref{eq:origin-vertex-w-laws} by substitution into $\mathfrak x=(\mathfrak w^\pm_1)^2/\mathfrak w^\pm_2$, $\mathfrak y=(\mathfrak w^\pm_2)^2/\mathfrak w^\pm_1$. The fixed-point equations are $\mathfrak w^\pm_0=0$ and $\mathfrak x+\mathfrak y=0$, a smooth curve through the node. On $\Pi\cap\mathcal W_p=\{\mathfrak w^\pm_0=0,\ \mathfrak w^\pm_1+\mathfrak w^\pm_2=0\}$ one has $\mathfrak x=-\mathfrak w^\pm_1$ and $\mathfrak y=\mathfrak w^\pm_1$, so the proper transform of $\Pi$ is the same curve, and $u_0=-2\mathfrak w^\pm_1$ is a coordinate on it. For the volume identity, \eqref{eq:vertex_jacobian} gives $d\mathfrak w^\pm_0\wedge d\mathfrak w^\pm_1\wedge d\mathfrak w^\pm_2=3(\varpi-\varpi^2)\,\Omega$ by the linear change \eqref{eq:origin-vertex-w}, while $d\mathfrak w^\pm_1\wedge d\mathfrak w^\pm_2=\frac13\,d\mathfrak x\wedge d\mathfrak y$ and $du_0\wedge dv_0=2\,d\mathfrak x\wedge d\mathfrak y$. The identity descends to the resolution, $\Omega$ extending to $\widehat\Omega$ by crepantness, and its nondegeneracy shows that $(\mathfrak w^\pm_0,u_0,v_0)$ is a coordinate system. For the remaining assertion, on $\divisortaua=\{\mathfrak y=0\}$ the fixed-point equations read $\mathfrak x=-\mathfrak y=0$, the node. The same holds on $\divisortaub$.
	\end{proof}
	
	Suppose now that $3\mid k_0$, which must be treated separately. For $k_0=3q>0$ the origin is the barycentre of the central hexagon of $\mathfrak D_0$, hence regular by Remark~\ref{rem:origin_mod3_strong}. For $k_0=0$ the whole plane $\{\eta=0\}$ is regular. In both cases the fibre over the origin is a smooth $T^2$, its three $\tau$-fixed points are the diagonal $3$-torsion, and we call them the hexagonal points of $\Sigma$. They lie on the fixed circle of $\sigma$ in the fibre, hence on the central component. We use the adapted frame of $\topoU_\alpha^{(0)}$ from \S\ref{subsec:global_T2_S3}, applying the same construction at the regular value $\eta_*=0$ for $k_0=0$. The region is invariant under both planar parts of \eqref{eq:base_S3_global}, so $\tau(\alpha)=\sigma(\alpha)=\alpha$ and no chart change enters the laws \eqref{eq:tau_fibre_global}, \eqref{eq:sigma_fibre_parity}. The sign is even. Indeed it is zero for $k_0=0$, while for $k_0=3q>0$ the central hexagon is $\hexregion_{q-1}$ with $v_{\hexregion_{q-1}}\equiv(k_0+q,k_0+q)=(4q,4q)\equiv0\pmod2$ by \eqref{eq:sigma-sign-along-L}. Writing the adapted fibre coordinates additively as $\lambda_j=e^{\sqrt{-1}\theta_j}$, the fibre parts of $\tau$ and $\sigma$ therefore read
	\begin{equation}\label{eq:origin-ball-gauge}
		\tau(\theta_1,\theta_2)\equiv(-\theta_1-\theta_2, \theta_1),\quad
		\sigma(\theta_1,\theta_2)\equiv(\theta_2,\theta_1),\qquad
		\pmod{2\pi\mathbb Z^2},
	\end{equation}
	with the base maps $\tau_B$ and $\sigma_B$ of \eqref{eq:base_S3_global} respectively. Throughout we fix
	\[
	\mathfrak O:=\{(\mu,\eta)\in B:\ r_A<\varepsilon_0\}\subset\topoU_\alpha^{(0)},
	\qquad
	r_A=\bigl(a_{ij}\mu_i\mu_j+3\scaling^2|\eta|^2\bigr)^{1/2},
	\]
	with $r_A$ the $g_A$-distance to the origin and $\varepsilon_0>0$ chosen once and for all smaller than the $g_A$-distance from the origin to the discriminant locus. In this frame the hexagonal points are the three constant sections valued in the diagonal $3$-torsion, and $\operatorname{Fix}(\sigma)\cap\pi^{-1}(\mathfrak O)$ is $\{\theta_1=\theta_2\}$ over $\fixsigma$, the germ of the central component.
	
	To cover the fibres over $\mathfrak O$ by charts centred at the three fixed points, we read the linear expressions \eqref{eq:origin-ball-gauge} on the universal cover $\mathbb R^2$ of the fibre $\mathbb T^2=\mathbb R^2/2\pi\mathbb Z^2$, whose global coordinates $(\theta_1,\theta_2)$, still with $\lambda_j=e^{\sqrt{-1}\theta_j}$, we call the \emph{absolute coordinates}. On $\mathbb R^2$ the fibre part of $\tau$ has the unique fixed point $(0,0)$. On $\mathbb T^2$ the fixed-point condition relaxes to $\tau(\theta)-\theta\in2\pi\mathbb Z^2$, with the three solutions
	\[
	\Theta_i:=\tfrac{2\pi(i-1)}3\,(1,1)\pmod{2\pi\mathbb Z^2},
	\qquad i=1,2,3,
	\]
	representing the diagonal $3$-torsion, i.e.\ the hexagonal points. Equip the fibre with the flat metric induced by the reference metric,
	\[
	g_0=a^{ij}\,\mathrm d\theta_i\otimes\mathrm d\theta_j
	=\frac1{3\scaling}\bigl(2\,\mathrm d\theta_1^2+2\,\mathrm d\theta_1\mathrm d\theta_2+2\,\mathrm d\theta_2^2\bigr),
	\qquad (a^{ij}):=(a_{ij})^{-1},
	\]
	which is invariant under the fibre parts of both $\tau$ and $\sigma$, the lattice matrices of \eqref{eq:lattice_maps_AC} being the contragredients of the base maps preserving $a_{ij}\mu_i\mu_j$.
	
	\begin{lemma}[The fixed-point balls]\label{lem:origin-fibre-balls}
		Fix $\rho_\Theta\in\bigl(\frac{2\sqrt6\,\pi}{9\sqrt\scaling},\ \frac{\sqrt2\,\pi}{2\sqrt\scaling}\bigr)$. Then
		\begin{enumerate}
			\item[\rm (i)] The three geodesic balls $B_{g_0}(\Theta_i,\rho_\Theta)$, $i=1,2,3$, cover the fibre $\mathbb T^2$.
			\item[\rm (ii)] Each $B_{g_0}(\Theta_i,\rho_\Theta)$ embeds injectively into the coordinate square
			\[
			\{(\theta_1,\theta_2)\in\mathbb R^2:\ |\theta_k-\Theta_{i,k}|<\pi,\ k=1,2\}.
			\]
			\item[\rm (iii)] The translates in $\mathbb R^2$ of the lifted ball, $B_{g_0}(\Theta_i+2\pi m,\rho_\Theta)$, $m\in\mathbb Z^2$, are pairwise disjoint, each lying in the corresponding translate of that coordinate square.
		\end{enumerate}
	\end{lemma}
	
	\begin{proof}
		In absolute coordinates the ball of radius $\rho$ is the elliptic disc $\{(\Delta\theta_1)^2+\Delta\theta_1\Delta\theta_2+(\Delta\theta_2)^2<\frac32\scaling\rho^2\}$, $\Delta\theta_k:=\theta_k-\Theta_{i,k}$. In the principal coordinates $X=\Delta\theta_1+\Delta\theta_2$, $Y=\Delta\theta_1-\Delta\theta_2$ this reads $X^2/(2\scaling\rho^2)+Y^2/(6\scaling\rho^2)<1$, whose projection to either $\theta_k$-axis has half-length $\sqrt{2\scaling}\,\rho$ by Lagrange multipliers. Thus the strict upper bound on $\rho_\Theta$ puts the closure of each lifted ball inside its square. The corresponding squares for a fixed centre are disjoint under distinct lattice translations, which proves {\rm(iii)}. For {\rm(i)}, on the universal cover the translates of the three fixed points form a triangular lattice, with shortest vectors $\pm\tfrac{2\pi}3(1,1)$, $\pm\tfrac{2\pi}3(1,-2)$ and $\pm\tfrac{2\pi}3(-2,1)$ of length $a=\tfrac{2\sqrt2\,\pi}{3\sqrt\scaling}$. The plane is tiled by the equilateral triangles of side $a$ having these lattice points as vertices, and every point of such a triangle is within distance $a/\sqrt3$ of one of its vertices, the maximum being attained at the circumcenter. Hence every point of $\mathbb R^2$ lies within distance $a/\sqrt3=\frac{2\sqrt6\,\pi}{9\sqrt\scaling}$ of some lattice point, so the balls cover $\mathbb T^2$ precisely for $\rho_\Theta$ larger than this value.
	\end{proof}
	
	We next introduce relative coordinates on the three charts. Under the trivialisation \eqref{eq:origin-ball-gauge}, identify $\pi^{-1}(\mathfrak O)\cong\mathfrak O\times\mathbb T^2$ and set
	\[
	\mathcal U_i:=\mathfrak O\times B_{g_0}(\Theta_i,\rho_\Theta),
	\qquad i=1,2,3.
	\]
	Since $\tau_B,\sigma_B$ preserve $\mathfrak O$ while the fibre parts of $\tau,\sigma$ fix each centre $\Theta_i$ and preserve $g_0$, every $\mathcal U_i$ is $\tau$- and $\sigma$-invariant, and the three charts cover $\pi^{-1}(\mathfrak O)$ by Lemma \ref{lem:origin-fibre-balls}\,{\rm(i)}. On $\mathcal U_i$ use the relative coordinates $\theta_k^{(i)}:=\theta_k-\Theta_{i,k}$ centred at the fixed point. The local realization of $\tau$ is
	\[
	\tau^{(i)}(\theta^{(i)}):=\tau\bigl(\Theta_i+\theta^{(i)}\bigr)+2\pi m^{(i)}-\Theta_i,
	\]
	with the fibre part of $\tau$ read on the absolute cover, where $m^{(i)}\in\mathbb Z^2$ is the lattice translation bringing the image back to the centre, unique by Lemma \ref{lem:origin-fibre-balls}\,{\rm(iii)}. Since $\tau(\Theta_i)=\Theta_i-2\pi(i-1,0)$ there, one has $m^{(i)}=(i-1,0)$. Thus the three local expressions coincide, $\tau^{(i)}(\theta_1,\theta_2)=(-\theta_1-\theta_2,\ \theta_1)$, although their realizations on the absolute cover differ. For $\sigma$ the same recipe needs no compensation, its fibre part fixing each $\Theta_i$ exactly, so $n^{(i)}=(0,0)$ and $\sigma^{(i)}(\theta_1,\theta_2)=(\theta_2,\ \theta_1)$. On each connected component of an overlap the relative coordinates satisfy $\theta^{(j)}=\theta^{(i)}+\Theta_i-\Theta_j+2\pi m_{ij}$ for a constant $m_{ij}\in\mathbb Z^2$.
	
	We take $\varepsilon_0$ small enough that $\mathfrak O\subset\mathCr$ avoids the planes over $\mathS_\pm$, which is possible since $3\mid k_0$. The corrected forms $\tilde\zeta_j$ of \S\ref{subsec:Sigma-geometry-general} are smooth here, and we define the $\tau$-eigen-combinations
	\begin{equation}\label{eq:origin-xi}
		\xi_1:=\tilde\zeta_0+\varpi\,\tilde\zeta_1+\varpi^2\tilde\zeta_2,
		\qquad
		\xi_2:=\tilde\zeta_0+\varpi^2\tilde\zeta_1+\varpi\tilde\zeta_2,
	\end{equation}
	the same closed $(1,0)$-forms as in Lemma \ref{lem:eigen-function-tail}. By the cylinder laws \eqref{eq:S3-cylinder-laws}, with $\mathk$ even since $0\notin\mathS_\pm$ when $3\mid k_0$, they obey
	\[
	\tau^*\xi_1=\varpi\,\xi_1,\qquad \tau^*\xi_2=\varpi^2\xi_2,\qquad \sigma^*\xi_1=\xi_2,\qquad \sigma^*\xi_2=\xi_1 .
	\]
	Each $\mathcal U_i$ is contractible. Indeed, $\mathfrak O$ is an ellipsoid and the fibre ball lifts to an elliptical disc by Lemma~\ref{lem:origin-fibre-balls}. Thus the functions
	\begin{equation}\label{eq:origin-primitives}
		\coordzeta_k^{(i)}(p):=\int_{\Theta_i}^{p}\xi_k,
		\qquad k=1,2,
	\end{equation}
	are well defined and holomorphic, with base point the point over the origin of angle $\Theta_i$. On the component of the overlap with the tube of $\Sigma$ containing that point, they agree with the primitives of \eqref{eq:zeta-radial} by their common normalization. On other overlaps the primitives of a given form differ by constants on each connected component. Pulling back the differentials and evaluating at the common fixed point gives
	\begin{equation}\label{eq:origin-local-S3}
		\begin{aligned}
			&(\tau^{(i)})^*\coordzeta_1^{(i)}=\varpi\,\coordzeta_1^{(i)},\qquad (\tau^{(i)})^*\coordzeta_2^{(i)}=\varpi^2\coordzeta_2^{(i)};\\
			&\sigma^*\coordzeta_1^{(i)}=\coordzeta_2^{(i)},\qquad \sigma^*\coordzeta_2^{(i)}=\coordzeta_1^{(i)},\qquad \sigma^*\eta=-\eta .
		\end{aligned}
	\end{equation}
	The map $(\eta,\coordzeta_1^{(i)},\coordzeta_2^{(i)})$ is a local biholomorphism by \eqref{eq:xi-wedge}. For fixed $\eta$, the two combinations in \eqref{eq:origin-xi} recover the integrals of $\tilde\zeta_1,\tilde\zeta_2$ along the slice, since $\tilde\zeta_0=-\tilde\zeta_1-\tilde\zeta_2$ there. Their real parts separate moment coordinates by strict positivity of $V$ on the convex slice, and their imaginary parts separate the points of the lifted fibre disc. This proves injectivity. The transformation laws now give
	\[
	\operatorname{Fix}(\tau)\cap\mathcal U_i=\{\coordzeta_1^{(i)}=\coordzeta_2^{(i)}=0\}=\Sigma\cap\mathcal U_i,
	\qquad
	\operatorname{Fix}(\sigma)\cap\mathcal U_i=\{\coordzeta_1^{(i)}=\coordzeta_2^{(i)},\ \eta=0\}.
	\]
	
	\begin{lemma}[The three origin charts and their blow-up coordinates]\label{lem:origin-chart-triple}
		Let $3\mid k_0$ {\rm(}including $k_0=0${\rm)}, and let $\mathcal U_i$ and $\coordzeta_k^{(i)}$ be as above.
		\begin{enumerate}
			\item[\rm (i)] The $\tau$-resolution of Proposition \ref{prop:hol-resol-id}, applied to the eigen-coordinates $(\coordzeta_1^{(i)},\coordzeta_2^{(i)})$, replaces the point of the quotient over $\Theta_i$ by the exceptional chain $\mathcal E_{i,1}\cup\mathcal E_{i,2}$. Near its node, the chain is charted by the intermediate coordinates
			\[
			s^{(i)}:=\frac{(\coordzeta_1^{(i)})^2}{\coordzeta_2^{(i)}},
			\qquad
			t^{(i)}:=\frac{(\coordzeta_2^{(i)})^2}{\coordzeta_1^{(i)}},
			\qquad
			\mathcal E_{i,1}=\{t^{(i)}=0\},\quad\mathcal E_{i,2}=\{s^{(i)}=0\},
			\]
			matching the ordering of Proposition \ref{prop:hol-resol-id}, and we set
			\[
			u^{(i)}:=s^{(i)}+t^{(i)},
			\qquad
			v^{(i)}:=s^{(i)}-t^{(i)} .
			\]
			\item[\rm (ii)] The induced involution exchanges the two exceptional curves and fixes only the node. We have
			\[
			\hat\sigma^*\bigl(u^{(i)},v^{(i)},\eta\bigr)=\bigl(u^{(i)},-v^{(i)},-\eta\bigr),
			\]
			so $\widehat\Pi$ crosses the chain at the node as the smooth curve $\{v^{(i)}=0,\ \eta=0\}$, with tangential eigen-coordinate $u^{(i)}$ and normal eigen-coordinates $(v^{(i)},\ \eta)$.
			\item[\rm (iii)] The three unresolved charts cover $\pi^{-1}(\mathfrak O)$. Their primitives differ by translations on each connected component of an overlap. The three middle charts on the resolution give neighbourhoods of the respective nodes of the exceptional chains.
			\item[\rm (iv)] The volume identity
			\begin{equation}\label{eq:origin-charts-wedge}
				d\eta\wedge du^{(i)}\wedge dv^{(i)}=-18(\varpi-\varpi^2)\,\widehat\Omega
			\end{equation}
			holds on the resolved chart.
		\end{enumerate}
	\end{lemma}
	
	\begin{proof}
		For {\rm(ii)}, $\sigma^*s^{(i)}=t^{(i)}$ and $\sigma^*t^{(i)}=s^{(i)}$ by \eqref{eq:origin-local-S3}, and on the fixed curve $\coordzeta_1^{(i)}=\coordzeta_2^{(i)}=:w$, $\eta=0$, one has $s^{(i)}=t^{(i)}=w$, whence $u^{(i)}=2w$ remains a smooth coordinate through the node. {\rm(iii)} is Lemma \ref{lem:origin-fibre-balls}\,{\rm(i)} together with the equality of the differentials of the primitives on each overlap. The middle chart at each node is the chart in {\rm(i)}. For {\rm(iv)}, \eqref{eq:xi-wedge} gives $d\eta\wedge d\coordzeta_1^{(i)}\wedge d\coordzeta_2^{(i)}=3(\varpi-\varpi^2)\,\Omega$, while $ds^{(i)}\wedge dt^{(i)}=3\,d\coordzeta_1^{(i)}\wedge d\coordzeta_2^{(i)}$ and $du^{(i)}\wedge dv^{(i)}=-2\,ds^{(i)}\wedge dt^{(i)}$. The identity descends to the resolution, $\Omega$ extending to $\widehat\Omega$ by crepantness.
	\end{proof}
	
	We now turn to the tails of $\Pi$. Put
	\begin{equation}\label{eq:sigma-pm-coordinates}
		\mu^\pm:=\mu_1\pm\mu_2,
		\qquad
		\theta^\pm:=\frac{\theta_1\pm\theta_2}{2},
	\end{equation}
	so that $\fixsigma=\{\mu^-=0,\ \eta=0\}$, the diagonal coordinate of \S\ref{subsec:Fix-sigma-geometry-general} is $\fixsigmacoord=\mu^+/2$ along it, and the mirror surface of the base involution is
	\begin{equation}\label{eq:mirror-surface}
		\mirrorsigma:=\{\mu^-=0\}=\{\mu_1=\mu_2\}.
	\end{equation}
	
	When $k_0\ge1$ the northeast component $\Pi_{NE}$ has a single tail, over the ray $\{\fixsigmacoord\ge\sigmatailradi\}$ of $\fixsigma$, and when $k_0$ is even the southwest component $\Pi_{SW}$ has another, over $\{\fixsigmacoord\le-\sigmatailradi\}$. When $k_0=0$ the central component $\Pi_0$ has both. Here $\sigmatailradi>0$ is chosen so large that the two rays $\{|\fixsigmacoord|\ge\sigmatailradi\}$ of $\fixsigma$ contain no node of $\mathfrak D_0$. On the northeast ray the distance to the discriminant grows linearly with $\fixsigmacoord$. On the southwest ray the situation is different. Every southwest diagonal ray is parallel to $\fixsigma$, and its distance from $\fixsigma$ is independent of the point sufficiently far out along the ray. For even $k_0$ these distances are all positive, so that a tube of fixed transverse radius about the southwest tail still lies in the regular part. For odd $k_0$ one of the rays coincides with the southwest end of $\fixsigma$, and there is no tail of $\Pi$ there. When the component has a capping vertex, the vertex chart already covers that component, as seen above. The point of introducing logarithmic coordinates on its tail is to have a product neighbourhood of uniform radius at infinity, exactly as in Lemma~\ref{lem:eigen-function-tail}.
	
	As in the $\tau$-analysis, we first put the connection in a form adapted to the integration of the corrected $(1,0)$-forms. The action of $\tau$ permutes the three northeast rays among themselves, and likewise the three southwest rays. We make the construction on $\fixsigma$ and transport it to the other two lines. For the connection we shall work on the whole of a small conical region on either end, including the southwest region for odd $k_0$, since the comparison of the metrics will be needed there as well. It is only in constructing the primitives that we restrict to the tubes which meet $\Pi$.
	
	To describe the part of the connection which has to be retained on the southwest end, recall from \eqref{eq:noncompact_rays_explicit} that in the copy over $\eta_*$ the southwest diagonal rays lie on the lines
	\[
	\mu^-=k_{\eta_*}-1-2r,\qquad \eta=\eta_*,\qquad 0\le r\le k_{\eta_*}-1.
	\]
	Complete each such ray to its entire line. We denote by $\potentiala^{\mathrm d}_\infty$ the sum of their full-line potentials, namely
	\begin{equation}\label{eq:SW-centre-potential}
		\potentiala^{\mathrm d}_\infty(\mu^-,\eta)
		:= \sum_{\eta_*\in\mathS}\ \sum_{r=0}^{k_{\eta_*}-1}
		\frac{1}{2\rho^*_r(\mu^-,\eta)},
	\end{equation}
	where
	\[
	\rho^*_r(\mu^-,\eta)^{2}
	= \bigl(\mu^- - (k_{\eta_*}-1-2r)\bigr)^{2}
	+ 2\scaling\,|\eta-\eta_*|^{2}.
	\]
	
	The dependence of $\rho^*_r$ on $\eta_*$ is understood in each summand. If there are no rays the sum is zero. In the notation of \eqref{eq:GH_coefficients_general_k}, integration along the whole line gives the factor $1/(2\rho^*_r)$. It is important here that the whole sum is independent of $\mu^+$. On the two ends put
	\begin{equation}\label{eq:sigma-tail-model-data}
		(V^0,W^0)=
		\begin{cases}
			(A,3\scaling^2) &\text{on the northeast end},\\
			(A+\potentiala^{\mathrm d}_\infty E_{\mathrm d},
			3\scaling^2+2\scaling\potentiala^{\mathrm d}_\infty)&\text{on the southwest end},
		\end{cases}
	\end{equation}
	and
	$$
	M:=V-V^0,\quad N:=W-W^0 .
	$$
	Here and in the proof below the cone can be taken of the form $|\mu^-|+|\eta|<c|\mu^+|$, with $c$ fixed sufficiently small and $|\mu^+|$ sufficiently large. The conical regions used in the next two subsections are taken inside slightly larger regions of this form.
	
	On the northeast end all the sources are at distance comparable to $|\mu^+|$ or greater. On the southwest end the difference of a ray potential and its full-line potential is the negative of the potential of the complementary half-line, which is now at distance at least $c'|\mu^+|$. All the other rays have the latter property as well. Thus $M,N$, first defined over the regular part, extend smoothly across all the lines in the cone, and
	\begin{equation}\label{eq:sigma-regular-remainder}
		|\partial^j M|+|\partial^j N|\le C_j(1+|\mu^+|)^{-1-j},\qquad j\ge0 .
	\end{equation}
	Indeed each derivative of the line kernel gains one power of the distance, and integration of a bound $C_j(|\mu^+|+s)^{-2-j}$ along a half-line gives the stated estimate. Bounded edges give the same bound. By linearity the pair $(M,N)$ satisfies both equations of \eqref{eq:gh-integrability}, now on the whole cone.
	
	\begin{lemma}\label{lem:sigma-tail-connection}
		Let $\vartheta$ be the $S_3$-covariant connection of \eqref{eq:connection_average}, in the gauge of Lemma~\ref{lem:tail-radial-connection}. On the restriction of the original torus bundle to the regular part of either cone there is a $\sigma$-covariant connection $\vartheta^0$ with curvature $\curvatureF(V^0,W^0)$ such that
		\begin{equation}\label{eq:radial-sigma-tail-gauge}
			\vartheta_i=\vartheta_i^0+\alpha_i,\qquad
			\alpha_i=\sqrt{-1}\,\bigl(A_i\,d\eta-\bar A_i\,d\bar\eta\bigr).
		\end{equation}
		More precisely, on the mirror surface $\mirrorsigma$ put
		\begin{equation}\label{eq:radial-sigma-a-def}
			\breve a_i(\mu^+,\eta)=
			\int_{\pm\infty}^{\mu^+}\frac{\partial}{\partial\eta}
			\frac{M_{i1}+M_{i2}}{2}\Bigl(\frac s2,\frac s2,\eta\Bigr)\,ds,
		\end{equation}
		with lower limit $+\infty$ on the northeast end and $-\infty$ on the southwest end. With $\mu_L=(\mu^+/2,\mu^+/2)$ set
		\begin{equation}\label{eq:radial-sigma-A-def}
			A_i(\mu,\eta)=\breve a_i(\mu^+,\eta)
			+\int_0^1(\mu-\mu_L)_k\,\frac{\partial M_{ik}}{\partial\eta}
			\bigl((1-\varrho)\mu_L+\varrho\mu,\eta\bigr)\,d\varrho .
		\end{equation}
		Then $A_i$ and $\alpha_i$ are smooth on the full cone, with
		\begin{equation}\label{eq:radial-sigma-alpha-estimate}
			A_i=O\bigl((1+|\mu^+|)^{-1}\bigr),\qquad
			\alpha_i=O\bigl((1+|\mu^+|)^{-1}\bigr)
		\end{equation}
		and one further power gained by each derivative in the base variables. The connection $\vartheta^0$ is flat on the northeast cone. On the southwest cone its half-sum is flat and the curvature of its half-difference is the transverse monopole curvature of the full lines. The prescriptions on the other two reflection lines are the $\tau$-transports of these.
	\end{lemma}
	
	\begin{proof}
		Write a base point in the coordinates $(\mu^+,\mu^-,\eta)$ of \eqref{eq:sigma-pm-coordinates}, and set
		\[
		f_i^-:=\frac{\partial_\eta M_{i1}-\partial_\eta M_{i2}}2,
		\qquad
		f_i^+:=\frac{\partial_\eta M_{i1}+\partial_\eta M_{i2}}2 .
		\]
		For each $i$, the $\mu$-gradient system $\frac{\partial A_i}{\partial\mu_j}=\frac{\partial M_{ij}}{\partial\eta}$ is compatible by the first equation of \eqref{eq:gh-integrability}. In these coordinates it reads $\partial_{\mu^-}A_i=f_i^-$ and $\partial_{\mu^+}A_i=f_i^+$. The first equation is solved by the integral in \eqref{eq:radial-sigma-A-def}, the segment from $\mu_L$ to $\mu$ being the radial homotopy in the transverse direction from the mirror surface. The second equation then reduces to the boundary condition $\partial_{\mu^+}\breve a_i=f_i^+|_{\mu^-=0}$ on the mirror surface, because $\partial_{\mu^+}f_i^-=\partial_{\mu^-}f_i^+$ by the first integrability equation. For $i=1$ the boundary condition is precisely the definition \eqref{eq:radial-sigma-a-def}, and the $\sigma_B$-covariance $M(\sigma_Bp)=\mathcal A_\sigma M(p)\mathcal A_\sigma$ gives $f_2^+|_{\mu^-=0}(\mu^+,\eta)=-f_1^+|_{\mu^-=0}(\mu^+,-\eta)$, hence the case $i=2$ and the equivariance law
		\begin{equation}\label{eq:radial-sigma-A-equivariance}
			A_2(\sigma_Bp)=-A_1(p).
		\end{equation}
		
		Both integrations take place in the enlarged cone. Even if the segment from $\mu_L$ to $\mu$ meets one of the southwest lines, the integrand is smooth there by \eqref{eq:sigma-regular-remainder}. The mirror integral converges since the integrand is $O(|s|^{-2})$. The segment has length $O(|\mu^-|)$, giving a bound $C|\mu^-|(1+|\mu^+|)^{-2}$ for the second integral. This also gives \eqref{eq:radial-sigma-alpha-estimate} after differentiation, since a derivative falling on the prefactor removes one power of $|\mu^-|$.
		
		For the curvature condition, the $d\mu_j\wedge d\eta$ components of $d\alpha_i=\curvatureF_i(M,N)$ are precisely the gradient system just proved. For the remaining component one can argue as in Lemma~\ref{lem:tail-radial-connection}. In fact
		\[
		\partial_{\mu_j}\left(4\partial_{\bar\eta}A_i+\partial_{\mu_i}N\right)
		=4\partial_{\eta\bar\eta}M_{ij}+\partial_{\mu_i\mu_j}N=0 .
		\]
		The expression in parentheses tends to zero on letting $\mu^+$ go to the unbounded end of the cone at fixed $(\mu^-,\eta)$, by the two estimates above. Consequently
		\[
		4\partial_{\bar\eta}A_i=-\partial_{\mu_i}N,\qquad
		\sigmatailE_i:=\partial_\eta\bar A_i+\partial_{\bar\eta}A_i+
		\tfrac12\partial_{\mu_i}N=0 .
		\]
		The first identity, including the reality of $\partial_{\bar\eta}A_i$, will also be used for the primitives. The second is exactly the $d\eta\wedge d\bar\eta$ equation of \eqref{eq:gh-curvature}. Taking $\vartheta^0=\vartheta-\alpha$ proves the curvature assertion, and \eqref{eq:radial-sigma-A-equivariance} gives $\sigma^*\alpha=\mathcal A_\sigma\alpha$. Finally, $E_{\mathrm d}(1,1)^T=0$ and $W^0$ is independent of $\mu^+$, so adding the two components of the model curvature gives zero. Their half-difference is pulled back from $(\mu^-,\eta)$ and is given by the point potentials in \eqref{eq:SW-centre-potential}. This proves the lemma.
	\end{proof}
	
	\begin{remark}\label{rmk:radial-gauge-sigma}
		On the northeast cone we may take parallel angles for $\vartheta^0$ and then \eqref{eq:radial-sigma-tail-gauge} reads $\vartheta_i=d\theta_i+\alpha_i$ exactly as in the flat case of Lemma~\ref{lem:tail-radial-connection}. On the southwest cone the regular base is simply connected. Indeed the projection onto $(\mu^-,\eta)$ has half-lines as fibres, with image three-space minus the centres in \eqref{eq:SW-centre-potential}. There are nevertheless meridian spheres about these centres, on which the transverse circle has nonzero Chern number. One cannot remove its connection by subtracting a differential. Keeping $\vartheta^0$ on the original bundle allows us to make the radial prescription for the difference on the whole cone without changing the gauge already fixed along $\fixtau$. On a small tube about a tail of $\Pi$ the angles can again be chosen in a single trivialisation, as we explain next.
	\end{remark}
	
	The geometric picture guiding the construction of the eigen-coordinates is the metric splitting along the diagonal edges recorded in \eqref{eq:edge_Taub_splitting}. Along such an edge the model is the product of a Taub--NUT factor and the flat $\mathbb R\times S^1$ with coordinates $(\mu^+,\theta^+)$. In particular the complexified covering coordinate of the flat factor has differential $\frac{\scaling}{2}\,d\mu^++\sqrt{-1}\,d\theta^+$. The coefficient of $d\theta^+$ here follows from the half-sum convention in \eqref{eq:sigma-pm-coordinates}. In the actual metric we have to correct the half-sum of $\zeta_1,\zeta_2$ in order to obtain a closed form. For the half-difference we must in addition take account of the transverse potential on the southwest end.
	
	Restrict now to an end which meets $\Pi$, and choose a ball about $(\mu^-,\eta)=(0,0)$ so small that its closure misses every transverse centre on that end. For each of the two connections, and likewise for the coframe, a superscript $+$ or $-$ will denote the half-sum or half-difference of its components. The transverse real primitive of the model is the function
	\begin{equation}\label{eq:sigma-q-integral}
		q(\mu^-,\eta):=\int_0^{\mu^-}
		\frac{V^0_{11}-V^0_{12}-V^0_{21}+V^0_{22}}4(s,\eta)\,ds ,
	\end{equation}
	where we have used the independence of $V^0$ of $\mu^+$ to write its arguments as $(s,\eta)$. More explicitly, this is $3\scaling\mu^-/2$ on the northeast end, and on the southwest end it is
	\[
	\frac{3\scaling}{2}\,\mu^-+
	\int_0^{\mu^-}\potentiala^{\mathrm d}_\infty(s,\eta)\,ds .
	\]
	The restriction to the small ball ensures that the entire segment in the last integral misses the centres. For each fixed $\eta_*$ the substitution $r\mapsto k_{\eta_*}-1-r$ in \eqref{eq:SW-centre-potential} reverses the first coordinate of the centres. Thus $W^0$ is even in $\mu^-$ for fixed $\eta$. Pairing also the roots $\eta_*,-\eta_*$ gives $q(-\mu^-,-\eta)=-q(\mu^-,\eta)$. We have the single identity
	\begin{equation}\label{eq:sigma-q-identity}
		\left(\partial_{\mu^-}q,\,4\partial_\eta\partial_{\bar\eta}q\right)
		=\left(\frac{W^0}{2\scaling},\,-\partial_{\mu^-}W^0\right).
	\end{equation}
	Indeed the first component follows by substituting \eqref{eq:sigma-tail-model-data} in \eqref{eq:sigma-q-integral}. For the second, the integrability equation in the $\mu^-$ direction gives $4\partial_{\eta\bar\eta}\partial_{\mu^-}q=-\partial_{\mu^-}^2W^0$. Integrating from zero, the boundary term vanishes since $q(0,\eta)=0$ and $\partial_{\mu^-}W^0(0,\eta)=0$. This explains the normalization at the mirror surface.
	
	By \eqref{eq:sigma-q-identity} and the curvature formula we can choose the angles on this tube so that
	\begin{equation}\label{eq:sigma-local-model-angles}
		(\vartheta^0)^+=d\theta^+,\qquad
		(\vartheta^0)^-=d\theta^-+
		\sqrt{-1}\bigl(q_\eta\,d\eta-q_{\bar\eta}\,d\bar\eta\bigr).
	\end{equation}
	To see this, start with the chart of the stable region at the tail. The difference of the connections is a closed basic form on the contractible base of the tube. Its primitive may be averaged with its transform by $\mathcal A_\sigma^{-1}\sigma_B^*$ without changing the differential, exactly as in \eqref{eq:connection_average}. Translating the angles by this primitive gives \eqref{eq:sigma-local-model-angles} and leaves the constant signs of the stable chart unchanged. We use the angles $\theta^\pm$ on the product double cover, with the simultaneous translation by $(\pi,\pi)$ as deck transformation.
	
	We next incorporate the difference of the connections. By the proof of Lemma~\ref{lem:sigma-tail-connection} the real forms
	\[
	M_{ij}\,d\mu_j+A_i\,d\eta+\bar A_i\,d\bar\eta
	\]
	are closed. Write $H_i$ for their primitives, choosing the constants so that $H_2\circ\sigma_B=H_1$, and put $H^\pm=(H_1\pm H_2)/2$. In particular $H^-$ vanishes along $\fixsigma$. Set
	\begin{equation}\label{eq:sigma-real-primitives}
		y^+=\frac{\scaling}{2}\mu^++H^+,\qquad
		y^-=q(\mu^-,\eta)+H^-,\qquad p(\mu^+)=y^+(\mu^+,0,0).
	\end{equation}
	The additive constant of $y^+$ is still free. On the fixed ball, integration along the transverse segment from $(0,0)$ and \eqref{eq:sigma-regular-remainder}, \eqref{eq:radial-sigma-alpha-estimate} give
	\begin{equation}\label{eq:sigma-log-est}
		p'=\tfrac{\scaling}2+O(|\mu^+|^{-1}),\quad
		y^+-p(\mu^+)=O(|\mu^+|^{-2}),\quad
		y^--q=O(|\mu^+|^{-1}).
	\end{equation}
	Indeed the first transverse derivatives of $y^+$ vanish on the axis by the evenness of $H^+$ under $(\mu^-,\eta)\mapsto(-\mu^-,-\eta)$, and its second transverse derivatives are $O(|\mu^+|^{-2})$. The last two differences satisfy the displayed bounds in every fixed $C^j$ norm on the tube. In estimating the tangential primitive we have subtracted its value at the same $\mu^+$ on the axis, since the integral of $p'-\scaling/2$ along an unbounded ray need not converge.
	
	We can now make the choice of the corrected forms which in the vertex charts was made by solving \eqref{eq:beta_system}. On the present tube take
	\[
	\tilde\zeta_1=\zeta_1+2\partial_\eta(y^++y^-)\,d\eta,\qquad
	\tilde\zeta_2=\zeta_2+2\partial_\eta(y^+-y^-)\,d\eta .
	\]
	Substitution of \eqref{eq:radial-sigma-tail-gauge} and \eqref{eq:sigma-local-model-angles} gives
	\begin{equation}\label{eq:sigma-closed-forms}
		\begin{aligned}
			\xi^+&:=\tfrac12(\tilde\zeta_1+\tilde\zeta_2)
			=\tfrac12(\tilde\zeta_1+\sigma^*\tilde\zeta_1)
			=d(y^++\sqrt{-1}\theta^+),\\
			\xi^-&:=\tfrac12(\tilde\zeta_1-\tilde\zeta_2)
			=\tfrac12(\tilde\zeta_1-\sigma^*\tilde\zeta_1)
			=d(y^-+\sqrt{-1}\theta^-).
		\end{aligned}
	\end{equation}
	These are the two eigen-combinations corresponding to $\xi_1,\xi_2$ in Lemma~\ref{lem:eigen-function-tail}. On the common part with a capping vertex chart the choice of the corrections may differ by holomorphic multiples of $d\eta$, which is precisely the freedom in solving the correction system. The particular choice above will also be used in comparing the two metrics in the normal directions.
	
	\begin{lemma}[The logarithmic eigen-coordinates on the tails]\label{lem:sigma-eigen-tail}
		Let $\Pi_{T}$ be a tail of $\Pi$ as above, over the ray $\{\fixsigmacoord\ge\sigmatailradi\}$ or $\{\fixsigmacoord\le-\sigmatailradi\}$ of $\fixsigma$, and let $\xi^+,\xi^-$ be the closed $(1,0)$-forms just constructed on the tail region.
		\begin{enumerate}
			\item[\rm (i)] The forms obey the eigenlaws
			\[
			\sigma^*\xi^+=\xi^+,\qquad \sigma^*\xi^-=-\xi^-,\qquad \sigma^*d\eta=-d\eta,
			\]
			along $\Pi_{T}$ the forms $\xi^-$ and $d\eta$ are conormal, while $\xi^+$ restricts to a coframe, and
			\begin{equation}\label{eq:xi-pm-wedge}
				\xi^+\wedge\xi^-\wedge d\eta=\frac12\,\Omega .
			\end{equation}
			\item[\rm (ii)] There is a $\sigma$-invariant tubular neighbourhood of the tail of $\Pi_{T}$, retracting onto it, on which the primitives
			\[
			\eigengamma^+(p):=\int_{p_0}^p\xi^+ \pmod{2\pi\sqrt{-1}\,\mathbb Z},
			\qquad
			\eigengamma^-(p):=\int_{p_0}^p\xi^-,
			\qquad p_0\in \Pi_{T},
			\]
			are well defined and holomorphic, $\eigengamma^-$ single-valued and vanishing on $\Pi_{T}$, and they inherit the laws
			\[
			\sigma^*\eigengamma^+=\eigengamma^+,\qquad \sigma^*\eigengamma^-=-\eigengamma^- .
			\]
			
			The function $\exp(\eigengamma^+)$ is single-valued and $\sigma$-invariant. On the northeast end $\exp(\eigengamma^+)$ and on the southwest end $\exp(-\eigengamma^+)$ identify the interiors of the respective ends of $\Pi_T$ biholomorphically with an exterior annulus $\{w\in\mathbb C:\ |w|>R'\}$. When $k_0=0$ a single choice of primitives along the whole line identifies $\Pi_0$ with $\mathbb C^*$ by $\exp(\eigengamma^+)$.
			\item[\rm (iii)] After enlarging $\sigmatailradi$, there is a uniform constant $\varepsilon_\Pi>0$ such that, on the whole tail, the map $(\eigengamma^+,\eigengamma^-,\eta)$ is a biholomorphism of the tail tube onto the product
			\[
			\bigl\{\eigengamma^+\in\mathbb C/2\pi\sqrt{-1}\,\mathbb Z:\ \pm\operatorname{Re}\eigengamma^+>\log R'\bigr\}
			\times\bigl\{(\eigengamma^-,\eta):\ |\eigengamma^-|^2+|\eta|^2<\varepsilon_\Pi^2\bigr\},
			\]
			the sign being $+$ on the northeast tail and $-$ on the southwest tail, with $\varepsilon_\Pi$ independent of the base point along the tail. When $k_0=0$, with the whole-line choice of primitives, the same statement holds over the whole line, the first factor being the whole cylinder $\mathbb C/2\pi\sqrt{-1}\,\mathbb Z$.
		\end{enumerate}
	\end{lemma}
	
	\begin{proof}
		The forms are closed as combinations of the corrected forms, and the eigenlaws are immediate from $\sigma^*\tilde\zeta_j=\tilde\zeta_{\sigma(j)}$ and $\sigma^*\eta=-\eta$. Since $\Pi_{T}$ is fixed pointwise and $\xi^-$ is anti-invariant, $\xi^-$ vanishes on $T^{1,0}\Pi_{T}$. For $X\in T^{1,0}\Pi_{T}$ one has $\xi^-(X)=\xi^-(\sigma_*X)=(\sigma^*\xi^-)(X)=-\xi^-(X)$. Likewise $d\eta$ is conormal to $\Pi_{T}$. The wedge identity \eqref{eq:xi-pm-wedge} follows from $\Omega=-\tilde\zeta_1\wedge\tilde\zeta_2\wedge d\eta$, and since $\xi^-,d\eta$ are conormal while $\Omega$ is nonvanishing, $\xi^+$ restricts to a coframe on $\Pi_{T}$. This proves {\rm(i)}.
		
		For {\rm(ii)}, write $(-1)^{\sigmasign}$ for the common sign on the stable region in \eqref{eq:sigma-sign-along-L}, using $\sigmasign=k_0$ on the northeast end and $\sigmasign=k_0/2$ on the southwest end when it occurs. On the product double cover the lift with fixed points is given by
		\[
		(\mu^+,\mu^-,\eta;\theta^+,\theta^-)\longmapsto
		(\mu^+,-\mu^-,-\eta;\theta^+,\pi\sigmasign-\theta^-).
		\]
		The fixed circle downstairs has two lifts, given by $\theta^-=\theta^-_0=\pi\sigmasign/2\bmod\pi$ over $(\mu^-,\eta)=(0,0)$. They are exchanged by the deck transformation. Take a fixed small disc about one lift in the variables $(\mu^-,\theta^--\theta^-_0,\eta)$, using a real determination of the angular difference. This disc, times the tangential cylinder, projects one-to-one onto a tube downstairs. The radial contraction in these four real normal variables retracts the tube onto the trace and commutes with the involution.
		
		Every loop in the tube is therefore homologous to a multiple of the fixed circle. On this circle $\xi^-$ is zero by {\rm(i)}, while $\xi^+$ has period $2\pi\sqrt{-1}$, since the diagonal circle increases both $\theta_1$ and $\theta_2$ by $2\pi$. This proves the two assertions concerning periods. The transformation laws follow on integrating from the fixed point $p_0$. Choosing the remaining constants of $y^+$ and $\theta^+$ at $p_0$, we have explicitly
		\begin{equation}\label{eq:sigma-tail-primitives}
			\eigengamma^+=y^++\sqrt{-1}\theta^+\pmod{2\pi\sqrt{-1}\mathbb Z},
			\qquad \eigengamma^-=y^-+\sqrt{-1}(\theta^--\theta^-_0).
		\end{equation}
		On the trace $\operatorname{Re}\eigengamma^+=p(2\fixsigmacoord)$ is strictly increasing, since its derivative with respect to $\fixsigmacoord$ is $\frac12(V_{11}+V_{12}+V_{21}+V_{22})\ge\scaling$. Its limit is thus $+\infty$ or $-\infty$ according to the end. Together with the period computation this proves the assertion on the annuli.
		
		For {\rm(iii)} the estimates on the two differentials take the form
		\[
		\xi^+=\frac{\scaling}{2}\,d\mu^++\sqrt{-1}\,d\theta^++\mathfrak e^+,
		\qquad
		\xi^-=dq+\sqrt{-1}\,d\theta^-+\mathfrak e^-,
		\]
		where $\mathfrak e^\pm=dH^\pm=O((1+|\fixsigmacoord|)^{-1})$ with the differentiated estimates of Lemma~\ref{lem:sigma-tail-connection}. Thus on the southwest tail it is $dq$ which occurs in the comparison on a normal slice. To check the uniformity of the inverse, fix $\eta$ and prescribe a small value of $\operatorname{Re}\eigengamma^-$. By \eqref{eq:sigma-q-identity}, $\partial_{\mu^-}y^-$ is bounded below by a positive constant and $y^-(\mu^+,0,0)=0$. The values at the endpoints of a fixed small $\mu^-$-interval therefore enclose a fixed interval about zero for all sufficiently small $|\eta|$. This determines $\mu^-$ uniquely for each $\mu^+$, and the imaginary part determines the angular difference in \eqref{eq:sigma-tail-primitives}.
		
		It remains to check that these normal slices fit together without overlap. With $y^-$ and $\eta$ held fixed the derivative of $y^+$ is
		\[
		\partial_{\mu^+}y^+-
		\frac{\partial_{\mu^-}y^+\,\partial_{\mu^+}y^-}{\partial_{\mu^-}y^-}.
		\]
		The matrix of the derivatives of $(y^+,y^-)$ in $(\mu^+,\mu^-)$ is the moment Hessian $V$ written in the new variables. It is uniformly positive definite by $V\ge A$, so its Schur complement above is bounded below independently of the slice. By \eqref{eq:sigma-log-est} its primitive has the required unbounded range, with the finite endpoint bounded uniformly over the normal ball. Taking a common smaller half-cylinder and restricting the tube to its inverse image gives the product of {\rm(iii)}. The angular variable $\theta^+$ is then determined modulo $2\pi$ and \eqref{eq:xi-pm-wedge} gives holomorphicity of the inverse.
		
		Finally suppose $k_0=0$. A fixed tube about the entire line misses the discriminant, and $V$ and its derivatives there are uniformly bounded by the same estimates at the two ends and compactness in between. For a single system of coordinates on this tube take a moment potential of \eqref{eq:gh-potential}, integrating the moment Hessian from $\mu=0$ on each convex slice and solving the remaining affine equations on the $\eta$-disc as in Lemma~\ref{lem:gh-potential}. Average the potential under $\sigma_B$ and choose the corresponding angles by a covariant primitive as in \eqref{eq:sigma-local-model-angles}. Its two moment derivatives in the variables $\mu^\pm$ give the real parts of the primitives. The derivative in $\mu^-$ at $\mu^-=0$ is bounded by $C|\eta|$ uniformly along the line. Indeed its derivative in $\eta$ is bounded on the central compact set, and on each end the derivatives in $\eta$ of these real parts differ from those of \eqref{eq:sigma-real-primitives} by functions of $\eta$ alone, since the moment Hessians agree. The same interval argument now works over the entire line, and the tangential derivative has the same positive lower bound in both directions. This gives the whole cylinder. For the estimates at infinity we retain the separate normalizations \eqref{eq:sigma-real-primitives} on the two tails.
	\end{proof}
	
	We summarize the discussion of this subsection in the form in which it enters the resolution of $\hat\sigma$.
	
	\begin{proposition}[The eigen-coordinate cover of $\widehat\Pi$]\label{prop:sigma-resolution-summary}
		Let $\widehat\Pi=\operatorname{Fix}(\hat\sigma)\subset\widehat{\mathcal N}$.
		\begin{enumerate}
			\item[\rm (i)] $\widehat\Pi$ is the proper transform of $\Pi$. It is a smooth curve, isomorphic to $\Pi$ componentwise, hence a disjoint union of copies of $\mathbb P^1$, of $\mathbb C$, and, when $k_0=0$, of $\mathbb C^*$. It meets the exceptional divisor of $\pi_\tau$ precisely in the nodes of the exceptional chains over the fibre of the origin.
			\item[\rm (ii)] Every point of $\widehat\Pi$ lies in a holomorphic chart of $\widehat{\mathcal N}$ with coordinates $(u,v,w)$ in which
			\[
			\hat\sigma^*(u,v,w)=(u,-v,-w),\qquad \widehat\Pi=\{v=0,\ w=0\}.
			\]
			
			At the origin we use the coordinates $(u_0,v_0,\mathfrak w^\pm_0)$ of Lemma~\ref{lem:origin-middle-chart} for $3\nmid k_0$ and $(u^{(i)},v^{(i)},\eta)$ of Lemma~\ref{lem:origin-chart-triple} for $3\mid k_0$. The vertex charts $(u_p,v_p,\mathfrak z^\pm_0)$ of Lemma~\ref{lem:sigma-eigen-vertex} cover the remaining parts of the bounded components and the capped ends of the unbounded ones. For $k_0=0$ we also use local restrictions of the whole-cylinder chart away from the three common fixed points. On the tails we take $(\eigengamma^+,\eigengamma^-,\eta)$ of Lemma~\ref{lem:sigma-eigen-tail}. Elsewhere one uses small invariant coordinate balls, linearised by averaging. Away from $\Sigma$ we restrict the charts upstairs to neighbourhoods disjoint from their two nontrivial $\tau$-translates.
			
			\item[\rm (iii)] Consequently the quotient $\widehat{\mathcal N}/\langle\hat\sigma\rangle$ is smooth off the image of $\widehat\Pi$ and has transverse $A_1$ singularities. The fibrewise minimal resolution of the $A_1$ surface along the image curve gives the crepant resolution
			\[
			\pi_\sigma\colon\mathcal Y\longrightarrow\widehat{\mathcal N}/\langle\hat\sigma\rangle,
			\]
			whose exceptional divisor is a $\mathbb P^1$-bundle over the image curve. The composition $\mathcal Y\to\widehat{\mathcal N}/\langle\hat\sigma\rangle\to\mathcal N/S_3$ exhibits $\mathcal Y$ as a resolution of the $S_3$-quotient of $\mathcal N$.
			
			\item[\rm (iv)] Off the common fixed points, transporting the charts by $\tau$ gives the corresponding charts for the conjugate reflections. Their union is $\tau$-invariant.
		\end{enumerate}
	\end{proposition}
	
	\begin{proof}
		The local models already computed determine the components of $\widehat\Pi$, its smoothness, and the absence of further fixed points on the exceptional divisor. Off the fibre over the origin, $\pi_\tau$ is an isomorphism near $\Pi$ and the descended involution has the image of $\Pi$ as its fixed locus, since a point of the quotient is fixed if and only if its $\langle\tau\rangle$-orbit meets $\Pi\cup\tau\Pi\cup\tau^2\Pi$, whose three members have the same image. The origin charts show that on each chain only the node is fixed and that the proper transform crosses it smoothly. The charts of {\rm(ii)} are those of Lemmata \ref{lem:origin-middle-chart}, \ref{lem:origin-chart-triple}, \ref{lem:sigma-eigen-vertex}, and \ref{lem:sigma-eigen-tail}. At every point of $\Pi\setminus\Sigma$ they can be shrunk to have disjoint $\tau$-translates, since the $\langle\tau\rangle$-action is free there. This includes regular points of the fixed circle over the origin. For {\rm(iii)}, in each eigen-chart the invariant ring of $(v,w)\mapsto(-v,-w)$ is generated by $v^2,w^2,vw$ with the single relation $\mathfrak a\mathfrak b=\mathfrak c^2$, so the quotient tube is the product of the $u$-line with the $A_1$ surface $Y_{A_1}=\{\mathfrak a\mathfrak b=\mathfrak c^2\}$. Blowing up the reduced singular locus is locally the product with the minimal crepant resolution of $Y_{A_1}$. The centre is intrinsic, so these resolutions glue and the exceptional divisor is a $\mathbb P^1$-bundle over the image curve. Finally, the map $\widehat{\mathcal N}/\langle\hat\sigma\rangle\to\mathcal N/S_3$ is the birational morphism of quotients induced by $\pi_\tau$, and $\mathcal Y$ is smooth and crepant over $\widehat{\mathcal N}/\langle\hat\sigma\rangle$, hence resolves the $S_3$-quotient of $\mathcal N$. The three conjugate reflections have the same image in $S_3/\langle\tau\rangle$ and induce the same involution on the first resolution. This proves {\rm(iv)} as well.
	\end{proof}
	
	We now construct a smooth K\"ahler metric on the resolution $\mathcal Y$ of Proposition~\ref{prop:sigma-resolution-summary} by inserting the Eguchi--Hanson metric, first introduced in \cite{eguchi1979selfdual}, into the transverse $A_1$ singularities along the image of $\widehat{\Pi}$. The fibrewise volume-form correction along the tails of $\widehat\Pi$ is then carried out in the second half of this section, in parallel with \S\ref{subsec:ALE-gluing-general} and \S\ref{subsec:asymptotic-MA-general}. We fix the metric of the first resolution throughout. We use $\epsilon>0$ again for the gluing parameter of the second resolution, to be chosen sufficiently small with the first one fixed.
	
	The local model is the quotient $\mathbb C^2/\{\pm1\}$, identified with $\{\mathfrak a\mathfrak b=\mathfrak c^2\}\subset\mathbb C^3$ by the invariant ring
	\[
	(\mathfrak a,\mathfrak b,\mathfrak c)=\bigl(\coordzeta_1^2,\ \coordzeta_2^2,\ \coordzeta_1\coordzeta_2\bigr).
	\]
	Its minimal crepant resolution $\pi_{A_1}\colon X_{A_1}\to\mathbb C^2/\{\pm1\}$ is the total space of $\mathcal O_{\mathbb P^1}(-2)$, with exceptional curve $\mathcal E_{A_1}\cong\mathbb P^1$, the bolt. One resolution chart, covering $\mathcal E_{A_1}$ minus one point, is
	\[
	\mathfrak a=s_{A_1},\qquad \mathfrak c=s_{A_1}z_{A_1},\qquad \mathfrak b=s_{A_1}z_{A_1}^2,
	\]
	in which $\mathcal E_{A_1}=\{s_{A_1}=0\}$ and $r^2:=|\coordzeta_1|^2+|\coordzeta_2|^2=|s_{A_1}|\,\bigl(1+|z_{A_1}|^2\bigr)$. The second chart is obtained by exchanging $\coordzeta_1$ and $\coordzeta_2$. Equivalently, on the overlap $\{z_{A_1}\neq0\}$ it is $(s'_{A_1},z'_{A_1})=(s_{A_1}z_{A_1}^2,z_{A_1}^{-1})$, and the same formulae hold there. These two charts cover a neighbourhood of $\mathcal E_{A_1}$. The Eguchi--Hanson potential is
	\begin{equation}\label{eq:EH-potential-sigma}
		\Phi_\epsilon(\coordzeta):=\epsilon^2\Phi_1(\coordzeta/\epsilon),
		\qquad
		\Phi_1(\coordzeta)=\sqrt{r^4+1}+\log\!\Bigl(\frac{\sqrt{r^4+1}-1}{r^2}\Bigr),
	\end{equation}
	and $dd^c\bigl(\tfrac12\Phi_\epsilon\bigr)$ is the complete hyperk\"ahler ALE metric on $X_{A_1}$, with bolt area $2\pi\epsilon^2$. Its properties are the $A_1$ counterpart of Propositions \ref{prop:EH-asymptotic} and \ref{prop:EH-chart-expansions}. The potential $\Phi_\epsilon$ is radial, hence $U(2)$-invariant. There is a model constant $R_{\mathrm{EH}}>0$ such that on $\{|\coordzeta|\ge R_{\mathrm{EH}}\epsilon\}$
	\begin{equation}\label{eq:EH-asymptotic-sigma}
		\Phi_\epsilon(\coordzeta)=|\coordzeta|^2-\frac{\epsilon^4}{2|\coordzeta|^2}+O\bigl(\epsilon^8|\coordzeta|^{-6}\bigr),
		\qquad
		\bigl|\nabla^k\bigl(\Phi_\epsilon-|\coordzeta|^2\bigr)\bigr|=O\bigl(\epsilon^4|\coordzeta|^{-2-k}\bigr)\ \ (k\ge0),
	\end{equation}
	and $dd^c\bigl(\tfrac12\Phi_\epsilon\bigr)\ge\bigl(1-C\epsilon^4|\coordzeta|^{-4}\bigr)\,dd^c\bigl(\tfrac12|\coordzeta|^2\bigr)$ there. On $\{|\coordzeta|\le R_{\mathrm{EH}}\epsilon\}$ the scaled metric has a fixed positive lower bound. Near the bolt, the displayed resolution chart gives
	\begin{equation}\label{eq:EH-log-sigma}
		\tfrac12\Phi_\epsilon=\frac{\epsilon^2}{4}\log|s_{A_1}|^2+\bigl(\text{a function smooth across }\mathcal E_{A_1}\bigr),
	\end{equation}
	since $r^2=|s_{A_1}|\,h$ with $h>0$ smooth and $\Phi_\epsilon-\epsilon^2\log r^2$ is smooth in $r^4$ at zero. The same conclusion holds in the second chart. Since $\log|s_{A_1}|^2$ is pluriharmonic off $\mathcal E_{A_1}$, the form $dd^c\bigl(\tfrac12\Phi_\epsilon\bigr)$ extends smoothly across the bolt, with restriction $\tfrac{\epsilon^2}{2}dd^c\log\bigl(1+|z_{A_1}|^2\bigr)$ in the first chart, of total mass $2\pi\epsilon^2$. These assertions are immediate from the Taylor expansions of \eqref{eq:EH-potential-sigma} at infinity and at $r=0$, and we omit the verification.
	
	We now explain why the gluing argument of \S\ref{subsec:ALE-gluing-general} applies along $\widehat\Pi$. The geometric input there was Proposition \ref{prop:hol-frame-ALE-general}. There we used a holomorphic tubular neighbourhood of $\Sigma$, a holomorphic retraction onto it, product charts with a uniform normal radius, and characteristic coordinates for the holomorphic action, in which the relevant conormal $(1,0)$-forms change by scalar factors under the chart transitions. Here we use the local retractions supplied by Proposition \ref{prop:sigma-resolution-summary}. Every point of $\widehat\Pi$ has a chart with coordinates $(u,v,w)$ such that
	\begin{equation}\label{eq:sigma-eigen-chart-law}
		\hat\sigma^*(u,v,w)=(u,-v,-w),
		\qquad
		\widehat\Pi=\{v=0,\ w=0\},
	\end{equation}
	these charts being of the origin, vertex, or tail type, the vertex charts covering the bounded components and the capped ends of the unbounded ones, and the tail charts having a uniform product radius by Lemma \ref{lem:sigma-eigen-tail}. The quotient tube is therefore locally the product of the $u$-curve with the $A_1$ surface, and the fibrewise minimal resolution is $\pi_\sigma$. The present covering is in fact simpler than that of $\Sigma$. By \S\ref{subsec:Fix-sigma-geometry-general} the components of $\widehat\Pi$ are copies of $\mathbb P^1$, $\mathbb C$, or $\mathbb C^*$, the overlaps are of finitely many standard types, and there is no branched triple covering and no diagonal deck group $\decktau$ to keep track of. The possible presence of compact components changes nothing in the local comparison arguments, since all overlaps involving different chart types lie over fixed compact subsets of the curve, while on the tails the product biholomorphism is uniform.
	
	The origin deserves a separate remark. In both cases the origin charts of Lemmata \ref{lem:origin-middle-chart} and \ref{lem:origin-chart-triple} are already charts on the smooth manifold $\widehat{\mathcal N}$, and in them $\widehat\Pi$ crosses the exceptional chain of $\pi_\tau$ only at the node, with tangential coordinate $u_0$ or $u^{(i)}$ and normal pair $(v_0,\mathfrak w^\pm_0)$ or $(v^{(i)},\eta)$. The metric $\omega_{\mathrm{fin}}$ is smooth and positive definite there by Proposition \ref{prop:positivity-final-general}. The $A_1$ resolution now takes place only in the two normal eigendirections of \eqref{eq:sigma-eigen-chart-law}, transversely to this smooth ambient geometry. Thus the earlier $\tau$-exceptional chain enters only as part of the smooth background manifold $\widehat{\mathcal N}$, and it causes no essential change in the gluing method.
	
	Before proceeding, a word on notation. From this point on, the chart data of the present construction are denoted exactly as their counterparts of \S\ref{subsec:ALE-gluing-general}. These are the tangential coordinate $r_U$, the normal pair $\coordzeta_U=(\coordzeta_{U,1},\coordzeta_{U,2})$, the normal quadratic $u_U$ and its Gram matrix $(\mathfrak g_{U,j\bar l})$, the chartwise potential $\varphi_U$ and its base potential $\phi^{\parallel}_U$, the exempted quadratic $P_U$, the remainder $Q_U$, and the gluing functions $F_U$ and $\chi_{\epsilon,U}$. On a chart $U$ of this cover, write $\coordzeta_U=(\coordzeta_{U,1},\coordzeta_{U,2})$ for the normal pair $(v,w)$ and $r_U$ for the tangential coordinate $u$. The metric $\omega_{\mathrm{fin}}$ induces a Hermitian metric on the normal bundle $N_{\widehat\Pi}$, and the normal quadratic of the chart is
	\begin{equation}\label{eq:sigma-normal-quadratic}
		u_U:=\sum_{j,l=1}^{2}\mathfrak g_{U,j\bar l}(r_U)\,\coordzeta_{U,j}\bar\coordzeta_{U,l},
	\end{equation}
	where $\mathfrak g_{U,j\bar l}=g_{\mathrm{fin}}(\taueigenvector_{U,j},\overline{\taueigenvector}_{U,l})$ on the trace in the normal frame $\taueigenvector_{U,j}=\partial/\partial\coordzeta_{U,j}$, and the coefficients are pulled back by the local holomorphic retraction $\mathfrak r_U$ onto $r_U$. Here the metric is extended complex bilinearly. Thus the normal part of $\omega_{\mathrm{fin}}$ along the trace is $\sqrt{-1}\mathfrak g_{U,j\bar l}\,d\coordzeta_{U,j}\wedge d\bar\coordzeta_{U,l}$.
	
	There is a minor difference in the comparison on overlaps. The two normal directions have the same character and may be mixed by a change of chart. On $U\cap U'$ the law \eqref{eq:sigma-eigen-chart-law} gives
	\[
	r_{U'}=f(r_U)+O(|\coordzeta_U|^2),\qquad
	\coordzeta_{U'}=L(r_U)\coordzeta_U+O(|\coordzeta_U|^3)
	\]
	with $L$ holomorphic and invertible. The two quadratic terms agree by the transformation law for the Gram matrices on the trace, while changing the argument in the coefficients costs two more powers of the normal radius. Thus the comparison of Proposition~\ref{prop:normal-quadratic-overlap} here gives
	\begin{equation}\label{eq:sigma-normal-quadratic-overlap}
		u_U-u_{U'}=O\bigl(|\coordzeta|^4\bigr)
		\qquad\text{on }U\cap U',
	\end{equation}
	the overlaps lying over fixed compact annuli except inside one tail product, where the normal coordinates are the same. No diagonalisation of the Gram matrix is needed. A pointwise unitarisation of the fibres is a linear automorphism of $\mathbb C^2$, hence commutes with $-\mathrm{id}$ and lifts to an automorphism of the fibrewise $A_1$-resolution preserving the bolt.
	
	Only here do we insert the model through the Hermitian norm. On the chart $U$ define the matched Eguchi--Hanson potential by
	\begin{equation}\label{eq:sigma-EH-matched}
		\Phi^{\mathrm{mat}}_{\epsilon,U}
		:=\frac{\epsilon^2}{2}\,\Phi_1\!\Bigl(\frac{u_U^{1/2}}{\epsilon}\Bigr).
	\end{equation}
	Equivalently, after pointwise unitarisation of the normal fibres, this is $\tfrac12\Phi_\epsilon$ evaluated in the unit normal coordinates. As in Proposition~\ref{prop:ALE-adapt-estimates}, we use both \eqref{eq:EH-asymptotic-sigma} and \eqref{eq:EH-log-sigma}. In particular $dd^c\Phi^{\mathrm{mat}}_{\epsilon,U}$ extends smoothly across the exceptional divisor of the $\sigma$-resolved tube. On $\{u_U\ge R_{\mathrm{EH}}^2\epsilon^2\}$ one has
	\begin{equation}\label{eq:sigma-match-tail-est}
		\Phi^{\mathrm{mat}}_{\epsilon,U}
		=\tfrac12\,u_U-\frac{\epsilon^4}{4u_U}+O\bigl(\epsilon^8|\coordzeta|^{-6}\bigr),
		\qquad
		\bigl|\nabla^k\bigl(\Phi^{\mathrm{mat}}_{\epsilon,U}-\tfrac12u_U\bigr)\bigr|
		=O\bigl(\epsilon^4|\coordzeta|^{-2-k}\bigr).
	\end{equation}
	Near the exceptional divisor the logarithmic form \eqref{eq:EH-log-sigma} is precisely the boundary behaviour used in Lemma \ref{lem:glued-core-identity} to prove smooth extension across the resolution. The fibre block is the Eguchi--Hanson form in the induced normal metric, positive definite with bolt area $2\pi\epsilon^2$ in every fibre. The mixed and base blocks are controlled by the first and the second base derivatives of the Gram matrix, exactly as in the variable-norm insertion of the $A_2$ case. To check this directly, in either bounded slope chart write $u_U=|s_{A_1}|h_U$, with $h_U$ smooth positive. The same factorisation holds in that chart for $u_{U'}$, since a holomorphic odd normal coordinate is $\coordzeta_1$ times a holomorphic function of $(r_U,s_{A_1},z_{A_1})$ in the first chart, and similarly in the second. The radial expression in \eqref{eq:EH-potential-sigma} gives
	\begin{equation}\label{eq:NE-matched-split}
		\Phi^{\mathrm{mat}}_{\epsilon,U}
		=\frac{\epsilon^2}{4}\log|s_{A_1}|^2+
		\frac{\epsilon^2}{2}\log h_U+H_\epsilon(|s_{A_1}|^2h_U^2)
	\end{equation}
	with $H_\epsilon$ smooth for fixed $\epsilon$. Thus matched differences extend smoothly.
	
	One point where the present situation differs formally from Lemma \ref{lem:base-potential-general} is that $\widehat\Pi$ may have compact components, so a global potential of $\omega_{\mathrm{fin}}|_{\widehat\Pi}$ need not exist. This causes no difficulty. On each chart trace $\widehat\Pi\cap U$ choose a smooth potential $\phi^{\parallel}_U$ with $dd^c\phi^{\parallel}_U=\omega_{\mathrm{fin}}|_{\widehat\Pi\cap U}$. On sufficiently small overlaps the difference of two such potentials on the curve is the real part of a holomorphic function. Its extension by either local retraction is pluriharmonic and invariant. The two extensions may differ, since the retractions need agree only to first order along $\widehat\Pi$. Their difference starts in degree two in the normal variables. The three invariant holomorphic quadratics $\coordzeta_{U,1}^2,\coordzeta_{U,1}\coordzeta_{U,2},\coordzeta_{U,2}^2$ are exactly the generators of the $A_1$ invariant ring, so these terms extend across the resolution.
	
	On shrinking the charts on the compact part, choose local potentials $\varphi_U$ of $\omega_{\mathrm{fin}}$, averaging under $\hat\sigma$ and taking their restrictions for $\phi^\parallel_U$. Equivalently a prescribed trace potential is obtained by adding the real part of a holomorphic function of $r_U$. Expanding in the odd variables as in Proposition~\ref{prop:normal-form-general} gives
	\begin{equation}\label{eq:sigma-chartwise-potential}
		\varphi_U=\phi^{\parallel}_U\circ\mathfrak r_U+\tfrac12\,u_U+P_U+Q_U,
		\qquad
		Q_U=O\bigl(|\coordzeta|^4\bigr),
	\end{equation}
	where $P_U$ is the real part of an invariant holomorphic quadratic in the normal pair with coefficients pulled back from the trace. The remainder $Q_U$ is smooth on the unresolved chart tube and vanishes to fourth order along $\widehat\Pi$, but it is not required to extend across the exceptional divisor. It will enter the glued potential only together with the cutoff, and on the core it disappears by the algebraic cancellation below. The coefficients of $P_U$ are smooth functions of the trace coordinate and its conjugate. Its purely normal $dd^c$ is zero, but the mixed and tangential terms are retained in the calculation of the glued metric.
	
	On the tails the chartwise potential can in fact be taken on the entire product tube. We specify the choice, since it will enter the comparison with the metric inserted on the model. Put $r=\operatorname{Re}\eigengamma^+$ and $y=\operatorname{Re}\eigengamma^-$. Write $\mu^\pm(r,y,\eta)$ for the inverse moment coordinates in the proof of Lemma~\ref{lem:sigma-eigen-tail} and denote by $\mu^-_0(y,\eta)$ the solution of $q(\mu^-_0,\eta)=y$. By \eqref{eq:sigma-q-identity} the transverse model has an even Legendre potential $\phi_{\mathrm{tr}}$ with $\partial_y\phi_{\mathrm{tr}}=\mu^-_0$. Indeed, integrate $q$ once more from the mirror surface, adding a function of $\eta$ with $4\partial_\eta\partial_{\bar\eta}$ equal to $-W^0(0,\eta)$ on the disc, and apply Lemma~\ref{lem:gh-legendre}. We take $\phi_{\mathrm{tr}}(0,0)=0$. On the northeast end this gives $\phi_{\mathrm{tr}}=y^2/(3\scaling)+3\scaling^2|\eta|^2/4$ with the elementary quadratic choice on the disc.
	
	Choose $(\phi^\parallel_U)'(r)=p^{-1}(r)$. Before subtracting the pure holomorphic quadratic of the model the required potential is
	\begin{equation}\label{eq:sigma-tube-potential}
		\varphi_U=\phi^\parallel_U(r)+\phi_{\mathrm{tr}}(0,\eta)+\int_0^y\mu^-(r,s,\eta)\,ds+\int_{\pm\infty}^r\!\bigl(\mu^+(s,0,\eta)-p^{-1}(s)\bigr)\,ds .
	\end{equation}
	In fact, \eqref{eq:sigma-log-est} and the uniform inverse bounds give $\mu^+(r,0,\eta)-p^{-1}(r)=O(|r|^{-2})$ and $\mu^-(r,y,\eta)-\mu^-_0(y,\eta)=O(|r|^{-1})$, also after any fixed number of differentiations on the tube. In particular the last integral converges together with all its transverse derivatives. The symmetry of the inverse moment Hessian gives $\partial_r\mu^-=\partial_y\mu^+$, so the two derivatives of \eqref{eq:sigma-tube-potential} in $(r,y)$ are $(\mu^+,\mu^-)$. Contracting with the two angular fields, we see that $dd^c\varphi_U-\GHw$ has zero contraction with both. Being closed and of type $(1,1)$, it is pulled back from the $\eta$-disc. Its limit at fixed $(y,\eta)$ along the tube is zero, by the estimates just proved and \eqref{eq:radial-sigma-tail-gauge}. Hence $dd^c\varphi_U=\GHw$.
	
	In particular $\varphi_U-\phi^\parallel_U-\phi_{\mathrm{tr}}=O(|\mu^+|^{-1})$ in all fixed norms. Both potentials are even in the two normal coordinates. Subtracting from $\varphi_U$ and $\phi_{\mathrm{tr}}$ the same real part of a holomorphic quadratic in $(\eigengamma^-,\eta)$ removes the pure quadratic term of the transverse model and leaves the two forms unchanged. We keep the same notation after this normalization. The expansion \eqref{eq:sigma-chartwise-potential} now holds uniformly on either tail, with the Gram matrices bounded above and below by fixed positive matrices. On the southwest end it is the smooth full-line geometry on the fixed ball which gives these bounds.
	
	The gluing is now formally identical to Definition \ref{def:glued-metric-general}. Let $\tauscalingdelta=\epsilon^{3/2}$, choose $\chi\in C^\infty(\mathbb R,[0,1])$ with $\chi=1$ for $|x|\le1$ and $\chi=0$ for $|x|\ge2$, and set $\chi_{\epsilon,U}:=\chi(u_U/\tauscalingdelta)$. Every cutoff denoted by $\chi$ below is this one function composed with the displayed ratio. Choose a partition on the trace, with one member identically one sufficiently far out on each end. Choose the support of each member compactly inside its coordinate domain on the bounded part. Extend the members by their respective local projections on a smaller tube and divide by their sum. The resulting functions $\beta_U^\sigma$ sum to one on the tube and extend smoothly to the resolution, since each projected coordinate is holomorphic and invariant. We shrink the tube over the compact part so that all supports lie in the chosen charts. Set
	\begin{equation}\label{eq:sigma-FU}
		F_U:=\Phi^{\mathrm{mat}}_{\epsilon,U}-\varphi_U+\phi^{\parallel}_U\circ\mathfrak r_U+P_U,
	\end{equation}
	so that adding $dd^c F_U$ retains the tangential potential and $P_U$. Off the exceptional divisor one may also write
	\begin{equation}\label{eq:sigma-FU-off}
		F_U=\Phi^{\mathrm{mat}}_{\epsilon,U}-\tfrac12\,u_U-Q_U,
	\end{equation}
	which is the form used on the transition band. The functions $u_U$ and $Q_U$ are not required to extend across the bolt. Away from the exceptional divisor set
	\begin{equation}\label{eq:sigma-glued-metric}
		\omega_{\mathrm{glu}}^{\sigma}
		:=
		\omega_{\mathrm{fin}}
		+dd^c\!\left(\sum_U\beta^\sigma_U\,\chi_{\epsilon,U}\,F_U\right).
	\end{equation}
	The form extends by the descended form of $\omega_{\mathrm{fin}}$ outside the resolved tube.
	
	\begin{proposition}\label{prop:sigma-glued-positivity}
		For $\epsilon>0$ sufficiently small, \eqref{eq:sigma-glued-metric} is a well-defined smooth closed real $(1,1)$-form on the resolved tube, positive definite there, and it agrees with the descended form of $\omega_{\mathrm{fin}}$ near the boundary of the tube. Hence it patches to a smooth K\"ahler metric on $\mathcal Y$.
	\end{proposition}
	
	\begin{proof}
		As in Lemma~\ref{lem:glued-core-identity}, one must first use the expression \eqref{eq:sigma-FU} for $F_U$ on the core, where all the cutoffs meeting the point equal one. Since $\sum_{U'}\beta_{U'}^\sigma=1$, the potential in a reference chart $U$ there is
		\[
		\phi^\parallel_U\circ\mathfrak r_U+P_U+\Phi^{\mathrm{mat}}_{\epsilon,U}
		+\sum\beta^\sigma_{U'}(F_{U'}-F_U).
		\]
		The first term extends by the projection in the resolved chart, and $P_U$ extends by the invariant generators described above. In the matched term the only singular summand is $\frac{\epsilon^2}4\log|s_{A_1}|^2$ of \eqref{eq:NE-matched-split}, which can be dropped in computing the form off the bolt. In a difference of two matched potentials these summands cancel in a common chart. Also $\varphi_{U'}-\varphi_U$ is locally the real part of a holomorphic function, which can be taken invariant by averaging, and consequently extends to the resolution. This proves smooth extension of every $F_{U'}-F_U$, including on an overlap with an origin chart. The local extensions of the form agree by continuity.
		
		For positivity we give the size of the overlap terms on the scale of the insertion. Fix a large constant $R$ and put $\coordzeta_U=\epsilon z$ on $|\coordzeta_U|\le R\epsilon$. In a bounded slope chart $s_{A_1}=\epsilon^2 s$ and $z_{A_1}$ is unchanged. On this fixed resolved model ball the two factors $h_U,h_{U'}$ agree at $s_{A_1}=0$ by the normal change of frame. Their difference after scaling is therefore $O_R(\epsilon^2)$ in $C^2$, also in the trace variables. Applying \eqref{eq:NE-matched-split} at unit scale, including its overall factor $\epsilon^2$, shows that the matched difference is $O_R(\epsilon^4)$ in $C^2$. The rest of $F_{U'}-F_U$ is smooth as just proved and is $O(|\coordzeta_U|^4)$ by \eqref{eq:sigma-FU-off} and \eqref{eq:sigma-normal-quadratic-overlap}. Its Taylor expansion in $s_{A_1},\bar s_{A_1}$ starts in degree two, so it has the same scaled bound. The partition and its first two derivatives are uniformly bounded in the scaled charts. Thus the entire sum contributes $O_R(\epsilon^4)$ to the matrix of the form there.
		
		In these coordinates the normal block of $dd^c\Phi^{\mathrm{mat}}_{\epsilon,U}$ is $\epsilon^2$ times the unit Eguchi--Hanson block in the normal Hermitian metric. It is bounded below by $c_R\epsilon^2$ up to and including the bolt, since the linear isometry to the standard Hermitian space lifts to the resolution. The mixed block is $O_R(\epsilon^2)$, and the tangential block of the full form is the positive trace block plus $O_R(\epsilon^2)$. This includes $P_U$, whose restriction to each normal fibre is pluriharmonic. Taking the Schur complement of the tangential block costs only $O_R(\epsilon^4)$ in the normal block, proving positivity for small $\epsilon$ on this ball.
		
		On the remaining part of the insertion, where $|\coordzeta_U|\ge R\epsilon$, use instead \eqref{eq:sigma-FU-off}. The matched tail and the fourth order remainder have derivatives of order $j\le2$ bounded by
		\[
		C_j\bigl(\epsilon^4|\coordzeta_U|^{-2-j}+|\coordzeta_U|^{4-j}\bigr).
		\]
		On a transition band $u_U\asymp\tauscalingdelta$ the cutoff derivatives cost at most $C_j|\coordzeta_U|^{-j}$. The radii on overlaps are uniformly comparable, and consequently the perturbation of the original form is bounded by $C(R^{-4}+\tauscalingdelta)$ throughout this region. Choose $R$ first and then $\epsilon$. These choices are uniform by compactness on the bounded part and \eqref{eq:sigma-tube-potential} on the tails. Outside the supports the descended form is unchanged, proving the assertion.
	\end{proof}
	
	\subsection{Volume form correction along the northeast tail}\label{subsec:northeast-volume-error}
	
	We now turn to the second task of this section, namely the correction of the volume form of $\omega_{\mathrm{glu}}^{\sigma}$ along the tails of $\widehat{\Pi}$. The difficulty is the same as in the $\tau$-case. On the transverse cutoff band the fibre determinant of $\omega_{\mathrm{glu}}^{\sigma}$ differs from its target by the matched Eguchi--Hanson tail, which varies along the curve only through the slowly varying normal coefficients and therefore has no decay along the ends of $\widehat{\Pi}$. The correction is again performed on a conical region containing the fixed line. On the northeast end the model space on the product cover has fibre $\mathbb{R}^{3}\times S^{1}$, which satisfies the $\mathrm{SOB}(3)$ condition of \S\ref{subsec:hein-analysis}, while the base is, in the sense of covering spaces, a flat $\mathbb{R}\times S^{1}$.
	
	The tails of $\Pi$ are disjoint from the fibre over the origin, which is the only place where $\Pi$ meets the exceptional divisor of $\pi_{\tau}$, so the discussion can be carried out on the covering space $\mathcal{N}$. The construction is invariant under the reflection and is transported by $\tau$ to its two conjugates. Thus it applies equally near the other two reflection lines $\tau_{B}(\fixsigma)$ and $\tau_{B}^{2}(\fixsigma)$, descends to $\widehat{\mathcal{N}}$, and then extends across the resolution $\mathcal{Y}$. In this sense, the tail discussion is equivalent to working directly on the quotient of the relevant part of $\mathcal{N}$ by $\sigma$.
	
	It is useful to keep the final model in mind from the outset. The transverse quotient of the flat $\mathbb R^3\times S^1$ has two $A_1$ points. Resolving them and correcting the metric gives the ALF factor of type $D_2$. Its product with the flat tangential cylinder is the model on a double cover. The simultaneous half-period translation will be retained when descending to the model itself.
	
	The correction is transplanted from a conical region around the northeast tail of $\fixsigma$. With the flat metric $g_A$ of \eqref{def:metricgA}, the exact transverse $g_A$-distance to $\fixsigma$ is
	\begin{equation}\label{eq:sigma-cone-ratio}
		\conedist:=\sqrt{\frac{3\scaling}{2}(\mu^-)^2+3\scaling^2|\eta|^2},
	\end{equation}
	and one has
	\begin{equation}\label{eq:NE-rA-split}
		r_A^2=\frac{\scaling}{2}(\mu^+)^2+\conedist^2 .
	\end{equation}
	The northeast cone region is
	\begin{equation}\label{eq:sigma-NE-cone}
		\NEmodregion:=\Bigl\{|\mu|_A> K_\sigma,\ \mu^+>0,\
		\conedist< 2\theta_\sigma|\mu|_A\Bigr\},
	\end{equation}
	where the threshold $K_\sigma\geq1$ will be taken large and the aperture $\theta_\sigma>0$ is fixed once and for all so small that the cone regions around the tails of the three reflection lines $\fixsigma$, $\tau_B(\fixsigma)$, $\tau_B^2(\fixsigma)$ are pairwise disjoint, that each of them contains the corresponding tail tube with a uniform margin, and that they are disjoint from the support of the correction $\taualgPhi$ of \S\ref{subsec:asymptotic-MA-general}. For the last point, recall that $\taualgPhi$ is supported where $|\eta|\ge\tauKsharp$ and $|\mu|_A\le2\theta_\tau|\eta|$. On $\NEmodregion$, the bound $\conedist\le2\theta_\sigma|\mu|_A$ gives $|\eta|\le C\theta_\sigma|\mu|_A$, hence $|\mu|_A\ge c\theta_\sigma^{-1}|\eta|$. For $\theta_\sigma$ sufficiently small this is incompatible with $|\mu|_A\le2\theta_\tau|\eta|$ when $|\eta|\ge\tauKsharp$. Thus the plain weight $|\mu|_A$ can be used in \eqref{eq:sigma-NE-cone}. Since $K_\sigma\ge1$, it is uniformly equivalent to $(1+|\mu|_A^2)^{1/2}$ there.
	
	We work on slightly larger cones whenever a closure or a derivative at the boundary is involved. On the regular base write
	\begin{equation}\label{eq:NE-cutoffs}
		\chi_{\mu}=1-\chi\Bigl(\frac{4|\mu|_A}{5K_\sigma}\Bigr),
		\qquad
		\chi_L:=\chi\Bigl(\frac{\conedist}{\theta_\sigma|\mu|_A}\Bigr),
	\end{equation}
	with the cutoff $\chi$ of \S\ref{subsec:Fix-sigma-geometry-general}. Thus $\chi_L=1$ for $\conedist\le\theta_\sigma|\mu|_A$ and $\chi_L=0$ for $\conedist\ge2\theta_\sigma|\mu|_A$. Both cutoffs are invariant under $\sigma_B$, and $|\mu|_A$ is invariant under the whole planar $S_3$-action. We have left a little room at the inner boundary of $\NEmodregion$ to smooth the radial argument over the exceptional divisor. The radial cutoff so obtained is zero for $|\mu|_A\le6K_\sigma/5$ and one for $|\mu|_A\ge3K_\sigma$.
	
	The northeast model space $\sigmamodel_{NE}$ is the trivial $\mathbb{T}^{2}$-bundle $\mathbb{R}^{2}_{\mu}\times\mathbb{C}_{\eta}\times\mathbb{T}^{2}_{\lambda}$. The cone $\NEmodregion$ is naturally a base region of both $\mathcal{N}$ and $\sigmamodel_{NE}$. The restriction of $\mathcal{N}$ to $\NEmodregion$ is trivial as a principal $\mathbb{T}^{2}$-bundle, and hence the two are isomorphic as principal $\mathbb{T}^{2}$-bundles. The model involution is transported from Definition \ref{def:S3_action_UC} to this trivial bundle, with the base action written explicitly as
	\begin{equation}\label{eq:sigma-model-S3}
		\sigma_{NE}\bigl(\mu_1,\mu_2,\eta;\,e^{i\theta_1},e^{i\theta_2}\bigr)
		=
		\bigl(\mu_2,\mu_1,-\eta;\ \psiS(\eta)\,e^{i\theta_2},\ \psiS(\eta)\,e^{i\theta_1}\bigr),
	\end{equation}
	where $\psiS$ is the $S^1$-valued scalar function of Definition \ref{def:S3_action_UC}. It satisfies $\psiS(\eta)\psiS(-\eta)=1$, and near $\eta=0$ one has $\psiS=(-1)^{k_0}$. Here we use the pinned corner charts at the roots. They extend the trivialisation over the northeast cone across the deleted planes, since the cone meets only the corner region of each copy. The action of $\tau$ sends this cone to the ones over $\tau_B(\fixsigma)$ and $\tau_B^2(\fixsigma)$, permuting the three fixed loci. We use it to transport the whole model, including the identification of the bundles, to the other two cones.
	
	The model Gibbons--Hawking data are the flat limits of the ambient coefficients. On $\NEmodregion$ every edge and ray of every copy of the discriminant locus is at $g_{A}$-distance comparable to $r_{A}$, so
	\begin{equation}\label{eq:NE-limit-VW}
		V=A+O(r_{A}^{-1}),
		\qquad
		W=3\scaling^{2}+O(r_{A}^{-1}),
	\end{equation}
	with one further power of $r_{A}^{-1}$ gained by each derivative in the base variables. We therefore endow $\sigmamodel_{NE}$ with the constant coefficients $a_{ij}$ and $\det A=3\scaling^{2}$, whose curvature \eqref{eq:gh-curvature} vanishes identically. As the flat connection we take the $\sigma_{NE}$-average of the product connection. To fix the additive constant of the argument, extend $\psiS$ over the roots by its locally constant values and take the real lift $F$ on the plane given by
	\[
	\psiS(\eta)=(-1)^{k_0}\exp(\sqrt{-1}F(\eta)),\qquad F(0)=0.
	\]
	Then $F$ vanishes near zero and $F(-\eta)=-F(\eta)$, since the sum is continuous, takes values in $2\pi\mathbb Z$ and vanishes at zero. In particular
	\begin{equation}\label{eq:NE-model-connection}
		\vartheta_{NE,j}:=\frac12\Bigl(d\theta_j+\bigl(\mathcal A_\sigma^{-1}\sigma_{NE}^{*}d\theta\bigr)_j\Bigr)
		=d\theta_j+\frac12\,dF .
	\end{equation}
	The identity $\sigma_B^*dF=-dF$ gives $\sigma_{NE}^*\vartheta_{NE}=\mathcal A_\sigma\vartheta_{NE}$. To fix the isomorphism of the two bundles on $\NEmodregion$, observe that in the pinned trivialisation the difference $\vartheta^0-\vartheta_{NE}$ is closed and basic, since both connections are flat. The base of the cone is contractible, and the primitive can be made covariant by averaging, as in the proof of \eqref{eq:sigma-local-model-angles}. Translation by this primitive gives a $\sigma$-equivariant isomorphism pulling $\vartheta_{NE}$ back to $\vartheta^0$. We shall use this identification before comparing the moment coordinates. By Theorem~\ref{thm:gh-ansatz} the complex structure $J_{NE}$ of the flat model is determined by the $(1,0)$-coframe
	\begin{equation}\label{eq:NE-coframe}
		\zeta_{NE,j}:=a_{jk}\,d\mu_k+\sqrt{-1}\,\vartheta_{NE,j},
		\qquad j=1,2,
	\end{equation}
	together with $d\eta$, the holomorphic volume form
	\begin{equation}\label{eq:NE-Omega}
		\Omega_{NE}:=-\zeta_{NE,1}\wedge\zeta_{NE,2}\wedge d\eta,
	\end{equation}
	the metric $g_{NE}$, and the K\"ahler form
	\begin{equation}\label{eq:NE-omega}
		\omega_{NE}
		=d\mu_j\wedge\vartheta_{NE,j}
		+\frac{\sqrt{-1}}{2}\,3\scaling^{2}\,d\eta\wedge d\bar{\eta}.
	\end{equation}
	Because $\det A=3\scaling^{2}$, the Calabi--Yau condition holds exactly,
	\begin{equation}\label{eq:NE-CY}
		\omega_{NE}^{3}=\frac{3\sqrt{-1}}4\,\Omega_{NE}\wedge\bar{\Omega}_{NE},
	\end{equation}
	and $\sigma_{NE}$ is a holomorphic isometric involution preserving $\Omega_{NE}$.
	
	The GH structure above has a product structure on the double cover of $\sigmamodel_{NE}$. In fact, the vectors $\mathbf{e}_{1}-\mathbf{e}_{2}$ and $\mathbf{e}_{1}+\mathbf{e}_{2}$ span an index-two sublattice of $\mathfrak{t}^{2}_{\mathbb{Z}}$. Exponentiating the corresponding circle subgroups therefore defines a double cover
	\begin{equation}\label{eq:NE-product-cover}
		\widetilde{\sigmamodel}_{NE}
		=\bigl(\mathbb{R}_{\mu^{+}}\times S^{1}_{\theta^{+}}\bigr)
		\times
		\bigl(\mathbb{R}^{3}_{(\mu^{-},\eta)}\times S^{1}_{\theta^{-}}\bigr)
		\longrightarrow\sigmamodel_{NE},
	\end{equation}
	written in the coordinates \eqref{eq:sigma-pm-coordinates}. Split the connection accordingly as
	\begin{equation}\label{eq:NE-connection-pm}
		\vartheta^{\pm}_{NE}:=\frac{\vartheta_{NE,1}\pm\vartheta_{NE,2}}{2}.
	\end{equation}
	With these normalizations,
	\begin{equation}\label{eq:NE-symplectic-split}
		d\mu_j\wedge\vartheta_{NE,j}
		=d\mu^{+}\wedge\vartheta^{+}_{NE}+d\mu^{-}\wedge\vartheta^{-}_{NE}.
	\end{equation}
	We accordingly set
	\begin{equation}\label{eq:NE-kahlerform}
		\begin{aligned}
			\omega_{NE}^{+}
			&=d\mu^{+}\wedge\vartheta^{+}_{NE},
			\\
			\omega_{NE}^{-}
			&=d\mu^{-}\wedge\vartheta^{-}_{NE}
			+\frac{\sqrt{-1}}{2}\,3\scaling^{2}\,d\eta\wedge d\bar{\eta},
		\end{aligned}
	\end{equation}
	so that $\omega_{NE}=\omega_{NE}^{+}+\omega_{NE}^{-}$. The deck transformation of \eqref{eq:NE-product-cover} is the simultaneous half-period shift
	\begin{equation}\label{eq:NE-deck}
		D_{NE}(\mu^{+},\mu^{-},\eta;\theta^{+},\theta^{-})
		=(\mu^{+},\mu^{-},\eta;\theta^{+}+\pi,\theta^{-}+\pi),
	\end{equation}
	and a function, form, or metric on $\widetilde{\sigmamodel}_{NE}$ descends to $\sigmamodel_{NE}$ if and only if it is invariant under $D_{NE}$. The model coframe diagonalizes accordingly:
	\begin{equation}\label{eq:NE-zeta-pm}
		\zeta^{+}_{NE}
		=\frac{\scaling}{2}\,d\mu^{+}+\sqrt{-1}\,\vartheta^{+}_{NE},
		\qquad
		\zeta^{-}_{NE}
		=\frac{3\scaling}{2}\,d\mu^{-}+\sqrt{-1}\,\vartheta^{-}_{NE}.
	\end{equation}
	Set
	\begin{equation}\label{eq:NE-Omega-split}
		\Omega_{NE}^{+}
		:=-\sqrt{-1}\,\Bigl(\frac{\scaling}{2}\Bigr)^{-1/2}\zeta^{+}_{NE},
		\qquad
		\Omega_{NE}^{-}
		:=\sqrt{-1}\,\zeta^{-}_{NE}\wedge d\bigl(\sqrt{2\scaling}\,\eta\bigr),
	\end{equation}
	it is easy to see that $\Omega_{NE}=\Omega_{NE}^{+}\wedge\Omega_{NE}^{-}$, that $\omega_{NE}^{+}=\frac{\sqrt{-1}}{2}\,\Omega_{NE}^{+}\wedge\bar{\Omega}_{NE}^{+}$, and that $(\omega_{NE}^{-})^{2}=\frac{1}{2}\,\Omega_{NE}^{-}\wedge\bar{\Omega}_{NE}^{-}$. The metric splits as
	\begin{equation}\label{eq:NE-metric-split}
		\begin{aligned}
			g_{NE}
			={}&
			\Bigl(\frac{\scaling}{2}(d\mu^{+})^{2}
			+\Bigl(\frac{\scaling}{2}\Bigr)^{-1}(\vartheta^{+}_{NE})^{2}\Bigr)
			\\
			&+
			\Bigl(\frac{3\scaling}{2}\bigl((d\mu^{-})^{2}+2\scaling|d\eta|^{2}\bigr)
			+\Bigl(\frac{3\scaling}{2}\Bigr)^{-1}(\vartheta^{-}_{NE})^{2}\Bigr),
		\end{aligned}
	\end{equation}
	which is the orthogonal splitting $g_{NE}=g_{NE}^+\oplus g_{NE}^-$ corresponding to $\omega_{NE}^{\pm}$. In the original trivialisation the tangential member of the coframe contains the base form $\tfrac12 dF$, mixing the tangential circle with the $\eta$-directions. To exhibit the strict product of the flat tangential cylinder and the flat transverse $\mathbb R^3\times S^1$, define the gauge translation
	\begin{equation}\label{eq:NE-gauge}
		\gaugeNE(\mu,\eta;\theta_1,\theta_2)=
		(\mu,\eta;\theta_1+F(\eta)/2,\theta_2+F(\eta)/2),
	\end{equation}
	covering the identity of the base. It commutes with the deck transformation $D_{NE}$ of \eqref{eq:NE-deck}, the shift depending only on $\eta$, and is therefore likewise defined on the double cover \eqref{eq:NE-product-cover}. In the direction indicated in \eqref{eq:NE-gauge} one has $\gaugeNE^*d\theta_j=\vartheta_{NE,j}$. Thus $\gaugeNE$ is a holomorphic isometry from the model with the averaged connection to the model with the product connection. We carry out the transverse insertion and the volume correction on the latter and pull them back by $\gaugeNE$.
	
	The involution on the transformed side is $\gaugeNE\circ\sigma_{NE}\circ\gaugeNE^{-1}$. In each of the original circle factors its translation, in addition to the swap, is
	\[
	-\tfrac12F(\eta)+k_0\pi+F(\eta)+\tfrac12F(-\eta)=k_0\pi .
	\]
	No further covering of the $\eta$-plane is needed to undo the twist. In \S\ref{subsec:asymptotic-MA-general} it was the winding of $\varphiS$ which led to the triple cover $\eta=\rootsv^3$. The double cover here is due to the lattice of the tangential and transverse circles.
	
	The involution $\sigma_{NE}$ preserves the covering \eqref{eq:NE-product-cover}. The swap $\mathcal{A}_{\sigma}$ fixes $\mathbf{e}_{1}+\mathbf{e}_{2}$ and sends $\mathbf{e}_{1}-\mathbf{e}_{2}$ to its negative, and hence preserves the defining sublattice, while a fibre translation always lifts. In the product coordinates the relations $e^{i\theta_1}=e^{i(\theta^{+}+\theta^{-})}$ and $e^{i\theta_2}=e^{i(\theta^{+}-\theta^{-})}$ show that the two lifts differ by the deck transformation. On the transformed side take the lift
	\begin{equation}\label{eq:NE-sigma-lift-global}
		\widetilde\sigma_{NE}(\mu^+,\mu^-,\eta;\,e^{i\theta^+},e^{i\theta^-})
		=(\mu^+,-\mu^-,-\eta;\,e^{i\theta^+},(-1)^{k_0}e^{-i\theta^-}),
	\end{equation}
	the other lift being $D_{NE}\circ\widetilde{\sigma}_{NE}$. This is the lift with nonempty fixed locus. Indeed, near $\eta=0$ one has $\psiS=(-1)^{k_0}$, so the fibre part is $\bigl(e^{i\theta^{+}},(-1)^{k_0}e^{-i\theta^{-}}\bigr)$. For $k_0$ even the fixed circles are $\theta^{-}\in\{0,\pi\}$, while for $k_0$ odd they are $\theta^{-}\in\{\pi/2,3\pi/2\}$. The fixed locus is the union of the two cylinders, which are exchanged by $D_{NE}$. The other lift has a translation by $\pi$ on the tangential circle and is free. The transverse quotient $\bigl(\mathbb{R}^{3}\times S^{1}_{\mathrm{cl}}\bigr)/\langle\widetilde{\sigma}_{NE}\rangle$ therefore has two $A_1$ singular points on the circle over the origin, and the quotient $\widetilde{\sigmamodel}_{NE}/\langle\widetilde{\sigma}_{NE}\rangle$ has two $A_1$-singular cylinders, the products of these points with the tangential cylinder. Downstairs the two cylinders have the same image.
	
	We first recall the tail part of the gluing of \S\ref{subsec:Fix-sigma-geometry-general}, made explicit on the northeast tail chart $(\eigengamma^+,\eigengamma^-,\eta)$ of Lemma~\ref{lem:sigma-eigen-tail}. The chartwise potential, the normal quadratic, and the matched Eguchi--Hanson potential are
	\[
	\varphi_U=\phi^{\parallel}_U\circ\mathfrak r_U+\tfrac12\,u_U+P_U+Q_U,
	\qquad
	u_U=\sum_{j,l=1}^{2}\mathfrak g_{U,j\bar l}(r_U)\,\coordzeta_{U,j}\bar\coordzeta_{U,l},
	\]
	of \eqref{eq:sigma-chartwise-potential} and \eqref{eq:sigma-normal-quadratic}, with $Q_U=O\bigl(|(\eigengamma^-,\eta)|^4\bigr)$, and the matched Eguchi--Hanson potential and cutoff
	\[
	\Phi^{\mathrm{mat}}_{\epsilon,U}=\frac{\epsilon^2}{2}\,\Phi_1\!\Bigl(\frac{u_U^{1/2}}{\epsilon}\Bigr),
	\qquad
	\chi_{\epsilon,U}:=\chi\bigl(u_U/\tauscalingdelta\bigr),
	\qquad
	\tauscalingdelta=\epsilon^{3/2},
	\]
	of \eqref{eq:sigma-EH-matched}. With
	\[
	F_U
	=\Phi^{\mathrm{mat}}_{\epsilon,U}-\varphi_U+\phi^{\parallel}_U\circ\mathfrak r_U+P_U
	=\Phi^{\mathrm{mat}}_{\epsilon,U}-\tfrac12\,u_U-Q_U
	\]
	of \eqref{eq:sigma-FU} and \eqref{eq:sigma-FU-off}, the glued metric \eqref{eq:sigma-glued-metric} reads, the northeast tail being covered by the single chart $U$,
	\begin{equation}\label{eq:NE-tail-glued}
		\omega_{\mathrm{glu}}^{\sigma}
		=
		\omega_{\mathrm{fin}}+dd^c\bigl(\chi_{\epsilon,U}F_U\bigr).
	\end{equation}
	Thus on the insertion core $\{u_U\leq\tauscalingdelta\}$ one has $\omega_{\mathrm{glu}}^{\sigma}=dd^c\bigl(\Phi^{\mathrm{mat}}_{\epsilon,U}+\phi^{\parallel}_U\circ\mathfrak r_U+P_U\bigr)$, on the transition band $\{\tauscalingdelta\leq u_U\leq2\tauscalingdelta\}$ the expansion \eqref{eq:sigma-match-tail-est} applies, and outside the support $\omega_{\mathrm{glu}}^{\sigma}=\omega_{\mathrm{fin}}=\GHw$.
	
	For the comparison near the exceptional divisor we use a K\"ahler potential of $\GHw$ adapted to the northeast tail. Starting on the mirror surface $\mirrorsigma$ of \eqref{eq:mirror-surface}, write a point of the transverse segment as $(\mu^+,s\mu^-)$, meaning $\mu_1=(\mu^++s\mu^-)/2$ and $\mu_2=(\mu^+-s\mu^-)/2$, and set
	\begin{equation}\label{eq:NE-R}
		R_{NE}(\mu,\eta)
		:=\frac14\int_0^1(1-s)\,
		\bigl(V_{11}-2V_{12}+V_{22}\bigr)\bigl(\mu^+,s\mu^-,\eta\bigr)\,(\mu^-)^{2}\,ds .
	\end{equation}
	On the cone \eqref{eq:sigma-NE-cone} with $\theta_\sigma<1/2$ one has, for $0\leq s\leq1$,
	\begin{equation}\label{eq:NE-segment-comparable}
		r_A\bigl(\mu^+,s\mu^-,\eta\bigr)^2
		\geq\bigl(1-4\theta_\sigma^2\bigr)\,r_A(\mu,\eta)^2 ,
	\end{equation}
	so the whole segment stays in the regular region, at distance comparable to $r_A$ from the discriminant locus, and \eqref{eq:NE-limit-VW} applies along it. Consequently, for every $j\ge0$,
	\begin{equation}\label{eq:NE-R-estimates}
		\partial_\eta^j\Bigl(R_{NE}-\frac{3\scaling}{4}(\mu^-)^2\Bigr)
		=O\bigl(r_A^{-1-j}(\mu^-)^2\bigr),
	\end{equation}
	where the derivatives in $\eta$ may be taken in either real direction. The quadratic subtracted here is the contribution of $A$ itself. Each further derivative of the integrated coefficient gains one power of $r_A^{-1}$, and derivatives hitting $(\mu^-)^2$ lower its degree in the usual way. Next choose functions $\NEfunB(\mu^+,\eta)$ and $\NEfunC(\mu^+,\eta)$ on the mirror surface in the fixed tube, solving
	\begin{equation}\label{eq:NE-BC}
		\begin{aligned}
			\frac{\partial\NEfunB}{\partial\mu^+}
			&=\frac14\,\bigl(V_{11}-V_{22}\bigr)\big|_{\mirrorsigma},
			&\qquad
			4\,\frac{\partial^2\NEfunB}{\partial\eta\,\partial\bar\eta}
			&=-\frac{\partial W}{\partial\mu^-}\Big|_{\mirrorsigma},
			\\
			\frac{\partial^2\NEfunC}{\partial(\mu^+)^2}
			&=\frac14\,\bigl(V_{11}+2V_{12}+V_{22}\bigr)\big|_{\mirrorsigma},
			&\qquad
			4\,\frac{\partial^2\NEfunC}{\partial\eta\,\partial\bar\eta}
			&=-W\big|_{\mirrorsigma}.
		\end{aligned}
	\end{equation}
	
	We can make this choice compatibly with the primitives of Lemma~\ref{lem:sigma-eigen-tail}. Take $\NEfunB=y^-|_{\mirrorsigma}$ and $\partial_{\mu^+}\NEfunC=y^+|_{\mirrorsigma}$. The moment equations follow by differentiation, and \eqref{eq:sigma-q-identity} together with $4\partial_{\bar\eta}A_i=-\partial_{\mu_i}N$ gives $4\partial_{\eta\bar\eta}y^\pm=-\partial_{\mu^\pm}W$. Thus the first transverse equation holds and the error in the second is independent of $\mu^+$. Solving a Poisson equation on the $\eta$-disc for the remaining integration constant gives the second equation. We take the even solution there. Then
	\begin{equation}\label{eq:NE-Phi}
		\Phi_{NE}(\mu,\eta)
		:=R_{NE}(\mu,\eta)+\mu^-\,\NEfunB(\mu^+,\eta)+\NEfunC(\mu^+,\eta)
	\end{equation}
	satisfies
	\[
	\begin{aligned}
		\frac{\partial^2\Phi_{NE}}{\partial(\mu^+)^2}
		&=\frac14\bigl(V_{11}+2V_{12}+V_{22}\bigr), &
		\frac{\partial^2\Phi_{NE}}{\partial\mu^+\partial\mu^-}
		&=\frac14\bigl(V_{11}-V_{22}\bigr),\\
		\frac{\partial^2\Phi_{NE}}{\partial(\mu^-)^2}
		&=\frac14\bigl(V_{11}-2V_{12}+V_{22}\bigr), &
		-4\,\frac{\partial^2\Phi_{NE}}{\partial\eta\,\partial\bar\eta}
		&=W
	\end{aligned}
	\]
	exactly. The Hessian identities hold by the radial quadrature in $\mu^-$ together with the $\mu^+$-equations of \eqref{eq:NE-BC} and the first condition of \eqref{eq:gh-integrability}, and the last identity follows because the error is affine in $\mu$ by the second condition of \eqref{eq:gh-integrability} and is killed on the mirror surface by the $\eta$-equations of \eqref{eq:NE-BC}. Since $(V_{11}-V_{22})|_{\mirrorsigma}$ and $\partial_{\mu^-}W|_{\mirrorsigma}$ are odd under $(\mu^+,\eta)\mapsto(\mu^+,-\eta)$ while $(V_{11}+2V_{12}+V_{22})|_{\mirrorsigma}$ and $W|_{\mirrorsigma}$ are even, one can take $\NEfunB$ odd and $\NEfunC$ even in $\eta$, and then $\Phi_{NE}$ is $\sigma_B$-invariant. The Legendre potential of Lemma~\ref{lem:gh-legendre},
	\begin{equation}\label{eq:NE-Legendre}
		\begin{aligned}
			\phi_{NE}
			&:{}=\mu_j\frac{\partial\Phi_{NE}}{\partial\mu_j}-\Phi_{NE}
			\\
			&=\bigl(\mu^+\partial_{\mu^+}+\mu^-\partial_{\mu^-}-1\bigr)R_{NE}
			+\frac14\,\mu^+\mu^-\,\bigl(V_{11}-V_{22}\bigr)\big|_{\mirrorsigma}
			+\bigl(\mu^+\partial_{\mu^+}-1\bigr)\NEfunC,
		\end{aligned}
	\end{equation}
	with $dd^c\phi_{NE}=\GHw$, is therefore $\sigma$-invariant on the tube. In this formula the terms linear in the moments in \eqref{eq:gh-potential-freedom} cancel. A term independent of the moments remains, with the opposite sign, as a pluriharmonic function of $\eta$.
	
	We record how the remaining freedom is fixed in comparing this potential with the one used in \S\ref{subsec:Fix-sigma-geometry-general}. Along the fixed curve we require
	\[
	\phi_{NE}\big|_{\Pi}=\phi^{\parallel}_U
	\qquad\text{on the northeast tail of }\Pi ,
	\]
	where $\phi^\parallel_U=\varphi_U|_{\Pi}$ depends only on $\operatorname{Re}\eigengamma^+$. Along the tail one has
	\[
	\frac{d\mu^+}{d\operatorname{Re}\eigengamma^+}=\frac{2}{\scaling}+O\bigl((1+|\operatorname{Re}\eigengamma^+|)^{-1}\bigr),
	\]
	which follows on differentiating $p^{-1}$ in \eqref{eq:sigma-log-est}. On the fixed curve,
	\[
	\phi_{NE}\big|_{\fixsigma}=\bigl(\mu^+\partial_{\mu^+}-1\bigr)\NEfunC(\mu^+,0).
	\]
	The operator $\mu^+\partial_{\mu^+}-1$ is inverted by quadrature, since
	\[
	\frac{d}{d\mu^+}\Bigl(\frac{\NEfunC(\mu^+,0)}{\mu^+}\Bigr)
	=\frac{\phi^{\parallel}_U(p(\mu^+))}{(\mu^+)^2},
	\]
	and its kernel $\{c\mu^+\}$ is invisible in $\phi_{NE}$. Indeed the derivative in $\mu^+$ of both sides of the restriction identity is $\mu^+p'(\mu^+)$, so a constant fixes the equality. More generally the moment derivatives of $\Phi_{NE}$ are precisely $y^+,y^-$ by construction. In the coordinates $(r,y,\eta)$ the Legendre potential and \eqref{eq:sigma-tube-potential} before quadratic normalization thus have the same derivatives in $r,y$. Their difference is a pluriharmonic function of $\eta$ alone, vanishing at zero. We remove it by the remaining freedom in $\NEfunC$. This fixes the representative on the whole tube. The identifications on the other two tails are obtained by $\tau$-transport.
	
	On the northeast tail chart of Lemma~\ref{lem:sigma-eigen-tail}, with product coordinates $(\eigengamma^+,\eigengamma^-,\eta)$ and fixed curve $\{\eigengamma^-=0,\ \eta=0\}$, the retraction to the fixed curve is the plain projection
	\begin{equation}\label{eq:NE-retraction}
		\mathfrak r_{NE}(\eigengamma^+,\eigengamma^-,\eta)=\eigengamma^+,
	\end{equation}
	where on the right-hand side the fixed curve is identified with the cylinder of the first coordinate. Write $\phi^{\parallel}_{NE}$ for the restriction of $\phi_{NE}$ to the fixed curve, a function of $\operatorname{Re}\eigengamma^+$ alone, independent of the point of the fixed fibre circle. The choice of representative just made gives $\phi^{\parallel}_{NE}=\phi^{\parallel}_U$, so that on this chart $\varphi_U=\phi_{NE}$, $\phi^{\parallel}_U=\phi^{\parallel}_{NE}$, and $\mathfrak r_U=\mathfrak r_{NE}$. There is no term linear in the normal variables. Along the fixed curve $\partial_{\mu^-}\phi_{NE}|_{\fixsigma}=\frac14\mu^+(V_{11}-V_{22})|_{\fixsigma}=0$ by the $\sigma_B$-symmetry, and the $\eta$-linear coefficient $\bigl(\mu^+\partial_{\mu^+}-1\bigr)\partial_\eta\NEfunC|_{\fixsigma}$ is constant along $\fixsigma$, since its $\mu^+$-derivative is $\frac14\mu^+\,\partial_\eta(V_{11}+2V_{12}+V_{22})|_{\fixsigma}=0$ by the same symmetry, so the constant is removed by the freedom \eqref{eq:gh-potential-freedom}. Expanding the $\sigma$-invariant potential in the two odd normal variables therefore gives
	\begin{equation}\label{eq:NE-potential-expansion}
		\phi_{NE}
		=\phi^{\parallel}_{NE}\circ\mathfrak r_{NE}
		+\frac12\,u_U+P_U+Q_U,
	\end{equation}
	where the comparison of the normal Hermitian components of $dd^c\phi_{NE}=\GHw$ along the fixed curve identifies the Hermitian quadratic part with $\tfrac12u_U$, with $u_U$ the normal quadratic \eqref{eq:sigma-normal-quadratic}, as in the proof of Proposition~\ref{prop:normal-form-general}. Here $Q_U=O\bigl(|(\eigengamma^-,\eta)|^4\bigr)$. More explicitly,
	\begin{equation}\label{eq:NE-P-three-types}
		P_U
		=\operatorname{Re}\Bigl(
		c_{20}(\eigengamma^+)\,(\eigengamma^-)^2
		+c_{11}(\eigengamma^+)\,\eigengamma^-\eta
		+c_{02}(\eigengamma^+)\,\eta^2
		\Bigr).
	\end{equation}
	Thus the $\sigma$ case has exactly the three invariant holomorphic quadratic types $(\eigengamma^-)^2$, $\eigengamma^-\eta$, and $\eta^2$, in place of the single type $\coordzeta_{U,1}\coordzeta_{U,2}$ of Proposition~\ref{prop:normal-form-general}. The same construction applied to the constant northeast data $(A,3\scaling^2)$ gives the flat potential and its quadratic jet
	\[
	P^{\flat}_{NE}
	=\operatorname{Re}\Bigl(
	c^{\flat}_{20}\,(\eigengamma^-)^2
	+c^{\flat}_{11}\,\eigengamma^-\eta
	+c^{\flat}_{02}\,\eta^2
	\Bigr),
	\]
	with constant coefficients along the tail, after the flat model chart is identified with the ambient tail chart. We subtract $P^{\flat}_{NE}$ from $\phi_{NE}$. This is pluriharmonic, hence does not change $\GHw$, and it descends across the $A_1$ resolution. This is the analogue of subtracting $\operatorname{Re}\bigl(\tfrac{1}{18\scaling}\coordzeta_1\coordzeta_2\bigr)$ in the proof of Proposition~\ref{prop:normal-form-general}. This is the normalization already made after \eqref{eq:sigma-tube-potential}. The coefficients along the fixed curve depend only on $\operatorname{Re}\eigengamma^+$ by invariance under the tangential circle. Write $u_{NE}$ for the normal quadratic of the flat model, whose Gram matrix in $(\eigengamma^-,\eta)$ is $\mathfrak g^\flat=\operatorname{diag}(1/(3\scaling),3\scaling^2/2)$. To see the first entry directly, write $y=(\eigengamma^-+\bar{\eigengamma}^-)/2$ in the transverse potential. Then $y^2/(3\scaling)$ is the sum of $|\eigengamma^-|^2/(6\scaling)$ and $\operatorname{Re}((\eigengamma^-)^2)/(6\scaling)$. The latter is exactly the pure term subtracted above. The $\eta$-term is already Hermitian. With $c_{ab}$ denoting the coefficients after subtraction we have
	\begin{equation}\label{eq:NE-quadratic-normalization}
		\begin{aligned}
			\mathfrak g_{U,j\bar l}-\mathfrak g^{\flat}_{j\bar l}&=O\bigl(r_A^{-1}\bigr),
			&\qquad
			&c_{ab}=O\bigl(r_A^{-1}\bigr),
			\\
			u_U-u_{NE}&=O\bigl(r_A^{-1}|(\eigengamma^-,\eta)|^2\bigr),
			&\qquad
			&Q_U=O\bigl(r_A^{-1}|(\eigengamma^-,\eta)|^4\bigr),
		\end{aligned}
	\end{equation}
	with the same estimates for derivatives in the tangential variables and with the orders of vanishing reduced by one per normal derivative until zero. Indeed the two integrals of the differences of inverse moment coordinates in \eqref{eq:sigma-tube-potential} are $O(r_A^{-1})$ in every fixed norm. Taylor's formula in the odd variables gives the estimates, including the fourth order remainder by parity. Thus every one of the three holomorphic quadratic coefficients vanishes at infinity, while the remaining Hermitian quadratic mismatch is precisely $u_U-u_{NE}$.
	
	The base potential has a simple form in the cylinder coordinate. Along the fixed curve the coordinates $\eta$ and $\mu^-$ are constant, so the restriction of $\GHw$ is $\GHw|_{\Pi}=d\mu^+\wedge d\theta^+$, which is invariant under the imaginary period $\eigengamma^+\mapsto \eigengamma^++2\pi\sqrt{-1}$ of the cylinder coordinate of Lemma~\ref{lem:sigma-eigen-tail}. The base potential $\phi^{\parallel}_{NE}$, being invariant under the tangential circle, is a function of $\operatorname{Re}\eigengamma^+$ alone, and its flat value is
	\begin{equation}\label{eq:NE-base-potential}
		\phi^{\parallel}_{\flat}
		=\frac{1}{\scaling}\,(\operatorname{Re}\eigengamma^+)^2 .
	\end{equation}
	The model potential has the same invariance. On the model cylinder the metric and the potential depend on the cylinder coordinate only through $\operatorname{Re}\eigengamma^+$. (This invariance will not be used in what follows.)
	
	We now insert the Eguchi--Hanson model at the two singular points of the transverse quotient, with the same gluing parameter $\epsilon$ at the two points exchanged by $D_{NE}$ and with the holomorphic volume normalization given by $\Omega^-_{NE}$. The construction is the constant-coefficient specialization of the gluing recalled above. The transverse factor is the flat $\mathbb R^3_{(\mu^-,\eta)}\times S^1_{\theta^-}$ of \eqref{eq:NE-metric-split}, near each of its two fixed points the involution is $-1$ in unit normal coordinates, and the flat normal quadratic $u_{NE}$, the constant limit of \eqref{eq:sigma-normal-quadratic}, makes $\tfrac12u_{NE}$ the flat transverse potential, so that $dd^c\bigl(\tfrac12u_{NE}\bigr)=\omega^-_{NE}$ and $u_{NE}$ is invariant under $\widetilde\sigma_{NE}$ and $D_{NE}$. With $\tauscalingdelta=\epsilon^{3/2}$ as before, set
	\begin{equation}\label{eq:NE-matched-model}
		\Phi^{\mathrm{mat}}_{\epsilon,NE}
		:=\frac{\epsilon^2}{2}\,\Phi_1\!\Bigl(\frac{u_{NE}^{1/2}}{\epsilon}\Bigr),
		\qquad
		\chi_{\epsilon,NE}:=\chi\Bigl(\frac{u_{NE}}{\tauscalingdelta}\Bigr),
	\end{equation}
	and define the transverse glued metric
	\begin{equation}\label{eq:NE-transverse-glued}
		\omega^-_{NE,\mathrm{glu}}
		:=
		\omega^-_{NE}
		+
		dd^c\Bigl(\chi_{\epsilon,NE}\bigl(\Phi^{\mathrm{mat}}_{\epsilon,NE}-\tfrac12u_{NE}\bigr)\Bigr),
	\end{equation}
	the insertion being performed at both fixed points. By \eqref{eq:EH-log-sigma} this extends smoothly across the two bolts. On $\{u_{NE}\leq\tauscalingdelta\}$ it is the Eguchi--Hanson form $dd^c\Phi^{\mathrm{mat}}_{\epsilon,NE}$, and off $\{u_{NE}\leq2\tauscalingdelta\}$ it is the flat quotient metric. Denote by $\hat X_{NE}$ the resulting crepant resolution of the transverse quotient. The form $\omega^-_{NE,\mathrm{glu}}$ descends to it as the glued reference metric. Taking the product with the tangential cylinder gives the model glued metric
	\begin{equation}\label{eq:NE-model-glued}
		\omega_{NE,\mathrm{glu}}
		:=\omega_{NE}^++\omega^-_{NE,\mathrm{glu}}.
	\end{equation}
	
	Its descent rests on the symmetry of each ingredient of the insertion. Near each fixed point the involution $\widetilde\sigma_{NE}$ acts by $-\mathrm{id}$ in unit normal coordinates of the transverse $\mathbb C^2$, and a pointwise unitarization of the normal fibres is a linear automorphism of $\mathbb C^2$, hence commutes with $-\mathrm{id}$. The normal quadratic $u_{NE}$, being Hermitian in the normal coordinates, is invariant under $-\mathrm{id}$, and is therefore $\widetilde\sigma_{NE}$-invariant, while $D_{NE}$ exchanges the two fixed points and preserves $u_{NE}$. The Eguchi--Hanson potential $\Phi_1$ is radial, hence $U(2)$-invariant, so $\Phi^{\mathrm{mat}}_{\epsilon,NE}$ and the cutoff $\chi_{\epsilon,NE}$ are functions of $u_{NE}$ alone and inherit both invariances, the same gluing parameter $\epsilon$ being used at the two $D_{NE}$-exchanged fixed points. The correction $dd^c\bigl(\chi_{\epsilon,NE}(\Phi^{\mathrm{mat}}_{\epsilon,NE}-\tfrac12u_{NE})\bigr)$ is consequently invariant under $\widetilde{\sigma}_{NE}$ and $D_{NE}$, and so are $\omega^-_{NE,\mathrm{glu}}$ and $\omega_{NE,\mathrm{glu}}$. Hence $\omega_{NE,\mathrm{glu}}$ descends to the crepant resolution of $\sigmamodel_{NE}/\langle\sigma_{NE}\rangle$. The end of $\hat X_{NE}$ is the quotient of the flat $\mathbb R^3\times S^1$ end by the free involution outside a compact set. It has cubic volume growth. The curvature and its derivatives are bounded and we have the quasi-atlases of Lemma~\ref{lem:hein-quasi-atlas-existence}. The source
	\begin{equation}\label{eq:NE-MA-source}
		f_{NE}:=
		\log\frac{{\omega^-_{NE,\mathrm{glu}}}^2}
		{\frac12\,\Omega^-_{NE}\wedge\bar\Omega^-_{NE}}
	\end{equation}
	is compactly supported, since outside the insertion region the glued metric is the flat quotient metric, for which the Calabi--Yau identity holds exactly. The whole construction lifts compatibly with the product decomposition. Resolving the transverse quotient along the two singular cylinders on the product cover gives the product of the tangential cylinder and $\hat X_{NE}$, and the lifted glued form is the sum of $\omega^+_{NE}$ and the transverse glued form. The volume correction is therefore a purely transverse problem. All these assertions are made on the transformed side of \eqref{eq:NE-gauge}. The gauge itself is the identity near $\eta=0$ and hence lifts across the two exceptional curves. We shall consider the identification with the original resolution separately below.
	
	We verify the hypotheses of Proposition~\ref{prop:hein-MA-existence} for this surface. We give the argument also for the southwest transverse background used in the next subsection, where outside a compact set the circle metric is that of a multi-Taub--NUT space modulo the involution. On the double cover of either end let $\rho$ be the Euclidean base radius, including the constant factor in the limiting metric. The circle lengths are bounded above and below, the horizontal metric is $(1+O(\rho^{-1}))$ times the Euclidean metric, and the Ricci tensor is zero there. Horizontal lifts and bounded fibre diameters give $d(o,\cdot)=\rho+O(1+\log\rho)$ for a fixed point $o$. Integration over the base gives the upper cubic volume bound, and lifting a small base ball of radius $c\rho$ and including its fibres gives the lower bound in Definition~\ref{def:hein-SOB}.
	
	For the connectedness of distance annuli, the outward horizontal radial field makes a uniformly acute angle with the terminal velocities of minimizing segments from $o$ sufficiently far out. Indeed $|\nabla\rho|=1+O(\rho^{-1})$ and $|\nabla^2\rho|\le C/\rho$ by the flat formula or the point potentials. On the last $c\rho$ units of such a segment the radius stays comparable to its terminal value, and its mean derivative there tends to one by the distance estimate. The terminal derivative differs from that mean by at most $C'c$. Taking $c$ small proves the assertion. The first variation formula now gives strict increase of $d(o,\cdot)$ along the horizontal radial flow, including at a cut point by using all minimizing terminal velocities. Consequently every sufficiently large distance sphere is a continuous graph along this flow over a fixed connected circle bundle quotient, and the intervening open annuli are connected. This proves $\mathrm{SOB}(3)$.
	
	Since $f_{NE}$ is compactly supported and $3>2$, Proposition~\ref{prop:hein-MA-existence} applies with right hand side $-f_{NE}$ and with no integral constraint. In the convention of \S\ref{subsec:hein-analysis} the unknown there is $2v_{NE}$. We obtain
	\begin{equation}\label{eq:NE-quotient-MA}
		\bigl(\omega^-_{NE,\mathrm{glu}}+dd^c v_{NE}\bigr)^2
		=\frac12\,\Omega^-_{NE}\wedge\bar\Omega^-_{NE}
	\end{equation}
	on $\hat X_{NE}$, smooth by local regularity. For clarity we explain the normalization at infinity for the solutions furnished by Hein's perturbation argument. For every $0<\delta_0<1$ one has
	\begin{equation}\label{eq:NE-quotient-MA-decay}
		\bigl|\nabla^l v_{NE}\bigr|
		\le C_{l,\delta_0}\,(1+\conedist)^{-\delta_0-l},
		\qquad l\ge0,
	\end{equation}
	where $\nabla$ and the norms are taken with respect to the transverse glued metric. Indeed let $u_\lambda$ be the perturbed solutions with exponent $-f_{NE}+\lambda u_\lambda$ as in \S\ref{subsec:hein-analysis}. They are uniformly bounded by Hein's estimate. For fixed $\lambda>0$ they tend to zero at infinity. This follows either from the decay for the perturbed equation or by linearising its logarithm and comparing on the exterior with $C_\lambda\rho^{-1}+\varepsilon\rho$ and its negative, then letting $\varepsilon$ tend to zero.
	
	To obtain a bound independent of $\lambda$, on $\rho\ge R_0$ take $w=C_0(R_0/\rho)^{\delta_0}$ with $C_0$ larger than the uniform bound. In the flat three-dimensional base $\Delta w=-\delta_0(1-\delta_0)w/\rho^2$, and for a circle-invariant function on the multi-Taub--NUT end the Laplacian differs by a positive factor tending to one with our choice of radius. Moreover $|\nabla^2w|\le Cw/\rho^2$. In the logarithmic determinant of $\omega^-_{NE,\mathrm{glu}}\pm\sqrt{-1}\partial\bar\partial w$ relative to $\omega^-_{NE,\mathrm{glu}}$ the linear term is $\pm\frac12\Delta w$, and the remainder is $O(w^2/\rho^4)$. Thus for $R_0$ large the two forms are positive and $w,-w$ are upper and lower barriers for every $\lambda$. Comparison outside the support gives $|u_\lambda|\le w$, and passing to the limit gives the asserted normalization of $v_{NE}$. This argument applies verbatim on the southwest end.
	
	For the derivatives, unwrap the circle on a ball of radius $cR$ on the end at radius $R$. Divide both the background metric and the potential by $R^2$ in the rescaled equation. Uniform equivalence gives uniform ellipticity. Interior complex Monge--Amp\`ere estimates and Schauder estimates give bounded coefficients of the linearisation along the segment of forms in all fixed norms on smaller balls. The linear equation for the rescaled potential then bounds its derivatives by its supremum, $O(R^{-2-\delta_0})$. This argument also applies on the multi-Taub--NUT end, where the rescaled charts have the same uniform bounds.
	
	By the maximum principle the solution tending to zero is unique. The transverse half-period translation exchanges the two insertions and lifts to the resolution preserving the equation, so it preserves $v_{NE}$. On the smooth part of the prequotient its pullback is invariant under $\widetilde\sigma_{NE}$. Extending constantly in the tangential directions and descending through $D_{NE}$ gives the smooth Calabi--Yau metric
	\begin{equation}\label{eq:NE-resolved-model}
		\omega_{NE,CY}
		:=\omega_{NE,\mathrm{glu}}+dd^c v_{NE}
		\qquad\text{on the crepant resolution of }\sigmamodel_{NE}/\langle\sigma_{NE}\rangle .
	\end{equation}
	This is the ALF-$D_2$ factor mentioned in the Introduction.
	Of the existing constructions, the one closest to the present one is the non-compact Kummer construction of Biquard--Minerbe \cite[Theorem 2.4]{biquard2011kummer}, in which the quotient of $\mathbb{R}^{3}\times\mathbb{S}^{1}$ by an involution is desingularised by gluing in Eguchi--Hanson metrics at the two singular points, exactly as above. Away from the compact core $\omega_{NE,CY}$ is asymptotic to the quotient of the flat $\mathbb R^3\times S^1$ end by the standard involution, and its product with the tangential cylinder is the northeast tail model of the corrected metric.
	
	Put
	\begin{equation}\label{eq:NE-weight}
		\ell_{NE}:=1+\conedist .
	\end{equation}
	For a tensor field $T$ on the model, on the resolved model, or on the corresponding region of $\mathcal N$, define the normalized H\"older seminorm by
	\[
	[T]_{\alpha,NE}
	:=\sup_p\ \ell_{NE}(p)^\alpha
	\sup_{0<d(p,p')<c\ell_{NE}(p)}
	\frac{|T(p)-T(p')|}{d(p,p')^\alpha},
	\]
	where the metric is $g_{NE}$ or $g_{NE,CY}$, and the values are compared by parallel transport in a common lifted product chart as in Definition~\ref{def:tau-weight-convention}. At large transverse radius we unwrap the two circles in this chart. On a fixed bounded transverse set we use ordinary resolution charts, shrinking $c$ as necessary.
	
	\begin{definition}\label{def:cone-weight-convention}
		The weighted H\"older norm of a tensor field $T$ on the northeast region is
		\begin{equation}\label{eq:NE-weighted-holder}
			\|T\|_{C^{k,\alpha}_{NE}}
			:=\sum_{j=0}^k\bigl\|\ell_{NE}^{j}\nabla^jT\bigr\|_{L^\infty}
			+\bigl[\ell_{NE}^{k}\nabla^kT\bigr]_{\alpha,NE},
		\end{equation}
		so membership in $C^{k,\alpha}_{NE}$ means that $T=O(1)$ with one power of $\ell_{NE}^{-1}$ gained per derivative. More generally, if $f_{wt}$ is a positive weight function, an inequality
		\[
		\|T\|_{C^{k,\alpha}_{NE}}\le C\,f_{wt}
		\]
		means
		\[
		\sum_{j=0}^k\bigl\|f_{wt}^{-1}\ell_{NE}^{j}\nabla^jT\bigr\|_{L^\infty}
		+\bigl[f_{wt}^{-1}\ell_{NE}^{k}\nabla^kT\bigr]_{\alpha,NE}
		\le C .
		\]
		
		A change of local gauge represents the same norm provided the background and the tensor are transported together. In particular a tensor invariant under the torus may be estimated in any of the corresponding connection frames. We use the same convention on the southwest cone.
	\end{definition}
	
	Strictly speaking, $\conedist$ is a norm of the base coordinates $(\mu_i,\eta)$, smooth only off the reflection line $\fixsigma$, and its pullback is not smooth across the exceptional divisors of the resolutions. Since the weight serves only to measure the geometry away from the fixed locus, we may and do tacitly truncate it in the coordinates $(\mu_i,\eta)$, so that $\ell_{NE}$ equals $1$ on a cylindrical neighbourhood of $\fixsigma$ (say where the $g_A$-distance to $\fixsigma$ is less than a small fixed constant) and equals $1+\conedist$ outside a slightly larger one. None of the weighted norms of this paper is affected by this modification.
	
	Before the change of moments Lemma~\ref{lem:sigma-tail-connection} gives
	\begin{equation}\label{eq:NE-model-connection-estimate}
		\bigl\|\vartheta_i-\vartheta_{NE,i}\bigr\|_{C^{k,\alpha}_{NE}}
		\le C\,r_A^{-1},
		\qquad i=1,2.
	\end{equation}
	
	Indeed the connection difference in the identified bundle is the basic form of \eqref{eq:radial-sigma-tail-gauge}, with the derivative gains of \eqref{eq:radial-sigma-alpha-estimate}. Since $\ell_{NE}\le Cr_A$, these imply the weighted estimates including the normalized seminorm. The coframe formulas and \eqref{eq:NE-limit-VW} therefore give, for the unresolved tensors,
	\begin{equation}\label{eq:NE-model-approximation}
		\begin{aligned}
			\bigl\|\GHg-g_{NE}\bigr\|_{C^{k,\alpha}_{NE}}&\le C\,r_A^{-1}, &\qquad
			\bigl\|\GHw-\omega_{NE}\bigr\|_{C^{k,\alpha}_{NE}}&\le C\,r_A^{-1},\\
			\bigl\|J-J_{NE}\bigr\|_{C^{k,\alpha}_{NE}}&\le C\,r_A^{-1}, &\qquad
			\bigl\|\Omega-\Omega_{NE}\bigr\|_{C^{k,\alpha}_{NE}}&\le C\,r_A^{-1}.
		\end{aligned}
	\end{equation}
	For the volume error of the linear metric there is one more cancellation. Writing $V=A+v$ as in \S\ref{subsec:linearized_GH_general_k}, the linearized relation \eqref{eq:linearized_CY_general_k} gives
	\[
	\log\frac{(\GHw)^3}{\frac{3\sqrt{-1}}4\,\Omega\wedge\bar\Omega}
	=\log\frac{W}{\det V}
	=\log\Bigl(1-\frac{\det v}{\det V}\Bigr),
	\]
	and since $v=O(r_A^{-1})$ on $\NEmodregion$ with one power of $r_A^{-1}$ gained per base derivative,
	\begin{equation}\label{eq:NE-linear-volume-error}
		\Bigl\|
		\log\frac{(\GHw)^3}{\frac{3\sqrt{-1}}4\,\Omega\wedge\bar\Omega}
		\Bigr\|_{C^{k,\alpha}_{NE}}
		\le C\,r_A^{-2}.
	\end{equation}
	
	The restrictions of $\mathcal N$ and $\sigmamodel_{NE}$ to $\NEmodregion$ are isomorphic as principal $\mathbb T^2$-bundles, and the isomorphism is fixed to be $\sigma$-equivariant. This first identification matches the connections of the two models. We still have to compare the normal holomorphic coordinates, since a smooth function on the resolved model need not be smooth as a function of the original moments and angles at the two fixed cylinders.
	
	In the product frame of \eqref{eq:NE-gauge}, the logarithmic coordinates of the model near either fixed cylinder are
	\[
	\frac{\scaling}2\mu^++\sqrt{-1}\theta^+,\qquad
	\frac{3\scaling}2\mu^-+\sqrt{-1}(\theta^--\theta^-_0),\qquad \eta .
	\]
	For the actual metric they are given by \eqref{eq:sigma-tail-primitives}. As in Definition~\ref{def:tau-comparison}, we change the two moment coordinates on a fixed tube. We first set
	\begin{equation}\label{eq:sigma-moment-comparison}
		\widehat\mu^+=p^{-1}(y^+),\qquad
		\widehat\mu^-=\frac{2}{3\scaling}\,y^- .
	\end{equation}
	The first choice fixes $\mu^+$ on the trace, even when $p(\mu^+)-\scaling\mu^+/2$ is unbounded. Choose a smooth even function $\chi_{\mathrm{tr}}$ of $(\mu^-,\eta)$ equal to one on a smaller ball about zero and supported in the ball of \eqref{eq:sigma-local-model-angles}. Put
	\[
	\widetilde\mu^\pm=\mu^\pm+\chi_{\mathrm{tr}}(\widehat\mu^\pm-\mu^\pm)
	\]
	on the ball and $\widetilde\mu^\pm=\mu^\pm$ elsewhere.
	
	\begin{definition}[The northeast comparison]\label{def:NE-comparison}
		After the connection preserving identification above, write the model in the product frame of $\gaugeNE$. Over $\NEmodregion$ put
		\[
		\NEcomparison\colon(\mu^+,\mu^-,\eta;\theta^+,\theta^-)
		\longmapsto(\widetilde\mu^+,\widetilde\mu^-,\eta;\theta^+,\theta^-).
		\]
		We use the same notation for the induced map from the corresponding region of $\mathcal Y$ to the crepant resolution of $\sigmamodel_{NE}/\langle\sigma_{NE}\rangle$.
	\end{definition}
	
	By \eqref{eq:sigma-log-est} the changes in $\mu^+,\mu^-$ are respectively $O(|\mu^+|^{-2})$ and $O(|\mu^+|^{-1})$ with all derivatives on the fixed tube. The map commutes with $D_{NE}$ and is equivariant for the two involutions, by the evenness of $y^+$ and oddness of $y^-$. After increasing $K_\sigma$ the derivative of the displacement has norm less than $1/2$. To see injectivity we may first work on a slightly larger cone, cutting the displacement off in the axial variable farther in so as to obtain the same bound on the entire coordinate space. The resulting map is a diffeomorphism by the contraction principle, and restricting it gives a diffeomorphism onto its image.
	
	The reason for the choice of $\widehat\mu^-$ is particularly clear near the fixed cylinders. There the comparison, written in the holomorphic charts on the two sides, reads
	\begin{equation}\label{eq:sigma-comparison-lift}
		(\eigengamma^+,\eigengamma^-,\eta)\longmapsto
		\left(\frac{\scaling}2p^{-1}(\operatorname{Re}\eigengamma^+)
		+\sqrt{-1}\operatorname{Im}\eigengamma^+,\ \eigengamma^-,\ \eta\right).
	\end{equation}
	In the first resolution chart the normal coordinates are $(s_{A_1},z_{A_1})=((\eigengamma^-)^2,\eta/\eigengamma^-)$ and both are unchanged. The same holds in the second chart. This proves that the map and its inverse lift smoothly, and the two lifts agree on the overlap. In the tangential variable its real derivative is $\scaling/(2p'(p^{-1}(r)))=1+O(|\mu^+|^{-1})$ and its imaginary derivative is one. In particular the map need not be holomorphic in the tangential direction. 
	
	In what follows we suppress $\NEcomparison^*$ on the model tensors, and $dd^c_{NE}$ refers to the transported model complex structure.
	It remains to specify the cutoffs of \eqref{eq:NE-cutoffs} on the resolution. Near the exceptional curves replace $|\mu|_A$ in $\chi_\mu$ by $\sqrt{\scaling/2}\,|\widetilde\mu^+|$, interpolating to $|\mu|_A$ by a smooth even cutoff inside $\{\chi_{\mathrm{tr}}=1\}$. The change of radius is $O(|\mu^+|^{-1})$ with all derivatives on the fixed tube, since $|\mu|_A^2=\scaling(\mu^+)^2/2+3\scaling(\mu^-)^2/2$. Thus the cutoff vanishes on a collar of the inner boundary as asserted above. The angular cutoff is one on this tube and is flat at the outer wall. In weighted norms we use for $r_A$ a smooth equivalent radius obtained from \eqref{eq:NE-rA-split} by using $\widetilde\mu^+$ and the smoothed transverse model radius. The original $r_A$ still specifies the regions.
	
	We can therefore transplant the transverse correction. Regard $v_{NE}$ as a function on the resolved model, extended in the tangential directions as above, and put
	\begin{equation}\label{eq:NE-Psi-minus}
		\Psi_{NE}=\chi_\mu\chi_L\,\NEcomparison^*v_{NE},
	\end{equation}
	on the part of $\mathcal Y$ over $\NEmodregion$, extending by zero. The function is smooth up to the exceptional divisor by \eqref{eq:sigma-comparison-lift}. Transporting the entire construction, including the comparison map, to the other northeast cones gives by uniqueness the corrections
	\[
	\Psi_{NE}^{(j)}:=(\tau^{-j})^{*}\Psi_{NE},
	\qquad j=0,1,2,
	\]
	on the respective translates, with $j=0$ denoting the original member. The inverse power in the pullback places the support of the $j$-th member over $\tau_B^j(\NEmodregion)$. Here the translates are considered before descent, each on its own local reflection quotient. Set
	\begin{equation}\label{eq:NE-final-metric}
		\omega_{NE}^{\sigma}
		:=\omega_{\mathrm{glu}}^{\sigma}+dd^c\Psi_{NE}
	\end{equation}
	on the part over $\NEmodregion$. It extends smoothly across the Eguchi--Hanson resolution over the cone. The three northeast cones being pairwise disjoint, the three corrections have disjoint supports, and their sum is $S_3$-invariant. $\sigma$ fixes $\Psi_{NE}^{(0)}$ and exchanges the other two, while $\tau$ cycles the three. The assembled final metric is formed at the end of this section.
	
	The same identification gives a quantitative comparison of the two glued metrics, before the Monge--Amp\`ere correction.
	
	\begin{proposition}\label{prop:NE-glued-model-comparison}
		For fixed sufficiently small $\epsilon$ the comparison $\NEcomparison$ gives on the resolved cone
		\begin{equation}\label{eq:NE-glued-model-comparison}
			\begin{aligned}
				&\|\omega^\sigma_{\mathrm{glu}}-\omega_{NE,\mathrm{glu}}\|_{C^{k,\alpha}_{NE}}
				+\|g^\sigma_{\mathrm{glu}}-g_{NE,\mathrm{glu}}\|_{C^{k,\alpha}_{NE}}\\
				&\quad+\|J-J_{NE}\|_{C^{k,\alpha}_{NE}}+
				\|\Omega-\Omega_{NE}\|_{C^{k,\alpha}_{NE}}\le C_{k,\alpha,\epsilon}r_A^{-1}.
			\end{aligned}
		\end{equation}
		The same holds on the two translates.
	\end{proposition}
	
	\begin{proof}
		Off a fixed tube the estimate is \eqref{eq:NE-model-approximation}, since there both insertions vanish. Where the change of moments is cut off the derivatives of its displacement are $O(r_A^{-1})$ and $\ell_{NE}$ is bounded. Near the exceptional divisor the complex structure estimate follows directly from \eqref{eq:sigma-comparison-lift}. For the volume form apply \eqref{eq:xi-pm-wedge} in both charts, observing that $d\eigengamma^-\wedge d\eta=\tfrac12 ds_{A_1}\wedge dz_{A_1}$ in the first chart, with the analogous formula in the second.
		
		On the common core of the two insertions the two forms are
		\[
		dd^c\bigl(\Phi^{\mathrm{mat}}_{\epsilon,U}+\phi^{\parallel}_{NE}\circ\mathfrak r_{NE}+P_U\bigr),
		\qquad
		\omega^+_{NE}+dd^c\Phi^{\mathrm{mat}}_{\epsilon,NE},
		\]
		respectively. The second matched term may be differentiated with $dd^c$ there since it depends only on the common holomorphic normal pair. The tangential blocks differ by $O(r_A^{-1})$ by \eqref{eq:sigma-log-est}. The coefficients of $P_U$ and their derivatives satisfy the same bound by \eqref{eq:NE-quadratic-normalization}. Although its fibrewise $dd^c$ vanishes, its mixed terms enter the estimate. In a bounded slope chart write $u_U=|s_{A_1}|h_U$ and $u_{NE}=|s_{A_1}|h_{NE}$. Subtracting the two expressions \eqref{eq:NE-matched-split} gives
		\begin{equation}\label{eq:NE-matched-difference}
			\Phi^{\mathrm{mat}}_{\epsilon,U}-\Phi^{\mathrm{mat}}_{\epsilon,NE}
			=\frac{\epsilon^2}{2}\log\frac{h_U}{h_{NE}}
			+H_\epsilon(u_U^2)-H_\epsilon(u_{NE}^2).
		\end{equation}
		The ratio $h_U/h_{NE}=u_U/u_{NE}$ extends smoothly across the divisor and equals $1+O(r_A^{-1})$ with the weighted gains, by \eqref{eq:NE-quadratic-normalization}, and the $dd^c$ of \eqref{eq:NE-matched-difference} is $O(r_A^{-1})$ in the weighted norm for fixed $\epsilon$. On the transition band the expansion \eqref{eq:sigma-match-tail-est} gives instead
		\begin{equation}\label{eq:NE-matched-band}
			\Phi^{\mathrm{mat}}_{\epsilon,U}-\Phi^{\mathrm{mat}}_{\epsilon,NE}
			=
			\tfrac12\bigl(u_U-u_{NE}\bigr)
			-\frac{\epsilon^4}{4}\Bigl(\frac1{u_U}-\frac1{u_{NE}}\Bigr)
			+O\bigl(\epsilon^8r_A^{-1}|(\eigengamma^-,\eta)|^{-6}\bigr),
		\end{equation}
		with the additional factor $r_A^{-1}$ in the last term obtained by applying the mean value formula to the radial remainder between $u_U$ and $u_{NE}$. Here $u_U^{-1}-u_{NE}^{-1}=O(r_A^{-1}|(\eigengamma^-,\eta)|^{-2})$. On the union of the two transition bands the normal radius squared is comparable to $\tauscalingdelta$, and the same mean value argument applies to the cutoffs and their derivatives. This also covers the part where only one cutoff is one. The $Q_U$ term is controlled by the same jet estimates. The remaining part of the tube stays a positive distance, depending on $\epsilon$, from the bolt. The estimates of the forms and complex structures imply the metric estimate by pairing, proving \eqref{eq:NE-glued-model-comparison}.
	\end{proof}
	
	\begin{proposition}\label{prop:sigma-final-volume-NE}
		For fixed sufficiently small $\epsilon$ and then sufficiently large $K_\sigma$, $\omega_{NE}^{\sigma}$ is positive definite on the northeast cone, and it extends smoothly across the Eguchi--Hanson resolution over it. The same holds on its two $\tau$-transports. Moreover, for every $k\ge0$ and $0<\alpha<1$, the deviation estimates on the outer cone $|\mu|_A\ge 3K_\sigma$
		\begin{equation}\label{eq:NE-final-deviation}
			\bigl\|\omega_{NE}^{\sigma}-\omega_{NE,CY}\bigr\|_{C^{k,\alpha}_{NE}}
			\le C\,r_A^{-1},
			\qquad
			\bigl\|g_{NE}^{\sigma}-g_{NE,CY}\bigr\|_{C^{k,\alpha}_{NE}}
			\le C\,r_A^{-1}
		\end{equation}
		hold there, where $g_{NE}^{\sigma}$ is the metric associated with the pair $(\omega_{NE}^{\sigma},J)$, and likewise on the two $\tau$-transports. Finally, the volume error of the corrected metric on the northeast cone,
		\begin{equation}\label{eq:sigma-fvol-NE-def}
			f_{\mathrm{Vol}}^{NE}
			:=
			\log\frac{(\omega_{NE}^{\sigma})^3}
			{\frac{3\sqrt{-1}}4\,\Omega\wedge\bar\Omega}
			\qquad\text{on }\NEmodregion,
		\end{equation}
		obeys
		\begin{equation}\label{eq:sigma-fvol-NE}
			\bigl\|f_{\mathrm{Vol}}^{NE}\bigr\|_{C^{k,\alpha}_{NE}}
			\le C\,r_A^{-1}\ell_{NE}^{-1},
		\end{equation}
		with constants allowed to depend on the fixed $K_\sigma$ on the inner band. Thus $|\nabla^jf_{\mathrm{Vol}}^{NE}|\le C_j\,r_A^{-1}\ell_{NE}^{-1-j}$ for $j\le k$, and likewise on the two $\tau$-transports.
	\end{proposition}
	
	\begin{proof}
		Write $v=\NEcomparison^*v_{NE}$, $\lambda=\chi_\mu\chi_L$. Where $\lambda=1$,
		\begin{equation}\label{eq:NE-final-model-difference}
			\omega_{NE}^\sigma-\omega_{NE,CY}
			=\omega_{\mathrm{glu}}^\sigma-\omega_{NE,\mathrm{glu}}
			+(dd^c-dd^c_{NE})v .
		\end{equation}
		By \eqref{eq:NE-glued-model-comparison} and \eqref{eq:NE-quotient-MA-decay} the last term is $O(r_A^{-1}\ell_{NE}^{-2-\delta_0})$ in the weighted norms, since $d^cv=-dv\circ J$. Thus
		\begin{equation}\label{eq:NE-final-model-norm}
			\|\omega_{NE}^\sigma-\omega_{NE,CY}\|_{C^{k,\alpha}_{NE}}\le C r_A^{-1}.
		\end{equation}
		On the angular band $\ell_{NE}\asymp r_A$ and $dd^c(\lambda v)=O(r_A^{-2-\delta_0})$ with the corresponding gains. This proves \eqref{eq:NE-final-deviation}. For positivity also on the radial band compare with
		\[
		(1-\lambda)\omega_{NE,\mathrm{glu}}+\lambda\omega_{NE,CY}.
		\]
		For fixed $\epsilon$ both model metrics have a common positive lower bound relative to $g_{NE,CY}$. The errors in the form and complex structure are $O(K_\sigma^{-1})$, including $d\lambda\wedge d^cv+dv\wedge d^c\lambda+v\,dd^c\lambda$. Thus positivity follows by enlarging $K_\sigma$. This argument does not require the uncut correction to be small on the bolt.
		
		For the cutoff derivatives used here, on the angular band each derivative costs $O(r_A^{-1})$. On the radial band $|d\chi_\mu|\le C/K_\sigma$ and $|\nabla^2\chi_\mu|\le C/K_\sigma^2$. In the inner tube the axial model coordinate is parallel in the product metric and the connection difference is $O(r_A^{-1})$ by \eqref{eq:NE-glued-model-comparison}. In the interpolation the change of radius is $O(r_A^{-1})$ with its derivatives. Elsewhere the assertion follows from the regular GH estimates. Hence the lower bound applies throughout the band.
		
		For the volume estimate, split the cone into the Eguchi--Hanson cylinder $\{\conedist\le C\}$ and its complement. Outside the fixed inner band, on the cylinder, $\ell_{NE}\asymp1$, the model metric $\omega_{NE,CY}$ is Calabi--Yau by \eqref{eq:NE-resolved-model}, and \eqref{eq:NE-final-model-norm} together with the second estimate in \eqref{eq:NE-glued-model-comparison} gives
		\[
		f_{\mathrm{Vol}}^{NE}=O(r_A^{-1}),
		\]
		with the weighted derivative gains of \eqref{eq:NE-final-model-norm}. This is consistent with \eqref{eq:sigma-fvol-NE} because no transverse gain is available on the bounded cylinder.
		
		On the part of the complement where $\chi_{\mu}\chi_L=1$, the Eguchi--Hanson insertion has disappeared, so $\omega_{\mathrm{glu}}^{\sigma}=\GHw$ and $\omega_{NE,\mathrm{glu}}=\omega_{NE}$. Put
		\[
		\alpha_{NE}
		:=
		\bigl(\GHw-\omega_{NE}\bigr)
		+\bigl(dd^c-dd^c_{NE}\bigr)v_{NE},
		\qquad
		\beta_{NE}
		:=
		\log\frac{\Omega_{NE}\wedge\bar\Omega_{NE}}
		{\Omega\wedge\bar\Omega}.
		\]
		The Monge--Amp\`ere equation \eqref{eq:NE-quotient-MA}, extended trivially in the tangential direction, says
		\[
		\omega_{NE,CY}^{3}
		=\frac{3\sqrt{-1}}4\,\Omega_{NE}\wedge\bar\Omega_{NE}.
		\]
		Consequently,
		\begin{equation}\label{eq:NE-volume-identity}
			f_{\mathrm{Vol}}^{NE}
			=
			\log\frac{\bigl(\omega_{NE,CY}+\alpha_{NE}\bigr)^3}
			{\omega_{NE,CY}^{3}}
			+\beta_{NE}.
		\end{equation}
		Here and below the trace in the expansion of the top power of a real two-form is $3\alpha\wedge\omega_{NE}^2/\omega_{NE}^3$. Thus no common complex structure is needed in this expansion.
		Expanding the first term and using $\omega_{NE,CY}=\omega_{NE}+dd^c_{NE}v_{NE}$ gives
		\begin{equation}\label{eq:NE-volume-expansion}
			\begin{aligned}
				f_{\mathrm{Vol}}^{NE}
				={}&
				\operatorname{tr}_{\omega_{NE}}\bigl(\GHw-\omega_{NE}\bigr)
				+\beta_{NE}
				\\
				&\quad+O\Bigl(
				\bigl|\GHw-\omega_{NE}\bigr|^2
				+\bigl|\GHw-\omega_{NE}\bigr|\,
				\bigl|dd^c_{NE}v_{NE}\bigr|
				+\bigl|\bigl(dd^c-dd^c_{NE}\bigr)v_{NE}\bigr|
				\Bigr).
			\end{aligned}
		\end{equation}
		The two linear terms in the first line sum to the linear Gibbons--Hawking volume error up to $O(|\GHw-\omega_{NE}|^2)$, so their sum is $O(r_A^{-2})$ by \eqref{eq:NE-linear-volume-error}. The first quadratic error is also $O(r_A^{-2})$ by \eqref{eq:NE-model-approximation}. The remaining terms are $O\bigl(r_A^{-1}\ell_{NE}^{-2-\delta_0}\bigr)$ by \eqref{eq:NE-model-approximation}, \eqref{eq:NE-quotient-MA-decay}, and the estimate for $J-J_{NE}$. Hence, on the outer region,
		\begin{equation}\label{eq:NE-outer-volume-error}
			\bigl|\nabla^k f_{\mathrm{Vol}}^{NE}\bigr|
			\le
			C_k\Bigl(
			r_A^{-2}\ell_{NE}^{-k}
			+r_A^{-1}\ell_{NE}^{-2-\delta_0-k}
			\Bigr),
			\qquad k\ge0.
		\end{equation}
		The same bound holds on the cone-wall cutoff, where $\ell_{NE}\asymp r_A$ and each cutoff derivative gains one more power of $\ell_{NE}^{-1}$. On the radial cutoff the estimate is trivial once $K_\sigma$ is fixed. Since $1\le\ell_{NE}\le Cr_A$, the right-hand side of \eqref{eq:NE-outer-volume-error} is bounded by $C_k r_A^{-1}\ell_{NE}^{-1-k}$. Combining this with the core estimate gives \eqref{eq:sigma-fvol-NE}.
	\end{proof}
	
	\subsection{The southwest asymptotic model and the volume correction}\label{subsec:southwest-volume-error}
	
	We now turn to the southwest end of the fixed line $\fixsigma$. The southwest tail of $\Pi$ exists only when $k_0$ is even, but the asymptotic model constructed below is useful for every $k_0$. When $k_0$ is odd, the southwest end of $\fixsigma$ lies on a diagonal discriminant ray and the model gives a Calabi--Yau model metric approximation to the linear GH metric $\GHg$. When $k_0$ is even, the same model, after its fibrewise $\mathbb Z_2$-resolution, will be used to correct the volume form of $\omega_{\mathrm{glu}}^{\sigma}$. When $\mathK>0$ the southwest axis remains at bounded transverse distance from the diagonal rays. We retain their full line potentials in the model, since the ambient volume error there is in general only $O(r_A^{-1})$.
	
	For $\mathK>0$ the transverse factor on the product cover is the multi-Taub--NUT space of \cite{gibbons1978gravitational}, with $\mathK=\sum_{\eta_*\in\mathS} k_{\eta_*}$ centres. If $\mathK=0$ the sum of point potentials is empty and we use the flat $\mathbb R^3\times S^1$ as at the northeast end. For odd $k_0$ the final quotient is free on this end. For even $k_0$ the transverse quotient has two singular points on the product cover and the dihedral end has index
	\begin{equation}\label{eq:SW-dihedral-index}
		m=\frac \mathK2+2.
	\end{equation}
	This is an integer since the nonzero roots of $\AffP$ occur in pairs $\pm\eta_*$ with equal multiplicity, and, when $0\in\mathS$ in the present case, $k_0$ is even. In the even case the corrected metric on the product cover will approach the resulting ALF-$D_{\mathK/2+2}$ model times the tangential cylinder in weighted H\"older spaces.
	
	With $\conedist$ as in \eqref{eq:sigma-cone-ratio}, the southwest cone region is defined by
	\begin{equation}\label{eq:sigma-SW-cone}
		\SWmodregion:=\Bigl\{|\mu|_A> K_\sigma,\ \mu^+<0,\
		\conedist< 2\theta_\sigma|\mu|_A\Bigr\}.
	\end{equation}
	
	It contains the southwest ray of $\fixsigma$ and is far from the origin. Since $|\eta|\leq C\conedist$ on $\SWmodregion$, the radii $r_A$ and $|\mu|_A$ are uniformly comparable. After shrinking $\theta_\sigma$ and enlarging $K_\sigma$, the three cone regions around the corresponding rays of $\fixsigma$, $\tau_B(\fixsigma)$, and $\tau_B^{2}(\fixsigma)$ are pairwise disjoint and disjoint from the vertex surgery regions. The same argument as on the northeast cone also makes them disjoint from the support of the correction of \S\ref{subsec:asymptotic-MA-general}. The construction below is $\sigma$-invariant on $\SWmodregion$, and its $\tau$-transports to the other two cones are therefore disjoint. Consequently the final construction descends to $\widehat{\mathcal N}$ and extends across the resolution to $\mathcal Y$. We use the same cutoffs as on the northeast cone, namely $\chi_{\mu}$ and $\chi_L$ of \eqref{eq:NE-cutoffs}. For $\theta_\sigma$ small, the support of $\chi_L$ splits into disjoint northeast and southwest components, since $\conedist\le2\theta_\sigma|\mu|_A$ forces $|\mu^-|$ to be small compared with $|\mu^+|$. Hence $\chi_\mu\chi_L$ localizes smoothly on $\SWmodregion$ in the present discussion. Both cutoffs are invariant under $\sigma_B$, and their $\tau_B$-transports are supported on the other two cones.
	
	We begin with the limiting coefficients of the linear Gibbons--Hawking structure. Recall the point potentials of \eqref{eq:SW-centre-potential} introduced before Lemma~\ref{lem:sigma-tail-connection}. Keeping precisely these terms in $V$ and $W$ gives, on $\SWmodregion$,
	\begin{equation}\label{eq:SW-limit-VW}
		V = A + \potentiala^{\mathrm d}_\infty E_{\mathrm d}
		+ O\bigl(r_A^{-1}\bigr),
		\qquad
		W = 3\scaling^{2} + 2\scaling\,\potentiala^{\mathrm d}_\infty
		+ O\bigl(r_A^{-1}\bigr).
	\end{equation}
	More precisely, each southwest diagonal ray is asymptotic to one of the full diagonal lines introduced below. In the transverse $3$-space with coordinates $(\mu^-,\sqrt{2\scaling}\,\eta)$, that line crosses the transverse $3$-space at the point appearing in \eqref{eq:SW-centre-potential}. The arctangent screening factor in \eqref{eq:standard_ray_potentials} differs from $1$ by $O\bigl(\rho^*_{r}r_A^{-1}\bigr)$ on $\SWmodregion$, so after multiplication by the point potential $(2\rho^*_{r})^{-1}$ it contributes the displayed point potential plus a smooth $O\bigl(r_A^{-1}\bigr)$ error. Every bounded edge and every ray of the other two direction classes lies at $g_A$-distance comparable to $r_A$ from the southwest cone, hence contributes only to the error term. Derivatives in the axial direction pick up one additional power of $r_A^{-1}$, while transverse derivatives are estimated in terms of the weighted norm introduced below.
	
	We define the centre set
	\begin{equation}\label{eq:SW-centre-set}
		\centreset := \bigl\{\bigl(k_{\eta_*}-1-2r,\ \eta_*\bigr):\ \eta_*\in\mathS,\
		0\le r\le k_{\eta_*}-1\bigr\}
		\subset \mathbb R^3_{(\mu^-,\eta)},
	\end{equation}
	consisting of $\mathK$ points, symmetric under the involution $(\mu^-,\eta)\mapsto(-\mu^-,-\eta)$. The limiting data are
	\begin{equation}\label{eq:SW-limit-data}
		V_{SW} := A + \potentiala^{\mathrm d}_\infty E_{\mathrm d},
		\qquad
		W_{SW} := 3\scaling^2 + 2\scaling\,\potentiala^{\mathrm d}_\infty .
	\end{equation}
	Each summand of $\potentiala^{\mathrm d}_\infty$ is harmonic on $\mathbb R^3_{(\mu^-,\eta)}\setminus\centreset$ with respect to the flat metric $(d\mu^-)^2 + 2\scaling\,|d\eta|^2$, so the pair \eqref{eq:SW-limit-data} satisfies the GH integrability conditions \eqref{eq:gh-integrability}. Moreover, since the perturbation is rank one, we have $\det(\potentiala^{\mathrm d}_\infty E_{\mathrm d})=0$, and the linearized relation \eqref{eq:linearized_CY_general_k} yields the exact identity
	\begin{equation}\label{eq:SW-limit-CY}
		\det V_{SW}
		= \det A + \operatorname{tr}\bigl(\operatorname{adj}(A)\,\potentiala^{\mathrm d}_\infty E_{\mathrm d}\bigr)
		= 3\scaling^2 + 2\scaling\,\potentiala^{\mathrm d}_\infty
		= W_{SW} .
	\end{equation}
	
	The southwest model space is constructed from the full lines extending the southwest rays. For $\eta_*\in\mathS$ and $0\le r\le k_{\eta_*}-1$, set
	\[
	\SWdiagline^{(\eta_*)}_r := \bigl\{\mu^-=k_{\eta_*}-1-2r,\ \eta=\eta_*\bigr\},
	\qquad
	\mathfrak D_d := \bigcup_{\eta_*\in\mathS}\ \bigcup_{r=0}^{k_{\eta_*}-1}\SWdiagline^{(\eta_*)}_r .
	\]
	Thus $\mathfrak D_d$ consists of finitely many lines parallel to $\fixsigma$, one for each southwest diagonal ray in each copy $\mathfrak D_{\eta_*}$. Write
	\[
	B_{SW} := \mathbb R^2_\mu\times\mathbb C_\eta\setminus\mathfrak D_d .
	\]
	In the coordinates $(\mu^+,\mu^-,\eta)$, every line of $\mathfrak D_d$ is the product of the $\mu^+$-axis with one point of $\centreset$, so
	\[
	B_{SW}\cong\mathbb R_{\mu^+}\times\bigl(\mathbb R_{\mu^-}\times\mathbb C_\eta\setminus\centreset\bigr),
	\]
	which retracts onto a three-dimensional space with finitely many points removed. Consequently, principal $\mathbb T^2$-bundles over $B_{SW}$ are classified by their first Chern classes in $H^2(B_{SW};\mathbb Z^2)$. Denote by $\Sigma_l$ the meridian sphere of a line $\SWdiagline\in\mathfrak D_d$. The southwest model $\sigmamodel_{SW}$ is the principal $\mathbb T^2$-bundle with
	\begin{equation}\label{eq:SW-monodromy}
		\langle c_1(\sigmamodel_{SW}),[\Sigma_l]\rangle
		= \mathfrak d_{\mathrm d}
		:= \mathfrak d_{e^{\mathrm d}} = \mathbf e_2-\mathbf e_1
		\qquad\text{for every }\SWdiagline\in\mathfrak D_d,
	\end{equation}
	where $\mathfrak d_{\mathrm d}$ is the diagonal degeneration vector of \eqref{eq:de_families}.
	
	The bundle admits an explicit presentation parallel to \S\ref{subsec:global_T2_S3}. For a root $\eta_*$ of $\AffP$, the $k_{\eta_*}$ full diagonal lines divide the plane $\{\eta=\eta_*\}$ into regions $H_\alpha$, linearly ordered from the side $\mu^-\to+\infty$, and we set
	\[
	\topoU_\alpha^{(\eta_*)}=\bigl(\mathbb R^2\times(\mathbb D_{\eta_*}\setminus\{\eta_*\})\bigr)\cup\bigl(H_\alpha\times\{\eta_*\}\bigr),
	\qquad
	\topoU_C:=\mathbb R^2\times(\mathbb C\setminus\mathS).
	\]
	If two adjacent regions are separated by one of these lines, oriented as the corresponding southwest diagonal edge, we take $H_\alpha$ on the counterclockwise side and $H_\beta$ on the clockwise side. With $\lambda_\beta=h^{(\eta_*)}_{\alpha\beta}\lambda_\alpha$ the transition function is $h^{(\eta_*)}_{\alpha\beta}(\eta)=u_{\eta_*}^{\mathfrak d_{\mathrm d}}$, exactly as in \eqref{eq:local_transition_global}. The reverse crossing gives the inverse. For nonadjacent regions it is the product of the factors along a connecting path. The gluing with $\topoU_C$ is declared by the same rule as in \S\ref{subsec:global_T2_S3}. The transition function from $\topoU_C$ to $\topoU_\alpha^{(\eta_*)}$ is $\lambda_\alpha=h^{SW}_{C\alpha}\lambda_C$, where $h^{SW}_{C\alpha}$ is the transition function defined in the same way as in \S\ref{subsec:global_T2_S3}. Since the lines are parallel, this exponent is independent of the connecting path, the products telescope on triple overlaps, and the first Chern class pairs with the meridian sphere of every diagonal line to give $\mathfrak d_{\mathrm d}$.
	
	Restricting this presentation to the regular southwest cone gives the same meridian classes as for the original bundle. Indeed, after moving the initial section of the cone sufficiently far out, the only edges meeting it are the portions of the diagonal lines just considered. One may also see this by using a half-line in the $\mu^+$ direction over each point of the punctured transverse space. The upper endpoint of the half-line varies continuously with the transverse point. A section far enough along these half-lines gives a deformation retract, so that the meridian spheres determine the class on this cone.
	
	We now endow the model with the GH structure determined by \eqref{eq:SW-limit-data}. With the meridian orientation of \eqref{eq:de_families} the curvature formula gives
	\begin{equation}\label{eq:SW-curvature-split}
		\curvatureF_1=-\curvatureF_2,\qquad \curvatureF^+=0,\qquad
		\curvatureF^-=\curvatureF_1 .
	\end{equation}
	Thus the whole curvature is the transverse component, pulled back from the punctured three-space. For the angle $\theta^-$ we use the generator $\mathbf e_1-\mathbf e_2$, so the curvature of this component has integral $-2\pi$ over each oriented meridian.
	
	One lattice-theoretic point governs the construction of the connection. In the original integral basis $(\mathbf e_1,\mathbf e_2)$ of the $\mathbb T^2$ fibre Lie algebra, the collapsing circle $S^1_{\mathrm{cl}}$, generated by $-\mathfrak d_{\mathrm d}=\mathbf e_1-\mathbf e_2$, and the tangential circle $S^1_{\mathrm{tg}}$, generated by $\mathbf e_1+\mathbf e_2$, span only a sublattice of index two. Indeed, the homomorphism from the product of the two circle subgroups to the model torus given by multiplication has kernel $\{(1,1),(-1,-1)\}$. Since the first Chern class \eqref{eq:SW-monodromy} takes values in $\mathbb Z\,\mathfrak d_{\mathrm d}$, the model bundle is induced from a principal $S^1_{\mathrm{cl}}$-bundle, and this fibrewise covering assembles into a double cover
	\begin{equation}\label{eq:SW-product-cover}
		\widetilde{\sigmamodel}_{SW}
		:=X_{SW}\times\bigl(\mathbb R_{\mu^+}\times S^1_{\mathrm{tg}}\bigr)
		\longrightarrow\sigmamodel_{SW},
	\end{equation}
	where $X_{SW}$ is the circle bundle over $\mathbb R_{\mu^-}\times\mathbb C_\eta\setminus\centreset$ whose first Chern class pairs to $-1$ with the meridian sphere of every point of $\centreset$, extended across the centres by the Taub--NUT completion to the multi-Taub--NUT space of type $A_{\mathK-1}$ for $\mathK>0$ (the flat cylinder in real dimension four if $\mathK=0$), and where the second factor is the flat tangential cylinder. The deck transformation
	\begin{equation}\label{eq:SW-deck}
		D_{SW}\bigl(\mu^+,\mu^-,\eta;\,e^{i\theta^+},e^{i\theta^-}\bigr)
		=\bigl(\mu^+,\mu^-,\eta;\,-e^{i\theta^+},-e^{i\theta^-}\bigr)
	\end{equation}
	translates the collapsing and tangential circle fibres simultaneously by half a period, and a function, form, or metric on $\widetilde{\sigmamodel}_{SW}$ descends to $\sigmamodel_{SW}$ if and only if it is invariant under $D_{SW}$.
	
	On the product choose the connections
	\begin{equation}\label{eq:SW-connection-plus}
		\vartheta^+_{SW}=d\theta^+,\qquad
		\vartheta^-_{SW}=\text{the monopole connection on }X_{SW}
	\end{equation}
	with curvature $\curvatureF^-$. The connection on the torus bundle is
	\begin{equation}\label{eq:SW-model-connection}
		\vartheta_{SW}:=\bigl(\vartheta^+_{SW}+\vartheta^-_{SW},\ \vartheta^+_{SW}-\vartheta^-_{SW}\bigr).
	\end{equation}
	Only $\theta^+$ is a global angle on the product. In particular the other component in \eqref{eq:SW-connection-plus} is a connection on a generally nontrivial circle bundle.
	
	In the open sets $\topoU_\alpha^{(\eta_*)}$ the one-forms representing this latter connection differ by the logarithmic derivatives of the transverse transition functions. Their sum with $d\theta^-$ is therefore well defined, and the two components of \eqref{eq:SW-model-connection} are unchanged under the deck transformation. Theorem~\ref{thm:gh-ansatz} applies by \eqref{eq:SW-limit-CY}.
	
	The model coframe is given by
	\[
	\zeta_{SW,j} := (V_{SW})_{jk}\,d\mu_k + \sqrt{-1}\,\vartheta_{SW,j},
	\qquad j=1,2.
	\]
	
	The product form of the model is obtained by diagonalizing $V_{SW}$ under the swap of $\mu_1$ and $\mu_2$. In the coordinates of \eqref{eq:sigma-pm-coordinates} and \eqref{eq:NE-symplectic-split}, set
	\begin{equation}\label{eq:SW-TN-coefficient}
		V_{TN} := \frac{3\scaling}{2} + \potentiala^{\mathrm d}_\infty,
		\qquad
		W_{SW} = 2\scaling V_{TN} .
	\end{equation}
	With the components $\vartheta^\pm_{SW}$ of \eqref{eq:SW-connection-plus} and \eqref{eq:SW-model-connection}, the transverse factor is
	\[
	g_{TN} := V_{TN}\bigl((d\mu^-)^2 + 2\scaling\,|d\eta|^2\bigr)
	+ \bigl(V_{TN}\bigr)^{-1}(\vartheta^-_{SW})^2,
	\]
	and the tangential factor is the flat cylinder
	\[
	g_{\mathrm{cyl}} := \frac{\scaling}{2}\,(d\mu^+)^2 + \Bigl(\frac{\scaling}{2}\Bigr)^{-1}(\vartheta^+_{SW})^2 .
	\]
	Their product is the model metric $g_{SW}$, with K\"ahler form
	\begin{equation}\label{eq:SW-model-form}
		\omega_{SW}
		:= d\mu^+\wedge\vartheta^+_{SW}
		+\omega_{TN},
		\qquad
		\omega_{TN}
		:=d\mu^-\wedge\vartheta^-_{SW}
		+ \frac{\sqrt{-1}}{2}\,W_{SW}\,d\eta\wedge d\bar\eta .
	\end{equation}
	The product complex structure is generated by
	\begin{equation}\label{eq:SW-product-coframe}
		\zeta_{TN} := V_{TN}\,d\mu^- + \sqrt{-1}\,\vartheta^-_{SW},
		\qquad
		\zeta_{\mathrm{cyl}} := \frac{\scaling}{2}\,d\mu^+ + \sqrt{-1}\,\vartheta^+_{SW},
		\qquad d\eta .
	\end{equation}
	For $\mathK>0$ the transverse factor extends smoothly across the centre set $\centreset$ as the multi-Taub--NUT space of type $A_{\mathK-1}$, exactly as in the edge splitting \eqref{eq:edge_Taub_splitting}. The full model therefore extends smoothly across $\mathfrak D_d$. All the forms and metrics above are invariant under the deck transformation, so the product formulas descend to the model.
	
	For the volume normalization, set
	\begin{equation}\label{eq:SW-TN-volume}
		\Omega^-_{TN}:=-\sqrt{-1}\,\zeta_{TN}\wedge d\bigl(\sqrt{2\scaling}\,\eta\bigr)
		=-\sqrt{2\scaling}\,\sqrt{-1}\,\zeta_{TN}\wedge d\eta,
	\end{equation}
	and
	\[
	\Omega_{\mathrm{cyl}}:=-\sqrt{-1}\,\Bigl(\frac{\scaling}{2}\Bigr)^{-1/2}\zeta_{\mathrm{cyl}},
	\qquad
	\Omega_{SW}:=-\Omega_{\mathrm{cyl}}\wedge\Omega^-_{TN}.
	\]
	A direct eigenform computation gives
	\[
	\Omega_{SW}
	=-\zeta_{SW,1}\wedge\zeta_{SW,2}\wedge d\eta,
	\]
	so $\Omega_{SW}$ is precisely the holomorphic volume form produced by Theorem~\ref{thm:gh-ansatz} from the coefficients \eqref{eq:SW-limit-data}. Moreover, the Calabi--Yau identity takes the form
	\begin{equation}\label{eq:ray-product-CY-Y}
		\omega_{SW}^3
		=\frac{3\sqrt{-1}}4\,\Omega_{SW}\wedge\bar\Omega_{SW}.
	\end{equation}
	We use $\rho_{SW}$ for the transverse $g_A$-distance to the union of the lines, taking $\rho_{SW}=\conedist$ if there are no lines. Set
	\begin{equation}\label{eq:SW-weight}
		\ell_{SW}:=1+\rho_{SW}.
	\end{equation}
	We use a smooth equivalent modification, equal to one on a fixed ball containing all centres and the origin and equal to $1+\conedist$ outside a larger ball. The two radii differ by a bounded amount.
	
	\begin{definition}[The southwest weighted H\"older norms]\label{def:SWcone-weight-convention}
		On the southwest region, endowed with the model metric $g_{SW}$, the weighted H\"older norm of a tensor field $T$ is
		\begin{equation}\label{eq:SW-weighted-holder}
			\|T\|_{C^{k,\alpha}_{SW}}
			:=\sum_{j=0}^k\bigl\|\ell_{SW}^{j}\nabla^jT\bigr\|_{L^\infty}
			+\bigl[\ell_{SW}^{k}\nabla^kT\bigr]_{\alpha,SW},
		\end{equation}
		with the normalized H\"older seminorm $[\,\cdot\,]_{\alpha,SW}$ defined exactly as in \eqref{eq:NE-weighted-holder}, the weight $\ell_{NE}$ replaced by $\ell_{SW}$ and the background metric by $g_{SW}$. Thus membership in $C^{k,\alpha}_{SW}$ means that $T=O(1)$ with one power of $\ell_{SW}^{-1}$ gained per derivative, and an estimate $\|T\|_{C^{k,\alpha}_{SW}}\le C f_{wt}$ against a positive weight function $f_{wt}$ has the corresponding weighted meaning of Definition~\ref{def:cone-weight-convention}. We transport both the tensor and the background metric under changes of gauge.
	\end{definition}
	
	For large transverse radius take base balls of radius $c\ell_{SW}$, trivialise the circle bundle and unwrap both circles. In radial gauge the transverse connection coefficient is $O(\ell_{SW}^{-1})$ with one power gained per derivative, by integration of the curvature $O(\ell_{SW}^{-2})$. Thus these charts have the required scaled bounds.
	
	We now record the comparison with the ambient connection and the splitting of the model complex structure. The difference between the ambient and model curvatures is a basic closed $2$-form, determined by \eqref{eq:gh-curvature} and the coefficient difference \eqref{eq:SW-limit-VW}. Here it is important that this difference extends smoothly over all the diagonal rays, whereas for a nonempty centre set neither transverse connection has a smooth gauge on a ball about a centre in the base. We use the reference connection $\vartheta^0$ of Lemma~\ref{lem:sigma-tail-connection}.
	
	Choose a bundle isomorphism $j$ from the original bundle to the model over the regular cone. We may arrange that it agrees with the Hopf identification near each line. Indeed, on a small transverse ball about a centre the singular parts of the two connections agree in Hopf gauges by \eqref{eq:edge_Taub_splitting}. The remaining curvature terms are smooth on the ball times the axial interval and have smooth primitives there. We may use these primitives for the regular parts of the connections, since the punctured ball times the interval is simply connected. These are the smooth completion charts for the collapsing circle. The ratio of the local identification to $j$ lifts on the punctured tube to a real pair. Multiply this pair by a transverse cutoff equal to one on a smaller tube and translate $j$ by its exponential. The tubes can be chosen disjoint.
	
	With this choice $\vartheta^0-j^*\vartheta_{SW}$ is a closed basic form on the regular cone and extends smoothly as a base form across every line. Indeed the monopole parts cancel, and $\alpha$ is smooth by Lemma~\ref{lem:sigma-tail-connection}. The full cone is contractible. Write the difference as $df_{SW}$ with $f_{SW}$ a smooth real pair on the full cone. On the model we use and define the gauge
	\begin{equation}\label{eq:SW-gauge}
		\gaugeSW(P)=P\cdot\exp(\sqrt{-1} f_{SW}(\pi P)),\qquad
		(\gaugeSW\circ j)^*\vartheta_{SW}=\vartheta^0 .
	\end{equation}
	The exponential is componentwise. In every local product chart the shifts are $(f_{SW}^+,f_{SW}^-)$, where $f_{SW}^\pm=(f_{SW,1}\pm f_{SW,2})/2$. Fibre translations commute with the changes of chart, and on the product cover
	\begin{equation}\label{eq:SW-gauge-deck}
		\gaugeSW D_{SW}=D_{SW}\gaugeSW .
	\end{equation}
	The formula uses only the torus action and a base function. It therefore extends smoothly with its inverse over the collapsed fibres, where the transverse base functions are the smooth Hopf moments. For a gauge on the whole model, construct $f_{SW}$ on a slightly enlarged cone, multiply by a cutoff supported there and equal to one on the given cone, and extend by zero before exponentiating. The connection identity in \eqref{eq:SW-gauge} is required only on the given cone. In particular no section of the transverse circle bundle is needed.
	
	Transport $\sigma$ by $\gaugeSW\circ j$. The result is a covariant bundle map preserving the model connection in the sense $\sigma_{SW}^*\vartheta_{SW}=\mathcal A_\sigma\vartheta_{SW}$. To see its global form, the character $(1,1)$ gives a circle coordinate $\Theta=2\theta^+$ downstairs with $d\Theta=2\vartheta^+_{SW}$. Thus $\sigma_{SW}^*\Theta=\Theta+c$ for a constant $c=0$ or $\pi$ modulo $2\pi$. On the double cover defined by taking a square root of this character choose a lift shifting $\theta^+$ by $c/2$. Covariance under $(1,1)$ and preservation of the horizontal field $\partial_{\mu^+}$ show that its transverse map $\sigma_{TN}$ is independent of $\theta^+$ and $\mu^+$. Since every transverse point occurs for all sufficiently negative $\mu^+$, this defines the lifted map on the full product. It covers $(\mu^-,\eta)\mapsto(-\mu^-,-\eta)$, reverses the transverse circle and satisfies $\sigma_{TN}^*\vartheta^-_{SW}=-\vartheta^-_{SW}$. The square of the lift is a deck transformation. For even $k_0$ there is a fixed circle over $(0,0)$, so $c=0$ and the lift with zero shift squares to the identity. For odd $k_0$ the circle over the central line after collapse is precisely the surviving character circle. The free action there gives $c=\pi$. The chosen lift then squares to $D_{SW}$, and neither lift has a fixed point. The quotient in this case is a free finite quotient of the product. The family of models on the other two cones is obtained by $\tau$-transport.
	
	We have now identified the original and model bundles on the southwest cone by $\gaugeSW\circ j$. Under this identification, before changing the moments, we have
	\begin{equation}\label{eq:SW-model-connection-estimate}
		\bigl\|\vartheta_i-\vartheta_{SW,i}\bigr\|_{C^{k,\alpha}_{SW}}
		\le C\,r_A^{-1},
		\qquad i=1,2,
	\end{equation}
	for the basic difference on the regular set, extended as a base form over the centres. This is precisely \eqref{eq:radial-sigma-alpha-estimate}.
	
	The change of moments on the southwest end for even $k_0$ is slightly different from the northeast change. Over the transverse ball of \eqref{eq:sigma-local-model-angles}, chosen disjoint from $\centreset$, the two holomorphic functions normal to a model fixed cylinder on the double cover are
	\[
	z_0^-:=q(\mu^-,\eta)+\sqrt{-1}(\theta^--\theta^-_0),\qquad \eta .
	\]
	Here we have used the corresponding model angles in the identification above, fixing their additive constants at the chosen point of the fixed circle. The formula for the second cylinder is obtained by the deck transformation. When the centre set is nonempty, replacing $q$ by its linear part at the origin would in general change the holomorphic normal coordinate away from the fixed circle. In particular, the derivative of the change in $\mu^-$ must take account of the whole transverse potential of \eqref{eq:SW-centre-potential}.
	
	\begin{definition}[The southwest comparison]\label{def:SW-comparison}
		For even $k_0$, let $\mu^-_0(y,\eta)$ be the solution of $q(\mu^-_0,\eta)=y$ on the above ball, as in \eqref{eq:sigma-tube-potential}. Put
		\begin{equation}\label{eq:SW-moment-comparison}
			\widehat\mu^+=p^{-1}(y^+),\qquad
			\widehat\mu^-=\mu^-_0(y^-,\eta),\qquad
			\widetilde\mu^\pm=\mu^\pm+\chi_{\mathrm{tr}}(\widehat\mu^\pm-\mu^\pm),
		\end{equation}
		where $\chi_{\mathrm{tr}}$ is an even cutoff equal to one on a smaller ball about the origin and supported in the interior of the ball. After the identification by $\gaugeSW\circ j$ define
		\[
		\SWcomparison\colon(\mu^+,\mu^-,\eta;\theta^+,\theta^-)
		\longmapsto(\widetilde\mu^+,\widetilde\mu^-,\eta;\theta^+,\theta^-)
		\]
		on this tube, leaving the moments unchanged off it. For odd $k_0$ we use $\gaugeSW\circ j$ itself, so $\widetilde\mu^\pm=\mu^\pm$ everywhere. We also write $\SWcomparison$ for the induced map on the quotient, lifted to the crepant resolution in the even case.
	\end{definition}
	
	Indeed, $\partial_{\mu^-}q$ has a positive lower bound by \eqref{eq:sigma-q-identity}. The inverse function theorem with parameters, applied first on a slightly larger ball, gives
	\[
	\widehat\mu^--\mu^-=\int_0^1
	\partial_y\mu^-_0\bigl(q(\mu^-,\eta)+sH^-,\eta\bigr)H^-\,ds
	=O(|\mu^+|^{-1})
	\]
	with all derivatives. Thus the diffeomorphism assertion follows as in Definition~\ref{def:NE-comparison}. The change of the moments is equivariant under the involution and commutes with $D_{SW}$. The change of moments is the identity near all the collapsed fibres. Where $\chi_{\mathrm{tr}}=1$, the equality $q(\widetilde\mu^-,\eta)=y^-$ gives $z_0^-\circ\SWcomparison=\eigengamma^-$ in the chosen charts. Consequently \eqref{eq:sigma-comparison-lift} holds verbatim in these charts, so that the assertion on the resolution follows in both slope charts. We make the same smooth choice of radial cutoff as on the northeast end, using $\widetilde\mu^+$ in the inner tube. We shall again suppress the pullback in comparisons of tensors.
	
	\begin{proposition}\label{prop:SW-model-approximation}
		For every $k\ge0$ and $0<\alpha<1$, the model GH structure approximates the linear GH structure of \S\ref{sec:GH_ansatz} on $\SWmodregion$ in the norms of Definition~\ref{def:SWcone-weight-convention}. We have
		\begin{equation}\label{eq:SW-model-approximation}
			\begin{aligned}
				\bigl\|\GHg-g_{SW}\bigr\|_{C^{k,\alpha}_{SW}}&\le C\,r_A^{-1}, &\qquad
				\bigl\|\GHw-\omega_{SW}\bigr\|_{C^{k,\alpha}_{SW}}&\le C\,r_A^{-1},\\
				\bigl\|J-J_{SW}\bigr\|_{C^{k,\alpha}_{SW}}&\le C\,r_A^{-1}, &\qquad
				\bigl\|\Omega-\Omega_{SW}\bigr\|_{C^{k,\alpha}_{SW}}&\le C\,r_A^{-1}.
			\end{aligned}
		\end{equation}
		In particular, if
		\[
		E^{(1)}:=\log\frac{(\GHw)^3}{\frac{3\sqrt{-1}}4\,\Omega\wedge\bar\Omega},
		\]
		then
		\begin{equation}\label{eq:SW-model-volume-error}
			\bigl\|E^{(1)}\bigr\|_{C^{k,\alpha}_{SW}}\le C\,r_A^{-1}\ell_{SW}^{-1}.
		\end{equation}
		The same estimates hold on the cones over the corresponding rays of $\tau_B(\fixsigma)$ and $\tau_B^2(\fixsigma)$ by $\tau$-covariance.
	\end{proposition}
	
	\begin{proof}
		Off fixed balls about the centres the coefficients and their inverses are bounded in the scaled norms. Apply \eqref{eq:SW-limit-VW}, \eqref{eq:SW-model-connection-estimate} and the coframe formula. The additional change of moments is supported away from the centres, where it differs from the identity by $O(|\mu^+|^{-1})$ with all derivatives on the bounded transverse set.
		
		Near a centre write $U=V_{TN}$ and let $\mathcal V_0=\operatorname{diag}(\scaling/2,U)$, $\mathcal V=\mathcal V_0+M'$ be the two moment matrices in $(\mu^+,\mu^-)$. Here $M'$ is $M$ written in these coordinates. Then $M'=O(|\mu^+|^{-1})$ smoothly, while $U^{-1}$ and $U^{-1}\vartheta^-_{SW}$ are smooth in the completed charts. The latter is the metric dual of the collapsing field and $U^{-1}$ its squared length. For the angular part use
		\[
		\mathcal V^{-1}-\mathcal V_0^{-1}
		=-\mathcal V_0^{-1}M'(\mathrm{Id}+\mathcal V_0^{-1}M')^{-1}\mathcal V_0^{-1}.
		\]
		This puts a factor $U^{-1}$ on each singular connection component. The terms containing $\alpha$ are smooth by the same factorisation of $\mathcal V^{-1}$. All other metric differences and the form difference are smooth $O(|\mu^+|^{-1})$ by the moment formulas, since the three transverse base coordinates are smooth in the Hopf chart. This proves the estimate for $J$ as well. In the wedge formula for $\Omega$ the only singular coframe member occurs in $\zeta_{TN}\wedge d\eta$, smooth by \eqref{eq:SW-TN-volume}. This proves \eqref{eq:SW-model-approximation} including all derivatives.
		
		For bounded transverse radius this comparison suffices for the volume estimate. At large radius put $v=V-A=\potentiala^{\mathrm d}_\infty E_{\mathrm d}+M$. Then $\det v=O(\ell_{SW}^{-1}r_A^{-1}+r_A^{-2})$ by rank one. The identity $W/\det V=1-\det v/\det V$ proves \eqref{eq:SW-model-volume-error} with the derivative gains.
	\end{proof}
	
	When $k_0$ is odd, this completes the southwest model construction. In that case the line $\fixsigma$ itself is one of the lines of $\mathfrak D_d$, the southwest end of $\fixsigma$ contributes no tail of $\Pi$, and no further $\mathbb Z_2$-correction is needed. We set $v_{SW}=0$, $\omega_{SW,CY}=\omega_{SW,\mathrm{glu}}=\omega_{SW}$ on the free quotient. The comparison just proved descends to the free quotient, which is the model used in Section~\ref{sec:MA-correction} in this case.
	
	Assume now that $k_0$ is even, so that the southwest end of $\fixsigma$ contributes a tail of $\Pi$. The quotient is then most conveniently analysed on the product double cover \eqref{eq:SW-product-cover}. The lift of the involution to the cover can also be seen from the topology of the covering. Indeed, the base reflection preserves $\centreset$ and reverses the orientation of the collapsing circle, so the pullback of the $S^1_{\mathrm{cl}}$-bundle $X_{SW}$ is isomorphic to its inverse. Equivalently, the index-two sublattice defining \eqref{eq:SW-product-cover} is preserved by $\mathcal A_\sigma$. Hence there is a lift of $\sigma_{SW}$ to $\widetilde{\sigmamodel}_{SW}$ whose transverse part $\sigma_{TN}$ covers $(\mu^-,\eta)\mapsto(-\mu^-,-\eta)$ and reverses the collapsing circle fibres. On the tangential cylinder we take the identity. Two lifts differ by $D_{SW}$, and the fixed-point data on the southwest tail select one of them.
	
	The selection can be made explicit in the coordinate open set containing $\fixsigma$. For $k_0>0$, over the central strip the model chart $\topoU_\alpha^{(0)}$ is $\sigma_B$-invariant, and Proposition~\ref{prop:S3_fiber_action} gives
	\[
	\sigma_{SW}(e^{i\theta_1},e^{i\theta_2})_\alpha
	=\bigl((-1)^{v_\alpha^1}e^{i\theta_2},\ (-1)^{v_\alpha^2}e^{i\theta_1}\bigr)_\alpha.
	\]
	The relation $\sigma_{SW}^{2}=\mathrm{id}$ forces $v_\alpha^1\equiv v_\alpha^2=:\sigmasign_{SW}$, and after fixing the constants in the angles by the original central chart, the construction of Proposition~\ref{prop:S3_fiber_action} gives
	\begin{equation}\label{eq:SW-central-sign}
		\sigmasign_{SW}\equiv\frac{k_0}{2}\pmod 2.
	\end{equation}
	The two lifts of the chartwise fibre map are therefore
	\begin{equation}\label{eq:SW-sigma-lift-global}
		\widetilde{\sigma}_{SW}\bigl(\mu^{+},\mu^{-},\eta;\,e^{i\theta^{+}},e^{i\theta^{-}}\bigr)
		=
		\Bigl(\mu^{+},-\mu^{-},-\eta;\
		e^{i\theta^{+}},\
		(-1)^{\sigmasign_{SW}}e^{-i\theta^{-}}\Bigr)
	\end{equation}
	and its composite with $D_{SW}$. Thus the fixed points of the transverse involution occur at $\theta^{-}\in\{0,\pi\}$ when $\sigmasign_{SW}$ is even and at $\theta^{-}\in\{\pi/2,3\pi/2\}$ when $\sigmasign_{SW}$ is odd. This chart formula is valid only on the chart containing $\fixsigma$. Globally the lift is characterized by the covering-space construction above.
	
	The fibre of $\sigmamodel_{SW}$ over $(\mu^+,0,0)$ is a setwise invariant fibre of $\sigma_{SW}$, as over the ambient southwest tail in \S\ref{subsec:Fix-sigma-geometry-general}. When $0\in\mathS$, this fibre lies in the chart $\topoU_\alpha^{(0)}$ of the central strip rather than in $\topoU_C$, so the sign $\sigmasign_{SW}$ of \eqref{eq:SW-central-sign}, rather than the constant value of $\psiS$ on a deleted neighbourhood of $0$, determines the fixed circle. When $k_0=0$ the plane $\{\eta=0\}$ is regular, the chart is $\topoU_C$, and the same conclusion holds with the sign-free action and $\sigmasign_{SW}=0$. On the transverse factor of the cover one can see the fixed locus directly. Since $k_0$ is even, the point $(\mu^-,\eta)=(0,0)$ is not a centre of $\centreset$, the centres coming from the copy at $0$ having odd $\mu^-$-coordinate, so the circle fibre over it is smooth, and the fibre-reversing involution $\sigma_{TN}$ fixes exactly two of its points, exchanged by the deck shift $D_{SW}$. At each fixed point the quotient germ is the $A_1$ germ, the involution acting by $-\mathrm{id}$ on a transverse $4$-slice and trivially in the tangential directions along $\mu^+$ and the fixed circle. Thus $X_{SW}/\langle\sigma_{TN}\rangle$ has two $A_1$-singular points, and on the product cover the quotient by the lifted involution has two $A_1$-singular cylinders, the products of these points with the tangential cylinder. The two are identified under $D_{SW}$, giving one singular cylinder downstairs.
	
	The Eguchi--Hanson insertion on the southwest model is now formally the same as the northeast one, carried out on the transformed geometry of the gauge transformation $\gaugeSW$, once everything is restricted to the chart containing $\fixsigma$. In that chart the fixed lift has the product form just displayed, the normal bundle to the fixed cylinder carries the normal quadratic induced by $g_{TN}$, and the two fixed points are exchanged by $D_{SW}$. The only difference from \S\ref{subsec:northeast-volume-error} is that the transverse flat potential is replaced by the multi-Taub--NUT potential encoded by $V_{TN}$ and $\Omega^-_{TN}$.
	
	Write $\hat X_{SW}$ for the minimal resolution of $X_{SW}/\langle\sigma_{TN}\rangle$. In the chart about each fixed point the normalized potential in \eqref{eq:sigma-tube-potential} satisfies
	\[
	\phi_{\mathrm{tr}}-\phi_{\mathrm{tr}}(0,0)=\tfrac12 u_{SW}+Q_{SW},\qquad
	Q_{SW}=O(|(z_0^-,\eta)|^4).
	\]
	Here $u_{SW}$ is the Hermitian quadratic of the transverse metric with the convention of \eqref{eq:sigma-normal-quadratic}. In particular we subtract $Q_{SW}$ as well as the quadratic on the inner region. Otherwise the remaining higher order terms in the uniformizing coordinates need not even be smooth functions of the resolution coordinates.
	
	More explicitly, write $u_{SW}$ for the normal quadratic induced by $g_{TN}$ near the two fixed points, normalized to be invariant under $\sigma_{TN}$ and $D_{SW}$, and set
	\begin{equation}\label{eq:SW-matched-model}
		\Phi^{\mathrm{mat}}_{\epsilon,SW}
		:=\frac{\epsilon^2}{2}\,\Phi_1\!\Bigl(\frac{u_{SW}^{1/2}}{\epsilon}\Bigr),
		\qquad
		\chi_{\epsilon,SW}:=\chi\Bigl(\frac{u_{SW}}{\tauscalingdelta}\Bigr),
		\qquad
		\tauscalingdelta=\epsilon^{3/2}.
	\end{equation}
	The transverse glued metric is
	\begin{equation}\label{eq:SW-transverse-glued}
		\omega_{TN,\mathrm{glu}}
		:=
		\omega_{TN}
		+
		dd^c\Bigl(\chi_{\epsilon,SW}\bigl(\Phi^{\mathrm{mat}}_{\epsilon,SW}-\tfrac12u_{SW}-Q_{SW}\bigr)\Bigr),
	\end{equation}
	the insertion being performed at both fixed points. As in \eqref{eq:NE-transverse-glued}, it extends smoothly across the two bolts, is the Eguchi--Hanson form on $\{u_{SW}\le\tauscalingdelta\}$, and agrees with the multi-Taub--NUT quotient metric off $\{u_{SW}\le2\tauscalingdelta\}$. Indeed $dd^c\phi_{\mathrm{tr}}=\omega_{TN}$ on this ball, and on the transition band the contribution of $Q_{SW}$ to the form is $O(\tauscalingdelta)$, while that of the matched difference is $O(\epsilon^4\tauscalingdelta^{-2})$. This also gives positivity for small $\epsilon$. Taking the product with the flat tangential cylinder gives the model glued metric
	\begin{equation}\label{eq:SW-model-glued}
		\omega_{SW,\mathrm{glu}}
		:=d\mu^+\wedge\vartheta^+_{SW}+\omega_{TN,\mathrm{glu}},
	\end{equation}
	which is invariant under $D_{SW}$ and descends to the crepant resolution of $\sigmamodel_{SW}/\langle\sigma_{SW}\rangle$. The end of the resolved transverse quotient $\hat X_{SW}$ is the $\mathbb Z_2$-quotient of the multi-Taub--NUT end, or of the flat end when $\mathK=0$. On the oriented double cover the circle bundle has Chern number $-\mathK=4-2m$ by \eqref{eq:SW-monodromy} and \eqref{eq:SW-dihedral-index}. The involution covers the antipodal map and reverses the circle fibres. Thus the end is of ALF type $D_m$. In particular it has cubic volume growth and satisfies $\mathrm{SOB}(3)$ in the sense of \S\ref{subsec:hein-analysis}, is non-parabolic, and carries a $C^{3,\alpha}$ quasi-atlas by Lemma \ref{lem:hein-quasi-atlas-existence}. More explicitly, on the double cover of the end the coefficient $V_{TN}$ differs from $3\scaling/2$ by $O(\rho_{SW}^{-1})$ with one extra inverse power per derivative. The circle lengths are bounded above and below and the horizontal metric is uniformly comparable to the Euclidean metric. This gives cubic growth for balls of radius comparable to the distance to a fixed point, connected large annuli and the required Ricci lower bound, the end being Ricci-flat. The same comparisons hold after taking the free finite quotient of the end. We use a smooth radius $r_{TN}$ equal to the Euclidean radius in the constant limiting horizontal metric near infinity, so $1+r_{TN}\asymp\ell_{SW}$. The source
	\begin{equation}\label{eq:SW-MA-source}
		f_{SW}:=\log\frac{\omega_{TN,\mathrm{glu}}^2}{\frac12\,\Omega^-_{TN}\wedge\bar\Omega^-_{TN}}
	\end{equation}
	is compactly supported, since outside the insertion region $\omega_{TN,\mathrm{glu}}$ is the multi-Taub--NUT quotient metric, for which the Calabi--Yau identity $\omega^2=\frac12\,\Omega^-_{TN}\wedge\bar\Omega^-_{TN}$ holds exactly. Since $\beta=3>2$, Proposition~\ref{prop:hein-MA-existence} applies with any $\mu>2$ and no integrability condition. Taking the right hand side in that proposition to be $-f_{SW}$ and the potential to be $2v_{SW}$ in its $\sqrt{-1}\partial\bar\partial$ convention, we obtain a solution of
	\begin{equation}\label{eq:SW-quotient-MA}
		\bigl(\omega_{TN,\mathrm{glu}}+dd^c v_{SW}\bigr)^2
		=\frac12\,\Omega^-_{TN}\wedge\bar\Omega^-_{TN}
	\end{equation}
	on $\hat X_{SW}$ in the global H\"older space $C^{4,\bar\alpha}(\hat X_{SW})$ of the quasi-atlas (Definition \ref{def:hein-quasi-atlas}) for some $\bar\alpha\in(0,\alpha]$. The local regularity statement of the same proposition then gives $v_{SW}\in C^\infty(\hat X_{SW})$. As on the northeast end, for $0<\delta_0<1$ the function $r_{TN}^{-\delta_0}$ has Laplacian with leading coefficient $\delta_0(\delta_0-1)$ times a positive constant and power $r_{TN}^{-2-\delta_0}$. Its complex Hessian is $O(r_{TN}^{-2-\delta_0})$. The two barriers with opposite signs therefore apply to the perturbed equations on the exterior region exactly as before. Passing to the limit gives, for $2<\mu<3$,
	\[
	|v_{SW}|\le C(\mu,\varepsilon)\,(1+r_{TN})^{2-\mu+\varepsilon}
	\qquad\text{for every }\varepsilon>0,
	\]
	that is, $v_{SW}=O\bigl((1+r_{TN})^{-\delta_0}\bigr)$ for every $0<\delta_0<1$. Outside the support of $f_{SW}$ the equation is the unperturbed Calabi--Yau condition, uniformly elliptic on the annuli $\{r_{TN}\sim R\}$, whose rescaled geometry is bounded on local covers unwrapping the circle, so Schauder estimates on these annuli upgrade the value decay to
	\begin{equation}\label{eq:SW-quotient-MA-decay}
		\bigl|\nabla^l v_{SW}\bigr|
		\le C_{l,\delta_0}\,(1+r_{TN})^{-\delta_0-l},
		\qquad l\ge0,
	\end{equation}
	for every $0<\delta_0<1$, with $\nabla$ and the absolute value taken with respect to the metric $\omega_{TN,\mathrm{glu}}$ on $\hat X_{SW}$. On the southwest model, $1+r_{TN}$ is uniformly equivalent to $1+\rho_{SW}$. The shift of the transverse circle by $\pi$ exchanges the two fixed points and lifts to the resolution, interchanging the two inserted curves. The data of the equation are invariant under this map, so uniqueness of the decaying solution by the maximum principle gives invariance of $v_{SW}$ under the lifted shift. Here the smoothness assertion concerns the resolution. On the complement of the exceptional curves we can of course pull the solution back to the regular part of $X_{SW}$, where it is $\sigma_{TN}$-invariant.
	
	Because the model has a global integrable product structure, no family of slice identifications is needed. Extended as a constant in the tangential directions, $v_{SW}$ descends by the invariance just noted to the resolved quotient model, namely the quotient of $\hat X_{SW}\times\bigl(\mathbb R_{\mu^+}\times S^1_{\mathrm{tg}}\bigr)$ by $D_{SW}$, which is the crepant resolution of $\sigmamodel_{SW}/\langle\sigma_{SW}\rangle$. Taking the product with the flat cylinder gives a smooth Calabi--Yau metric on it,
	\begin{equation}\label{eq:SW-resolved-model}
		\omega_{SW,CY}
		:=\omega_{SW,\mathrm{glu}}+dd^c v_{SW},
		\qquad
		\omega_{SW,CY}^3
		=\frac{3\sqrt{-1}}4\,\Omega_{SW}\wedge\bar\Omega_{SW},
	\end{equation}
	with associated metric denoted $g_{SW,CY}$. On the double cover this is the ALF-$D_{\mathK/2+2}$ factor times the tangential cylinder announced at the beginning of the subsection. As explained in the introduction, our construction is obtained from the multi-Taub--NUT space by quotienting out the $\mathbb{Z}_2$-action and then desingularising the quotient via the crepant resolution, followed by gluing.
	
	In the weighted norms of Definition~\ref{def:SWcone-weight-convention} on the resolved model, the weight function and the norm definition are unchanged, only the background metric is replaced by $g_{SW,CY}$ of \eqref{eq:SW-resolved-model}. To unify the notation, the southwest model metric is denoted $\omega_{SW,CY}$ downstream in both parities. When $k_0$ is odd this is simply $\omega_{SW}$, no $\mathbb Z_2$-correction being needed in that case.
	
	To transplant the correction we use Definition~\ref{def:SW-comparison}. With the convention $v_{SW}=0$ in the odd case put
	\begin{equation}\label{eq:SW-Psi-minus}
		\Psi_{SW}=\chi_\mu\chi_L\,\SWcomparison^*v_{SW},
	\end{equation}
	on the part of $\mathcal Y$ over $\SWmodregion$, extending it by zero. By the normal coordinate identity following Definition~\ref{def:SW-comparison}, the model correction is a smooth function in the two actual slope charts after this identification. The correction is $\sigma$-invariant. The same construction applies near the fixed loci of $\tau\sigma$ and $\tau^2\sigma$. The model itself has no $\tau$-symmetry, but the three southwest models associated with the three reflection lines are permuted by $\tau$, the transported model data over the transported cones satisfy the transported Monge--Amp\`ere equation, and by the uniqueness of the decaying solution the transport of $v_{SW}$ is the solution of the transported problem. Hence the $\tau$-transports
	\[
	\Psi_{SW}^{(j)}:=(\tau^{-j})^{*}\Psi_{SW},
	\qquad j=0,1,2,
	\]
	give the three corrections, with the $j$-th one over $\tau_B^j(\SWmodregion)$ before descent. The three southwest cones being pairwise disjoint, the three corrections have disjoint supports, and their sum is $S_3$-invariant. Indeed $\sigma$ fixes $\Psi_{SW}^{(0)}$ and exchanges the other two, while $\tau$ cycles the three.
	
	\begin{proposition}\label{prop:SW-final-metric}
		For fixed sufficiently small $\epsilon$ and then sufficiently large $K_\sigma$, the following hold.
		\begin{enumerate}
			\item[\rm(i)] Under $\SWcomparison$ on $\SWmodregion$, for every $k\ge0$ and $0<\alpha<1$,
			\begin{equation}\label{eq:SW-glued-model-comparison}
				\bigl\|\omega_{\mathrm{glu}}^{\sigma}
				-\omega_{SW,\mathrm{glu}}\bigr\|_{C^{k,\alpha}_{SW}}
				\le C\,r_A^{-1},
				\qquad
				\bigl\|\Omega-\Omega_{SW}\bigr\|_{C^{k,\alpha}_{SW}}
				\le C\,r_A^{-1},
			\end{equation}
			with the analogous bounds for the metric and complex structure. The same estimates hold on the two $\tau$-transports of $\SWmodregion$.
			\item[\rm(ii)] The form
			\begin{equation}\label{eq:SW-final-metric}
				\omega_{SW}^{\sigma}
				:=\omega_{\mathrm{glu}}^{\sigma}+dd^c\Psi_{SW}
			\end{equation}
			is positive definite on the southwest cone, and it extends smoothly across the centres and, for even $k_0$, across the Eguchi--Hanson resolution. The same holds on its two $\tau$-transports.
			\item[\rm(iii)] For every $k\ge0$ and $0<\alpha<1$, the deviation estimates
			\begin{equation}\label{eq:SW-final-deviation}
				\bigl\|\omega_{SW}^{\sigma}-\omega_{SW,CY}\bigr\|_{C^{k,\alpha}_{SW}}
				\le C\,r_A^{-1},
				\qquad
				\bigl\|g_{SW}^{\sigma}-g_{SW,CY}\bigr\|_{C^{k,\alpha}_{SW}}
				\le C\,r_A^{-1}
			\end{equation}
			hold on $\SWmodregion\cap\{|\mu|_A\ge3K_\sigma\}$, where $g_{SW}^{\sigma}$ is the metric associated with the pair $(\omega_{SW}^{\sigma},J)$, and likewise on the two $\tau$-transports.
			\item[\rm(iv)] The volume error of the corrected metric on the southwest cone,
			\begin{equation}\label{eq:sigma-fvol-SW-def}
				f_{\mathrm{Vol}}^{SW}
				:=
				\log\frac{(\omega_{SW}^{\sigma})^3}
				{\frac{3\sqrt{-1}}4\,\Omega\wedge\bar\Omega}
				\qquad\text{on }\SWmodregion,
			\end{equation}
			obeys
			\begin{equation}\label{eq:sigma-fvol-SW}
				\bigl\|f_{\mathrm{Vol}}^{SW}\bigr\|_{C^{k,\alpha}_{SW}}
				\le C\,r_A^{-1}\ell_{SW}^{-1},
			\end{equation}
			with constants allowed to depend on the fixed $K_\sigma$ on the inner band. Thus $|\nabla^jf_{\mathrm{Vol}}^{SW}|\le C_j\,r_A^{-1}\ell_{SW}^{-1-j}$ for $j\le k$, and likewise on the two $\tau$-transports.
		\end{enumerate}
	\end{proposition}
	
	\begin{proof}
		The proof is parallel to Propositions \ref{prop:NE-glued-model-comparison} and \ref{prop:sigma-final-volume-NE}. For {\rm(i)}, outside the insertion zone one has $\omega_{\mathrm{glu}}^{\sigma}=\GHw$ and $\omega_{SW,\mathrm{glu}}=\omega_{SW}$, and the estimates are those of Proposition \ref{prop:SW-model-approximation}. For odd $k_0$ these are the assertions of Proposition~\ref{prop:SW-model-approximation} and positivity of the unchanged form. Suppose $k_0$ is even. On the common product tube \eqref{eq:sigma-tube-potential} gives, with $\mathfrak g_{SW}$ the matrix of $u_{SW}$,
		\[
		\mathfrak g_U-\mathfrak g_{SW}=O(|\mu^+|^{-1}),\qquad
		P_U=O(|\mu^+|^{-1}|\coordzeta|^2),\qquad
		Q_U-Q_{SW}=O(|\mu^+|^{-1}|\coordzeta|^4)
		\]
		with the differentiated bounds of \eqref{eq:NE-quadratic-normalization}. Indeed, in a slope chart $u_U=|s|h_U$ and $u_{SW}=|s|h_{SW}$ with $h_U,h_{SW}$ smooth and positive. The common logarithmic term cancels as in the northeast calculation. Use \eqref{eq:NE-matched-difference} with $h_{SW}$ in place of $h_{NE}$ on the common core, and compare the two whole cutoff expressions off it. Together with \eqref{eq:sigma-comparison-lift} and Proposition~\ref{prop:SW-model-approximation} this proves {\rm(i)}.
		
		For {\rm(ii)}, on the region where $\chi_{\mu}\chi_L=1$ one has, with $dd^c_{SW}$ computed from the model complex structure,
		\[
		\omega_{SW}^{\sigma}-\omega_{SW,CY}
		=
		\bigl(\omega_{\mathrm{glu}}^{\sigma}-\omega_{SW,\mathrm{glu}}\bigr)
		+\bigl(dd^c-dd^c_{SW}\bigr)v_{SW},
		\]
		whose $C^{k,\alpha}_{SW}$ norm is at most $C\bigl(r_A^{-1}+r_A^{-1}\ell_{SW}^{-2-\delta_0}\bigr)\le CK_\sigma^{-1}$ by {\rm(i)}, Proposition \ref{prop:SW-model-approximation}, and \eqref{eq:SW-quotient-MA-decay}. For fixed $\epsilon$ the corrected model is uniformly equivalent to the glued one by positivity on the compact transverse part and decay on the end. Hence the last estimate proves positivity on this region when $K_\sigma$ is large, including along the exceptional divisor. Pairing the forms with their respective complex structures gives the metric estimate in {\rm(iii)} as well.
		
		Where $\chi_\mu\chi_L=0$ the form is the ambient glued metric, positive by Proposition~\ref{prop:sigma-glued-positivity}. On the radial band of $\chi_\mu$ put $\lambda=\chi_\mu\chi_L$ and compare with
		\[
		(1-\lambda)\omega_{SW,\mathrm{glu}}+\lambda\omega_{SW,CY}.
		\]
		Both forms have a common positive lower bound in the model metric. The difference from the actual form is the glued error in {\rm(i)}, the complex structure error above multiplied by $\lambda$, and the terms
		\[
		v_{SW}\,dd^c\lambda+d\lambda\wedge d^cv_{SW}
		+dv_{SW}\wedge d^c\lambda .
		\]
		These are $O(K_\sigma^{-1})$ by the same derivative estimates for the smooth cutoffs as on the northeast cone. At a collapsed fibre the additional point to check is that $|\mu|_A-\sqrt{\scaling/2}\,|\mu^+|$ is $O(r_A^{-1})$ with its derivatives in a fixed Hopf chart. This follows by rationalizing the difference of the radii, since $\mu^-$ is a smooth bounded moment in the chart and $\mu^+$ is the axial product coordinate. On the cone-wall band $\ell_{SW}\asymp r_A$, and the entire cutoff correction is $O(r_A^{-2-\delta_0})$ in the scaled norms by \eqref{eq:SW-quotient-MA-decay}. This proves {\rm(ii)} and finishes {\rm(iii)}.
		
		For {\rm(iv)}, outside the fixed inner band split the cone into the Eguchi--Hanson cylinder $\{\rho_{SW}\le C\}$ and its complement. On the cylinder $\ell_{SW}\asymp1$, the model metric $\omega_{SW,CY}$ is Calabi--Yau by \eqref{eq:SW-resolved-model}, and the norm comparison above together with the second estimate of \eqref{eq:SW-glued-model-comparison} gives $f_{\mathrm{Vol}}^{SW}=O(r_A^{-1})$ with the weighted derivative gains, which is consistent with \eqref{eq:sigma-fvol-SW} since no transverse gain is available on the bounded cylinder. On the complement the Eguchi--Hanson insertion has disappeared, and expanding as in \eqref{eq:NE-volume-identity} and \eqref{eq:NE-volume-expansion} around the exact Calabi--Yau identity of $\omega_{SW,CY}$ gives, up to a quadratic remainder, the linear Gibbons--Hawking volume error, of size $O\bigl(r_A^{-1}\ell_{SW}^{-1}\bigr)$ by \eqref{eq:SW-model-volume-error}, plus quadratic terms of size $O\bigl(r_A^{-2}\bigr)$ and correction terms of size $O\bigl(r_A^{-1}\ell_{SW}^{-2-\delta_0}\bigr)$. Hence $\bigl|\nabla^j f_{\mathrm{Vol}}^{SW}\bigr|\le C_j\,r_A^{-1}\ell_{SW}^{-1-j}$ there. The cone-wall cutoff is estimated as in the northeast case, and including the compact inner band in the constant and combining the two regions gives \eqref{eq:sigma-fvol-SW}.
	\end{proof}
	
	The value decay $r_A^{-1}$ in \eqref{eq:sigma-fvol-SW} is the ambient model error and is the estimate needed below. The additional transverse gains come from the decay of the correction and the ray-potential screening.
	
	We conclude by assembling the metric obtained from the northeast and southwest corrections. On the disjoint lifted cone regions, with each local reflection quotient resolved when necessary, the corrections
	\[
	\Psi_{NE}^{(j)}=(\tau^{-j})^{*}\Psi_{NE},
	\qquad
	\Psi_{SW}^{(j)}=(\tau^{-j})^{*}\Psi_{SW},
	\qquad j=0,1,2,
	\]
	of the six cones of the three reflection lines have pairwise disjoint supports. When $k_0$ is odd there is no southwest tail, and the $\Psi_{SW}^{(j)}$ are absent. As recorded in the two subsections, $\sigma$ fixes the $j=0$ members and exchanges the other two, while $\tau$ cycles the three, so the two sums are $S_3$-invariant. We take the sums before descent, counting each translate once, and use the same notation for the descended functions on $\mathcal Y$. The final metric of this section is
	\begin{equation}\label{eq:sigma-final-metric-total}
		\omegapre
		:=\omega_{\mathrm{glu}}^{\sigma}
		+dd^c\Bigl(\sum_{j=0}^{2}\Psi_{NE}^{(j)}\Bigr)
		+dd^c\Bigl(\sum_{j=0}^{2}\Psi_{SW}^{(j)}\Bigr).
	\end{equation}
	
	On the northeast cone only the summand $\Psi_{NE}^{(0)}=\Psi_{NE}$ is active, so $\omegapre=\omega_{NE}^{\sigma}$ on $\NEmodregion$, and likewise $\omegapre=\omega_{SW}^{\sigma}$ on $\SWmodregion$. Off the support of the total correction, $\omegapre=\omega_{\mathrm{glu}}^{\sigma}$. By Propositions \ref{prop:sigma-final-volume-NE} and \ref{prop:SW-final-metric} on the six cones and by Proposition \ref{prop:sigma-glued-positivity} off them, after enlarging $K_\sigma$ and shrinking the Eguchi--Hanson parameter, $\omegapre$ is positive definite everywhere. It is smooth across the Eguchi--Hanson resolution over each cone as recorded in the two propositions. Thus $\omegapre$ is a smooth K\"ahler form on $\mathcal Y$. We write $\gpre$ for the associated Riemannian metric and $\OmegaY$ for the holomorphic volume form induced by $\Omega$, and set
	\begin{equation}\label{eq:fvol-pre-def}
		\fvolpre
		:=
		\log\frac{\omegapre^{3}}{\frac{3\sqrt{-1}}4\,\OmegaY\wedge\bar\OmegaY}
	\end{equation}
	for its volume error. On $\NEmodregion$ one has $\omegapre=\omega_{NE}^{\sigma}$, hence $\fvolpre=f_{\mathrm{Vol}}^{NE}$ and the estimate \eqref{eq:sigma-fvol-NE} applies. On $\SWmodregion$ one has $\fvolpre=f_{\mathrm{Vol}}^{SW}$ and \eqref{eq:sigma-fvol-SW} applies. Likewise on the $\tau$-transports. The triple $(\mathcal Y,\omegapre,\OmegaY)$ so obtained is the input for the global Monge--Amp\`ere correction of Section \ref{sec:MA-correction}.
	
	\section{The global Monge--Amp\`ere correction and the Calabi--Yau metric}\label{sec:MA-correction}
	
	This section carries out the final Ricci-flat correction on the triple $(\mathcal{Y},\omegapre,\OmegaY)$ produced in Section~\ref{sec:sigma-resolution-general}. Here $\mathcal{Y}$ is the crepant resolution of $\mathcal{N}/S_3$ obtained through the $\tau$-resolution of \S\ref{sec:tau-resolution-general} and the $\sigma$-resolution of \S\ref{sec:sigma-resolution-general}. The form $\omegapre$ is the one of \eqref{eq:sigma-final-metric-total}, descended to $\mathcal{Y}$ as a smooth K\"ahler form. Here $\OmegaY$ is the holomorphic volume form descended from the form $\Omega$ of Proposition~\ref{prop:N_GH_structure} through the two crepant resolutions. We recall the convention $dd^c=2\sqrt{-1}\,\partial\bar{\partial}$, where $d^{c}=\sqrt{-1}\,(\bar{\partial}-\partial)$, and the volume error of \eqref{eq:fvol-pre-def},
	\[
	\fvolpre
	=
	\log\frac{\omegapre^{3}}{\frac{3\sqrt{-1}}{4}\,\OmegaY\wedge\barOmegaY}.
	\]
	The goal of this section is to prove the following theorem.
	
	\begin{theorem}\label{thm:CY-metric-Y}
		There exists a smooth function $\varphi$ on $\mathcal{Y}$ such that
		\[
		\omega_{CY}:=\omegapre+dd^c\varphi
		\]
		is a complete Ricci-flat K\"ahler form on $\mathcal{Y}$ with
		\[
		\omega_{CY}^{3}=\frac{3\sqrt{-1}}{4}\,\OmegaY\wedge \barOmegaY.
		\]
		Moreover, for any given $0<\epsilon<1$, the potential satisfies
		\begin{equation}
			\|d\varphi\|_{C^{k+1,\alpha}_{-\epsilon,-1+\epsilon}}
			+\|dd^c\varphi\|_{C^{k,\alpha}_{-1-\epsilon,-1+\epsilon}}\le C,
		\end{equation}
		where the weighted H\"older spaces are as introduced in Definition~\ref{def:two-weight-space-Y}, and $C$ depends only on $k,\alpha,\epsilon$, and the parameters fixed in Sections~\ref{sec:tau-resolution-general}--\ref{sec:sigma-resolution-general}.
	\end{theorem}
	
	Two features of $(\mathcal{Y},\omegapre)$ shape the argument. First, no continuous $\mathbb{T}^{2}$ symmetry is assumed after the two resolutions. The fibrewise $\mathbb{T}^{2}$-action fails to descend through either quotient step, so all estimates of this section are established for general tensors, with no global $\mathbb{T}^{2}$-symmetry assumption. A fibrewise Fourier decomposition on the covering space replaces it. Second, the volume error is critical. As Lemma~\ref{lem:fvol-weighted-Y} below shows, $\fvolpre$ is not known at this stage to have the faster-than-quadratic decay required for the source in Hein's package. We therefore run a two-step Poisson pre-iteration, each step squaring the decay of the error, before the final Monge--Amp\`ere step.
	
	Subsection~\ref{subsec:weighted-spaces-Y} describes the division of $\mathcal Y$ into region types, each carrying an explicit Calabi--Yau model and a regional scale function, and the approximation of $\gpre$ by the models at the weighted rate $r_A^{-1}$ on the refined cover. The cover is refined so that all scales are comparable on overlaps, and the regional norms glue into the global weighted norm with weight $\globalweight$. Subsection~\ref{subsec:Hein-inputs-Y} recalls Hein's package in the non-parabolic case and verifies its geometric inputs on $(\mathcal Y,\gpre)$, in particular the weighted Sobolev inequality, which we prove directly since the available estimates on $\gpre$ do not establish $\mathrm{SOB}(4)$. Subsection~\ref{subsec:parametrix-Y} constructs a parametrix for $\Delta_{\gpre}$ between the weighted spaces by solving on the individual regions, yielding a bounded right inverse of the trace operator and the solvability of the Poisson equation with gradient bounds. The central estimate, on the region far from $\featureset$, is proved for arbitrary functions by a fibrewise Fourier decomposition. We then run the two Poisson steps to improve the volume-form decay, thereby proving Theorem~\ref{thm:CY-metric-Y}.
	
	We use $\Delta=\operatorname{div}\nabla$. For a real $(1,1)$-form $\alpha$ put $\operatorname{Tr}_\omega\alpha=3\alpha\wedge\omega^2/\omega^3$ on the threefold. Thus $\operatorname{Tr}_\omega dd^cu=\Delta_g u$ with our convention.
	
	\subsection{The regions, the model metrics, and the weighted spaces}\label{subsec:weighted-spaces-Y}
	
	This subsection sets up the static framework of the analysis. After fixing the base quantities and the feature set, we proceed region by region. Each region is defined by its position in $\mathcal{N}$, equipped with an explicit Calabi--Yau model metric and a regional scale function, and the approximation of $\gpre$ by the model is recorded. We then show that the regions cover $\mathcal{Y}$, refine the cover by conical regions on whose overlaps all scale functions are comparable to the radial weight, glue the regional norms into the global weighted norm and assemble the global weight $\globalweight$, construct the radial weight $\greenweight$ from the regional distance functions, and record the weighted size of $\fvolpre$. The three geometric inputs of Hein's package on $(\mathcal{Y},\gpre)$, namely the quasi-atlas, the regular distance function and the weighted Sobolev inequality, are verified in Subsection \ref{subsec:Hein-inputs-Y}.
	
	Although the metric to be corrected lives on the crepant resolution $\mathcal{Y}$ of $\mathcal{N}/S_3$, the division into regions is most naturally made on $\mathcal{N}$, equivalently on its base $B=\mathbb{R}^{2}_{\mu}\times\mathbb{C}_{\eta}$, and then transported to $\mathcal{Y}$. A region containing part of an $S_3$-fixed locus, namely the axis $\fixtau$ of \eqref{eq:fixtau} or one of the three reflection lines $\fixsigma$, $\tau_B(\fixsigma)$, $\tau_B^{2}(\fixsigma)$, is understood to carry with it the crepant resolution over that locus, while over a region avoiding all fixed loci the quotient is a six-sheeted covering map, hence a local isometry, and the region simply descends. We therefore define each region by its position in $\mathcal{N}$ and keep the same name for its image in $\mathcal{Y}$.
	
	The projection to the orbit space of the base is the continuous map $\mathcal Y\to B/S_3$ obtained by composing the two resolutions and the original projection. We use it to specify sets and compare distances. Smooth functions on the resolution will be specified in the corresponding charts. We use $B$ here for the full base, including the discriminant. The gluing parameters are now fixed. In this section $\epsilon$ denotes a weight exponent.
	
	The base of the fibration carries the flat metric $g_A=a_{ij}\,d\mu_i\otimes d\mu_j+3\scaling^{2}|d\eta|^{2}$ of \eqref{def:metricgA}, with $A=(a_{ij})$ the limiting Gibbons--Hawking coefficient matrix of \eqref{eq:constant_A_general_k}, so that $\det A=3\scaling^{2}$. Recall
	\[
	r_A=\bigl(a_{ij}\mu_i\mu_j+3\scaling^{2}|\eta|^{2}\bigr)^{1/2},
	\qquad
	|\mu|_A=\bigl(a_{ij}\mu_i\mu_j\bigr)^{1/2},
	\]
	both of which are $S_3$-invariant. The planar parts of the action \eqref{eq:base_S3_global} preserve the form $A$, while $\tau^{*}\eta=\eta$ and $\sigma^{*}\eta=-\eta$. On the tail of $\mathcal{Y}$, all base quantities are pulled back through the regionwise identifications of Sections~\ref{sec:tau-resolution-general}--\ref{sec:sigma-resolution-general}, and we keep the same symbols for the pulled-back functions.
	The \emph{feature set} is the closed subset of the base
	\[
	\featureset:=\mathfrak{D}\cup\fixtau\cup\fixsigma\cup\tau_B(\fixsigma)\cup\tau_B^{2}(\fixsigma),
	\]
	the union of the discriminant locus, the axis, and the three reflection lines. It belongs to the geometry of $\mathcal{N}$ itself, being formed before any resolution and independent of the exceptional divisors produced by the two resolutions. It is $S_3$-invariant, with the group permuting the discriminant copies, preserving the axis, and permuting the three lines. Its preimage in $\mathcal{Y}$ is a closed set containing all exceptional divisors, and the local scale of this section is comparable to one plus the distance to $\featureset$.
	
	We shall also use $\mathfrak L$ for the union of the axis and the three reflection lines. The advantage of using $\mathfrak L$ in the estimates on the base is that all four subspaces pass through the origin. Since each noncompact ray of $\mathfrak D$ stays at bounded distance from one of the reflection lines, we have
	\[
	1+\operatorname{dist}_{g_A}(\cdot,\mathfrak L)
	\asymp 1+\operatorname{dist}_{g_A}(\cdot,\featureset).
	\]
	We next introduce the model regions one by one, together with the model geometry on each of them.
	
	\medskip\noindent\textbf{The $\tau$-cone.} The $\tau$-cone is the region
	\[
	\tauconeregion=\bigl\{|\eta|>\tauKsharp,\ |\mu|_A<2\theta_\tau|\eta|\bigr\}
	\]
	of \eqref{eq:cone-region}. It contains the tail of the axis $\fixtau$, hence carries the crepant resolution over it. This is the surgery region of the $\tau$-stage, where the ALE-$A_2$ gluing of \S\ref{subsec:ALE-gluing-general} and the fibrewise Monge--Amp\`ere correction of \S\ref{subsec:asymptotic-MA-general} take place. The scale function is
	\[
	\ell_\tau:=1+|\mu|_A,
	\]
	and the model is the transported model Calabi--Yau metric $\omega_{\tauCYxiabiao}$ of Proposition~\ref{prop:mod-final-metric}, with complex structure $J_{\taumodxiabiao}$ and holomorphic volume form $\Omega_{\taumodxiabiao}$, satisfying
	\[
	\omega_{\tauCYxiabiao}^{3}=\frac{3\sqrt{-1}}{4}\,\Omega_{\taumodxiabiao}\wedge\overline{\Omega}_{\taumodxiabiao}.
	\]
	
	Here and throughout we pull the model back by $\taucomparison$ of Definition~\ref{def:tau-comparison}, including its lift through the exceptional chains. We write $\widetilde\mu$ for the model moment pulled back by $\taucomparison$. The smoothed model weight uses $|\widetilde\mu|_A$ and is equivalent to $\ell_\tau$. In a simply connected angular sector of the $\eta$-end we can choose a branch of the triple cover and use $\taugauge$. The model then identifies with an open part of $\mathbb C_\eta\times\widehat{\taumodfibrespace}$ with its product Calabi--Yau metric. The first factor carries the constant metric of \eqref{eq:flat-splitting}. The sector must be retained when using this description. The remaining reflection interchanges sectors over $\eta$ and $-\eta$. The complete product has two-sided volume growth $r^4$, the $\mathbb C_\eta$-factor and the ALG fibre each contributing $r^2$. The weighted norms are those of Definition~\ref{def:tau-weight-convention}. With background metric $g_{\tauCYxiabiao}$, membership in $C^{k,\alpha}_{\tau}$ means boundedness with one power of $\ell_\tau^{-1}$ gained per derivative, and an estimate $\|T\|_{C^{k,\alpha}_{\tau}}\le C f_{wt}$ has the weighted meaning recorded there. On $\tauconeregion$ the $\sigma$-stage corrections are absent, so $\omegapre$ coincides with the $\tau$-stage metric $\omega_{\mathrm{fin}}$ of \eqref{eq:omega-final}, and \eqref{eq:final-deviation-estimates} of Proposition~\ref{prop:positivity-final-general} gives, outside the fixed inner band,
	\begin{equation}\label{eq:tau-cone-approximation}
		\bigl\|\omegapre-\omega_{\tauCYxiabiao}\bigr\|_{C^{k,\alpha}_{\tau}(\tauconeregion)}
		\le C\,r_A^{-1},
		\qquad
		\bigl\|\gpre-g_{\tauCYxiabiao}\bigr\|_{C^{k,\alpha}_{\tau}(\tauconeregion)}
		\le C\,r_A^{-1}.
	\end{equation}
	For the complex structure and the holomorphic volume form, we have by Proposition~\ref{prop:cone-model-comparison}
	\begin{equation}\label{eq:tau-cone-approximation-complexstructure}
		\bigl\|J-J_{\taumodxiabiao}\bigr\|_{C^{k,\alpha}_{\tau}(\tauconeregion)}\le C\,r_A^{-1}, \qquad
		\bigl\|\Omega-\Omega_{\taumodxiabiao}\bigr\|_{C^{k,\alpha}_{\tau}(\tauconeregion)}\le C\,r_A^{-1}.
	\end{equation}
	In other words, on $\tauconeregion$ the geometric structures approximate the model Calabi--Yau structures there at the rate $r_A^{-1}$.
	
	\medskip\noindent\textbf{The $\sigma$-cones.} The remaining tails of the feature set are the six rays of the three reflection lines. Recall from \eqref{eq:sigma-pm-coordinates} the coordinates $\mu^{\pm}:=\mu_1\pm\mu_2$, in which $\fixsigma=\{\mu^{-}=0,\ \eta=0\}$, and from \eqref{eq:sigma-cone-ratio} the transverse $g_A$-distance to $\fixsigma$,
	\[
	\conedist=\Bigl(\frac{3\scaling}{2}(\mu^{-})^{2}+3\scaling^{2}|\eta|^{2}\Bigr)^{1/2},
	\qquad\text{so that}\qquad
	r_A^{2}=\frac{\scaling}{2}(\mu^{+})^{2}+\conedist^{2}
	\]
	by \eqref{eq:NE-rA-split}. The northeast cones are the three regions
	\[
	\NEmodregion^{(j)}:=\tau_B^{j}(\NEmodregion),
	\qquad j=0,1,2,
	\qquad
	\NEmodregion=\bigl\{|\mu|_A>K_\sigma,\ \mu^{+}>0,\ \conedist<2\theta_\sigma|\mu|_A\bigr\}
	\]
	of \eqref{eq:sigma-NE-cone}, and the southwest cones are the three regions
	\[
	\SWmodregion^{(j)}:=\tau_B^{j}(\SWmodregion),
	\qquad j=0,1,2,
	\qquad
	\SWmodregion=\bigl\{|\mu|_A>K_\sigma,\ \mu^{+}<0,\ \conedist<2\theta_\sigma|\mu|_A\bigr\}
	\]
	of \eqref{eq:sigma-SW-cone}. Each contains a tail of one reflection line, and on every cone $|\mu|_A\asymp r_A$. Here the identifications are $\NEcomparison$ and $\SWcomparison$ of Definitions~\ref{def:NE-comparison} and \ref{def:SW-comparison}, including the lifts across the exceptional divisors when the fixed tail is present. As for the $\tau$-cone, in using the model norms we always pull back the tensors and the smooth versions of the weights by these maps.
	
	On $\NEmodregion$ the scale function is $\ell_{NE}:=1+\conedist$, and the model metric is the resolved Calabi--Yau model $\omega_{NE,CY}$ of \eqref{eq:NE-resolved-model}, with complex structure $J_{NE}$ and holomorphic volume form $\Omega_{NE}$. On the double cover, in the gauge of \eqref{eq:NE-gauge}, the complete model is the product of the flat tangential cylinder $\mathbb{R}_{\mu^{+}}\times S^{1}$ with the resolved ALF-$D_2$ fibre, and its quotient by $D_{NE}$ is complete and Ricci-flat with volume growth $r^{4}$, the fibre contributing $r^{3}$ and the cylinder $r$. The weighted norms are the $C^{k,\alpha}_{NE}$ spaces of Definition~\ref{def:cone-weight-convention}, with background metric $g_{NE,CY}$. The $\tau$-rotation produces the weights $\ell_{NE}^{(j)}:=\ell_{NE}\circ\tau_B^{-j}$ and the model metrics $\omega_{NE,CY}^{(j)}:=(\tau^{j})_{*}\omega_{NE,CY}$ on $\NEmodregion^{(j)}$. The weighted norms are defined analogously to those of Definition~\ref{def:cone-weight-convention}, with weight $\ell_{NE}^{(j)}$ and background metric $g_{NE,CY}^{(j)}$ on $\NEmodregion^{(j)}$, and are denoted uniformly by $\|\cdot\|_{C^{k,\alpha}_{NE}}$.
	
	On $\SWmodregion$ the scale function is $\ell_{SW}:=1+\rho_{SW}$ of \eqref{eq:SW-weight}, where $\rho_{SW}$ is the $g_A$-distance to the diagonal line family $\mathfrak{D}_d$ if nonempty and is $\conedist$ otherwise, and the model is $\omega_{SW,CY}$ of \eqref{eq:SW-resolved-model}, with complex structure $J_{SW}$ and holomorphic volume form $\Omega_{SW}$. By \eqref{eq:SW-product-cover} and \eqref{eq:SW-gauge} we work on the product of the flat tangential cylinder with the transverse surface. When $k_0$ is even this surface is the resolution of the quotient of $X_{SW}$ by $\sigma_{TN}$, with its ALF-$D_{\mathK/2+2}$ metric. When $k_0$ is odd we use the multi-Taub--NUT surface $X_{SW}$ itself and $\omega_{SW,CY}=\omega_{SW}$. The action on the product in this last case is free, including over the central collapsed circle. In both parities we retain the finite quotient described in \S\ref{subsec:southwest-volume-error}. The completed model is therefore complete and Ricci-flat with two-sided volume growth $r^4$. The $\tau$-rotation produces the weights $\ell_{SW}^{(j)}:=\ell_{SW}\circ\tau_B^{-j}$ and the models $\omega_{SW,CY}^{(j)}:=(\tau^{j})_{*}\omega_{SW,CY}$, and the norms $\|\cdot\|_{C^{k,\alpha}_{SW}}$ are those of Definition~\ref{def:SWcone-weight-convention}, with the corresponding weight and background metric on each cone.
	
	In both cases, the model metrics satisfy the Calabi--Yau identities
	\[
	\omega_{NE,CY}^{3}=\frac{3\sqrt{-1}}{4}\,\Omega_{NE}\wedge\bar{\Omega}_{NE},
	\qquad
	\omega_{SW,CY}^{3}=\frac{3\sqrt{-1}}{4}\,\Omega_{SW}\wedge\bar{\Omega}_{SW}.
	\]
	By \eqref{eq:NE-final-deviation} and \eqref{eq:SW-final-deviation} of Propositions~\ref{prop:sigma-final-volume-NE} and~\ref{prop:SW-final-metric},
	\begin{equation}\label{eq:sigma-cone-approximation}
		\bigl\|\gpre-g_{NE,CY}\bigr\|_{C^{k,\alpha}_{NE}(\NEmodregion)}
		\le C\,r_A^{-1},
		\qquad
		\bigl\|\gpre-g_{SW,CY}\bigr\|_{C^{k,\alpha}_{SW}(\SWmodregion)}
		\le C\,r_A^{-1},
	\end{equation}
	outside the fixed inner bands. By \eqref{eq:NE-glued-model-comparison} and Proposition~\ref{prop:SW-final-metric}\,{\rm(i)} we also have
	\begin{equation}\label{eq:sigma-cone-approximation-complexstructure}
		\begin{aligned}
			&\bigl\|J-J_{NE}\bigr\|_{C^{k,\alpha}_{NE}(\NEmodregion)}\le C\,r_A^{-1}, &\qquad
			&\bigl\|\Omega-\Omega_{NE}\bigr\|_{C^{k,\alpha}_{NE}(\NEmodregion)}\le C\,r_A^{-1},\\
			&\bigl\|J-J_{SW}\bigr\|_{C^{k,\alpha}_{SW}(\SWmodregion)}\le C\,r_A^{-1}, &\qquad
			&\bigl\|\Omega-\Omega_{SW}\bigr\|_{C^{k,\alpha}_{SW}(\SWmodregion)}\le C\,r_A^{-1}.
		\end{aligned}
	\end{equation}
	The same estimates hold after transport. On all three types of cone we use enlarged charts at the boundaries and allow the constants to depend on the fixed thresholds if the bounded bands are included.
	
	Thus, on the corresponding $\sigma$-cone regions, the geometric structures approximate the model Calabi--Yau structures there at the rate $r_A^{-1}$.
	
	\medskip\noindent\textbf{The flat $\eta$-region.} It remains to introduce the flat regions, on which $\gpre$ is approximated by flat model metrics. Recall that the apertures $\theta_\tau$ and $\theta_\sigma$ are small constants fixed in Sections \ref{sec:tau-resolution-general}--\ref{sec:sigma-resolution-general}. We now fix, once and for all, the adjustable parameter $\flatdelta\in(0,1)$ subject to
	\[
	\flatdelta\ge2\theta_\tau,
	\qquad
	\sqrt3\,\scaling\,\flatdelta\ge2\theta_\sigma,
	\]
	and define the $S_3$-invariant region
	\begin{equation}\label{eq:flat-eta-regions}
		\flattailregion_{\eta}
		:=\bigl\{
		|\eta|>\tauKsharp,\
		|\mu|_A>\flattauthreshold,\
		|\eta|>\flatdelta|\mu|_A
		\bigr\}.
	\end{equation}
	The first condition places the region in the tail where $|\eta|$ is large, and the second keeps it at a uniform distance from the axis $\fixtau$. The last condition keeps it disjoint from the $\sigma$-cones and their $\tau_B$-transports. On such a cone one has $\sqrt3\,\scaling|\eta|\le\conedist<2\theta_\sigma|\mu|_A$ in the transported coordinates, which is incompatible with $|\eta|>\flatdelta|\mu|_A$ by the second constraint on $\flatdelta$. In particular no $\sigma$-stage surgery or gluing meets the region.
	
	On $\flattailregion_\eta$ the model is the model Calabi--Yau metric $\omega_{\taumodxiabiao}$ of \eqref{eq:model-GH-metric}, with complex structure $J_{\taumodxiabiao}$ and holomorphic volume form $\Omega_{\taumodxiabiao}$. The product identification \eqref{eq:model-bundle-trivial} exhibits the whole restriction $\taumodspace=\mathcal N|_{\{|\eta|\ge\tauKsharp\}}$ as $\taumodfibrespace\times\{|\eta|\ge\tauKsharp\}$, so the model data, defined on all of $\taumodspace$, restrict to $\flattailregion_\eta$. The exact Calabi--Yau identity \eqref{eq:model-exact-CY} holds, and the covariance \eqref{eq:model-connection-covariance} makes the model data $S_3$-invariant, so they descend to $\mathcal Y$. The model connection $\vartheta_{\taumodxiabiao}$ of \eqref{eq:model-connection-explicit} is flat, so the model metric is locally a product. We take a parallel frame on any simply connected angular sector. The flat connection may have holonomy around the $\eta$-annulus. On a sector the model extends to the product of $(\mathbb R^4,g_A)$ with the flat fibre torus, complete and Ricci-flat with volume growth $r^4$, the two planes each contributing $r^2$. Take $\flattauthreshold>2\tauidradius$ large enough to exclude the insertion and the change of moments in Definition~\ref{def:tau-comparison}.
	
	The scale function is $\ell_\tau=1+|\mu|_A$, and the weighted norm is defined by the convention of Definition \ref{def:tau-weight-convention} with the same weight $\ell_\tau$ but with the flat model metric $g_{\taumodxiabiao}$ as the background metric in place of $g_{\tauCYxiabiao}$. Membership in the resulting space $C^{k,\alpha}_{\tauflatregion}$ means boundedness with one power of $\ell_\tau^{-1}$ gained per derivative, the covariant derivatives, the geodesic balls and the parallel transport entering the H\"older seminorm being taken with respect to $g_{\taumodxiabiao}$, and an estimate $\|T\|_{C^{k,\alpha}_{\tauflatregion}}\le C f_{wt}$ against a positive weight function $f_{wt}$ has the weighted meaning recorded there. Since the insertion tube is excluded from the region and $dd^c\bigl(\taugauge^{*}\varphi_{MA}\bigr)=O(|\mu|_A^{-2})$ there by the tail estimate \eqref{eq:w-tail}, the metrics $g_{\taumodxiabiao}$ and $g_{\tauCYxiabiao}$ are uniformly equivalent on $\flattailregion_\eta$ with the weighted derivative bounds, and $C^{k,\alpha}_{\tauflatregion}$ is equivalent to the restriction of the cone norm $C^{k,\alpha}_{\tau}$.
	
	\begin{proposition}\label{prop:sigma-flat-eta-approximation}
		After enlarging $\flattauthreshold$, for every $k\ge0$ and $0<\alpha<1$,
		\begin{equation}\label{eq:eta-flat-approximation}
			\bigl\|\omegapre-\omega_{\taumodxiabiao}\bigr\|_{C^{k,\alpha}_{\tauflatregion}(\flattailregion_{\eta})}
			\le C\,|\mu|_A^{-1},
			\qquad
			\bigl\|\gpre-g_{\taumodxiabiao}\bigr\|_{C^{k,\alpha}_{\tauflatregion}(\flattailregion_{\eta})}
			\le C\,|\mu|_A^{-1},
		\end{equation}
		and
		\begin{equation}\label{eq:eta-flat-approximation-complexstructure}
			\bigl\|J-J_{\taumodxiabiao}\bigr\|_{C^{k,\alpha}_{\tauflatregion}(\flattailregion_{\eta})}\le C\,|\mu|_A^{-1}, \qquad
			\bigl\|\Omega-\Omega_{\taumodxiabiao}\bigr\|_{C^{k,\alpha}_{\tauflatregion}(\flattailregion_{\eta})}\le C\,|\mu|_A^{-1}.
		\end{equation}
		The estimates are $S_3$-invariant, hence descend to $\mathcal Y$.
	\end{proposition}
	
	\begin{proof}
		We check the estimate in the two parts of $\flattailregion_\eta$. In the part meeting $\tauconeregion$ we may first compare with the resolved model by \eqref{eq:tau-cone-approximation} and \eqref{eq:tau-cone-approximation-complexstructure}. Here the exceptional curves and the entire insertion lie inside the deleted tube, and the difference between the corrected and the flat model is $O(|\mu|_A^{-2})$ by \eqref{eq:ddc-log-properties} and \eqref{eq:w-tail}. On the angular cutoff band the same estimate for the correction uses the recentering of the logarithm in \eqref{eq:log-recentering}. This gives the desired bounds since $|\mu|_A\le Cr_A$.
		
		In the remaining part $|\eta|\asymp|\mu|_A$. In particular the whole segment in the moment variables of Lemma~\ref{lem:tail-radial-connection} stays at distance at least $c r_A$ from the ray sources, by its $\eta$-coordinate alone. Thus $V-A$ and $W-3\scaling^2$ are $O(r_A^{-1})$ and the connection error in \eqref{eq:radial-A-def} has size $O(r_A\cdot r_A^{-2})$, with one further inverse power per derivative. The coframes together with $d\eta$ determine the complex structures, so the terms proportional to $d\eta$ in the corrected coframes drop out of this comparison and of the wedge for the holomorphic volume form. The form estimate follows directly from the GH formula, and pairing with the complex structures gives the metric estimate. The estimates for one further derivative imply the normalized H\"older estimates on the local lifts. There is no other correction on this part of the region.
	\end{proof}
	
	In other words, on $\flattailregion_{\eta}$ the geometric structures approximate the model Calabi--Yau structures there at the rate $|\mu|_A^{-1}$.
	
	\medskip\noindent\textbf{The flat NE regions.} The northeast flat tail region is
	\begin{equation}\label{eq:flat-tail-regions}
		\flattailregion_{NE}
		:=\bigl\{
		\mu^{+}>K_\sigma,\
		\conedist>\flatsigmathreshold,\
		\mu^{+}>\sqrt{3}\,|\mu^{-}|,\
		|\mu|_A>\flatdelta|\eta|
		\bigr\}.
	\end{equation}
	After enlarging $\flatsigmathreshold$, the removed cylinder around $\fixsigma$ contains the Eguchi--Hanson insertion region. Enlarging $K_\sigma$ then ensures that the region contains no vertex surgery region. The condition $|\mu|_A>\flatdelta|\eta|$ with $\flatdelta\ge2\theta_\tau$ excludes the conical support $\{|\mu|_A\le2\theta_\tau|\eta|\}$ of the $\tau$-stage correction. The sector condition $\mu^{+}>\sqrt{3}\,|\mu^{-}|$ says that the $\mu$-projection makes an angle less than $\pi/4$ with the northeast ray of $\fixsigma$. This property will be used later in the discussion of the open cover of the base. The base of the region is invariant under the base involution $\sigma_B$, and its $\tau_B$-transports $\flattailregion_{NE}^{(j)}$, $j=0,1,2$, are the analogous regions around the other two reflection lines.
	
	On $\flattailregion_{NE}$ the model is the northeast model metric $\omega_{NE}$ of \eqref{eq:NE-omega}, with complex structure $J_{NE}$ and holomorphic volume form $\Omega_{NE}$. Its coefficients are constant and its connection $\vartheta_{NE}$ of \eqref{eq:NE-model-connection} is flat, so $\omega_{NE}$ is flat and satisfies the exact Calabi--Yau identity \eqref{eq:NE-CY}. It extends to the flat product of $(\mathbb R^4,g_A)$ with the flat fibre torus, complete and Ricci-flat with volume growth $r^4$.
	
	The scale function is $\ell_{NE}=1+\conedist$, and the weighted norm is defined by the convention of Definition \ref{def:cone-weight-convention} with the same weight $\ell_{NE}$ but with the flat model metric $g_{NE}$ as the background metric in place of $g_{NE,CY}$. Membership in the resulting space $C^{k,\alpha}_{\NEflatregion}$ means boundedness with one power of $\ell_{NE}^{-1}$ gained per derivative, and an estimate $\|T\|_{C^{k,\alpha}_{\NEflatregion}}\le C f_{wt}$ has the corresponding weighted meaning. Off the Eguchi--Hanson insertion, which lies inside the removed cylinder, one has $\omega_{NE,CY}=\omega_{NE}+dd^c_{NE}v_{NE}$ with $dd^c_{NE}v_{NE}=O(\conedist^{-2-\delta_0})$ by \eqref{eq:NE-quotient-MA-decay}, so the metrics $g_{NE}$ and $g_{NE,CY}$ are uniformly equivalent on the region with the weighted derivative bounds, and $C^{k,\alpha}_{\NEflatregion}$ is equivalent to the restriction of the cone norm $C^{k,\alpha}_{NE}$. The $\tau$-rotation produces the weights $\ell_{NE}^{(j)}:=\ell_{NE}\circ\tau_B^{-j}$, the models $(\tau^{j})_{*}\omega_{NE}$ and the norms on $\flattailregion_{NE}^{(j)}$, denoted uniformly by $C^{k,\alpha}_{\NEflatregion}$.
	
	\begin{proposition}\label{prop:sigma-flat-tail-approximation}
		After enlarging $K_\sigma$ and $\flatsigmathreshold$ and shrinking the Eguchi--Hanson parameter, for every $k\ge0$ and $0<\alpha<1$,
		\begin{equation}\label{eq:NE-flat-approximation}
			\bigl\|\omegapre-\omega_{NE}\bigr\|_{C^{k,\alpha}_{\NEflatregion}(\flattailregion_{NE})}
			\le C\,\conedist^{-1},
			\qquad
			\bigl\|\gpre-g_{NE}\bigr\|_{C^{k,\alpha}_{\NEflatregion}(\flattailregion_{NE})}
			\le C\,\conedist^{-1},
		\end{equation}
		and
		\begin{equation}\label{eq:NE-flat-approximation-complexstructure}
			\bigl\|J-J_{NE}\bigr\|_{C^{k,\alpha}_{\NEflatregion}(\flattailregion_{NE})}\le C\,\conedist^{-1}, \qquad
			\bigl\|\Omega-\Omega_{NE}\bigr\|_{C^{k,\alpha}_{\NEflatregion}(\flattailregion_{NE})}\le C\,\conedist^{-1}.
		\end{equation}
		The same estimates hold on the $\tau_B$-transports $\flattailregion_{NE}^{(j)}$, and all of them descend to $\mathcal Y$.
	\end{proposition}
	\begin{proof}
		On $\flattailregion_{NE}$ the Eguchi--Hanson insertion is absent, being confined to the removed cylinder $\{\conedist\le\flatsigmathreshold\}$. The $\tau$-stage correction is absent since $|\mu|_A>\flatdelta|\eta|$ with $\flatdelta\ge2\theta_\tau$. The ALE-$A_2$ insertion tube along $\fixtau$ is excluded by $|\mu|_A>K_\sigma$ after enlarging $K_\sigma$. Hence, with the reduction recorded above,
		\[
		\omegapre=\GHw+dd^c(\chi_\mu\chi_Lv_{NE})
		\quad\text{on }\flattailregion_{NE},
		\]
		where $v_{NE}$ denotes the pullback by $\NEcomparison$ of the fibrewise Monge--Amp\`ere correction entering \eqref{eq:NE-final-metric}. Since $\conedist\le r_A$, every estimate with one power of $r_A^{-1}$ gained per derivative also holds in $C^{k,\alpha}_{\NEflatregion}$, the decay rate in the latter norm being read off from the value bound.
		
		Every discriminant feature is at $g_A$-distance comparable to $r_A$ from the region. Indeed the noncompact rays of every copy point in the three southwest direction classes of \eqref{eq:noncompact_rays_explicit}, while the sector condition confines the region to a metric cone of half-angle $\pi/4$ about the northeast ray of $\fixsigma$, and the nodes and bounded edges lie at bounded distance from the origin. The coefficient asymptotics behind \eqref{eq:NE-limit-VW} therefore apply on the whole of $\flattailregion_{NE}$ and give
		\[
		V-A=O(r_A^{-1}),
		\qquad
		W-3\scaling^{2}=O(r_A^{-1}),
		\qquad
		\curvatureF=O(r_A^{-2}),
		\]
		with one further power of $r_A^{-1}$ gained per derivative in the base variables. Moreover, the base of the region retracts onto the transverse sphere $\{\conedist=2\flatsigmathreshold\}$, which is simply connected and bounds a ball free of the discriminant locus, so the restricted bundle is trivial and every closed basic $1$-form on the region is exact. To extend the connection comparison to this sector we first fill in the removed cylinder, enlarging the sector slightly without reaching any southwest direction. The moment segments to $\mu_L$ in \eqref{eq:radial-sigma-A-def} lie in the filled sector. Along each segment $r_A$ is comparable to its initial value, since $\mu^+$ is fixed. Along the half-line of \eqref{eq:radial-sigma-a-def} it grows at least linearly. Thus the same construction gives a flat reference connection on the filled region, agreeing on the cone with the previous one. In a parallel frame on the filled region it follows that
		\[
		\bigl\|\vartheta_i-\vartheta_{NE,i}\bigr\|_{C^{k,\alpha}_{\NEflatregion}(\flattailregion_{NE})}
		\le C\,r_A^{-1},
		\qquad i=1,2,
		\]
		and the smooth dependence of the Gibbons--Hawking form on the data $(V,\vartheta)$ gives
		\[
		\bigl\|\GHw-\omega_{NE}\bigr\|_{C^{k,\alpha}_{\NEflatregion}(\flattailregion_{NE})}
		\le C\,r_A^{-1}\le C\,\conedist^{-1}.
		\]
		For the correction term, $|\nabla^lv_{NE}|\le C_{l,\delta_0}(1+\conedist)^{-\delta_0-l}$ by \eqref{eq:NE-quotient-MA-decay}, and the cutoff derivatives are supported on the cone wall $\{\conedist\asymp2\theta_\sigma|\mu|_A\}$, where $\conedist$ and $r_A$ are comparable, and on the relatively compact radial band $\{|\mu|_A\asymp K_\sigma\}$. Hence
		\[
		\bigl\|dd^c(\chi_\mu\chi_Lv_{NE})\bigr\|_{C^{k,\alpha}_{\NEflatregion}(\flattailregion_{NE})}
		\le C\,\conedist^{-2-\delta_0},
		\]
		which is $\le C\conedist^{-1}$ on the region. This proves the form estimate of \eqref{eq:NE-flat-approximation}. The complex-structure and volume-form estimates of \eqref{eq:NE-flat-approximation-complexstructure} follow from the same comparison applied to the coframes. The difference $\zeta_j-\zeta_{NE,j}=(V_{jk}-a_{jk})\,d\mu_k+\sqrt{-1}\,(\vartheta-\vartheta_{NE})$ is $O(\conedist^{-1})$ in $C^{k,\alpha}_{\NEflatregion}$ by the estimates above, the corrections $\beta_j\,d\eta$ drop out of the comparison of the $(1,0)$-bundles as in the proof of Proposition \ref{prop:sigma-flat-eta-approximation}, and $\Omega$, $\Omega_{NE}$ are the corresponding constant multiples of the wedge products with $d\eta$. The metric estimate then follows from the form and complex-structure estimates, the metrics being formed from the pairs $(\omega,J)$. The estimates are invariant under $\sigma$ and transported by $\tau$, so they descend to $\mathcal Y$ and transport to the other two tails.
	\end{proof}
	In other words, on $\flattailregion_{NE}$ and its $\tau_B$-transports the geometric structures approximate the model Calabi--Yau structures there at the rate $\conedist^{-1}$.
	
	\medskip\noindent\textbf{The flat SW regions.} The southwest flat tail regions are the two subregions
	\begin{equation}\label{eq:flat-tail-regions-SW}
		\flattailregion_{SW}^{\pm}
		:=\bigl\{
		\mu^+<-K_\sigma,\
		\conedist>\flatsigmathreshold,\
		\mu^+<-\sqrt3\,|\mu^-|,\
		|\mu|_A>\flatdelta|\eta|,\
		\pm\mu^->-|\eta|
		\bigr\},
	\end{equation}
	with the same thresholds and the same sector condition as in \eqref{eq:flat-tail-regions}, the sector now surrounding the southwest ray of $\fixsigma$. The last condition removes from the transverse $3$-space with coordinates $(\mu^-,\eta)$ the wedge $\{\mp\mu^-\ge0,\ |\eta|\le|\mu^-|\}$, a solid cone around the $\mp\mu^-$-semi-axis whose tip lies on $\fixsigma$, hence inside the removed cylinder. The two removed wedges meet only at $\fixsigma$, so the two subregions cover the southwest flat tail
	\[
	\flattailregion_{SW}:=\flattailregion_{SW}^{+}\cup\flattailregion_{SW}^{-}
	=\bigl\{\mu^+<-K_\sigma,\ \conedist>\flatsigmathreshold,\ \mu^+<-\sqrt3\,|\mu^-|,\ |\mu|_A>\flatdelta|\eta|\bigr\},
	\]
	and they are exchanged by the base involution $\sigma_B$. Their $\tau_B$-transports $\flattailregion_{SW}^{(j),\pm}$, $j=0,1,2$, are the analogous regions around the other two reflection lines. The overlap
	\begin{equation}\label{eq:SW-flat-split}
		\flattailregion_{SW}^{+}\cap\flattailregion_{SW}^{-}
		=\flattailregion_{SW}\cap\bigl\{|\mu^-|<|\eta|\bigr\}
	\end{equation}
	retracts onto the circle $\{\mu^-=0,\ |\eta|=\mathrm{const}\}$ linking the removed cylinder, so its $H^2$ vanishes and its $H^1$ over $\mathbb R$ is generated by the class of $d\arg\eta$.
	
	Each subregion is contractible. Indeed, over any fixed transverse point satisfying the cutoff and wedge conditions the allowed $\mu^+$ form an open half-line, whose finite endpoint is a continuous function of the transverse point. We may first retract to a section of these half-lines, then radially to a transverse sphere with a closed cap removed. On the intersection of the subregions the same argument gives a sphere with the two caps removed, which accounts for the circle above. In particular, the restriction of $\mathcal N$ to either subregion is trivial as a principal $\mathbb T^{2}$-bundle. The union $\flattailregion_{SW}$ carries the nontrivial topology of the southwest end whenever the root set $\mathS$ in \eqref{eq:root_set} is nonempty. Its base deformation retracts onto the transverse sphere of the removed cylinder, and the first Chern class of the restricted bundle evaluates on this meridian sphere to $\mathK\,\mathfrak d_{\mathrm d}$, the sum of the monodromies of the enclosed southwest diagonal rays, cf.~\eqref{eq:SW-monodromy}. This obstruction forces the model Gibbons--Hawking coefficients on the southwest cone to retain the multi-Taub--NUT potential in \eqref{eq:SW-limit-VW}, as required by the topological compatibility of Theorem~\ref{thm:gh-ansatz}. On each subregion the wedge removes this obstruction, so the flat constant-coefficient construction of the northeast region applies there, and the nontriviality reappears as the transition function between the two trivializations, to which we now turn.
	
	We fix trivializations of the restricted bundle over the two subregions, as follows. In the presentation of \S\ref{subsec:global_T2_S3}, near the plane of each $\eta_*\in\mathS$ a point of the union of the subregions has $|\mu^-|$ large, after increasing $\flatsigmathreshold$. Hence only the outermost chambers of that copy in the sector occur, one for each sign, in addition to the chart $\topoU_C$. The chambers between adjacent diagonal lines have bounded $|\mu^-|$ and therefore lie inside the removed cylinder, while the nodes, bounded edges, and nonparallel rays of the copy do not meet this southwest sector. Along a path crossing the diagonal lines of the copy, the transition function between the two outermost charts is the product $u_{\eta_*}^{k_{\eta_*}\mathfrak d_{\mathrm d}}$ of the factors in \eqref{eq:local_transition_global}, one factor per diagonal line. The transition functions to $\topoU_C$ are the corresponding partial products, and since the diagonal lines are parallel, all of these are independent of the connecting path. Because the base of $\flattailregion_{SW}^{+}$ is contractible, this cocycle unwinds, and the chartwise fibre coordinates assemble into global fibre angles $\SWangle^{+}=(\SWangle^{+}_1,\SWangle^{+}_2)$, well-defined modulo $2\pi\mathbb Z^2$. Over $\flattailregion_{SW}^{-}$ the restricted bundle is trivial as well, and we fix fibre angles $\SWangle^{-}$ there arbitrarily, for instance by unwinding the same presentation independently. The two choices being independent, the two trivializations differ on the overlap \eqref{eq:SW-flat-split} by a $\mathbb T^{2}$-valued basic transition map
	\begin{equation}\label{eq:SW-flat-pm-transition}
		\SWtrans:=\SWangle^{+}-\SWangle^{-}
		\pmod{2\pi\mathbb Z^{2}}.
	\end{equation}
	
	The involution $\sigma$ of $\mathcal N$ is a bundle isomorphism covering $\sigma_B$. Its fibre action is affine in the fibre angles, with linear part the fixed Lie algebra involution $\mathcal A_\sigma$ relative to the basis $(\mathbf e_1,\mathbf e_2)$, cf.~\S\ref{subsec:global_T2_S3}. Consequently, $\mathcal A_\sigma^{-1}\sigma^{*}\SWangle^{+}$ is again a trivialization over the base of $\flattailregion_{SW}^{-}$, and hence differs from $\SWangle^{-}$ by a $\mathbb T^{2}$-valued basic function $\SWshift$:
	\begin{equation}\label{eq:SW-flat-pm-theta}
		\sigma^{*}\SWangle^{+}=\mathcal A_\sigma\,\SWangle^{-}+\SWshift,
		\qquad
		\sigma^{*}\SWangle^{-}=\mathcal A_\sigma\,\SWangle^{+}-\mathcal A_\sigma\,\sigma_B^{*}\SWshift,
	\end{equation}
	the second relation being the image of the first under $\sigma^{*}$, since $\sigma^{2}=\mathrm{id}$. Applying $\sigma^{*}$ to \eqref{eq:SW-flat-pm-transition} gives the compatibility
	\[
	\sigma_B^{*}\SWtrans+\mathcal A_\sigma\,\SWtrans
	=\SWshift+\mathcal A_\sigma\,\sigma_B^{*}\SWshift .
	\]
	
	Write the ambient connection in the two trivializations. On $\flattailregion_{SW}^{\pm}$,
	\[
	\vartheta_j=d\SWangle^{\pm}_j+\SWconnform^{\pm}_j,
	\qquad j=1,2,
	\]
	where $\SWconnform^{\pm}$ are basic $\mathbb R^2$-valued $1$-forms whose exterior differential is the curvature form, $d\SWconnform^{\pm}=\curvatureF$. The covariance law $h^{*}\vartheta=\mathcal A_h\vartheta$ of \eqref{eq:connection_average}, read through \eqref{eq:SW-flat-pm-theta}, becomes
	\begin{equation}\label{eq:SW-flat-pm-alpha-covariance}
		\sigma^{*}\SWconnform^{+}=\mathcal A_\sigma\,\SWconnform^{-}-d\SWshift:
	\end{equation}
	the $\sigma$-covariance of $\vartheta$ is entirely recorded by the defect $\SWshift$. Away from the lines of $\mathfrak D_d$ lying inside the removed cylinder, the curvature satisfies $\curvatureF=O(\rho_{SW}^{-2})$ on the subregions, with one further power of $\ell_{SW}^{-1}$ gained per derivative, by the coefficient asymptotics behind \eqref{eq:SW-limit-VW}. In this region $r_A$ is comparable to $|\mu^+|$ by the sector condition, and axial derivatives gain in fact one power of $r_A^{-1}\le C\ell_{SW}^{-1}$.
	
	The transition map detects the nontrivial topology of the restricted bundle. Its differential is the closed basic $1$-form
	\begin{equation}\label{eq:SW-flat-pm-gaugeterm}
		d\SWtrans=\SWconnform^{-}-\SWconnform^{+}
		=-\mathK\,\mathfrak d_{\mathrm d}\,d\arg\eta+du,
	\end{equation}
	with $u$ a single-valued $\mathbb R^2$-valued function on the overlap. Indeed, the first cohomology of the overlap is generated by the class of $d\arg\eta$, and the period of $d\SWtrans$ along the linking circle $\{|\eta|=r,\ \mu^{-}=0\}$ for $\mu^+$ sufficiently negative, a homotopy invariant of the transition map, is computed using caps lying in the two subregions. The two caps together form a sphere homologous to the meridian sphere of the removed cylinder, so Stokes' theorem and the flux-period computation of Lemma~\ref{lem:global_GH_coefficients} give
	\[
	\frac1{2\pi}\oint d\SWtrans=-\frac1{2\pi}\int\curvatureF=-\mathK\,\mathfrak d_{\mathrm d},
	\]
	where we orient the circle by increasing $\arg\eta$. Indeed the direction $(-1,-1)$ induces the orientation $d\mu^-\wedge d\operatorname{Re}\eta\wedge d\operatorname{Im}\eta$ on the transverse space, so the positive cap has this boundary orientation and Stokes gives the integral of $\SWconnform^+-\SWconnform^-$. This accounts for the minus sign in the transition convention above, each enclosed diagonal line contributing $\mathfrak d_{\mathrm d}$ by \eqref{eq:SW-monodromy}. On the overlap, $|\eta|>|\mu^-|$ and $|\eta|$ is bounded below, while $\rho_{SW}\le C\bigl(1+|\mu^-|+|\eta|\bigr)\le C'|\eta|$. Hence $|d\arg\eta|\le C\rho_{SW}^{-1}$ there, with one further power of $\rho_{SW}^{-1}$ gained per derivative.
	
	The flat model connections are chosen in the same trivializations, keeping $\vartheta$ fixed as the approximated quantity. They take the form
	\begin{equation}\label{eq:SW-flat-pm-connection}
		\vartheta_{SW,\pm,j}:=d\SWangle^{\pm}_j+\check{\SWconnform}^{\pm}_j,
		\qquad j=1,2,
	\end{equation}
	with $\check{\SWconnform}^{\pm}$ closed basic $1$-forms. Flatness is then automatic, and the pair is exchanged by the involution,
	\begin{equation}\label{eq:SW-flat-pm-covariance}
		\sigma^{*}\vartheta_{SW,+}=\mathcal A_\sigma\,\vartheta_{SW,-},
	\end{equation}
	precisely when $\check{\SWconnform}^{\pm}$ obeys the law of \eqref{eq:SW-flat-pm-alpha-covariance}. Whatever the choice of $\check{\SWconnform}^{\pm}$, the difference $\vartheta-\vartheta_{SW,\pm}=\SWconnform^{\pm}-\check{\SWconnform}^{\pm}$ is a primitive of the curvature on the subregion, and the freedom in the closed forms $\check{\SWconnform}^{\pm}$ is exactly the freedom in the choice of the primitive. We use it to cancel the nondecaying part. Consider the translations $F_s^\pm$ along the constant vectors $L^\pm=-2\partial_{\mu^+}\pm\partial_{\mu^-}$ for $s\ge0$. The sector condition is preserved since $2>\sqrt3$. Also $|\mu|_A$ increases along the ray and the wedge condition is preserved. The transverse radius may initially decrease. Nevertheless
	\[
	\conedist(F_s^\pm b)\ge c\bigl(\conedist(b)+s\bigr)
	\]
	with $c>0$ independent of $b$. Indeed, after rescaling by $\conedist(b)$ the possible directions of the initial point stay a fixed angle away from the direction opposite to the translation. We first take the cylinder sufficiently large that the rays lie throughout in the regular sector with a slightly smaller cylinder removed. The curvature estimates above hold there as well. Set
	\[
	\beta^\pm=-\int_0^\infty(F_s^\pm)^*(\iota_{L^\pm}\curvatureF)\,ds.
	\]
	The integrand and its $j$-th derivatives are bounded by $C_j(\rho_{SW}+s)^{-2-j}$. In particular the integral converges with the required bounds, and Cartan's formula gives $d\beta^\pm=\curvatureF$, since $(F_s^\pm)^*\curvatureF$ tends to zero. The translations are exchanged by the reflection, so $\beta^-=\mathcal A_\sigma\,\sigma_B^*\beta^+$. For this choice of $\check{\SWconnform}^{\pm}:=\SWconnform^{\pm}-\beta^{\pm}$, the law of \eqref{eq:SW-flat-pm-alpha-covariance} follows from the corresponding law for $\SWconnform^{\pm}$ together with the plain covariance of $\beta^{\pm}$, and by construction
	\begin{equation}\label{eq:SW-flat-pm-connection-est}
		\bigl\|\vartheta-\vartheta_{SW,\pm}\bigr\|_{C^{k,\alpha}_{SW}(\flattailregion_{SW}^{\pm})}
		=\bigl\|\beta^{\pm}\bigr\|_{C^{k,\alpha}_{SW}(\flattailregion_{SW}^{\pm})}
		\le C\,\rho_{SW}^{-1}.
	\end{equation}
	The pair transports under $\tau$ to the corresponding pairs on $\flattailregion_{SW}^{(j),\pm}$.
	
	The $(1,0)$-forms
	\[
	d\eta,\qquad \zeta_{SW,\pm,j}:=a_{jk}\,d\mu_k+\sqrt{-1}\,\vartheta_{SW,\pm,j},
	\quad j=1,2,
	\]
	define the complex structure $J_{SW,\pm}$ on $\flattailregion_{SW}^{\pm}$, together with the holomorphic volume form
	\[
	\Omega_{SW,\pm}:=-\,\zeta_{SW,\pm,1}\wedge\zeta_{SW,\pm,2}\wedge d\eta
	\]
	and the K\"ahler form and metric
	\[
	\omega_{SW,\pm}:=d\mu_j\wedge\vartheta_{SW,\pm,j}
	+\frac{\sqrt{-1}}2\,3\scaling^{2}\,d\eta\wedge d\bar\eta,
	\]
	for which the exact Calabi--Yau identity $\omega_{SW,\pm}^{3}=\frac{3\sqrt{-1}}4\,\Omega_{SW,\pm}\wedge\bar\Omega_{SW,\pm}$ holds by Theorem~\ref{thm:gh-ansatz}, since $\det A=3\scaling^2$ and $\check{\SWconnform}^{\pm}$ is closed and pulled back from the base. Since the subregion bases are contractible, $\check{\SWconnform}^{\pm}=dh^{\pm}$ for a single-valued base function $h^{\pm}$, and the fibre translation $\SWangle^{\pm}\mapsto\SWangle^{\pm}+h^{\pm}$ trivializes the connection. The model metric is thus the flat product of the base and the flat fibre torus, and it extends to the flat product over $\mathbb R^{4}_{\mu,\eta}\times\mathbb T^{2}$, which is complete and Ricci-flat with two-sided volume growth of order $r^{4}$.
	
	The convention of Definition~\ref{def:SWcone-weight-convention} with weight $\ell_{SW}$ and background metric $g_{SW,\pm}$ defines the weighted norm $C^{k,\alpha}_{SW,\pm}$ on $\flattailregion_{SW}^{\pm}$. On the overlap with the southwest cone, the cone norm is defined with the background metric $g_{SW,CY}$, and $g_{SW}$ differs from $g_{SW,\pm}$ by $O(\rho_{SW}^{-1})$, with the weighted gains. The nonconstant part of the multi-Taub--NUT potential is $O(\rho_{SW}^{-1})$ there, and the connections are related by \eqref{eq:SW-model-connection-estimate} and \eqref{eq:SW-flat-pm-connection-est}. After enlarging the thresholds, the norm $C^{k,\alpha}_{SW,\pm}$ is therefore equivalent, on the overlap, to the restriction of the cone norm $C^{k,\alpha}_{SW}$ for both choices of sign.
	
	\begin{proposition}\label{prop:SW-flat-pm-approximation}
		After enlarging $K_\sigma$ and $\flatsigmathreshold$ and shrinking the Eguchi--Hanson parameter, for every $k\ge0$ and $0<\alpha<1$,
		\begin{equation}\label{eq:SW-flat-pm-approximation}
			\begin{aligned}
				&\bigl\|\gpre-g_{SW,\pm}\bigr\|_{C^{k,\alpha}_{SW,\pm}(\flattailregion_{SW}^{\pm})}\le C\,\rho_{SW}^{-1},&\qquad
				&\bigl\|\omegapre-\omega_{SW,\pm}\bigr\|_{C^{k,\alpha}_{SW,\pm}(\flattailregion_{SW}^{\pm})}\le C\,\rho_{SW}^{-1},\\
				&\bigl\|J-J_{SW,\pm}\bigr\|_{C^{k,\alpha}_{SW,\pm}(\flattailregion_{SW}^{\pm})}\le C\,\rho_{SW}^{-1},&\qquad
				&\bigl\|\Omega-\Omega_{SW,\pm}\bigr\|_{C^{k,\alpha}_{SW,\pm}(\flattailregion_{SW}^{\pm})}\le C\,\rho_{SW}^{-1},
			\end{aligned}
		\end{equation}
		The same estimates hold on the $\tau_B$-transports $\flattailregion_{SW}^{(j),\pm}$, and all of them descend to $\mathcal Y$.
	\end{proposition}
	
	\begin{proof}
		First note that the condition $|\mu|_A>\flatdelta|\eta|$ excludes the conical support of the $\tau$-stage correction, so on the subregions
		\[
		\omegapre=\GHw+dd^c(\chi_\mu\chi_Lv_{SW}),
		\]
		where we suppress $\SWcomparison^*$ on $v_{SW}$, the southwest correction being absent when $k_0$ is odd. For the coefficients, every edge, ray and node of every copy other than the southwest diagonal rays lies at $g_A$-distance comparable to $r_A$ from the subregions, while the diagonal rays themselves extend to the lines of $\mathfrak D_d$ inside the removed cylinder, whose transverse distance to the subregions is $\rho_{SW}$. The screened point potentials of \eqref{eq:SW-centre-potential} are therefore $O(\rho_{SW}^{-1})$ on the subregions, the screening factors being bounded homogeneous functions of the base variables, and the coefficient asymptotics behind \eqref{eq:SW-limit-VW} give
		\[
		V-A=O(\rho_{SW}^{-1}),
		\qquad
		W-3\scaling^{2}=O(\rho_{SW}^{-1}),
		\]
		with one power of $\ell_{SW}^{-1}$ gained per derivative, axial derivatives gaining $r_A^{-1}\le C\ell_{SW}^{-1}$. The smooth dependence of the Gibbons--Hawking form on the data $(V,\vartheta)$ then gives the estimate for $\GHw-\omega_{SW,\pm}$, and the correction $dd^c(\chi_\mu\chi_Lv_{SW})$ is $O(\rho_{SW}^{-2-\delta_0})$ by \eqref{eq:SW-quotient-MA-decay} and the cutoff estimates of the northeast case, which proves the $\omegapre$ estimate. The complex-structure and volume-form estimates follow from the same comparison applied to the coframes, as in the proof of Proposition~\ref{prop:sigma-flat-eta-approximation}, and the metric estimate follows from the form and complex-structure estimates, the metrics being formed from the pairs $(\omega,J)$. The estimates are exchanged by $\sigma$ through \eqref{eq:SW-flat-pm-covariance} and are transported under $\tau$, so they descend to $\mathcal Y$.
	\end{proof}
	On the overlap, the two flat models are compared through the transition map \eqref{eq:SW-flat-pm-transition}, and by \eqref{eq:SW-flat-pm-gaugeterm},
	\[
	\vartheta_{SW,+}-\vartheta_{SW,-}=d\SWtrans+\check{\SWconnform}^{+}-\check{\SWconnform}^{-}=\beta^{-}-\beta^{+},
	\]
	which is $O(\rho_{SW}^{-1})$, with the weighted gains, by \eqref{eq:SW-flat-pm-connection-est}. The metric estimate then follows from the smooth dependence of the Gibbons--Hawking metric on the data $(V,\vartheta)$, the coefficients of the two models being identical. Hence, in either convention,
	\begin{equation}\label{eq:SW-flat-pm-equivalence}
		\bigl\|\vartheta_{SW,+}-\vartheta_{SW,-}\bigr\|_{C^{k,\alpha}_{SW,\pm}(\flattailregion_{SW}^{+}\cap\flattailregion_{SW}^{-})}\le C\,\rho_{SW}^{-1},
		\qquad
		\bigl\|g_{SW,+}-g_{SW,-}\bigr\|_{C^{k,\alpha}_{SW,\pm}(\flattailregion_{SW}^{+}\cap\flattailregion_{SW}^{-})}\le C\,\rho_{SW}^{-1}.
	\end{equation}
	After enlarging the thresholds, the metrics $g_{SW,+}$ and $g_{SW,-}$ are therefore uniformly equivalent on the overlap, and the norms $C^{k,\alpha}_{SW,+}$ and $C^{k,\alpha}_{SW,-}$ are equivalent there.
	
	\medskip\noindent\textbf{The compact core.} The compact core is the region
	\begin{equation}\label{eq:C-eta-cover-core}
		\mathcal C_O:=\{r_A<\corethreshold\}
	\end{equation}
	in $\mathcal N$, transported to $\mathcal Y$ with its resolution content. The threshold $\corethreshold$ is fixed after all surgery parameters so that $\mathcal C_O$ contains the bounded part of every feature, including the bounded discriminant edges and nodes, the vertex surgery regions, and the bounded parts of the two gluing constructions. The gluings themselves extend beyond $\mathcal C_O$. The ALE-$A_2$ gluing of \S\ref{subsec:ALE-gluing-general} extends along the whole tail of $\Sigma$, and the Eguchi--Hanson gluing of \S\ref{subsec:Fix-sigma-geometry-general} along the whole tails of $\widehat\Pi$. Their unbounded parts are absorbed by the cone regions above, whose model metrics are built precisely from the glued metrics there.
	
	On the core the scale function is $\ell_{\mathcal C_O}\equiv1$, and the model is $\gpre$ itself, so no approximation statement is needed here. The weighted convention of the preceding regions applies verbatim. The convention of Definition~\ref{def:cone-weight-convention} with the weight $\ell_{\mathcal C_O}\equiv1$ and the background metric $\gpre$ defines the weighted norm of the core, and because the weight is identically $1$ and the background metric is the ambient one, this norm is nothing but the ordinary H\"older norm $C^{k,\alpha}$, computed on a slightly enlarged relatively compact region containing the closure of $\mathcal C_O$. The role of the core in the cover below is to absorb every bounded feature in a single relatively compact piece on which no model correction is required. Moreover, every regional weight introduced above is bounded above and below on the core, so the restriction to $\mathcal C_O$ of each regional weighted norm of this subsection is equivalent to the ordinary H\"older norm. The core and regional norms are therefore also equivalent on the overlaps.
	
	The regions so introduced are assembled as follows.
	
	\begin{proposition}[The regional cover and the model metrics]\label{prop:region-cover-Y}
		Taking $\corethreshold$ larger than all the inner radii and bounded surgery radii, the regions
		\begin{equation}\label{eq:region-list-Y}
			\mathcal C_O,
			\qquad
			\tauconeregion,
			\qquad
			\NEmodregion^{(j)},\
			\SWmodregion^{(j)},
			\qquad
			\flattailregion_{\eta},\
			\flattailregion_{NE}^{(j)},\
			\flattailregion_{SW}^{(j),\pm}
			\qquad(j=0,1,2)
		\end{equation}
		form an $S_3$-symmetric open cover of the base of $\mathcal N$, hence, after transport, of the base of $\mathcal Y$. On each noncompact region, the model metric recorded above is, on the indicated covers and sectors, the restriction of a complete Ricci-flat model space with two-sided volume growth of order $r^4$, and $\gpre$ is approximated by the model at the weighted rate established above. In particular, the model metrics and $\gpre$ are mutually uniformly equivalent on every overlap, and the regional weighted norms of any two overlapping regions are equivalent.
	\end{proposition}
	
	\begin{proof}
		We first check the covering property away from $\mathcal C_O$. Outside $\tauconeregion$, either $|\eta|\le\tauKsharp$ or $|\mu|_A\ge2\theta_\tau|\eta|$, so $|\mu|_A$ is large. If $|\eta|>\flatdelta|\mu|_A$ we are in $\flattailregion_\eta$. Otherwise $|\mu|_A>\flatdelta|\eta|$ since $\flatdelta<1$, and we argue in the $\mu$-plane with its flat metric. The six reflection rays are separated by angles $\pi/3$, while the flat sectors have half-angle $\pi/4$. Hence some sector contains the point. If it lies in the cylinder removed from this sector, then $\conedist\le\flatsigmathreshold<2\theta_\sigma|\mu|_A$ in the corresponding coordinates, so the reflection cone covers it. In a southwest sector the two signs in \eqref{eq:flat-tail-regions-SW} together miss only the reflection line before the cylinder is removed. This proves the covering assertion after enlarging $\mathcal C_O$.
		
		The symmetry, the descriptions of the models and the approximation estimates were recorded when the regions were introduced. On each region the scale is comparable to $1+\operatorname{dist}_{g_A}(\cdot,\mathfrak L)$ by the angular separation from the other distinguished directions. The multiplicity is bounded since there are only finitely many regions. Thus the differentiated comparisons with $\gpre$ give equivalent norms on overlaps, using also \eqref{eq:SW-flat-pm-equivalence} for the two southwest signs. On bounded overlaps this follows by compactness.
	\end{proof}
	
	For later use we record the comparison with the flat metric on a ball which may meet several of these regions. We shall need a single trivialization on such a ball when we take the Fourier decomposition along the fibres. Let $b$ be a point of the base with $s=1+\operatorname{dist}_{g_A}(b,\mathfrak L)$ sufficiently large. Fix $c>0$ sufficiently small, so that the distance to $\mathfrak L$ is comparable to $s$ on $B_A(b,4cs)$ and the whole ball avoids the discriminant and the supports of the changes of moments. The ray integrals and \eqref{eq:gh-curvature} give
	\[
	|\partial^m(V-A)|+|\partial^m(W-3\scaling^2)|\le C_m s^{-1-m},
	\qquad |\partial^m\curvatureF|\le C_m s^{-2-m}.
	\]
	Trivialize by radial parallel transport from $b$. The connection coefficient at $b+y$, applied to a constant base vector $v$, is the integral of $u\,\curvatureF_{b+uy}(y,v)$ from $u=0$ to $u=1$. Thus it is $O(s^{-1})$ with one power of $s^{-1}$ gained at each differentiation. This argument is independent of the topology of the bundle outside the ball. In the new frame take the flat metric with the constant GH coefficients and the product connection. The difference between $\GHg$ and this flat metric is $O(s^{-1})$ in the scaled norm. As in the proofs of the three flat comparisons, the correction terms have size $O(s^{-2})$ with the scaled gains. On a common domain the differential of an angular shift between two such frames is the difference of the connection coefficients, so the comparison of norms persists on the lifts unwrapping the two circles. This proves the uniform local estimate on these balls, which we shall use both for the fibre averages and in constructing the parametrix.
	
	Since the regional norms are equivalent on the overlaps, they define a global norm on $\mathcal Y$. The glued norm of Definition \ref{def:weighted-space-Y} below is intrinsic, and the global weight $\globalweight$ of Definition \ref{def:global-weight-Y} together with the background metric $\gpre$ gives an equivalent form of the same norm, as recorded after Definition \ref{def:global-weight-Y}.
	
	For the rest of this section we write $\modregion_i$ for the members of a conical refinement of the cover of Proposition~\ref{prop:region-cover-Y}, constructed as follows. Call a region of the base \emph{conical} if it is defined by conditions on the scale-invariant ratios $|\mu|_A/|\eta|$ and $\conedist/|\mu|_A$, together with truncations of $|\mu|_A$, $|\eta|$, $\conedist$ and $\mu^\pm$. Such a region is invariant under the radial homotheties of the base up to the truncation thresholds. The cones $\tauconeregion$, $\NEmodregion^{(j)}$ and $\SWmodregion^{(j)}$ are already of this form, and we keep them with their parameters fixed. The flat regions in \eqref{eq:region-list-Y} are not yet confined to angles separated from the corresponding axes, but adjusting the coefficients of their defining conditions produces conical subregions. More precisely, in each flat tail region the condition $\conedist>\flatsigmathreshold$ is supplemented by a ratio condition $\conedist>\theta_\sigma'|\mu|_A$ with $\theta_\sigma'\in(\theta_\sigma,2\theta_\sigma)$, and in $\flattailregion_\eta$ the condition $|\mu|_A>\flattauthreshold$ is supplemented by $|\mu|_A>\theta_\tau'|\eta|$ with $\theta_\tau'\in(\theta_\tau,2\theta_\tau)$, the remaining conditions being unchanged, so that each subregion is contained in the corresponding flat region after enlarging the thresholds. With the cones and the compact core already in place, the coefficients are chosen so that consecutive thresholds interlace. The subregions then still cover the whole base, together with the cones and the core. We fix such a refinement once and for all. Thus $\{\modregion_i\}$ is an $S_3$-symmetric open cover of the base, each $\modregion_i$ conical, contained in one of the regions of \eqref{eq:region-list-Y}, and defined by conditions on the base variables $\mu_1,\mu_2,\eta$ alone. Following the standing convention, the same letter denotes the corresponding region of $\mathcal Y$.
	
	A feature of the conical choice is that on every overlap of two noncompact members of $\{\modregion_i\}$, all the regional scale functions involved are comparable to $1+r_A$. The overlaps are placed by construction at the transition thresholds, where the defining ratios range in a fixed compact interval. In particular, on the overlap of the $\tau$-cone with its flat region we have $|\mu|_A\asymp|\eta|\asymp r_A$, while on the overlap of a reflection cone with its flat region we have $\conedist\asymp|\mu|_A\asymp r_A$. Every overlap with $\mathcal C_O$ is relatively compact. Moreover, on every such overlap the corrections are absent or of size $O(r_A^{-2})$, with the weighted gains, so the geometry there is uniformly comparable to that of $\GHg$, whose base coefficients approach those of $g_A$.
	
	Use a smooth angular partition on the unit base sphere subordinate to this refinement, equal to one for the corresponding cone near its axis. For the two southwest signs first partition their union on the angular sphere using the two open wedge conditions. Make it $S_3$-invariant as a family by averaging. On passing to $\mathcal Y$ combine the translates before using the partition. Complete it on the compact part by a smooth cutoff in the resolved charts. This gives a finite partition $\{\modcutoff_{\modregion_i}\}$, with derivatives of order $j$ bounded by $C_j r_A^{-j}$ on the unbounded transition regions. In flat regions use the supremum of the local block norms. On the cones use the norms of Definitions~\ref{def:tau-weight-convention}, \ref{def:cone-weight-convention} and \ref{def:SWcone-weight-convention}. More concretely, on the unbounded part one may take products of one-dimensional cutoffs of the defining ratios with transition bands strictly inside the overlaps, and divide by their sum. The only possibly nonsmooth base radii in this prescription occur where the corresponding cutoff is constant. Write $\ell_{\modregion_i}$ for the scale of a region and $g_{\modregion_i}$ for its model metric. On the transition bands the ratios are homogeneous of degree zero, and the partition can be chosen with
	\[
	|\nabla_A^j\modcutoff_{\modregion_i}|\le C_j\,(1+r_A)^{-j},
	\]
	because $\ell_{\modregion_i}\asymp r_A$ on $\operatorname{supp}|\nabla_A\modcutoff_{\modregion_i}|$ whenever $\modregion_i$ is noncompact. Choosing different coefficients in front of the same ratio functions produces conical subregions $\modregion_i'$ of $\modregion_i$, still covering the base, together with cutoffs adapted to them. This flexibility will be used downstream.
	
	With the cover and the partition in place, we now glue the regional weighted norms into a global weighted norm and assemble the regional scale functions into a global weight function.
	\begin{definition}[The global weighted norm]\label{def:weighted-space-Y}
		For a tensor field $T$ on $\mathcal{Y}$ and $\alpha\in(0,1)$, set
		\begin{equation}\label{eq:norm-regional-Y}
			\|T\|_{C^{k,\alpha}_{\mathrm{global}}(\mathcal{Y})}
			:=\sum_i\|\modcutoff_{\modregion_i}T\|_{C^{k,\alpha}_{\modregion_i}},
		\end{equation}
		where the summand is the weighted H\"older norm attached to the region $\modregion_i$ of \eqref{eq:region-list-Y}, taken in the convention of the open cover $\{\modregion_i\}$. More generally, if $f_{wt}$ is a positive weight function, the inequality
		\[
		\|T\|_{C^{k,\alpha}_{\mathrm{global}}}\le C\,f_{wt}
		\qquad\text{means}\qquad
		\|\modcutoff_{\modregion_i}T\|_{C^{k,\alpha}_{\modregion_i}}\le C\,f_{wt}
		\quad\text{for every }i,
		\]
		in the weight convention of the corresponding regional definition.
	\end{definition}
	By the overlap equivalence of Proposition~\ref{prop:region-cover-Y}, another choice of partition or of background metrics gives a uniformly equivalent norm.
	
	\begin{definition}[The global weight]\label{def:global-weight-Y}
		The global weight is the function
		\begin{equation}\label{eq:global-weight}
			\globalweight
			:=\exp\Bigl(\sum_i\modcutoff_{\modregion_i}\log\ell_{\modregion_i}\Bigr).
		\end{equation}
		Here the regional weights are smoothed as above, and we use $(1+r_A^2)^{1/2}$ on the refined flat members and one on the core. The resulting weight is smooth and $S_3$-invariant, hence descends to $\mathcal Y$. Moreover,
		\[
		\globalweight\asymp1+\operatorname{dist}_{g_A}(\cdot,\mathfrak L),\qquad
		|\nabla^j\globalweight|\le C_j\globalweight^{1-j}\quad(j\ge1).
		\]
	\end{definition}
	Indeed, on overlaps the differences of the logarithms are bounded and their positive order derivatives have the scaled bounds. Inside the cones the assertion follows from the product charts and metric comparisons. The same charts show that \eqref{eq:norm-regional-Y} is equivalent to using $\gpre$ throughout, working at scale $\globalweight$ with parallel transport on the local lifts. Henceforth $\nabla$ and $|\cdot|$ refer to $\gpre$ unless indicated otherwise.
	
	\subsection{Hein's package and verification of the geometric inputs}
	\label{subsec:Hein-inputs-Y}
	
	In this subsection we set out the analytic framework for the proof of Theorem~\ref{thm:CY-metric-Y}. We use the non-parabolic form of Hein's weighted estimates discussed in \S\ref{subsec:hein-analysis}, following \cite[\S3]{hein2010gravitational}. We state together the Poisson and Monge--Amp\`ere estimates used below, with the convention for the potential of \S\ref{subsec:hein-analysis}. In listing the hypotheses we specify directly the weighted inequality of Proposition~\ref{prop:hein-weighted-sobolev}\,{\rm(ii)} used in the iteration. This is convenient here since we shall prove the inequality on $\mathcal Y$ directly.
	
	\begin{theorem}[Hein's package, the non-parabolic case]\label{thm:Hein-package}
		
		Let $(M^n,\omega_0)$ be a complete noncompact K\"ahler manifold of complex dimension $n\ge2$ with the following properties.
		\begin{enumerate}[label=\rm(\roman*)]
			\item\label{item:hein-atlas} There is a $C^{3,\alpha}$ quasi-atlas in the sense of Definition~\ref{def:hein-quasi-atlas}. All unweighted H\"older norms in this statement are taken in this atlas.
			\item\label{item:hein-distance} There is a smooth function $\rho\ge1$, uniformly equivalent to $1+\operatorname{dist}(x_0,\cdot)$, satisfying
			\[
			|\nabla\rho|+\rho\,|dd^c\rho|\le C.
			\]
			\item\label{item:hein-sobolev} For some $p'>2$ we have $\operatorname{Vol}(B(x_0,r))\asymp r^{p'}$ for $r\ge1$, and for $1\le p\le n/(n-1)$ and every $u\in C^\infty_0(M)$,
			\begin{equation}\label{eq:heinsobolev}
				\Bigl(\int_M|u|^{2p}(1+\rho)^{p(p'-2)-p'}\,d\mathrm{Vol}
				\Bigr)^{1/p}
				\le C\int_M|\nabla u|^2\,d\mathrm{Vol}.
			\end{equation}
		\end{enumerate}
		Let $2<q<p'$ and $0<\epsilon<q-2$. Then the following statements hold.
		\begin{itemize}
			\item If $f\in C^{0,\alpha}$ satisfies $|f|\le C\rho^{-q}$, there is a unique decaying solution $u\in C^{2,\alpha}$ of $\Delta u=f$, and
			\[
			\|u\|_{C^{2,\alpha}}+\sup_M\rho^{q-2-\epsilon}|u|
			\le C_\epsilon\bigl(\|f\|_{C^{0,\alpha}}+\sup_M\rho^q|f|\bigr).
			\]
			\item If $f\in C^{2,\alpha}$ satisfies $|f|\le C\rho^{-q}$, there are $0<\alpha'\le\alpha$ and $u\in C^{4,\alpha'}$ solving
			\[
			(\omega_0+\sqrt{-1}\partial\bar\partial u)^n=e^f\omega_0^n,
			\qquad |u|\le C_\epsilon\rho^{2-q+\epsilon},
			\]
			with $\omega_0+\sqrt{-1}\partial\bar\partial u$ a K\"ahler form uniformly equivalent to $\omega_0$.
		\end{itemize}
		Both solutions are smooth for smooth data.
	\end{theorem}
	
	The three geometric hypotheses of Theorem~\ref{thm:Hein-package} depend only on the background metric. We verify them one by one below. The restriction $q>2$ enters in the weighted iteration which gives the value and decay estimates of the potential. In our situation the bound of Lemma~\ref{lem:fvol-weighted-Y} does not give this decay at the outset. We shall therefore improve the volume error in \S\ref{subsec:parametrix-Y} by solving the Poisson equation twice before applying the Monge--Amp\`ere branch.
	
	\begin{proposition}\label{prop:curvature-bound-Y}
		For $k\ge 3$, the curvature of $\gpre$ satisfies
		\begin{equation}\label{eq:globalcurvaturebound}
			\bigl\|\mathrm{Rm}(\gpre)\bigr\|_{C^{k,\alpha}_{\mathrm{global}}(\mathcal Y)}\le C,
		\end{equation}
		with $C$ depending only on the fixed construction parameters. Moreover $|\mathrm{Rm}|=O(r_A^{-3})$ on the flat members of the refined cover $\{\modregion_i\}$. In particular, $(\mathcal Y,\gpre)$ admits a $C^{k+1,\alpha}$ quasi-atlas.
	\end{proposition}
	
	\begin{proof}
		It suffices to estimate the curvature at the scale of each region. On each end of the refined cover the difference of the connections is $O(r_A^{-1}\ell_{\modregion_i}^{-1})$ by the metric comparison. Differentiating once more gives
		\[
		\mathrm{Rm}(\gpre)=\mathrm{Rm}(g_{\modregion_i})
		+O\bigl(r_A^{-1}\ell_{\modregion_i}^{-2}\bigr),
		\]
		with one further power of $\ell_{\modregion_i}^{-1}$ per derivative. On the cones only the transverse factor contributes to the model curvature. It is bounded on the compact part of the transverse surface and is $O(\ell_{\modregion_i}^{-3})$ with the same derivative bounds on the ALG and ALF ends. On the refined flat regions the model curvature vanishes and $\ell_{\modregion_i}\asymp r_A$, giving the asserted cubic decay. The estimates hold in the regional H\"older norms. Together with the compact core this proves \eqref{eq:globalcurvaturebound}, same bounds for the scalar curvature give the quasi-atlas by Lemma~\ref{lem:hein-quasi-atlas-existence}.
		
		We record the two scales at which we shall use these estimates. At unit scale there are coordinate balls of uniform size and uniformly positive volume, since the torus periods are fixed on the regular part and the remaining tubes have fixed compact transverse pieces in the product and resolution charts. At scale $\globalweight$ we use the lifted balls of radius $c\globalweight$, unwrapping the short circle directions as necessary. The regional comparisons give uniform ellipticity and bounds of all orders for $\globalweight(z)^{-2}\gpre$ on the rescaled ball about $z$. On a smaller ball we may also use the corresponding holomorphic quasi-coordinates.
	\end{proof}
	
	We record two consequences of the regional cover. Denote the continuous projection by $\pi_B\colon\mathcal Y\to B/S_3$, and use $d_A$ for the quotient distance. Then
	\begin{equation}\label{eq:coarse-comparison-Y}
		C^{-1}d_A(\pi_B z,\pi_B z')-C
		\le d_{\gpre}(z,z')\le C d_A(\pi_B z,\pi_B z')+C .
	\end{equation}
	Indeed outside fixed transverse tubes the projection has bounded differential and the inverse image of a sufficiently small base ball has bounded diameter, by horizontal lifting and the bounded fibre diameters. Inside a tube of any fixed radius the model is locally a product in the axial variable with a compact part of the transverse space. Enlarging the transverse radius once, any two points over a base ball of radius one can be joined with bounded length there. This follows by connecting the transverse points inside a connected compact enlargement and moving a bounded axial distance. Likewise the projection of a short path has bounded diameter, since the axial coordinates have bounded differential and the transverse projection stays bounded. The moment changes in all three comparisons are bounded. The same conclusions on the compact part follow from properness of the projection. Subdivide a straight segment between representatives realising $d_A$ into unit pieces for the upper bound, and a path upstairs into sufficiently short pieces for the lower bound. This proves \eqref{eq:coarse-comparison-Y}. In particular the metric is complete by properness. The quasi-atlas assertion above may equivalently be applied at this point.
	
	It also follows that for every $z\in\mathcal Y$
	\begin{equation}\label{eq:volume-balls-Y}
		C^{-1}s^4\le |B_{\gpre}(z,s)|\le Cs^4,\qquad s\ge1.
	\end{equation}
	For the upper bound cover the projected ball by $O(s^4)$ unit balls. The inverse images have bounded volume by \eqref{eq:coarse-comparison-Y} and the uniform curvature bound. For the lower bound pack a ball of radius $cs$ downstairs by points a fixed large distance apart and lift them. There are at least $c's^4$ such points for large $s$, since the quotient is finite. The lifts lie in $B_{\gpre}(z,s-1)$ and have disjoint unit balls with uniformly positive volume. The bounded range follows by changing the constants.
	
	The radial weight of the analysis is constructed next. A natural choice is the base function $r_A$, but it does not extend smoothly across the exceptional divisors. The construction below proceeds region by region, using on each cone region the along-line coordinate alone, in the comparison chart, which does extend.
	
	\begin{proposition}\label{prop:dist-weight-Y}
		On the model of each region $\modregion_i$ of the cover, define the function $\modrho_{\modregion_i}$ by
		\[
		\modrho_{\modregion_i}:=
		\begin{cases}
			\sqrt{1+r_A^{2}} & \text{on the flat type regions},\\[3pt]
			\sqrt{1+3\,\scaling^{2}|\eta|^{2}} & \text{on the $\tau$-cone $\tauconeregion$},\\[3pt]
			\sqrt{1+\frac{\scaling}{2}(\widetilde\mu^+)^2} & \text{on the NE and SW cones},\\[3pt]
			1 & \text{on the compact core},
		\end{cases}
		\]
		where $\widetilde\mu^+$ is the model axial moment pulled back by $\NEcomparison$ or $\SWcomparison$ and we use the transported expressions on the other cones. Put
		\[
		\greenweight:=\sum_i\modcutoff_{\modregion_i}\,\modrho_{\modregion_i}.
		\]
		Then $\greenweight$ is smooth and $S_3$-invariant on the cover, hence defines a smooth function on $\mathcal Y$, and off a compact set the following hold.
		\begin{enumerate}[label=\rm(\roman*)]
			\item\label{item:dist-weight-comp} $\greenweight\asymp1+\operatorname{dist}_{\gpre}(x_0,\cdot)$, and indeed $\greenweight\asymp1+r_A$.
			\item\label{item:dist-weight-scale} We have the uniform scale estimate
			\begin{equation}\label{eq:distweight-scale-Y}
				|\nabla\greenweight|+\greenweight\,|\nabla^{2}\greenweight|\le C,
			\end{equation}
			and, for $3\le j\le k+1$, the two-weight bound $|\nabla^{j}\greenweight|\le C_j\,\globalweight^{2-j}\greenweight^{-1}$.
		\end{enumerate}
	\end{proposition}
	
	\begin{proof}
		The model axial coordinates are smooth on the resolutions. On the $\tau$-cone the coordinate $\eta$ is preserved by $\taucomparison$, and on the reflection cones use \eqref{eq:sigma-comparison-lift} and the product completion. Angular transitions avoid the distinguished directions. The distance comparison is now \eqref{eq:coarse-comparison-Y} since the axial radius is comparable to $1+r_A$ in the corresponding cone. More explicitly, on the $\tau$-cone $|\mu|_A\le2\theta_\tau|\eta|$ and the $\eta$-coordinate is unchanged in the resolution charts. On a reflection cone $\conedist\le2\theta_\sigma|\mu|_A$ implies $|\mu^+|\asymp r_A$, and $\widetilde\mu^+-\mu^+$ is bounded. Thus each of the regional radii is comparable to $1+r_A$ on its own region. The partition is nonnegative and sums to one. This proves \ref{item:dist-weight-comp}.
		
		For \ref{item:dist-weight-scale} we first work region by region with the model metrics. On the flat regions $\modrho_{\modregion_i}$ is a base function of the flat product model. The fibre-direction derivatives vanish, the mixed components vanish with the flat connection, and $|\nabla_A^j\sqrt{1+r_A^{2}}|\le C_j(1+r_A)^{1-j}$ since $r_A^{2}$ is a quadratic form on the flat base. On the cone regions $\modrho_{\modregion_i}$ depends only on the along-line coordinate, $\eta$ or $\widetilde\mu^{+}$ respectively, which is a flat product direction of the cone model, the flat $\mathbb C_\eta$ factor of the $\tau$-model and the cylinder factor of the northeast and southwest models. Its Hessian is supported on this flat factor, bounded by $C\modrho_{\modregion_i}^{-1}$, and its gradient is bounded. The same computation with $j$ derivatives gives $|\nabla^j\modrho_{\modregion_i}|\le C_j\modrho_{\modregion_i}^{1-j}$ with respect to the model connection. On the compact core the estimate is trivial.
		
		Passing to $\gpre$ changes the connection by $\Gamma$, with $|\nabla^m\Gamma|\le C_m r_A^{-1}\ell_{\modregion_i}^{-1-m}$ by the approximation statements. Since $\modrho_{\modregion_i}\asymp r_A$ on the region, the connection error contributes $O(r_A^{-1}\ell_{\modregion_i}^{-1})$ to the Hessian and $O(r_A^{-1}\ell_{\modregion_i}^{1-j})$ to the $j$-th derivative for $j\ge 2$, while the model part contributes $O(\modrho_{\modregion_i}^{1-j})$. For $j\le 2$ both are absorbed by $C\modrho_{\modregion_i}^{1-j}$, which gives \eqref{eq:distweight-scale-Y}. For $j\ge 3$ the connection error dominates at bounded $\ell_{\modregion_i}$, and one only obtains
		\[
		\bigl|\nabla^{j}\modrho_{\modregion_i}\bigr|
		\le
		C_j\bigl(\modrho_{\modregion_i}^{1-j}+r_A^{-1}\ell_{\modregion_i}^{1-j}\bigr)
		\le
		C_j\,\globalweight^{2-j}\modrho_{\modregion_i}^{-1},
		\]
		using $\globalweight\le C\modrho_{\modregion_i}$ and $\globalweight\asymp\ell_{\modregion_i}$ on the region. On the partition bands one has $\ell_{\modregion_i}\asymp r_A$, so the connection error is $O(r_A^{-1}\modrho_{\modregion_i}^{-1-m})$ and the full bound $|\nabla^{j}\modrho_{\modregion_i}|\le C_j\modrho_{\modregion_i}^{1-j}$ persists for every $j$.
		
		It remains to verify the corresponding bounds for $\greenweight$ on the partition bands, where $\globalweight\asymp\greenweight\asymp r_A$ and $|\nabla^m\modcutoff_{\modregion_i}|\le C_m r_A^{-m}$. Writing
		\[
		\greenweight=\modrho_{\modregion_{i_0}}+\sum_j\modcutoff_j\bigl(\modrho_{\modregion_j}-\modrho_{\modregion_{i_0}}\bigr),
		\]
		we see that each difference is $O(r_A)$ in value with derivatives of order $m$ bounded by $C_m r_A^{1-m}$, so every correction term is $O(r_A^{1-m})$ in the $m$-th derivative. Since $\greenweight\asymp r_A$ on the bands, these bounds propagate to the sum, which gives \eqref{eq:distweight-scale-Y} for $j\le 2$, the two-weight bound for $j\ge 3$.
	\end{proof}
	
	\begin{definition}\label{def:two-weight-space-Y}
		For $\delta,\tau\in\mathbb R$ and a tensor field $u$ on $\mathcal Y$,
		\[
		\|u\|_{C^{k,\alpha}_{\delta,\tau}(\mathcal Y)}\le C
		\quad\text{means}\quad
		\|u\|_{C^{k,\alpha}_{\mathrm{global}}}\le C\,\globalweight^{\delta}\greenweight^{\tau},
		\]
		in the weight convention of Definition~\ref{def:weighted-space-Y}, and we write $u=O(\globalweight^\delta\greenweight^\tau)$ in $C^{k,\alpha}$ when this holds.
	\end{definition}
	
	The inequalities $|\nabla^j\globalweight|\le C_j\globalweight^{1-j}$ and $|\nabla^j\greenweight|\le C_j\greenweight\globalweight^{-j}$, and the corresponding estimates on the lifts, show that this is equivalent to the global norm of $\globalweight^{-\delta}\greenweight^{-\tau}u$. In particular the spaces are Banach spaces. Since $1\le \globalweight\le C\greenweight$ up to constants, we have
	\begin{equation}\label{eq:norm-embedding-Y}
		C^{k,\alpha}_{\delta,\tau}\hookrightarrow C^{k,\alpha}_{\delta',\tau'}
		\qquad\text{holds exactly when $\tau'\ge\tau$ and $\delta+\tau\le\delta'+\tau'$}.
	\end{equation}
	For necessity one can take scaled bump functions going to infinity first in a tube of bounded transverse radius and then in a refined flat region. We shall also use the product estimate obtained by adding the two pairs of weights, which follows from the ordinary product estimate in the scaled charts.
	
	\begin{lemma}\label{lem:fvol-weighted-Y}
		The volume error satisfies
		\begin{equation}\label{eq:globalvolumeerror}
			\|\fvolpre\|_{C^{k,\alpha}_{-1,-1}(\mathcal Y)}
			\le C
		\end{equation}
		in the two-parameter convention of Definition~\ref{def:two-weight-space-Y}.
	\end{lemma}
	
	\begin{proof}
		On the cones the required estimate is precisely the one obtained in \eqref{eq:fvol-master}, \eqref{eq:sigma-fvol-NE} and \eqref{eq:sigma-fvol-SW}, since $\globalweight$ is comparable to the corresponding transverse weight and $\greenweight\asymp r_A$ there. It remains to gain two powers of $r_A$ outside the cones and the compact core, where both weights are comparable to $r_A$ and $\omegapre=\GHw$.
		
		Write $V=A+v$. By Theorem~\ref{thm:gh-ansatz} and the linearised identity \eqref{eq:linearized_CY_general_k}, the constant and linear terms in $\det V$ give exactly $W$. Thus
		\begin{equation}\label{eq:GH-volume-quadratic}
			\fvolpre=\log\frac{W}{\det V}=\log\Bigl(1-\frac{\det v}{\det V}\Bigr).
		\end{equation}
		Here $v=O(r_A^{-1})$ with the scaled derivative bounds, so $\det v$, being quadratic, gives the required $O(r_A^{-2})$ in the same convention. The compact core contributes a bounded term.
	\end{proof}
	
	We now turn to the weighted Sobolev inequality \eqref{eq:heinsobolev}. We have already verified the fourth order volume growth of the geodesic balls of $\gpre$ in \eqref{eq:volume-balls-Y}. The Ricci lower bound required by $\mathrm{SOB}(4)$ in Definition~\ref{def:hein-SOB} does not follow from our estimates. Indeed, since
	\[
	\mathrm{Ric}(\omegapre)=-\sqrt{-1}\,\partial\bar\partial \fvolpre,
	\]
	the estimate of Lemma~\ref{lem:fvol-weighted-Y} gives $|\mathrm{Ric}|=O(\globalweight^{-3}\greenweight^{-1})$, so along the unbounded part of the feature set $\featureset$ one has $\globalweight\asymp1$ while $r_A$ is unbounded, and hence $|\mathrm{Ric}|=O(r_A^{-1})$ there, one order slower than the decay required by $\mathrm{SOB}(4)$. We must therefore prove the weighted Sobolev inequality \eqref{eq:heinsobolev} for $\gpre$ directly. The completed models used below are Ricci-flat.
	
	We follow the division into regions in \cite{li2023syz}, allowing general functions throughout. The part of the proof on which the torus average enters takes place on the covering space over the regular region. For $L>0$, put
	\[
	\distregion_L=\{b\in B:\operatorname{dist}_{g_A}(b,\featureset)>L\}.
	\]
	We use $\pi^{-1}(\distregion_L)$ for its preimage after descent. The full preimage in $\mathcal N$ is a six-sheeted cover of this region.
	
	\begin{lemma}\label{lem:good-zone-sobolev-Y}
		Let $L$ be large enough and fix it. Let $1\le p\le\frac32$. Then for every $u\in C_{0}^\infty(\mathcal Y)$,
		\begin{equation}\label{eq:good-zone-sobolev-Y}
			\Bigl(\int_{\pi^{-1}(\distregion_L)}|u|^{2p}(1+\greenweight)^{2p-4}\,d\mathrm{Vol}
			\Bigr)^{1/p}
			\le C\int_{\mathcal Y}|\nabla u|_{\gpre}^2\,d\mathrm{Vol}.
		\end{equation}
	\end{lemma}
	
	\begin{proof}
		To prove \eqref{eq:good-zone-sobolev-Y}, both sides being homogeneous in $u$ and $\int_{\mathcal Y}|\nabla u|^2=0$ forcing $u$ to be constant, we may normalize $\int_{\mathcal Y}|\nabla u|^2=1$. Take $L$ large enough that the regular block estimates hold on $\distregion_{L/4}$ and lift $u$ to the torus bundle over this larger region. In this proof we write $\pi^{-1}$ for the inverse image on the six-sheeted cover. We may compute with the invariant reference metric
		\[
		\ggref=\pi^*g_A+a^{ij}\vartheta_i\vartheta_j
		\]
		since the metrics and measures are uniformly equivalent there, and the covering has fixed degree. This choice matters in the orthogonality calculation, since the transverse corrections to $\gpre$ can depend on the angles. Define the fibre average of $u$ using the Haar measure of the $\mathbb T^2$-action (which depends only on the action and not on the connection). For $x$ in a fibre $F$ put
		\[
		\bar u(x):=\frac{1}{(2\pi)^2}\int_{\mathbb T^2}u(\theta\cdot x)\,d\theta_1\,d\theta_2,
		\qquad
		\tilde u:=u-\bar u.
		\]
		Then $\bar u$ is $\mathbb T^2$-invariant and descends to a function on the base $\distregion_{L/4}$, while $\tilde u$ has integral zero on every fibre. With all gradients, inner products and measures in the next three displays taken for $\ggref$, we claim that for every fibre $F$,
		\begin{equation}\label{eq:fibre-orthogonality}
			\int_F\bigl\langle\nabla\bar u,\nabla\tilde u\bigr\rangle=0.
		\end{equation}
		Indeed, since $\bar u$ is constant along $F$, its gradient has no fibre component, so the integrand is the inner product of the horizontal parts alone. Since $\bar u$ and the reference metric are $\mathbb T^2$-invariant, $\nabla\bar u$ is constant along $F$ in the invariant horizontal frame, and the integral becomes $\bigl\langle\nabla\bar u,\int_F\nabla\tilde u\bigr\rangle$. For a base direction $b$, the horizontal lift of $\partial_b$ differs from the coordinate derivative by a fibre-directional connection term, so
		\[
		\int_F\partial_b^{\mathrm{hor}}\tilde u
		=\int_F\partial_b\tilde u-\int_F A_b^{j}\,\partial_{\theta_j}\tilde u
		=\partial_b\int_F\tilde u-A_b^{j}\cdot 0
		=0,
		\]
		where the second equality uses the constancy of the fibre volume in the base directions and the vanishing of $\int_F\partial_{\theta_j}\tilde u$ by periodicity (recall that $\tilde u$ has zero fibre integral). Hence $\int_F\nabla\tilde u=0$ componentwise, which proves \eqref{eq:fibre-orthogonality}. Integrating \eqref{eq:fibre-orthogonality} over the base, the fibre volume being a function of the base point alone, gives the energy decomposition
		\[
		\int_{\pi^{-1}(\distregion_{L/4})}|\nabla u|^2
		=\int_{\pi^{-1}(\distregion_{L/4})}|\nabla\bar u|^2
		+\int_{\pi^{-1}(\distregion_{L/4})}|\nabla\tilde u|^2.
		\]
		We estimate the two parts separately, and it suffices to bound each by uniform constants.
		
		As for $\bar u$, it is defined on an exterior domain and need not vanish at the tube boundary, so the Euclidean inequality on $\mathbb R^4$ does not apply directly. We shall follow the argument of \cite{li2023syz}, interpolating the Sobolev and Hardy inequalities on the exterior domain. To keep the boundary of each of the deleted tubes particularly simple, write
		\[
		D_a=\{x\in B\mid \operatorname{dist}_{g_A}(x,\mathfrak L)>a\}.
		\]
		Since the rays of $\mathfrak D$ are at bounded distance from the corresponding lines, we have, for $L$ sufficiently large,
		\[
		\distregion_L\subset D_L\subset D_{L/2}\subset\distregion_{L/4}.
		\]
		It will suffice to prove
		\[
		\Bigl(\int_{D_L}|\bar u|^{2p}(1+r_A)^{2p-4}\,d\mathrm{Vol}_A\Bigr)^{1/p}
		\le C\int_{D_{L/2}}|\nabla_A\bar u|^2\,d\mathrm{Vol}_A.
		\]
		
		We first claim the exterior Hardy inequality
		\[
		\int_{D_a}|\bar u|^2r_A^{-2}\,d\mathrm{Vol}_A
		\le\int_{D_a}|\nabla_A\bar u|^2\,d\mathrm{Vol}_A,\qquad a=L/2,\ L .
		\]
		To prove it, integrate the divergence identity
		\[
		\operatorname{div}\bigl(\bar u^2r_A^{-2}x\bigr)
		=2\bar u^2r_A^{-2}+2\bar u r_A^{-2}\langle\nabla_A\bar u,x\rangle
		\]
		over $D_a$, where $x$ denotes the position vector field of $(B,g_A)$. At a smooth boundary point $x$ write $q$ for the nearest point on the corresponding plane or line of $\mathfrak L$. The outward unit normal of the exterior domain is $\nu=(q-x)/a$. As every such subspace passes through the origin, $q\cdot(x-q)=0$ and
		\[
		x\cdot\nu=-\frac{q\cdot(x-q)}a-a=-a .
		\]
		Thus the boundary term is nonpositive. The divergence formula applies on this piecewise smooth domain, since the radial direction is transverse to all the active boundary faces and the intersections of distinct faces have surface measure zero. The term at infinity vanishes by compact support. Consequently
		\[
		2\int_{D_a}\bar u^2r_A^{-2}
		\le -2\int_{D_a}\bar u r_A^{-2}\langle\nabla_A\bar u,x\rangle
		\le 2\Bigl(\int_{D_a}\bar u^2r_A^{-2}\Bigr)^{1/2}
		\Bigl(\int_{D_a}|\nabla_A\bar u|^2\Bigr)^{1/2},
		\]
		which proves the claim.
		
		We next prove the $L^4$ inequality for the mean. Cover the unbounded part of $D_L$ by the dyadic shells
		\[
		D_i^*=\{2^i<r_A<2^{i+1}\}\cap D_L,\qquad
		D_i'=\{2^{i-1}<r_A<2^{i+2}\}\cap D_L .
		\]
		We start with $2^i\ge C_0L$, with $C_0$ large enough that the $2L$-tubes of the four subspaces are disjoint on every enlarged shell. Write $\bar u_i=\fint_{D_i^*}\bar u\,d\mathrm{Vol}_A$. We explain why the constant in the Sobolev--Poincar\'e inequality
		\[
		\Bigl(\int_{D_i^*}|\bar u-\bar u_i|^4\,d\mathrm{Vol}_A\Bigr)^{1/2}
		\le C\int_{D_i'}|\nabla_A\bar u|^2\,d\mathrm{Vol}_A
		\]
		can be taken independently of $i$. After rescaling, the radii of the deleted tubes tend to zero.
		
		In the orthogonal splitting about any one of the subspaces write a point as $(y,r\xi)$, where $r$ is the transverse distance and $\xi$ is a transverse unit vector. For each $y$ let $m(y)$ be the mean of $\bar u(y,\cdot)$ on the transverse annulus $L<r<2L$. In the part of the middle shell inside $r<L$ extend $\bar u$ by
		\[
		m(y)+\chi(r/L)\bigl(\bar u(y,(2L-r)\xi)-m(y)\bigr),
		\]
		where $\chi$ is zero up to $1/2$ and one near $1$. This agrees in trace with $\bar u$. The reflected collar has comparable volume and the radial and angular derivatives there are bounded by the corresponding derivatives on $L<r<2L$. The cost of differentiating $\chi$ is bounded, after integration in the transverse variables, by
		\[
		CL^{-2}\int_{L<r<2L}|\bar u-m(y)|^2
		\le C\int_{L<r<2L}|\nabla_{\mathrm{tr}}\bar u|^2 .
		\]
		Here the transverse annulus is connected in both dimensions, two and three. The $y$-derivatives of the mean are estimated by averaging the corresponding derivatives of $\bar u$. The annuli used in this extension lie in $D_i'$ since $2^i\ge C_0 L$. Hence the energy of the extension on the full shell $\{2^i<r_A<2^{i+1}\}$ is bounded by $C\!\int_{D_i'}|\nabla_A\bar u|^2$.
		
		The ordinary Sobolev--Poincar\'e inequality on this full shell is scale invariant in dimension four. Restricting back to $D_i^*$ and replacing the mean of the extension by $\bar u_i$ costs at most a factor two in the $L^4$ norm, by H\"older's inequality. This proves the required uniform estimate.
		
		The mean-value part is controlled by the exterior Hardy inequality. Indeed $|D_i^*|\asymp 2^{4i}$, and
		\[
		\Bigl(\int_{D_i^*}|\bar u_i|^4\,d\mathrm{Vol}_A\Bigr)^{1/2}
		=|\bar u_i|^2|D_i^*|^{1/2}
		\le |D_i^*|^{-1/2}\int_{D_i^*}|\bar u|^2\,d\mathrm{Vol}_A
		\le C\int_{D_i^*}|\bar u|^2r_A^{-2}\,d\mathrm{Vol}_A .
		\]
		On the bounded part of $D_L$ we use finitely many balls with doubles in $D_{L/2}$ and the ordinary local Sobolev inequality. Its $L^2$ term is controlled by the Hardy inequality on $D_{L/2}$. Summing over the shells and using the bounded overlap of the $D_i'$ gives the $L^4$ Sobolev inequality
		\[
		\Bigl(\int_{D_L}|\bar u|^4\,d\mathrm{Vol}_A\Bigr)^{1/2}
		\le C\int_{D_{L/2}}|\nabla_A\bar u|^2\,d\mathrm{Vol}_A .
		\]
		For $1\le p\le\frac32$, H\"older's inequality now gives
		\[
		\int_{D_L}|\bar u|^{2p}r_A^{2p-4}\,d\mathrm{Vol}_A
		\le\Bigl(\int_{D_L}|\bar u|^2r_A^{-2}\Bigr)^{2-p}
		\Bigl(\int_{D_L}|\bar u|^4\Bigr)^{p-1}
		\le C\Bigl(\int_{D_{L/2}}|\nabla_A\bar u|^2\Bigr)^p .
		\]
		Finally, the fibre volume being constant for $\ggref$, the uniform equivalence of $\gpre$ and $\ggref$ controls the fibre integral by the corresponding base integral. Since $\greenweight\asymp1+r_A$ on the good zone, we obtain
		\[
		\Bigl(\int_{\pi^{-1}(\distregion_L)}|\bar u|^{2p}(1+\greenweight)^{2p-4}\,d\mathrm{Vol}\Bigr)^{1/p}
		\le C\int_{\mathcal N|_{\distregion_{L/4}}}|\nabla\bar u|_{\ggref}^2\,d\mathrm{Vol}_{\ggref}\le C .
		\]
		
		The function $\tilde u$ has integral zero on every $\mathbb T^2$-fibre, hence also on every orbit-saturated region. Cover the base $\distregion_L$ by unit balls $\{B_{g_A}(y_j,1)\}$ such that $\{B_{g_A}(y_j,2)\}$ has uniformly bounded overlap, and set $V_j=\pi^{-1}(B_{g_A}(y_j,2))$. Each $V_j$ is orbit-saturated, so $\int_{V_j}\tilde u\,d\mathrm{Vol}_{\ggref}=0$, and in a radial frame for $\ggref$ it is uniformly bi-Lipschitz to a unit $4$-ball times a torus of bounded size. The zero-mean Sobolev and Poincar\'e inequalities therefore hold on $V_j$ with a uniform constant. In six dimensions, with both norms for $\ggref$,
		\[
		\|\tilde u\|_{L^3(V_j)}\le C\|\nabla\tilde u\|_{L^2(V_j)},
		\qquad
		\|\tilde u\|_{L^2(V_j)}\le C\|\nabla\tilde u\|_{L^2(V_j)}.
		\]
		By bounded overlap these estimates hold on any union of the $V_j$. For the first inequality we use $(\sum a_j^{3/2})^{2/3}\le\sum a_j$ for the squared $L^3$ norms.
		
		We again decompose into shells. Denote also by $A_i$ the lift of $\{2^i\le r_A\le2^{i+1}\}\cap\distregion_L$ for $i\ge i_0$ and by $A_{i_0-1}$ the lift of the remaining bounded part. Each shell has volume at most $C2^{4i}$. Write $A_i'$ for the lift of $\{2^{i-1}\le r_A\le2^{i+2}\}\cap\distregion_{L/4}$ for $i\ge i_0$, and $A_{i_0-1}'$ for the lift of $\{r_A\le2^{i_0+1}\}\cap\distregion_{L/4}$. Taking $L$ and $2^{i_0}$ large, the $V_j$ meeting $A_i$ lie in $A_i'$, and the family of enlarged shells has bounded overlap. For $1\le p\le\frac32$ we have $2p\le3$, and on $A_i$ the weight satisfies $(1+\greenweight)^{1-2/p}\asymp2^{i(1-2/p)}$. H\"older's inequality and the $L^3$ bound give
		\[
		\begin{aligned}
			J_i^{1/p}
			:=\bigl\|\tilde u(1+\greenweight)^{1-2/p}\bigr\|_{L^{2p}(A_i)}^2
			&\le|A_i|^{\frac1p-\frac23}\Bigl(\sup_{A_i}(1+\greenweight)^{1-\frac2p}\Bigr)^2\|\tilde u\|_{L^3(A_i)}^2\\
			&\le C\,2^{4i(\frac1p-\frac23)+2i(1-\frac2p)}\int_{A_i'}|\nabla\tilde u|^2
			=C\,2^{-2i/3}\int_{A_i'}|\nabla\tilde u|^2.
		\end{aligned}
		\]
		For the remaining bounded part $A_{i_0-1}$ we use the unit ball estimates directly on its enlargement, allowing a constant depending on $i_0$. Since
		\[
		\Bigl(\int_{\pi^{-1}(\distregion_L)}|\tilde u|^{2p}(1+\greenweight)^{2p-4}\,d\mathrm{Vol}\Bigr)^{1/p}
		=\Bigl(\sum_iJ_i\Bigr)^{1/p}\le\sum_iJ_i^{1/p}
		\]
		for $p\ge1$, summing the geometric series and using the bounded overlap of the $A_i'$ gives
		\[
		\Bigl(\int_{\pi^{-1}(\distregion_L)}|\tilde u|^{2p}(1+\greenweight)^{2p-4}\,d\mathrm{Vol}\Bigr)^{1/p}
		\le C\int_{\mathcal N|_{\distregion_{L/4}}}|\nabla\tilde u|_{\ggref}^2\,d\mathrm{Vol}_{\ggref}\le C .
		\]
		Adding the two parts, invoking the triangle inequality and removing the normalization gives \eqref{eq:good-zone-sobolev-Y}.
	\end{proof}
	
	\begin{proposition}[The weighted Sobolev inequality]\label{prop:weighted-sobolev-Y}
		Let $1\le p\le\frac32$. Then for every $u\in C_{0}^\infty(\mathcal Y)$,
		\begin{equation}\label{eq:weighted-sobolev-Y}
			\Bigl(\int_{\mathcal Y}|u|^{2p}(1+\greenweight)^{2p-4}\,d\mathrm{Vol}
			\Bigr)^{1/p}
			\le C\int_{\mathcal Y}|\nabla u|_{\gpre}^2\,d\mathrm{Vol}.
		\end{equation}
	\end{proposition}
	
	\begin{proof}
		Lemma~\ref{lem:good-zone-sobolev-Y} applied to $u$ gives
		\[
		\Bigl(\int_{\pi^{-1}(\distregion_L)}|u|^{2p}(1+\greenweight)^{2p-4}\,d\mathrm{Vol}\Bigr)^{1/p}
		\le C\int_{\mathcal Y}|\nabla u|^2,
		\]
		so it remains to estimate the mass over the feature tube $\{\operatorname{dist}_{g_A}(\cdot,\featureset)\le L\}$. Use the uniform coordinate balls of Proposition~\ref{prop:curvature-bound-Y}, calling their fixed small radius one for this argument. Cover the tube by such balls $B(x,1)$ with separated centres and bounded overlap, and write $u_{B(x,1)}:=\fint_{B(x,1)}u\,d\mathrm{Vol}$ for the mean of $u$ over $B(x,1)$. The uniform quasi-atlas of Proposition~\ref{prop:curvature-bound-Y} makes the unit-scale geometry uniformly bounded. The Sobolev inequality on unit balls, valid with a uniform constant since $2p\le3$ in real dimension six, therefore gives
		\[
		\Bigl(\int_{B(x,1)}|u-u_{B(x,1)}|^{2p}\Bigr)^{1/p}
		\le C\int_{B(x,2)}|\nabla u|^2.
		\]
		
		Choose balls $B(x',1)$ of the same size entirely in the good region within distance $C(L)$ of the respective centres. Indeed, outside a compact set move transversely to the corresponding linear space a fixed distance greater than $L$ plus the bounded ray offsets and a margin for the projected balls. Use \eqref{eq:coarse-comparison-Y} to lift this displacement. The bounded part requires just finitely many choices. Both the enlargements $B(x,C(L))$ and the balls $B(x',1)$ have bounded overlap by \eqref{eq:volume-balls-Y} and separation. Connect $x$ to $x'$ along a bounded chain of coordinate balls with consecutive intersections of volume bounded from below. The Poincar\'e inequality on each ball and comparison with the mean over the intersection, give
		\[
		|u_{B(x,1)}-u_{B(x',1)}|^2\le C(L)\int_{B(x,C(L))}|\nabla u|^2.
		\]
		Combining the two estimates,
		\[
		\Bigl(\int_{B(x,1)}|u|^{2p}\Bigr)^{1/p}
		\le C(L)\int_{B(x,C(L))}|\nabla u|^2
		+C\Bigl(\int_{B(x',1)}|u|^{2p}\Bigr)^{1/p}.
		\]
		On each chain the weight $(1+\greenweight)^{2p-4}$ is uniformly comparable, the chains having bounded length. Multiply the last inequality by $(1+\greenweight(x))^{(2p-4)/p}$ and take the $\ell^p$ norm over the centres $x$. For the energy terms use $\|b\|_{\ell^p}\le\|b\|_{\ell^1}$ and the bounded overlap of the enlarged balls. For the terms containing $u$ over $B(x',1)$ we retain the $\ell^p$ norm, so the integrals themselves add before the $1/p$-th power is taken. This gives
		\[
		\begin{aligned}
			\Bigl(\int_{\mathcal Y\setminus\pi^{-1}(\distregion_L)}|u|^{2p}(1+\greenweight)^{2p-4}\,d\mathrm{Vol}\Bigr)^{1/p}
			\le C(L)\int_{\mathcal Y}|\nabla u|^2
			+C\Bigl(\int_{\pi^{-1}(\distregion_L)}|u|^{2p}(1+\greenweight)^{2p-4}\,d\mathrm{Vol}\Bigr)^{1/p}.
		\end{aligned}
		\]
		Using the good-zone estimate above once more and adding the two estimates yields \eqref{eq:weighted-sobolev-Y}.
	\end{proof}
	
	We have thus verified the three geometric inputs of Theorem~\ref{thm:Hein-package}. Before stating the two consequences for the Poisson equation, we specify the norms on the spaces below. In both corollaries we add to the indicated H\"older norm the supremum of the absolute value of the function divided by the displayed weight. Thus, for instance, the norm on the first source space is $\|f\|_{C^{0,\alpha}}+\sup_{\mathcal Y}\greenweight^q|f|$.
	
	\begin{corollary}\label{cor:green-compact-Y}
		Let $2<q<4$ and $0<\epsilon<q-2$. Then there is a bounded Green operator
		\[
		G_{\gpre}\colon
		\bigl\{ f\in C^{0,\alpha}(\mathcal{Y}) \ \big|\ f=O(\greenweight^{-q}) \bigr\}
		\longrightarrow
		\bigl\{ u\in C^{2,\alpha}(\mathcal{Y}) \ \big|\ u=O(\greenweight^{2-q+\epsilon}) \bigr\},
		\]
		such that $\Delta_{\gpre}G_{\gpre}f=f$, with the solution being unique among the decaying ones. In particular, for support in a fixed compact set $K$ and $0<\epsilon<1$,
		\[
		|G_{\gpre}f|\le C(K,\epsilon)\greenweight^{-2+\epsilon}\|f\|_{C^{0,\alpha}} .
		\]
	\end{corollary}
	\begin{proof}
		Apply Theorem~\ref{thm:Hein-package} with $p'=4$, using Propositions~\ref{prop:curvature-bound-Y}, \ref{prop:dist-weight-Y}, \ref{prop:weighted-sobolev-Y} and \eqref{eq:volume-balls-Y}. For the last assertion take $q=4-\epsilon/2$ and the loss $\epsilon/2$.
	\end{proof}
	
	Each completed model space also carries the solvability theory of Hein's package, which we record in the form used below. We distinguish the region $\modregion_i$ on which the comparison is given from the complete product $M_i$ on which we take the Green operator. In the gauges of \S\ref{subsec:weighted-spaces-Y} the products for the cones are
	\[
	\mathbb C_\eta\times\widehat{\taumodfibrespace},
	\qquad (\mathbb R\times S^1)\times F,\qquad
	F=\hat X_{NE},\ \hat X_{SW}\ \text{or }X_{SW}.
	\]
	We also have the flat product $\mathbb R^4\times\mathbb T^2$. We denote the metric on the complete product by $g_{\modregion_i}$, and by $\rho_i$ a regular radius there, comparable to one plus the distance from a fixed point.
	
	\begin{corollary}\label{lem:model-kernel-Y}
		Let $2<q<4$ and $0<\epsilon<q-2$. Then there is a bounded Green operator
		\[
		G_{\modregion_i}\colon
		\bigl\{ f\in C^{0,\alpha}_{c}(M_i) \ \big|\ f=O(\rho_i^{-q}) \bigr\}
		\longrightarrow
		\bigl\{ u\in C^{2,\alpha}(M_i) \ \big|\ u=O(\rho_i^{2-q+\epsilon}) \bigr\},
		\]
		such that $\Delta_{g_{\modregion_i}}G_{\modregion_i} f=f$, with the solution being unique among the decaying ones. For $0<\epsilon<1$, if the support of $f$ lies in a ball of fixed radius about $y$ and the transverse coordinate of $y$ stays in a fixed compact set, then
		\begin{equation}\label{eq:model-centred-Green-Y}
			|G_{\modregion_i}f(x)|+(1+d(x,y))|dG_{\modregion_i}f(x)|
			\le C_\epsilon (1+d(x,y))^{-2+\epsilon}\|f\|_{C^{0,\alpha}},
		\end{equation}
		uniformly under translations of $y$ in the axial directions. Here the constant may depend on the fixed support radius and the compact transverse set.
	\end{corollary}
	\begin{proof}
		The complete Ricci-flat products $M_i$ have quartic volume growth by the growth rates of the factors. Volume comparison gives the ball bounds in Definition~\ref{def:hein-SOB}. After splitting off a real line, each distance sphere consists of two graphs over a closed ball in the remaining noncompact factor, meeting over its boundary. Hence the annuli are connected and $\mathrm{SOB}(4)$ holds. The quasi-atlas and the regular radius are obtained directly from those of the factors. The first assertion thus follows from Proposition~\ref{prop:hein-weighted-sobolev} and Theorem~\ref{thm:Hein-package}.
		
		For \eqref{eq:model-centred-Green-Y}, translate $y$ along the flat factor into a fixed compact set and take $q=4-\epsilon/2$ with loss $\epsilon/2$. By uniqueness this gives the value estimate uniformly in $y$. For $d=d(x,y)$ large, the solution is harmonic on $B(x,d/2)$, so the Cheng--Yau gradient estimate gives the extra factor $d^{-1}$. For bounded $d$ the interior Schauder estimate suffices.
	\end{proof}
	\subsection{The parametrix for the Laplacian and the two-step Poisson iteration}\label{subsec:parametrix-Y}
	In this subsection we establish the weighted estimates for the Poisson equation $\Delta_{\gpre}u=f$ on $(\mathcal Y,\gpre)$. We then improve the volume-form error by two iterations of the Poisson equation, thereby proving Theorem~\ref{thm:CY-metric-Y}. The main difficulty to be overcome is the loss of the $\mathbb T^2$ structure on $\mathcal Y$, which will be resolved by a Fourier decomposition.
	
	We first construct the flat-model potential on the good zone and prove its weighted estimates, which constitute the central estimate of the parametrix construction of this subsection. For $\mathbb T^{2}$-invariant functions the construction is the base Euclidean potential of \cite{li2023syz}. The discussion below extends it to arbitrary functions by a fibrewise Fourier decomposition, in which the zero mode is the base potential and the nonzero modes acquire a mass from the fibre directions. Throughout, $L$ is fixed as in Lemma~\ref{lem:good-zone-sobolev-Y}. We work on the six-sheeted covering $\mathcal N|_{\distregion_L}\to\pi^{-1}(\distregion_L)$. The $\mathbb T^{2}$-action of \S\ref{subsec:global_T2_S3} is free over $\distregion_L$, so $\mathcal N|_{\distregion_L}$ is a principal $\mathbb T^{2}$-bundle over $\distregion_L$. The construction, after averaging the operators on the local blocks, is $S_3$-equivariant and descends to $\mathcal Y$.
	
	We shall collect the restrictions on the exponents after treating the three types of sources. We keep the weight $\globalweight^\delta\greenweight^\tau$ of Definition~\ref{def:two-weight-space-Y} and use $\greenweight\asymp r_A$ on the ends. At a point $z$ we write $|\cdot|_{k,\alpha;\globalweight}$ for the local norm on a lifted ball of radius $c\globalweight(z)$, with a factor $\globalweight(z)^j$ for the derivatives of order $j$ and $\globalweight(z)^{k+\alpha}$ in the last seminorm. When working on the base we use $1+\operatorname{dist}_{g_A}(\cdot,\mathfrak L)$ as the equivalent representative of $\globalweight$ for the sizes of the balls and the weights in the estimates. No derivatives of this distance are taken. We take $k\ge2$ and $0<\alpha<1$. The estimates with fewer derivatives for smooth data follow by retaining the corresponding terms in the norms.
	
	For sources supported in $\pi^{-1}(\distregion_L)$, $L$ sufficiently large, work on the six-sheeted cover. We use $\pi$ also for the base projection on a trivialised product. For $\nu=(n,m)\in\mathbb Z^2$ let
	\begin{equation}\label{eq:fourier-mode-Y}
		f_{n,m}(x):=\frac{1}{(2\pi)^{2}}\int_{\mathbb T^{2}}e^{-\sqrt{-1}(n\theta_1+m\theta_2)}\,f(\theta\cdot x)\,d\theta_1\,d\theta_2,
	\end{equation}
	the character projection for the $\mathbb T^{2}$-action on the covering space. The modes are globally defined functions, smooth for smooth $f$ on $\mathcal N|_{\distregion_L}$, characterized by the equivariance $f_{n,m}(\theta\cdot x)=e^{\sqrt{-1}(n\theta_1+m\theta_2)}f_{n,m}(x)$. The zero mode $\bar f:=f_{0,0}$ is the fibre average, hence a basic function. Although the corrected metric need not be invariant under the action, translations preserve the reference product metric in each radial frame and the whole torus over a base ball. We take the norms on these products, using the comparison with $\gpre$ established above. Since
	\[
	\partial_{\theta_1}^{j_1}\partial_{\theta_2}^{j_2}f_{n,m}
	=(\sqrt{-1})^{j_1+j_2}n^{j_1}m^{j_2}f_{n,m},
	\]
	integration by parts in the direction of a largest frequency gives
	\begin{equation}\label{eq:mode-decay-Y}
		|f_\nu|_{k,\alpha;\globalweight}\le C |f|_{k,\alpha;\globalweight},
		\quad
		|f_\nu|_{k-j,\alpha;\globalweight}\le C_j(\globalweight|\nu|)^{-j}|f|_{k,\alpha;\globalweight}
		\quad(\nu\ne0,\ 0\le j\le k)
	\end{equation}
	on a block of scale $\globalweight$. To see the H\"older bound, we take the difference quotient in the product frame before integrating and use the same translation for the two evaluation points. In \eqref{eq:mode-decay-Y} each derivative used in the integration by parts costs one order of regularity and contributes $\globalweight^{-1}$. The modes sum to $f$ absolutely on each fibre, uniformly on each block after dividing by the weight. Indeed, if $c_\nu$ are the coefficients on this fibre, then
	\[
	\sum_{|\nu|>N}|c_\nu|\le
	\Bigl(\sum_{|\nu|>N}(1+|\nu|^2)^{-2}\Bigr)^{1/2}
	\Bigl(\sum_\nu(1+|\nu|^2)^2|c_\nu|^2\Bigr)^{1/2}.
	\]
	The second factor is controlled by the fibre $H^2$ norm, and the first tends to zero. For $h\in S_3$ and invariant $f$, changing the variable of integration by $\mathcal A_h$ gives $h^* f_\nu=f_{\mathcal A_h^T\nu}$. Thus under the left action $(h^{-1})^*$ the modes are permuted through the contragredient of the lattice action on the fibre torus of \S\ref{subsec:global_T2_S3}, and the masses
	\begin{equation}\label{eq:mass-Y}
		\lambda_{n,m}:=a_{11}n^{2}+2a_{12}nm+a_{22}m^{2}\ge C^{-1}(n^{2}+m^{2})
	\end{equation}
	are invariant under this action, since $\mathcal A_h A\mathcal A_h^T=A$ for $h\in S_3$.
	
	To invert the model Laplacian mode by mode one needs base coefficients of the modes, and these exist only blockwise. After enlarging $L$, the good zone is covered by the flat regions alone. The covering argument in the proof of Proposition~\ref{prop:region-cover-Y} shows that a point of the base outside the union of the flat regions $\flattailregion_\eta$, $\flattailregion_{NE}^{(j)}$ and $\flattailregion_{SW}^{(j),\pm}$ of \eqref{eq:region-list-Y} lies within bounded distance of $\featureset$. Enlarging $L$ past these thresholds therefore gives $\distregion_L\subset\bigcup_j\flattailregion_j$. The torus bundle over their union can still be nontrivial, as the meridian calculation for the two southwest subregions shows. Even in the $\eta$-region the flat connection may have a period around the annulus. We therefore refine the flat regions by regular balls at the transverse scale and use the frames given by radial parallel transport. In such a frame write
	\begin{equation}\label{eq:mode-coefficient-Y}
		f_{n,m}=c^{(j)}_{n,m}(\pi(x))\,e^{\sqrt{-1}(n\theta^{(j)}_1+m\theta^{(j)}_2)}
	\end{equation}
	with basic coefficients $c^{(j)}_{n,m}$. Under a change of trivialization $\theta^{(k)}=\theta^{(j)}+t^{(jk)}$ with a basic $\mathbb T^{2}$-valued map $t^{(jk)}$, the coefficients transform according to
	\begin{equation}\label{eq:coefficient-transition-Y}
		c^{(k)}_{n,m}=e^{-\sqrt{-1}(nt^{(jk)}_1+mt^{(jk)}_2)}\,c^{(j)}_{n,m}.
	\end{equation}
	Thus the coefficient itself depends on the frame, whereas the complete character component is independent of the frame. In the product norm, restricting to $\theta^{(j)}=0$ gives
	\begin{equation}\label{eq:coefficient-norm-Y}
		\bigl\|c^{(j)}_{n,m}\bigr\|_{C^{k,\alpha}_{\delta,\tau}}\le C\,\bigl\|f_{n,m}\bigr\|_{C^{k,\alpha}_{\delta,\tau}}
	\end{equation}
	uniformly in $(n,m)$, $j$ and the chosen radial frames, the coefficients being basic functions on the block. In the other direction differentiation of the exponential introduces powers of $|\nu|$, and these must be retained when estimating the inverse.
	
	Choose a locally finite covering of the source region by balls $B_A(b_j,c\globalweight(b_j))$ whose fourfold enlargements lie in the regular region and have bounded overlap. Such a covering is obtained by taking maximal separated sets on dyadic ranges of the distance to $\mathfrak L$, which is Lipschitz. Use a partition $\chi_j$ with sum one near the source region and a second cutoff $\chi'_j$ in the enlarged balls such that
	\begin{equation}\label{eq:cutoff-layers-Y}
		\chi'_j=1\ \text{on }\operatorname{supp}\chi_j,\qquad
		d_A(\operatorname{supp}\chi_j,\operatorname{supp}d\chi'_j)\ge c' \globalweight(b_j) ,
	\end{equation}
	and
	\begin{equation}\label{eq:cutoff-derivative-Y}
		|\partial^a\chi_j|+|\partial^a\chi'_j|\le C_a \globalweight(b_j)^{-a}.
	\end{equation}
	
	The inner cutoffs are obtained by normalizing a sum of bump functions on the smaller balls, on a slightly larger neighbourhood of the good zone. We include the $S_3$-translates of the balls with their transported frames and take the average of the six resulting operators. This leaves their action on the source unchanged after applying the corresponding product Laplacians. The family is locally finite, and on each enlarged ball $\globalweight\asymp\globalweight(b_j)$ and $r_A\asymp r_A(b_j)$.
	
	In each chosen frame extend $\chi_j(f-\bar f)$ by zero on $\mathbb R^4\times\mathbb T^2$. For the constant product metric
	\begin{equation}\label{eq:model-laplacian-split-Y}
		\Delta_0=\Delta_A+a_{ij}\partial_{\theta_i}\partial_{\theta_j}.
	\end{equation}
	We invert the model Laplacian on the nonzero modes by the Green operator $G_0^\perp$ given by
	\begin{equation}\label{eq:modewise-inverse-Y}
		G_0^\perp(c_\nu e^{\sqrt{-1}\nu\cdot\theta})
		=((\Delta_A-\lambda_\nu)^{-1}c_\nu)e^{\sqrt{-1}\nu\cdot\theta},\qquad \nu\ne0 .
	\end{equation}
	Thus on a single block, in the notation of \eqref{eq:mode-coefficient-Y}, we have
	\[
	G_0^\perp h_j=\sum_{\nu\ne0}v_\nu^{(j)}
	e^{\sqrt{-1}\nu\cdot\theta^{(j)}},\qquad
	v_\nu^{(j)}=(\Delta_A-\lambda_\nu)^{-1}c_\nu^{(j)},\qquad h_j=\chi_j(f-\bar f),
	\]
	where $c_\nu^{(j)}$ now denotes the coefficient of $h_j$. Each inverse is convolution with the decaying fundamental solution on $(\mathbb R^4,g_A)$. The convergence and the estimates for this sum are proved below.
	
	For the zero mode the fibre averages agree on overlaps. We use the Euclidean potential of $\bar f$ extended by zero on the whole base. Since we shall encounter the critical total weight $-2$, we specify the normalization of $\Delta_A^{-1}$. With $\Delta_A\Gamma_A=\delta_0$ put
	\begin{equation}\label{eq:zero-renormalization-Y}
		\zeromodepotential(b)=\int_B\bigl(\Gamma_A(b-y)-\Gamma_A(-y)-d\Gamma_A(-y)[b]\bigr)
		\bar f(y)\,d\mathrm{Vol}_A(y).
	\end{equation}
	Here $d\Gamma_A(-y)$ is the differential of $\Gamma_A$ evaluated at $-y$. The source vanishes near the origin. On every centred annulus the integral of $d\Gamma_A(-y)\bar f(y)$ vanishes by $S_3$-invariance, since no nonzero covector on the base is fixed by both $\tau_B$ and $\sigma_B$. The linear subtraction thus has no effect on the integrals over centred balls. It makes the integral absolutely convergent throughout the range of the first estimate below. For $\delta+\tau<-1$ it may simply be omitted. The constant subtraction fixes $\zeromodepotential(0)=0$.
	
	There is one further point in defining the potential. In a fixed transverse tube about each end of $\mathfrak L$, well inside the region on which $\bar f$ vanishes, replace the base argument of $\zeromodepotential$ by its projection onto that component, keeping the model axial coordinate $\eta$ or $\widetilde\mu^+$. Return to the original argument by a cutoff in a slightly larger fixed tube. Explicitly, in the innermost tube use $\zeromodepotential(0,\eta)$ or $\zeromodepotential(\widetilde\mu^+,0,0)$ in the respective coordinates. Interpolate the two values of $\zeromodepotential$ on an annulus outside all insertions, centres and changes of moments. There the two arguments are at bounded distance. Use also a fixed cutoff to zero in the compact part, completed in smooth charts. Denote the resulting extension by $\mathcal E \zeromodepotential$. It is smooth near the exceptional divisors, since the extended mean solves the homogeneous base equation there and the model axial coordinates are smooth. The construction is invariant after transport. We define
	\begin{equation}\label{eq:far-potential-Y}
		\potop f=\mathcal E \zeromodepotential+\sum_j\chi'_jG_0^\perp\bigl(\chi_j(f-\bar f)\bigr).
	\end{equation}
	The tube radii and the compact cutoff are fixed before taking $L$ large. In this expression we suppress the change of frame when restricting the product solution to its block. The average over $S_3$ is understood. For a fibre-invariant source only the first term remains, agreeing with $\Delta_A^{-1}\bar f$ outside the fixed tubes and the compact part.
	
	\begin{lemma}\label{lem:far-fourier-Y}
		Let $-2<\delta<0$, $-4<\delta+\tau<0$, $k\ge2$ and $0<\alpha<1$. Let $f\in C^{k,\alpha}_{\delta,\tau}(\mathcal Y)$ be supported in $\pi^{-1}(\distregion_L)$ with $\|f\|_{C^{k,\alpha}_{\delta,\tau}(\mathcal Y)}\le1$. Then
		\begin{equation}\label{eq:far-hessian-Y}
			\bigl|\nabla^{2}\potop f\bigr|\le C\,\globalweight^{\delta}\greenweight^{\tau}.
		\end{equation}
		If, moreover, $\delta<-1$ and $\delta+\tau<-1$, then
		\begin{equation}\label{eq:far-hessian-holder-Y}
			\bigl\|\nabla^{2}\potop f\bigr\|_{C^{k,\alpha}_{\delta,\tau}(\mathcal Y)}
			+\bigl\|d\potop f\bigr\|_{C^{k+1,\alpha}_{1+\delta,\tau}(\mathcal Y)}\le C.
		\end{equation}
		The constants depend only on $k$, $\alpha$, $\delta$, $\tau$, $L$ and the data fixed in \S\ref{subsec:weighted-spaces-Y}.
	\end{lemma}
	
	\begin{proof}
		We first estimate the zero mode. The fibre average $\bar f$ is basic and supported in $\distregion_L$, with
		\[
		\|\bar f\|_{C^{k,\alpha}_{\delta,\tau}(B,g_A)}\le C .
		\]
		This follows by integrating on the fibres in a single product frame, since the whole of each fibre is used. We estimate $\Delta_A^{-1}\bar f$ by the argument of \cite{li2023syz} on $(\mathbb R^4,g_A)$ with the feature set $\featureset$ in place of the discriminant rays. The main difference is that $\featureset$ now contains the codimension-two part $\fixtau$ in the base. We go through the argument to indicate where this enters. Fix $b\in B$ with $r_A(b)\ge2$. In the following estimates $\globalweight$ and $r_A$ are evaluated at $b$ unless otherwise indicated. For $h\ge\globalweight/4$ we have
		\begin{equation}\label{eq:shell-bound-Y}
			\int_{B_A(b,h)}|\bar f|\le
			\begin{cases}
				C h^{4+\delta}r_A^\tau & h\le r_A/2,\\
				C h^{4+\delta+\tau}& h>r_A/2 .
			\end{cases}
		\end{equation}
		
		We spell out the shell estimate, since the codimension of the axis $\fixtau$ enters here. For $\globalweight/4\le h\le r_A/2$ the radial weight on the ball is comparable to $r_A$. Since $\delta<0$, $\globalweight^\delta$ is bounded by the sum of the corresponding powers for the four linear components of $\mathfrak L$. For each component farther than $2h$ from the centre of the ball we have the bound $Ch^{4+\delta}$ for the integral. For a component meeting the doubled ball we can integrate first along that component. For $\fixtau$, a two-plane, and then for any of the three reflection lines the transverse integrals are bounded by
		\[
		C h^2\int_0^{3h}\rho^{1+\delta}\,d\rho\le C'h^{4+\delta},
		\qquad
		C h\int_0^{3h}\rho^{2+\delta}\,d\rho\le C'h^{4+\delta},
		\]
		respectively. It is the first integral which requires $\delta>-2$. For $h>r_A/2$ the ball lies in a ball of radius $3h$ about the origin. The same estimate on the shells $\{2^m\le r_A\le2^{m+1}\}$ gives the bound $C2^{m(4+\delta+\tau)}$ on each shell, and summing up to $3h$ gives the second line of \eqref{eq:shell-bound-Y}, since $4+\delta+\tau>0$. A bounded innermost piece is absorbed in the constant.
		
		For $|y|_A>2r_A$ the kernel in \eqref{eq:zero-renormalization-Y} is bounded by $C|b|_A^2|y|_A^{-4}$. Thus the contributions at infinity converge absolutely by $\delta+\tau<0$, locally uniformly in $b$, and $\Delta_A\zeromodepotential=\bar f$ in distributions. For $r_A(b)\le 2$ the source vanishes in a fixed neighbourhood of $b$ once $L$ is large. The same Taylor estimate, with bound $C_j|y|_A^{-4}$ after any fixed number $j$ of derivatives in $b$, then gives the required local bounds. On the ends we may first work with radial compact truncations of the source. The subtracted terms are affine, so the Hessian is given by the usual Calder\'on--Zygmund operator with kernel $\nabla_A^2\Gamma_A(b-y)$ of order $|b-y|_A^{-4}$ off the diagonal. We decompose the source into the shells $1+r_A(y)\sim2^m$ about the origin. For $2^n\le r_A<2^{n+1}$, the shells with $|m-n|\ge3$ contribute at most
		\begin{equation}\label{eq:off-scale-Y}
			C\sum_{m\le n-3}2^{m(4+\delta+\tau)-4n}
			+C\sum_{m\ge n+3}2^{m(\delta+\tau)}
			\le C'r_A^{\delta+\tau},
		\end{equation}
		where the first sum starts at zero with the unit ball included. Among the remaining shells we divide into dyadic balls about the point of evaluation, and \eqref{eq:shell-bound-Y} gives
		\begin{equation}\label{eq:far-field-Y}
			\int_{\substack{|b-y|_A\ge \globalweight/4\\r_A(y)\asymp r_A}}
			\frac{|\bar f(y)|}{|b-y|_A^4}\,d\mathrm{Vol}_A(y)
			\le C r_A^\tau\sum_{\globalweight/4\le h\le C r_A}h^\delta
			\le C'\globalweight^\delta r_A^\tau.
		\end{equation}
		
		Here $h$ runs over dyadic radii. For the remaining part take a cutoff in $B_A(b,\globalweight/2)$ equal to one on $B_A(b,\globalweight/4)$. The integral of the absolute value of the Newton kernel over this ball is bounded by $C\globalweight^2$, so the potential of this part has supremum at most $C\globalweight^{2+\delta}r_A^\tau$ there. The scaled interior Schauder estimate bounds its Hessian by $C\globalweight^\delta r_A^\tau$. The complementary potential is harmonic on the smaller ball and the preceding far-field estimate applies uniformly on a still smaller ball, so that all the scaled derivative estimates for its Hessian follow as well. Passing to the limit gives
		\begin{equation}\label{eq:zero-mode-hessian-Y}
			|\nabla_A^2 \zeromodepotential|_{k,\alpha;\globalweight}\le C\globalweight^\delta r_A^\tau .
		\end{equation}
		
		If $\delta<-1$ and $\delta+\tau<-1$, the same argument applied to the gradient kernel $O(|b-y|_A^{-3})$, which is locally integrable, gives
		\begin{equation}\label{eq:zero-mode-first-Y}
			|d\zeromodepotential(b)|\le C\left(\globalweight^{1+\delta}r_A^\tau+
			\sum_{\globalweight/4\le h\le r_A/2}h^{1+\delta}r_A^\tau+
			\sum_{h>r_A/2}h^{1+\delta+\tau}\right)
			\le C \globalweight^{1+\delta}r_A^\tau .
		\end{equation}
		The first sum is bounded by a constant times its initial term since $\delta<-1$, and the second is $O(r_A^{1+\delta+\tau})$ since $\delta+\tau<-1$. In this range we can already pass from the base Hessian to the Hessian for $\gpre$ on a regular block, since the change of connection costs $O(\globalweight^{-2})\,|d\zeromodepotential|$. We obtain the same bound in the scaled H\"older norms by \eqref{eq:zero-mode-hessian-Y}.
		
		For the pointwise assertion in the larger range we explain in more detail how to make this passage. First, in the whole range we have
		\[
		|d\zeromodepotential(b)|\le C r_A\,\globalweight^\delta r_A^\tau .
		\]
		Indeed for $|y|_A\le 2r_A$ the subtracted covector integrates to zero. Each dyadic shell about $b$ between $\globalweight/4$ and $r_A/2$ contributes at most $C h\globalweight^\delta r_A^\tau$ since $h^\delta\le C\globalweight^\delta$. The innermost ball contributes at most $C\globalweight^{1+\delta}r_A^\tau$. The remaining part in $|y|_A\le2r_A$ contributes $O(r_A^{1+\delta+\tau})$ by \eqref{eq:shell-bound-Y}. Beyond $2r_A$ use $|d\Gamma_A(b-y)-d\Gamma_A(-y)|\le C r_A|y|_A^{-4}$ and sum the centred shells.
		
		If $\globalweight$ is small compared with $r_A$, let $b_0$ be the orthogonal projection of $b$ to the unique nearest component of $\mathfrak L$. For the differential normal to this component we have the better estimate
		\[
		|d_{\mathrm{tr}}\zeromodepotential(b)|\le C\globalweight^{1+\delta}r_A^\tau .
		\]
		To see this, first use centred truncations as above. The integral over $|y-b_0|_A\le4\globalweight$ of the gradient kernel at $b$ has the required bound by the local estimate and \eqref{eq:shell-bound-Y}. Over the complement we subtract the gradient kernel at $b_0$ in the normal directions. Its integral there is zero, since this set and the truncated source are invariant under the stabilizer of the component and this stabilizer has no fixed normal covector. It is generated by the rotation on the normal plane to $\fixtau$, or by the corresponding reflection acting as minus the identity in the three normal variables to a reflection line. The difference of the kernels is bounded by $C\globalweight|b_0-y|_A^{-4}$. Thus the remaining integral is at most
		\[
		C\globalweight r_A^\tau\sum_{c\globalweight\le h\le r_A/2}h^\delta
		+C\globalweight\sum_{h>r_A/2}h^{\delta+\tau}
		\le C'\globalweight^{1+\delta}r_A^\tau .
		\]
		In particular this argument covers $\delta=-1$. All bounds are independent of the truncation.
		
		Where $\globalweight\asymp r_A$ the first of these gradient estimates suffices for the change of connection. In a cone where $\globalweight$ is small compared with $r_A$ the axial coordinates of the model are parallel locally, namely the two real coordinates of $\eta$ or the lifted $\widetilde\mu^+$. Hence by \eqref{eq:tau-cone-approximation} and \eqref{eq:sigma-cone-approximation} their $\gpre$-Hessians are $O(r_A^{-1}\globalweight^{-1})$. Outside the fixed transverse tubes they agree with the corresponding linear base coordinates. The normal base coordinates have $\gpre$-Hessians of order $O(\globalweight^{-2})$ by the regular frame estimates. Applying the chain rule to $\zeromodepotential$ therefore costs at most
		\[
		C\bigl(r_A^{-1}\globalweight^{-1}|d\zeromodepotential|+\globalweight^{-2}|d_{\mathrm{tr}}\zeromodepotential|\bigr)
		\le C\globalweight^{\delta-1}r_A^\tau
		\]
		in addition to the base Hessian in \eqref{eq:zero-mode-hessian-Y}.
		
		Finally, in the inner tubes the axial coordinate alone is used in $\mathcal E \zeromodepotential$. It is smooth even on the exceptional loci by Definition~\ref{def:tau-comparison} and \eqref{eq:sigma-comparison-lift}. The preceding axial Hessian estimate still holds there, now with $\globalweight$ bounded. On the interpolation annuli the two base arguments of $\zeromodepotential$ differ only transversely. Their values differ by $O(r_A^\tau)$ by the normal gradient estimate, and the difference of their axial derivatives is $O(r_A^\tau)$ by \eqref{eq:zero-mode-hessian-Y}. Thus differentiation of the cutoff gives the required bound as well. On the compact part we use $\zeromodepotential(0)=0$ and the local estimates. In the smaller range of weights \eqref{eq:zero-mode-first-Y} controls all components of the gradient, so the same argument gives the scaled H\"older estimates for $d\mathcal E \zeromodepotential$ and its Hessian.
		
		We now turn to the massive modes. On one block put $h_j=\chi_j(f-\bar f)$, $V^{(j)}=G_0^\perp h_j$, and use $c^{(j)}_{n,m}$ for the coefficients of this extended source. Write
		\[
		v^{(j)}_{n,m}:=(\Delta_A-\lambda_{n,m})^{-1}c^{(j)}_{n,m},\qquad (n,m)\ne(0,0).
		\]
		By \eqref{eq:modewise-inverse-Y}, these are the coefficients of $V^{(j)}$. The decaying fundamental solution $K_\lambda$ of $\Delta_A-\lambda$ is the negative of the integral of the Euclidean heat kernel multiplied by $e^{-u\lambda}$. Differentiating away from zero gives
		\begin{equation}\label{eq:kernel-mode-Y}
			|\nabla^a K_\lambda(y)|\le C_a |y|_A^{-2-a}
			e^{-c\sqrt{\lambda}|y|_A},\qquad 0\le a\le2 .
		\end{equation}
		Indeed the differentiated integrand is bounded by $C_a u^{-2-a/2}\exp(-|y|_A^2/(Cu)-u\lambda)$. Use half of the exponent for the exponential displayed above and substitute $u=|y|_A^2 v$ in the remaining integral. Integrating the bounds of orders zero and one and using $|\nu|\le C\lambda_\nu^{1/2}$ for the angular derivative, we have
		\begin{equation}\label{eq:modewise-massgain-Y}
			\|v^{(j)}_\nu\|_\infty\le C\lambda_\nu^{-1}\|c^{(j)}_\nu\|_\infty,\qquad
			\|dv^{(j)}_\nu\|_\infty+|\nu|\|v^{(j)}_\nu\|_\infty
			\le C\lambda_\nu^{-1/2}\|c^{(j)}_\nu\|_\infty .
		\end{equation}
		For a second derivative, applying the scaled interior estimate on a ball of radius $\lambda_\nu^{-1/2}$ to the equation for one coefficient gives
		\begin{equation}\label{eq:modewise-hessian-Y}
			\|\nabla_A^2v^{(j)}_\nu\|_\infty
			\le C\bigl(\|c^{(j)}_\nu\|_\infty+
			\lambda_\nu^{-\alpha/2}[c^{(j)}_\nu]_\alpha\bigr).
		\end{equation}
		We need only sum the functions and their first derivatives. Indeed \eqref{eq:mode-decay-Y} with two angular derivatives gives
		$\|c_\nu^{(j)}\|_\infty\le C(1+|\nu|^2)^{-1}\globalweight^\delta r_A^\tau$
		on the block, including the extension by zero. Summing \eqref{eq:modewise-massgain-Y}, we obtain
		\[
		\sum_{\nu\ne0}\|v_\nu^{(j)}\|_\infty
		\le C\globalweight^\delta r_A^\tau\sum_{\nu\ne0}\lambda_\nu^{-1}(1+|\nu|^2)^{-1}
		\le C'\globalweight^\delta r_A^\tau ,
		\]
		since $\lambda_\nu\ge C^{-1}|\nu|^2$ and $\sum_{\nu\ne0}|\nu|^{-4}<\infty$. For the first derivatives, including the angular derivatives, the corresponding series is bounded by $C\sum_{\nu\ne0}|\nu|^{-3}<\infty$. Thus
		\begin{equation}\label{eq:aggregation-Y}
			|V^{(j)}|+|dV^{(j)}|\le C\globalweight^\delta r_A^\tau .
		\end{equation}
		The sum solves $\Delta_0V^{(j)}=h_j$ in distributions by the convergence of the Fourier series of the source. Interior Schauder estimates on balls of radius comparable to $\globalweight$, unwrapping the torus directions and rescaling to unit size, now upgrade \eqref{eq:aggregation-Y} to
		\begin{equation}\label{eq:block-schauder-Y}
			\bigl|V^{(j)}\bigr|_{k+2,\alpha;\globalweight}
			\le C\bigl(\|V^{(j)}\|_\infty+\globalweight^2|h_j|_{k,\alpha;\globalweight}\bigr)
			\le C\globalweight^{2+\delta}r_A^\tau .
		\end{equation}
		In particular $|\nabla_0^2 V^{(j)}|_{k,\alpha;\globalweight}\le C\globalweight^\delta r_A^\tau$. We also record the estimate close to the support of $d\chi'_j$. By \eqref{eq:cutoff-layers-Y} every point of a sufficiently small $c\globalweight$-neighbourhood of this support is at distance at least $c'\globalweight$ from the source, with $c'$ reduced if necessary. In \eqref{eq:kernel-mode-Y} retain half the exponential and integrate the other half. The preceding summation and the homogeneous interior estimate then give
		\begin{equation}\label{eq:kernel-massive-Y}
			|V^{(j)}|_{k+2,\alpha;\globalweight}\le C e^{-c''\globalweight}\globalweight^\delta r_A^\tau
			\quad\text{on }\operatorname{supp}d\chi'_j.
		\end{equation}
		
		It remains to assemble the blocks and to convert to $\nabla^2_{\gpre}$. The difference of connections is $O(\globalweight^{-2})$ in the scaled norms by the regular frame estimates. Hence
		\[
		\nabla^2_{\gpre}V^{(j)}
		=\nabla^2_0 V^{(j)}+O(\globalweight^{-2})\,dV^{(j)}
		=\nabla^2_0 V^{(j)}+O(\globalweight^{\delta-1}r_A^\tau).
		\]
		All these estimates hold in the local scaled norms. Differentiating the outer cutoffs costs one inverse power of $\globalweight$ at each order. Bounded overlap therefore gives \eqref{eq:far-hessian-holder-Y} upon adding the estimate for $\mathcal E \zeromodepotential$.
	\end{proof}
	
	\begin{lemma}\label{lem:far-fourier-error-Y}
		In the situation of Lemma~\ref{lem:far-fourier-Y} with $\delta<-1$ and $-4<\delta+\tau<-1$,
		\begin{equation}\label{eq:far-error-Y}
			\bigl\|\Delta_{\gpre}\potop f-f\bigr\|_{C^{k,\alpha}_{\delta-1,\tau}(\mathcal Y)}\le C,
		\end{equation}
		and, for every $L'\ge8L$,
		\begin{equation}\label{eq:far-error-small-Y}
			\|f-\Delta_{\gpre}\potop f\|_{C^{k,\alpha}_{\delta,\tau}
				(\pi^{-1}(\distregion_{L'/4}))}\le C/L'.
		\end{equation}
	\end{lemma}
	
	\begin{proof}
		Since $\chi'_j=1$ on $\operatorname{supp}\chi_j$ and the sum of the inner cutoffs is one on the source, we have
		\[
		\begin{aligned}
			\Delta_{\gpre}\potop f-f
			&=\Delta_{\gpre}\mathcal E \zeromodepotential-\bar f\\
			&\quad+\sum_j\chi'_j(\Delta_{\gpre}-\Delta_0)V^{(j)}
			+\sum_j[\Delta_{\gpre},\chi'_j]V^{(j)} .
		\end{aligned}
		\]
		Here $\Delta_0$ in each summand refers to that particular product frame. For the mean, outside the fixed interpolation tubes every product Laplacian gives $\Delta_0 \zeromodepotential=\bar f$. By the flat comparisons on any such regular block,
		\begin{equation}\label{eq:far-error-decomp-Y}
			|(\Delta_{\gpre}-\Delta_0)v|_{k,\alpha;\globalweight}
			\le C \globalweight^{-1}|\nabla_0^2 v|_{k,\alpha;\globalweight}
			+C\globalweight^{-2}|dv|_{k,\alpha;\globalweight}.
		\end{equation}
		Consequently the mean error and the terms in the first sum are bounded by $C \globalweight^{\delta-1}r_A^\tau$ by Lemma~\ref{lem:far-fourier-Y} and \eqref{eq:aggregation-Y}. In the fixed tubes and on the compact part $\globalweight$ is bounded and the global estimate of that lemma suffices.
		
		For the commutator write
		\[
		[\Delta_{\gpre},\chi'_j]V^{(j)}
		=(\Delta_{\gpre}\chi'_j)V^{(j)}
		+2\langle d\chi'_j,dV^{(j)}\rangle_{\gpre}.
		\]
		By \eqref{eq:cutoff-layers-Y} each of these terms is evaluated at distance at least $c'\globalweight(b_j)$ from the source of $V^{(j)}$. Thus the exponential estimate on the homogeneous part of the block absorbs any fixed power of $\globalweight$, including the extra power required in \eqref{eq:far-error-Y}. Summing by bounded overlap proves that estimate, and on $\pi^{-1}(\distregion_{L'/4})$ one has $\globalweight\ge c L'$, giving \eqref{eq:far-error-small-Y}.
	\end{proof}
	
	Next we invert the Laplacian along the tails of the feature set, where the flat models are no longer available and the resolved model metrics of \S\ref{subsec:weighted-spaces-Y} take over. We shall sum compact sources along the axis and the reflection lines. For the reflection lines the complete cylinder product of Corollary~\ref{lem:model-kernel-Y} can be used on the product cover, keeping the whole tangential circle in the support of each summand. For the axis there is one preliminary choice to be made.
	
	On the triple cover \eqref{eq:triple-cover} the gauge transformation $\taugauge$ of Definition~\ref{def:gauge-transformation} gives the splitting of Proposition~\ref{prop:split-flat-model}. Its flat factor is an annulus with the pullback of the flat metric in $\eta$. To use translations of the full $\eta$-plane we cover the circle of directions by finitely many open arcs, each contained with its closure in a slightly larger arc on which a branch of the cover may be chosen. Use the corresponding sectors of the $\eta$-end. Choose a smooth partition $\{\lambda_j\}$ in the angular variable with support inside the smaller arcs, and functions $\lambda'_j$ equal to one on neighbourhoods of these supports and supported in the larger arcs. Choose the sectors and cutoffs in opposite pairs under $\eta\mapsto-\eta$.
	
	Read $\lambda_j f$ in this branch in the product gauge and extend by zero to $\mathbb C_\eta\times\widehat{\taumodfibrespace}$. The sources used below vanish on a collar of the inner end and outside a fixed transverse tube. Write $v_j$ for the sum of the Green potentials of the unit square pieces of this extended source on the complete product, and put
	\[
	G_{\tauconeregion}f=\sum_j\lambda'_j v_j
	\]
	on the cone, each summand being read back in its own sector. Thus $G_{\tauconeregion}$ denotes the resulting model potential on the cone. Its cutoff error will be included below. A change of branch acts by the corresponding isometry on the resolved fibre. Uniqueness for compact sources, followed by summation, gives the same pullback. The pairing of the sectors gives equivariance for the remaining reflection. We suppress the pullbacks by $\taucomparison$, $\NEcomparison$ and $\SWcomparison$ when passing to $\mathcal Y$.
	
	\begin{lemma}\label{lem:tau-cone-green-Y}
		Let $0<\epsilon<1/4$ and $-2<\tau<-\epsilon$. Let $f$ be supported in the tube $\{|\widetilde\mu|_A\le C_2,\ |\eta|\ge C C_2\}$ around the axis tail, with $C_2$ large and $C$ fixed sufficiently large for the tube to lie inside the cone. Suppose $\|f\|_{C^{k,\alpha}_{0,\tau}}\le1$. Then
		\begin{equation}\label{eq:tau-cone-green-Y}
			\bigl\|G_{\tauconeregion}f\bigr\|_{C^{k+2,\alpha}_{0,\tau+\epsilon}}\le C,
		\end{equation}
		where the constant depends only on $k$, $\alpha$, $\tau$, $\epsilon$, $C_2$ and the data fixed in \S\ref{subsec:weighted-spaces-Y}. Moreover, if $\delta\ge-2+2\epsilon$ and $\tau<-2\epsilon$, then
		\begin{equation}\label{eq:tau-cone-hessian-Y}
			\bigl\|\nabla^{2}_{g_{\tauCYxiabiao}}G_{\tauconeregion}f\bigr\|_{C^{k,\alpha}_{\delta,\tau}}\le C.
		\end{equation}
	\end{lemma}
	
	\begin{proof}
		Decompose $f$ along the axis. In a fixed sector, via a smooth partition of unity on $\mathbb C_\eta$ subordinate to the unit lattice squares slightly enlarged, write $\lambda_j f=\sum_w f_w$ with $w\in\mathbb Z^2$, with $f_w$ supported over $\{|\eta-w|\le1\}$ and
		\[
		\|f_w\|_{C^{k,\alpha}}\lesssim (1+|w|)^\tau .
		\]
		Here we use that the transverse support stays in a fixed compact set. Choose a point $x_w$ at axial position $w$ with fixed transverse coordinate. On the complete product the geometry centred at $x_w$ is independent of $w$. Since $\globalweight(x)\asymp\ell_\tau(x)$ on the cone, the distance to this point satisfies
		\[
		1+d(x,x_w)\asymp \bigl(\globalweight^2+|\eta(x)-w|^2\bigr)^{1/2}.
		\]
		Consequently, denoting the complete product Green operator by $G$, Corollary~\ref{lem:model-kernel-Y} gives
		\begin{equation}\label{eq:tau-cone-kernel-Y}
			|Gf_w(x)|+(1+d(x,x_w))|dG f_w(x)|
			\lesssim(1+|w|)^\tau\bigl(1+d(x,x_w)\bigr)^{-2+\epsilon}.
		\end{equation}
		Off the support of $f_w$ the potential solves the homogeneous equation. On a lifted ball of radius $c\globalweight$ the quantity $1+d(\cdot,x_w)$ is comparable to its central value for $c$ small. If the ball meets the source, $\globalweight$ is bounded in terms of $C_2$ and the ordinary local estimate applies. Thus interior Schauder estimates give the same bound for the scaled $C^{k+2,\alpha}$ norm of the potential. Summing over the lattice and comparing with the integral,
		\begin{equation}\label{eq:tau-cone-sum-Y}
			\begin{aligned}
				|v_j|_{k+2,\alpha;\globalweight}
				&\lesssim\sum_{w\in\mathbb Z^2}(1+|w|)^\tau
				\bigl(\globalweight^2+|\eta(x)-w|^2\bigr)^{-1+\epsilon/2}\\
				&\lesssim\int_{\mathbb C}(1+|w|)^\tau
				\bigl(\globalweight^2+|\eta(x)-w|^2\bigr)^{-1+\epsilon/2}\,dA(w)\\
				&\lesssim r_A(x)^\tau \globalweight^\epsilon+r_A(x)^{\tau+\epsilon}.
			\end{aligned}
		\end{equation}
		For the last inequality, put $m=|\eta(x)|$ and split the integral into the regions $|w-\eta(x)|\le \globalweight$, $\globalweight<|w-\eta(x)|\le m/2$ and $|w-\eta(x)|>\max\{\globalweight,m/2\}$. The first is bounded by $\globalweight^{-2+\epsilon}\int_{|w-\eta(x)|\le \globalweight}(1+|w|)^\tau\,dA(w)$, which is $O(\globalweight^{\tau+\epsilon})$ for $m\le2\globalweight$ by the area element and $\tau>-2$, and $O(m^\tau \globalweight^{\epsilon})$ for $m\ge2\globalweight$, the weight being comparable to $m^\tau$ on the disc. The second, present only for $m\ge2\globalweight$, contributes
		\[
		m^\tau\int_{\globalweight}^{m/2}(\globalweight^2+t^2)^{-1+\epsilon/2}t\,dt
		=\frac{m^\tau}{\epsilon}\Bigl[(\globalweight^2+t^2)^{\epsilon/2}\Bigr]_{t=\globalweight}^{t=m/2}
		=O(m^{\tau+\epsilon}),
		\]
		the primitive being dominated by its upper end, as the two-dimensional area element contributes the growing factor $t\,dt$. The third, where $|w-\eta(x)|\asymp|w|+m$, contributes $O\bigl(\int_0^\infty(1+y)^\tau(1+y+m)^{-2+\epsilon}y\,dy\bigr)=O\bigl((1+m)^{\tau+\epsilon}\bigr)$, the integral converging at infinity precisely for $\tau<-\epsilon$. The total is $O\bigl(r_A(x)^\tau\globalweight(x)^\epsilon+r_A(x)^{\tau+\epsilon}\bigr)$, the first term being absorbed into the second since $\globalweight\le C\greenweight$. All angular cutoffs have bounded scaled norms since $\globalweight\le C(1+|\eta|)$. Since $\greenweight\asymp r_A$ on the $\tau$-cone, this proves the membership of $G_{\tauconeregion}f$ in $C^{k+2,\alpha}_{0,\tau+\epsilon}$, namely \eqref{eq:tau-cone-green-Y}.
		
		The Hessian bound \eqref{eq:tau-cone-hessian-Y} does not follow by embedding from \eqref{eq:tau-cone-green-Y}, the radial weight having been weakened by $\epsilon$. We use the first derivative in \eqref{eq:tau-cone-kernel-Y} before applying the scaled interior estimate. Since $r_A\asymp|\eta(x)|$ on the cone, the same decomposition gives
		\[
		|dv_j(x)|\lesssim
		\sum_w (1+|w|)^\tau(\globalweight^2+|\eta(x)-w|^2)^{-3/2+\epsilon/2}
		\lesssim r_A^\tau \globalweight^{-1+\epsilon}+r_A^{\tau-1+\epsilon}.
		\]
		Indeed the middle integral is now bounded by $C r_A^\tau\int_{\globalweight}^\infty t^{-2+\epsilon}\,dt$. In the far integral we split at $|w|=2r_A$, using $\tau>-2$ on the bounded part and $\tau<1-\epsilon$ at infinity. The last term is absorbed by the first since $\globalweight\le C r_A$. These summations also prove local convergence of the series of potentials with their derivatives, and $\Delta_{g_{\tauCYxiabiao}}v_j=\lambda_j f$ on the sector in the product gauge.
		
		On a lifted ball of radius $c\globalweight$ subtract the value of $v_j$ at the centre. The oscillation is at most $C r_A^\tau \globalweight^\epsilon$, and $\globalweight^2|\lambda_j f|_{k,\alpha;\globalweight}$ has the same bound because the transverse support is bounded. The interior estimate gives
		\begin{equation}\label{eq:tau-cone-hessiansum-Y}
			|dv_j|_{k+1,\alpha;\globalweight}\le C r_A^\tau \globalweight^{-1+\epsilon},\qquad
			|\nabla^2 v_j|_{k,\alpha;\globalweight}\le C r_A^\tau \globalweight^{-2+\epsilon}.
		\end{equation}
		Differentiating the outer angular cutoffs once or twice costs $C/r_A$ or $C/r_A^2$, also in the scaled norms. In particular $r_A^{-2}|v_j|+r_A^{-1}|dv_j|\le C r_A^\tau \globalweight^{-2+\epsilon}$. The same differentiated bounds therefore hold for the sum $\sum_j\lambda'_jv_j$. This proves \eqref{eq:tau-cone-hessian-Y} under the stated conditions. The summation in two axial dimensions is precisely where the restriction $\tau<-\epsilon$ entered the estimate for the potential.
	\end{proof}
	
	\begin{lemma}\label{lem:tau-cone-error-Y}
		In the situation of Lemma~\ref{lem:tau-cone-green-Y} with $\delta\ge-2+2\epsilon$ and $-2<\tau<-2\epsilon$, let $C_3\ge C_2$, and let $\modcutoff''_{\tauconeregion}$ be a conical cutoff of the cover type of \S\ref{subsec:weighted-spaces-Y} with adjusted coefficients, equal to $1$ on $\{|\mu|_A\le\theta'_\tau|\eta|,\ \greenweight\ge4C_3\}$ for some $\theta'_\tau\in(0,\theta_\tau)$, supported in $\tauconeregion\cap\{\greenweight\ge2C_3\}$, and satisfying $|\nabla^{l}\modcutoff''_{\tauconeregion}|\le C_l\,\globalweight^{-l}$. If $C_3$ is sufficiently large, then, viewing $\modcutoff''_{\tauconeregion}G_{\tauconeregion}f$ as a function on $\mathcal Y$ through the region identification,
		\begin{equation}\label{eq:tau-cone-error-Y}
			\bigl\|\Delta_{\gpre}\bigl(\modcutoff''_{\tauconeregion}G_{\tauconeregion}f\bigr)-f\bigr\|_{C^{k,\alpha}_{\delta,\tau}(\mathcal Y\cap\{\greenweight>4C_3\})}\le CC_3^{-\epsilon}\ll1.
		\end{equation}
	\end{lemma}
	
	\begin{proof}
		There are two sources of error, the deviation of the model metric from $\gpre$ and differentiation of the cutoffs. Write $\Delta_\tau=\Delta_{g_{\tauCYxiabiao}}$ in the comparison chart. On the support of $\modcutoff''_{\tauconeregion}$ we have
		\begin{equation}\label{eq:tau-cone-errordecomp-Y}
			\begin{aligned}
				\Delta_{\gpre}\bigl(\modcutoff''_{\tauconeregion}G_{\tauconeregion}f\bigr)-f
				&=\modcutoff''_{\tauconeregion}(\Delta_{\gpre}-\Delta_\tau)G_{\tauconeregion}f
				+[\Delta_{\gpre},\modcutoff''_{\tauconeregion}]G_{\tauconeregion}f\\
				&\quad+\modcutoff''_{\tauconeregion}\sum_j[\Delta_\tau,\lambda'_j]v_j
				+(\modcutoff''_{\tauconeregion}-1)f .
			\end{aligned}
		\end{equation}
		Here $\sum_j\lambda'_j\lambda_j f=f$. We take the radial transition of the conical cutoff strictly inside $2C_3<\greenweight<4C_3$, with a fixed relative margin, and use model radii for the conical transition. In the exterior $\greenweight>4C_3$ the last term vanishes since $|\widetilde\mu|_A\le C_2$ on the support of $f$ and $C_3$ is large compared with $C_2$. This also handles the region outside the cutoff support.
		
		For the metric deviation \eqref{eq:tau-cone-approximation} gives
		\[
		|(\Delta_{\gpre}-\Delta_\tau)v|_{k,\alpha;\globalweight}
		\le C r_A^{-1}\left(|\nabla^2v|_{k,\alpha;\globalweight}+\globalweight^{-1}|dv|_{k,\alpha;\globalweight}\right).
		\]
		Thus the first term divided by $\globalweight^\delta r_A^\tau$ is at most $C r_A^{-1}\globalweight^{-2+\epsilon-\delta}\le C r_A^{-1}$ by \eqref{eq:tau-cone-hessiansum-Y}. The derivative of the conical cutoff in the exterior is supported on the cone wall, where $\globalweight\asymp r_A$. On this band the scaled bounds for its derivatives and \eqref{eq:tau-cone-green-Y} bound the second term, after division by the weight, by $C r_A^{-2+\epsilon-\delta}$.
		
		For the sector cutoffs the derivative need not be supported on the wall. The commutator contains a first derivative of the solution times $O(r_A^{-1})$ and the solution itself times $O(r_A^{-2})$. The estimates of the preceding proof therefore give, in the same scaled norms,
		\[
		\frac{|[\Delta_\tau,\lambda'_j]v_j|_{k,\alpha;\globalweight}}{\globalweight^\delta r_A^\tau}
		\le C\bigl(r_A^{-1}\globalweight^{-1+\epsilon-\delta}
		+r_A^{-2+\epsilon}\globalweight^{-\delta}\bigr)
		\le C'\bigl(r_A^{-1}+r_A^{-2+\epsilon-\delta}\bigr).
		\]
		Indeed, for a nonpositive exponent of $\globalweight$ we use $\globalweight\ge1$, and for a positive exponent we use $\globalweight\le C r_A$. Both terms are $O(C_3^{-\epsilon})$ by $\delta\ge-2+2\epsilon$. Summing over the finite family of sectors proves the assertion.
	\end{proof}
	
	\begin{lemma}\label{lem:sigma-cone-green-Y}
		Let $0<\epsilon<1/4$ and $\tau<1-\epsilon$. Let $f$ be a function on the model region $\NEmodregion$, supported in the tube $\{\conedist\le C_2\}$ around the northeast tail of $\fixsigma$, truncated at an axial distance proportional to $C_2$ so that the support lies in the cone, with $\|f\|_{C^{k,\alpha}_{0,\tau}}\le1$. Then
		\begin{equation}\label{eq:sigma-cone-green-Y}
			\bigl|G_{\NEmodregion}f\bigr|
			\le C\,\bigl(\globalweight^{-1+\epsilon}\greenweight^{\tau}+\greenweight^{-2+2\epsilon}\bigr),
		\end{equation}
		with the derivative and H\"older gains of the cone weighted convention. The second term is present only through the bounded end of the line, and is absorbed by the first for $-1<\tau<1-\epsilon$ after reducing $\epsilon$, so in that range $\|G_{\NEmodregion}f\|_{C^{k+2,\alpha}_{-1+\epsilon,\tau}}\le C$. The constants depend only on $k$, $\alpha$, $\tau$, $\epsilon$, $C_2$ and the data fixed in \S\ref{subsec:weighted-spaces-Y}. In particular, if either $-1<\tau<1-\epsilon$ and $\delta\ge-3+2\epsilon$, or $-2+2\epsilon<\tau\le-1$ and $\delta+\tau\ge-4+2\epsilon$, then
		\begin{equation}\label{eq:sigma-cone-hessian-Y}
			\bigl\|\nabla^{2}_{g_{NE,CY}}G_{\NEmodregion}f\bigr\|_{C^{k,\alpha}_{\delta,\tau}}\le C.
		\end{equation}
		The same statements hold on the model space $\SWmodregion$, with the tube around the southwest tail of $\fixsigma$ and the weight $\ell_{SW}$ in place of $\ell_{NE}$, and on all the $\tau$-transports of each cone.
	\end{lemma}
	
	\begin{proof}
		The argument is the one-dimensional version of the proof of Lemma~\ref{lem:tau-cone-green-Y}. On the northeast product cover we write $\mu^+$ for the model coordinate, whose pullback is $\widetilde\mu^+$. Decompose $f=\sum_n f_n$ along the line via a fixed partition of unity in the model coordinate $\mu^+$, with $f_n$ supported over $\{|\mu^+-n|\le1\}$ and $\|f_n\|_{C^{k,\alpha}}\lesssim(1+|n|)^\tau$. We keep the full circle of the tangential cylinder in each piece. The identification here is by $\NEcomparison$ in the product frame of $\gaugeNE$. The support is truncated far enough out to allow extension by zero to the whole cylinder times the resolved transverse surface.
		
		Translations along the cylinder are isometries of the product. Hence Corollary~\ref{lem:model-kernel-Y} applies uniformly with a point $x_n$ at $\mu^+=n$ and with fixed transverse and angular coordinates, giving
		\[
		|G_{\NEmodregion}f_n(x)|\lesssim (1+|n|)^\tau
		\bigl(1+d_{g_{NE,CY}}(x,x_n)\bigr)^{-2+\epsilon},
		\]
		where $1+d_{g_{NE,CY}}(x,x_n)\asymp \globalweight+|\mu^+(x)-n|$ since $\globalweight(x)\asymp1+\conedist(x)$. As before the interior estimates give the same bound in the scaled $C^{k+2,\alpha}$ norm. We use $G_{\NEmodregion}f$ for the sum of these solutions restricted to the model cone. Summing and comparing with the integral gives, for $m=\mu^+(x)$ and $r_A\asymp m$,
		\begin{equation}\label{eq:sigma-cone-sum-Y}
			\sum_n(1+|n|)^\tau\bigl(\globalweight^2+|m-n|^2\bigr)^{-1+\epsilon/2}
			\lesssim r_A^\tau \globalweight^{-1+\epsilon}+r_A^{-2+2\epsilon}.
		\end{equation}
		Indeed the window $|n-m|\le m/2$ contributes at most
		$C r_A^\tau\int_0^\infty(\globalweight+t)^{-2+\epsilon}\,dt=C'r_A^\tau \globalweight^{-1+\epsilon}$. The tail $n>3m/2$ contributes $O(r_A^{\tau-1+\epsilon})$ since $\tau<1-\epsilon$. This is absorbed by the window term. Towards the bounded end the contribution is at most
		\[
		C r_A^{-2+\epsilon}\sum_{0\le n<m/2}(1+n)^\tau .
		\]
		For $\tau>-1$ this is again $O(r_A^{\tau-1+\epsilon})$. For $\tau=-1$ it is $O(r_A^{-2+\epsilon}\log(2r_A))$, and for $\tau<-1$ it is $O(r_A^{-2+\epsilon})$. These are the two alternatives in \eqref{eq:sigma-cone-green-Y}. In the second alternative we may, and shall, use $\epsilon/2$ in the kernel estimate and absorb the logarithm by $C r_A^{\epsilon/2}$, so the last term can be taken to be $C r_A^{-2+\epsilon}$.
		
		In particular the differentiated estimate is
		\[
		|\nabla^2G_{\NEmodregion}f|_{k,\alpha;\globalweight}
		+\globalweight^{-1}|dG_{\NEmodregion}f|_{k,\alpha;\globalweight}
		\le C\bigl(\globalweight^{-3+\epsilon}r_A^\tau+\globalweight^{-2}r_A^{-2+\epsilon}\bigr),
		\]
		with the second term omitted for $\tau>-1$. For $\tau\le-1$ the assumptions give both $\tau>-2+2\epsilon$ and $\delta+\tau\ge-4+2\epsilon$, so this term has the required bound by \eqref{eq:norm-embedding-Y}. They also give $\delta\ge-3+2\epsilon$. This proves \eqref{eq:sigma-cone-hessian-Y}.
		
		The southwest proof is the same, using $\SWcomparison$, reversing the axial coordinate, and replacing $\hat X_{NE}$ by $\hat X_{SW}$ for even $k_0$ and by $X_{SW}$ for odd $k_0$. In particular in the odd case the source is lifted through the free finite quotient. All the lifted sources on the cylinder products are invariant under the pertinent finite group, since the axial partitions are independent of the circle coordinate. Uniqueness on the complete product for each compact source gives the same invariance for the solutions. The sums therefore descend and satisfy the model equation on the corresponding cone.
	\end{proof}
	
	\begin{lemma}\label{lem:sigma-cone-error-Y}
		In the situation of Lemma~\ref{lem:sigma-cone-green-Y}, under either of the two conditions on $(\delta,\tau)$ for \eqref{eq:sigma-cone-hessian-Y}, let $C_3\ge C_2$, and let $\modcutoff''_{\NEmodregion}$ be a conical cutoff of the cover type of \S\ref{subsec:weighted-spaces-Y} with adjusted coefficients, equal to $1$ on $\{\conedist\le\theta'_\sigma|\mu|_A,\ \mu^+>0,\ \greenweight\ge4C_3\}$ for some $\theta'_\sigma\in(0,\theta_\sigma)$, supported in $\NEmodregion\cap\{\greenweight\ge2C_3\}$, and satisfying $|\nabla^{l}\modcutoff''_{\NEmodregion}|\le C_l\,\globalweight^{-l}$. If $C_3$ is sufficiently large, then, viewing $\modcutoff''_{\NEmodregion}G_{\NEmodregion}f$ as a function on $\mathcal Y$ through the region identification,
		\begin{equation}\label{eq:sigma-cone-error-Y}
			\bigl\|\Delta_{\gpre}\bigl(\modcutoff''_{\NEmodregion}G_{\NEmodregion}f\bigr)-f\bigr\|_{C^{k,\alpha}_{\delta,\tau}(\mathcal Y\cap\{\greenweight>4C_3\})}\le CC_3^{-\epsilon}\ll1.
		\end{equation}
		The same statement holds for the southwest cone and for the $\tau$-transports.
	\end{lemma}
	
	\begin{proof}
		The decomposition \eqref{eq:tau-cone-errordecomp-Y} holds with $G_{\NEmodregion}$ in place of $G_{\tauconeregion}$, the model Laplacian now being $\Delta_{g_{NE,CY}}$ and the sum of the sector commutators absent. Again choose the radial transition with a margin inside the stated band. The last term vanishes on $\{\greenweight>4C_3\}$ since the support of $f$ there satisfies $\conedist\le C_2\le\theta'_\sigma|\mu|_A$. By \eqref{eq:sigma-cone-approximation} and the differentiated estimate in the preceding proof, the metric error has norm at most $C C_3^{-1}$ after division by the weight.
		
		On the cone wall $\globalweight\asymp r_A$, so the cutoff terms divided by the weight are bounded by
		\[
		C\bigl(r_A^{-3+\epsilon-\delta}+r_A^{-4+\epsilon-\delta-\tau}\bigr)
		\le C'C_3^{-\epsilon},
		\]
		using the improved second term just proved and omitting it for $\tau>-1$. The same bounds hold in the scaled H\"older norms. This gives the result on the northeast cone. The southwest case and the $\tau$-transports follow in exactly the same way.
	\end{proof}
	
	The source supported in a bounded region is treated by the Green operator of $(\mathcal Y,\gpre)$ itself.
	
	\begin{lemma}\label{lem:core-source-Y}
		Let $0<\epsilon\ll1$. If $f$ is supported in the ball $\{\greenweight\le16C_3\}$ with $\|f\|_{C^{k,\alpha}_{\delta,\tau}(\mathcal Y)}\le1$, and hence $\|f\|_{C^{k,\alpha}_{0,0}(\mathcal Y)}\lesssim1$, then
		\[
		\bigl\|G_{\gpre}f\bigr\|_{C^{k+2,\alpha}_{0,-2+\epsilon}(\mathcal Y)}\le C,
		\]
		so in particular, if $\delta+\tau\ge-4+2\epsilon$ and $\tau\ge-2+2\epsilon$,
		\begin{equation}\label{eq:core-source-Y}
			\bigl\|\nabla^{2}_{\gpre}G_{\gpre}f\bigr\|_{C^{k,\alpha}_{\delta,\tau}(\mathcal Y)}
			\le C\bigl\|G_{\gpre}f\bigr\|_{C^{k+2,\alpha}_{0,-2+\epsilon}(\mathcal Y)}\le C .
		\end{equation}
	\end{lemma}
	
	\begin{proof}
		The source is compactly supported. Corollary~\ref{cor:green-compact-Y} gives $|G_{\gpre}f|\le C(C_3,\epsilon)(1+\greenweight)^{-2+\epsilon}$. Off a fixed enlargement of the support the equation is homogeneous. Interior Schauder estimates on lifted balls of radius $c\globalweight$ upgrade the value bound to the asserted $C^{k+2,\alpha}_{0,-2+\epsilon}$ bound, one power of $\globalweight^{-1}$ being gained per derivative. On the fixed enlargement we use the local Schauder estimate. The Hessian bound \eqref{eq:core-source-Y} follows from the embedding \eqref{eq:norm-embedding-Y} under the displayed conditions, as does
		$\|dG_{\gpre}f\|_{C^{k+1,\alpha}_{1+\delta,\tau}}\le C$.
	\end{proof}
	
	We call the polyhedral set
	\begin{equation}\label{eq:good-range-Y}
		\bigl\{\,-2<\delta<-1,\quad -2<\tau<-\epsilon',\quad \delta+\tau<-1\,\bigr\},
	\end{equation}
	for a fixed small constant $0<\epsilon'<1/4$, the \emph{good range of weight exponents} for $(\mathcal Y,\gpre)$. The constraint $\delta>-2$ stems from the codimension-two part $\fixtau$ of the feature set in Lemma~\ref{lem:far-fourier-Y}, the upper bound $\delta<-1$ from the corresponding gradient estimate, and the margin in $\tau<-\epsilon'$ from the two-dimensional summation along the axis tail in Lemma~\ref{lem:tau-cone-green-Y}. We can take $\epsilon'$ arbitrarily small. On each compact subset of this range choose the auxiliary loss $\epsilon$ in the preceding lemmata so small that
	\[
	2\epsilon<\min\{2+\delta,2+\tau,-\tau,4+\delta+\tau\}
	\]
	throughout that subset. Thus all the estimates we use are uniform for these pairs. The following proposition is similar to \cite[Proposition~2.23]{li2023syz}.
	
	\begin{proposition}\label{prop:parametrix-Y}
		Suppose $(\delta,\tau)$ stays within a compact subset of the good range of weight exponents \eqref{eq:good-range-Y}. Then the operator initially defined on compactly supported data by $\mathcal R'=\nabla^{2}_{\gpre}G_{\gpre}$ extends to a bounded linear operator
		\[
		\mathcal R'\colon C^{k,\alpha}_{\delta,\tau}(\mathcal Y)\longrightarrow C^{k,\alpha}_{\delta,\tau}(\mathcal Y,\mathrm{Sym}^{2}),\qquad\|\mathcal R'\|\le C,
		\]
		which is a bounded right inverse of the trace $\operatorname{Tr}_{\gpre}$. Composing with the parallel linear operation taking $\nabla^2u$ to $dd^cu$ gives
		\[
		\mathcal R\colon C^{k,\alpha}_{\delta,\tau}(\mathcal Y)\xrightarrow{\ \mathcal R'\ }C^{k,\alpha}_{\delta,\tau}(\mathcal Y,\mathrm{Sym}^{2})\longrightarrow C^{k,\alpha}_{\delta,\tau}(\mathcal Y,\Lambda^{1,1}),
		\]
		which extends the operator $dd^cG_{\gpre}$ and takes values in closed real $(1,1)$-forms that invert the trace $\operatorname{Tr}_{\gpre}$. The constant depends only on $k$, $\alpha$, the compact subset of exponents, and the data fixed in \S\ref{subsec:weighted-spaces-Y}.
	\end{proposition}
	
	\begin{proof}
		The key technique is to construct a parametrix $P_{\gpre}$ for the Green operator semi-explicitly, with precise control on its mapping properties. Given $f$ with $\|f\|_{C^{k,\alpha}_{\delta,\tau}(\mathcal Y)}=1$, we construct an approximate solution $u=P_{\gpre}f$ to the Poisson equation as follows. The cutoffs in the regular region can be chosen to be base functions, invariant under $S_3$. In the tubes the corresponding functions are taken in the model coordinates and then pulled back by $\taucomparison$, $\NEcomparison$ or $\SWcomparison$. This ensures smoothness of the individual terms over the exceptional divisors.
		
		Let $\modcutoff_{\distregion}$ be an invariant smooth base cutoff, obtained by smoothing the distance at a small fraction of $L$, equal to $1$ on $\distregion_{2L}$ and supported in $\distregion_L$, and set $u_0:=\potop(\modcutoff_{\distregion}f)$. By Lemma~\ref{lem:far-fourier-Y},
		\[
		\bigl\|\nabla^{2}_{\gpre}u_0\bigr\|_{C^{k,\alpha}_{\delta,\tau}(\mathcal Y)}\le C,
		\]
		and by Lemma~\ref{lem:far-fourier-error-Y} we can choose $L'\ge16L$ large, independent of $f$, so that the residual
		\begin{equation}\label{eq:parametrix-residual-Y}
			e_0:=f-\Delta_{\gpre}u_0
			\qquad\text{satisfies}\qquad
			\bigl\|e_0\bigr\|_{C^{k,\alpha}_{\delta,\tau}(\pi^{-1}(\distregion_{L'/4}))}\le\frac{C}{L'}\ll1.
		\end{equation}
		
		The part of the residual along the feature tails is inverted by the model Green operators. Choose the primed cutoffs in the corresponding model coordinates. On each cone use a cutoff equal to one up to transverse distance $L'$ and supported up to distance $2L'$, truncating the tube in the axial direction at a large fixed multiple of $L'$ so that it lies in the cone. On the $\tau$-cone use $|\widetilde\mu|_A$ and $|\eta|$, and on the reflection cones use the smooth transverse radii and the model axial variable $\widetilde\mu^+$. The transverse cutoffs are constant near the exceptional sets and agree with cutoffs in the base distances on their transition bands. They have uniformly bounded scaled norms. Set
		\[
		f_\tau:=\modcutoff'_{\tauconeregion}e_0,\qquad
		f_{NE,j}:=\modcutoff'_{\NEmodregion^{(j)}}e_0,\qquad
		f_{SW,j}:=\modcutoff'_{\SWmodregion^{(j)}}e_0,
		\]
		where $j=0,1,2$. We write the summands on the translated cones before descent, counting each translate once. Each source is bounded in $C^{k,\alpha}_{\delta,\tau}$ by the Hessian estimate for $u_0$. It is therefore bounded in $C^{k,\alpha}_{0,\tau}$ since $\delta<0$. The support conditions of the two cone lemmata hold with $C_2$ a fixed multiple of $L'$. For $C_3$ sufficiently large compared with $C_2$, let $u_\tau:=\modcutoff''_{\tauconeregion}G_{\tauconeregion}f_\tau,$
		and
		\begin{equation}\label{eq:parametrix-pieces-Y}
			\begin{aligned}
				u_{NE,j}&:=\modcutoff''_{\NEmodregion^{(j)}}G_{\NEmodregion^{(j)}}f_{NE,j},
				&u_{SW,j}&:=\modcutoff''_{\SWmodregion^{(j)}}G_{\SWmodregion^{(j)}}f_{SW,j}.
			\end{aligned}
		\end{equation}
		Here the double-primed cutoffs are those of Lemmata~\ref{lem:tau-cone-error-Y} and~\ref{lem:sigma-cone-error-Y}. The sums over the translates descend to $\mathcal Y$. The model estimates imply, for each piece $u_i$,
		\[
		\|\nabla^2_{\gpre}u_i\|_{C^{k,\alpha}_{\delta,\tau}}
		+\|du_i\|_{C^{k+1,\alpha}_{1+\delta,\tau}}\le C.
		\]
		Indeed the change of connection costs $O(r_A^{-1}\globalweight^{-1})|du_i|$ on the cone, the outer conical transition has $\globalweight\asymp r_A$, and the estimates on the bounded radial bands may depend on the chosen thresholds. On the unbounded part the error estimates are uniform in $C_3$ and give
		\begin{equation}\label{eq:parametrix-tail-error-Y}
			\|\Delta_{\gpre}u_i-f_i\|_{C^{k,\alpha}_{\delta,\tau}(\{\greenweight>4C_3\})}
			\le C(L')C_3^{-\epsilon}.
		\end{equation}
		
		The remaining bounded part is treated by the Green operator of $\gpre$ itself. Let $\modcutoff''_{\mathcal C_O}$ be a radial cutoff in the variable $\greenweight/C_3$, equal to $1$ on $\{\greenweight\le8C_3\}$ and supported in $\{\greenweight\le16C_3\}$, and set
		\[
		f_O:=\modcutoff''_{\mathcal C_O}\Bigl(e_0-\Delta_{\gpre}\bigl(u_\tau+\textstyle\sum_j u_{NE,j}+\sum_j u_{SW,j}\bigr)\Bigr),
		\qquad
		u_O:=G_{\gpre}f_O.
		\]
		For these fixed thresholds $\|f_O\|_{C^{k,\alpha}_{\delta,\tau}}\le C$, and Lemma~\ref{lem:core-source-Y} gives
		\[
		\bigl\|\nabla^{2}_{\gpre}u_O\bigr\|_{C^{k,\alpha}_{\delta,\tau}(\mathcal Y)}\le C,
		\qquad
		\Delta_{\gpre}u_O=f_O.
		\]
		The same lemma gives the corresponding gradient bound. Set
		\[
		P_{\gpre}f:=u_0+u_\tau+\sum_j u_{NE,j}+\sum_j u_{SW,j}+u_O .
		\]
		By construction, writing $u=P_{\gpre}f$, then we have
		$$
		\|\nabla^2_{\gpre}u\|_{C^{k,\alpha}_{\delta,\tau}}
		+\|du\|_{C^{k+1,\alpha}_{1+\delta,\tau}}\le C,
		$$
		and let
		\begin{equation}\label{eq:parametrix-total-Y}
			\begin{aligned}
				e:=f-\Delta_{\gpre}u
				=\bigl(1-\modcutoff''_{\mathcal C_O}\bigr)
				\Bigl(e_0-\Delta_{\gpre}\bigl(u_\tau+\textstyle\sum_j u_{NE,j}+\sum_j u_{SW,j}\bigr)\Bigr).
			\end{aligned}
		\end{equation}
		Thus $e$ is supported in $\{\greenweight\ge8C_3\}$. On this set, decompose
		\[
		e_0=f_\tau+\sum_j f_{NE,j}+\sum_j f_{SW,j}+e_{far},
		\qquad
		e_{far}:=\Bigl(1-\modcutoff'_{\tauconeregion}-\sum_j\bigl(\modcutoff'_{\NEmodregion^{(j)}}+\modcutoff'_{\SWmodregion^{(j)}}\bigr)\Bigr)e_0.
		\]
		The primed cutoffs are one on the respective parts of the $(L'/2)$-neighbourhood of $\featureset$ in this exterior region, since all the ray offsets and the displacements under the comparisons are bounded. Thus $e_{far}$ is supported where \eqref{eq:parametrix-residual-Y} applies. The margin between $L'/2$ and $L'/4$ allows the same estimates on the smaller scaled balls used for the H\"older seminorm across the cutoff boundaries. Combining this with \eqref{eq:parametrix-tail-error-Y}, we obtain
		\[
		\|e\|_{C^{k,\alpha}_{\delta,\tau}(\mathcal Y)}
		\le C/L'+C(L')C_3^{-\epsilon}\le \tfrac12
		\]
		by choosing first $L'$ and then $C_3$ large. The constants for the terms on the bounded radial bands do not enter this last estimate.
		
		Thus $\Delta_{\gpre} P_{\gpre}=\mathrm{id}-E$, with $Ef=e$ and $\|E\|\le1/2$. Subtract the value at a fixed point from $P_{\gpre}f$, keeping the same notation for the normalized operator. The gradient estimate in \eqref{eq:parametrix-total-Y} implies that
		\[
		P_{\gpre}(\Delta_{\gpre}P_{\gpre})^{-1}f
		=\sum_{m=0}^\infty P_{\gpre}E^m f
		\]
		converges in $C^{k+2,\alpha}$ on compact subsets. The Laplacian of the partial sum through $m$ is $f-E^{m+1}f$. Consequently
		\[
		\mathcal R':=\nabla^{2}_{\gpre}P_{\gpre}\bigl(\Delta_{\gpre}P_{\gpre}\bigr)^{-1}
		\]
		is a bounded right inverse of $\operatorname{Tr}_{\gpre}$ on $C^{k,\alpha}_{\delta,\tau}(\mathcal Y)$. Applying the parallel linear operation which takes $\nabla^2 u$ to $dd^c u$ gives
		\[
		\mathcal R:=dd^cP_{\gpre}\bigl(\Delta_{\gpre}P_{\gpre}\bigr)^{-1},
		\]
		which takes values in closed real $(1,1)$-forms and inverts the trace. With the convention $dd^c=2\sqrt{-1}\,\partial\bar\partial$ of this paper, where $d^c=\sqrt{-1}\,(\bar\partial-\partial)$, one has $\operatorname{Tr}_{\gpre}(dd^cu)=\Delta_{\gpre}u$.
		
		Denote the normalized sum of the series by $u$. For compactly supported $f$ we follow the same construction also for a second admissible pair with sum less than $-2$, choosing the cutoffs for both pairs at the outset. The series has the same local limit. We use $(\delta,\tau)$ for this second pair in the rest of the proof. The gradient estimate implies that $u$ has a single limit at infinity. Indeed every point in a cone can be joined to its wall at fixed model axial coordinate with transverse length $O(r_A)$, using bounded length on the core of the transverse surface and then lifting a radial segment. The variation is bounded by
		\[
		C r_A^\tau\left(1+\int_1^{C r_A} t^{1+\delta}\,dt\right)
		\le C r_A^{2+\delta+\tau}.
		\]
		The complement of small conical neighbourhoods on the unit sphere is connected with bounded intrinsic diameter. It is the complement of disjoint tubes about a circle and finitely many points in the three-sphere. Thus points on the generic part of an annulus are joined there by paths of length $O(r_A)$ with $\globalweight\asymp r_A$, including bounded fibre paths. The same variation bound holds. Summation on doubling annuli proves the claim when $2+\delta+\tau<0$. Subtracting this limit gives the decaying Green solution by uniqueness. Hence both operators agree with the stated derivatives on compact sources.
	\end{proof}
	
	\begin{corollary}[Solution of the Poisson equation]\label{cor:poisson-Y}
		For every $f\in C^{k,\alpha}_{\delta,\tau}$ in the range \eqref{eq:good-range-Y} there is a solution $u\in C^{k+2,\alpha}_{\mathrm{loc}}$ with
		\begin{equation}\label{eq:poisson-gradient-Y}
			\bigl\|du\bigr\|_{C^{k+1,\alpha}_{\delta+1,\tau}(\mathcal Y,\Lambda^{1})}
			\le C\,\bigl\|f\bigr\|_{C^{k,\alpha}_{\delta,\tau}(\mathcal Y)}.
		\end{equation}
		It is smooth for smooth $f$, and when $\delta+\tau<-2$ it can be chosen with $|u|\le C\|f\|_{C^{k,\alpha}_{\delta,\tau}}\greenweight^{2+\delta+\tau}$.
	\end{corollary}
	
	\begin{proof}
		For compactly supported $f$ the solution can be taken to be $G_{\gpre}f$, by Proposition~\ref{prop:parametrix-Y}. The estimate already follows from the gradient bound of the series. We also give the direct integration argument from the Hessian, which explains the upper restriction on $\delta$. The derivative of the decaying Green solution tends to zero by \eqref{eq:core-source-Y}. Integrate the Hessian bound from spatial infinity using parallel transport along a path from $x$ that first leaves the feature set transversely at fixed axial coordinate, as in the preceding proof, until the distance to $\featureset$ is comparable to $\greenweight(x)$, and then continues radially to infinity. Along the first segment $\greenweight$ stays comparable to $\greenweight(x)$ while $\globalweight$ grows from $\globalweight(x)$. Along the second, both weights grow linearly in the parametrization. Hence
		\begin{equation}\label{eq:poisson-integration-Y}
			\bigl|du(x)\bigr|
			\le C\greenweight(x)^{\tau}\int_{\globalweight(x)}^{\infty}t^{\delta}\,dt
			+C\greenweight(x)^{\delta+\tau+1}
			\le C\globalweight(x)^{\delta+1}\greenweight(x)^{\tau},
		\end{equation}
		the first integral converging for $\delta<-1$ and the second for $\delta+\tau<-1$, and the second term being absorbed by the first since $\greenweight\ge c\globalweight$ and $\delta+1<0$. Together with the Hessian bound this gives \eqref{eq:poisson-gradient-Y}.
		
		For general $f$ the same argument applies to compact truncations with uniform norms, using $\chi(\greenweight/N)$, since the derivatives of this cutoff satisfy the scaled bounds independently of $N$. Subtract the value at the base point. Local compactness and the equation give a solution with the asserted estimate on passing to a subsequence, the full H\"older bound following by taking limits of the difference quotients at any two fixed points. For $\delta+\tau<-2$ subtract the limit at infinity as in the preceding proof. Local elliptic regularity gives smoothness for smooth data. The scaled bounds for higher derivatives of the same solution follow by subtracting its central value on each lifted ball and applying the interior estimates.
	\end{proof}
	
	We record also that when a source belongs to several of the admissible spaces, the same solution, normalized at the base point, can be used in all of them. Indeed for each pair construct the inverse simultaneously for that pair, a slightly weaker pair $(\delta,\tau+\varepsilon)$ still in the range, and a pair with sum less than $-2$. Cut the source off at $\greenweight=N$ with transition up to $2N$. The cutoffs are uniformly bounded multipliers and the error tends to zero in the weaker space, with bound $O(N^{-\varepsilon})$. The normalized solutions for the truncations are the same in every construction by Proposition~\ref{prop:parametrix-Y}, since they are the Green solutions minus their values at the fixed point. Their local limits are therefore identical. This observation will be used at the critical total weight $-2$.
	
	We now carry out the two-step Poisson iteration and the final Monge--Amp\`ere step, proving Theorem~\ref{thm:CY-metric-Y}. Recall the volume error $\fvolpre$ of \eqref{eq:fvol-pre-def}. By Lemma~\ref{lem:fvol-weighted-Y} it is critical, $\|\fvolpre\|_{C^{k,\alpha}_{-1,-1}(\mathcal Y)}\le C$. Each Poisson step below solves the linearized equation with Corollary~\ref{cor:poisson-Y} and squares the decay of the error, and the positivity of the iterated metric is restored by truncating the potential with a radial cutoff. Since the iterations change only the K\"ahler form, the complex structure and the holomorphic volume form being unchanged, we first record that the analytic framework of this section persists under such perturbations.
	
	\begin{lemma}\label{lem:framework-persistence-Y}
		Suppose $\omega'=\omegapre+dd^c\psi$ is a smooth K\"ahler form with $g'\ge c\gpre$, $c>0$, and for some $0<\epsilon<1$,
		\[
		\|dd^c\psi\|_{C^{k,\alpha}_{-1-\epsilon,-1+\epsilon}}\le C_{k,\alpha}
		\]
		in every order. Then the following hold, with constants depending also on the lower bound and the indicated norms.
		\begin{enumerate}[label=\rm(\roman*)]
			
			\item\label{item:persistence-equiv-Y} $g'$ is uniformly equivalent to $\gpre$, and the weighted norm $C^{k,\alpha}_{\delta,\tau}(\mathcal Y)$ computed with the background metric $g'$ is equivalent to that of Definition~\ref{def:two-weight-space-Y}.
			\item\label{item:persistence-model-Y} On each region of the cover of Proposition~\ref{prop:region-cover-Y}, $g'$ is approximated by the regional model metric at the rate of the corresponding approximation statement of \S\ref{subsec:weighted-spaces-Y}, up to an additional term $O(\globalweight^{-1-\epsilon}\greenweight^{-1+\epsilon})$ in the regional weighted convention.
			\item\label{item:persistence-hein-Y} $(\mathcal Y,g')$ admits the three geometric inputs of Theorem~\ref{thm:Hein-package}, namely the quasi-atlas, the regular distance function $\greenweight$ and the weighted Sobolev inequality \eqref{eq:weighted-sobolev-Y}, and its geodesic balls have volume growth $r^{4}$.
			\item\label{item:persistence-poisson-Y} For the weight exponents in the good range \eqref{eq:good-range-Y}, the conclusions of Lemmata~\ref{lem:far-fourier-Y}--\ref{lem:core-source-Y}, and hence of Proposition~\ref{prop:parametrix-Y} and Corollary~\ref{cor:poisson-Y}, hold with $\gpre$ replaced by $g'$.
		\end{enumerate}
	\end{lemma}
	
	\begin{proof}
		For \ref{item:persistence-equiv-Y}, the bound $|dd^c\psi|_{\gpre}\le C_0\globalweight^{-1-\epsilon}\greenweight^{-1+\epsilon}\le C_0\greenweight^{-1+\epsilon}$ shows that $|g'-\gpre|_{\gpre}\le1/2$ outside the compact set $\{\greenweight\le R_0\}$, with $R_0$ depending on $C_0$. Inside it, $g'\ge c\gpre$ for some $c>0$ by positivity and compactness, and the upper bound is trivial. The connection difference is $\Gamma'-\Gamma=O(\globalweight^{-2-\epsilon}\greenweight^{-1+\epsilon})$, with one power of $\globalweight^{-1}$ gained per derivative, so the covariant derivatives, the geodesic balls and the parallel transports entering the weighted norm are all comparable, and the two background metrics define equivalent weighted norms.
		
		For \ref{item:persistence-model-Y}, write $g'-g_{\modregion_i}=(g'-\gpre)+(\gpre-g_{\modregion_i})$ on each region. The first term is $O(\globalweight^{-1-\epsilon}\greenweight^{-1+\epsilon})$ in the regional convention by hypothesis, and the second is estimated by the approximation statements \eqref{eq:tau-cone-approximation}, \eqref{eq:sigma-cone-approximation}, \eqref{eq:eta-flat-approximation}, \eqref{eq:NE-flat-approximation} and \eqref{eq:SW-flat-pm-approximation}.
		
		For \ref{item:persistence-hein-Y}, the $C^{k+1,\alpha}$ quasi-atlas of $(\mathcal Y,\gpre)$ from Proposition~\ref{prop:curvature-bound-Y} serves for $g'$, the perturbation being $C^{k,\alpha}$-bounded in the charts and the metrics uniformly equivalent. For the regular distance function the real Hessian changes by $O(\globalweight^{-2-\epsilon}\greenweight^{-1+\epsilon})$ and remains bounded. This error on a bounded transverse tube need not be $O(\greenweight^{-1})$. However the complex structure is unchanged, so $dd^c\greenweight$ is the same two-form and still has norm $O(\greenweight^{-1})$. This is precisely the additional estimate needed in \ref{item:hein-distance}. The weighted Sobolev inequality \eqref{eq:weighted-sobolev-Y} for $g'$ follows from that for $\gpre$ of Proposition~\ref{prop:weighted-sobolev-Y}, the volume forms and the gradient norms of the two metrics being pointwise comparable. The fourth order volume growth follows by comparison of the balls and of the volume forms.
		
		For \ref{item:persistence-poisson-Y} the model Green operators and their estimates are unchanged. On the regular blocks the additional metric error is $O(\globalweight^{-2})$, since $\globalweight\le C r_A$, and its first derivative costs another inverse power of $\globalweight$. Thus \eqref{eq:far-error-decomp-Y} persists. On the cones apply the additional operator difference directly to the already cut off potentials $u_i$ of \eqref{eq:parametrix-pieces-Y}. We have
		\[
		\bigl|(\Delta_{g'}-\Delta_{\gpre})u_i\bigr|_{k,\alpha;\globalweight}
		\le C \globalweight^{-1-\epsilon}r_A^{-1+\epsilon}
		\left(|\nabla^2u_i|_{k,\alpha;\globalweight}
		+\globalweight^{-1}|du_i|_{k,\alpha;\globalweight}\right).
		\]
		The expression in parentheses is bounded by $C(C_2)\globalweight^\delta r_A^\tau$ on the exterior in the original connection by the two cone estimates. After division by the weight this gives an additional $O(r_A^{-1+\epsilon})$ on the exterior region, arbitrarily small by increasing $C_3$. For compact sources the inverse exists by \ref{item:persistence-hein-Y}. Hence the same choice of successive thresholds and the Neumann series give the assertion with the original range of exponents.
	\end{proof}
	
	We now make the two Poisson corrections. In the rest of the proof $R,R'$ denote fixed large cutoff radii.
	
	\begin{lemma}[The two-step Poisson iteration]\label{lem:two-step-poisson-Y}
		Given $0<\epsilon<1/12$, there is a K\"ahler metric $\omega_2=\omegapre+dd^c\varphi_2$ on $\mathcal Y$ with
		\begin{equation}\label{eq:two-step-potential-Y}
			\bigl\|d\varphi_2\bigr\|_{C^{k+1,\alpha}_{-\epsilon,-1+\epsilon}(\mathcal Y,\Lambda^1)}\le C,
			\qquad
			\bigl\|dd^c\varphi_2\bigr\|_{C^{k,\alpha}_{-1-\epsilon,-1+\epsilon}(\mathcal Y,\Lambda^{1,1})}\le C,
		\end{equation}
		whose volume error $f^{(2)}_{\mathrm{vol}}$, defined by
		\begin{equation}\label{eq:two-step-error-def-Y}
			\omega_2^{3}=e^{f^{(2)}_{\mathrm{vol}}}\,\frac{3\sqrt{-1}}4\,\OmegaY\wedge\barOmegaY,
		\end{equation}
		satisfies the faster-than-quadratic decay
		\begin{equation}\label{eq:two-step-error-Y}
			\bigl|f^{(2)}_{\mathrm{vol}}\bigr|\le C\greenweight^{-4+6\epsilon},
			\qquad
			\bigl\|f^{(2)}_{\mathrm{vol}}\bigr\|_{C^{k,\alpha}_{-2+2\epsilon,-4+6\epsilon}(\mathcal Y)}\le C.
		\end{equation}
		The constants depend only on $k$, $\alpha$, $\epsilon$ and the parameters fixed in Sections~\ref{sec:tau-resolution-general}--\ref{sec:sigma-resolution-general}.
	\end{lemma}
	
	\begin{proof}
		By Lemma~\ref{lem:fvol-weighted-Y} and the embedding \eqref{eq:norm-embedding-Y},
		\[
		\bigl\|\fvolpre\bigr\|_{C^{k,\alpha}_{-1-\epsilon,-1+\epsilon}(\mathcal Y)}\le C\bigl\|\fvolpre\bigr\|_{C^{k,\alpha}_{-1,-1}(\mathcal Y)}\le C.
		\]
		The exponents $(-1-\epsilon,-1+\epsilon)$ lie in the good range \eqref{eq:good-range-Y}, so Corollary~\ref{cor:poisson-Y} gives a smooth solution of
		\[
		\Delta_{\gpre}u_1=-\fvolpre,
		\qquad
		\bigl\|du_1\bigr\|_{C^{k+1,\alpha}_{-\epsilon,-1+\epsilon}(\mathcal Y,\Lambda^1)}\le C,
		\]
		normalized by $u_1(x_0)=0$ at the base point. Since $|du_1|\le C(1+\greenweight)^{-1+\epsilon}$, integrating along minimizing geodesics from the base point gives the value bound
		\begin{equation}\label{eq:iteration-c0-Y}
			|u_1|\le C\greenweight^{\epsilon}.
		\end{equation}
		By the normalization following Corollary~\ref{cor:poisson-Y} this single $u_1$ satisfies the gradient estimate for every such $\epsilon$. Higher order bounds follow from Corollary~\ref{cor:poisson-Y}.
		
		Let $\chi\in C^{\infty}(\mathbb R,[0,1])$ be the fixed one-dimensional cutoff of the paper, equal to $1$ on $(-\infty,1]$ and to $0$ on $[2,\infty)$, and for a large radius $R$ to be determined set
		\begin{equation}\label{eq:chi-Y-def}
			\chi_{\mathcal Y}:=1-\chi(\greenweight/R),
		\end{equation}
		so that $\chi_{\mathcal Y}=0$ on $\{\greenweight\le R\}$ and $\chi_{\mathcal Y}=1$ on $\{\greenweight\ge2R\}$. The scale estimates of Proposition~\ref{prop:dist-weight-Y} give $|\nabla^j\chi_{\mathcal Y}|\le C_j\globalweight^{-j}$ with $C_j$ independent of $R$, and more precisely $|\nabla\chi_{\mathcal Y}|\le CR^{-1}$ and $|\nabla^2\chi_{\mathcal Y}|\le CR^{-2}$, the derivatives being supported on the band $\{R\le\greenweight\le2R\}$. Set
		\[
		\omega_1:=\omegapre+dd^c(\chi_{\mathcal Y}u_1).
		\]
		On the transition band,
		\begin{equation}\label{eq:cutoff-form-expansion-Y}
			dd^c(\chi_{\mathcal Y}u_1)=\chi_{\mathcal Y}dd^cu_1+d\chi_{\mathcal Y}\wedge d^cu_1+du_1\wedge d^c\chi_{\mathcal Y}+u_1\,dd^c\chi_{\mathcal Y},
		\end{equation}
		where $|\chi_{\mathcal Y}dd^cu_1|\le C\globalweight^{-1-\epsilon}\greenweight^{-1+\epsilon}\le CR^{-1+\epsilon}$ and the remaining terms are $O(R^{-2+\epsilon})$ by the cutoff estimates, the gradient bound and \eqref{eq:iteration-c0-Y}. On $\{\greenweight\ge2R\}$ the perturbation is $dd^cu_1=O(R^{-1+\epsilon})$. On $\{\greenweight\le R\}$ the metric is unchanged. Hence, for $R$ large enough, $\omega_1$ is positive definite, a K\"ahler metric uniformly equivalent to $\gpre$. Fix such an $R$.
		
		The volume error $f^{(1)}_{\mathrm{vol}}$ of $\omega_1$ is defined by the formula of \eqref{eq:fvol-pre-def}. On $\{\greenweight\ge2R\}$,
		\[
		\frac{\omega_1^{3}}{\omegapre^{3}}=1+\Delta_{\gpre}u_1+Q_2+Q_3,
		\qquad
		Q_i=O\bigl(|dd^cu_1|_{\gpre}^{i}\bigr),
		\]
		the linear term being the trace identity $\operatorname{Tr}_{\gpre}(dd^cu_1)=\Delta_{\gpre}u_1=-\fvolpre$. Since $\fvolpre$ is small there and the weighted spaces are multiplicative in the range involved,
		\begin{equation}\label{eq:first-step-error-Y}
			f^{(1)}_{\mathrm{vol}}=\log\bigl(e^{\fvolpre}(1-\fvolpre+Q_2+Q_3)\bigr)
			=O\bigl(|dd^cu_1|_{\gpre}^{2}+|\fvolpre|^{2}\bigr)
			=O\bigl(\globalweight^{-2}\greenweight^{-2+2\epsilon}\bigr)
		\end{equation}
		in $C^{k,\alpha}$ on $\{\greenweight\ge2R\}$. On $\{\greenweight\le2R\}$ the metric is unchanged on $\{\greenweight\le R\}$ and the cutoff terms live on the fixed compact band, so the error is simply bounded there. Hence
		\[
		\bigl\|f^{(1)}_{\mathrm{vol}}\bigr\|_{C^{k,\alpha}_{-2,-2+2\epsilon}(\mathcal Y)}\le C.
		\]
		
		For the second step, write $g_1$ for the metric of $\omega_1$. The estimate $\|dd^c(\chi_{\mathcal Y}u_1)\|_{C^{k,\alpha}_{-1-\epsilon,-1+\epsilon}}\le C$ being part of the computation above, Lemma~\ref{lem:framework-persistence-Y} applies to $\omega_1$, so Corollary~\ref{cor:poisson-Y} holds with background metric $g_1$. By the embedding \eqref{eq:norm-embedding-Y}, $f^{(1)}_{\mathrm{vol}}$ is bounded in $C^{k,\alpha}_{-2+\epsilon,-2+3\epsilon}$, and the exponents $(-2+\epsilon,-2+3\epsilon)$ lie in the good range \eqref{eq:good-range-Y}. Hence there is a smooth solution of
		\[
		\Delta_{g_1}u_2=-f^{(1)}_{\mathrm{vol}},
		\qquad
		\bigl\|du_2\bigr\|_{C^{k+1,\alpha}_{-1+\epsilon,-2+3\epsilon}(\mathcal Y,\Lambda^1)}\le C.
		\]
		
		By the decaying normalization in Corollary~\ref{cor:poisson-Y} we have $|u_2|\le C\greenweight^{-2+4\epsilon}$. In particular $|u_2|\le C\greenweight^{-1+3\epsilon}$. With $\chi'_{\mathcal Y}=1-\chi(\greenweight/R')$ and $R'\ge R$ put
		\[
		\omega_2:=\omega_1+dd^c(\chi'_{\mathcal Y}u_2).
		\]
		On $\{\greenweight\ge2R'\}$ the perturbation is $dd^cu_2=O(R'^{-2+3\epsilon})$ relative to $g_1$. On the band $\{R'\le\greenweight\le2R'\}$ the expansion \eqref{eq:cutoff-form-expansion-Y} for $\chi'_{\mathcal Y}u_2$ has all cutoff terms $O(R'^{-3+3\epsilon})$ and the main term $O(R'^{-2+3\epsilon})$. On $\{\greenweight\le R'\}$ the metric is unchanged. Hence, for $R'$ large enough, $\omega_2$ is positive definite, a K\"ahler metric uniformly equivalent to $\gpre$. Fix such an $R'$.
		
		On $\{\greenweight\ge2R'\}$ the same expansion gives
		\begin{equation}\label{eq:second-step-error-Y}
			f^{(2)}_{\mathrm{vol}}
			=O\bigl(|dd^cu_2|_{g_1}^{2}+|f^{(1)}_{\mathrm{vol}}|^{2}\bigr)
			=O\bigl(\globalweight^{-2+2\epsilon}\greenweight^{-4+6\epsilon}\bigr)
			+O\bigl(\globalweight^{-4}\greenweight^{-4+4\epsilon}\bigr),
		\end{equation}
		and the error is bounded on the fixed compact set $\{\greenweight\le2R'\}$. Since $\globalweight\ge1$, this proves \eqref{eq:two-step-error-Y}. Finally, $\varphi_2:=\chi_{\mathcal Y}u_1+\chi'_{\mathcal Y}u_2$ satisfies \eqref{eq:two-step-potential-Y}. The differentials of the two summands are estimated in $C^{k+1,\alpha}_{-\epsilon,-1+\epsilon}$ and $C^{k+1,\alpha}_{-1+\epsilon,-2+3\epsilon}$ respectively, the cutoff terms being supported on the fixed compact bands, and the second class embeds into the first by \eqref{eq:norm-embedding-Y}. The same argument applies to $dd^c\varphi_2$.
	\end{proof}
	
	\begin{proof}[Proof of Theorem~\ref{thm:CY-metric-Y}]
		Fix $0<\epsilon_0<1/12$ for the two cutoff radii and for the second Poisson step. Let $\omega_2=\omegapre+dd^c\varphi_2$ be the metric of Lemma~\ref{lem:two-step-poisson-Y}, with volume error $f^{(2)}_{\mathrm{vol}}$. By Lemma~\ref{lem:framework-persistence-Y} applied with $\psi=\varphi_2$, the three geometric inputs of Theorem~\ref{thm:Hein-package} hold on $(\mathcal Y,g_2)$ with volume growth $p'=4$. By \eqref{eq:two-step-error-Y} the source is bounded in $C^{2,\alpha}$ in the quasi-atlas, and
		\[
		|f^{(2)}_{\mathrm{vol}}|\le C\greenweight^{-4+6\epsilon_0},
		\qquad 2<4-6\epsilon_0<4.
		\]
		The Monge--Amp\`ere branch of Theorem~\ref{thm:Hein-package} with $f=-f^{(2)}_{\mathrm{vol}}$, $q=4-6\epsilon_0$ and loss $\epsilon_0$ provides $\phi\in C^{4,\alpha'}$ solving
		\[
		\bigl(\omega_2+\sqrt{-1}\partial\bar\partial\phi\bigr)^{3}
		=e^{-f^{(2)}_{\mathrm{vol}}}\omega_2^{3}
		=\frac{3\sqrt{-1}}4\,\OmegaY\wedge\barOmegaY,
		\]
		with $\omega_2+\sqrt{-1}\partial\bar\partial\phi$ uniformly equivalent to $\omega_2$ and $|\phi|\le C\greenweight^{-2+7\epsilon_0}$. It is smooth by local regularity. Elliptic bootstrap on lifted balls of radius comparable to $\globalweight$ upgrades the decay to the corresponding derivative estimates. Indeed, on the lifted ball about $z$ divide the potential and the metric by $\globalweight(z)^2$. The scaled background has uniform bounds of all orders. Uniform ellipticity and the interior estimates for the equation and its derivatives give uniform bounds for the coefficients of the linearization along the segment of metrics on smaller balls. The linear Schauder estimate for the logarithmic equation gives, after restoring the scale,
		\[
		|\phi|_{k+2,\alpha;\globalweight}
		\le C\bigl(\|\phi\|_{L^\infty(B(z,c\globalweight))}
		+\globalweight^2|f^{(2)}_{\mathrm{vol}}|_{k,\alpha;\globalweight}\bigr)
		\le C'\greenweight^{-2+7\epsilon_0}
		\]
		by \eqref{eq:two-step-error-Y} and $\globalweight\le C\greenweight$. Thus
		\[
		\|\phi\|_{C^{k+2,\alpha}_{0,-2+7\epsilon_0}(\mathcal Y)}\le C,
		\]
		in particular $\|d\phi\|_{C^{k+1,\alpha}_{-1,-2+7\epsilon_0}}\le C$ and $\|dd^c\phi\|_{C^{k,\alpha}_{-2,-2+7\epsilon_0}}\le C$. Set
		\[
		\varphi:=\varphi_2+\frac{\phi}{2},
		\qquad\text{so that}\qquad
		\omega_{CY}:=\omegapre+dd^c\varphi=\omega_2+\sqrt{-1}\partial\bar\partial\phi,
		\]
		using the convention $dd^c=2\sqrt{-1}\,\partial\bar\partial$. The form $\omega_{CY}$ is K\"ahler, complete by its uniform equivalence with $\gpre$, and Ricci-flat by the volume identity, $\OmegaY$ being holomorphic.
		
		It remains to check the weights for one and the same potential. The first term $\chi_{\mathcal Y}u_1$ satisfies the estimates for every $0<\epsilon<1/12$ by the normalization following Corollary~\ref{cor:poisson-Y}, since its cutoff is fixed. The estimates for $\chi'_{\mathcal Y}u_2$ and $\phi/2$ with $\epsilon_0$ fixed embed into the asserted spaces for every $0<\epsilon<1$ by \eqref{eq:norm-embedding-Y}. Larger $\epsilon$ in the first term follow by the same embedding. This proves the theorem.
	\end{proof}
	
	\begin{corollary}\label{cor:CY-geometry-Y}
		Let $g_{CY}$ be the Riemannian metric of $\omega_{CY}$. Then the following hold.
		\begin{enumerate}[label=\rm(\roman*)]
			\item\label{item:CY-volume-Y} The geodesic balls have two-sided quartic volume growth, namely
			\[
			C^{-1}r^{4}\le\operatorname{Vol}\bigl(B_{g_{CY}}(x_0,r)\bigr)\le Cr^{4},
			\qquad r\ge1.
			\]
			\item\label{item:CY-curvature-Y} The curvature is bounded, $|\mathrm{Rm}(g_{CY})|\le C$ on $\mathcal Y$, and satisfies $|\mathrm{Rm}(g_{CY})(x)|\le C\globalweight(x)^{-3}$ wherever $\globalweight(x)$ is large. In the generic region where $\greenweight$ is comparable to $\globalweight$, the curvature decays as $\mathrm{Rm}=O\bigl(\operatorname{dist}_{g_{CY}}(x_0,\cdot)^{-3}\bigr)$, while along the tails of the feature set $\featureset$ the curvature approaches that of the respective model on bounded transverse sets.
			\item\label{item:CY-tangent-Y} The tangent cone at infinity of $(\mathcal Y,g_{CY})$ is the flat quotient cone $(\mathbb R^{4},g_A)/S_3$.
		\end{enumerate}
	\end{corollary}
	\begin{proof}
		By uniform equivalence, \ref{item:CY-volume-Y} follows from \eqref{eq:volume-balls-Y}. The proof of Proposition~\ref{prop:curvature-bound-Y} gives $|\mathrm{Rm}(g_{CY})|\le C\globalweight^{-3}$ as well, since $dd^c\varphi=O(\globalweight^{-2})$ in the scaled norms by Theorem~\ref{thm:CY-metric-Y}. On bounded transverse sets the correction tends to zero in $C^2$ along each tail. This gives \ref{item:CY-curvature-Y}, since the northeast model contains an exceptional rational curve and is therefore nonflat.
		
		For \ref{item:CY-tangent-Y}, by \eqref{eq:coarse-comparison-Y} it suffices to compare rescaled distances on finite nets away from $\mathfrak L$. Since $\mathfrak L$ has codimension at least two, we may join representatives realising the quotient distance by almost minimizing paths avoiding it. Lifting their dilates gives the upper bound by the flat comparisons.
		
		For the reverse bound, outside a compact set keep the model axial coordinate in each tube and replace the transverse base vector $X_b$ by $\xi_M(|X_b|)X_b$, where $\xi_M$ increases from zero to one on $[M,M^2]$ with $r|\xi_M'(r)|\le C/\log M$. The product and flat comparisons give a local Lipschitz bound $1+C/\log M$ for the modified projection. Thus
		\[
		d_A(\pi_B x,\pi_B y)
		\le (1+C/\log M)d_{g_{CY}}(x,y)+C(M),
		\]
		where $C(M)$ absorbs the displacement and the compact part. Rescaling first and then letting $M\to\infty$ proves the assertion.
	\end{proof}

	\bibliographystyle{amsalpha}
	\bibliography{article}

\providecommand{\bysame}{\leavevmode\hbox to3em{\hrulefill}\thinspace}
\providecommand{\MR}{\relax\ifhmode\unskip\space\fi MR }
\providecommand{\MRhref}[2]{%
  \href{http://www.ams.org/mathscinet-getitem?mr=#1}{#2}
}
\providecommand{\href}[2]{#2}
\begin{thebibliography}{KKMSD73}

\bibitem[AH88]{atiyah1988geometry}
Michael~F. Atiyah and Nigel~J. Hitchin, \emph{The geometry and dynamics of
  magnetic monopoles}, M. B. Porter Lectures, Princeton University Press,
  Princeton, NJ, 1988.

\bibitem[BM11]{biquard2011kummer}
Olivier Biquard and Vincent Minerbe, \emph{A {Kummer} construction for
  gravitational instantons}, Comm. Math. Phys. \textbf{308} (2011), no.~3,
  773--794.

\bibitem[Cal54]{calabi1954space}
Eugenio Calabi, \emph{The space of {K{\"a}hler} metrics}, Proceedings of the
  {International Congress of Mathematicians}, {Amsterdam}, 1954, vol.~2, Erven
  P. Noordhoff, Groningen, and North-Holland Publishing Co., Amsterdam, 1954,
  pp.~206--207.

\bibitem[CC19]{chen2019gravitational}
Gao Chen and Xiuxiong Chen, \emph{Gravitational instantons with faster than
  quadratic curvature decay ({II})}, J. Reine Angew. Math. \textbf{756} (2019),
  259--284.

\bibitem[CH05]{cherkis2005gravitational}
Sergey~A. Cherkis and Nigel~J. Hitchin, \emph{Gravitational instantons of type
  {$D_k$}}, Comm. Math. Phys. \textbf{260} (2005), no.~2, 299--317.

\bibitem[CH13]{conlon2013asymptotically}
Ronan~J. Conlon and H.-J. Hein, \emph{Asymptotically conical {Calabi--Yau}
  manifolds, {I}}, Duke Math. J. \textbf{162} (2013), no.~15, 2855--2902.

\bibitem[CH15]{conlon2015asymptotically}
\bysame, \emph{Asymptotically conical {Calabi--Yau} metrics on quasi-projective
  varieties}, Geom. Funct. Anal. \textbf{25} (2015), no.~2, 517--552.

\bibitem[CK98]{CherkisKapustin1998}
Sergey~A. Cherkis and Anton Kapustin, \emph{{$D_k$} gravitational instantons
  and {Nahm} equations}, Adv. Theor. Math. Phys. \textbf{2} (1998), no.~6,
  1287--1306.

\bibitem[CK99]{cherkis1999singular}
\bysame, \emph{Singular monopoles and gravitational instantons}, Comm. Math.
  Phys. \textbf{203} (1999), no.~3, 713--728.

\bibitem[CLS11]{CLS2011toric}
David~A. Cox, John~B. Little, and Henry~K. Schenck, \emph{Toric varieties},
  Graduate Studies in Mathematics, vol. 124, American Mathematical Society,
  Providence, RI, 2011.

\bibitem[Cox34]{coxeter1934discrete}
H.~S.~M. Coxeter, \emph{Discrete groups generated by reflections}, Ann. of
  Math. (2) \textbf{35} (1934), no.~3, 588--621.

\bibitem[Dan93a]{dancer1993dihedral}
Andrew~S. Dancer, \emph{Dihedral singularities and gravitational instantons},
  J. Geom. Phys. \textbf{12} (1993), no.~2, 77--91.

\bibitem[Dan93b]{dancer1993nahm}
\bysame, \emph{{Nahm}'s equations and hyperk{\"a}hler geometry}, Comm. Math.
  Phys. \textbf{158} (1993), no.~3, 545--568.

\bibitem[Del88]{Delzant1988Hamiltoniens}
Thomas Delzant, \emph{Hamiltoniens p{\'e}riodiques et images convexes de
  l'application moment}, Bull. Soc. Math. France \textbf{116} (1988), no.~3,
  315--339 (french). \MR{0984900}

\bibitem[EH79]{eguchi1979selfdual}
Tohru Eguchi and Andrew~J. Hanson, \emph{Self-dual solutions to {E}uclidean
  gravity}, Ann. Physics \textbf{120} (1979), no.~1, 82--106.

\bibitem[Ful93]{fulton1993book}
William Fulton, \emph{Introduction to toric varieties}, Annals of Mathematics
  Studies, vol. 131, Princeton University Press, Princeton, NJ, 1993, The
  William H. Roever Lectures in Geometry. \MR{1234037}

\bibitem[GH78]{gibbons1978gravitational}
G.~W. Gibbons and S.~W. Hawking, \emph{Gravitational multi-instantons}, Phys.
  Lett. B \textbf{78} (1978), no.~4, 430--432.

\bibitem[GR56]{GrauertRemmert1956}
Hans Grauert and Reinhold Remmert, \emph{Plurisubharmonische {Funktionen} in
  komplexen {R{\"a}umen}}, Math. Z. \textbf{65} (1956), no.~1, 175--194.

\bibitem[Gui94]{Guillemin1994book}
Victor Guillemin, \emph{Moment maps and combinatorial invariants of
  {Hamiltonian} {$T^n$}-spaces}, Progress in Mathematics, vol. 122,
  Birkh{\"a}user Boston, Boston, MA, 1994. \MR{1301331}

\bibitem[Hat02]{Hatcher}
Allen Hatcher, \emph{Algebraic topology}, Cambridge University Press,
  Cambridge, 2002.

\bibitem[Hei10]{hein2010gravitational}
H.-J. Hein, \emph{On gravitational instantons}, Ph.d. thesis, Princeton
  University, Princeton, NJ, 2010.

\bibitem[Hit79]{Hitchin_1979}
N.~J. Hitchin, \emph{Polygons and gravitons}, Math. Proc. Cambridge Philos.
  Soc. \textbf{85} (1979), no.~3, 465--476.

\bibitem[Hit84]{hitchin1984twistor}
\bysame, \emph{Twistor construction of {Einstein} metrics}, Global {Riemannian}
  Geometry ({Durham}, 1983) (T.~J. Willmore and N.~J. Hitchin, eds.), Ellis
  Horwood Series in Mathematics and its Applications, Ellis Horwood,
  Chichester, 1984, pp.~115--125. \MR{0757213}

\bibitem[H{\"o}r90]{HormanderSCV}
Lars H{\"o}rmander, \emph{An introduction to complex analysis in several
  variables}, third ed., North-Holland Mathematical Library, vol.~7,
  North-Holland Publishing Co., Amsterdam, 1990.

\bibitem[IR96]{IvanovRocek1996}
I.~T. Ivanov and Martin Ro{\v{c}}ek, \emph{Supersymmetric {$\sigma$}-models,
  twistors, and the {Atiyah--Hitchin} metric}, Comm. Math. Phys. \textbf{182}
  (1996), no.~2, 291--302.

\bibitem[Joy00]{Joyce2000Compact}
Dominic~D. Joyce, \emph{Compact manifolds with special holonomy}, Oxford
  Mathematical Monographs, Oxford University Press, Oxford, 2000. \MR{1787733}

\bibitem[Kaw08]{Kawamata2008Flops}
Yujiro Kawamata, \emph{Flops connect minimal models}, Publ. Res. Inst. Math.
  Sci. \textbf{44} (2008), no.~2, 419--423.

\bibitem[KKMSD73]{KKMS1973Toroidal}
G.~Kempf, F.~Knudsen, D.~Mumford, and B.~Saint-Donat, \emph{Toroidal embeddings
  {I}}, Lecture Notes in Mathematics, vol. 339, Springer-Verlag, Berlin--New
  York, 1973.

\bibitem[Kol89]{Kollar1989Flops}
J{\'a}nos Koll{\'a}r, \emph{Flops}, Nagoya Math. J. \textbf{113} (1989),
  15--36.

\bibitem[LeB91]{lebrun1991complete}
Claude LeBrun, \emph{Complete {Ricci-flat} {K{\"a}hler} metrics on
  {$\mathbb{C}^n$} need not be flat}, Several Complex Variables and Complex
  Geometry, Part 2 ({Santa Cruz}, {CA}, 1989) (Providence, RI) (Eric Bedford,
  John~P. D'Angelo, Robert~E. Greene, and Steven~G. Krantz, eds.), Proc.
  Sympos. Pure Math., vol.~52, American Mathematical Society, 1991,
  pp.~297--304.

\bibitem[Li23]{li2023syz}
Yang Li, \emph{{SYZ} geometry for {Calabi--Yau} 3-folds: {Taub--NUT} and
  {Ooguri--Vafa} type metrics}, Mem. Amer. Math. Soc. \textbf{292} (2023),
  no.~1453, v+126.

\bibitem[LR88]{LindstromRocek1988}
Ulf Lindstr{\"o}m and Martin Ro{\v{c}}ek, \emph{New hyperk{\"a}hler metrics and
  new supermultiplets}, Comm. Math. Phys. \textbf{115} (1988), no.~1, 21--29.

\bibitem[LT95]{LiTam1995Green}
Peter Li and Luen-Fai Tam, \emph{Green's functions, harmonic functions, and
  volume comparison}, J. Differential Geom. \textbf{41} (1995), no.~2,
  277--318. \MR{1331970}

\bibitem[Ma26]{ma2026taubnut}
Tengfei Ma, \emph{New {Calabi--Yau} metrics of {Taub--NUT} type on
  {$\mathbb{C}^{N+1}$}}, arXiv:2601.06756 [math.DG], 2026.

\bibitem[NTU63]{newman1963empty}
E.~Newman, L.~Tamburino, and T.~Unti, \emph{Empty-space generalization of the
  {Schwarzschild} metric}, J. Math. Phys. \textbf{4} (1963), no.~7, 915--923.

\bibitem[PP88]{pedersen1988hyper}
Henrik Pedersen and Y.~S. Poon, \emph{Hyper-{K{\"a}hler} metrics and a
  generalization of the {Bogomolny} equations}, Comm. Math. Phys. \textbf{117}
  (1988), no.~4, 569--580.

\bibitem[PP91]{pedersen1991hamiltonian}
\bysame, \emph{Hamiltonian constructions of {K{\"a}hler--Einstein} metrics and
  {K{\"a}hler} metrics of constant scalar curvature}, Comm. Math. Phys.
  \textbf{136} (1991), no.~2, 309--326.

\bibitem[Roa96]{Roan1996Minimal}
Shi-Shyr Roan, \emph{Minimal resolutions of {Gorenstein} orbifolds in dimension
  three}, Topology \textbf{35} (1996), no.~2, 489--508.

\bibitem[Tau51]{taub1951empty}
Abraham~H. Taub, \emph{Empty space-times admitting a three parameter group of
  motions}, Ann. of Math. (2) \textbf{53} (1951), no.~3, 472--490.

\bibitem[TY90]{tian1990complete}
G.~Tian and S.-T. Yau, \emph{Complete {K{\"a}hler} manifolds with zero {Ricci}
  curvature. {I}}, J. Amer. Math. Soc. \textbf{3} (1990), no.~3, 579--609.

\bibitem[TY91]{tian1991complete}
\bysame, \emph{Complete {K{\"a}hler} manifolds with zero {Ricci} curvature.
  {II}}, Invent. Math. \textbf{106} (1991), no.~1, 27--60.

\bibitem[Wei58]{Weil1958book}
Andr{\'e} Weil, \emph{Introduction {\`a} l'{\'e}tude des vari{\'e}t{\'e}s
  k{\"a}hl{\'e}riennes}, Publications de l'Institut de Math{\'e}matique de
  l'Universit{\'e} de Nancago, vol.~VI, Hermann, Paris, 1958, Actualit{\'e}s
  scientifiques et industrielles, no.~1267. \MR{0111056}

\bibitem[Yau78]{yau1978ricci}
S.-T. Yau, \emph{On the {Ricci} curvature of a compact {K{\"a}hler} manifold
  and the complex {Monge--Amp{\`e}re} equation, {I}}, Comm. Pure Appl. Math.
  \textbf{31} (1978), no.~3, 339--411.

\bibitem[Zha04]{zharkov2004limiting}
Ilia Zharkov, \emph{Limiting behavior of local {Calabi--Yau} metrics}, Adv.
  Theor. Math. Phys. \textbf{8} (2004), no.~3, 395--420.

\end{thebibliography}

	\end{document}